\documentclass[11pt,a4paper,reqno]{amsart}
\usepackage[applemac]{inputenc}
\usepackage[T1]{fontenc}
\usepackage{amsmath}
\usepackage{amsthm}
\usepackage{amsfonts}
\usepackage{amssymb}
\usepackage{graphicx}
\usepackage{subcaption}
\usepackage{color}
\usepackage{xcolor}
\usepackage{amsbsy}
\usepackage{mathrsfs}
\usepackage{bbm}
\usepackage{bm}
\usepackage{hyperref}
\usepackage{mathtools}
\usepackage{slashed}
\usepackage{tikz}
\usepackage{float}
\newtheorem{theorem}{Theorem}[section]
\newtheorem{lemma}[theorem]{Lemma}

\newtheorem{proposition}[theorem]{Proposition}
\newtheorem{corollary}[theorem]{Corollary}
\newtheorem{definition}[theorem]{Definition}
\theoremstyle{remark}
\newtheorem{remark}[theorem]{\it \bf{Remark}\/}

\numberwithin{equation}{section}
\catcode`@=11
\def\section{\@startsection{section}{1}%
  \z@{1.5\linespacing\@plus\linespacing}{.5\linespacing}%
  {\normalfont\bfseries\large\centering}}
\catcode`@=12
\newcommand{\be}{\begin{equation}}
	\newcommand{\ee}{\end{equation}}
\newcommand{\bea}{\begin{eqnarray}}
	\newcommand{\eea}{\end{eqnarray}}
\newcommand{\bee}{\begin{eqnarray*}}
	\newcommand{\eee}{\end{eqnarray*}}
\newcommand{\RN}[1]{%
  \textup{\uppercase\expandafter{\romannumeral#1}}%
}

\def\slana{{\slashed{\nabla}}}

\def\tr{{\rm tr \;}}
\def\pa{\partial}

\def\ep{\varepsilon}

\def\calB{{\mathcal B}}
\def\calA{{\mathcal A}}
\def\calD{{\mathcal D}}
\def\calE{{\mathcal E}}
\def\calF{{\mathcal F}}
\def\calG{{\mathcal G}}

\def\calM{{\mathcal M}}

\def\calO{{\mathcal O}}

\def\calR{{\mathcal R}}
\def\calS{{\mathcal S}}

\def\calX{{\mathcal X}}

\def\dtHt{{\dot{\tilde H}^2}}

\def\fraka{{\mathfrak a}}
\def\frakb{{\mathfrak b}}
\def\frakc{{\mathfrak c}}
\def\frakd{{\mathfrak d}}
\def\frakf{{\mathfrak f}}

\def\frakp{{\mathfrak p}}
\def\frakq{{\mathfrak q}}

\def\frakC{{\mathfrak C}}
\def\frakD{{\mathfrak D}}
\def\frakE{{\mathfrak E}}
\def\frakH{{\mathfrak H}}

\def\frakM{{\mathfrak M}}
\def\frakQ{{\mathfrak Q}}

\def\sfd{{\mathsf d}}
\def\bnu{{\bar \nu}}
\def\bmMod{{\rm \textbf{Mod}}}
\def\tbMod{\widetilde{\rm \textbf{Mod}}}
\def\tMod{\widetilde{\rm Mod}}
\def\Mod{\textrm{Mod}}
\def\bnp{{\bar \nu_+}}
\def\dbnp{{\dot{\bar \nu}_+}}
\def\ddbnp{{\ddot{\bar \nu}_+}}
\def\bchi{{\bar \chi}}

\def\uxi{{\underline{\xi}}}
\def\uvq{{\underline{\vec q}}}
\def\ud{{\underline{d}}}
\def\umu{{\underline{\mu}}}
\def\unu{{\underline{\nu}}}
\def\ualpha{{\underline{\alpha}}}
\def\ua{{\underline{a}}}
\def\ubeta{{\underline{\beta}}}

\def\tbe{{\tilde{\bm \e}}}
\def\tbE{{\tilde{\bm E}}}
\def\tbw{{\tilde{\bm w}}}
\def\tbv{\tilde{\bm v}}
\def\tbR{\tilde{\bm R}}

\def\tbphi{{\tilde{\bm \phi}}}
\def\tbvarphi{{\tilde{\bm \varphi}}}

\catcode`@=11
\def\supess{\mathop{\operator@font Sup\,ess}}
\catcode`@=12

\def\tr{{\rm tr \;}}

\def\BB{\mathbb{B}}

\def\HH{\mathbb{H}}

\def\MM{\mathbb{M}}
\def\NN{\mathbb{N}}

\def\PP{\mathbb{P}}

\def\RR{\mathbb{R}}
\def\SS{\mathbb{S}}

\def\XX{\mathbb{X}}

\def\ZZ{\mathbb{Z}}

\def\PP{\mathbb{P}}

\def\a{\alpha}
\def\e{\varepsilon}

\def\bar#1{{\overline #1}}

\def\R2+{\RR ^2_+}

\def\pa{\partial}

\def\lim{\mathop{\rm lim}}

\def\supp{{\rm supp}~}
\def\sup{\mathop{\rm sup}}

\def\l{\lambda}

\def\log{{\rm log}}

\def\pa{\partial}

\def\pa{\partial}
\def\la{\langle}

\def\ra{\rangle}

\begin{document}

\title[]{Type II blowup with collapsing solitons in nonradial interaction for 4D energy-critical wave equation}

\author[C. Collot]{Charles Collot}
\address{Laboratoire Analyse, G\'eom\'etrie et Mod\'elisation,\\
CY Cergy Paris Universit\'e,\\
2 avenue Adolphe Chauvin, 95300, Pontoise, France}
\email{charles.collot@cyu.fr}

\author[Z. Li]{Zexing Li}
\address{Laboratoire Analyse, G\'eom\'etrie et Mod\'elisation,\\
CY Cergy Paris Universit\'e,\\
2 avenue Adolphe Chauvin, 95300, Pontoise, France}
\email{zexing.li@cyu.fr}


\maketitle

\begin{abstract}

We consider the wave equation with a focusing cubic nonlinearity in four dimensions, which is energy-critical. It admits a static ground state $W(x)=(1 + |x|^2/8)^{-1}$ and corresponding traveling waves $W_l(x-l t\bold e_1)$ with $\bold e_1=(1,0,0,0)$ obtained by Lorentz-transform with parameter $|l|<1$. We construct solutions $u$ which start from smooth initial data and develop a singularity in finite time $T$ while $(u,\partial_t u)$ remains bounded in the energy space $\dot H^1\times L^2(\mathbb R^4)$, by the simultaneous collapse of two traveling waves
\begin{align*}
&u(t,x) =  \frac{1}{\lambda (t)} W_l \Big(\frac{x- x_+(t)}{\lambda(t)}\Big)+\frac{\iota}{\lambda (t)} W_l \Big(\frac{x-x_-(t)}{\lambda(t)}\Big)+\tilde u^{(1)}(t,x),\\
& \partial_t u(t,x)= \frac{1}{\lambda^2(t)} l \partial_1 W_l(\frac{x-x_+(t)}{\lambda(t)})- \frac{\iota}{\lambda^2(t)} l \partial_1 W_l(\frac{x-x_-(t)}{\lambda(t)})+\tilde u^{(2)}(t,x),
\end{align*}
centred at colliding points $x_\pm (t)=\pm l (T-t)\bold e_1$. Above the nearly self-similar scale $\lambda(t)= (T-t) e^{-C_{\iota,l}\sqrt{|\ln (T-t)|}+O(1)}$ is found to depend on their relative sign $\iota\in \{1, -1\}$ and on the velocity $l\in (0,1)$ (requiring $2l^2>\sqrt{5}-1$ if $\iota=-1$) via $C_{\iota,l}=\sqrt{1+\iota (1-l^4)l^{-2}}$. In addition, the remainder $(\tilde u^{(1)},\tilde u^{(2)})$ converges in $\dot H^1\times L^2(\mathbb R^4)$.

Our proof extends the previous constructions of Hillairet-Rapha\"el \cite{MR3006642} for one radial bubble and Collot-Ghoul-Masmoudi-Nguyen \cite{arXiv:2409.05363} for two bubbles for a parabolic equation, the Keller-Segel system. The first main novel idea is to relate the leading part of the approximate solution to a so-called projected spectral problem. The second is to control the remainder via a decomposition into low and high spherical harmonics that dissociates the effects of the two potentials from the traveling waves. The third is to control the low frequency part by extending to the non-radial case the Lyapunov functional and modulation techniques from \cite{MR3006642}.

\end{abstract}

\tableofcontents

\section{Introduction}

\subsection{The energy-critical wave equation on $\mathbb R^4$} We consider the focusing energy-critical semilinear wave equation in four dimensions,
\be \label{NLW}
\left| \begin{array}{l}
     \pa_t^2 u = \Delta u + u^3,\\
     u\big|_{t = 0} = u_0,\\
     \pa_t u\big|_{t=0} = u_1,
\end{array}\right.\quad (t, x) = (t, x_1, x') \in (0, T) \times \RR \times \RR^3.
\tag{NLW}
\ee
It is the Hamiltonian evolution for the energy
\begin{equation} \label{id:energy}
E(u)=\frac 12\int_{\mathbb R^4} (|\partial_t u(t,x)|^2+|\nabla u(t,x)|^2)dx-\frac{1}{4} \int_{\mathbb R^4} u^4(t,x) dx ,
\end{equation}
which is preserved along trajectories. It is a particular instance of the general semilinear wave equation
\be \label{NLWbis}
     \pa_t^2 u = \Delta u + |u|^{p-1}u, \qquad (t, x)  \in (0, T) \times \RR^d, \quad p>1,
\ee
which is one of the most famous models where linear dispersive and nonlinear focusing effects compete. This may cause finite time breakdown of the solution, which has been studied extensively since the pioneering works \cite{keller1957solutions,glassey1973blow,levine1974instability,johnblowup}. At that time, the focus was on finding criteria for the occurrence of blow-up. We are rather interested in describing precisely how singularities form, which, as we shall discuss, is constrained by the symmetries of the equation. These are the scaling
\begin{equation} \label{id:scaling}
u(t, x)\mapsto \frac{1}{\lambda}u(\frac{t}{\lambda},\frac{x}{\lambda})
\end{equation}
(i.e. the above is also a solution to \eqref{NLW}), time and sign reversal, the action of the Poincar\'e group of the Minkowski space and in particular spatial translations and the following Lorentz transform with boost parameter $l \in (-1, 1)$,
\be u(t, x_1, x') \mapsto u \left(\frac{t-lx_1}{\sqrt{1-l^2}}, \frac{x_1 - lt}{\sqrt{1-l^2}}, x' \right). \label{id:lorentz-intro}\ee

We here study the particular case \eqref{NLW} of \eqref{NLWbis} with $p=p_c:=(d+2)/(d-2)$ for dimensions $d\geq 3$, which is called the energy critical case because the energy \eqref{id:energy} is invariant under the scaling \eqref{id:scaling}. At the border between sub and super critical cases, critical equations possess specific solutions with degenerate properties (as in Theorem \ref{th:main} where the scaling law is almost self-similar and the soliton interactions are critical for this fact), what makes our interest twofold: understanding the delicate phase portrait in the critical case, and using this particular case to develop a methodology that can be extended to other cases.

The Cauchy problem for \eqref{NLW} is by now well-understood. For any $(u_0,u_1)\in \dot H^1 \times L^2(\mathbb R^4)$, there exists a maximal time of existence $T>0$ and a unique solution $u\in C([0,T),\dot H^1\times L^2(\mathbb R^4))$, which moreover satisfies $u\in L^5([0,T']\times \mathbb R^4)$ for any $0<T'<T$. Singular solutions are those such that $T<\infty$ in which case $\| u\|_{L^5([0,T)\times \mathbb R^4)}=\infty$. We refer to the seminal works \cite{ginibre1992global,lindblad1995existence,ginibre1995generalized}, to Section 2 in \cite{kenig2008global} for these precise statements and further references, and to \cite{planchon2003uniqueness} for the unconditional uniqueness. We shall not discuss the defocusing equation (\eqref{NLW} with $-u^3$ as nonlinearity) as our main interest lies in singularity formation, and that all solutions of this latter equation are global in time (see \cite{grillakis1992regularity,shatah1993regularity,shatah1994well} and \cite{struwe1988globally,grillakis1990regularity} for earlier works).

\subsection{Asymptotic dynamics and solitons} 

Solutions to \eqref{NLW} may scatter to linear waves, $(u,\partial_t u)=(v,\partial_t v)+o(1)$ as $t\to T= \infty$ in $\dot H^1\times L^2$ where $v$ solves the free wave equation; this means that linear dispersion dominates and it occurs for example for all small data in $\dot H^1\times L^2$ \cite{pecher1984nonlinear}. The singular so-called ODE blow-up solution $u_T(t)=\kappa_0/(T-t)$ with $\kappa_0=\sqrt{2}$ is in contrast the prototypical example of dynamics dominated by nonlinear effects. Generic blow-up solutions are conjectured to be attracted in a stable way towards this ODE blow-up solution up to symmetries near singularities. This is believed for the more general equation \eqref{NLWbis}, for example from numerical simulations carried in three dimensions \cite{bizon2004blowup}, and this was proved in one dimension \cite{merle2008openness,merle2012existence}, see the recent survey \cite{zaag2026soliton}. For the energy critical equation \eqref{NLW}, it has only been shown rigorously that $u_T$ is stable \cite{wallauch2023strichartz} (see \cite{donninger2016blowup,donningerstrichartz} for related earlier works).

A balance between dispersion and nonlinearity occurs for self-similar solutions of the form $u(t,x)=t^{-1}f(x/t)$ (other than the ODE blow-up one) and for traveling waves. For equation \eqref{NLW} no smooth non-trivial radial self-similar solutions exist \cite{bizon2004blowup}, but such solutions exist in some sub and super critical cases \cite{bizon2007self,bizon2010self,glogic2021co,dai2021self,kim2024self}. Non-radial ones are known to exist by lifting the two-dimensional ones of \cite{merle2018blowup}, but nothing more is known about them. There exists a radial static solution of Equation \eqref{NLW},
\be W(r) = (1 + r^2/8)^{-1},  \label{eqWformula} \ee
which satisfies the elliptic equation 
\be -\Delta W - W^3 = 0.  \label{eqsoliton} \ee
It is termed as ground state up to scaling and translation since it is the extremizer of the Sobolev inequality \cite{talenti1976best,aubin1976problemes}, and it is the only positive solution to the associated Euler-Lagrange equation \eqref{eqsoliton} \cite{gidas1979symmetry}. It has several dynamical characterizations. Its energy E(W) is the minimal energy for which solutions to \eqref{NLW} may be global $T=\infty$ without scattering to linear waves $\| u\|_{L^5([0,\infty)\times \mathbb R^4}=\infty$ \cite{kenig2008global}. At its energy level the only solutions which have such behaviour are moreover those in the one-dimensional (up to symmetries) unstable manifold \cite{duyckaerts2008dynamics} and $W$ is the only one which has this behaviour in both time directions. In the radial setting, it is the only solution which does not radiate energy in $\{|x|>|t|+R\}$ for any $R>0$ \cite{duyckaerts2022soliton}. In three and five dimensions (and this is conjectured for all dimensions), the data $(W,0)$ belongs to a center stable hypersurface in $\dot H^1\times L^2$ that separates scattering and finite time blow-up for solutions to \eqref{NLWbis} with $p=p_c$, see \cite{krieger2015center,krieger2013global} and references therein. There also exist by \cite{dingonaconformally,delPinolargeenergy} other non-radial solutions to \eqref{eqsoliton}, which have not been studied in the context of Equation \eqref{NLW}.

By scaling \eqref{id:scaling} and Lorentz transform \eqref{id:lorentz-intro}, the ground state \eqref{eqWformula} gives rise to the family of ground state traveling waves for $l\in (-1,1)$ and $\lambda>0$,
$$
u(t,x)=\frac{1}{\lambda}W_l(\frac{x-l t \vec e_1}{\lambda}) \qquad \mbox{where }W_l(x)=W(x_1/\sqrt{1-l^2},x').
$$

Self-similar solutions and traveling waves are nowadays called by the general name of solitons (this terminology arose from their analogies with solitons in integrable equations) which for us means that they are solutions which are invariant under a symmetry subgroup. The soliton resolution conjecture is believed to hold for Equation \eqref{NLW}, meaning that solutions should decompose near their maximal time of existence as a sum of decoupled solitons plus a lower order remainder solving the free wave equation. This has been showed for blow-up solution for \eqref{NLWbis} in one dimension for all $p>1$. For the energy critical case $p=p_c$ this has been showed for solutions which remain bounded in $\dot H^1\times L^2$, in all dimensions in the radial case \cite{MR3272053,duyckaerts2023soliton,duyckaerts2022soliton,collot2024soliton,jendrej2023soliton} (see the review \cite{collot2025soliton}) and along a sequence of times in the nonradial case in dimensions $d\in \{3,4,5\}$ \cite{duyckaerts2017soliton}, while the case of unbounded trajectories remain open.

A growing literature in the energy critical case has constructed examples of solutions remaining bounded in $\dot H^1\times L^2$ and decomposing into solitons with various patterns, in order to complete the above soliton resolution. We mention the review \cite{martel2018interaction} for references on global solutions, and focus here on singular solutions which are then called to be of type II. Their very existence was an open problem until the breakthrough works in the radial case, where it was found that solutions may blow up by concentrating a stationary state in finite time \cite{MR2494455,krieger2014full,MR3006642,jendrej2017construction} (with related works on the wave maps equations \cite{MR2372807,MR2929728,krieger2020stability,kim2023sharp}). For Equation \eqref{NLW} precisely, the recent work \cite{samuelian2026construction} constructs such solutions with initial data of limited regularity for which the scale is polynomial. The prior work \cite{MR3006642} constructed smooth solutions with nearly self-similar scale, which after applying the Lorentz transform \eqref{id:lorentz-intro} produces singular solutions concentrating the traveling wave $W_l$. Let $\boldsymbol e_1=(1,0,0,0)$.

\begin{theorem}[Hillairet-Rapha\"el \cite{MR3006642}] \label{thm:HR}

For any $l\in (-1,1)$, there exists a solution to \eqref{NLW} with $(u_0,u_1)\in \dot H^1\times L^2(\mathbb R^4)$ which blows up in finite time $T>0$ with the following properties. The solution is smooth up to the blow-up time, $u\in C^\infty([0,T)\times \mathbb R^4)$ and the blow-up is of type II, i.e. $\sup_{0\leq t<T} \| (u(t),\partial_t u(t))\|_{\dot H^1\times L^2}<\infty$. It admits the decomposition
\begin{equation} \label{decomposition-HR}
(u,\partial_t u)(t,x) = \left( \frac{1}{\lambda (t)} W_l \Big(\frac{x- x^*(t)}{\lambda(t)}\Big),\frac{-1}{\lambda^2(t)} l \partial_1 W_l\Big(\frac{x-x^*(t)}{\lambda(t)}\Big)\right)+(\tilde u^{(1)},\tilde u^{(2)})(t,x)
\end{equation}
where, $x^* (t)=- l (T-t) \bold e_1$ and $\lambda(t)=(T-t)e^{-\sqrt{|\log (T-t)|} (1+o(1))}$, and the remainder converges $(\tilde u^{(1)} , \tilde u^{(2)} )(t) \to ( \tilde u^{(1)}_* , \tilde u^{(2)}_* )$ in $\dot H^1\times L^2(\mathbb R^4)$ as $t\uparrow T$.

\end{theorem}

\begin{proof}
The proof is done in Section \ref{ap:HR} of the appendix, combining the construction for $l=0$ made in \cite{MR3006642} and Lorentz transform up to minor technical details.
\end{proof}

Finally, \cite{MR3778126} constructed solutions blowing up by a similar concentration of stationary states for the energy supercritical Equation \eqref{NLWbis}.

\subsection{Singularities by multiple collapsing solitons and main Theorem} 

By placing at various spatial locations several of the aforementioned solutions concentrating a single soliton at a point, and appealing to finite speed of propagation, one obtains singular solutions concentrating a single soliton at several points simultaneously. For equations with infinite speed of propagation this construction requires more work but is in principle permitted by the negligible interaction among far away solitons, see the works which followed the seminal one \cite{merle1990construction}.

More interesting are solutions blowing up by the concentration of multiple solitons at a single point. Equation \eqref{NLWbis} in one dimension is the first equation ever where such solutions were constructed \cite{cote2013construction,merle2012existence}, which are to leading order a sum of self-similar solutions $(T-t)^{-2/(p-1)}\kappa_{l_k}(x/(T-t))$ (obtained by Lorentz transform of the ODE blow-up $(T-t)^{-2/(p-1)}\kappa_0$, see \cite{cote2013construction} for formulas) which migrate towards the boundary points $\{t-T,T-t\}$ of the light cone by modulation of their parameters $l_k$ induced by interactions. This creates a right angle in the so-called blow-up curve. In two dimensions, such self-similar solutions may interact and migrate towards the boundary circle $\{|x|=T-t\}$; the corresponding construction in \cite{merle2018blowup} led to a blow-up surface with a pyramid shape. For the energy critical case, the recent preprint \cite{kadar2026smooth} constructed in three dimensions singular solutions displaying ground state traveling waves collapsing at a polynomial rate at a point, with possibly smooth initial data. Our present work constructs (by very different methods as discussed hereafter) a singular solution in four dimensions, emanating from smooth data, where two ground state traveling waves collapse at single point, for which the interactions between solitons in addition to their interactions with the remainder produce a new blow-up rate in comparison to Theorem \ref{thm:HR} by Hillairet-Rapha\"el.

\begin{theorem} \label{th:main}

Let either $\iota=1$ and $l\in (0,1)$ or $\iota=-1$ and $l\in (\sqrt{\frac{\sqrt 5-1}{2}},1)$. Then there exists $T>0$ and a solution $u$ to \eqref{NLW} with smooth initial data that blows up at time $T$ and that admits the following decomposition
\begin{align}
\label{mainth:decomposition-1}&u(t,x) =  \frac{1}{\lambda (t)} W_l \Big(\frac{x- x_+(t)}{\lambda(t)}\Big)+\frac{\iota}{\lambda (t)} W_l \Big(\frac{x-x_-(t)}{\lambda(t)}\Big)+\tilde u^{(1)}(t,x),\\
\label{mainth:decomposition-2}& \partial_t u(t,x)= \frac{1}{\lambda^2(t)} l \partial_1 W_l(\frac{x-x_+(t)}{\lambda(t)})- \frac{\iota}{\lambda^2(t)} l \partial_1 W_l(\frac{x-x_-(t)}{\lambda(t)})+\tilde u^{(2)}(t,x),
\end{align}
where $x_\pm (t)=\pm l (T-t) \bold e_1$ with the following properties.
\begin{itemize}
\item \emph{Type II blow-up}: there holds
\begin{equation} \label{mainth:typeII}
\sup_{[0,T)} \| (u(t), \partial_t u(t))\|_{\dot H^1\times L^2 (\mathbb R^4)}<\infty.
\end{equation}
\item \emph{A scale that depends on the velocity and the interaction sign}: there exist $c^*>c_*>0$ and a smooth function $c(t)\in [c_*,c^*]$ for $t\in [0,T)$ such that
\begin{equation} \label{mainth:scale}
\lambda(t)= (T-t) e^{-C_{\iota,l}\sqrt{|\ln (T-t)|}} c(t) \qquad \mbox{with}\quad  C_{\iota,l} =\sqrt{1+\iota \frac{1-l^4}{l^2}}.
\end{equation}
\item \emph{Concentration of two solitons in the light cone}: there holds as $t\uparrow T$,
\begin{align}
\label{mainth:vanishing-light-cone}& \left\| u(t) -  \frac{1}{\lambda (t)} W_l (\frac{\cdot -x_+(t)}{\lambda(t)})-\frac{\iota}{\lambda (t)} W_l (\frac{\cdot -x_-(t)}{\lambda(t)})\right\|_{H^1(x|<T-t)} \\
\nonumber & + \left\| \partial_t u(t) -  \frac{1}{\lambda^2 (t)} l\pa_1 W_l (\frac{\cdot -x_+(t)}{\lambda(t)})+\frac{\iota}{\lambda^2 (t)} l\partial_1 W_l (\frac{\cdot -x_-(t)}{\lambda(t)})\right\|_{L^2(|x|<T-t)} \to 0.
\end{align}
\item \emph{Soliton resolution}: The remainder converges to some $(\tilde u^{(1)}_*,\tilde u^{(2)}_*)\in \dot H^1\times L^2(\mathbb R^4)$ in the energy space,
\begin{equation} \label{mainth:soliton-resolution}
(\tilde u^{(1)}(t) , \tilde u^{(2)}(t) ) \to ( \tilde u^{(1)}_* , \tilde u^{(2)}_* ) \quad  \mbox{in }\dot H^1\times L^2(\mathbb R^4) \quad \mbox{as } t\uparrow T.
\end{equation}
\end{itemize}
\end{theorem}

\begin{remark}

- \emph{Redundancy in the properties.} The type II blow-up property \eqref{mainth:typeII} and the vanishing in the light cone \eqref{mainth:vanishing-light-cone} are listed since they are properties of general interest, but they clearly are direct consequences of the soliton resolution property \eqref{mainth:soliton-resolution}.

\smallskip

\noindent - \emph{A new continuum of nearly self-similar blow-up speeds}. In comparison with the Hillairet-Rapha\"el Theorem \ref{thm:HR}, the blow-up scale \eqref{mainth:scale} is new and depends both on the sign and velocities of the traveling waves. Two types of interactions contribute to this scaling law with comparable strength: those between the two traveling waves, and those between each traveling wave and the remainder $(\tilde u^{(1)},\tilde u^{(2)})$. Note also that our analysis refines that of \cite{MR3006642} by replacing their $e^{o(\sqrt{|\ln (T-t)|})}$ error term in the scale by $e^{O(1)}$ (it could be possible to obtain a sharp constant following \cite{collot2022refined,kim2023sharp} by refining even further the approximate solution).

\smallskip

\noindent - \emph{Admissible values for the velocity.} In the case of solitons with opposite signs $\iota=-1$, for $0<l^2\leq \frac{\sqrt 5-1}{2}$ the constant $C_{-1,l}$ in \eqref{mainth:scale} is $0$ or ill-defined, and our construction is impossible due to defocusing interactions among the solitons.

\smallskip

\noindent - \emph{Stability.} Our construction is based on the forward stability analysis around an approximate solution. We expect it can lead to the sharp stability of this family of solutions along a 2-codimensional set in $H^2\times H^1$ (within the class of even if $\iota=1$ or odd if $\iota=-1$ in $x_1$ solutions, assuming axis-symmetry with respect to $x_1$-axis). The present construction only yields a weaker, and of co-dimension 4, statement of stability, due to an abstract topological argument and a fixed blow-up time and soliton velocity (see Proposition \ref{prop: bootstrap}).

\smallskip

\noindent - \emph{Other blow-up speeds, more solitons, and other dimensions}. We chose to focus on the present case of two solitons in four dimensions because of the following two reasons: first the nearly self-similar scale is delicate to track (as it requires degenerate logarithmic terms in the expansion of the approximate solution), and second both interactions between the two solitons, and between each soliton and the remainder $(\tilde u^{(1)},\tilde u^{(2)})$ contribute with comparable strength to the dynamics. Since it tracks precisely the effect of such interactions, we believe our analysis could be extendable to study other configurations.

\end{remark}

\subsection{Aspects of the proof and novelties}

For critical equations, very few constructions exist of examples of a singularity formed by the simultaneous collapse of solitons. The first construction was for the Schr\"odinger equation \cite{MR3831035} and was indirect, because thanks to a specific symmetry called pseudo-conformal, it is equivalent to construct a global in time solution concentrating solitons at distinct points. The first direct construction was made for the Keller-Segel system \cite{arXiv:2409.05363}; we here develop further this approach of \cite{arXiv:2409.05363}, showing its robustness since applicable to both parabolic and dispersive equations. The work \cite{jendrej2025concentric} constructed simultaneously collapsing solitons for the wave maps equation in the radial case, the techniques being very different from the ones here due to radial symmetry and solitons decoupling by scale. The recent preprint \cite{kadar2026smooth} addressed the three dimensional wave equation. The present work and \cite{kadar2026smooth} have numerous important differences: the scale is degenerately almost self-similar in the former and polynomial in the latter, the construction is by forward in time stability analysis for the former and by singular geometric analysis for the latter, and importantly the interactions among solitons are of different order due to different dimensions what causes different scales. This highlights the richness of the present topic whose study is only starting. We now detail some ideas, insisting on the novel ones with respect to \cite{MR3006642,arXiv:2409.05363}.

In self-similar variables \eqref{id:SS}-\eqref{eqLorentzss}-\eqref{eq:def chipm 1}, using the scaling notation \eqref{scaling-transform}-\eqref{eqscalinggenerator}, we aim at constructing a multisoliton solution (with scale $\nu>0$) in the form of an approximate solution plus a remainder,
\begin{align}
\nonumber & \left[\left( \pa_\tau + \Lambda_{0}\right)\left( \pa_{\tau} + \Lambda \right )- \Delta \right] v^{(1)} =(v^{(1)})^3, \\
\label{introduction-decomposition} & v^{(1)}=\sum_\pm \sigma_\pm^{-1} \left((W_{\nu} \chi_{\rm out} )(z_\pm)+ \alpha \phi_\nu^{(1)}(z_\pm) + \nu \tilde \phi_\nu^{(1)} (z_\pm)\pm \beta  \psi_\nu^{(1)}(z_\pm)  \right) +w^{(1)}.
\end{align}
It is in fact constructed for the vectorial evolution \eqref{eqNLWSS} involving vectorial functions $\boldsymbol{\phi}_\nu=(\phi^{(1)}_\nu,\phi^{(2)}_\nu)$, $\tilde{\boldsymbol{\phi}}_\nu= (\tilde \phi_\nu^{(1)},\tilde \phi_\nu^{(2)})$, $\boldsymbol{\psi}_\nu= (\psi_\nu^{(1)}, \psi_\nu^{(2)})$ and $\boldsymbol{w}=(w^{(1)},w^{(2)})$ but we avoid detailing the second components here for simplicity.

\smallskip

\noindent \emph{The approximate solution based on the projected spectral problem}. The first novelty is the introduction of a spectral problem, which we term as the projected spectral problem, to describe to main order the evolution of the overall remainder $\tilde{\boldsymbol{u}}=(\tilde u^{(1)},\tilde u^{(2)})$ in \eqref{mainth:decomposition-1}-\eqref{mainth:decomposition-2} and how it contributes to the concentration of the solitons. Namely, the function $\boldsymbol{\phi}_\nu$ in \eqref{introduction-decomposition} solves, in the simplified case of only one concentrating soliton and with radial symmetry, the approximate eigenfunction equation
$$
\begin{pmatrix} -\Lambda & 1 \\ \Delta+3W_\nu^2& -\Lambda_0 \end{pmatrix} \boldsymbol \phi =\lambda \boldsymbol \phi + \nu^{-1} \left( \begin{array}{c} \Lambda W_\nu \\ 0 \end{array}\right)+\boldsymbol R, \label{eqvecprojspec}
$$
where $\boldsymbol R$ is a suitably small error. This is the eigenproblem for the linearized evolution in the light cone, projected on the orthogonal of the solitons' manifold, as explained in detail in Section \ref{subsubsec:formal-derivation-psp}. It improves over the previous spectral methods \cite{MR4073868,MR3006642,MR4400117,collot2022refined} as it involves a projection that incorporates more naturally the modulation directions, eventually leading to a better approximate solution. Also, by adapting such method for a wave equation, it brings a different point of view than \cite{MR2494455,krieger2014full,MR3006642,jendrej2017construction,kadar2026smooth} and relates naturally the scaling law of a singular solution to \eqref{NLW} to the associated eigenproblem. Correctors $\tilde{\boldsymbol{\phi}}_\nu= (\tilde \phi_\nu^{(1)},\tilde \phi_\nu^{(2)})$ and $\boldsymbol{\psi}_\nu= (\psi_\nu^{(1)}, \psi_\nu^{(2)})$ are then added in \eqref{introduction-decomposition} to account for the effect of the interaction between solitons and for the modulational direction associated to Lorentz boosts respectively.

\smallskip

\noindent \emph{Low-high spherical harmonics decomposition}. The full solution in \eqref{introduction-decomposition} is then constructed by a bootstrap procedure. The remainder $\boldsymbol w$ solves to leading order the linearized evolution with two time-dependent potentials from the solitons. A key novelty is that we found it possible to decouple the effects of the two potentials\footnote{We note that it was impossible to adapt the energy with variable momentum of \cite{martel2016construction} which has a decreasing feature their context of diverging solitons, as in our context of converging solitons this becomes an increasing feature.}. On the one hand, the projection of $\boldsymbol w$ onto low spherical harmonics at the center of a first soliton hardly sees the second potential, because such projection averages out its effect to zero. On the other hand, the projection on high spherical harmonics $\geq L$ does not see the influence of the first soliton, thanks to Morawetz estimates whose repulsiveness increases with $L$.

We chose to solve the vectorial evolution of \eqref{NLW} on non-flat hypersurfaces $\Sigma_{\tilde t}$ (see Definition \ref{defadaptedfoliation}), because by making $\Sigma_{\tilde t}$ coincide near each soliton with the corresponding Lorentz transformed trivial hypersurface of parameter $l$, we can work with the associated Lorentz transformed solutions $\bm v_\pm$ and remainders $\bm w_\pm$ which involve radial solitons. This simplifies the estimates of low spherical harmonics of $\bm w_\pm$ and the control of the modulation parameters, but comes at the expense of using multiple ans\"atze and multiple estimates for $\boldsymbol w$ and $\boldsymbol w_\pm$ in each set of variables. For estimating high spherical harmonics of $\boldsymbol w$, we apply to the present case some tools from general relativity. In particular, we use stress-energy tensors to derive energy and Morawetz estimates on the hypersurfaces $\Sigma_{\tilde t}$. 

\smallskip

\noindent \emph{Extension of the $\dot H^2\times \dot H^1$ Lyapunov functional of \cite{MR3006642}}. The third main novelty is the generalization of the main functional from \cite{MR3006642} to the full non-radial case around multiple solitons. Indeed, to control low spherical harmonics, we recast it in vectorial formulation, eventually taking the form
$$
\frac 12 \left( \bm w_\pm, \begin{pmatrix} (-\Delta-3W_\nu^2)^2 & -\Lambda_0 (3W_\nu^2) \\  -\Lambda_0 (3W_\nu^2) & -\Delta-3W_\nu^2 \end{pmatrix} \bm w_\pm \right)-\calF .
$$
We extend its coercivity properties from \cite{MR3006642} to the non-radial case. In \cite{MR3006642}, crossed terms with the analogue of the $\alpha \boldsymbol{\phi}$ term in \eqref{introduction-decomposition} required the introduction of a corrector $\mathcal F$ after integration by parts in time, resulting into a signed $-|\dot \alpha|^2$ damping term provided a particular orthogonality determines $\nu$. We found a similar structure here to deal with crossed terms from the Lorentz boost direction $\beta \boldsymbol{\psi}$, yielding luckily an analogue  $-\nu^{-2}|\dot \beta|^2$ damping term.

Finally, the parameters $\nu$, $\alpha$, $a$ and $\beta$ in the bootstrap are controlled thanks to improved modulation equations, obtained by removing the leading order contribution of $\boldsymbol{w}$ by testing its evolution equation against approximate elements of the generalized kernel and integrating by parts in time. Instable directions are finally controlled by a nowadays standard application of Brouwer's theorem.

\subsection{Organization}

The notation is listed in Section \ref{sec04}. The geometric set-up is detailed in Section \ref{sec:geometric-set-up}, where we recast Equation \eqref{NLW} on hypersurfaces $\Gamma_{\tilde \tau}$.

The main pieces of the approximate solution are described in Section \ref{sec:PSP}. The projected spectral problem is solved in Subsection \ref{sec:PSP}, an analogue to the Lorentz boost direction of the soliton is constructed in Subsection \ref{subsec:PSP-lorentz}, and a linear correction for the interaction among solitons is built in Subsection \ref{subsec:PSP-interaction}. The linear estimates for the stability analysis of the remainder are gathered in Section \ref{sec5}. Energy and Morawetz estimates for the free evolution on $\Gamma_{\tilde \tau}$ are done in Subsection \ref{sec81}, yielding damping for the projection on high spherical harmonics in Subsection \ref{sec52}, and pure energy estimates in Subsection \ref{sec:energy-first-and-second-order}. The $\dot H^2\times \dot H^1$ Lyapunov functional for the projection on low spherical harmonics is given in Section \ref{sec:low energy linear}.

Next, in Section \ref{sec7} the full solution is decomposed as the sum of an approximate solution plus a remainder in the relevant self-similar variables (the original ones $(\tau,z)$, the Lorentz-transformed ones $(\tau_\pm,z_\pm)$, and $(\tilde \tau,\tilde z)$ associated to $\Gamma_{\tilde \tau}$) in Subsections \ref{sec13} and \ref{sec14}. The choice for the modulation parameters and the initial data is made in Section \ref{subsec:modulation-and-initial-data}. The low-high frequency variables and their evolution are introduced in Section \ref{sec8}. The bootstrap regime is described in Section \ref{sec:bootstrap}, in which the remainder and parameters satisfy estimates given in Subsection \ref{sec91}, from which some additional estimates follow directly in Subsection \ref{sec92}.

The evolution on $\Gamma_{\tilde \tau}$ is controlled in self-similar times of order $1$ in Section \ref{secSSprop}. This permits to define in Section \ref{sec:initialization of lorentz} the evolution in Lorentz-transformed variables $(tau_\pm,z_\pm)$, with the initial data obtained in Subsection \ref{subsec:initialization-w+} and estimates for the parameters showed in Subsection \ref{subsec:estimates-modified-variables}. The bootstrap estimates for the remainder are then improved. A Morawetz estimate at mid frequencies, useful to bound some lower order terms at the solitons' scale, is proved in Section \ref{sec:morawetz-mid-freq}. Then Section \ref{sec low nonlinear} performs estimates for low spherical harmonics, based on estimates for the source terms in Subsection \ref{sec13.1} and on introducing further corrections by integration by parts in time in Subsection \ref{subsec:mod-coercivity-and-energy-corrections}. The dynamics of the modulation parameters is then studied in Section \ref{sec:dyn-modulation-parameters}, where a sharper estimate for the variation of the scale $\nu$ of the soliton is obtained in Section \ref{secsharpmod}, outgoing properties for $\dot \nu,a,\dot a$ are given in Sections \ref{sec142}-\ref{sec outgoing dym a dot a} and the dynamics of the instable modes at the solitons' scale is given in Subsection \ref{subsec:dyn-unstable-modes}. In Section \ref{sec high nonlinear} the estimate for high-spherical harmonics are improved in the light cone in Subsection \ref{subsec:highfreq-insides-cone} and outside in Subsection \ref{sec12.2}. The main Theorem \ref{th:main} is then proved as a consequence of the bootstrap analysis in Section \ref{sec016} for solitons with same sign and in Section \ref{sec:opposite-signs} with opposite signs.

The Appendix contains coercivity estimates for linearized operators in Section \ref{sec:coercivity-operators} and the proof of Theorem \ref{thm:HR} in Section \ref{ap:HR}

\subsection{Acknowledgements}

Funded by the European Union. Views and opinions expressed are however those of the authors only and do not necessarily reflect those of the European Union or the European Research Council Executive Agency. Neither the European Union nor the granting authority can be held responsible for them. The work of C.C. and Z.L. is supported by ERC grant (FloWAS, No. 101117820, DOI 10.3030/101117820). C. Collot was supported by the CY Initiative of Excellence Grant "Investissements d'Avenir" ANR-16-IDEX0008 via Labex MME-DII, the grant "Chaire Professeur Junior" ANR-22-CPJ2-0018- 01 of the French National Research Agency, and the grant BOURGEONS ANR-23-CE40-0014-01 of the French National Research Agency.

\subsection{AI disclosure}

\begin{figure}[H]
    \centering
    \includegraphics[width=1.1\linewidth]{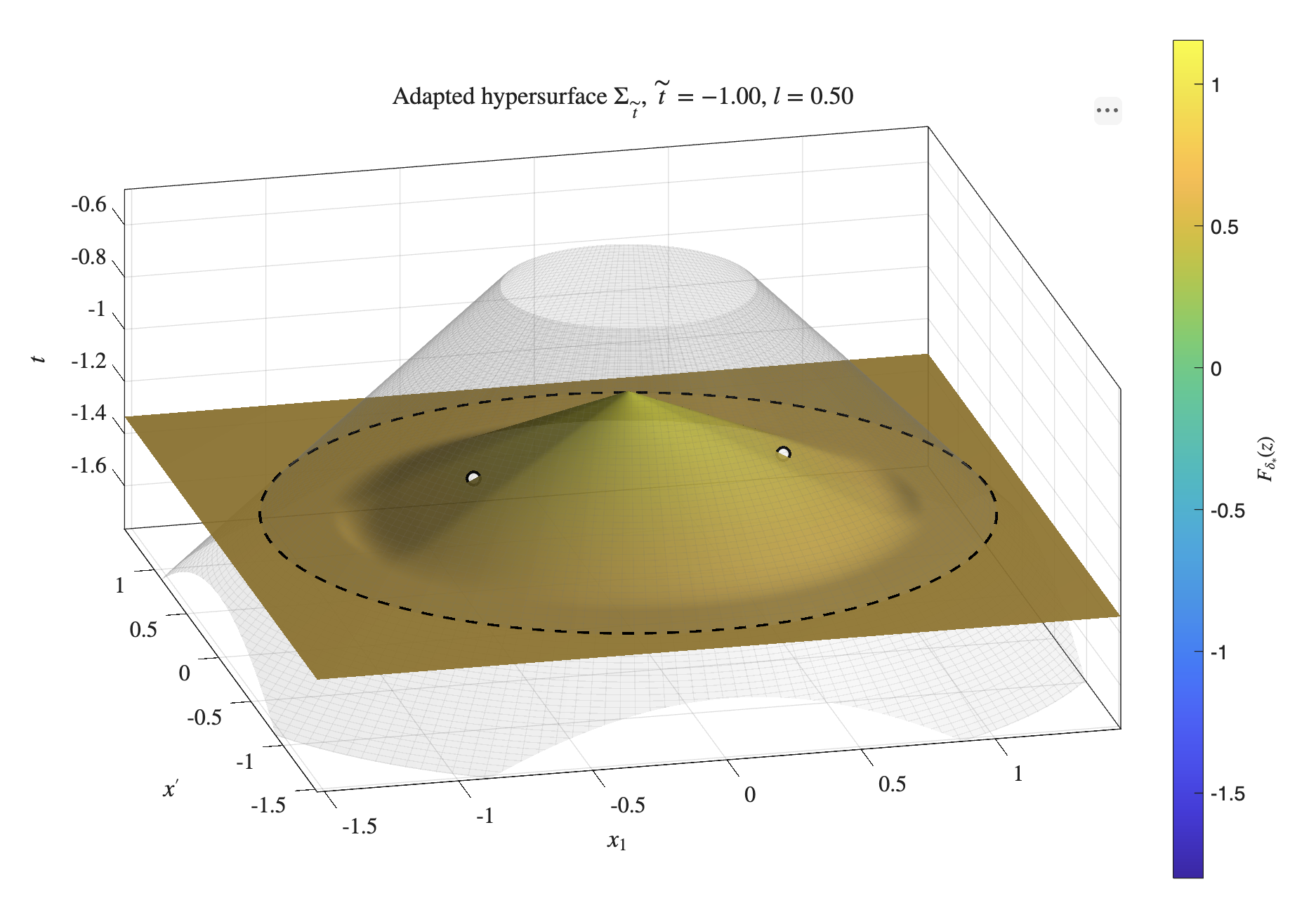}
    \caption{$\Sigma_{\tilde t}$ with $l = 0.5$, $\tilde t = -1, \delta^* = 0.001$. (Here $x'$ is suppressed into 1 dimension, the gray cone is the lightcone $\{ |z| = 1\}$, black dashed line denotes the intersection with $\Sigma_{\tilde t}$, white dots correspond to $z_\pm = 0$.)}
    \label{fig:Sigma_tildet}
\end{figure}

\begin{figure}[H]
\begin{tikzpicture}[
  x=2.75cm,y=3.55cm,font=\small,
  adapted/.style={teal!65!black,line width=.72pt},
  flat/.style={blue!65!black,line width=1.12pt},
  lightcone/.style={gray!75,densely dashed,line width=.65pt},
  widened/.style={blue!47!black,line width=.62pt},
  declare function={
    roundabs(\u)=ifthenelse(abs(\u)<.23,
      .23*(.375+.75*(\u/.23)^2-.125*(\u/.23)^4),abs(\u));
    flatten(\v)=ifthenelse(\v<.62,\v,ifthenelse(\v>.88,.75,
      .62+.26*((\v-.62)/.26-((\v-.62)/.26)^3+.5*((\v-.62)/.26)^4)));
    axialh(\u)=flatten(roundabs(\u));
  },
  centerline/.style={gray!70,densely dotted,line width=.65pt},
  level/.style={teal!65!black,right,inner sep=3pt},
  pointlabel/.style={fill=white,inner sep=2pt}
]
  \def\ellmodel{0.5}
  \def\flatRadius{1.055}
  \def\sat{0.75}
  \pgfmathsetmacro{\rootell}{sqrt(1-\ellmodel^2)}
  \pgfmathsetmacro{\Fedge}{(1-\ellmodel*\sat)/\rootell}
  \pgfmathsetmacro{\zleft}{(-\flatRadius+\ellmodel)/(1-\ellmodel*\flatRadius)}
  \pgfmathsetmacro{\zright}{(\flatRadius+\ellmodel)/(1+\ellmodel*\flatRadius)}
  \pgfmathsetmacro{\Aplusmodel}{ln(\Fedge*\rootell/(1-\ellmodel*\zright))}
  \pgfmathsetmacro{\Aminusmodel}{ln((1-\ellmodel*\zleft)/(\rootell*\Fedge))}
  \pgfmathsetmacro{\cmodel}{ln((1+\ellmodel^2)/(1-\ellmodel^2))}
  \pgfmathsetmacro{\Scenter}{\Aplusmodel+\cmodel}
  \pgfmathsetmacro{\Smax}{\Aplusmodel+\Aminusmodel}

  \fill[blue!9] (0,0) -- ({1.48*\zleft},-1.48)
      -- ({1.48*\zright},-1.48) -- cycle;
  \fill[gray!7] (0,0) -- (-1.48,-1.48) -- (1.48,-1.48) -- cycle;
  \draw[widened] ({1.48*\zleft},-1.48) -- (0,0)
      -- ({1.48*\zright},-1.48);
  \draw[widened] ({.94*\zleft},-.94) -- (-1.47,-.94)
      node[left] {$|z_+|=1+\delta''^*$};
  \draw[lightcone] (-1.48,-1.48) -- (0,0) -- (1.48,-1.48);
  \draw[centerline] (-.74,-1.48) -- (0,0) -- (.74,-1.48);
  \draw[->,gray!70] (0,-1.5) -- (0,.09) node[above] {$t$};
  \draw[->,gray!70] (0,0) -- (.55,0) node[right] {$x^1$};
  \node[gray!80,anchor=south east] at (-.26,-.23) {$|x^1|=-t$};
  \node[gray!80,below] at (-.74,-1.49) {$z_-=0$};
  \node[gray!80,below] at (.74,-1.49) {$z_+=0$};

  \foreach \s in {0,\Aplusmodel,\Scenter,\Smax}{
    \draw[adapted] plot[variable=\zz,domain=\zleft:\zright,samples=91,smooth]
      ({\zz*\rootell*exp(-\s)/(1-\ellmodel*axialh(\zz))},
       {-\rootell*exp(-\s)/(1-\ellmodel*axialh(\zz))});
  }
  \foreach \s/\lab in {0/0,\Aplusmodel/A_+,\Scenter/A_++c^*,\Smax/A_++A_-}{
    \node[level] at ({\zright*exp(-\s)/\Fedge},{-exp(-\s)/\Fedge})
      {$\tilde\tau=\lab$};
  }

  \foreach \name/\zz in {left/\zleft,right/\zright}{
    \coordinate (\name) at
      ({\zz*\rootell*exp(-\Aplusmodel)/(1-\ellmodel*\zz)},
       {-\rootell*exp(-\Aplusmodel)/(1-\ellmodel*\zz)});
  }
  \draw[flat] (left) --
    node[pos=.30,sloped,pointlabel,below=3pt,text=blue!65!black] {$\tau_+=A_+$}
    (right);

\end{tikzpicture}
\caption{Axial cross-section ($x'=0$) of the adapted foliation $\tilde \tau \in [0, A_+ + A_-]$ (green) and the
flat Lorentz slice $\tau_+=A_+$ (blue) in the extended lightcone $\{|z_+|\le 1+\delta''^*\}$.
}
  \label{fig:Sigma_tildet2}
\end{figure}
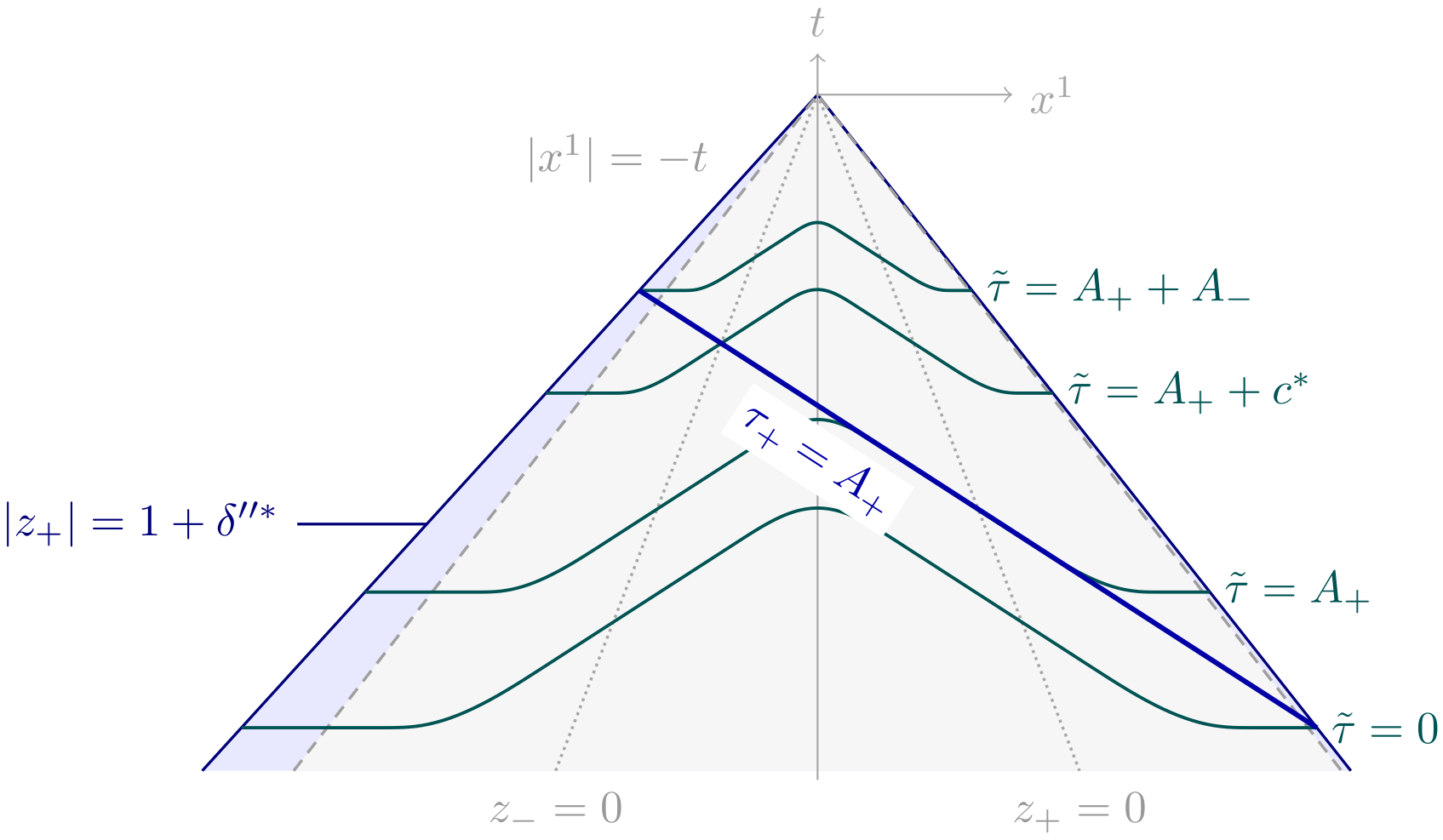

All the ideas in this article are due to the authors, and the manuscript was written entirely by them. AI (latest version of GPT at the according time) was used in learning background knowledge, implementing numerical codes and suggestions for final editing. We now detail these uses.
\begin{enumerate}
    \item In July 2025, AI helped generating the MATLAB codes to numerically check the spectral property of $\bar H$ in Lemma \ref{lem:spec bar H}. AI is also used to generate Figures \ref{fig:Sigma_tildet} and \ref{fig:Sigma_tildet2}.
    \item In August 2025, the authors found the idea of introducing tilted time slices $\Gamma_{\tilde \tau}$ and energy-Morawetz estimates for high-frequency variables, and used AI to learn the formalism of energy estimates in geometric wave equations in Subsection \ref{sec81}.
    \item In October 2026, after the first version of draft was written assuming $a = 0$, AI was used to check the consistency of changes performed by the authors when introducing $a \neq 0$. 
    \item In November and December 2026, AI gave suggestions for the final editing of draft, but these are the authors who implemented the corrections themselves. 
\end{enumerate}

\section{Notation}\label{sec04}

\begin{itemize}
\item \textit{Vectorial formulation and self-similar variables}. The first-order system formulation is
\be
 \pa_t \left( \begin{array}{c}
      u \\
      \dot u 
 \end{array} \right) = \left( \begin{array}{cc}
     0 & 1 \\
     \Delta & 0
 \end{array}\right) \left( \begin{array}{c}
      u \\
      \dot u 
 \end{array} \right) +  \left( \begin{array}{c}
      0 \\
      |u|^2 u 
 \end{array} \right) \label{eqNLW1}
\ee
Given $T>0$ the self-similar coordinates and variables in the backward lightcone with $0 < T < +\infty$ are
\be \tau := -\log(T-t),\quad z := \frac{x}{T-t},\quad  \left( \begin{array}{c}
      v^{(1)}(\tau, z) \\
      v^{(2)}(\tau, z)
 \end{array} \right) :=  \left( \begin{array}{c}
      (T-t) u(t, x) \\
      (T-t)^2 \pa_t u(t, x)
 \end{array} \right). \label{id:SS} \ee 
This maps the original flow \eqref{NLW} into 
\be
 \pa_\tau \left( \begin{array}{c}
      v^{(1)} \\
      v^{(2)}
 \end{array} \right) = \left( \begin{array}{cc}
     -\Lambda & 1 \\
     \Delta & -\Lambda_0
 \end{array}\right) \left( \begin{array}{c}
      v^{(1)} \\
      v^{(2)}
 \end{array} \right) +  \left( \begin{array}{c}
      0 \\
      (v^{(1)})^3
 \end{array} \right). \label{eqNLWSS}
\ee
where the scaling generators $\Lambda$ and $\Lambda_0$ are defined by \eqref{eqscalinggenerator}. This is equivalent to the second-order scalar equation for $v^{(1)}$:
\be 
\left[ ( \pa_\tau + \Lambda_0) (\pa_\tau + \Lambda) - \Delta \right] v^{(1)} = (v^{(1)})^3. \label{eqNLWSS2}
\ee
    \item \textit{Rescaling, shifting, and $\dot H^\a(\RR^4)$-scaling generator}: 
We denote the rescaled and shifted scalar function as 
\begin{equation} \label{scaling-transform} f_{\l, a} := \l^{-1} f\left( \frac{\cdot - a\vec e_1}{\l} \right),\quad \forall \l > 0,\,\,a \in \RR.  \end{equation}
When $a=0$ we drop the $a$-subscript and simply write $f_\l=\l^{-1}f(\cdot/\lambda)$.
We introduce the scaling generators for $\a \in \RR$, 
    \be \Lambda_\a := 2- \a + z\cdot\nabla. \label{eqscalinggenerator} \ee
    In particular, we write $\Lambda := \Lambda_1$. The corresponding matrix version is
    \be \bm{\Lambda} := \left(\begin{array}{cc}
        \Lambda &  \\
         & \Lambda_0\end{array}\right).
    \label{eqscalinggenerator2} \ee
    \item \textit{Two useful constants:} 
    \be \kappa:= \frac{l}{\sqrt{1-l^2}},\quad \kappa_a := \frac{a}{\sqrt{1-l^2}}. \ee
    For notational simplicity, we hide the parameter dependence of $a, l, \nu$ in the coordinate and constant $\kappa$.
    \item \textit{Scalar linearized operator around soliton}: Define
    \be 
     H_0 := -\Delta - 3W^2
    \ee
    Also denote its restriction to $n$-th spherical class as 
    \be
     H_{0, n} := - \pa_r^2 - \frac 3r \pa_r + \frac{n(n+2)}{r^2} - 3W^2.
    \ee
    From the soliton equation \eqref{eqsoliton}, we have 
    \be H_0(\Lambda W) = H_0(\pa_j W) = 0,\quad \forall \,1 \le j \le 4, \label{eqkerH00} \ee 
     namely 
    \be
     H_{0, 0} \Lambda W = 0,\quad H_{0, 1} \pa_r W = 0. \label{eqkernelH001}
    \ee
    From Sturm-Liouville theory and that $\Lambda W$ has one positive zero, $H$ has exactly one negative eigenvalue $-\l_H^2$ with well-localized eigenvector $\varphi_H$ in the radial sector, namely 
    \be 
      H \varphi_H = - \l_H^2  \varphi_H ,\quad \l_H > 0. \label{eqdefHnegaeigen}
    \ee
    By standard elliptic theory, $\varphi_H$ satisfies the exponential decay 
    \be 
      \exists\,\, c_H > 0,\quad |\nabla^k \varphi_H(z)| \lesssim_k e^{-c_H |z|}, \quad  \forall \,\,k \ge 0. \label{eqdefHnegaeigendecay} 
    \ee
    \item \textit{Normalization convention of $L^p$ norms and $L^2$-inner products:} Throughout this article, we use the normalized $L^p$-integral (for $p \in (1, \infty)$) and $L^2$-inner product  for $\Omega \subset \RR^4$: 
    \[ \| f \|_{L^p(\Omega)}^p := |\SS^3|^{-1}\int_\Omega |f(x)|^p dx, \quad (f, g)_{L^2(\Omega)}:= |\SS^3|^{-1} \int_\Omega fg dx.  \]
    We omit the subscript of inner product when $\Omega = \RR^4$.
    In particular, for radial functions $f = f(r)$ and $\Omega = \RR^4$, we have
    \[ (f, g) = \int_0^\infty f(r)g(r) r^3 dr. \]
    We also use the same notation for vector-valued functions as $(\bm f, \bm g) := (f^{(1)}, g^{(1)}) + (f^{(2)}, g^{(2)})$.
    \item \textit{Orthogonality directions, flux computation and truncation:} We define 
\be  \Phi_0 = \Lambda_0 \Lambda W, \quad \Phi_j = \Lambda_{-1} \pa_j W,\qquad {\rm for}\,\,1 \le j \le 4;
\label{eqdefPhiPsi0} \ee
which has explicit decay 
\be 
   |\nabla^k \Phi_0| \lesssim \la x \ra^{-4-k},\quad |\nabla^k \Phi_1| \lesssim \la x \ra^{-5-k},\quad \forall k \ge 0. \label{eqdecayPhiPsi0}
\ee 
   Besides, we record two important non-degenerate inner product computations
    \be  (\Lambda W, \Phi_0) = \lim_{r \to \infty} 
\frac 12 r^4 (\Lambda W)^2(r) = 32,\quad (\pa_1 W, \Phi_1) = \| \pa_1 W \|_{L^2}^2. \label{eqfluxcomputation} \ee
Thanks to the decay of $\Phi_0, \Phi_1$, there exists $M_0 \gg 1$, such that for all $M \ge M_0$, 
\be 
  \kappa_M := (\Lambda W, \Phi_0 \chi_M) \in [16, 64],\quad \kappa_M' := (\pa_1 W, \Phi_1 \chi_M) \in [\frac 12, 2] \| \pa_1 W \|_{L^2}^2.  \label{eq:def M0}
\ee 
    \item \textit{Spherical harmonics axis-symmetric w.r.t. $x_1$}:
    Denote $Y_n^0 (x)$ with $n \in \NN_{\ge 0}$ as the unique spherical harmonic on $\SS^3$ satisfying
    \[ -\Delta_{\SS^3} Y_n^0 = n(n+2) Y_n^0,\quad Y_n^0 \left(\frac{x}{|x|}\right) = Y_n^0 \left(\frac{x_1}{|x|}\right), \quad (Y^0_n, Y^0_m)_{L^2(\SS^3)} = \delta_{n, m}.\]  
    Moreover, it has the following representation by \textit{ultraspherical (or Gegenbauer) polynomial of degree $n$ associated with $\l = (d-2)/2 = 1$} (see \cite[Table 18.5.9-18.5.11, P. 442]{MR2723248} or \cite[Chap. IV, P. 148-149]{MR0304972} for definition, and \cite[Chap. IV, Theorem 2.14, P. 149]{MR0304972} for connection with $Y^0_n$) 
    \be Y^0_n\left(\frac{x}{|x|}\right)= \gamma_n C_n^{(1)}\left(\frac{x_1}{|x|}\right) \ee
    with coefficients $\gamma_n > 0$. In particular, 
    \be  Y^0_0 = \gamma_0, \quad Y^0_1 = 2\gamma_1 x_1/|x|. \label{eq:Y0Y1 def} \ee
    Moreover, from the recurrence relation of $C_n^{(1)}$ \cite[Table 18.9.1, P. 446]{MR2723248}, we have 
    \be 
      Y^0_1 Y^0_n \in {\rm span} \{ Y^0_{n-1}, Y^0_{n+1}\},\quad \forall \,\, n\ge 1. \label{eq: recurrenct Y0n}
    \ee 
    \item \textit{Spherical class projection}: We define projection operator as
    \be \PP_l: L^2(\RR^4) \to L^2(\RR^4),\quad f \mapsto (f(r \cdot), Y^0_l)_{\SS^{3}} Y^0_l,\quad {\rm for\,\,} l \ge 0 \label{eqdefPPl} \ee
    Then for $f \in L^2(\RR^4)$ axis-symmetric w.r.t. $\bm e_1$, $f = \sum_{l \ge 0} \PP_l f$. 
  \item \textit{Weighted $L^2(\RR^4)$ space:} Given a non-negative function $\rho: \RR^4 \to [0,\infty)$, we define 
  \[ \| f \|_{L^2_\rho(\RR^4)}^2 := |\SS^3|^{-1} \int_{\RR^4}( f(x))^2 \rho(x)dx.  \] 
  \item For $s \in \NN_{\ge 0}$ and $a \in \RR$, denote $(a)_s := \left| \begin{array}{ll}
    1 & s = 0, \\
    \prod_{k = 0}^{s - 1} (a+k) & s \ge 1.
\end{array}\right.$  
\item For $a \in \RR$, $\lfloor a \rfloor = \max \left( \ZZ \cap (-\infty, a]\right)$.
\item The rotation matrix is
\be 
J=\begin{pmatrix} 0 & 1 \\ -1 & 0 \end{pmatrix}.\label{eqdefmatJ}
\ee
\item 
\textit{Radial and angular gradient:} For $u \in C^1(\RR^4 \to \RR)$, define its radial and angular gradients as
\be
\pa_r u(x)=\frac{x}{|x|}\cdot \nabla u(x)\quad \mbox{and} \quad \slana u(x) = \nabla u(x) - \frac{x}{|x|} \pa_r u.
\label{eqdefsnala} \ee 
Note that $\slana u \perp_{\RR^4} x$ as vectors in $\RR^4 - \{0 \}$ and $|\nabla u|^2 = |\pa_r u|^2 + |\slana u|^2$. 
\item \textit{Commutator and anti-commutator:} For two operators $A$ and $B$, we denote
\[  [A, B] := AB - BA,\quad \{A, B \} = AB + BA. \]
\item \textit{Smooth cutoff:} Let $\chi \in C^\infty_{c,rad}(\RR^d)$, $\chi (x) = 1$ for $|x| \le 1$ and $\chi(x) = 0$ for $|x| \ge \frac 32$. Denote its rescaling and translation $\chi_{R,y} := \chi((\cdot -y) / R)$ for $R > 0$ and $y\in \mathbb R^d$.
\item \textit{Smooth cutoff near the lightcone:} For $l \in (0, 1)$, we will pick $\delta^* > 0$ in Lemma \ref{lemspacelikeSigmas} and define $\chi_\pm \in C^\infty_{c, rad}(\RR^d)$ such that 
\be \chi_{\rm out}(z) = \begin{cases}
    1 & |z| \le 1+\delta^*, \\
    0 & |z| \ge 1+2\delta^*;
\end{cases} \quad 
\chi_{\rm in}(z) = \begin{cases}
    1 & |z| \le 1-2\delta^*, \\
    0 & |z| \ge 1-\delta^*.
\end{cases} \label{eq:def chipm 1}
\ee
\item \textit{Smooth mollifier:} Let $\rho \in C^\infty_{c,even}([-1, 1])$ be such that $\int_{-1}^1 \rho = 1$ and $\rho \ge 0$. Denote its rescaling $\rho_R = \rho(R^{-1} \cdot)R^{-1}$ for $R > 0$. 
\item \textit{Ball in Banach space:} For $r > 0$, Banach space $\XX$ and $x \in \XX$, we denote the open ball centered at $x$ with radius $r$ as $B_r^\XX(x) := \{ y \in \XX: \| y - x \|_\XX < r \}$. For simplicity, we denote $B_r^\XX := B_r^\XX(0)$ and $B_r(x) = B_r^{\RR^d}(x)$.

\item \textit{Index convention from general relativity in Section \ref{sec81}:}
\begin{itemize}
\item We denote $x^0 = t$. Greek letters (for example $\a, \beta, \mu, \nu$) range from $\{0, 1, 2, 3, 4\}$. 
\item \textit{Minkowski metric:} We introduce the Minkowski metric
\be 
g_{\mu \nu} = \left| \begin{array}{ll} -1 & \mu = \nu = 0, \\
1  & \mu = \nu \in \{ 1, 2, 3, 4\}, \\
0 & {\rm otherwise}.
\end{array}\right. \label{eqMinkowskigmunu}
\ee
Its inverse takes the same form $g^{\mu \nu} = g_{\mu \nu}$.
\item \textit{Einstein summation convention:} When an index variable appears twice in a single term and is not otherwise defined, it implies summation of that term over all the values of the index. For example, 
\[ a_\mu b^\mu := \sum_\mu a_\mu b^\mu, \qquad T_{\a \beta} X^\beta := \sum_\beta T_{\a \beta} X^\beta.\]
\item \textit{Covariant and Contravariant vectors:} We can raise or lower an index of a tensor by contracting it with the Minkowski metric $g_{\mu \nu}$ \eqref{eqMinkowskigmunu} and its inverse $g^{\mu \nu}$, namely 
\[ v_\a = v^\beta g_{\a \beta},\quad v^\beta = v_\a g^{\a \beta}. \] 
In particular, 
\[ \pa^\mu = g^{\mu \nu} \pa_\nu = \begin{cases}
    -\pa_t & \mu = 0 \\
    \pa_i & \mu = i \in \{1, 2, 3, 4\}. 
\end{cases} \]
For instance, 
\be
  \pa^\a \Phi \pa_\a \Phi := \sum_{\a, \beta} g^{\beta \a} \pa_\beta \Phi \pa_\a \Phi, \quad \pa^\a T_{\a \beta} := \sum_{\a, \gamma} g^{\gamma \a} \pa_\gamma T_{\a \beta}.
\ee
\end{itemize}

\end{itemize}

\section{Geometric set up}
\label{sec:geometric-set-up}

\underline{Lorentz transformed original coordinates and self-similar coordinates.}

As preparation, we define the Lorentz transform for the original $(t, x)$ coordinates
\be
  \left| \begin{array}{l}
       t_\pm = \frac{t \pm lx^1}{\sqrt{1-l^2}}  \\
       x^1_\pm =  \frac{x^1 \pm lt}{\sqrt{1-l^2}} \\
       x'_\pm = x'
  \end{array}\right. \quad \Leftrightarrow \quad  \left| \begin{array}{l}
       t = \frac{t_\pm \mp lx^1_\pm}{\sqrt{1-l^2}}  \\
       x^1 =  \frac{x^1_\pm \mp lt_\pm}{\sqrt{1-l^2}} \\
       x' = x'_\pm
  \end{array}\right. \label{eqLorentz}
\ee

Recalling $(\tau, z)$ as the self-similar coordinates corresponding to $(t, x)$. Define the self-similar coordinates corresponding to $(t_\pm, x_\pm)$
\[ \tau_\pm = -\ln (-t_\pm),\quad z_\pm = \frac{x_\pm}{-t_\pm},\]
and the factors
\be 
\sigma_\pm := \frac{-t_\pm}{-t} = \frac{t \pm l x^1}{t\sqrt{1-l^2}} = \frac{1 \mp l z^1}{\sqrt{1-l^2}}. \label{eqdefalphapmLorentz}
\ee
In particular, we have the change of variable formula 
\be
  \left| \begin{array}{l}
       \tau_\pm = \tau - \ln \sigma_\pm  \\
       z^1_\pm =  \sigma_\pm^{-1} \frac{z^1 \mp l}{\sqrt{1-l^2}} \\
       z'_\pm = \sigma_\pm^{-1} z'
  \end{array}\right. \quad \Leftrightarrow \quad  \left| \begin{array}{l}
       \tau = \tau_\pm + \ln \sigma_\pm \\
       z^1 =  \sigma_\pm \frac{z_\pm^1 \pm l}{\sqrt{1-l^2}}  \\
       z' = \sigma_\pm z'_\pm,
  \end{array}\right. \label{eqLorentzss}
\ee
and can compute 
\be 
\sigma_\pm^{-1} = \frac{-t}{-t_\pm} = \frac{t_\pm \mp l x^1_\pm}{t_\pm \sqrt{1-l^2}} = \frac{1\pm l z^1_\pm}{\sqrt{1-l^2}}.  \label{eqdefalphapm-1}
\ee

We collect some useful formulas relating to the changing of change of variables: 
\begin{lemma}[Change of variables: Lorentz coordinates] \label{lem: change var Lorentz}
\mbox{}

\begin{enumerate}
\item 
\bea
  &&\sigma_\pm^{-1} = \sqrt{1-l^2} \pm \kappa (z_\pm^1 \pm l),\quad \sigma_\pm = \sqrt{1-l^2} \mp \kappa (z^1 \mp l) \label{eqderivformula11}  \\
  &&\pa_{z_\pm^1} \sigma_\pm = \mp \kappa \sigma_\pm^2,\quad \pa_{z^1} \sigma_\pm^{-1} = \pm \kappa \sigma_\pm^{-2}.
\eea
\item 
\bea
  && \pa_{z_\pm^1} = \mp \kappa \sigma_\pm \left(\pa_\tau + z' \cdot \pa_{z'} \right) + \sigma_\pm^2 \pa_{z^1}, \label{eqderivformula21} \\
  && \pa_{z^1} = \pm \kappa \sigma_\pm^{-1} \left(\pa_{\tau_\pm} + z_\pm' \cdot \pa_{z_\pm}' \right) + \sigma_\pm^{-2} \pa_{z_\pm^1}, \label{eqderivformula22} \\
  && \pa_{z_\pm'} = \sigma_\pm \pa_{z'},\quad  z_\pm' \cdot \pa_{z_\pm'} = z'\cdot \pa_{z'},\quad \pa_{\tau_\pm} = \pa_\tau \label{eqderivformula23} 
\eea 
\item Denote $\Lambda_{2-k} = k + z\cdot \pa_z$ and $\Lambda_{2-k, z_\pm} = k + z_\pm \cdot \pa_{z_\pm}$ for $k \ge 0$,
\bea 
  (\pa_\tau + \Lambda_{2-k}) \circ \sigma_\pm^{-k} &=& \frac{\sigma_\pm^{-k-1}}{\sqrt{1-l^2}} \left( \pa_{\tau_\pm} + \Lambda_{2-k,z_\pm} \pm l \pa_{z^1_\pm} \right), \label{eqderivformula31} \\
   (\pa_{\tau_\pm} + \Lambda_{2-k,z_\pm}) \circ \sigma_\pm^k &=& \frac{\sigma_\pm^{k+1}}{\sqrt{1-l^2}} \left( \pa_\tau + \Lambda_{2-k} \mp l \pa_{z^1} \right). \label{eqderivformula32}
\eea 
\item
\begin{align}
 &\left[  (\pa_\tau + \Lambda_0) (\pa_\tau + \Lambda) - \Delta \right] \circ \sigma_\pm^{-1} = \sigma_\pm^{-3}  \left[  (\pa_{\tau_\pm} + \Lambda_{0,z_\pm}) (\pa_{\tau_\pm} + \Lambda_{z_\pm}) - \Delta_{z_\pm} \right] \label{eqderivformula4} \\
  & \left[  (\pa_{\tau_\pm} + \Lambda_{0,z_\pm}) (\pa_{\tau_\pm} + \Lambda_{z_\pm}) - \Delta_{z_\pm} \right] \circ \sigma_\pm =\sigma_\pm^{3}   \left[  (\pa_\tau + \Lambda_0) (\pa_\tau + \Lambda) - \Delta \right] \label{eqderivformula41} 
\end{align}
\end{enumerate}
\end{lemma}
\begin{proof}
    All these formulas can be proven by brute force computation from the definition of these coordinates and factors. We mention that for \eqref{eqderivformula4}-\eqref{eqderivformula41}, we exploited $\pa_{t_\pm}^2 - \Delta_{x_\pm} = \pa_t^2 - \Delta_x$ and $(\pa_t^2 - \Delta) u = (-t)^{-3} \left[ (\pa_\tau + \Lambda_0) (\pa_\tau + \Lambda) - \Delta\right] v$.
\end{proof}

\mbox{}

\underline{Self-similar adapted time foliation}

\begin{definition}[Adapted time foliation] \label{defadaptedfoliation}
    For $l \in (0, 1)$ and $\tilde t < 0$, we define a family of hypersurfaces $\Sigma_{\tilde t} \subset \{ (t, x): t < 0\}$ with parameter $\delta^* = \delta^*(l) \ll 1$ determined later in Lemma \ref{lemspacelikeSigmas} as 
    \be 
\Sigma_{\tilde t} := \left\{ (t, x): \Phi(t, x, \tilde t) = 0\right\},\quad {\rm for} \,\, \tilde t < 0.   \label{eqdefSigmas}
\ee
where
\be
\Phi(t, x, \tilde t) = \tilde t - t F_{\delta^*}\left(\frac{x}{-t} \right), \quad F_{\delta^*}(z) = \frac{1- h_{\delta^*}(|z|) S_{\delta_1} \left(\frac{z^1}{|z|}, |z| \right)}{\sqrt{1-l^2
}}, \label{eqdefPhitxs}
\ee
and 
\be 
\begin{cases}
     h_{\delta^*}(r) = 
     \begin{cases}
        l (|\cdot| * \rho_{ \delta^*})(r) & 0 \le r \le \frac{2l+1}{3}, \\
        l (\rho_{\frac{1-l}{6}} * \min \{ \cdot, \frac{l+1}{2}\})(r) & r \ge \frac{2l+1}{3},
     \end{cases}\\
 S_{\delta^*}(a, r)= (1-2\sqrt{\delta^*}) + \theta_{\delta^*}(r) \left( S_{\delta^*}^*(a) - (1-2\sqrt{\delta^*}) \right), \\
 S_{\delta^*}^* (a) = \left( \rho_{\sqrt{\delta^*}} * \max \{|\cdot|, 1 - 2\sqrt{\delta^*}\} \right)(a), \quad a \in \RR.
\end{cases} \label{eqdefhSS*}
\ee
where $*$ is convolution in $\RR$, $\rho_R$ is the mollifier defined in Section \ref{sec04}, and the auxiliary functions $\theta_{\delta^*} \in C^\infty_c((0,\infty) \to [0, 1])$ is a smooth truncation on the annulus $r \in [\delta^*, (2+l)/3]$: 
\[
 \theta_{\delta^*}(r) = \begin{cases}
     0 & r \le \delta^*, \\
     1 & r \in [2\delta^*, \frac{2l+1}{3}], \\
     0 & r \ge \frac{l+2}{3}.
 \end{cases}
\]

Correspondingly, we define the self-similar tilted time-coordinate as
\be 
  \tilde \tau := -\ln (-\tilde t),
\ee 
 and this foliation in self-similar coordinate as 
 \be 
 \Gamma_{\tilde \tau} := \{(\tau, z): (t (\tau, z), x(\tau, z)) \in \Sigma_{\tilde t(\tilde \tau)} \}.
 \ee 
\end{definition}

In the following lemma, we will pick $\delta^*$ small enough to ensure the properties of this foliation. 

\begin{lemma}[Properties of the adapted foliation]\label{lemspacelikeSigmas}
For $l \in (0, 1)$, there exists
$\delta^* = \delta^*(l) \in (0, \min \{ l^2, (1-l)^2\}/4 )$ such that $\Sigma_{\tilde t}$ with $\tilde t < 0$ defined as Definition \ref{defadaptedfoliation} satisfies 
\begin{enumerate}
    \item {\rm Self-similarity}: $\tilde \tau$ and $\Gamma_{\tilde \tau}$ has the following formula:
    \be 
       \tilde \tau = \tau - \frakf(z), \quad  \Gamma_{\tilde \tau} := \left\{ (\tau, z): \tau - \frakf(z) = \tilde \tau \right\}, \quad {\rm with}\,\,\frakf(z) := \ln F_{\delta^*}(z). \label{eqdeffrakf}
    \ee 
\item {\rm Flatness outside the lightcone:} 
\be 
F_{\delta^*}(z) = \frac{2 - l(l+1)(1-2\sqrt{\delta^*})}{2\sqrt{1-l^2}}, \quad{\rm as}\,\, |z| \ge \frac{2+l}{3}. \label{eqFdelta1flatness}
\ee 
\item {\rm Matching with Lorentz transformed time slices $\{ t_\pm = \tilde t\}$}: 
\be 
 F_{\delta^*}(z) = \sigma_\pm,\quad  {\rm as}\,\, |z_\pm(z)| \le 10 \, \delta^*. \label{eqtiltedtimeLorentzzone}
\ee
\item {\rm Space-like foliation:} We have $F \in C^\infty(\RR^4)$ and
\be 
F_{\delta^*} \sim_l 1,\quad F_{\delta^*} - z \cdot \nabla F_{\delta^*} - |\nabla F_{\delta^*}| \sim_l 1, \quad \forall\,\,z \in \RR^4.  \label{eqpointwiseFest}
\ee 
Consequently, 
    \be  
|\pa_t \Phi|^2 - |\nabla_x \Phi|^2 \sim_l 1,\quad \pa_t\Phi \sim_l -1,\quad |\nabla_x \Phi| \lesssim_l 1, \quad \forall (t, x) \in (-\infty, 0) \times \RR^4.  \label{eqspacelike}
    \ee 
        \item {\rm Additional smallness of $\delta^*$:}\footnote{We remark that the first condition comes from \eqref{eqdefclow*}.}
    \be \delta^* \le \min \left\{ \ln \left(\frac{1+l^2}{1-l^2} \right), \frac{1}{12} \right \}, \label{eqextrasmallnessdelta*} \ee 
    and 
    \begin{align} 
    \begin{split}
    \bigcup_\pm \{ |z_\pm| \le 1 + 2\delta^*\} & \subset \{ |z| \le R_* \} \cap \left( \bigcap_\pm \{ |z_\pm| \le R_*\}\right), \\
    \bigcap_\pm \{ |z_\pm| \le 1 - 2\delta^* \} &\supset \bigcup_\pm \{ |z_\pm| \le 10\delta^* \},
    \end{split} \label{eq:def chipm 2}
    \end{align} 
    where\footnote{Note that $1 < R_* < (\zeta^*)^{-1} < l^{-1}$. The choice of $R_*$ avoids singularity in the change of variables $z \mapsto z_\pm$ and $z_\pm \mapsto z_\mp$ in the region $\cup_\pm \{ |z_\pm| \le 1 + 2\delta^*\}$.}
    \be R_* = R_*(l) = \min \left\{2, \frac{1+(\zeta^*)^{-1}}{2} \right\} = \min \left\{2, 1 + \frac{(1-l)^2}{4l} \right\},\quad 
    \zeta^* = \frac{2l}{1+l^2}.
    \label{eqdefzeta*0} 
    \ee 
    There also exist $\delta'^*, \delta''^* > 0$ such that 
    \be 
    \bigcap_\pm \{ |z_\pm| \le 1 + \delta^*\} \supset \{|z| \le 1 + \delta'^* \} \supset \bigcup_\pm \{ |z_\pm| \le 1 + \delta''^*\} .  \label{eq:def chipm 3}
    \ee 
    \end{enumerate}
\end{lemma}

\begin{proof}
    The properties (1), (2), (3), and (5) are straightforward computations: \eqref{eqFdelta1flatness} follows from the definition of $\tilde \tau, \Gamma_{\tilde \tau}$ and $\tilde t = t F_{\delta^*}(z)$ from \eqref{eqdefSigmas}; \eqref{eqFdelta1flatness} directly comes from the definition of $F_{\delta^*}$. Next, we can compute by definition that $F_{\delta^*} = \frac{1\mp lz_1}{\sqrt{1-l^2}} =\sigma_\pm$ when $|z| \in [2\delta^*, (2l+1)/3]$ and $|z^1| \ge (1-\sqrt{\delta^*})|z|$; plus $|z_\pm| \sim_l |z \mp l \vec e_1|$ for $|z| \le 1$, the identity \eqref{eqtiltedtimeLorentzzone} holds with $\delta^*$ sufficiently small (only depending on $l$). Lastly, since the lightcone is invariant $\{|z_+| = 1 \} = \{|z_-| = 1 \} = \{|z| = 1 \}$, the continuity of $z \mapsto z_\pm$ implies \eqref{eq:def chipm 2}-\eqref{eq:def chipm 3} with $1 \gg \delta^* \gg \delta'^* \gg \delta''^*$. 

Now we will prove property (4). Notice that 
    \be \pa_t \Phi = -F_{\delta^*} + z \cdot \nabla F_{\delta^*} ,\quad \nabla \Phi = \nabla F_{\delta^*}, \label{eq:deriv Phi compute}
    \ee 
    the inequalities of $\Phi$ \eqref{eqspacelike} follows easily from the estimates of $F_{\delta^*}$ \eqref{eqpointwiseFest}. From \eqref{eqdefhSS*}, clearly we have $0 < h_{\delta^*} \le \frac{l(l+1)}{2}$ and $S_{\delta^*} \in [1-2\sqrt{\delta^*}, 1]$ which implies $F_{\delta^*} \sim_l 1$, and that $F_{\delta^*}$ is smooth with $|\nabla F_{\delta^*}| \lesssim_l 1$. So the rest of the proof is devoted to show the lower bound 
        \be
     F_{\delta^*} -  z \cdot \nabla F_{\delta^*} - |\nabla F_{\delta^*} | \gtrsim_l 1,\quad \forall z \in \RR^4. \label{eqFdelta1spacelike}
    \ee 

     To begin with, we construct an auxiliary function $F^*_{\delta_1}$ 
    \be 
    F^*_{\delta_1}(z) = \frac{1 - (1-2\sqrt{\delta^*}) h_{\delta^*}^*(|z|) }{\sqrt{1-l^2}},\quad h^*(r) = l\left (\rho_{\frac{1-l}{6}} * \min\left \{ \cdot, \frac{l+1}{2}\right\} \right) (r).
    \ee 
    Clearly, $h^*_{\delta^*}(r) \le lr$, $\pa_r h_{\delta^*}^*(r) \in [0, l]$; and $\pa_r h_{\delta^*}^*(r) = 0$ for $r \ge \frac{2l+1}{3}$. 
    Hence $(1-r\pa_r + \pa_r) h_{\delta^*}^* \le l$ and we can compute 
    \be
    F_{\delta^*}^* -  z \cdot \nabla F_{\delta^*}^* - |\nabla F_{\delta^*}^* | = \frac{1 - (1-2\sqrt{\delta^*}) (1-r\pa_r + \pa_r) h_{\delta^*}^*}{\sqrt{1-l^2}}  \ge \frac{1-l}{\sqrt{1-l^2}},\quad \forall z \in \RR^4.\\
   \label{eqFdelta1spacelike2}
    \ee

Finally, we verify \eqref{eqFdelta1spacelike} in three different regions when $\delta^* \ll 1$ depending on $l$.

\textit{(1) For $|z| \le \delta^*$.} In this case, $F_{\delta^*} = \frac{1 - l(1-2\sqrt{\delta^*}) |\cdot| * \rho_{\delta^*}}{\sqrt{1-l^2}}$ is radial, and we have $|\pa_r(|\cdot| * \rho_{\delta^*})| \le 1$. So we can compute 
\bee
  F_{\delta^*} - z\cdot\nabla F_{\delta^*} = \frac{1 + O(\sqrt{\delta^*})}{\sqrt{1-l^2}},\quad |\nabla F_{\delta^*}| = |\pa_r F_{\delta^*}| \le \frac{l(1-2\sqrt{\delta^*})}{\sqrt{1-l^2}},
\eee
and thus \eqref{eqFdelta1spacelike} holds when $\delta^* \ll (1-l)^2$. 

\textit{(2) For $|z| \ge \frac{l+2}{3}$.} In this case, $S_{\delta^*} = 1-2\sqrt{\delta^*}$ and $h_{\delta^*} = h_{\delta^*}^*$, so $F_{\delta^*} = F^*_{\delta^*}$ and \eqref{eqFdelta1spacelike} follows directly from \eqref{eqFdelta1spacelike2}.

\textit{(3) For $|z| \in (\delta^*, \frac{l+2}{3})$.} We will show 
\be
  |F_{\delta^*} - F_{\delta^*}^*| \lesssim_l \sqrt{\delta^*},\quad  |\nabla(F_{\delta^*} - F_{\delta^*}^*)| \lesssim_l (\delta^*)^\frac 14, \quad {\rm as}\,\,|z| \in (\delta^*, \frac{l+2}{3}), \label{eqbddF-F*}
\ee
so that \eqref{eqFdelta1spacelike2} can imply \eqref{eqFdelta1spacelike} when $\delta^* \ll_l 1$. Note that $h_{\delta^*} = h_{\delta^*}^*$ in this range, so 
\bee
  F_{\delta^*}(z) - F_{\delta^*}^* (z) = -\frac{h_{\delta^*}^*}{\sqrt{1-l^2}} \left[\theta_{\delta^*}(|z|)\left( S_{\delta^*}^*(z_1/|z|) - (1-2\sqrt{\delta^*}) \right) \right]
\eee 
The bound of $|F_{\delta^*}- F_{\delta^*}^*|$ in \eqref{eqbddF-F*} comes from $S^*_{\delta^*} - (1-2\sqrt{\delta^*}) \in [0, 2\sqrt{\delta^*}]$. For the derivative estimate, we compute 
\bee
 && \nabla(|z| S_{\delta^*}^*(z_1/|z|)) = \nabla\left( \int_{-\sqrt{\delta^*}}^{\sqrt{\delta^*}} \rho_{\sqrt{\delta^*}}(t) \max \left\{ (1-2\sqrt{\delta^*})|z|, \left| z_1 - t|z| \right| \right\} dt \right) \\
 &=& \int_{-\sqrt{\delta^*}}^{\sqrt{\delta^*}} \rho_{\sqrt{\delta^*}}(t) \left[ \sum_\pm \pm \mathbbm{1}_{\{ \pm (z^1 - t|z|)\ge (1-2\sqrt{\delta^*})|z|\}} \left( \vec e_1 - t \frac{z}{|z|} \right) + \mathbbm{1}_{\{|z^1 - t|z|| \le (1-2\sqrt{\delta^*})|z|\}} (1-2\sqrt{\delta^*}) \frac{z}{|z|}  \right]
\eee 
and therefore 
\bee
&&\nabla \left(|z| \left( S^*_{\delta^*}(z_1/|z|) - (1-2\sqrt{\delta^*})\right) \right) \\
&=& \int_{-\sqrt{\delta^*}}^{\sqrt{\delta^*}} \rho_{\sqrt{\delta^*}}(t) \cdot \sum_\pm   \mathbbm{1}_{\{ \pm (z^1 - t|z|)\ge (1-2\sqrt{\delta^*})|z|\}} \left( 
\pm \vec e_1 - (1-2\sqrt{\delta^*} \pm t) \frac{z}{|z|}\right) = O((\delta^*)^\frac 14)
\eee 
since $ \pm (z^1 - t|z|)\ge (1-2\sqrt{\delta^*})|z| $ implies $\pm 1 -  z_1/|z|= O(\sqrt{\delta^*})$ and then $|z'| = |z|\sqrt{1 - (z_1^2 / |z|^2)} = O((\delta^*)^\frac 14)$. Combine this with $\left| z \otimes \nabla \theta_{\delta^*}(z) \right| \lesssim 1$, we can derive the derivative estimate in \eqref{eqbddF-F*} and thus conclude this lemma. 
\end{proof}

Lastly, we can parametrize the adapted time slice $\Sigma_{\tilde t}$ in $x$-coordinate. This provides a space-time coordinate on $\{ (t, x): t < 0, x \in \RR^4\}$ as 
\be
 \begin{cases} 
 \tilde t = t F_{\delta^*}(x/(-t)), \\
 \tilde x = x.
 \end{cases} \label{eqdeftildetx}
\ee
The following lemma verifies the inverse transform and the change of coordinates from $(t, x)$ to $(\tilde t, \tilde x)$. 

\begin{lemma}\label{lemfrakt}
    There exists a unique function $t \in C^\infty( (-\infty, 0) \times \RR^4 \mapsto (-\infty, 0))$ such that for any $(\tilde t, \tilde x) \in  (-\infty, 0) \times \RR^4 $, $\Phi(t(\tilde t, \tilde x), \tilde x, \tilde t) = 0$ with $\Phi$ from \eqref{eqdefPhitxs}. Moreover, it satisfies 
\begin{align}
&t (\tilde t, \tilde x) \sim_l \tilde t,\quad \forall\,\,(\tilde t, \tilde x) \in  (-\infty, 0) \times \RR^4 ; \label{eqfraktprop1} \\
&
\begin{pmatrix}
 \pa_{\tilde t} \\ \nabla_{\tilde x}
\end{pmatrix} = \begin{pmatrix}
  (\frakc F)^{-1}(z) &  0 \\
  \bm B(z) & I_4 
\end{pmatrix} 
\begin{pmatrix}
 \pa_t \\ \nabla_x 
\end{pmatrix}, \quad 
\begin{pmatrix}
 \pa_{t} \\ \nabla_{x}
\end{pmatrix} = \begin{pmatrix}
  (\frakc F)(z) &  0 \\
  -\nabla F(z) & I_4 
\end{pmatrix} 
\begin{pmatrix}
 \pa_{\tilde t} \\ \nabla_{\tilde x}
\end{pmatrix},
\label{eqfraktprop2} 
\end{align} 
where $z =  \frac{\tilde x}{-t}$, and the scalar function $\frakc$ and vector function $\bm B$ are 
\be 
  \frakc(z) = \frac{F(z) -  z\cdot \nabla F(z)}{F(z)}, \quad \bm B(z) = (B_1, B_2, B_3, B_4)^\top(z) = \frac{\nabla F(z)}{F(z) -  z\cdot \nabla F(z)}, \label{eqdeffrakcB}
\ee 
and $\supp \left(\nabla_{\tilde x} t(\tilde t, \cdot) \right) \subset B_{C\tilde t}$ 
for some $C > 0$ independent of $\tilde t < 0$. 
\end{lemma}
\begin{proof}
    Since $\lim_{t\nearrow 0}\Phi(t, x, \tilde t) = \tilde t < 0$ and $\pa_t \Phi \sim_l -1$ for all $t < 0$ from \eqref{eqspacelike}, there exists uniquely $t = t(\tilde t, \tilde x)$ such that $\Phi(t(\tilde t, \tilde x), \tilde x, \tilde t) = 0$. Differentiating this relation in $\tilde t, \tilde x$ yields 
    \[ \pa_{\tilde t}t = -\frac{\pa_{\tilde t} \Phi}{\pa_t \Phi} = \frac{1}{F_{\delta^*} - z\cdot \nabla F_{\delta^*}}, \quad
     \nabla_{\tilde x}t = -\frac{\pa_{\tilde x} \Phi}{\pa_t \Phi} = \frac{\nabla F_{\delta^*}}{F_{\delta^*} - z\cdot \nabla F_{\delta^*}},
    \] 
   as in \eqref{eqfraktprop2}, from which we can upgrade the smoothness to obtain $t \in C^\infty$. That $\pa_{\tilde t} x = 0, \nabla_{\tilde x} x = I_4$ is self-evident from $\tilde x= x$, concluding the first identity of \eqref{eqfraktprop2}. The second identity of \eqref{eqfraktprop2} follows from inverting the matrix, where we exploit $\bm B \frakc F = \nabla F$. For \eqref{eqfraktprop1}, it suffices to notice that $t = \tilde t / F(z)$ and $F(z) \sim_l 1$ for all $z \in \RR^4$. Lastly, the flatness of $F$ \eqref{eqFdelta1flatness} indicates $\nabla F = 0$ for $|z| \gtrsim 1$, and the compact support in $\tilde x$ follows from the equivalence \eqref{eqfraktprop1}. 
\end{proof}

\mbox{}

\underline{Adapted self-similar space-time coordinates}

Mimicking the $\frakf$ from \eqref{eqdeffrakf}, we define 
\be  \frakf_\pm (z_\pm) := \ln F_{\delta^*}(z(z_\pm)) - \ln \sigma_\pm \label{eqdeffrakfpm} \ee
and the coordinates on the adapted self-similar foliations 
\be 
\begin{cases}
    \tilde \tau_\pm = \tilde \tau(\tau_\pm, z_\pm) = \tau_\pm - \frakf_\pm(z_\pm) \\
    \tilde z_\pm = z_\pm
\end{cases}\quad \begin{cases}
    \tilde \tau = \tilde \tau(\tau, z) = \tau - \frakf(z) \\
    \tilde z = z.
\end{cases} \label{eqdeftildetauzpm}
\ee
Then we have the following formulas relating to this change of variables. 
\begin{lemma}[Change of variables: adapted coordinates] \label{lemchangevariable2} \mbox{}

{\rm (1) From $(\tau, z)$ to $(\tilde \tau, \tilde z)$ (and from $(\tau_\pm, z_\pm)$ to $(\tilde \tau_\pm, \tilde z_\pm)$).}

\bea
\pa_{\tilde \tau} &=& \pa_{\tau},\qquad \nabla_{\tilde z} = \nabla_{z} + \nabla \frakf (z) \pa_{\tau} \label{eqderivformula5} \\
\Delta_{z} &=& \Delta_{\tilde z} - \left( 2 \nabla \frakf \cdot \nabla_{\tilde z} + \Delta \frakf \right) \pa_{\tilde \tau} + |\nabla \frakf|^2 \pa_{\tilde \tau}^2,  \label{eqderivformula6}\\
     \Lambda_{2-k, z} + \pa_{\tau} &=& \Lambda_{2-k, \tilde z} + (1 -\Lambda_{2, \tilde z} \frakf) \pa_{\tilde \tau},\quad \quad \forall k\ge 0, \label{eqderivformula7}
\eea
where $1 - \Lambda_{2, \tilde z}\frakf = \frac{F - \tilde z \cdot \nabla_{\tilde z} F}{F} \sim_l 1$ for $\tilde z \in \RR^4$; 
and 
\begin{align}
\begin{split}
&\Delta_z - (\Lambda_{0, z} +\pa_\tau) ( \Lambda_z + \pa_\tau) \\
=& \left(\Delta_{\tilde z} -  \Lambda_{0, \tilde z} \Lambda_{\tilde z} \right) - \left((1 - \Lambda_{2, \tilde z} \frakf)^2 - |\nabla \frakf|^2  \right) \pa_{\tilde \tau}^2  \\
&
- \left[(1 - \Lambda_{2, \tilde z} \frakf)(\Lambda_{0, \tilde z} + \Lambda_{\tilde z}) +   2 \nabla \frakf \cdot \nabla_{\tilde z}  - \Lambda_{2, \tilde z}^2 \frakf  + \Delta \frakf \right] \pa_{\tilde \tau}.
\end{split}\label{eqderivformula9}
     \end{align}
     The same identities hold if we replace $z, \tau, \tilde z, \tilde \tau, \frakf$ by $z_\pm, \tau_\pm, \tilde z_\pm, \tilde \tau_\pm, \frakf_\pm$ within the regions $\{ |z_\pm| \le R_*\}$ where $\sigma_\pm > 0$ and $R_*$ from \eqref{eqdefzeta*0}. 
     
{\rm (2) From $(\tilde t, \tilde x)$ to $(\tilde \tau, \tilde z)$.} 
\be
  \begin{pmatrix}
    \pa_{\tilde t} \\ \nabla_{\tilde x}
  \end{pmatrix} = 
 \frac{1}{-\tilde t}  \begin{pmatrix} 1 & \frakc^{-1} \tilde z^\top \\ 0 & F \frakH
  \end{pmatrix}
  \begin{pmatrix}
    \pa_{\tilde \tau} \\ \nabla_{\tilde z}
  \end{pmatrix}, \quad 
    \begin{pmatrix}
    \pa_{\tilde \tau} \\ \nabla_{\tilde z}
  \end{pmatrix} =
(-\tilde t) \begin{pmatrix} 1 & -F^{-1} \tilde z^\top \\ 0 & F^{-1} \frakH^{-1}
  \end{pmatrix}
    \begin{pmatrix}
    \pa_{\tilde t} \\ \nabla_{\tilde x}
  \end{pmatrix} \label{eqHessianbound1}
\ee
where $\frakc$ is defined as \eqref{eqdeffrakcB}, and the $4 \times 4$ matrix function $\frakH$ and its inverse $\frakH^{-1}$ are 
\be 
  \frakH (\tilde z)=  I + \frac{\nabla F}{F - \tilde z\cdot \nabla F} \tilde z^\top, \quad
   \frakH^{-1} (\tilde z)=  I_4 -\frac{\nabla F}{F} \tilde z^\top. \label{eqdeffrakcH} \ee
\end{lemma}
\begin{proof}
    (1) Straightforward computations. In particular, we used $1 - \Lambda_{2, \tilde z} \frakf = - \frac{\pa_t\Phi}{F_{\delta^*}}$, \eqref{eqspacelike} and $F_{\delta^*} \sim_l 1$. 
    
    (2) From \eqref{eqdeftildetx}, \eqref{eqdeftildetauzpm}, \eqref{eqdeffrakf} and $z = x/(-t)$, we have 
    \be 
      \tilde \tau = -\ln (-\tilde t), \qquad
      \tilde z = \frac{\tilde x}{-t(\tilde t, \tilde x)}.
    \ee 
    This implies $\pa_{\tilde t} \tilde \tau = (-\tilde t)^{-1}, \pa_{\tilde z} \tilde \tau = 0$; and combined with \eqref{eqfraktprop2}, we can compute  
    \begin{align*}
        \frac{\pa \tilde z}{\pa \tilde x} &=  (-t)^{-1} \left( I +  (\nabla_{\tilde x} t) \tilde z^\top \right) = (-\tilde t)^{-1}  F \frakH, \\
        \frac{\pa \tilde z}{\pa \tilde t} &=  (\pa_{\tilde t}t) (-t)^{-1} \tilde z  = (-\tilde t)^{-1} \frac{F}{F - \tilde z \cdot \nabla F} \tilde z.
    \end{align*}
    That concludes the first identity in \eqref{eqHessianbound1}. The second follows from inverting the coefficient matrix. 
\end{proof}

\part{Linear analysis}
\section{Projected spectral problem and correctors}\label{sec:PSP}

\subsection{The projected spectral problem}
\subsubsection{Derivation of the projected spectral problem} \label{subsubsec:formal-derivation-psp}

We here introduce formally the main linear problem of this subsection. Assume a solution to the semilinear wave equation \eqref{NLW} blows up at $(t,x)=(T,0)$ by the slow concentration of a stationary state $\bold u(t,x) =(W_{\lambda(t)}(\cdot - x(t)),0)^\top+o_{\dot H^1\times L^2(B(x(t),|T-t|))}(1)$ with $\lambda(t)\ll |T-t|$, and $x(t) = x_1(t) \vec e_1$, $|x_1(t)| \ll |T-t|$.

\smallskip

\noindent \underline{Derivation of the linearized evolution}. To understand the blow-up dynamics, one needs to zoom near the singularity $(T,0)$. The suitable zone for zooming in is the light cone since it contains all points at which the value of the solution will matter for its behaviour near the singularity. This leads to the introduction of so-called self-similar variables
$$
\bold v(\tau,z)=((T-t)u(t,(T-t)z),(T-t)^2\partial_t u(t,(T-t)z))^\top, \quad \tau(t)=-\ln (T-t)
$$
in which the solution takes the form
$$
\bold v(\tau,z)= (W_{\nu(\tau), a(\tau)}(z),0)^\top  +\boldsymbol{\varepsilon}(\tau,z),
$$
with $\nu(\tau)=(T-t)^{-1}\lambda(t) \to 0$, $a(t) = (T-t)^{-1} x_1(t) \to 0$, and $\|\boldsymbol{\varepsilon}\|_{\dot H^1\times L^2(B(0,1))}\to 0$ as $\tau \to \infty$. The equation satisfied by $\boldsymbol{\varepsilon}$ is
\be \label{id:psp-formal-derivation-equation}
\partial_\tau \boldsymbol{\varepsilon}= \mathcal M_{\nu, a}\boldsymbol{\varepsilon} + \frac{\dot \nu - \nu}{\nu}\begin{pmatrix}
    (\Lambda W)_{\nu, a}(z) \\
    0
\end{pmatrix} + \frac{\dot a - a}{\nu} \begin{pmatrix}
    (\pa_1 W)_{\nu, a}(z) \\
    0
\end{pmatrix} + \begin{pmatrix}
    0 \\ NL
\end{pmatrix},
\ee
where $\dot \nu=\partial_\tau \nu$, $\dot a = \pa_\tau a$ and the linearized operator is\footnote{In later sections, we denote the shifted and rescaled one-bubble potential as $V^{(0)}_{\nu, a} := 3W_{\nu, a}^2$ \eqref{eqVnua0} to distinguish from the two-bubble potentials. In this section, for notational simplicity, we omit the superscript.}
$$
\mathcal M_{\nu, a} = \begin{pmatrix} -\Lambda & 1 \\ \Delta+V_{\nu, a} & -\Lambda_0 \end{pmatrix}, \qquad V_{\nu, a} = 3W_{\nu, a}^2,
$$
and the nonlinear term is $NL=(W_{\nu, a}+\varepsilon^{(1)})^3-W_{\nu, a}^3-3W_{\nu, a}^2 \varepsilon^{(1)}$. Notice that
\be 
  \calM_{\nu, a} \left(\bm f(\cdot - a\vec e_1)\right) = \left((\calM_\nu - a\pa_1)\bm f\right)(\cdot - a\vec e_1),\quad {\rm where}\quad  \calM_{\nu} := \calM_{\nu, 0}. 
  \label{eq: calM nu a shift}
\ee

\smallskip

\noindent \underline{Restriction of the linearized evolution to a subspace}. The most natural way to determine the scale parameter $\nu$ and shift parameter $a$ is to choose the one that makes $\boldsymbol \varepsilon$ orthogonal to the tangent space of the manifold of stationary states $\{(W_{\mu, b},0)^\top\}_{\mu>0}$ at $\mu=\nu, b = a$, which is $\textup{Span}((\Lambda W)_{\nu,a},0)^\top), ((\pa_1 W)_{\nu, a}, 0)^\top )$. In the present article, we choose the orthogonality condition to be $(\varepsilon^{(1)},(\Phi_0 \chi_M)_\nu)=(\varepsilon^{(1)},(\Phi_1 \chi_M)_\nu)=0$ where $\Phi_0=\Lambda_0\Lambda W, \Phi_1 = \Lambda_{-1} \pa_1 W$ and $M>0$ is a large but fixed constant. Any function can be decomposed as $\bold f=c(\bold f)((\Lambda W)_{\nu,a},0)^\top+d(\bold f)((\pa_1 W)_{\nu,a},0)^\top+\tilde{\bold f}$ where $(\tilde f^{(1)},(\Phi_0 \chi_M)_\nu)=(\tilde f^{(1)},(\Phi_1 \chi_M)_\nu)=0$, and we denote by $\mathbb P(\bold f)=\tilde{\bold f}$ the associated projection operator and by $\textup{ran}(\mathbb P)$ the set of functions such that $\mathbb P(\bold f)=\bold f$ (ignoring the regularity and topology issues on $\textup{ran}(\mathbb P)$ for simplicity).

\smallskip

\noindent \underline{The projected spectral problem}. For any time $\tau_0$, for times $\tau$ close to $\tau_0$ we freeze the parameter to be $\nu(\tau_0), a(\tau_0)$ in the definition of the projection $\mathbb P$, i.e. we assume that $\bold{\varepsilon}$ belongs to the fixed subspace $\textup{Ran}(\mathbb P[\nu(\tau_0), a(\tau_0)])$. For times $\tau$ close to $\tau_0$, applying $\mathbb P$ to the evolution equation \eqref{id:psp-formal-derivation-equation}, using $\mathbb P \boldsymbol \varepsilon =\boldsymbol \varepsilon$ and $\mathbb P ((\Lambda W)_{\nu(\tau_0),a(\tau_0)},0)^\top)=\mathbb P ((\pa_1 W)_{\nu(\tau_0),a(\tau_0)},0)^\top)=0$ gives
\be \label{id:psp-formal-derivation-equation-2}
\partial_\tau \boldsymbol{\varepsilon}= \mathbb P\mathcal M_{\nu,a}\boldsymbol{\varepsilon}+\mbox{subleading terms}, \qquad \boldsymbol \varepsilon \in \textup{ran}(\mathbb P).
\ee
Therefore, the key linearized operator is $\mathbb P\mathcal M_{\nu,a}$ acting on functions in $\textup{ran}(\mathbb P)$. To sum up, we first derived the wave equation in similarity coordinates linearized around a concentrated stationary state, and then we restricted the evolution to the orthogonal complement of the tangent space of the manifold of stationary states. It is natural to perform a spectral analysis for \eqref{id:psp-formal-derivation-equation-2}, and the associated spectral problem is $ \mathbb P\mathcal M_{\nu,a}\boldsymbol{\phi}= \lambda \boldsymbol{\phi}$ for $\boldsymbol{\phi} \in \textup{ran}(\mathbb P)$, which is equivalent to $\mathcal M_{\nu,a}\boldsymbol{\phi}= \lambda \boldsymbol{\phi}+c((\Lambda W)_{\nu,a},0)^\top + d((\pa_1 W)_{\nu,a},0)^\top$. The case $c\neq 0$ interests us in order to construct a perturbation that forces the stationary state to concentrate, and by considering $\nu^{-1}c^{-1}\boldsymbol \phi$ instead of $\boldsymbol{\phi}$ we can always assume $c=\nu^{-1}$. When $d = 0$, the projected spectral problem is thus
\be
  \left( \calM_{\nu,a} - \l I_2 \right) \boldsymbol \phi = \nu^{-1} \left( \begin{array}{c} (\Lambda W)_{\nu,a} \\ 0 \end{array}\right), \qquad \mbox{for}\quad \boldsymbol{\phi}\in \textup{ran}(\mathbb P). \label{eqvecprojspec-ideal}
\ee
The case $d\neq 0$ will be considered in Subsection \ref{subsec:PSP-lorentz}, where we constructed another approximate eigenfunction $\bm \psi$ to handle the Lorentz boost direction.

\subsubsection{Solution of the projected spectral problem}

In this section, we investigate the projected spectral problem \eqref{eqvecprojspec-ideal} plus the spatial translation parameter $a$. Since we are interested in its solutions for constructing approximate blow-up solutions for Equation \eqref{NLW}, it is sufficient to solve \eqref{eqvecprojspec-ideal} approximately. We thus fix two parameters $0<\nu, a\ll 1$ small enough and look for a solution $(\boldsymbol \phi, \l, \boldsymbol R)$ where $\boldsymbol \phi=(\phi^{(1)},\phi^{(2)})^\top$ to the following linear problem,
\be
  \left( \calM_{\nu, a} - \l I_2 \right) \boldsymbol \phi = \nu^{-1} \left( \begin{array}{c} (\Lambda W)_{\nu, a} \\ 0 \end{array}\right)+\boldsymbol R, \label{eqvecprojspec}
\ee
with $(\phi^{(1)}, (\Phi_j \chi_M)_{\nu, a}) = 0$ for $j=0,...,4$. Note that we added more directions of orthogonality in comparison to the formal derivation of Section \ref{subsubsec:formal-derivation-psp} in order to include the translation and Lorentz invariances of the set of traveling waves. We refer to \eqref{eqvecprojspec} as the approximate projected eigenfunction equation. Our aim is to make the remainder $\boldsymbol R=(R^{(1)},R^{(2)})^\top$ small enough.

We recall that $\delta^*$ is a fixed constant defined by \eqref{eqtiltedtimeLorentzzone}.

\begin{proposition} \label{pr:PSP}

For $M \ge M_0$ from \eqref{eq:def M0}, and $0<\nu< \min\{10^{-2}, (4M)^{-1}\delta^*\}$, $|a| \le \nu $, define the following approximate eigenvalue and eigenfunction:
\be \label{id:psp-phi}
\lambda=\frac{1}{2\ln \nu} \quad \mbox{and} \quad \boldsymbol{\phi}(\cdot + a\vec e_1)= \begin{pmatrix} \left( \nu (\phi_0)_\nu + a(\psi_0)_\nu\right)\chi_{\delta^*/2} \\  (\l + \Lambda + a\pa_1) \left[ \left( \nu (\phi_0)_\nu + a(\psi_0)_\nu\right)\chi_{\delta^*/2} \right] + \nu^{-1} (\Lambda W)_\nu \end{pmatrix}
\ee
where $\phi_0$, $\psi_0$ are given explicitly by \eqref{id:explicit-phi0} and \eqref{id:explicit-psi0}. Then $\boldsymbol \phi$ is a solution to \eqref{eqvecprojspec} with remainder term $\boldsymbol{R}=(R^{(1)},R^{(2)})^\top$ given by $R^{(1)}\equiv 0$ and
\begin{align} \label{id:identity-error-psp}
R^{(2)}(\cdot+a\vec e_1) & = -(\Lambda_0+a \pa_1 + \l)(\Lambda +a\pa_1 + \l) \left(\phi^{(1)}(\cdot + a \vec e_1) \right) \\
&-\nu^{-1}(\Lambda_0+a\pa_1+\lambda)\Lambda W_\nu (1-\chi_{\delta^*/2})\nonumber \\
\nonumber & +\left(\Delta \chi_{\delta^*/2} +2\nabla \chi_{\delta^*/2}\cdot \nabla \right)\left(\nu (\phi_0)_\nu + a(\psi_0)_\nu \right).
\end{align}
Moreover $\phi^{(1)}$ satisfies the orthogonalities
\begin{align}
 (\phi^{(1)}, (\Phi_{j} \chi_M)_{\nu, a} ) = 0, \qquad j=0,...,4,\label{eqeigenorthocond} 
 \end{align}
and we have the following bounds for $k\geq 1$ and $R>0$ and all $y,z\in \mathbb R^4$,
\begin{align}
\label{bd:psp-0} & | \phi_0(y)|\lesssim \langle y \rangle^{-2}\langle \ln \langle y \rangle \rangle+\frac{|\ln (\nu +\nu |y| )|+1}{|\ln \nu|} ,\\
\label{bd:psp-1} & |\nabla^k \phi_0(y)|\lesssim_k \langle y \rangle^{-k}\left(\langle y \rangle^{-2}\langle \ln \langle y \rangle \rangle+\frac{1}{|\ln \nu|}\right),\\
\label{bd:psp-0-translation} & |\nabla^k \psi_0(y)|\lesssim_k \langle y \rangle^{-1-k} ,\\
\label{bd:psp-2}  & | R^{(2)}(z)|\lesssim \left\langle \frac{z}{\nu} \right\rangle^{-2}\left\langle \ln \left\langle \frac{z}{\nu}\right\rangle \right\rangle+\frac{|\ln (\nu+|z|)|+1}{|\ln \nu|} ,\\
\label{bd:psp-3}  & |\nabla^k R^{(2)}(z)|\lesssim_k \nu^{-k} \left\langle \frac{z}{\nu} \right\rangle^{-k}\left(\left\langle \frac{z}{\nu} \right\rangle^{-2}\left\langle \ln \left\langle \frac{z}{\nu}\right\rangle \right\rangle+\frac{1}{|\ln \nu|}\right),\\
\label{bd:psp-4}  & \| \boldsymbol R\|_{\HH_\nu^2 \times H^1(B_R(0))}\lesssim_R \frac{1}{|\ln \nu|} .
\end{align}

\end{proposition}

\begin{proof}

\noindent \textbf{Step 1}. \emph{Ansatz and proof of \eqref{id:identity-error-psp}.} Applying \eqref{eq: calM nu a shift}, we can denote
\be  \bm{\bar \phi} := \bm \phi(\cdot + a\vec e_1), \qquad \bm{\bar R} = \bm R(\cdot + a\vec e_1) \ee 
to rewrite \eqref{eqvecprojspec} as 
\be 
 (\calM_\nu - a \pa_1 - \l) \bm{\bar \phi} = \begin{pmatrix}
     \nu^{-1} (\Lambda W)_\nu \\ 0
 \end{pmatrix} + \bm{\bar R}. \label{eqvecprojspecbar0}
\ee
We choose $R^{(1)}=0$ to satisfy the first identity \eqref{id:identity-error-psp}, and then the first equation in the system \eqref{eqvecprojspecbar0} gives
\be  \bar \phi^{(2)} = (\l + \Lambda + a\pa_1) \bar \phi^{(1)} + \nu^{-1} \Lambda W_\nu, \label{eqdefpsiphinu}\ee
and in turn the vector equation \eqref{eqvecprojspecbar0} reduces to a scalar equation for $\phi^{(1)}$,
\be
\left( - \Delta - V_\nu + (\Lambda_0 + a\pa_1 + \l)(\Lambda + a\pa_1 + \l) \right)\bar \phi^{(1)} = - \nu^{-1} \left(\Lambda_0 + a\pa_1 + \l \right)(\Lambda W)_\nu -\bar R^{(2)}. \label{eqscalarprojspec}
\ee
We choose $\phi^{(1)}(z)=\left( \nu (\phi_0)_\nu + a(\psi_0)_\nu\right)\chi_{\delta^*/2}$ with $\phi_0, \psi_0$ solving
\begin{align} \label{id:equation-phi0}
(-\Delta -V)\phi_0 &= - \left(\Lambda_0 + \l \right)\Lambda W \\
 \label{id:equation-psi0}
(-\Delta -V)\psi_0 &= -\partial_1 \Lambda W.
\end{align}
This yields the decomposition \eqref{id:psp-phi} and the identity of $R^{(2)}$ \eqref{id:identity-error-psp} from \eqref{eqscalarprojspec}.

\medskip

\noindent \textbf{Step 2}. \emph{Explicit leading order profile and proof of \eqref{eqeigenorthocond}}. We will solve \eqref{id:equation-phi0}-\eqref{id:equation-psi0} explicitly, by choosing
\begin{align} \label{id:explicit-phi0}
\phi_0(y) &=S_{1}(y)+\lambda U_{1}(y)+c_0\Lambda W(y) \\
\psi_0(y) &= \frac 14 |y|^2 \pa_1 W(y) + c_1 \pa_1 W(y) \label{id:explicit-psi0}
\end{align}
with $S_{1}=H_0^{-1}(-\Lambda_0\Lambda W)$ and $U_{1}=H_0^{-1}(-\Lambda W)$. Noticing that $H_0 (|y|^2 \pa_1 W) = [H_0, |y|^2] \pa_1 W = -4\Lambda_0 \pa_1 W = -4\pa_1 \Lambda W$, these constructions solve the equations \eqref{id:equation-phi0}-\eqref{id:equation-psi0}. We pick $c_0, c_1$ as 
\[ c_0=-\frac{(S_{1}+\lambda U_{1},\Phi_0\chi_M)}{(\Lambda W,\Phi_0 \chi_M)},\quad c_1 = -\frac{(|y|^2 \pa_1 W, \Phi_1 \chi_M)}{4(\pa_1 W, \Phi_1 \chi_M)}, \] where the non-degeneracy of denominator follows from \eqref{eq:def M0}, so that $(\phi_0, \Phi_0\chi_M) = (\psi_0, \Phi_1 \chi_M) = 0$. 
These orthogonalities imply \eqref{eqeigenorthocond} in view of the localization $\supp (\chi_M)_\nu \subset B_{\delta^*/2}$ from the upper bound of $\nu$, and the orthogonality between different spherical harmonics.  

By Lemma \ref{lem:radial-resolvent}, we have the explicit formulas and asymptotic behaviour as $r\to \infty$,
\begin{align}
\label{id:psp-def-U1}  U_1 &=  \Lambda W \int_0^r \Gamma_0 \cdot (-\Lambda W) s^3 ds - \Gamma_0 \int_0^r \Lambda W \cdot (-\Lambda W) s^3 ds \\ 
\nonumber  &= \Lambda W \left( -\frac 14 r^2 + O(\ln r) \right) - \Gamma_0 \left[ -64\left( \frac 12 \ln(r^2 + 8) + \frac{4(15r^4 + 144r^2 + 448 ) }{3(r^2 + 8)^3} \right)\bigg|_{0}^r \right] \\
 \nonumber &= -4\ln r + C_{U_1} + O(r^{-2} (\ln r)^2),
  \end{align}
 with $C_{U_1} = -\frac{1}{16} \cdot 64\left( -\frac 32\ln 2 - \frac 76 \right) + 2 = 6\ln 2 + \frac{20}3$, and similarly,
  \bee
  S_1 &=&  \Lambda W \cdot O(\ln r) - \Gamma_0 \cdot \left( -(\Lambda W, \Lambda_0 \Lambda W) + O(r^{-2}) \right)\\
  &=&  -2 + O(r^{-2} \ln y),\quad r \to \infty.
\eee
where we used $|\Lambda_0 \Lambda W | \lesssim \la y \ra^{-4}$ and the flux computation 
\be  (\Lambda W, \Lambda_0 \Lambda W) = \lim_{r \to \infty} 
\frac 12 r^4 (\Lambda W)^2(r) = 32. \label{eqfluxcomputation} \ee
From the Duhamel formula structure, we also have 
\bee
  U_1' &=&  (\Lambda W)' \int_0^r \Gamma_0 \cdot (-\Lambda W) s^3 ds - \Gamma_0' \int_0^r \Lambda W \cdot (-\Lambda W) s^3 ds = -4 r^{-1} + O(r^{-2} \ln r) \\
  S_1' &=&  (\Lambda W)' \cdot O(\ln r) - \Gamma_0' \cdot O(1) = O(r^{-3} \ln r).
\eee
Moreover, since all functions are regular, we claim their derivatives behave regularly 
\be
 |\pa_r^k U_1| \lesssim \la r \ra^{-k}, \quad 
 |\pa_r^k S_1| \lesssim \la r \ra^{-2-k}\langle \ln \langle r \rangle \rangle,\quad \forall k \ge 1. \label{equpperU1S1}
\ee

\medskip

\noindent \textbf{Step 3}. \emph{Proof of the bounds \eqref{bd:psp-0}-\eqref{bd:psp-4}.} Note that these bounds are trivially satisfied for $|y|<3$ (corresponding to $|z|<3\nu$), so we focus on $|y|>2$, i.e. $|z|>2\nu$. By injecting the asymptotic expansions of Step 2 and the value $\lambda=(2\ln \nu)^{-1}$ in \eqref{id:explicit-phi0}, we get
\begin{align*}
\phi_0(y) & = -2 + O(|y|^{-2} \ln y)+\lambda (-4\ln |y| + C_{U_1} + O(|y|^{-2} \ln |y|))+c\cdot O(|y|^{-2}) \\
& = -\frac{2\ln (\nu |y|)}{\ln \nu}+O(|y|^{-2}\ln |y|+|\ln \nu|^{-1})
\end{align*}
which finishes the proof of \eqref{bd:psp-0}. Next, the bound \eqref{bd:psp-1} for higher order derivatives is a direct consequence of \eqref{equpperU1S1}, and \eqref{bd:psp-0-translation} clearly follows from the explicit definition \eqref{id:explicit-psi0}. 

The function $(\Lambda_0+a\pa_1+\l)(\Lambda+a\pa_1+\l)(\nu(\phi_0)_{\nu}\chi_{\delta^*/2})(z)$ also satisfies \eqref{bd:psp-0}-\eqref{bd:psp-1} with $y = z/\nu$ thanks to $|a| \le \nu$. Thanks to the cancellation $\Lambda_y \psi_0 = O(\la y \ra^{-3})$, we have the better bound than \eqref{bd:psp-0-translation} for $(\Lambda_0+a\pa_1+\l)(\Lambda+a\pa_1+\l)(\chi_{\nu^{-1}\delta^*/2}\psi_0)$ as 
\[  |\nabla_y^k\left((\Lambda_0+a\pa_1+\l)(\Lambda+a\pa_1+\l)(a(\psi_0)_{\nu}\chi_{\delta^*/2})(z)\right)| \lesssim \la y \ra^{-k}(\la y \ra^{-1} |\ln \nu|^{-1} + \la y \ra^{-2}). \]
Since $|\Lambda W(y)|\lesssim \langle y \rangle^{-2}$ and $|\Lambda _0\Lambda W(y)|\lesssim \langle y \rangle^{-4}$, we have
\begin{align*}
&|\nabla^k[\nu^{-1}(\Lambda_0+a\pa_1 +\lambda)\Lambda W_\nu (1-\chi_{\delta^*/2})]|\\
 \lesssim& (\nu^2 |z|^{-4-k}+|a| |z|^{-3-k} +|\ln \nu|^{-1}|z|^{-2-k})\mathbbm 1(|z|\geq \delta^*/2)\\
 \lesssim& |\ln \nu|^{-1}|z|^{-2-k} \mathbbm 1(|z|\geq \delta^*/2)
\end{align*}
Since $\nabla^k(\nu(\phi_0)_\nu + a(\psi_0)_\nu)=O(|\ln \nu|^{-1} + |a|) = O(|\ln \nu|^{-1})$ for $\delta^*/2<|z|<\delta^*$ by \eqref{bd:psp-0}-\eqref{bd:psp-0-translation}, we have
$$
\left|\nabla^k \left[\left(\Delta \chi_{\delta^*/2} +2\nabla \chi_{\delta^*/2}\cdot \nabla \right)\left(\nu (\phi_0)_\nu + a(\psi_0)_\nu \right)\right]\right|\lesssim |\ln \nu|^{-1}\mathbbm 1(\delta^*/2<|z|<2 \delta^*).
$$
Combining these three estimates, we see that $R^{(2)}(\cdot + a\vec e_1)$ given by \eqref{id:identity-error-psp} satisfies \eqref{bd:psp-2}-\eqref{bd:psp-3}, which implies those for $R^{(2)}$ since $\nu + |z| \sim \nu + |z - a\vec e_1|$ and $\la z \nu^{-1} \ra \sim \la (z - a\vec e_1) \nu^{-1} \ra$ from $|a| \le \nu$. 

Combining the Poincar\'e type bound $\| R^{(2)}\|_{H^1(B_R(0))}\lesssim \| \nabla (R^{(2)}\chi_{2R})\|_{L^2}$ with the estimate $|\nabla (R^{(2)}\chi_{2R})|\lesssim \nu^{-1} \left\langle z/\nu \right\rangle^{-1}(\left\langle z/\nu \right\rangle^{-2}\left\langle \ln \left\langle z/\nu \right\rangle \right\rangle^{-1}+|\ln \nu|^{-1})\chi_{4R}$, we get
$$
\| R^{(2)}\|_{H^1(B_R(0))}\ \lesssim \int_{|z|\lesssim 1}\nu^{-2} \left\langle \frac{z}{\nu} \right\rangle^{-2}\left(\left\langle \frac{z}{\nu} \right\rangle^{-4}\left\langle \ln \left\langle \frac{z}{\nu}\right\rangle \right\rangle^{2}+\frac{1}{|\ln \nu|^2}\right)dz\lesssim \frac{1}{|\ln \nu|^2},
$$
which proves \eqref{bd:psp-4}.

\end{proof}

In the course of the proof of the precedent propositions, we used the following result. Its proof is straightforward and we omit it.

\begin{lemma}[Resolvent of $H_0$ on spherical harmonics of degree $0$ and $1$] \label{lem:radial-resolvent}
Define
\bea  T_0 &=& \Lambda W = \frac{1 - r^2/8}{\left(1 + r^2/8\right)^{2}} = \left| \begin{array}{ll}
    1 + O(r^2) &  r \to 0 \\
    -8r^{-2}(1 + O(r^{-2} )) & r \to \infty
\end{array}\right. \label{eqformulaLambdaW},
\\  T_1 &=& \pa_r W = -\frac{r/4}{\left(1 + r^2/8\right)^{2}}
= \left| \begin{array}{ll}
    -\frac 14r ( 1 + O(r^2)) &  r \to 0 \\
    -16r^{-3}(1 + O(r^{-2} )) & r \to \infty
\end{array}\right. \label{eqformulaparW},
\eea
and 
\bea
\Gamma_0 &=& T_0 \int_{1}^r \frac{ds}{s^3 T_0^2} = \left| \begin{array}{ll}
    -\frac 12 r^{-2} + O(|\ln r|) &  r\to 0 \\
    -\frac{1}{16} + O(r^{-2}\ln r) &  r\to \infty
\end{array}\right.  \label{eqasympTnGamman0}\\
\Gamma_1 &=& T_1 \int_1^r \frac{ds}{s^3 T_1^2} = \left| \begin{array}{ll}
     r^{-3} (1  + O(r^2)) &  r\to 0 \\
    -\frac{1}{64}r(1 + O(r^{-2})) &  r\to \infty
\end{array}\right.  \label{eqasympTnGamman1}
\eea
Above, note that we slightly abuse notation, in that the integral defining $\Gamma_0$ is singular at $\sqrt{8}$, but the corresponding explicit formula for $r<\sqrt{8}$,
$$
\Gamma_0(y)=(8+y^2)^{-2}\left[6(8-y^2)\ln y+68-32y^{-2}+\frac{y^2}{2}-\frac{y^4}{16}\right]-\frac{583}{896}\Lambda W(y)
$$
extends past $\sqrt{8}$.

Then they satisfy $H_{0,n} T_n = H_{0, n} \Gamma_n = 0$ and 
the inversion of $H_{0, n}$ for $n = 0, 1$ can be defined as 
\be
  H_{0, n}^{-1} g = T_n \int_0^r \Gamma_n g s^{3} ds - \Gamma_n \int_0^r T_n g s^3 ds,\quad {\rm for\,\,} n = 0, 1.\label{eqdefH0ninv01}
\ee

\end{lemma}

\subsection{The approximate Lorentz boost variation direction}\label{subsec:PSP-lorentz}

We now study the following problem for $\boldsymbol \psi=(\psi^{(1)},\psi^{(2)})^\top$,
\be
 \calM_{\nu, a}  \boldsymbol \psi = \nu^{-2} \left( \begin{array}{c} (\partial_1 W)_{\nu, a} \\ 0 \end{array}\right)+\boldsymbol R'. \label{id:psp-translation}
\ee
Note that the above problem \eqref{id:psp-translation} is not a projected spectral problem as \eqref{eqvecprojspec}. Indeed, to leading order we will have $\boldsymbol{\psi}=\nu^{-2}(0,(\partial_1 W)_{\nu, a})$, and $(0,(\partial_1 W)_{\nu, a})$ is the direction corresponding to variations of the Lorentz boost parameter along the family of traveling waves $(W_{\nu, a}(\frac{z_1}{\sqrt{1-l^2}},z'),-l\nu^{-1}\pa_1 W_{\nu, a}(\frac{z_1}{\sqrt{1-l^2}},z'))$ at $l=0$. Hence the direction $\boldsymbol{\psi}$ belongs to leading order to the tangent space of the manifold of traveling waves, and could in principle be removed by modulating the Lorentz parameter $l$. We however decided it was simpler for the current article to avoid using a time dependent parameter $l$, and to introduce the above solution to \eqref{id:psp-translation} that should be thought of as a correction to the Lorentz related direction $(0,(\partial_1 W)_{\nu, a})$.

\begin{proposition} \label{pr:PSP2}

For $M \ge M_0$ from \eqref{eq:def M0}, and $0<\nu< \min\{10^{-2}, (4M)^{-1}\delta^*\}$, $|a| \le \nu$, define the approximate eigenfunction:
\be \label{id:psp-psi}
 \boldsymbol{\psi}(\cdot + a\vec e_1) = \begin{pmatrix} \left((\psi_0)_\nu + a \nu^{-1} (\omega_0)_\nu \right)\chi_{\delta^*/2} \\  (\Lambda +a\pa_1)\left[\left((\psi_0)_\nu + a \nu^{-1} (\omega_0)_\nu \right)\chi_{\delta^*/2} \right] + \nu^{-2} (\partial_1 W)_\nu \end{pmatrix}
\ee
where $\psi_0$, $\omega_0$ are given explicitly by \eqref{id:explicit-psi0} and \eqref{id:explicit-omega0}. Then $\boldsymbol \phi$ is a solution to \eqref{id:psp-translation} with remainder term $\boldsymbol{R}'=(R^{'(1)},R^{'(2)})^\top$ given by $R^{'(1)}\equiv 0 $ and
\begin{align}
\nonumber R^{'(2)}(\cdot + a\vec e_1) & = -(\Lambda_0+a \pa_1)(\Lambda +a\pa_1) \left(\psi^{(1)}(\cdot + a \vec e_1) \right) -\nu^{-2}(\Lambda_0+a\pa_1)(\pa_1 W)_\nu (1-\chi_{\delta^*/2}) \\
& +\left(\Delta \chi_{\delta^*/2} +2\nabla \chi_{\delta^*/2}\cdot \nabla \right)\left((\psi_0)_\nu + a\nu^{-1}(\omega_0)_\nu \right).
 \label{id:identity-error-psp-translation} 
\end{align}
Moreover $\boldsymbol \psi$ satisfies the orthogonalities
\begin{align}
 (\psi^{(1)}, (\Phi_j \chi_M)_{\nu,a} ) = 0, \qquad j=0,...,4, \label{eqeigenorthocond-translation}
 \end{align}
and we have the following bounds for $k\geq 0$ and $R>0$,
\begin{align}
\label{bd:psp-0-translation-omega} & |\nabla^k \omega_0(y)|\lesssim_k \langle y \rangle^{-2-k} ,\\
\label{bd:psp-3-translation}  & |\nabla^k R^{'(2)}(z)|\lesssim_k \nu^{-1-k} \left\langle \frac{z}{\nu} \right\rangle^{-1-k} + 1, \\
\label{bd:psp-4-translation}  & \| \boldsymbol R'\|_{\HH_\nu^2\times H^1(B(0,R))}\lesssim_R |\ln \nu|^\frac 12.
\end{align}

\end{proposition}

\begin{proof}

The proof being very similar to that of Proposition \ref{pr:PSP} and simpler, we shall give less details. After applying \eqref{eq: calM nu a shift} to rewrite \eqref{id:psp-translation} with shifted variable $\bm \psi(\cdot + a\vec e_1)$ and residual $\bm R'(\cdot + a\vec e_1)$, we can pick $\psi^{(2)}(\cdot + a\vec e_1) =  \Lambda \psi^{(1)}(\cdot + a\vec e_1) + \nu^{-2} (\pa_1W)_\nu$ to ensure $R^{'(1)}=0$, which reduces the equation \eqref{id:psp-translation} into 
\be
\left(- \Delta - V_\nu + (\Lambda_0+a\pa_1) (\Lambda+a\pa_1)\right)\psi^{(1)}(\cdot + a\vec e_1) = - \nu^{-2} (\Lambda_0+a\pa_1) (\partial_1 W)_\nu   -R^{'(2)}(\cdot + a\vec e_1). \label{eqscalarprojspec-translation}
\ee
Then we can choose $\psi^{(1)}(\cdot + a\vec e_1)$ as in \eqref{id:psp-psi} with $\psi_0$ from \eqref{id:explicit-psi0} solving \eqref{id:equation-psi0} and $\omega_0$ solving 
\be 
  \label{id:equation-omega0} (-\Delta - V)\omega_0 = - \pa_1^2 W
\ee 
to ensure the identity of $R'^{(2)}$ \eqref{id:identity-error-psp-translation} using \eqref{eqscalarprojspec-translation}. 
Noticing that $H_0(y_1 \pa_1 W) = [H_0, y_1] \pa_1 W =  -2\pa_1^2 W$, we can define $\omega_0$ explicitly as 
\be 
 \label{id:explicit-omega0}
 \omega_0 = \frac 12 y_1 \pa_1 W + c_2 \Lambda W,\quad c_2 = -\frac 12 \frac{(y_1 \pa_1 W, \Phi_0 \chi_M)}{(\Lambda W, \Phi_0 \chi_M)}, 
\ee 
so that it solves \eqref{id:equation-omega0} and enjoys the orthogonality $(\omega_0, \Phi_0\chi_M)_\nu$. The orthogonality of $\psi^{(1)}$ \eqref{eqeigenorthocond-translation} and estimate \eqref{bd:psp-0-translation-omega} for $\omega_0$ are immediate corollaries. 

Finally, we can similarly bound $R'^{(2)}$ as \eqref{bd:psp-3-translation} using $|a| \le \nu$, \eqref{bd:psp-0-translation}, \eqref{bd:psp-0-translation-omega}, and the fact that $\nabla \chi_{\delta^*/2}$ is supported inside $\{\delta^*/2<|z|<\delta^*\}$ where $\nu^{-2}\nabla^k (\pa_1 W)_\nu(z)=O_k(1)$. The last bound \eqref{bd:psp-4-translation} then follows as a direct consequence of \eqref{bd:psp-3-translation}.

\end{proof}

\subsection{The correction for the interaction term}

\subsubsection{Formal derivation of the leading order interaction term}\label{subsec:PSP-interaction}

Recall the definition of the self-similar variables after Lorentz transformation $(\tau_\pm,z_\pm)$ given by \eqref{eqLorentzss}, and of the corresponding renormalized solution $v_\pm$ given by \eqref{eqvpmtov}. We recall that they solve the equation
\be \label{id:interaction-correction-evolution-pmvariables}
\partial_{\tau_\pm} \bold{v_{\pm}}=\begin{pmatrix} -\Lambda_{z_\pm} & 1 \\ \Delta_{z_\pm} & -\Lambda_{0,z_\pm} \end{pmatrix}\bold v_\pm +\begin{pmatrix} 0 \\ (v_\pm)^3\end{pmatrix}
\ee
where $\bold v_\pm=(v_\pm, (\partial_{\tau_\pm}+\Lambda_{z_\pm}) v_\pm)^\top$.

A solution $v$ that is the Lorentz transform with Lorentz boost parameter $\pm l$ of a solution blowing up by the concentration of a radial stationary state is in the corresponding $(\tau_\pm,z_\pm)$ variables $v_\pm = W_{\nu, \pm a}+l.o.t.$ with $\nu \to 0$ and $|a| \ll \nu$ as $\tau_+\to \infty$ and where $l.o.t$ designates lower order terms. Using $v=\sigma_\pm^{-1} v_\pm$, we get that $v(z)=\sigma_\pm^{-1} W_{\nu, \pm a}(z_\pm)+l.o.t.$ in flat self-similar variables. The two-bubbles solution we will construct will look like a superposition of these two solutions, ie. $v(z)=\sigma_+^{-1} W_{\nu, a}(z_+)+\sigma_-^{-1} W_{\nu, -a}(z_-)+l.o.t.$.

In $(\tau_+,z_+)$ variables, this corresponds to $v_+= W_{\nu, a}+\sigma_+\sigma_-^{-1} W_{\nu, -a}(z_-(z_+))+l.o.t.$. At $z_+=0$, we have $z=l\vec e_1$ and $z_-=\frac{2l}{1+l^2} \vec e_1$, and the Taylor expansion of the other bubble is
\be 
  (\sigma_+ \sigma_{-}^{-1}W_{\nu, -a}(z_-(z_+))=\nu \left[ \frac{2(1-l^4)}{l^2} + c_{*2} (z_+^1 - a) + O(|z_+|^2 + \nu^2 + |a|) \right] , \label{id:taylor-expansion-interaction2}
\ee 
for $|z_+|\ll 1$, where 
\be c_{*2} = \pa_{z_+^1} \left(8 \sigma_+ \sigma_-^{-1} |z_-|^{-2}\right) \bigg|_{z_+ = 0}, \label{eq:def c*2}
\ee 
and where we used that $ \sigma_+ (z_+ =0)=\sqrt{1-l^2}$, $\sigma_-(z_+=0)=(1+l^2)/\sqrt{1-l^2}$ and $W_{\nu, -a} (z_-)=8\nu |z_-|^{-2}+O(\nu(\nu^2 + |a|))$. Hence the nonlinear term in \eqref{id:interaction-correction-evolution-pmvariables} can be expanded near $z_+=a \vec e_1$ as 
\be 
(0,(W_{\nu, a}(z_+)+\sigma_+\sigma_-^{-1}W_{\nu,-a} (z_-))^3)^\top=(0,(W_{\nu, a}(z_+))^3)^\top+\bold I_{+;0}+\tilde{\bold I}_+ \label{id:decomp-interaction}
\ee 
where the leading order interaction term is
\be \label{id:def-I0}
\bold I_{+;0}=\begin{pmatrix} 0 \\ \frac{6(1-l^4)}{l^2}  (W^2)_{\nu, a}(z_+)+3c_{2*}(z_+^1 - a)(W^2)_{\nu, a}(z_+) \end{pmatrix}.
\ee
and the remainder $\tilde{\bold I}_+=(0,\tilde{ I}_+^{(2)})^\top$ satisfies 
\be \label{id:def-tildeI}
|\nabla_{z_+}^k \tilde{ I}_+^{(2)}(z_+)|\lesssim_k (\nu^2 + |a|)\nu^{-1-k} \left\langle \frac{z_+}{\nu} \right\rangle^{-2-k},\quad {\rm for}\,\,k \ge 0, \quad |z_+| \le 10\delta^*. 
\ee

For the other component, by axis symmetry w.r.t. $\vec e_1$, we similarly have 
$$
(0,(W_{\nu, a}(z_-)+\sigma_-\sigma_+^{-1}W_{\nu,a} (z_+))^3)^\top=(0,(W_{\nu, -a}(z_-))^3)^\top+\bold I_{-;0}+\tilde{\bold I}_-
$$
with $I_{-; 0}^{(1)} = \tilde I_-^{(1)} = 0$, and similar identity of $I_{-; 0}, \tilde I_-$ as 
\begin{align}
 I_{-; 0}^{(2)} &= \frac{6(1-l^4)}{l^2}  (W^2)_{\nu, -a}(z_-)-3c_{2*}(z_-^1 + a)(W^2)_{\nu, -a}(z_-), \\
|\nabla_{z_-}^k \tilde I_-^{(2)}| &\lesssim_k (\nu^2 + |a|)\nu^{-1-k} \left\langle \frac{z_-}{\nu} \right\rangle^{-2-k},\quad {\rm for}\,\,k \ge 0, \quad |z_-| \le 10\delta^*.
\end{align}

\subsubsection{Correction for the interaction term}

To take into account the effect of the leading order interaction term \eqref{id:def-I0} in the dynamics, we will project it along the direction $\bm \phi$ and $\bm \psi$ given in Propositions \ref{pr:PSP} and \ref{pr:PSP2} and we will show that the remainder can be absorbed by a suitable correction term. That is to say, want to find two constants $c_I=c_I(\nu,l)$ and $c_{I}'=c_I'(l)$ and two corrector functions $\tbphi_{\pm; \nu, \pm a}$ such that
\be \label{id:interaction-corrector-equation}
\mathcal M_{\nu, \pm a} \tbphi_{\pm; \nu, \pm a} = -\nu^{-1}\begin{pmatrix} 0 \\ \frac{6(1-l^4)}{l^2}  (W^2)_{\nu, \pm a} \pm 3c_{2*}(z_{1} \mp a)(W^2)_{\nu, \pm a} \end{pmatrix}-c_I \boldsymbol \phi_{\pm, \nu, \pm a} \mp c_I'\nu^2 {\boldsymbol \psi}_{\pm; \nu, \pm a}+\tilde{\bold R}_\pm
\ee
where $\tilde{\bold R}$ is a small remainder term. Note that the $\nu^{-1}$ constant above is just a suitable renormalization constant.

\begin{lemma} \label{lem:correction-interaction}

For $M \ge M_0$ from \eqref{eq:def M0}, and $0<\nu< \min\{10^{-2}, (4M)^{-1}\delta^*\}$, $|a| \le \nu$, define the following interaction constants
\be \label{id:interaction-correction:formula-cI-cI'}
c_I= \frac{1-l^4}{2l^2} \frac{1}{|\ln \nu|} \quad \mbox{and} \quad c_I' = 12 c_{*2} = O(1)
\ee
with $c_{*2}$ from \eqref{eq:def c*2}
and corrector function $\tbphi_{\pm;\nu,\pm a}=(\tilde \phi_{\pm;\nu,\pm a}^{(1)},\tilde \phi_{\pm;\nu,\pm a}^{(2)})^\top$ given by
\begin{align}
    \begin{cases}
        \tilde \phi_{\pm;\nu,\pm a}^{(1)}(z) = \left( (\tilde \phi_0(\frac{\cdot}{\nu})\chi_{\delta^*/2}\right)(z\mp a\vec e_1) \\
        \tilde \phi_{\pm;\nu,\pm a}^{(2)}(z) =\Lambda \tilde \phi^{(1)}(z)- c_I \phi^{(1)}(z) \mp c_I' \nu^2 \psi^{(1)}(z)
    \end{cases} \label{id:interaction-correction:formula-cI-tildephi}
\end{align}
where $\tilde \phi_0$ is given explicitly by \eqref{id:interaction-correction:tilde-phi-0}, and $\phi^{(1)}, \psi^{(1)}$ are from \eqref{id:psp-phi} and \eqref{id:psp-psi}. Then $\tilde{\boldsymbol \phi}$ is a solution to \eqref{id:interaction-corrector-equation} with error term $\tilde{\boldsymbol{R}}_\pm=(\tilde R_\pm^{(1)},\tilde R^{(2)})^\top$ given by $\tilde R_\pm^{(1)} \equiv 0 $ and
\begin{align}
 \tilde R_\pm^{(2)}(z \pm a \vec e_1) & =-(\Lambda_0\pm a\pa_1)(\Lambda \pm a\pa_1) (\tilde \phi_0(\frac z \nu)\chi_{\delta^*/2}) \label{id:interaction-corrector}\\
 &+ (\Lambda+\Lambda_0 \pm 2a\pa_1)[c_I\phi^{(1)}(z \pm a \vec e_1)\pm c_I'\nu^2 \psi^{(1)}(z \pm a \vec e_1)]+\lambda c_I\phi^{(1)}(z \pm a \vec e_1)\nonumber\\
  & +\Delta \chi_{\delta^*/2}\tilde \phi_0(\frac z \nu)+2\nabla \chi_{\delta^*/2}\cdot \nabla  \tilde \phi_0(\frac z \nu) \nonumber\\
\nonumber  & + \nu^{-1}\left( \frac{6(1-l^4)}{l^2} (W^2)_\nu+c_I \Lambda W_\nu \right)(1-\chi_{\delta^*/2})
\end{align}
Moreover $\tbphi_{\pm;\nu,\pm a} $ satisfies the orthogonalities
 \begin{align}
 (\tilde \phi_{\pm;\nu,\pm a}^{(1)}, (\Phi_j \chi_M)_{\nu,\pm a} ) = 0, \qquad j=0,...,4, \label{id:interaction-corrector-ortho} 
 \end{align}
 and we have the following bounds for $k\geq 1$, $R>0$ and all $y,z\in \mathbb R^4$,
\begin{align}
\label{bd:interaction-corrector-0} & | \tilde \phi_0(y)|
\lesssim \langle y \rangle^{-2}\langle \ln \langle y \rangle \rangle+\frac{|\ln (\nu +\nu |y| )|+1}{|\ln \nu|},\\
\label{bd:interaction-corrector-1} & |\nabla^k\tilde \phi_0(y)|
\lesssim_k \langle y \rangle^{-k}\left(\langle y \rangle^{-2}\langle \ln \langle y \rangle \rangle+\frac{1}{|\ln \nu|}\right), \\
\label{bd:interaction-corrector-2}  &  |\tilde R_\pm^{(2)}(z)|\lesssim \left\langle \frac{z}{\nu} \right\rangle^{-2}\left\langle \ln \left\langle \frac{z}{\nu}\right\rangle \right\rangle+\frac{|\ln (\nu+|z|)|+1}{|\ln \nu|},\\
\label{bd:interaction-corrector-3}  & |\nabla^k \tilde R_\pm^{(2)}(z)|\lesssim_k \nu^{-k} \left\langle \frac{z}{\nu} \right\rangle^{-k}\left(\left\langle \frac{z}{\nu} \right\rangle^{-2}\left\langle \ln \left\langle \frac{z}{\nu}\right\rangle \right\rangle+\frac{1}{|\ln \nu|}\right), \\
\label{bd:interaction-corrector-4}  & \| \tilde{\boldsymbol R}_\pm\|_{\HH_\nu^2\times H^1(B(0,R))}\lesssim_R \frac{1}{|\ln \nu|}.
\end{align}

\end{lemma}

\begin{proof} Notice the symmetry 
\be \tbphi_{+; \nu, a}(z^1, z') = \tbphi_{-;\nu, -a}(-z^1, z')\ee
Hence we will only prove the result for $\tbphi_{+; \nu, a}$ below, and we will drop the subscripts for notational simplicity.

\noindent \textbf{Step 1}. \emph{Ansatz and proof of \eqref{id:interaction-corrector} and \eqref{id:interaction-corrector-ortho}}. Recall $\bm{\bar \phi} := \bm \phi(\cdot + a\vec e_1)$ and $\bm{\bar \psi} := \bm \psi(\cdot + a\vec e_1)$ from \eqref{id:psp-phi} and \eqref{id:psp-psi} respectively. 
To satisfy that $\tilde R^{(1)}=0$ we then choose $\tilde \phi^{(2)} =\Lambda \tilde \phi^{(1)}- c_I \phi^{(1)} - c_I'\nu^2  \psi^{(1)}$ as in \eqref{id:interaction-correction:formula-cI-tildephi}. Under the spatial translation \eqref{eq: calM nu a shift}, the second equation in \eqref{id:interaction-corrector-equation} becomes
\begin{align*}
&((\Delta +V_\nu)-(\Lambda_0+a\pa_1)(\Lambda+a\pa_1))\tilde \phi^{(1)}(\cdot + a\vec e_1) \\
=&- \frac{1}{\nu}\left( \frac{6(1-l^4)}{l^2} (W^2)_\nu+c_I \Lambda W_\nu+3c_{2*}z_{1}(W^2)_{\nu}+c_{I}'\nu (\pa_1 W)_\nu \right)\\
& \qquad -(\Lambda+\Lambda_0 + 2a\pa_1)(c_I \bar \phi^{(1)} +c_I'\nu^2 \bar \psi^{(1)})-\lambda c_I\bar \phi^{(1)}+ \tilde R^{(2)}(\cdot + a\vec e_1).
\end{align*}
Noticing the algebraic relation 
\[ y_1 W^2 = y_1(1+|y|^2/8)^{-2} = -4\pa_1 W, \]
the choice of $c_I'$ \eqref{id:interaction-correction:formula-cI-cI'} ensures the cancellation $3c_{2*}z_{1}(W^2)_{\nu}+c_{I}'\nu (\pa_1 W)_\nu=0$. 
To satisfy the identity \eqref{id:interaction-corrector}, we let $\tilde{\phi}^{(1)} (z+a\vec e_1)=   \tilde \phi_0(z/\nu) \chi_{\delta^*/2}$ where $\tilde \phi_0$ solves
\be \label{id:corrector-interaction-elliptic}
(-\Delta-V) \tilde \phi_0 =   \frac{6(1-l^4)}{l^2} W^2+c_I \Lambda W 
\ee
We solve \eqref{id:corrector-interaction-elliptic} explicitly using Lemma \ref{lem:radial-resolvent}, and decompose
\be \label{id:interaction-correction:tilde-phi-0}
\tilde \phi_0= \tilde S_1-c_I U_1+c\Lambda W 
\ee
where $U_1$ was defined in \eqref{id:psp-def-U1}, $\tilde S_1=H_0^{-1}( 6(1-l^4)l^{-2} W^2)$ 
The constant $c$ 
is adjusted to ensure the orthogonality condition \eqref{id:interaction-corrector-ortho},
i.e. $c=-(\tilde S_{1}-c_I U_{1},\Phi_0\chi_M)(\Lambda W,\Phi_0 \chi_M)^{-1}$ 
The other orthogonalities in \eqref{id:interaction-corrector-ortho}
are satisfied because the functions are located on different spherical harmonics. We have the explicit formulas and asymptotic behaviour as $r\to \infty$: for $U_1$ we recall \eqref{id:psp-def-U1}, and for $\tilde S_1$
we compute 
  \bee
 \tilde S_1 &=&  \Lambda W \int_0^r \Gamma_0 \cdot ( 6(1-l^4)l^{-2} W^2) s^3 ds - \Gamma_0 \int_0^r \Lambda W \cdot ( 6(1-l^4)l^{-2} W^2) s^3 ds \\
 &=&  \Lambda W \cdot O(\ln r) - (-\frac{1}{16}+O(r^{-2}\ln r)) \left(  6(1-l^4)l^{-2} (\Lambda W,W^2) + O(r^{-2})\right)\\
  &=&  -\frac{2(1-l^4)}{l^2} + O(r^{-2} \ln y),\quad r \to \infty.
\eee
where we used $W,| \Lambda W | \lesssim \la r \ra^{-2}$ and the explicit computation
\[  (\Lambda W, W^2) = -\frac 13 \int_0^\infty W^3 r^3 dr = -\frac{16}{3}. \]
Thereafter, we compute explicitly
\bee
  \tilde S_1' =  (\Lambda W)' \cdot O(\ln r) - \Gamma_0' \cdot O(1) = O(r^{-3} \ln r)
\eee
Moreover, as in the proof of Proposition \ref{pr:PSP}, we claim that higher order derivatives behave regularly 
\begin{align}
& |\nabla_y^k \tilde S_1| \lesssim \la y \ra^{-2-k}\langle \ln \langle |y| \rangle \rangle,\quad \forall k \ge 1, \label{bd:interaction-correction:tilde-S1}
\end{align}

\medskip

\noindent \textbf{Step 2}. \emph{Proof of the bounds \eqref{bd:interaction-corrector-0}-\eqref{bd:interaction-corrector-4}.} With $|a| \le \nu|\ln \nu|^{-1}$, the pointwise bounds are trivially satisfied for $|y|<3$ (i.e. $|z|<3\nu$), so we focus on $|y|>2$ (i.e. $|z|>2\nu$). By injecting the asymptotic expansions of Step 2 and \eqref{id:interaction-correction:formula-cI-tildephi} in \eqref{id:explicit-phi0}, we get
\begin{align*}
\tilde \phi_0(y) & =-  \frac{2(1-l^4)}{l^2} + O(|y|^{-2} \ln |y|)-  \frac{(1-l^4)}{2l^2|\ln \nu|}(-4\ln |y| + C_{U_1} + O(|y|^{-2} \ln y))+c\cdot O(|y|^{-2}) \\
& =  \frac{2(1-l^4)}{l^2}\frac{\ln (\nu |y|)}{|\ln \nu|}+O(|y|^{-2}\ln |y|+|\ln \nu|^{-1}),
\end{align*}
which proves \eqref{bd:interaction-corrector-0}. For higher order derivatives, the bound \eqref{bd:interaction-corrector-1} follows from \eqref{equpperU1S1} and \eqref{bd:interaction-correction:tilde-S1}.

Recall the explicit expression \eqref{id:interaction-corrector} for $\tilde R^{(2)}$. The first function $(\Lambda_0+a\nu^{-1}\pa_1)(\Lambda+a\nu^{-1}\pa_1)  ( \tilde \phi_0\chi_{\nu^{-1}\delta^*/2})$ satisfies the pointwise bounds \eqref{bd:interaction-corrector-0}-\eqref{bd:interaction-corrector-1}, because so does $\tilde \phi_0$; which implies the first line of \eqref{id:interaction-corrector} satisfies the desired estimate \eqref{bd:interaction-corrector-2} and \eqref{bd:interaction-corrector-3} upon changing variables $z=\nu y$. Similarly for the boundary term in the third line of \eqref{id:interaction-corrector}; and 
for the second line of \eqref{id:interaction-corrector} by using the definition of $\phi^{(1)}$ \eqref{id:psp-phi}, $\psi^{(1)}$ \eqref{id:psp-psi} with the estimates \eqref{bd:psp-0}, \eqref{bd:psp-1}, \eqref{bd:psp-0-translation}, and \eqref{bd:psp-0-translation-omega}.
Using $|\nabla^k W|+|\nabla^k \Lambda W|\lesssim \langle y \rangle^{-2-k}$, the last line in \eqref{id:interaction-corrector} satisfies
\begin{align*}
\left|\nabla^k\left(  \nu^{-1}\left( \frac{6(1-l^4)}{l^2} (W^2)_\nu+c_I \Lambda W_\nu \right)(1-\chi_{\delta^*/2})\right)\right|\lesssim ( \nu^2 |z|^{-2}+|\log \nu|^{-1})|z|^{-2-k}\mathbbm 1(|z|\geq \delta^*/2)
\end{align*}
Combining, we obtain \eqref{bd:interaction-corrector-2} and \eqref{bd:interaction-corrector-3}.

Finally, to prove \eqref{bd:interaction-corrector-4}, we use Poincar\'e and \eqref{bd:interaction-corrector-2},
\begin{align*}
\| \tilde R^{(2)}\|_{H^1(B_R(0))}^2 \lesssim&  \| \nabla (\tilde R^{(2)}\chi_{2R})\|_{L^2}^2 \\
 \lesssim &\int_{|z|\le 2R}\nu^{-2} \left\langle \frac{z}{\nu} \right\rangle^{-2}\left(\left\langle \frac{z}{\nu} \right\rangle^{-4}\left\langle \ln \left\langle \frac{z}{\nu}\right\rangle \right\rangle^{2}+\frac{1}{|\ln \nu|^2}\right)dz\lesssim \frac{1}{|\ln \nu|^2}.
\end{align*}

\end{proof}

\section{Linear energy and Morawetz estimate on tilted time slice}
\label{sec5}

\subsection{Energy and Morawetz estimate of free evolution on $\Gamma_{\tilde \tau}$}\label{sec81}

As a preparation, we consider in this subsection the free linear wave equation
\be \Box u := (-\pa_t^2 + \Delta)u = -f, \quad (t, x) \in (-\infty, 0) \times \RR^4, \label{eqfreewave} \ee
evolving on the adapted self-similar foliation $\Sigma_{\tilde t}$ as \eqref{eqdefSigmas}. Equivalently, with the self-similar coordinates and variable
\be 
  \tau = -\ln(-t),\quad z = \frac{x}{-t}, \quad v(\tau, z) = (-t) u (t, x),\quad g(\tau, z) = (-t)^3 f(t, x), \label{eqtxtauzlaw}
\ee 
we can rewrite the equation in self-similar coordinates as 
\be 
  \left[(\pa_\tau + \Lambda_0)(\pa_\tau + \Lambda) - \Delta \right] v = g, \quad (\tau, z) \in \RR \times \RR^4.\label{eqfreewaveSS}
\ee 
evolving on the foliation $\Gamma_{\tilde \tau}$ as in Definition \ref{defadaptedfoliation}. 

Recall the index convention and Minkowski metric from Section \ref{sec04}. 
We also recall $F_{\delta^*}$ and $\Phi$ from \eqref{eqdefPhitxs} and the scalar function $\frakc$, the vector function $\bm B$ from \eqref{eqdeffrakcB}. 
Then from \eqref{eqpointwiseFest} in Lemma \ref{lemspacelikeSigmas}, we have 
\be 
\frakc \sim_l 1,\quad  1 - |\bm B| = \frac{F_{\delta^*} - z\cdot\nabla F_{\delta^*} - |\nabla F_{\delta^*}|}{F_{\delta^*} - z\cdot\nabla F_{\delta^*}} \sim_l 1,\quad \forall z \in \RR^4. \label{eqequivalencebmB}
\ee

\subsubsection{Geometric quantities on $\Sigma_{\tilde t}$}

In preparation to apply the stress-energy tensor and integrate over the adapted foliation $\Sigma_{\tilde t}$, we compute the following geometric quantities regarding $\Sigma_{\tilde t}$.

(1) \textit{Future-pointed normal covector $n_\a$}: Recall $\Phi$ from \eqref{eqdefPhitxs} and the derivative computations \eqref{eq:deriv Phi compute}. Let $N^\a$ be future-pointed normal vector to $\Sigma_s$, and $n_\a = -g_{\a \beta} N^\beta$ being its conormal vector so that $n_\a N^\a = 1$, then
\be n_\a = \frac{-\pa_\a \Phi}{\sqrt{- \pa^\nu \Phi \pa_\nu \Phi }} = \begin{cases}
      \frac{1}{\sqrt{1 -  |\bm B|^2}} &  \a = 0, \\
      \frac{-B_i}{\sqrt{1 -  |\bm B|^2}} & \a = i \in \{ 1, 2, 3, 4\}.
    \end{cases} \label{eqnormalcovec} \ee

(2) \textit{Induced metric on $\Sigma_{\tilde t}$ and surface measure $d\sigma_{\tilde t}$}:
    We parametrize $\Sigma_{\tilde t}$ using $\tilde x$-coordinate as 
    \be X: \RR^4 \to \Sigma_{\tilde t},\quad \tilde x \mapsto (t, x) = \left( t(\tilde t, \tilde x), \tilde x\right) \label{eqparametrizeSigmas} \ee 
    with $t$ from Lemma \ref{lemfrakt}. 
    Using \eqref{eqfraktprop2}, we compute induced  as
    \be   (X^*g)_{ij}= g_{\mu \nu} \pa_{\tilde x_i} X^\mu \pa_{\tilde x_j} X^\nu = \delta_{ij} - B_i B_j. \label{eqinducedmetric} \ee 
    Hence the induced volume form is 
    \be
    d\sigma_{\tilde t} = \sqrt{\det (X^*g)} d\tilde x = \sqrt{1-|\bm B|^2}d\tilde x \label{eqsurfmeas}
    \ee
    Thus $d\sigma_{\tilde t} \sim d\tilde x$ from \eqref{eqequivalencebmB}.

 (3) \textit{Moving velocity $\mathtt{v}^\a$ and normal velocity $q$}: The velocity is determined by the transport equation\footnote{The solution is not unique by possible tangential shifting, while the normal velocity $q$ will be unique.}
    \[  \pa_{\tilde t} \Phi + \mathtt{v}^\a \pa_\a \Phi = 0.\]
   With the non-degeneracy \eqref{eqspacelike} and noticing that $\pa_{\tilde t} \Phi = 1$, we can pick 
    \be \mathtt{v}^\a = \pa_{\tilde t} \Phi \cdot \frac{\pa^\a \Phi}{-\pa^\mu \Phi \pa_\mu \Phi} = \frac{\pa^\a \Phi}{-\pa^\mu \Phi \pa_\mu \Phi} \ee
    and therefore with \eqref{eqnormalcovec}, we compute the normal velocity as
    \be 
   q = \mathtt{v}^\a n_\a = \frac{1}{\sqrt{-\pa^\mu \Phi \pa_\mu \Phi}} = \frac{1}{\frakc F \sqrt{1-|\bm B|^2}} \sim_l 1. \label{eqdefnormalvel}
    \ee

\mbox{}

\subsubsection{Stress-energy tensor}

Now we recall the energy method for geometric wave equations based on stress-energy tensor (or called energy-momentum tensor). See for example \cite[Section 9.1]{aretakis2012lecture}. We will only consider flat Minkowski spacetime with metric \eqref{eqMinkowskigmunu}.

\mbox{}

\underline{Stress-energy tensor} 

The energy-momentum tensor associated to scalar function $u$ is defined as
\be 
  T_{\mu \nu}[u] = \pa_\mu u \pa_\nu u - \frac 12 g_{\mu \nu} \pa_\a u \pa^\a u. \label{eqdefTmunu}
\ee
Then we have 
\be 
  \pa^\a T_{\a \beta} = (\Box u)\cdot \pa_\beta u.
\ee

\mbox{}

\underline{Energy currents}

Given a vector field $X = X^\nu \pa_\nu$, we define the current $J_\mu$ by contracting $T$ with $X$ as 
\be 
 J_\mu [X, u] = T_{\mu \nu} X^\nu. \label{eqdefJmu}
\ee
Then we have 
\be
 \pa_\a J^\a = (\Box u) \cdot X^\beta \pa_\beta u + \frac 12 T_{\mu \nu} \pi^{\mu \nu},
\ee
where the deformation tensor $\pi$ is 
\[ \pi^{\mu \nu} [X] = \pa^\mu X^\nu + \pa^\nu X^\mu. \]

For later usage, we also define a corrected current as \cite[Section 9.4, (9.19)]{aretakis2012lecture} with a scalar function $G$ as
\be 
\bar J_\a [G, X, u] = J_\a[X, u] + 2G u\cdot  \pa_\a u - (\pa_\a G) u^2  \label{eqcorrectcurrent0}
\ee
which has current 
\be
  \pa_\a \bar J^\a = (\Box u)\cdot (X^\a \pa_\a u + 2Gu) + \frac 12 T_{\mu \nu} \pi^{\mu \nu} + 2G \cdot \pa^\a u \pa_\a u - (\Box G)\cdot u^2. \label{eqcorrectcurrent}
\ee

\mbox{}

\underline{Propagation of functional on space-like hypersurfaces}

We use the following formula to compute the propagation of functional along space-like hypersurfaces, which is based on divergence theorem and co-area formula. See \cite[Corollary 2.19]{fang2022linear} for a similar formula. 

\begin{lemma} Given a family of space-like hypersurfaces $\Sigma_{\tilde t}$ which is $C^1$-depending on $\tilde t$, for any time interval $I \subset (-\infty, 0)$, and any vector field $J^\a$ such that $J^\a \in C^1(I, L^1(\Sigma_{\tilde t}, d\sigma_{\tilde t})), \pa_\beta J^\beta \in C^0(I, L^1(\Sigma_{\tilde t}, d\sigma_{\tilde t}))$, we have 
\be
  \frac{d}{d\tilde t} \int_{\Sigma_{\tilde t}} J^\a n_\a d\sigma_{\tilde t} = \int_{\Sigma_{\tilde t}} \pa_\a J^\a \cdot q d\sigma_{\tilde t} \label{eqpropfuncfolia} 
\ee
where $n_\a$, $d\sigma_{\tilde t}$, $q$ are the unit future-pointed normal covector, surface measure, and the normal velocity of $\Sigma_{\tilde t}$ respectively. 
\end{lemma}

\begin{proof}

From a density argument, it suffices to consider $J^\a \in C^\infty_c(\cup_{\tilde t \in I} \Sigma_{\tilde t})$. Define $[\tilde t_0, \tilde t] \subset I$ and the region $\Omega_{\tilde t_0, \tilde t} := \cup_{\tilde t' \in [\tilde t_0, \tilde t]} \Sigma_{\tilde t'}$. Stokes' theorem implies 
\[ \int_{\Omega_{\tilde t_0, \tilde t}} \pa_\a J^\a d{\rm Vol} = \int_{\Sigma_{\tilde t}} J^\a n_\a d\sigma_{\tilde t} - \int_{\Sigma_{\tilde t_0}} J^\a n_\a d\sigma_{\tilde t_0}.\]
Then we differentiate it with respect to $\tilde t$, and the left hand side is computed with the formula of moving regions (see for example \cite[Appendix C, Theorem 6, P.713]{evans1998partial} for a Euclidean version, which is also applicable here $d{\rm Vol}$ is the same under Euclidean or Minkowski metric). 
\end{proof}

\mbox{}

\subsubsection{Energy identity and well-posedness of linear wave evolution}

Now we consider $u$ satisfying the free wave equation \eqref{eqfreewave}. 
We will design the corresponding energy identity over the $\Sigma_{\tilde t}$ foliation and derive well-posedness for linear evolution.

\begin{lemma}[Energy identities for free wave equation] \label{lemenergyidentity} Let $u$ be a smooth solution to \eqref{eqfreewave}. 
    Define the $(\dot H^1 \times L^2)(\Sigma_{\tilde t})$ energy functional as
    \be 
\calE[u\big|_{\Sigma_{\tilde t}}] = \frac 12  \int_{\Sigma_{\tilde t}} \frac{|\pa_t u|^2 + |\nabla_x u|^2 + 2 \bm B \cdot \nabla_x u \cdot \pa_t u}{\sqrt{1-|\bm B|^2}} d\sigma_{\tilde t}  \label{eqenergyidentity01}
\ee
Then its evolution along $\Sigma_{\tilde t}$ foliation is
\be
  \pa_{\tilde t} \calE[u\big|_{\Sigma_{\tilde t}}] = \int_{\Sigma_{\tilde t}}  \frac{f \pa_t u}{\frakc F \sqrt{1-|\bm B|^2}}d\sigma_{\tilde t}, \label{eqenergyidentity02}
\ee
and it satisfies the estimate (with the constant independent of $\tilde t$)
\be 
  \calE[u\big|_{\Sigma_{\tilde t}}] \sim \sum_{\mu=0}^4 \int_{\Sigma_{\tilde t}} |\pa_\mu u|^2 d\sigma_{\tilde t}.\label{eqenergyidentity03} 
\ee 
\end{lemma}
\begin{proof}
    Pick the vector field 
\[ X = \pa_t,\]
so that $\pi^{\a \beta}[X] = 0$ for all $\a, \beta$.
We compute the current $J^\a = J^\a[\pa_t, u]$ as 
\bee
  J_0 &=& T_{0 \beta}X^\beta = T_{00} = \frac 12( |\pa_t u|^2 + |\nabla_xu|^2), \\
  J_i &=& T_{i \beta}X^\beta = T_{i0} = \pa_t u \cdot \pa_i u.
\eee
Then the energy identities \eqref{eqenergyidentity01}, \eqref{eqenergyidentity02} are 
\[ \calE[u\big|_{\Sigma_{\tilde t}}] = - \int_{\Sigma_{\tilde t}} J^\a n_\a d\sigma_{\tilde t}, \quad  \pa_{\tilde t} \calE[u\big|_{\Sigma_{\tilde t}}] = -\int_{\Sigma_{\tilde t}} \pa_\a J^\a \cdot q d\sigma_{\tilde t}. \]
Here we exploited the identity \eqref{eqpropfuncfolia} and the evolutionary equation \eqref{eqfreewave}. Finally, the \eqref{eqenergyidentity03} is a direct consequence of \eqref{eqenergyidentity01} and \eqref{eqequivalencebmB}. 
\end{proof}

Using this energy identity, we can derive the well-posedness of the linear free wave equation on adapted foliation $\Sigma_{\tilde t}$ and $\Gamma_{\tilde \tau}$. For notational simplicity, we define the second-order energy space as
\be 
 \bm \calX_2 (\Omega) = ((\dot H^2 \cap \dot H^1) \times H^1)(\Omega), \quad {\rm with}\,\, \Omega \in \{ \RR^4, \Sigma_{\tilde t}, \Gamma_{\tilde \tau} \}. \label{eqdefbmcalX2space}
\ee 

\begin{corollary}[Well-posedness of linear wave propagation on $\Sigma_{\tilde t}$]\label{coroLWPlinearwaveSigma}
    For any $l \in (0, 1)$, $\bm u_0 := (u^{(1)}_0, u^{(2)}_0) \in \bm \calX_2(\Sigma_{\tilde t_0})$ and $\tilde t_0 < 0$, there exist a unique solution $\bm u = (u, \pa_t u) \in C^0((-\infty, 0), \bm \calX_2(\Sigma_{\tilde t}))$ solving the free wave equation $\Box u = 0$ in the distributional sense with $\bm u \big|_{\Sigma_{\tilde t_0}} = \bm u_0$. For any $\tilde t_1 < \tilde t_2 < 0$ with $\tilde t_0 \in [\tilde t_1, \tilde t_2]$, one has
    \be 
      \sup_{\tilde t \in [\tilde t_1, \tilde t_2] }\| \bm u \|_{\bm \calX_2(\Sigma_{\tilde t})} \lesssim_{\tilde t_1, \tilde t_2} \| \bm u_0 \|_{\bm \calX_2(\RR^4)}.\label{eqenergyestNLWLWP}
    \ee 
\end{corollary}
\begin{proof}
    \underline{1. Energy equivalence.} Let $\bm u \in C^0((-\infty, 0), \bm \calX_2(\Sigma_{\tilde t}))$ solving \eqref{eqfreewave}. Define the energy functional as 
    \be 
    \calE^*[u; \Sigma_{\tilde t}] := \calE [u\big|_{\Sigma_{\tilde t}}] + \sum_{\mu = 0}^4 \calE [\pa_\mu u\big|_{\Sigma_{\tilde t}}].
    \ee 
    We claim that for any $\tilde t_1 < \tilde t_2 < 0$,
    \be \calE^*[u; \Sigma_{\tilde t}] \sim_{\tilde t_1, \tilde t_2} \| (u, \pa_t u) \|_{\bm \calX_2(\Sigma_{\tilde t})}^2.  \label{eqcalE*estequiv}
    \ee 

    To begin with, \eqref{eqenergyidentity03} implies 
    \be 
\calE^*[u; \Sigma_{\tilde t}] \sim \sum_\mu \| \pa_\mu u \|_{L^2(\Sigma_{\tilde t})}^2 + \sum_{\mu, \nu} \| \pa_\mu \pa_\nu u \|_{L^2(\Sigma_{\tilde t})}^2. \label{eqcalE*estequiv1}
    \ee 
    From Lemma \ref{lemfrakt}, the change of variable formula \eqref{eqfraktprop2} and estimates of coefficients $\frakc, F \sim 1$ and $\nabla \frakc, \nabla F, \bm B \in C^\infty_c(B_{C\tilde t}\mapsto \RR^4))$ immediately indicate that 
    \[ |\pa_t u| +  |\nabla_{\tilde x} u| \sim  \sum_\mu | \pa_\mu u |,  \quad  | \nabla_{\tilde x} \pa_t u | + | \nabla_{\tilde x}^2 u | \lesssim_{\tilde t}\sum_{\mu,\nu} |  \pa_\mu \pa_\nu u | + \sum_\mu|\pa_\mu u|. \]
    Now we will combine with the evolution equation $\Box u = 0$ to prove 
    \be 
       |\pa_\mu \pa_\nu u| \lesssim_{\tilde t} | \nabla_{\tilde x} \pa_{\tilde t} u | + | \nabla_{\tilde x}^2 u | + |\pa_{\tilde t} u| + |\nabla_{\tilde x} u|. \label{eqcalE*estequiv2}
    \ee 
    Then clearly these estimates pointwise equivalence plus \eqref{eqcalE*estequiv1} will imply \eqref{eqcalE*estequiv}.  

    To prove \eqref{eqcalE*estequiv2}, we use the chain rule formula \eqref{eqfraktprop2} to compute
    \begin{align}
        \pa_{\tilde x_i} \pa_{x_j} u &= (\pa_{x_i} +  B_i \pa_t)  \pa_{x_j} u, \qquad \pa_{\tilde x_i} \pa_t u = (\pa_{x_i} +  B_i \pa_t) \pa_t u,\label{eqmixedderiva1} \\
        \pa_{\tilde x_i} \pa_{x_j} u &= \pa_{\tilde x_i} (\pa_{\tilde x_j} u - B_j \pa_t u). \label{eqmixedderiva2}
    \end{align}
    Therefore, we can apply \eqref{eqmixedderiva1} cancel the crossing term so as to apply $\Box u = 0$ by computing
    \begin{align*}
        \nabla_{\tilde x} \cdot \nabla_x u  - \bm B \cdot \nabla_{\tilde x} \pa_t u = \Delta u -|\bm B|^2 \pa_t^2 u = (1 - |\bm B|^2) \pa_t^2 u;
    \end{align*}
    through \eqref{eqmixedderiva2}, this further implies 
    \be
    \begin{split} 
    (1 - |\bm B|^2) \pa_t^2 u &= \nabla_{\tilde x} \cdot (\nabla_{\tilde x} u - \bm B \pa_t u) - \bm B \cdot \nabla_{\tilde x} \pa_t u  \\
    &= \Delta_{\tilde x} u - 2\bm B\cdot \nabla_{\tilde x} \pa_t u - \left( \nabla_{\tilde x}\cdot   \bm B \right) \pa_t u. 
    \end{split}
    \ee 
   This is the boundedness of $\pa_t^2 u$ in \eqref{eqcalE*estequiv2}, and we can control $\pa_t \nabla_x u$ and $\nabla_x^2 u $ using \eqref{eqmixedderiva1}-\eqref{eqmixedderiva2} again:
    \begin{align*}
        \pa_{x_i} \pa_t u = -B_i \pa_t^2 u + \pa_{\tilde x_i}\pa_t u, \quad \pa_{x_i} \pa_{x_j} u = - B_i \pa_t \pa_{x_j}u +  \pa_{\tilde x_i} (\pa_{\tilde x_j} u - B_j \pa_t u).
    \end{align*}

    \underline{2. Wellposedness theory.} Let $\tilde u(\tilde t, \tilde x) = u(t, x)$, we can apply the change of variable formula \eqref{eqfraktprop2} to rewrite $\Box u = 0$ as evolutionary equation of $\tilde u$: 
  \be 
 \left[ (\fraka \pa_{\tilde t})^2 - (\nabla_{\tilde x} - \frakb \pa_{\tilde t})\cdot (\nabla_{\tilde x} - \frakb \pa_{\tilde t}) \right] \tilde u = 0,
     \ee 
     where we denote $\fraka(\tilde z) = F(\tilde z) - \tilde z \cdot \nabla F(\tilde z) = \frakc F$ and $\frakb (\tilde z) = \nabla F(\tilde z) = \bm B \frakc F$. This further turns into 
  \be 
  \left[ (\fraka^2 - |\frakb|^2) \pa_{\tilde t}^2 + 2\frakb \cdot \nabla_{\tilde x} \pa_{\tilde t} - \Delta_{\tilde x} + (-t)^{-1} (z \cdot \nabla \fraka + \nabla_z \cdot \frakb) \pa_{\tilde t} \right] \tilde u = 0. \label{eqevotildeu}
     \ee 
From Lemma \ref{lemspacelikeSigmas} and Lemma \ref{lemfrakt}, we find $\fraka, \frakb \in C^\infty$ and 
     \bea
       \fraka^2 - |\frakb|^2 \sim \fraka \sim 1,\quad |\frakb| \lesssim 1,\quad \forall\,\, (\tilde t, \tilde x) \in (-\infty, 0) \times \RR^4;  \label{eqfrakabbound1} \\
      \supp \frakb,  \supp \nabla_{\tilde x} \fraka, \supp \nabla_{\tilde x} (\fraka^2 - |\frakb|^2)  \subset  \{ (\tilde t, \tilde x): |\tilde x| \le C |\tilde t| \} ),   \label{eqfrakabbound2} 
     \eea
     for some $C > 0$. 
In particular, the variable-coefficient linear wave equation \eqref{eqevotildeu} associates with a smooth uniformly Lorentzian metric for $\tilde t \in [2\tilde t_0, \tilde t_0/ 2]$ (for any $\tilde t_0 < 0$) in the sense of \cite[Definition 8.4]{zbMATH05564123}. Therefore, with smoothness and boundedness of the lower order coefficients from \eqref{eqfrakabbound1}-\eqref{eqfrakabbound2}, the standard smooth well-posedness theory, for example \cite[Theorem 8.6]{zbMATH05564123}, indicates that for any $\tilde t_0 < 0$ and $(\tilde u(\tilde t_0), \pa_{\tilde t} \tilde u(\tilde t_0) \in (C^\infty_c \times C^\infty_c)(\RR^4)$, there exists a unique smooth solution $\tilde u \in C^\infty([2\tilde t_0, \tilde t_0/ 2] \times \RR^4)$ solving \eqref{eqevotildeu}, and $\tilde u(\tilde t) \in C^\infty_c(\RR^4)$ for all $\tilde t \in [2\tilde t_0, \tilde t_0/2]$. By gluing the time intervals dyadically, we can extend $\tilde u$ to be a global solution for $\tilde t \in (-\infty, 0)$. 

Noticing that $\pa_t u\big|_{\Sigma_{\tilde t}} = \fraka \pa_{\tilde t} \tilde u(\tilde t)$, this well-posedness for \eqref{eqevotildeu} implies the smooth well-posedness theory of $\Box u = 0$ on $\Sigma_{\tilde t}$: for any $(u, \pa_t u)\big|_{\Sigma_{\tilde t_0}} \in (C^\infty_c \times C^\infty_c)(\Sigma_{\tilde t_0})$, there exists a unique smooth solution $u \in C^\infty_c((-\infty, 0) \times \RR^4)$ solving $\Box u = 0$; and moreover, $u\big|_{\Sigma_{\tilde t}} \in C^\infty_c(\Sigma_{\tilde t})$ for any $\tilde t < 0$. For such smooth solution, by $\Box u = 0$, $\Box \pa_\mu u = \pa_\mu \Box u = 0$, and Lemma \ref{lemenergyidentity}, we have the energy conservation 
    $\calE^*[u; \Sigma_{\tilde t}] = \calE^*[u; \Sigma_{\tilde t_0}]$ for any $\tilde t < 0$.

        For the initial data $\bm u_0 \in \bm \calX_2(\Sigma_{\tilde t_0})$, we can approximate by a sequence of compact supported smooth initial data $\{\bm u_{n; 0}\}_{n \ge 1}$, which generate solutions as $u_n \in C^\infty((-\infty, 0) \times \RR^4)$. Moreover, $u_n - u_m\in C^\infty((-\infty, 0) \times \RR^4)$ for any $n, m \ge 1$ also solves \eqref{eqfreewave} by linearity. From the energy conservation and equivalence of norm \eqref{eqcalE*estequiv}, we know for any time interval $[\tilde t_1, \tilde t_2] \owns \tilde t_0$, $\{ (u_n, \pa_{\tilde t} u_n)\big|_{\cup_{\tilde t \in [\tilde t_1, \tilde t_2]}} \}_{n \ge 1}$ is a Cauchy sequence in $C^0((\tilde t_1, \tilde t_2), \bm \calX_2(\Sigma_{\tilde t}))$, leading to the existence of the solution $u$ with initial data $\bm u_0$ with the estimate \eqref{eqenergyestNLWLWP}. The uniqueness  follows by a similar density argument considering the difference of solutions. 
\end{proof}

\begin{corollary}[Well-posedness of linear wave propagation on $\Gamma_{\tilde \tau}$]\label{coroLWPlinearwaveGamma}
    For any $l \in (0, 1)$, $\bm v_0 := (v^{(1)}_0, v^{(2)}_0) \in \bm \calX_2(\Gamma_{\tilde \tau_0})$ and $\tilde \tau_0 \in \RR$, there exist a unique solution $\bm v = (v, (\pa_\tau + \Lambda_z) v) \in C^0(\RR, \bm \calX_2(\Gamma_{\tilde \tau}))$ solving the free self-similar wave equation 
    \be \left[ (\pa_\tau + \Lambda_0)(\pa_\tau + \Lambda) - \Delta\right] v = 0 \label{eqfreewaveSShomo}
    \ee 
    in the distributional sense with $\bm v \big|_{\Sigma_{\tilde \tau_0}} = \bm v_0$. 
    
    Denoting the variable in the adapted coordinates $(\tilde \tau, \tilde z)$ \eqref{eqdeftildetauzpm} as 
    \be \tilde v^{(1)}(\tilde \tau, \tilde z) = v(\tau, z),\quad \tilde v^{(2)}(\tilde \tau, \tilde z) = (\frakc \pa_{\tilde \tau} + \Lambda_{\tilde z}) \tilde v^{(1)} = (\pa_\tau + \Lambda)v(\tau, z),
    \ee 
     for any compact interval $I \subset \RR$, the solution map 
\be \tilde U_{\rm sol}(\tilde \tau_1, \tilde \tau_2): \bm \calX_2(\RR^4) \to \bm \calX_2(\RR^4) \quad \tilde{\bm v}(\tilde \tau_1) \mapsto \tilde {\bm v}(\tilde \tau_2), \ee
is uniformly bounded for $\tilde \tau_1, \tilde \tau_2 \in I$. Moreover, it forms a continuous operator group in the sense $\tilde U_{\rm sol}(\tilde \tau_1, \tilde \tau_2) = \tilde U_{\rm free}(\tilde \tau_2 - \tilde \tau_1)$, and satisfies the uniform estimate with some $C_{\rm free} > 0, a_{\rm free} \ge 0$ that
\be 
  \| \tilde U_{\rm free} (\tilde \tau) \|_{\bm \calX_2(\RR^4) \to \bm \calX_2(\RR^4)} \le C_{\rm free} e^{a_{\rm free}|\tilde \tau|},\quad \forall \,\,\tilde \tau \in \RR. \label{eqenergyestNLWLWPSS}
\ee 

Besides, suppose $\bm v = (v, (\pa_\tau + \Lambda_z) v) \in C^0([\tilde \tau_0, \tilde \tau_1], \bm \calX_2(\Gamma_{\tilde \tau}))$ and $g \in L^1([\tilde \tau_0, \tilde \tau_1], H^1(\Gamma_{\tilde \tau}))$ solves the inhomogeneous equation \eqref{eqfreewaveSS}, then $\tbv$ is determined by 
 \be 
 \tbv(\tilde \tau_1) = \tilde U_{\rm free}(\tilde \tau_1 - \tilde \tau_0) \tbv(\tilde \tau_0) + \int_{\tilde \tau_0}^{\tilde \tau_1}\tilde U_{\rm free}(\tilde \tau_1 - \tilde \tau') \left(\begin{array}{c}
     0  \\
     \frac{\frakc}{\frakc^2 - |\frakd|^2} g(\tilde \tau') 
\end{array}\right) d\tilde \tau' \label{eqDuhamelformfree}
 \ee 
 where $\frakc, \frakd$ are defined as in \eqref{eqdeffrakcd}. 
\end{corollary}
\begin{proof}
    From the self-similar change of variable \eqref{eqtxtauzlaw}-\eqref{eqfreewaveSS} (with $f = 0, g = 0$), the well-posedness will directly follow from Lemma \ref{coroLWPlinearwaveSigma} with the norm equivalence 
    \be 
      \| \bm u \|_{\bm \calX_2(\Sigma_{\tilde t})} \sim_{\tilde t} \| \bm v \|_{\bm \calX_2(\Gamma_{\tilde \tau})},\quad \forall\,\, \tilde \tau \in \RR.  \label{eqsecondordernormequiv}
    \ee 
    Indeed, we compute with the chain rule formula \eqref{eqHessianbound1} that for any $k \ge 0$,
    \begin{align*}
        \nabla_{\tilde x}^k u = \left( (-\tilde t)^{-1} (F \frakH) \nabla_{\tilde z} \right)^k \left( (-\tilde t)^{-1} Fv \right), \quad  \nabla_{\tilde x}^k \pa_t u = \left( (-\tilde t)^{-1} (F \frakH) \nabla_{\tilde z} \right)^k \left( (-\tilde t)^{-2} F^2(\pa_\tau + \Lambda)v \right).
    \end{align*}
    Since $F \sim 1$ and $\supp (\nabla F) \subset B_1$, with Hardy's inequality, we can obtain the equivalence of first order energy norm
    \[ \| (u, \pa_t u) \|_{(\dot H^1 \times L^2)(\Sigma_{\tilde t})} \sim_{\tilde t} \| (v, (\pa_\tau + \Lambda)v) \|_{(\dot H^1 \times L^2)(\Gamma_{\tilde \tau})}, \]
    and thereafter \eqref{eqsecondordernormequiv} by using the first order norm to control lower order terms. 

    The boundedness of $\tilde U_{\rm sol}(\tilde \tau_1, \tilde \tau_2)$ is implied by \eqref{eqenergyestNLWLWP}. Notice that $\bm v = (v, (\pa_\tau + \Lambda)v)$ satisfies the first order system 
    \[ \pa_\tau \bm v = \left( \begin{array}{cc}
     -\Lambda & 1 \\
     \Delta & -\Lambda_0
 \end{array}\right) \bm v.\]
 And through \eqref{eqderivformula6}-\eqref{eqderivformula7}, this turns into a system for $\tilde{\bm v}$ as
   \[  
  \begin{cases}
      (\frakc \pa_{\tilde \tau} + \Lambda_{\tilde z}) \tilde v^{(1)} = \tilde v^{(2)} \\ 
      (\frakc \pa_{\tilde \tau} + \Lambda_{0,\tilde z}) \tilde v^{(2)} = \left( \Delta_{\tilde z} - \left(2\frakd \cdot \nabla_{\tilde z} + \nabla_{\tilde z} \cdot \frakd \right)\pa_{\tilde \tau} + |\frakd|^2 \pa_{\tilde \tau}^2 \right)\tilde v^{(1)}.
  \end{cases}
  \]
  with 
  \be 
   \frakc (\tilde z)= \frac{F(\tilde z) -  \tilde z\cdot \nabla F(\tilde z)}{F(\tilde z)}, \quad \frakd(\tilde z) = \frac{\nabla F(\tilde z)}{F(\tilde z)};  \label{eqdeffrakcd}
   \ee 
 this can be further rewritten as a first order system 
      \be 
    \pa_{\tilde \tau} \tilde{\bm v}  = \tilde \calM  \tilde{\bm v}, \label{eqevotildebmv}
    \ee
    where 
    \bea
  \tilde \calM &=&
    \left( \begin{array}{cc}
     -\frakc^{-1}\Lambda_{\tilde z} & \frakc^{-1} \\
    \frac{\frakc}{\frakc^2 - |\frakd|^2} \left( \Delta_{\tilde z} +\tilde \calD \circ (\frakc^{-1} \Lambda_{\tilde z}) \right) & \frac{\frakc}{\frakc^2 - |\frakd|^2}\left( -\Lambda_{0,\tilde z} -\tilde \calD \circ \frakc^{-1}\right)
 \end{array}\right), \\
 \tilde \calD &=& 2\frakd \cdot \nabla_{\tilde z} + \nabla_{\tilde z} \cdot \frakd + |\frakd|^2 \frakc^{-1} \Lambda_{\tilde z}. 
  \eea 
  These operators are well-defined since $\frakc, \frakc^{-1}, (\frakc^2 - |\frakd|^2)^{-1} \sim 1$ and are smooth from Lemma \ref{lemspacelikeSigmas}.
  Since $\tilde \calM$ is $\tilde \tau$-independent, the solution map $\tilde U_{\rm sol}$ satisfies the group property, and \eqref{eqenergyestNLWLWPSS} easily follows from the uniform boundedness of $\tilde U_{\rm free}$ on $\tilde \tau \in [0, 1]$ and the group property. 

  Lastly, we similarly compute the $\tbv$-formulation of the inhomogeneous evolution \eqref{eqfreewaveSS} to be 
  \be  \pa_{\tilde \tau} \tilde{\bm v}  = \tilde \calM  \tilde{\bm v} + \begin{pmatrix}
      0 \\ \frac{\frakc}{\frakc^2 - |\frakd|^2}g
  \end{pmatrix}.
  \ee 
  So that \eqref{eqDuhamelformfree} is the Duhamel formulation of the inhomogeneous Cauchy problem \eqref{eqfreewaveSS}. 
\end{proof}

\subsubsection{Localized Morawetz estimate in flat self-similar coordinates}

\begin{lemma}[Localized Morawetz estimate] \label{lem: local Mora est}
    Let $[\tau_0, \tau_1] \subset \RR$, and $\bm v, \bm g \in C^\infty([\tau_0, \tau_1] \times \RR^4)$ satisfy the system for $\tau \in [\tau_0, \tau_1]$
    \be 
     \pa_\tau \bm v =\begin{pmatrix}
       -\Lambda & 1 \\
       \Delta & -\Lambda_0
     \end{pmatrix} \bm v + \bm g. \label{eq:free self similar system}
    \ee 
    Suppose $\nu = \nu(\tau) \in C^1([ \tau_0, \tau_1])$ satisfies
  \be 0 < \nu < \delta^*,\quad |\dot \nu| \le \nu,\quad \forall \,\,  \tau \in [\tau_0, \tau_1]. \label{eqassumpnuMora}
\ee 
    Then there exists a functional $\frakM_\nu$ and $C_{Mor} \in (0, 1)$ such that 
    \begin{align}
        |\frakM_\nu[\bm v(\tau)]| &\lesssim \| \bm v \|_{(\dot \HH^1 \times L^2)(B_{2\delta^*})}^2 \label{eq: Morawetz self similar 1} \\
        \pa_\tau \frakM_\nu[\bm v(\tau)] 
        &\le - C_{Mor} \int_{B_{\delta^*}} \frac{\nu}{(|z| + \nu)^2} \left[ |\nabla v^{(1)}|^2 + |v^{(2)} |^2 + \frac{|v^{(1)}|^2}{|z|^{2}} \right] dz+ C_{Mor}^{-1}\| \bm v \|_{(\dot \HH^1 \times L^2)(B_{2\delta^*})}^2 \nonumber \\
        &+ C_{Mor}^{-1} \left( \| (|\pa_r g^{(1)}| + |r^{-1} g^{(1)}|)v^{(2)} \|_{L^1(B_{2\delta^*})} + \| (|\pa_r v^{(1)}| + |r^{-1} v^{(1)}|)g^{(2)} \|_{L^1(B_{2\delta^*})}  \right)  \label{eq: Morawetz self similar 2}
    \end{align}
    Here the norm $\dot \HH^1(B_{2\delta^*})$ is defined as $\| f \|_{\dot \HH^1(B_{2\delta^*})}^2 := \int_{B_{2\delta^*}}(|\nabla f|^2 + |z|^{-2} |f|^2)dz$. 
\end{lemma}
\begin{proof}
    Let $r = |z|$. For a compactly supported radial function $h = h(\tau, r)$, we define the differential operator and Morawetz functional as 
    \be 
      T_h := h \pa_r + \frac 32 \frac{h}{r},\quad \frakM_\nu[\bm v] = (v^{(2)}, T_h v^{(1)}).  \label{eq: Morawetz identity H1 L2 0}
    \ee 
    We now prove the following identity of its time derivative
    \be 
    \begin{split}
    \pa_\tau \frakM_\nu[\bm v] =& -\int_{\RR^4} \left[\frac{h_r}{2} (|v^{(2)}|^2 + |\pa_r v^{(1)}|^2) + \left(\frac hr - \frac{h_r}{2}\right) |\slana v^{(1)}|^2 - \frac 34 \Delta\left(\frac hr\right) |v^{(1)}|^2 \right] dz \\
    &+(v^{(2)}, T_{h_\tau + rh_r} v^{(1)}) + (g^{(2)}, T_h v^{(1)}) + (v^{(2)}, T_h g^{(1)}).
    \end{split} \label{eq: Morawetz identity H1 L2}
    \ee 
    Indeed, differentiating the functional using the evolutionary equation \eqref{eq:free self similar system}, 
    \be
    \begin{split}
    \pa_\tau \frakM_\nu[\bm v] &= (\Delta v^{(1)}, T_h v^{(1)}) + (v^{(2)}, T_h v^{(2)}) + (-\Lambda_0 v^{(2)}, T_h v^{(1)}) + (v^{(2)}, T_h (-\Lambda v^{(1)})) \\
    &+  (g^{(2)}, T_h v^{(1)}) + (v^{(2)}, T_h g^{(1)}) + (v^{(2)}, T_{h_\tau} v^{(1)}).
    \end{split} \label{eq: Morawetz identity H1 L2 tem}
    \ee 
    Now we evaluate the first line in \eqref{eq: Morawetz identity H1 L2 tem}. Since $T_h^* = -h_r -h\pa_r - \frac 32 \frac hr$, and $[\nabla, T_h] = (\nabla f)\pa_r + f[\nabla, \pa_r] + \frac 32 \nabla (\frac hr) = \frac fr \nabla + \frac xr(\pa_r f - \frac fr) \pa_r + \frac 32 \nabla (\frac hr)$, we have 
    \[  (v^{(2)}, T_h v^{(2)}) = \frac 12(v^{(2)}, (T_h + T_h^*)v^{(2)}) = -\frac 12 (v^{(2)}, h_r v^{(2)}) \]
    and 
    \begin{align*}
        &(\Delta v^{(1)}, T_h v^{(1)}) = - (\nabla v^{(1)}, T_h \nabla v^{(1)}) - (\nabla v^{(1)}, [\nabla, T_h] v^{(1)}) \\
        =& \frac 12(\nabla v^{(1)}, h_r \nabla v^{(1)}) - \left[(\nabla v^{(1)}, \frac hr \nabla v^{(1)}) + (\pa_r v^{(1)}, (\pa_r f - \frac fr) \pa_r v^{(1)}) - \frac 34(v^{(1)}, \Delta(\frac hr) v^{(1)}) \right] \\
         =& -\int_{\RR^4} \left[\frac{h_r}{2}  |\pa_r v^{(1)}|^2 + \left(\frac hr - \frac{h_r}{2}\right) |\slana v^{(1)}|^2 - \frac 34 \Delta\left(\frac hr\right) |v^{(1)}|^2 \right] dz.
    \end{align*}
    For the self-similar terms, we exploit $\Lambda_0^* = -\Lambda_0$ and $[\Lambda_0, T_h] = T_{rh_r - h}$ to compute 
    \[  (-\Lambda_0 v^{(2)}, T_h v^{(1)}) + (v^{(2)}, T_h (-\Lambda v^{(1)})) = (v^{(2)}, ([\Lambda_0, T_h] + T_h)v^{(1)}) = (v^{(2)}, T_{rh_r} v^{(1)}).\]
    That concludes the proof of \eqref{eq: Morawetz identity H1 L2}. 

    Next, we pick
    \be 
      h(\tau, r) = \chi_{\delta^*}
      \left( 1 - \frac{\nu}{2(r+\nu)} \right)=: \chi_{\delta^*} \bar h. 
    \ee 
    We compute $\bar h_r = \frac{\nu}{2(r+\nu)^2}$, $\frac{\bar h}{r} - \frac{\bar h_r}{2} = \frac 1r - \frac{\nu}{2r(r+\nu)} - \frac \nu{4(r+\nu)^2} \gtrsim \frac{\nu}{(r+\nu)^2}$ and $\Delta(\frac{\bar h}r) = (\pa_r^2 + \frac 3r \pa_r)(\frac{1}{2r} + \frac{1}{2(r+\nu)}) = -\frac{1}{2r^3} - \frac{r+3\nu}{2r(r+\nu)^3} \lesssim -\frac{\nu}{r^2(r+\nu)^2}$. With $\chi_{\delta^*} = 1$ in $B_{\delta^*}$, the coefficients in the first line of \eqref{eq: Morawetz identity H1 L2} has the desired coercivity as in \eqref{eq: Morawetz self similar 2}. The control of residuals easily follows from the $L^\infty(B_{2\delta^*} - B_{\delta^*})$ bound of $h_r, \frac hr, \Delta(\frac hr)$ and the $L^\infty(B_{2\delta^*})$ bound of $h_\tau, rh_r, h$. 
\end{proof}

\begin{remark}
    The Morawetz identity \eqref{eq: Morawetz identity H1 L2 0} is essentially a self-similar reformulation of the classical Morawetz identity for 4D linear wave equation, see for example \cite[Section 9.4]{aretakis2012lecture}. 
\end{remark}

\begin{corollary}[$\dot H^2 \times \dot H^1$ localized Morawetz estimate]  \label{coro: local Mora H2 H1}
 Let $[\tau_0, \tau_1] \subset \RR$, and $\bm v, \bm g \in C^\infty([\tau_0, \tau_1] \times \RR^4)$ satisfy the system for $\tau \in [\tau_0, \tau_1]$
    \be 
     \pa_\tau \bm v =\begin{pmatrix}
       -\Lambda & 1 \\
       \Delta + V_\nu^{(0)}& -\Lambda_0
     \end{pmatrix} \bm v + \bm g,\quad V_\nu^{(0)} = 3W_\nu^2, \label{eq:potential self similar system}
    \ee 
    with $\nu = \nu(\tau) \in C^1([ \tau_0, \tau_1])$ satisfying \eqref{eqassumpnuMora}. 
 Then there exist $L_1 > 1$ and a functional $\tilde \frakM_\nu$ such that if additionally $\bm v$ satisfies the frequency localization
    \be 
      \bm v(\tau) = \PP_{\ge L-1} \bm v (\tau), \quad \forall\,\, \tau \in [\tau_0, \tau_1] \label{eq: freq local bm v}
    \ee 
    for some $L \ge L_1$, then
    \be 
        |\tilde \frakM_\nu[\bm v]| \lesssim \| \bm v \|_{(\dot \HH^2_\nu \times \dot H^1)(B_{2\delta^*})}^2 \label{eq: Morawetz self similar 3} \\
    \ee 
    and 
    \begin{align}
       \pa_\tau \tilde \frakM_\nu[\bm v] 
        \le& - C_{Mor}' \int_{B_{\delta^*}} \frac{\nu}{(|z| + \nu)^2} \left[ |\nabla^2 v^{(1)}|^2 + |\nabla v^{(2)} |^2 + \frac{|\nabla v^{(1)}|^2 }{|z|^{2}}  \right] dz \nonumber \\
        + &C_{Mor}'^{-1} \bigg( \| \bm v \|_{(\dot \HH^2_\nu \times \dot H^1)(B_{2\delta^*})}^2 +  \| (|\nabla^2 g^{(1)}| + |r^{-1}  \nabla g^{(1)}|) |\nabla v^{(2)}| \|_{L^1(B_{2\delta^*})}  \nonumber \\
        & \qquad  \quad + \| (|\nabla^2 v^{(1)}| + |r^{-1} \nabla v^{(1)}|)|\nabla g^{(2)} |\|_{L^1(B_{2\delta^*})}  \bigg)  \label{eq: Morawetz self similar 4}
    \end{align}
    where $C_{Mor}' \in (0, 1)$ and $\dot \HH^2_\nu$ is defined as in \eqref{eqdefdotHHnu2norm}.
\end{corollary}
\begin{proof}
  With $\bm v, \bm g$ solving \eqref{eq:potential self similar system}, one can easily check that $\bm{\tilde v_j} := e^{\tau} \pa_j \bm v$ and $\bm{\tilde g_j} := e^{\tau} \pa_j \left(\bm g + (0, V_\nu^{(0)} v^{(1)})^\top\right)$ satisfy the system \eqref{eq:free self similar system} for $j = 1, 2, 3, 4$. So we can apply Lemma \ref{lem: local Mora est} to define $\tilde \frakM_\nu[\bm v] := e^{-2\tau} \sum_{j=1}^4 \frakM_\nu[\bm{\tilde v_j}] = \sum_{j=1}^4 \frakM_\nu[\pa_j \bm v]$ (the second identity follows from the quadratic nature of $\frakM_\nu$) and the estimate \eqref{eq: Morawetz self similar 3} follows easily. For \eqref{eq: Morawetz self similar 4}, since $2\tilde \frakM_\nu[\bm v]$ is bounded from \eqref{eq: Morawetz self similar 3} and can be absorbed to the RHS, it suffices to show the following bound for the new source term 
  \begin{align}
    \| (|\nabla^2 v^{(1)}| + |r^{-1} \nabla v^{(1)}|)|\nabla (V_\nu^{(0)} v^{(1)})| \|_{L^1(B_{\delta^*})} &\lesssim L^{-1} \int_{B_{\delta^*}} \frac{\nu |\nabla^2 v^{(1)}|^2 }{(|z| + \nu)^2}  dz \label{eq:est Vnu0 source} \\
     \| (|\nabla^2 v^{(1)}| + |r^{-1} \nabla v^{(1)}|)|\nabla (V_\nu^{(0)} v^{(1)})| \|_{L^1(B_{2\delta^*} - B_{\delta^*})} &\lesssim \nu^2 L^{-1} \| \bm v \|_{(\dot \HH^2_\nu \times \dot H^1)(B_{2\delta^*})}^2 \label{eq:est Vnu0 source2}
  \end{align}
  and choose $L_1 \gg 1$. Indeed, for \eqref{eq:est Vnu0 source}, we notice that \be 
  |\nabla(V_\nu^{(0)}v^{(1)})| \lesssim \frac{\nu^2}{(|z|+\nu)^4} |\nabla v^{(1)}| + \frac{\nu^2}{(|z|+\nu)^5} |v^{(1)}| \le \frac{\nu}{(|z|+\nu)^2} \left(\frac{|\nabla v^{(1)}|}{|z|} + \frac{|v^{(1)}|}{|z|^2}\right) \label{eq: pointwise Vnu0 v1} \ee 
  and since $v^{(1)}$ only contains high spherical class components \eqref{eq: freq local bm v}, we have 
  \be 
  \int_{B_{\delta^*}} \frac{\nu |\nabla^2 v^{(1)}|^2 }{(|z| + \nu)^2}  dz \gtrsim L^2 \int_{B_{\delta^*}} \frac{\nu |\nabla v^{(1)}|^2 }{|z|^2 (|z| + \nu)^2}  dz \gtrsim L^4 \int_{B_{\delta^*}} \frac{\nu |v^{(1)}|^2 }{|z|^4 (|z| + \nu)^2} dz.
\ee 
Hence applying Cauchy-Schwarz and controlling $\frac{\nu^\frac 12}{|z|+ \nu}(|\nabla^2 v^{(1)}| + |r^{-1} \nabla v^{(1)}|)$ and $\frac{|z|+ \nu}{\nu^\frac 12} |\nabla(V_\nu^{(0)}v^{(1)})|$ both in $L^2(B_{\delta^*})$ yield \eqref{eq:est Vnu0 source}. Noticing that the pointwise bound \eqref{eq: pointwise Vnu0 v1} implies $ |\nabla(V_\nu^{(0)}v^{(1)})| \lesssim  \nu^2 (|\nabla v^{(1)}| + |v^{(1)}|)$ in $B_{2\delta^*} - B_{\delta^*}$, The second estimate \eqref{eq:est Vnu0 source2} can be derived similarly using the high frequency localization \eqref{eq: freq local bm v}. 
\end{proof}

\subsubsection{Energy-Morawetz estimate}

Now we are in place to state the main result of this subsection, the energy-Morawetz estimate on $\Gamma_{\tilde \tau}$ for $v$ satisfying the free self-similar wave equation \eqref{eqfreewaveSS}. 
We recall the self-similar change of coordinates and variables \eqref{eqtxtauzlaw} and $\tilde \tau = -\ln (-\tilde t)$.

\begin{lemma}[Energy-Morawetz estimate on $\Gamma_{\tilde \tau}$] \label{lemenergyMora} There exist $C_{EM,1}, C_{EM, 2} \in (0, 1)$ such that the following holds.  Let $[\tilde \tau_0, \tilde \tau_1] \in \RR$ and $\delta^*$ from \eqref{eqtiltedtimeLorentzzone}. Suppose $\nu = \nu(\tilde \tau) \in C^1([\tilde \tau_0, \tilde \tau_1])$ satisfies
  \be \nu > 0,\quad |\dot \nu| \le \nu,\quad \forall \,\, \tilde \tau \in [\tilde \tau_0, \tilde \tau_1],  \label{eqassumpnu}
\ee 
$v, g \in C^\infty_c(\cup_{\tilde \tau \in[\tilde \tau_0,\tilde\tau_1]} \Gamma_{\tilde \tau})$ solving the self-similar wave equation \eqref{eqfreewaveSS}, with Lorentz transformed variable $\bm v_\pm := \MM_\pm(v, (\pa_\tau + \Lambda)v)^\top$ with $\MM_\pm$ from \eqref{eqdefMMpm}, 
and original variables $u, f$ defined through \eqref{eqtxtauzlaw}. Define the energy-Morawetz functional 
\be \tilde \calE_\nu [v \big|_{\Gamma_{\tilde \tau}}] = \sum_{\mu = 0}^4(-\tilde t)^2  \calE [\pa_\mu u\big|_{\Sigma_{\tilde t}}] + c \sum_\pm \left[ \frakM_\nu \left[ \begin{pmatrix}
    (\pa_{\tau_\pm} + \Lambda_{z_\pm}) v_\pm^{(1)}\\
    (\pa_{\tau_\pm} + \Lambda_{0, z_\pm}) v_\pm^{(2)}
\end{pmatrix}\bigg|_{\tau_\pm = \tilde \tau} \right]+ \sum_{j = 1}^4 \frakM_\nu [ \pa_{z_\pm^j} \bm v_\pm\big|_{\tau_\pm = \tilde \tau} ] \right]
\label{eq:def energy Mora func}
\ee 
where $\calE$, $\frakM_\nu$ are from Lemma \ref{lemenergyidentity} and Lemma \ref{lem: local Mora est} respectively. 
Then it satisfies
\be 
 C_{EM, 1}\| {\bm D}^{(2)}_{\tau, z} v\|_{L^2(\Gamma_{\tilde \tau})}^2  \le \tilde \calE_\nu \le C_{EM, 1}^{-1} \| {\bm D}^{(2)}_{\tau, z} v\|_{L^2(\Gamma_{\tilde \tau})}^2  
 \label{eqEMestSS1}
\ee 
and 
\be 
\begin{split}
    \pa_{\tilde \tau} \tilde \calE_\nu + \frac 32 \tilde \calE_\nu & \le -C_{EM,2} \sum_\pm \int_{B_{\delta^*}}\frac{\nu}{(|z_\pm|+\nu)^2} \bigg( \frac{|{\bm D}^{(1)}_{\tau_\pm, z_\pm} v_\pm|^2}{|z_\pm|^2} +  | {\bm D}^{(2)}_{\tau_\pm, z_\pm} v_\pm|^2|
    \bigg) dz_\pm \\
   & + C_{EM,2}^{-1} \left\| | {\bm D}'^{(1)}_{\tau, z}g|  \left( | {\bm D}^{(2)}_{\tau, z}v| + \sum_\pm \mathbbm{1}_{B_{2\delta^*}}(z_\pm) |z_\pm|^{-1} | {\bm D}^{(1)}_{\tau, z} v| \right)\right\|_{L^1(\Gamma_{\tilde \tau})}
\end{split}\label{eqEMestSS2}
\ee 
where we denote the self-similar space-time derivatives of first and second order as 
\be
\begin{split}
 {\bm D}^{(1)}_{\tau, z}v &= \left( (\pa_{\tau} + \Lambda_z)v, \nabla_z v\right), \quad  {\bm D}'^{(1)}_{\tau, z}v = \left( (\pa_{\tau} + \Lambda_{-1,z})v, \nabla_z v\right)\\
 {\bm D}^{(2)}_{\tau, z}v &= \left( (\pa_{\tau} + \Lambda_0)(\pa_{\tau} + \Lambda_z)v, \nabla_z (\pa_\tau + \Lambda_z)v, \nabla_z^2 v\right), 
 \end{split} \ee
and similarly for ${\bm D}^{(1)}_{\tau_\pm, z_\pm}, {\bm D}'^{(1)}_{\tau_\pm, z_\pm}, {\bm D}^{(2)}_{\tau_\pm, z_\pm}$.

\end{lemma}
\begin{proof} We begin by partition the functional \eqref{eq:def energy Mora func} into the energy and Morawetz parts:
\be 
  \tilde \calE_\nu [v \big|_{\Gamma_{\tilde \tau}}] := \bar \calE(\tilde \tau(\tilde t)) + c \bar \frakM_\nu(\tilde \tau).
\ee 

We firstly evaluate the energy functional $\bar \calE(\tilde \tau)$ in self-similar coordinates. 
Straightforward computations of the relation \eqref{eqtxtauzlaw} yields
    \be \sum_{\mu}|\pa_\mu u| \sim (-t)^{-2} |{\bm D}^{(1)}_{\tau, z} v|,\quad \sum_{\mu,\nu}|\pa_\mu \pa_\nu u| \sim (-t)^{-3} |{\bm D}^{(2)}_{\tau, z} v|, \quad \sum_{\mu}|\pa_\mu f| \sim (-t)^{-4} |{\bm D}'^{(1)}_{\tau, z} g|.  \label{eqbmDderivativerelation} \ee 
     Also recall $\tilde t \sim t$ from \eqref{eqfraktprop1}, $\frac{d}{d\tilde \tau}= (-\tilde t) \frac{d}{d\tilde t} $ from \eqref{eqHessianbound1}, and the change of variable in the integration 
    \be  d\sigma_{\tilde t} = \sqrt{1-|\bm B|^2} d\tilde x = \sqrt{1-|\bm B|^2} \det \left((-\tilde t) F^{-1} \frakH\right) d\tilde z \sim (-\tilde t)^4 \sqrt{1-|\bm B|^2} d\tilde z  \label{eqbmDderivativerelation2}
    \ee 
    from \eqref{eqsurfmeas} and \eqref{eqdeffrakcH} with $\frakc, \frakH$ from \eqref{eqdeffrakcB} and \eqref{eqdeffrakcH}.
Now we apply \eqref{eqenergyidentity03} and \eqref{eqenergyidentity02} to obtain 
\begin{align}
    \bar \calE & \sim (-\tilde t)^2 \sum_{\mu,\nu} \int_{\Sigma_{\tilde t}} |\pa_\mu \pa_\nu u|^2 d\sigma_{\tilde t} \sim \| {\bm D}^{(2)}_{\tau, z} v\|_{L^2(\Gamma_{\tilde \tau})}^2; \label{eq: energ Mora ener est 1} \\
    |\pa_{\tilde \tau} \bar \calE + 2\bar \calE| &\lesssim (-\tilde t)^3 \sum_\mu \int_{\Sigma_{\tilde t}} |\pa_\mu f| |\pa_\mu \pa_t u| d\sigma_{\tilde t} \lesssim  \||{\bm D}'^{(1)}_{\tau, z} g|  |{\bm D}^{(2)}_{\tau, z} v|\|_{L^1(\Gamma_{\tilde \tau})} \label{eq: energ Mora ener est 2} 
\end{align}

Next, we bound the Morawetz functionals and determine the coupling constant $c > 0$. Notice that with $v, g$ satisfies the self-similar equation \eqref{eqfreewaveSS}, through Lorentz transform change of variable \eqref{eqderivformula41}, the variable $\bm v_\pm$ solves 
\be 
 \pa_{\tau_\pm} \bm v_\pm = \begin{pmatrix}
       -\Lambda_{z_\pm} & 1 \\
       \Delta_{z_\pm} & -\Lambda_{0, z_\pm}
     \end{pmatrix} \bm v_\pm + \bm g_\pm,\quad \bm g_\pm = \begin{pmatrix}
         0 \\ \sigma_\pm^3 g
     \end{pmatrix},
\ee 
which is the system \eqref{eq:free self similar system} in $\tau_\pm, z_\pm$ coordinates. Similar to Corollary \ref{coro: local Mora H2 H1}, the pair $\left(e^{\tau_\pm} \begin{pmatrix}
    (\pa_{\tau_\pm} + \Lambda_{z_\pm}) v_\pm^{(1)}\\
    (\pa_{\tau_\pm} + \Lambda_{0, z_\pm}) v_\pm^{(2)}
\end{pmatrix}, e^{\tau_\pm} \begin{pmatrix}
    (\pa_{\tau_\pm} + \Lambda_{0, z_\pm}) g_\pm^{(1)}\\
    (\pa_{\tau_\pm} + \Lambda_{-1, z_\pm}) g_\pm^{(2)}
\end{pmatrix}\right)$ and $(e^{\tau_\pm} \pa_{z_\pm^j}\bm v_\pm, e^{\tau_\pm} \pa_{z_\pm^j}\bm g_\pm)$ solves the same system, and Lemma \ref{lem: local Mora est} leads to (noticing that $g_\pm^{(1)} = 0$)
\begin{align}
  |\bar \frakM_\nu| \le& \tilde C_{Mor}^{-1} \sum_\pm \left( \| {\bm D}^{(2)}_{\tau_\pm, z_\pm} v_\pm^{(1)} \|_{L^2(B_{2\delta^*})}^2 + \| |z_\pm|^{-1} {\bm D}^{(1)}_{\tau_\pm, z_\pm} v_\pm^{(1)} \|_{L^2(B_{2\delta^*})}^2\right),  \label{eq: energ Mora Mor est 1} \\
  \pa_{\tilde \tau} \bar \frakM_\nu + 2\bar \frakM_\nu \le& - \tilde C_{Mor} \sum_\pm \int_{B_{\delta^*}}\frac{\nu}{(|z_\pm|+\nu)^2} \bigg( \frac{|{\bm D}^{(1)}_{\tau_\pm, z_\pm} v_\pm|^2}{|z_\pm|^2} + | {\bm D}^{(2)}_{\tau_\pm, z_\pm} v_\pm|^2|
    \bigg) dz_\pm \nonumber \\
    + &\tilde C_{Mor}^{-1}\sum_\pm \left( \| {\bm D}^{(2)}_{\tau_\pm, z_\pm} v_\pm^{(1)} \|_{L^2(B_{2\delta^*})}^2 + \| |z_\pm|^{-1} {\bm D}^{(1)}_{\tau_\pm, z_\pm} v_\pm^{(1)} \|_{L^2(B_{2\delta^*})}^2\right) \nonumber \\
    +& \tilde C_{Mor}^{-1}\sum_\pm\left \||{\bm D}'^{(1)}_{\tau_\pm, z_\pm} g_\pm^{(2)}| \left( |{\bm D}^{(2)}_{\tau_\pm, z_\pm} v_\pm^{(1)}|+|z_\pm|^{-1} |{\bm D}^{(1)}_{\tau_\pm, z_\pm} v_\pm^{(1)}|\right)\right\|_{L^1(B_{2\delta^*})} \label{eq: energ Mora Mor est 2}
\end{align}
where $\tilde C_{Mor} \in (0, 1)$.

Finally, we will connect back to \eqref{eqEMestSS2}. Notice that from Lemma \eqref{lem: change var Lorentz} and $v_\pm^{(1)} = \sigma_\pm v^{(1)}$, $g_\pm^{(2)} = \sigma_\pm^3 g$, we have 
\be  |{\bm D}^{(1)}_{\tau_\pm, z_\pm} v_\pm^{(1)}| \sim |{\bm D}^{(1)}_{\tau, z} v|, \quad |{\bm D}^{(2)}_{\tau_\pm, z_\pm} v_\pm^{(1)}| \sim |{\bm D}^{(2)}_{\tau, z} v|, \quad |{\bm D}'^{(1)}_{\tau_\pm, z_\pm} g_\pm^{(2)}| \sim |{\bm D}'^{(1)}_{\tau, z} g|. \label{eq: bm D vec equiv}
\ee
From the derivative formula \eqref{eqderivformula5}, we have 
\[ \nabla_{\tilde z} \circ F^2 = F^2 (\nabla_z + \nabla \frakf(z) (\pa_\tau + 2)) = F^2\left[ (1 - z\cdot \nabla \frakf(z))\nabla_z + \nabla \frakf(z) (\pa_\tau + \Lambda_{0, z})\right], \]
which leads to the pointwise estimate $|\nabla_{\tilde z}(F^2 {\bm D}^{(1)}_{\tau, z} v)| \lesssim |(\pa_\tau + \Lambda_0, \nabla_z) \otimes {\bm D}^{(1)}_{\tau, z} v| \lesssim |{\bm D}^{(2)}_{\tau, z} v|$
and finally the Hardy's inequality on $\Gamma_{\tilde \tau}$ (further using $|z_\pm| \sim |z \mp l \vec e_1|$ in the lightcone $\{ |\tilde z| \le B_1\}$ and \eqref{eq: bm D vec equiv})
\be
\begin{split}
\left\| \frac{{\bm D}^{(1)}_{\tau_\pm, z_\pm} v_\pm^{(1)}}{|z_\pm|} \right\|_{L^2(B_{2\delta^*})} \sim \left\| \frac{F^2{\bm D}^{(1)}_{\tau, z} v }{|\tilde z \mp l\vec e_1| }\right\|_{L^2_{\{ |z_\pm| \le 2\delta^* \}}} 
\lesssim \|F^2 {\bm D}^{(1)}_{\tau, z} v(z_\pm(\tilde z)) \|_{\dot H^1(\RR^4)} \lesssim \| {\bm D}^{(2)}_{\tau, z} v \|_{L^2(\Gamma_{\tilde \tau})}.
\end{split} \label{eq: Hardy on B 2delta*}
\ee 
By picking $\frakc \ll \tilde C_{Mor}$, the coercivity \eqref{eq: energ Mora ener est 1} and boundedness \eqref{eq: energ Mora Mor est 1} yield \eqref{eqEMestSS1}; and the second line in \eqref{eq: energ Mora Mor est 2} bounded from above by $(2c)^{-1} \tilde \calE_\nu$, leading to \eqref{eqEMestSS2}.

\end{proof}

\subsection{High-frequency energy damping in Duhamel formulation}\label{sec52}

In this section, we consider the linear wave-type equation in self-similar coordinates $(\tau, z)$ 
\be 
  \left[ ( \pa_\tau + \Lambda_0) (\pa_\tau + \Lambda) - (\Delta + \sum_\pm V \tilde\PP_{{\rm loc};>L;\pm} ) \right] v = g \label{eqHighfreqlinearmodel}
\ee 
where the potential $V$ depending on the time-dependent parameter $\nu = \nu(\tilde \tau), a = a(\tilde \tau)$ is defined as 
\be 
 V(\tau, z) = 3 \left( \sum_\pm \sigma_\pm^{-1}  (W_{\nu, \pm a} \chi_{\rm out} )(z_\pm)\right)^2,\quad {\rm or} \quad 3 \left( \sum_\pm \pm \sigma_\pm^{-1}  (W_{\nu, \pm a} \chi_{\rm out} )(z_\pm)\right)^2
\ee 
which matches with \eqref{eqdefVnu} as the same-sign two-bubble case or \eqref{eqdefVnuoppo} as the opposite-sign two-bubble case; and the local high-frequency projection $\tilde\PP_{{\rm loc};>L;\pm}$ with $L \gg 1$ is defined as 
\be 
 \tilde\PP_{{\rm loc};>L;\pm}  = \sigma_\pm^{-1} \chi_{2\delta^*}(z_\pm) \PP_{> L; \pm} \circ \sigma_\pm. \label{eqPPlocLpm}
\ee

Our main result of this section is the following propagator estimate along the $\tilde \tau$-foliation.

\begin{proposition}[High-frequency energy damping]
\label{prophighfreqest}There exists $L_0 > 1$ such that the following holds.
    Let $[\tilde \tau_0, \tilde \tau_1] \subset \RR$, and $v$ as a distributional solution of \eqref{eqHighfreqlinearmodel} with the following assumptions on $v, g, \nu, L$:
    \begin{itemize}
    \item $(v, (\pa_\tau + \Lambda)v) \in C^0([\tilde \tau_0, \tilde \tau_1], \bm \calX_2(\Gamma_{\tilde \tau}))$, where $\bm \calX_2$ is defined in \eqref{eqdefbmcalX2space}; 
        \item $g \in L^1([\tilde \tau_0, \tilde \tau_1], H^1(\Gamma_{\tilde \tau}))$; 
        \item $\nu = \nu(\tilde \tau) \in C^\infty([\tilde \tau_0, \tilde \tau_1]) $ and $a = a(\tilde \tau) \in C^\infty([\tilde \tau_0, \tilde \tau_1])$ satisfy 
        \be 0 < \nu < \delta^*,\quad |\dot \nu|, |a|, |\dot a| \le \nu,\quad \forall \,\, \tilde \tau \in [\tilde \tau_0, \tilde \tau_1].  \label{eqassumpnu}
        \ee 
        \item $L \ge L_0$. 
    \end{itemize}
    Then we have the following estimate 
    \be \begin{split} 
     & \| \left(v, (\pa_\tau + \Lambda)v\right) \|_{\dtHt(\Gamma_{\tilde \tau}) \times \dot H^1(\Gamma_{\tilde \tau})} \le C_{\rm high} \bigg[ e^{-(\tilde \tau - \tilde \tau_0)/2} \| \left(v, (\pa_\tau + \Lambda)v\right) \|_{\dtHt(\Gamma_{\tilde \tau_0}) \times \dot H^1(\Gamma_{\tilde \tau_0})}\\
      & \qquad \qquad \qquad + \int_{\tilde \tau_0}^{\tilde \tau} e^{-(\tilde \tau - \tilde \tau')/2} \| g \|_{\dot H^1(\Gamma_{\tilde \tau'})} d\tilde \tau' \bigg],\qquad \forall \,\, \tilde \tau \in [\tilde \tau_0, \tilde \tau_1].
      \end{split} \label{eqhighfreqdecay}
    \ee 
    Here the adapted second-order norm $\dtHt$ is defined as $\| v \|_{\dtHt(\Gamma_{\tilde \tau})} := \| Fv \|_{\dot H^2(\Gamma_{\tilde \tau} )}$, and $C_{\rm high} > 0$ is independent of $v, g, \nu, a, L$. 
\end{proposition}

As preparation, we connect the $\dot{\tilde H}^2(\Gamma_{\tilde \tau})$ norm other Sobolev norms on $\Gamma_{\tilde \tau}$. For later usage, we also introduce $\dot{\tilde \HH}_\l^2(\Gamma_{\tilde \tau})$ 
norm with $\l \in (0, 1]$ as
\be 
\begin{split}
 \| f \|_{\dot{\tilde \HH}_\l^2(\Gamma_{\tilde \tau})}^2 := &\| F\tilde f(\tilde \tau,\cdot) \|_{\dot H^2(\RR^4)}^2 + \sum_\pm \left\||\cdot \mp l\vec e_1|^{-1} \nabla_{\tilde z} (F\tilde f(\tilde \tau,\cdot))\right\|_{L^2(\RR^4)}^2 \\
 & \quad + \sum_\pm  \left\| \tilde f(\tilde \tau,\cdot) (|\cdot \mp l\vec e_1|^2 \la \ln (|\cdot \mp l\vec e_1|\l^{-1})\ra )^{-1} \right\|_{L^2(\RR^4)}^2
 \end{split}
 \label{eqdefdotHHnu2normGamma}
 \ee
 where we denote $f(\tau, z) = \tilde f(\tilde \tau, \tilde z)$. We also denote $\dot{\tilde \HH}_1^2(\Gamma_{\tilde \tau}) =: \dot{\tilde \HH}^2(\Gamma_{\tilde \tau})$
 \begin{lemma}\label{lem:coer of dot tilde H2}
  For $f \in (\dot H^2 \cap \dot H^1)(\Gamma_{\tilde \tau})$, we have that 
  \begin{align}
       \| f \|_{\dot{\tilde H}^2(\Gamma_{\tilde \tau})} &\gtrsim \sum_\pm \left( \| f_\pm \|_{\dot H^2(B_{10 \delta^*})} + \| |z_\pm|^{-1} \nabla_{z_\pm} f_\pm \|_{L^2(B_{10 \delta^*})}\right), \label{eqcoerdottildeH21} \\
       \| f \|_{\dot{\tilde \HH}^2_\l(\Gamma_{\tilde \tau})} &\sim  \| f \|_{\dot{\tilde H}^2(\Gamma_{\tilde \tau})} + \l^{-2}\sum_\pm \| f_\pm \|_{L^2(B_{\l \delta^*})} \label{eqcoerdottildeH23}
         \end{align}
         where $f_\pm(\tau_\pm, z_\pm) := F f(\tilde \tau, \tilde z)$.
         Moreover, if $\PP_0 f_\pm = 0$ on $\{ |z_\pm| \le \delta^*\}$, then we have 
         \begin{align}
  \| f \|_{\dot{\tilde H}^2(\Gamma_{\tilde \tau})} \gtrsim  \| f_\pm \|_{\dot \HH_\l^2(B_{10 \delta^*})},  \quad 
  \| f \|_{\dot{\tilde H}^2(\Gamma_{\tilde \tau})} \sim  \| f \|_{\dot {\tilde \HH}_\l^2(\Gamma_{\tilde \tau})},\quad \forall\,\,\l \in (0, 1].\label{eqcoerdottildeH22} 
         \end{align}
 \end{lemma}
 
 \begin{proof}
     Noticing that on $\{ |z_\pm| \le 10\delta^* \}$, we have $F = \sigma_\pm$, $\tilde \tau = \tau_\pm$, and hence $Ff=f_+$ so that from \eqref{eqderivformula21} and \eqref{eqderivformula23}, 
\[  \nabla_{z_\pm} = \frac{\pa z}{\pa z_\pm} \nabla_{\tilde z} = \left( \begin{matrix}
    \sigma_\pm^2 & \mp \kappa \sigma_\pm (z')^\top \\ 0 & \sigma_\pm I_3
\end{matrix} \right) \nabla_{\tilde z},\quad {\rm on}\,\,\{ |z_\pm| \le 10 \delta^* \}.  \]
Hence from the invertibility and boundedness of this matrix, we have 
\begin{align*}
\| f \|_{\dot{\tilde H}^2(\RR^4)} \gtrsim \sum_\pm \left\| \left(\frac{\pa z}{\pa z_\pm}\nabla_{z_\pm}\right)^2 f_\pm \right\|_{L^2(B_{10\delta^*})} \gtrsim \sum_\pm \left( \| f_\pm\|_{\dot H^2(B_{10\delta^*})}  - C \| \nabla_{z_\pm} f_\pm\|_{L^2(B_{10\delta^*})} \right)
\end{align*}
Also from Hardy's inequality, 
\be \| f \|_{\dot{\tilde H}^2(\RR^4)} \gtrsim \| |z_\pm|^{-1} \nabla_{\tilde z} (Ff) \|_{L^2(B_1) }\gtrsim \| |\cdot|^{-1} \nabla_{z_\pm} f_\pm \|_{L^2(B_{10\delta^*})}. \label{eqlowercoerdotH2} \ee
These two inequalities imply \eqref{eqcoerdottildeH21}. 

For \eqref{eqcoerdottildeH23}, the $\gtrsim$ follows from the definition and the $\lesssim$ direction can be seen from the Hardy's inequality Hardy's inequality \eqref{eqhardy2} in Lemma \ref{lemHardyineq} rescaled by $\l \delta^*$ (noting that $\delta^* \sim 1$).

For \eqref{eqcoerdottildeH22}, the weighted $\dot H^1$ term is controlled from \eqref{eqlowercoerdotH2}. Next, we notice that 
\[ \| f \|_{\dot H^2(\Gamma_{\tilde \tau})} \gtrsim \| |\cdot|^{-1} \nabla_{z_\pm} f_\pm \|_{L^2(B_{\delta^*})} \gtrsim \| |\cdot|^{-2} f_\pm \|_{L^2(B_{\delta^*})} \gtrsim \l^{-2} \| f_\pm\|_{L^2(B_{\l \delta^*})}  \]
using Hardy's inequality and the non-existence of radial component $\PP_0 f_\pm$. The upper bound of the weighted $L^2$ norm in $\dot \HH^2_\l$ or $\dot{\tilde \HH}^2_\l$ is bounded through Hardy's inequality \eqref{eqhardy2} as above. 
 \end{proof}

The following inequality will be frequently used later. 
\begin{lemma}
    Given $\rho \in C^1(\RR^4)$ with $\rho \sim 1$ and $\nabla \rho \in C^0_c(\RR^4)$, then
\be 
 \| \nabla(\rho f) \|_{L^2(\RR^4)} \sim_\rho \|\nabla f \|_{L^2(\RR^4)},\quad \forall \,\,f \in \dot H^1(\RR^4).  \label{eqnormequivHardy}
\ee 
\end{lemma}
\begin{proof} Direct corollary from classical Hardy's inequality. 
\end{proof}

We are now in place to prove the main result of this section. 

\begin{proof}[Proof of Proposition \ref{prophighfreqest}]

  \mbox{}

  \underline{Step 1. Well-posedness of homogeneous evolution with potential.} Consider the homogeneous version of \eqref{eqHighfreqlinearmodel} sd 
\be   \left[ ( \pa_\tau + \Lambda_0) (\pa_\tau + \Lambda) - \Delta  \right] v = \left(\sum_\pm V \tilde\PP_{{\rm loc};>L;\pm} \right)v. \label{eqhomohighscalarv}  \ee 
We use the vector formulation: $\bm v = (v^{(1)}, v^{(2)}) = (v, (\pa_\tau + \Lambda)v)$, and $\tbv(\tilde \tau, \tilde z) = \bm v(\tau, z)$. 
By identifying this with \eqref{eqfreewaveSS}, we apply Corollary \ref{coroLWPlinearwaveGamma} to represent the solution $\tbv$ using the Duhamel formula \eqref{eqDuhamelformfree} as 
   \be 
 \tbv(\tilde \tau_1') = \tilde U_{\rm free}(\tilde \tau_1' - \tilde \tau_0') \tbv(\tilde \tau_0') + \int_{\tilde \tau_0'}^{\tilde \tau_1'}\tilde U_{\rm free}(\tilde \tau_1' - \tilde \tau') \left(\begin{array}{c}
     0  \\
     \frac{\frakc}{\frakc^2 - |\frakd|^2} (\sum_\pm V \tilde\PP_{{\rm loc};>L;\pm} \tilde v^{(1)} )( \tilde \tau') 
\end{array}\right) d\tilde \tau' \label{eqDuhamelformevopotential}
 \ee 
 for any $[\tilde \tau_0',\tilde \tau_1' ]\subset [\tilde \tau_0, \tilde \tau_1]$, where $\frakc, \frakd$ are defined as in \eqref{eqdeffrakcd}.

 The continuity of $\nu, a$ \eqref{eqassumpnu} indicate that $\nu(\tilde \tau) \sim 1$, $|a| \lesssim 1$ on the compact time interval $[\tilde \tau_0, \tilde \tau_1]$. Then the form of $V$ \eqref{eqdefVnu} and $C^\infty$-boundedness of $\frac{\frakc}{\frakc^2 - |\frakd|^2}$ from Lemma \ref{lemspacelikeSigmas} further imply the uniform boundedness of potential operator $\sup_{\tilde \tau \in [\tilde \tau_0, \tilde \tau_1]}\| \frac{\frakc}{\frakc^2 - |\frakd|^2} V \tilde\PP_{{\rm loc};>L;\pm}\|_{\bm \calX_2(\RR^4)} < \infty$ (depending on $\nu$ and $a$). 
 
 Hence, we can derive local well-posedness of \eqref{eqhomohighscalarv} on uniform small time intervals belonging to $[\tilde \tau_0, \tilde \tau_1]$ by solving \eqref{eqDuhamelformevopotential} through Banach fixed point theorem, which yields the well-posedness on any $[\tilde \tau_0',\tilde \tau_1' ]\subset [\tilde \tau_0, \tilde \tau_1]$. As a corollary, for any $[\tilde \tau_0', \tilde \tau_1'] \subset [\tilde \tau_0, \tilde \tau_1]$, we can define the solution map 
 \be 
  \tilde U(\tilde \tau_0', \tilde \tau_1'): \bm \calX_2(\RR^4) \to \bm \calX_2(\RR^4) \quad \tilde{\bm v}(\tilde \tau_0') \mapsto \tilde {\bm v}(\tilde \tau_1'),
 \ee 
 which are uniformly bounded 
 \be \sup_{[\tilde \tau_0', \tilde \tau_1'] \subset [\tilde \tau_0, \tilde \tau_1]} \| \tilde U(\tilde \tau_1', \tilde \tau_0') \|_{\bm \calX_2(\RR^4) \to \bm \calX_2(\RR^4)} < \infty. \label{eqlocalbddsolutionmap} \ee 
 
 \mbox{}
 
 \underline{Step 2. Energy damping for homogeneous evolution.} 
In this step, we will show that there exists $C_* > 0$ independent of $\nu$ such that
\be 
 \| \tilde U(\tilde \tau_0', \tilde \tau_1') \|_{\dot{\tilde H}^2(\RR^4) \times \dot H^1(\RR^4) \to \dot{\tilde H}^2(\RR^4) \times \dot H^1(\RR^4)} \le C_* e^{-(\tilde \tau_1' - \tilde \tau_0')/2},\quad \forall \,\,[\tilde \tau_0', \tilde \tau_1'] \subset [\tilde \tau_0, \tilde \tau_1]. \label{eqbddtildeUtau01}
\ee 
The proof is based on the energy-Morawetz estimate from Lemma \ref{lemenergyMora}. 

From the uniform boundedness \eqref{eqlocalbddsolutionmap} and a density argument, it suffices to consider $\tbv(\tilde \tau_0) \in C^\infty_c(\RR^4)$. With $V, \sigma_\pm, \chi_{2\delta^*}$ all smooth, by finite speed of propagation, the classical solution $\tbv \in C^\infty_c(\cup_{\tilde \tau \in [\tilde \tau_0',\tilde \tau_1']} \Gamma_{\tilde \tau} )$. 
Define the energy functional $\tilde \calE_\nu[v^{(1)} \big|_{\Gamma_{\tilde \nu}}]$ from Lemma \ref{lemenergyMora}. We claim the following two estimates 
\be
\begin{split}
   &\left\| | {\bm D}'^{(1)}_{\tau, z}( V \tilde\PP_{{\rm loc};>L;\pm} v^{(1)})|  \left( | {\bm D}^{(2)}_{\tau, z} v^{(1)}| + \sum_\pm \mathbbm{1}_{B_{2\delta^*}}(z_\pm) |z_\pm|^{-1} | {\bm D}^{(1)}_{\tau, z} v^{(1)}| \right)\right\|_{L^1(\Gamma_{\tilde \tau})} \\
   \lesssim &L^{-1} \int_{B_{\delta^*}}\frac{\nu}{(|z_\pm|+\nu)^2} \bigg( \frac{|{\bm D}^{(1)}_{\tau_\pm, z_\pm} v_\pm|^2}{|z_\pm|^2} +  | {\bm D}^{(2)}_{\tau_\pm, z_\pm} v_\pm|^2|
    \bigg) dz_\pm + L^{-1} \nu^2 \| {\bm D}^{(2)}_{\tau, z} v^{(1)} \|_{L^2(\Gamma_{\tilde \tau})}^2
    \end{split} \label{eqEMDuhamelclaim1} \ee
    and 
    \be
    \| {\bm D}^{(2)}_{\tau, z} v^{(1)} \|_{L^2(\Gamma_{\tilde \tau})} \sim \| \tbv(\tilde \tau)\|_{\dot{\tilde H}^2(\RR^4) \times \dot H^1(\RR^4)} \label{eqEMDuhamelclaim2} 
\ee
where the constants are independent of $\tbv(\tilde \tau_0), \nu$.
Then by taking $L_0 \gg 1$, \eqref{eqEMDuhamelclaim1} and \eqref{eqEMestSS1}-\eqref{eqEMestSS2} imply that $\pa_{\tilde \tau} \tilde \calE_{\nu} \le (-\frac 32 + O(L^{-1} \nu^2)) \tilde \calE_{\nu} \le -\tilde \calE_{\nu}$, and hence $\tilde \calE_\nu[v \big|_{\Gamma_{\tilde \tau_0'}}] \le e^{-(\tilde \tau - \tilde \tau_0')} \tilde \calE_\nu[v \big|_{\Gamma_{\tilde \tau_0'}}]$ for all $\tilde \tau \in [\tilde \tau_0', \tilde \tau_1']$. Thus \eqref{eqEMDuhamelclaim2} and \eqref{eqEMestSS1} concludes \eqref{eqbddtildeUtau01}. 

The rest of this step is devoted to proving these two estimates. 

\mbox{}

\underline{\textit{Step 2.1. Proof of \eqref{eqEMDuhamelclaim1}.}}

With $|a| \le \nu/2$ and the definition of $V$ \eqref{eqdefVnu}, we see 
$|V| + |\nu\pa_\nu V| \lesssim \nu^2 \sum_\pm (|z_\pm| + \nu)^{-4}$ and $|\nabla V| \lesssim \nu^2 \sum_\pm (|z_\pm| + \nu)^{-5}$.
Combined with the definition of $\tilde\PP_{{\rm loc};>L;\pm}$ \eqref{eqPPlocLpm}, the assumption on $\dot \nu, \dot a$, \eqref{eqassumpnu}, and the pointwise equivalence \eqref{eq: bm D vec equiv}, we compute 
\begin{align*}
&| {\bm D}'^{(1)}_{\tau, z}( V \tilde\PP_{{\rm loc};>L;\pm} v^{(1)})| \sim |{\bm D}'^{(1)}_{\tau_\pm, z_\pm}( V \chi_{2\delta^*}(z_\pm) \PP_{>L;\pm} v_\pm^{(1)})| \\
\lesssim& \Big( (|\dot \nu\pa_\nu V| + |\dot a \pa_1 V|) \chi_{2\delta^*}(z_\pm)| + \la z_\pm\ra|\nabla_{z_\pm}(V \chi_{2\delta^*}(z_\pm))| \Big) \cdot |\PP_{>L;\pm} v_\pm^{(1)}| \\
+& |V \chi_{2\delta^*}(z_\pm))| \cdot |{\bm D}'^{(1)}_{\tau_\pm, z_\pm} \PP_{>L;\pm}  v_\pm^{(1)}|\\
\lesssim& \mathbbm{1}_{B_{4\delta^*}}(z_\pm) \cdot \left[ \frac{\nu^2}{(|z_\pm|+\nu)^4}  |{\bm D}^{(1)}_{\tau_\pm, z_\pm} \PP_{>L;\pm}  v_\pm^{(1)}| + \frac{\nu^2}{(|z_\pm|+\nu)^5}  |\PP_{>L;\pm} v_\pm^{(1)}| \right].
\end{align*}
Next, we observe that the high frequency projection indicate $L^2$ coercivity (with $L > 1$)
\[ 
\begin{split} \int_{B_{\delta^*}} \frac{\nu| {\bm D}^{(2)}_{\tau_\pm, z_\pm} v_\pm^{(1)}|^2}{(|z_\pm| + \nu)^2} dz_\pm \gtrsim& L^2\int_{B_{\delta^*}} \frac{\nu}{(|z_\pm| + \nu)^2}\left[\frac{|\PP_{>L-1;\pm} {\bm D}^{(1)}_{\tau_\pm, z_\pm} v_\pm^{(1)}|^2}{|z_\pm|^2}+ \frac{|\PP_{>L;\pm} v_\pm^{(1)}|^2}{|z_\pm|^4}\right] dz_\pm, \\
\gtrsim &L^2 \left\| \frac{|z_\pm| + \nu}{\nu^\frac 12} | {\bm D}'^{(1)}_{\tau, z}( V \tilde\PP_{{\rm loc};>L;\pm} v^{(1)})|\right\|_{L^2(\{|z_\pm| \le \delta^*\})}^2
\end{split} \] 
thanks to the orthogonality between spherical classes and that ${\bm D}^{(1)}_{\tau_\pm, z_\pm}$ changes spherical classes by at most 1.
Similarly, 
 \[  
 \|  {\bm D}^{(2)}_{\tau_\pm, z_\pm} v_\pm^{(1)} \|_{L^2(B_{4\delta^*})}^2 \gtrsim L^2 \left[ \left\|{\bm D}^{(1)}_{\tau_\pm, z_\pm} \PP_{>L;\pm} v_\pm^{(1)} \right\|_{L^2(B_{4\delta^*})}^2 + \left\| \PP_{>L;\pm} v_\pm^{(1)}  \right\|_{L^2(B_{4\delta^*})}^2 \right].
 \]
 Then the proof of \eqref{eqEMDuhamelclaim1} follows from partitioning into $\{|z_\pm| \le \delta^* \}$ and $\{|z_\pm| \in [\delta^*, 4\delta^*] \}$  and applying Cauchy-Schwarz inequality, similar to the proof of \eqref{eq:est Vnu0 source}-\eqref{eq:est Vnu0 source2}.

 \mbox{} 

\underline{\textit{Step 2.2. Proof of \eqref{eqEMDuhamelclaim2}.}} As a preparation, we record an important conjugation relation
\be
  \frakc \nabla_{\tilde z} + \frakd \Lambda_{2-k, \tilde z} = \frakc F^{-k} \frakH \nabla_{\tilde z} \circ F^k,\quad \forall \,\,k\ge 0. \label{eqfrakcdHrelation}
\ee
Here $\frakc, \frakd$ and $\frakH$ are defined in \eqref{eqdeffrakcd} and \eqref{eqHessianbound1}. The proof of \eqref{eqfrakcdHrelation} is a direct computation which we omit. 

Towards \eqref{eqEMDuhamelclaim2}, we denote 
\be 
 \left( (\pa_{\tau} + \Lambda_0)(\pa_{\tau} + \Lambda_z)v^{(1)}, \nabla_z (\pa_\tau + \Lambda_z)v^{(1)}, \nabla_z^2  v^{(1)}\right) :=  (\iota, \bm \xi, \bm \calS),
\ee 
and in particular, $\tr \bm \calS = \Delta_z v^{(1)}$. 
We firstly show the following pointwise equivalence 
\be 
 |\iota| + |\bm \xi| + |\bm \calS| \sim |\frakd \iota + \frakc \bm \xi| + |\frakd \otimes \bm \xi + \frakc \bm \calS| + |\iota - \tr \bm \calS|. \label{eqequivbmDtauzv1}
\ee 
Indeed, the $\gtrsim$ direction is clear from the boundedness of $\frakc$ and $\frakd$. For $\lesssim$, we exploit 
\bee
   (\frakc^2 - |\frakd|^2) \iota &=& \frakc \tr  (\frakd \otimes \bm \xi + \frakc \bm \calS) - \frakd \cdot  (\frakd \iota + \frakc \bm \xi) + \frakc^2 (\iota - \tr \bm \calS) \\
(\frakc^2 - \frakd \frakd^\top) \bm \xi &=&  \frakc (\frakd \iota + \frakc \bm \xi) -\frakd (\frakd \cdot \bm \xi + \frakc \tr \bm \calS) - \frakc \frakd(\iota - \tr \bm \calS) \\
\bm \calS &=& \frakc^{-1} (\frakd \otimes \bm \xi + \frakc \bm \calS) -  \frakc^{-1} \frakd \otimes \bm \xi.
\eee 
and $\frakc^2 - |\frakd|^2 \sim 1$ from Lemma \ref{lemspacelikeSigmas} (so that $\frakc^2 I_4 - \frakd \frakd^\top$ is also invertible).

Now we claim the following norm equivalences 
\bea
  \|  \frakd \iota + \frakc \bm \xi  \|_{L^2(\Gamma_{\tilde \tau})} &\sim& \| \tilde v^{(2)} \|_{\dot H^1(\RR^4)}  \label{eq54normequiv1} \\
  \| \frakd \otimes \bm \xi + \frakc \bm \calS \|_{L^2(\Gamma_{\tilde \tau})} &\gtrsim& \| \tilde v^{(1)} \|_{\dot{\tilde H}^2(\RR^4)} - C\| \tilde v^{(2)} \|_{\dot H^1(\RR^4)},\label{eq54normequiv2} \\
  \| \frakd \otimes \bm \xi + \frakc \bm \calS \|_{L^2(\Gamma_{\tilde \tau})} &\lesssim& \| \tilde v^{(1)} \|_{\dot{\tilde H}^2(\RR^4)} + C\| \tilde v^{(2)} \|_{\dot H^1(\RR^4)},\label{eq54normequiv3} \\
    \| \iota - \tr \bm \calS \|_{L^2(\Gamma_{\tilde \tau})} &\lesssim& \| \tilde v^{(1)} \|_{\dot{\tilde H}^2(\RR^4)}\label{eq54normequiv4} 
\eea 
with some $C > 1$. These relations combined with \eqref{eqequivbmDtauzv1} imply the desired equivalence \eqref{eqEMDuhamelclaim2}. 

We firstly rewrite those terms in \eqref{eqequivbmDtauzv1} using the chain rule \eqref{eqderivformula5} and \eqref{eqderivformula7}, the scalar equation for $v^{(1)}$ \eqref{eqhomohighscalarv}, and that $(\pa_\tau + \Lambda_z) v^{(1)} = v^{(2)} = \tilde v^{(2)}$, $\bm \xi = (\pa_\tau + \Lambda_{0, z}) \nabla_z v^{(1)}$: 
\begin{align} 
\frakd \iota + \frakc \bm \xi &= \left[\frakd( \frakc \pa_{\tilde \tau} + \Lambda_{0, \tilde z}) + \frakc (\nabla_{\tilde z} - \frakd \pa_{\tilde \tau}) \right] \tilde v^{(2)} = ( \frakc \nabla_{\tilde z} + \frakd \Lambda_{0, \tilde z} ) \tilde v^{(2)},\label{eqiotaxicom1} \\
\frakd \otimes \bm \xi + \frakc \bm \calS 
 &
 = \left[\frakd( \frakc \pa_{\tilde \tau} + \Lambda_{0, \tilde z}) + \frakc (\nabla_{\tilde z} - \frakd \pa_{\tilde \tau}) \right] \otimes (\nabla_{\tilde z} - \frakd \pa_{\tilde \tau}) \tilde v^{(1)}
  \nonumber \\
&
 = ( \frakc \nabla_{\tilde z} + \frakd \Lambda_{0, \tilde z} ) \otimes (\nabla_{\tilde z} - \frakd \pa_{\tilde \tau}) \tilde v^{(1)}, 
 \label{eqiotaxicom2}\\
\iota - \tr \bm \calS &= \sum_\pm(V \tilde\PP_{{\rm loc};>L;\pm} v^{(1)}).
\end{align}

Next, \eqref{eq54normequiv1} easily follows from the expression \eqref{eqiotaxicom1} and estimating the norm by \eqref{eqfrakcdHrelation} and \eqref{eqnormequivHardy}, exploiting the smoothness, boundedness and invertibility of $F, \frakc, \frakH$ from Lemma \ref{lemspacelikeSigmas} and Lemma \ref{lemchangevariable2}. 
For \eqref{eq54normequiv2}-\eqref{eq54normequiv3}, we similarly use \eqref{eqfrakcdHrelation} and \eqref{eqnormequivHardy} to see
\begin{align*}
   \|\frakd \otimes \bm \xi + \frakc \bm \calS \|_{L^2(\Gamma_{\tilde \tau})} &\sim \| \nabla_{\tilde z} \otimes (F^2(\nabla_{\tilde z} - \frakd \pa_{\tilde \tau}) \tilde v^{(1)}) \|_{L^2(\RR^4)} \sim  \| \nabla_{\tilde z} \otimes (\frakc \nabla_{\tilde z} - \frakc \frakd \pa_{\tilde \tau}) \tilde v^{(1)} \|_{L^2(\RR^4)} \\
   \| \tilde v^{(1)} \|_{\dot{\tilde H}^2(\RR^4)} &\sim \| \nabla_{\tilde z} \otimes  \nabla_{\tilde z}(F \tilde v^{(1)})\|_{L^2(\RR^4)} \sim  \| \nabla_{\tilde z} \otimes (\frakc \nabla_{\tilde z} + \frakd \Lambda_{\tilde z}) \tilde v^{(1)}\|_{L^2(\RR^4)}
\end{align*}
Also noticing that by Hardy's inequality, 
\[    \| \tilde v^{(2)} \|_{\dot H^1(\RR^4)} = \| \nabla_{\tilde z} (\frakc \pa_{\tilde \tau} + \Lambda_{\tilde z}) \tilde v^{(1)} \|_{L^2(\RR^4)} \gtrsim \| \nabla_{\tilde z} \otimes  (\frakd (\frakc  \pa_{\tilde \tau} + \Lambda_{\tilde z}) \tilde v^{(1)} )\|_{L^2(\RR^4)}. \]
Then \eqref{eq54normequiv2}-\eqref{eq54normequiv3} are implied by $$\left| \| \nabla_{\tilde z} \otimes  (\frakc \nabla_{\tilde z} - \frakc \frakd \pa_{\tilde \tau}) \tilde v^{(1)} \|_{L^2(\RR^4)} -  \| \nabla_{\tilde z} \otimes  (\frakc \nabla_{\tilde z} + \frakd \Lambda_{\tilde z}) \tilde v^{(1)}\|_{L^2(\RR^4)} \right| \le \| \nabla_{\tilde z} \otimes  (\frakd (\frakc  \pa_{\tilde \tau} + \Lambda_{\tilde z}) \tilde v^{(1)} )\|_{L^2(\RR^4)}.$$
Lastly, we prove \eqref{eq54normequiv4} using \eqref{eqcoerdottildeH21} 
\[ \| \tilde v^{(1)} \|_{\dot{\tilde H}^2(\RR^4)} \gtrsim  \| v_\pm^{(1)}\|_{\dot H^2(B_{10\delta^*})}  \gtrsim   L^2 \| |z_\pm|^{-2} \PP_{> L; \pm} v_\pm^{(1)}\|_{L^2(B_{10\delta^*})} \gtrsim \| V \tilde\PP_{{\rm loc};>L;\pm} v^{(1)} \|_{L^2(\Gamma_{\tilde \tau})}. \] 
That concludes the proof of \eqref{eq54normequiv1}-\eqref{eq54normequiv4} and hence \eqref{eqEMDuhamelclaim2}.

 \mbox{}
 
 \underline{Step 3. End of proof.} 
 The inhomogeneous evolution \eqref{eqHighfreqlinearmodel} in the vector form in $\tbv$ variable becomes 
 \be 
\pa_{\tilde \tau} \tbv = \tilde \calM \tbv + \left(\begin{array}{c}
     0  \\
     \frac{\frakc}{\frakc^2 - |\frakd|^2} \sum_\pm V \tilde\PP_{{\rm loc};>L;\pm} \tilde v^{(1)}  
\end{array}\right) + \left(\begin{array}{c}
     0  \\
     \frac{\frakc}{\frakc^2 - |\frakd|^2} \tilde g   
\end{array}\right),\quad {\rm where}\,\, \tilde g(\tilde \tau, \tilde z) = g(\tau, z). \label{eqevotildebmv3}
 \ee 
 Using the homogeneous solution map $\tilde U(\tilde \tau_0, \tilde \tau_1)$, the solution $\tbv$ satisfies the Duhamel formula for $\tilde \tau \in [\tilde \tau_0, \tilde \tau_1]$
 \be
  \tbv(\tilde \tau) = \tilde U(\tilde \tau_0, \tilde \tau) \tbv(\tilde \tau_0) + \int^{\tilde \tau}_{\tilde \tau_0} \tilde U(\tilde \tau', \tilde \tau) \left(\begin{array}{c}
     0  \\
     \frac{\frakc}{\frakc^2 - |\frakd|^2} \tilde g(\tilde \tau') 
\end{array}\right) d\tilde \tau' \label{eqDuhamelformevopotential2}
 \ee 
 Now \eqref{eqhighfreqdecay} follows from applying the estimate \eqref{eqbddtildeUtau01} and noticing that $\| \tbv(\tilde \tau)\|_{\dot{\tilde H}^2 (\RR^4) \times \dot H^1(\RR^4)} = \| \bm v \|_{\dot{\tilde H}^2 (\Gamma_{\tilde \tau}) \times \dot H^1(\Gamma_{\tilde \tau})}$ and $\| \frac{\frakc}{\frakc^2 - |\frakd|^2} \tilde g (\tilde \tau) \|_{\dot H^1(\RR^4)} \sim \| g \|_{\dot H^1(\Gamma_{\tilde \tau})}$ using \eqref{eqnormequivHardy}. 
\end{proof}

\subsection{Pure energy estimates of first and second order} \label{sec:energy-first-and-second-order}

Lastly, we also record the pure energy estimate in $(\dot H^1 \times L^2)(\Gamma_{\tilde \tau})$ and $(\dot{\tilde \HH}^2 \times \dot H^1)(\Gamma_{\tilde \tau})$, which will be used respectively for exterior estimates in Section \ref{sec12.2} and self-similar propagation estimate in Section \ref{secSSprop}.
\begin{lemma}[Energy estimates on $\Gamma_{\tilde \tau}$] \label{lempureenergygeo}
    Let $[\tilde \tau_0, \tilde \tau_1] \in \RR$ and $\delta^*$ from \eqref{eqtiltedtimeLorentzzone}. Suppose $v, g \in C^\infty_c(\cup_{\tilde \tau \in[\tilde \tau_0,\tilde\tau_1]} \Gamma_{\tilde \tau})$ solving the self-similar wave equation \eqref{eqfreewaveSS}, and $u, f$ defined through \eqref{eqtxtauzlaw}. Define the first and second order energy functionals 
    \be 
    \calE^{(1)}[v \big|_{\Gamma_{\tilde \tau}}]  := \calE[u \big|_{\Sigma_{\tilde t}}], 
     \quad  \calE^{(2)}[v \big|_{\Gamma_{\tilde \tau}}]  := (-\tilde t)^2 \sum_{i = 1}^4 \calE[\pa_{\tilde x_i} u \big|_{\Sigma_{\tilde t}}],
    \ee 
    with $\calE$ from \eqref{eqenergyidentity01} and $\pa_{\tilde x_i} = \pa_{x_i} + B_i \pa_t$ from \eqref{eqfraktprop2} with $B_i$ as in \eqref{eqdeffrakcB}. Then 
        \begin{align}
 \calE^{(1)} &\sim \| (v, (\pa_\tau + \Lambda_z)v)\|_{(\dot H^1 \times L^2)(\Gamma_{\tilde \tau})}^2, \label{eqEestSS1} \\
 \calE^{(2)} &\lesssim  \| (v, (\pa_\tau + \Lambda_z)v)\|_{(\dot {\tilde H}^2 \times \dot H^1)(\Gamma_{\tilde \tau})}^2 + \| v \|_{H^1(\Gamma_{\tilde \tau} \cap B_1)}^2 \label{eqEestSS12} \\
\calE^{(2)} &\gtrsim \|  (v, (\pa_\tau + \Lambda_z)v)\|_{(\dot {\tilde H}^2 \times \dot H^1)(\Gamma_{\tilde \tau})}^2 - C\| v \|_{H^1(\Gamma_{\tilde \tau} \cap B_1)}^2 \label{eqEestSS13}
\end{align}
for some $C > 1$, 
and 
\begin{align}
    \pa_{\tilde \tau} \calE^{(1)} & \lesssim \left\| g  {\bm D}^{(1)}_{\tau, z} v\right\|_{L^1(\Gamma_{\tilde \tau})},\label{eqEestSS2} \\
    \pa_{\tilde \tau} \calE^{(2)} & \lesssim \|  (v, (\pa_\tau + \Lambda_z)v)\|_{(\dot {\tilde H}^2 \times \dot H^1)(\Gamma_{\tilde \tau})}^2 + \| v \|_{H^1(\Gamma_{\tilde \tau} \cap B_1)}^2 + \left\| g \right\|_{\dot H^1(\Gamma_{\tilde \tau})}^2  \label{eqEestSS22}
\end{align}

Moreover, if we assume additionally the following vanishing condition
\be 
  v\big|_{ \Gamma_{\tilde \tau} \cap \{|z_\pm| \le \delta^* \} } = 0,\quad \forall \,\,\tilde \tau \in [\tilde \tau_0, \tilde \tau_1], \label{eqvvanish}
\ee 
then can improve \eqref{eqEestSS12}, \eqref{eqEestSS13}, and \eqref{eqEestSS22} to be 
\begin{align}
\calE^{(2)} &\sim  \| (v, (\pa_\tau + \Lambda_z)v)\|_{(\dot {\tilde \HH}^2 \times \dot H^1)(\Gamma_{\tilde \tau})}^2, \label{eqEestSS12imp}  \\
 \pa_{\tilde \tau} \calE^{(2)} & \lesssim \calE^{(2)} + \left\| g \right\|_{\dot H^1(\Gamma_{\tilde \tau})}^2 \label{eqEestSS22imp}
\end{align} 
where the norm $\dot {\tilde \HH}^2(\Gamma_{\tilde \tau})$ is from \eqref{eqdefdotHHnu2normGamma}. 
\end{lemma}
\begin{remark}
    In contrast to the natural second-order energy $(-\tilde t)^2 \sum_{\mu = 0}^4 \calE[\pa_\mu u\big|_{\Sigma_{\tilde t}}]$, the $\calE^{(2)}$ above does not involving $\pa_{\tilde t}^2 u$ and $\pa_{\tilde t}f$, but this energy may grow exponentially. 
\end{remark}
\begin{proof}
\underline{1. First order energy.} 
 Applying the energy identities \eqref{eqenergyidentity02}-\eqref{eqenergyidentity03} and 
 \be \pa_{\tilde \tau} = (-\tilde t) \pa_{\tilde t},\quad \tilde t \sim t, \quad d\sigma_{\tilde t} = \sqrt{1-|B|^2} d\tilde x = (-\tilde t)^4 F^{-4} \frakc \sqrt{1-|B|^2} d\tilde z, \quad  
 \label{eqrescalingpackage}
 \ee
and $\sum_\mu |\pa_\mu u| \sim (-\tilde t)^{-2} | \bm D_{\tau, z}^{(1)} v|$ as in the proof of Lemma \ref{lemenergyMora} using 
 we can obtain \eqref{eqEestSS1} and \eqref{eqEestSS2}. 

 \mbox{}

 \underline{2. Second order energy.} 

 \underline{\textit{2.1. Coercivity of energy.}} 
 Denote $\tilde v(\tilde \tau, \tilde z) = v(\tau, z)$, and then $F\tilde v = (-\tilde t) u$. 
From \eqref{eqfraktprop2} and \eqref{eqHessianbound1} (with $\frakc, \frakH$ defined as in \eqref{eqdeffrakcH}, we have 
 \be 
    \nabla_{\tilde x} u = (-\tilde t)^{-1} F \frakH \nabla_{\tilde z} \left((-\tilde t)^{-1} F\tilde v\right) = (-\tilde t)^{-2} F \frakH \nabla_{\tilde z} (F \tilde v),
 \ee 
 and thereafter
 \begin{align*}
    \pa_{\tilde t} \nabla_{\tilde x} u &= (-\tilde t)^{-3} \left((-\tilde t)\pa_{\tilde t} + 2\right) \left( F \frakH \nabla_{\tilde z} (F \tilde v) \right)\\
    &= (-t)^{-3} \left(\pa_{\tilde \tau} + \frakc^{-1} \tilde z \cdot \nabla_{\tilde z}+ 2\right) \left( F \frakH \nabla_{\tilde z} (F \tilde v) \right) \\
    \nabla_{\tilde x}^2 u &= (-\tilde t)^{-3} (F \frakH \nabla_{\tilde z})^2(F\tilde v).
 \end{align*}
 Notice that $\sum_\mu |\pa_\mu u| \sim |\pa_{\tilde t} u | + |\nabla_{\tilde x} u|$ thanks to the invertibility of coefficient matrix in \eqref{eqfraktprop2}. We apply \eqref{eqenergyidentity03} and rescale to see
 \begin{align}
   \calE^{(2)} &\sim (-\tilde t)^2 \left( \| \pa_{\tilde t} \nabla_{\tilde x} u \|_{L^2(\RR^4_{\tilde x})}^2 + \| \nabla_{\tilde x}^2 u \|_{L^2(\RR^4_{\tilde x})}^2\right) \nonumber  \\
   &\sim \left\| \left(\pa_{\tilde \tau} + \frakc^{-1} \tilde z \cdot \nabla_{\tilde z}+ 2\right) \left( F \frakH \nabla_{\tilde z} (F \tilde v) \right) \right\|_{L^2(\RR^4_{\tilde z})}^2 + \left\| (F \frakH \nabla_{\tilde z})^2(F\tilde v) \right\|_{L^2(\RR^4_{\tilde z})}^2 \label{eqpureenergyequiv1}
 \end{align}
Since $F \sim 1$ and $\frakH$ is invertible and bounded from \eqref{eqpointwiseFest} and \eqref{eqdeffrakcH}, we can apply \eqref{eqnormequivHardy} to see 
\be \left\| (F \frakH \nabla_{\tilde z})^2(F\tilde v) \right\|_{L^2(\RR^4_{\tilde z})} \sim \| \nabla_{\tilde z}^2 (F\tilde v) \|_{L^2(\RR^4_{\tilde z})} = \| v \|_{\dot{\tilde H}^2(\Gamma_{\tilde \tau})}.  \label{eqpureenergyequiv2} \ee 

 For the first term, we recall $\pa_\tau + \Lambda_{2-k, z} = \frakc \pa_{\tilde \tau} + \Lambda_{2-k, \tilde z}$ from \eqref{eqderivformula7}, and noticing that 
 $[\tilde z \cdot \nabla_{\tilde z}, \nabla_{\tilde z}] = -\nabla_{\tilde z}$, we can decompose the first term as 
\begin{align*}
     \left(\pa_{\tilde \tau} + \frakc^{-1} \tilde z \cdot \nabla_{\tilde z}+ 2 \right) \left( F \frakH \nabla_{\tilde z} (F \tilde v) \right) 
     =F \frakH \nabla_{\tilde z} \left( F \frakc^{-1} (\frakc \pa_{\tilde \tau} + \Lambda_{\tilde z})\tilde v\right) + \calR
\end{align*}
with residual
\begin{align*}
    \calR = &2(\frakc^{-1} - 1)\tilde z \cdot \nabla_{\tilde z} \left( F \frakH \nabla_{\tilde z} (F \tilde v) \right) + \left(\tilde z \cdot \nabla_{\tilde z} (F \frakH)\right) (\nabla_{\tilde z}(F\tilde v)) \\
    + &F \frakH \nabla_{\tilde z} \left((1 - \frakc^{-1}) \Lambda_{\tilde z}(F \tilde v)\right) + F \frakH \nabla_{\tilde z} \left( \frakc^{-1} (\tilde z \cdot \nabla_{\tilde z} F) \tilde v\right).
\end{align*}
Since $\supp \nabla F \subset B_1$, from the definition of $\frakc, \frakH$, we find that $\supp \calR \subset B_1$ and then easy to bound by 
\bee
  \| \calR \|_{L^2(\RR^4_{\tilde z})} \lesssim \| v \|_{\dot{\tilde H}^2(\Gamma_{\tilde \tau})} + \| v \|_{H^1(\Gamma_{\tilde \tau} \cap B^1)},
\eee
and the main term is bounded (again using \eqref{eqnormequivHardy})
  \bee \left\|F \frakH \nabla_{\tilde z} \left( F \frakc^{-1} (\frakc \pa_{\tilde \tau} + \Lambda_{\tilde z})\tilde v\right)  \right\|_{L^2(\RR^4_{\tilde z})} \sim \| \nabla_{\tilde z} ( (\frakc \pa_{\tilde \tau} + \Lambda_{\tilde z})\tilde v) \|_{L^2(\RR^4_{\tilde z})} = \| (\pa_\tau + \Lambda_z) v \|_{\dot H^1(\Gamma_{\tilde \tau})}. 
  \eee
  Combining these estimates gives the control of the first term in \eqref{eqpureenergyequiv1}: for some $C_1 > 0$, we have
  \be
  \begin{split}
 & \| (\pa_\tau + \Lambda_z) v \|_{\dot H^1(\Gamma_{\tilde \tau})} - C_1 \left( \| v \|_{\dot{\tilde H}^2(\Gamma_{\tilde \tau})} + \| v \|_{H^1(\Gamma_{\tilde \tau} \cap B^1)} \right) \\
  \lesssim & \left\| \left(\pa_{\tilde \tau} + \frakc^{-1} \tilde z \cdot \nabla_{\tilde z}+ 2\right) \left( F \frakH \nabla_{\tilde z} (F \tilde v) \right) \right\|_{L^2(\RR^4_{\tilde z})} \\
 \lesssim &\| (\pa_\tau + \Lambda_z) v \|_{\dot H^1(\Gamma_{\tilde \tau})} + \left( \| v \|_{\dot{\tilde H}^2(\Gamma_{\tilde \tau})} + \| v \|_{H^1(\Gamma_{\tilde \tau} \cap B^1)} \right) 
\end{split} 
\label{eqpureenergyequiv3}
  \ee 
  Finally \eqref{eqpureenergyequiv1}, \eqref{eqpureenergyequiv2} and \eqref{eqpureenergyequiv3} imply \eqref{eqEestSS12}-\eqref{eqEestSS13}. 

  \mbox{}

  \underline{\textit{2.2. Evolution of $\nabla_{\tilde x} u$.}} Next, we claim the following wave equation of $\nabla_{\tilde x} u$ in the original coordinate:
  \be
  \begin{split} 
  \Box  (\pa_{\tilde x_i} u) &= -\pa_{\tilde x_i} f + (-\tilde t)^{-1} \eta_i^{(0)}(\tilde z) f \\
  & + (-\tilde t)^{-1} \left[ \eta_i^{(1)} (\tilde z) \Delta_{\tilde x} u + \bm \eta_i^{(2)} (\tilde z) \cdot \nabla_{\tilde x_i} \pa_{\tilde t} u  \right] + (-\tilde t)^{-2} \eta_i^{(3)} \pa_{\tilde t} u 
  \end{split} \label{eqwaveeqnablatildexu}
  \ee
  where $\bm \eta^{(2)}_i = (\eta_{ij}^{(2)})_{1 \le j \le 4}$, and $\eta_i^{(0)}, \eta_i^{(1)}, \eta_{ij}^{(2)}, \eta_i^{(3)}, \eta_i^{(4)}$ are all functions of $\tilde z$ in $C^\infty_c(B_1)$.

  Indeed, we have 
  \be    \Box  (\pa_{\tilde x_i} u)= -\pa_{\tilde x_i} f + [\Box, \pa_{\tilde x_i}] u, \label{eqfreewavetildexiu} \ee
  and it suffices to compute this commutator. 

 We first compute the derivative applying to self-similar functions: For a smooth function $\rho = \rho(\tilde z) = \rho(z)$ and any $k \ge 0$, we can compute by $z = x/(-t)$ that
  \begin{align}
    \pa_t \left((-t)^{-k} \rho(z)\right)& = (-t)^{-k-1} (\Lambda_{2-k} f)(z), \\ 
    \nabla_x \left((-t)^{-k} \rho(z)\right) &= (-t)^{-k-1} (\nabla f)(z),
  \end{align}
  and thereafter with $\pa_{\tilde t} = (\frakc F)^{-1} \pa_t$, $\nabla_{\tilde x} = \bm B \pa_t + \nabla_x$ from \eqref{eqfraktprop2}, we have 
  \begin{align}
\pa_{\tilde t} \left((-t)^{-k} \rho(z)\right) =& (-t)^{-k-1} ((\frakc F)^{-1} \Lambda_{2-k} f)(z), \\
\nabla_{\tilde x} \left((-t)^{-k} \rho(z)\right) =& (-t)^{-k-1} (\bm B \Lambda_{2-k} f + \nabla f)(z).
  \end{align}

 Using the change of variable formulas \eqref{eqfraktprop2}, \eqref{eqHessianbound1}, and the computations above, we compute\footnote{Here all coefficient functions $\frakc, F, \bm B, \tilde \eta^{(0)}$ has argument $z$, which we omit.} 
  \begin{align*}
      \pa_t^2 &= (\frakc F \pa_{\tilde t})^2 = (\frakc F)^2 \pa_{\tilde t}^2 + (-t)^{-1} (\Lambda_2 (\frakc F)) \pa_{\tilde t}\\
      \pa_t \nabla_x &= (\frakc F)\pa_{\tilde t} \left( \nabla_{\tilde x} - \nabla F \pa_{\tilde t} \right) = \frakc F \pa_{\tilde t} \nabla_{\tilde x} - \frakc F \nabla F \pa_{\tilde t}^2 + (-t)^{-1} (\Lambda_2 \nabla F) \pa_{\tilde t} \\
      \Delta_x &= (\nabla_{\tilde x} - \nabla F \pa_{\tilde t}) \cdot (\nabla_{\tilde x} - \nabla F \pa_{\tilde t})\\
       &= \Delta_{\tilde x} - 2\nabla F \cdot \nabla_{\tilde x} \pa_{\tilde t} + |\nabla F|^2 \pa_{\tilde t}^2 + (-t)^{-1} \tilde \eta^{(0)}\pa_{\tilde t}
  \end{align*}
where $\tilde \eta^{(0)} = (\nabla -\bm B \Lambda_2 )\cdot \nabla F + (\frakc F)^{-1}\nabla F \cdot \Lambda_2 \nabla F \in C^\infty_c(B_1)$. 
This allows us to reformulate the wave equation \eqref{eqfreewave} in $(\tilde t, \tilde x)$-coordinate as 
\be 
  \left[ -(\frakc F)^2 \pa_{\tilde t}^2 - 2\nabla F \cdot \nabla_{\tilde x} \pa_{\tilde t} + \Delta_{\tilde x} + (-t)^{-1} \left( |\nabla F|^2 - \Lambda_2 (\frakc F) + \tilde \eta^{(0)} \right)(z) \pa_{\tilde t}\right] u = -f \label{eqfreewavetildetx}
\ee 

Now we are in place to compute the commutator in \eqref{eqfreewavetildexiu}:
\begin{align*}
   & [\Box, \pa_{\tilde x_i}]u = [\Box, B_i]\pa_t u - 2\pa_t B_i \pa_t^2 u + 2\nabla_x B_i \cdot \pa_t \nabla_x u \\
    =& (-t)^{-2} (-\Lambda \Lambda_2 B_i + \Delta B_i) \frakc F \pa_{\tilde t} u - 2(-t)^{-1} (\Lambda_2 B_i) \left( (\frakc F)^2 \pa_{\tilde t}^2 u + (-t)^{-1} (\Lambda_2 (\frakc F)) \pa_{\tilde t} u \right) \\
    +& 2(-t)^{-1} (\nabla B_i) \cdot \left( \frakc F \pa_{\tilde t} \nabla_{\tilde x} u - \frakc F \nabla F \pa_{\tilde t}^2 u + (-t)^{-1} (\Lambda_2 \nabla F) \pa_{\tilde t} u \right) \\
    =& (-\tilde t)^{-2} F^2 \left[] (-\Lambda \Lambda_2 B_i + \Delta B_i) \frakc F - 2(\Lambda_2 B_i) (\Lambda_2 (\frakc F)) + 2(\nabla B_i) \cdot  (\Lambda_2 \nabla F) \right] \pa_{\tilde t} u \\
    +& (-\tilde t)^{-1} F \left[-2 (\Lambda_2 B_i)  (\frakc F)^2 - (\nabla B_i) \cdot (\frakc F \nabla F) \right] \pa_{\tilde t}^2 u \\
    +& (-\tilde t)^{-1} F \left( 2\frakc F \nabla B_i \right)\cdot \pa_{\tilde t}\nabla_{\tilde x} u 
\end{align*}
Notice that the coefficient before $\pa_{\tilde t}u, 
\pa_{\tilde t}^2u, \pa_{\tilde t} \nabla_{\tilde x} u$ are all $C^\infty_c(B_1)$ functions because it involves at least one derivative on $F$. With $\frakc F \sim 1$, we can apply \eqref{eqfreewavetildetx} to eliminate the $\pa_{\tilde t}^2 u$ term by introducing $\Delta_{\tilde x} u, \pa_{\tilde t}\nabla_{\tilde x} u, \pa_{\tilde t}u$ and $f$, resulting in  \eqref{eqwaveeqnablatildexu}. 

\mbox{}

\underline{\textit{2.3. Time derivative of energy.}} Lastly, we bound $\pa_{\tilde \tau}\calE^{(2)}$ to obtain \eqref{eqEestSS22}. Using the energy identity \eqref{eqenergyidentity02} and the scaling computations, we find 
\begin{align*} \pa_{\tilde \tau} \calE^{(2)} + 2\calE^{(2)} =& (-\tilde t)^3 \sum_{i=1}^4 \int_{\Sigma_{\tilde t}} \frac{-\Box (\pa_{\tilde x_i}u)  \cdot  \pa_t \pa_{\tilde x_i}u}{\sqrt{1-|\bm B|^2}} \bigg|_{\Sigma_{\tilde t}} d\sigma_{\tilde t} \\
\lesssim&  (-\tilde t)^3 \|\Box (\nabla_{\tilde x}u)\|_{L^2(\RR^4_{\tilde x})}  \| \pa_t \nabla_{\tilde x} u \|_{L^2(\RR^4_{\tilde x})}.
\end{align*}
Similar to the computations of $\calE^{(2)}$ in Step 2.1 and recalling \eqref{eqfraktprop2}, we can evaluate 
\begin{align*}
    \| \pa_t \nabla_{\tilde x} u \|_{L^2(\RR^4_{\tilde x})} \lesssim \| \pa_{\tilde t}\nabla_{\tilde x} u \|_{L^2(\RR^4_{\tilde x})} \lesssim (-\tilde t)^{-1} \left(  \|  (v, (\pa_\tau + \Lambda_z)v)\|_{(\dot {\tilde H}^2 \times \dot H^1)(\Gamma_{\tilde \tau})} + \| v \|_{H^1(\Gamma_{\tilde \tau} \cap B_1)} \right).
\end{align*}
Notice that since $\tilde z = \frac{\tilde x}{-t} \sim \frac{\tilde x}{-\tilde t}$, we have $\{ |\tilde z| \le 1 \} \subset \{ |\tilde x| \le C(-\tilde t)\}$ for some $C > 0$. 
With the expansion \eqref{eqwaveeqnablatildexu} and $f= (-t)^{-3} g$, we can similarly evaluate 
\begin{align*}
     \|\Box (\nabla_{\tilde x}u)\|_{L^2(\RR^4_{\tilde x})} &\lesssim \| \nabla_{\tilde x} f \|_{L^2(\RR^4_{\tilde x})}  + (-\tilde t)^{-1} \left( \| \Delta_{\tilde x} u \|_{L^2(\RR^4_{\tilde x})} + \| \pa_{\tilde t}\nabla_{\tilde x} u \|_{L^2(\RR^4_{\tilde x})}\right)   \\
     & + (-\tilde t)^{-1}  \| \mathbbm{1}_{B_{C(-\tilde t)}} f \|_{L^2(\RR^4_{\tilde x})} + (-\tilde t)^{-2} \| \mathbbm{1}_{B_{C(-\tilde t)}} \pa_{\tilde t} u \|_{L^2(\RR^4_{\tilde x})} \\
     &\lesssim (-\tilde t)^{-2} \left( \| g \|_{\dot H^1(\Gamma_{\tilde \tau})} + \|  (v, (\pa_\tau + \Lambda_z)v)\|_{(\dot {\tilde H}^2 \times \dot H^1)(\Gamma_{\tilde \tau})} + \| v \|_{H^1(\Gamma_{\tilde \tau} \cap B_1)}  \right) 
\end{align*}
where the lower order terms in the second line are absorbed into the first line by Hardy's inequality. Combining these inequalities yields \eqref{eqEestSS22}. 

\underline{\textit{2.4. Norm equivalence assuming the vanishing condition.}} Lastly, the vanishing condition \eqref{eqvvanish} clearly implies the vanishing of radial component as required in Lemma \ref{lem:coer of dot tilde H2}, and hence \eqref{eqcoerdottildeH22} implies $\| v \|_{\dot{\tilde H}^2(\Gamma_{\tilde \tau})} \sim \| v \|_{\dot{\tilde \HH}^2(\Gamma_{\tilde \tau})}$. 

Noticing that the first term in \eqref{eqpureenergyequiv1} is positive definite, we can apply \eqref{eqpureenergyequiv1}, \eqref{eqpureenergyequiv2}, and \eqref{eqpureenergyequiv3} to show for any $c \in [0, 1]$, 
\begin{align*}
    \calE^{(2)} \gtrsim & \left\| (F \frakH \nabla_{\tilde z})^2(F\tilde v) \right\|_{L^2(\RR^4_{\tilde z})}^2 +  c^2 \left\| \left(\pa_{\tilde \tau} + \frakc^{-1} \tilde z \cdot \nabla_{\tilde z}+ 2\right) \left( F \frakH \nabla_{\tilde z} (F \tilde v) \right) \right\|_{L^2(\RR^4_{\tilde z})}^2 \\
    \gtrsim & C_2 \| v \|_{\dot{\tilde H}^2(\Gamma_{\tilde \tau})}^2 + c^2 \left[\| (\pa_\tau + \Lambda_z) v \|_{\dot H^1(\Gamma_{\tilde \tau})} - C_1 \left( \| v \|_{\dot{\tilde H}^2(\Gamma_{\tilde \tau})} + \| v \|_{H^1(\Gamma_{\tilde \tau} \cap B^1)} \right) \right]^2
\end{align*}
with $C_1, C_2 > 0$. Hence by choosing $0 < c \ll 1$, we can absorb the negative part and obtain the lower bound in \eqref{eqEestSS12imp}. The upper bound of \eqref{eqEestSS12imp} is exactly \eqref{eqEestSS12}, and finally \eqref{eqEestSS22imp} is derived from \eqref{eqEestSS22} and \eqref{eqEestSS12imp}.

\end{proof}

\section{Low-frequency estimate: I. linear corrected energy} \label{sec:low energy linear}

In this section, we consider the linear vectorial evolution
\be \pa_\tau \bm v = \calM_{\nu, a} \bm v + \bm g, \label{eqlinearcalMnuevo}
\ee
where $\bm v = \bm v(\tau, z)$, $\bm g = \bm g(\tau, z)$, $\nu = \nu(\tau), a = a(\tau)$, and the linear operator is 
\be
\mathcal M_{\nu, a} = \begin{pmatrix} -\Lambda & 1 \\ -H_{0, \nu, a} & -\Lambda_0 \end{pmatrix}, \qquad H_{0, \nu, a} = -\Delta - V^{(0)}_{\nu, a},\quad V_{\nu, a}^{(0)} = 3W_{\nu, a}^2. \label{eq:defcalMnu}
\ee
We also define the $\dot \HH_\l^2(\calO)$ and $\dot \HH^2(\calO)$ norms for $\l > 0$ and $\calO \subset \RR^4$ as 
    \be
    \begin{split}
 \| f \|_{\dot \HH_\l^2(\calO)}^2 &:= \| f \|_{\dot H^2(\calO)}^2 + \left\||x|^{-1} \nabla f \right\|_{L^2(\calO)}^2 + \left\| f (|x|^2 \la \ln |x/\l |\ra )^{-1} \right\|_{L^2(\calO)}^2 \\
 \| f \|_{\HH_\l^2(\calO)}^2 &:= \| f \|_{\dot \HH_\l^2(\calO)}^2 + \| f \|_{L^2(\calO)}^2.
 \end{split}
 \label{eqdefdotHHnu2norm}
    \ee 
 It is a rescaling of the $\l = 1$ case: denote $\dot \HH_1^2(\RR^4) = \dot \HH^2(\RR^4)$, then 
 \be  \|  f (\l^{-1} \cdot)  \|_{\dot \HH_\l^2(\RR^4)}^2 = \| f \|_{\dot \HH^2(\RR^4)}^2. \label{eqrescalingdotHH2norm} \ee 
 Similar to \eqref{eqcoerdottildeH23} for $\dot{\tilde \HH}^2_\l$, the Hardy's inequalities \eqref{eqhardy1}-\eqref{eqhardy2} from Lemma \ref{lemHardyineq} after rescaling implies an useful equivalence: 
 \be 
    \| f \|_{\dot \HH^2_\l(\RR^4)} \sim \| f \|_{\dot H^2(\RR^4)} + \l^{-2} \| f \|_{L^2(B_\l)},\quad \forall \,\, \l \in (0, 1]; \label{eqequivalenceHH2norm}
 \ee 
 and further using rescaled \eqref{eqhardy3}, we have a local $L^2$ bound stronger than the last term of \eqref{eqdefdotHHnu2norm}: 
 \be  
 R^{-2} \| f \|_{L^2(B_{2R} - B_R)} \lesssim  |\ln (R/\l)| \| f \|_{\dot \HH^2_\l},\qquad  {\rm for} \,\, R \in (0, 1/2), \,\, \l \in (0, R/2). \label{eq:HH2norm local L2}
 \ee

Recall $\calX_2$ from \eqref{eqdefbmcalX2space} which ensures the linear well-posedness theory as Corollary \ref{coroLWPlinearwaveSigma}. The main result is the following linear corrected energy estimate. 
\begin{proposition}[Linear corrected energy estimate]\label{proplinearcorenergyest}
  Let $[\tau_0, \tau_1] \subset \RR$, $\bm v \in C^1([\tau_0, \tau_1], \calX_2(\RR^4))$, $g \in C^0([\tau_0, \tau_1], \calX_2(\RR^4))$ and $\nu, a \in C^1([\tau_0, \tau_1])$ satisfying the equation \eqref{eqlinearcalMnuevo} on $[\tau_0, \tau_1] \times \RR^4$ and 
  \[ 0 < \nu < 1,\quad |a| \le \nu,\quad {\rm \forall}\,\,\tau \in [\tau_0, \tau_1]. \] 
  Define the corrected energy functional as 
  \be
    \calE_{\rm cor}[\bm v(\tau)] = \frac 12 \left( \bm v, \begin{pmatrix} H_{0,\nu,a}^2 & -\Lambda_0 V_{\nu, a}^{(0)} \\ -\Lambda_0 V_{\nu, a}^{(0)} & H_{0,\nu,a} \end{pmatrix} \bm v \right)  \label{eqdeflinearcorenergy}
  \ee
  Then the following holds 
  \begin{enumerate}
   \item {\rm Energy identity:} 
   \be 
\begin{split}
    \pa_\tau \calE_{\rm cor} =-\calE_{\rm damp} + \left( \bm v, \begin{pmatrix} H_{0,\nu,a}^2 & -\Lambda_0 V_{\nu, a}^{(0)} \\ -\Lambda_0 V_{\nu, a}^{(0)} & H_{0,\nu,a} \end{pmatrix} \bm g \right)
\end{split} \label{eqlinenergyidentitylowfreq}
   \ee
   where 
   \be 
   \begin{split}
\calE_{\rm damp}& = \left( \bm v, \begin{pmatrix} H_{0,\nu,a}^2 & \frac 12 \Lambda \Lambda_0 V_{\nu, a}^{(0)} \\ \frac 12 \Lambda \Lambda_0 V_{\nu, a}^{(0)} & \bar H_{0,\nu,a} \end{pmatrix} \bm v \right) -\frac{\dot a}{2}\left( \bm v,  \begin{pmatrix}\{ H_{0,\nu,a}, \pa_1 V_{\nu, a}^{(0)}\} & \Lambda_0 \pa_1 V_{\nu, a}^{(0)} \\ \Lambda_0 \pa_1 V_{\nu, a}^{(0)} & \pa_1 V_{\nu, a}^{(0)} \end{pmatrix} \bm v \right)
\\
 & - \frac{\dot \nu}{2\nu} \left( \bm v, \begin{pmatrix}\{ H_{0,\nu,a}, (\Lambda_0-a\pa_1) V_{\nu, a}^{(0)}\} & \Lambda_0 (\Lambda_0-a\pa_1) V_{\nu, a}^{(0)} \\ \Lambda_0 (\Lambda_0-a\pa_1) V_{\nu, a}^{(0)} & (\Lambda_0-a\pa_1) V_{\nu, a}^{(0)} \end{pmatrix} \bm v \right)
\end{split}
   \ee 
   with anti-commutator $\{ \calA, \calB\} := \calA \calB + \calB \calA$, and 
   \be 
\bar H_{0,\nu,a} = -\Delta + \left( \frac 12 \Lambda_2 + \Lambda_0\right) V_{\nu, a}^{(0)} = -\Delta + 6W_{\nu, a}^2 + 9 (z \cdot \nabla W_{\nu, a}) W_{\nu, a}.
   \ee 
   \item {\rm Estimates of $\calE_{\rm cor}$ and $\calE_{\rm damp}$:} Let $M \ge \max \{ M_1, M_2\}$ from Lemma \ref{lemcoerH0} and Remark \ref{rmkcoerdamp}, and $\{\Phi_j\}_{0 \le j \le 4}$ defined as in \eqref{eqdefPhiPsi0}. There exists $c_{0*}, c_{1*}, C_{0*} > 0$ independent of $M, \nu$ such that 
   \begin{align}
   \calE_{\rm cor} \le &(C_{0*} + \nu)\| \bm v\|_{(\dot \HH_\nu^2 \times \dot H^1)(\RR^4)}^2 \label{eqlowfreqenergyest1} \\
   \begin{split}
   \calE_{\rm cor} \ge & (c_{0*} |\ln M|^{-3} - c_{0*}^{-1} \nu) \| \bm v\|_{(\dot \HH_\nu^2 \times \dot H^1)(\RR^4)}^2 - c_{0*}^{-1}|\ln M|^3 \nu^{-6} \sum_{j = 0}^4 \left(v^{(1)}, (\Phi_j \chi_M)_{\nu,a}\right)^2  \\
   &\qquad - c_{0*}^{-1} |\ln M|^3 \nu^{-4} \left[ ( v^{(2)}, (\varphi_H \chi_{\nu^{-1/2}})_{\nu,a} )^2 + \sum_{j = 0}^4 \left( v^{(2)}, (\Phi_j \chi_M)_{\nu,a}\right)^2 \right] 
   \end{split} \label{eqlowfreqenergyest2} \\
   \begin{split}
   \calE_{\rm damp} \ge & \left(c_{1*}|\ln M|^{-3}- c_{1*}^{-1}( \nu +(|\dot \nu|+|a|+|\dot a|)\nu^{-1})\right) \| \bm v\|_{(\dot \HH_\nu^2 \times \dot H^1)(\RR^4)}^2 \\
   & \qquad - c_{1*}^{-1} |\ln M|^3  \nu^{-6} \sum_{j = 0}^4 \left(v^{(1)}, (\Phi_j \chi_M)_{\nu,a}\right)^2  \\
   &\qquad - c_{1*}^{-1} |\ln M|^3 \nu^{-4} \left[ ( v^{(2)}, (\varphi_H \chi_{\nu^{-1/2}})_{\nu,a} )^2 +\sum_{j = 0}^4  \left( v^{(2)}, (\Phi_j \chi_M)_{\nu,a}\right)^2 \right] 
   \end{split} \label{eqlowfreqenergyest3} 
   \end{align}
  \end{enumerate}
\end{proposition}

\begin{proof}
    (1) Notice that the linear matrix operator in $\calE_{\rm cor}$ is self-adjoint, and that 
    \begin{align*}
        \pa_\tau H_{0,\nu,a} &= -\pa_\tau V_{\nu, a}^{(0)} = \frac{\dot \nu}{\nu}(\Lambda_0 -a\pa_1) V_{\nu, a}^{(0)} + \dot a \pa_1 V_{\nu, a}^{(0)}, \\
        \pa_\tau (\Lambda_0 V_{\nu, a}^{(0)}) &= \Lambda_0 \pa_\tau V_{\nu, a}^{(0)} = -\frac{\dot \nu}{\nu}\Lambda_0(\Lambda_0 -a\pa_1) V_{\nu, a}^{(0)} - \dot a \Lambda_0 \pa_1 V_{\nu, a}^{(0)}. 
    \end{align*}
 The identity \eqref{eqlinenergyidentitylowfreq} reduces to check 
 \be 
 \begin{split}
     &\frac 12 \left(\bm v, \left[ \left( \begin{array}{cc}
       H_{0,\nu,a}^2  & -\Lambda_0 V_{\nu, a}^{(0)} \\
       -\Lambda_0 V_{\nu, a}^{(0)} & H_{0,\nu,a}
    \end{array}\right) \calM_{\nu,a} +  \calM_{\nu,a} ^* \left( \begin{array}{cc}
       H_{0,\nu,a}^2  & -\Lambda_0 V_{\nu, a}^{(0)} \\
       -\Lambda_0 V_{\nu, a}^{(0)} & H_{0,\nu,a}
    \end{array}\right) \right]  \bm v \right) \\
    =& -\left(\bm v, \left( \begin{array}{cc}
       H_{0,\nu,a}^2  & \frac 12 \Lambda \Lambda_0 V_{\nu, a}^{(0)} \\
       \frac 12 \Lambda \Lambda_0 V_{\nu, a}^{(0)}  & \bar H_{0,\nu,a}
    \end{array}\right) \bm v \right) 
    \end{split} \label{eqdefcorrenergy1}
    \ee
    Indeed, with $\Lambda_0^* = -\Lambda_0$, $\Lambda^* = -\Lambda_0 - 1$, we compute
    \bee
 && \left( \begin{array}{cc}
       H_{0,\nu,a}^2  &  \\
       & H_{0,\nu,a}
    \end{array}\right) \calM_{\nu,a} +  \calM_{\nu,a} ^* \left( \begin{array}{cc}
       H_{0,\nu,a}^2  & \\
       & H_{0,\nu,a}
    \end{array}\right) \\
    &= &\begin{pmatrix}
        [\Lambda_0, H_{0,\nu,a}^2] + 2H_{0,\nu,a}^2 & \\ & [\Lambda_0, H_{0,\nu,a}] 
    \end{pmatrix} = \begin{pmatrix}
        \{ H_{0,\nu,a}, -2\tilde H_{0,\nu,a} + H_{0,\nu,a} \} & \\ & -2\tilde H_{0,\nu,a} 
    \end{pmatrix}
    \eee 
    where 
    \[ \tilde H_{0,\nu,a} := -\Delta + \frac 12 \Lambda_2 V_{\nu, a}^{(0)} = -\frac 12 [\Lambda_0, H_{0,\nu,a}]. \]
    With a general potential $\tilde V_{\nu,a}$, we compute 
     \bee
 \left( \begin{array}{cc}
        & \tilde V_{\nu,a} \\
       \tilde V_{\nu,a} & 
    \end{array}\right) \calM_{\nu,a} +  \calM_{\nu,a} ^* \left( \begin{array}{cc}
        & \tilde V_{\nu,a} \\
       \tilde V_{\nu,a} & 
    \end{array}\right) 
    = \begin{pmatrix}
        - \{ H_{0,\nu,a}, \tilde V_{\nu,a} \} & \Lambda \tilde V_{\nu,a} \\ \Lambda \tilde V_{\nu,a} & 2\tilde V_{\nu,a}
    \end{pmatrix}.
    \eee 
    Therefore, the choice $\tilde V_{\nu,a} = -\Lambda_0 V_{\nu, a}^{(0)}$ in $\calE_{\rm cor}$ ensures 
    \[ -2\tilde H_{0,\nu,a} + H_{0,\nu,a} - \tilde V_{\nu,a} =  -H_{0,\nu,a}, \quad  -\tilde H_{0,\nu,a} + \tilde V_{\nu,a} = -\bar H_{0,\nu,a}, \quad \Lambda \tilde V_{\nu,a} = -\Lambda \Lambda_0 V_{\nu, a}^{(0)},  \] 
    which implies \eqref{eqdefcorrenergy1} and hence \eqref{eqlinenergyidentitylowfreq}. 

    (2) To begin with, with $|a| \le \nu$ implying $|z| + \nu \sim |z-a\vec e_1| + \nu$ for all $z \in \RR^4$, we have the following trivial upper bounds by the Hardy-type inequalities of Lemma \ref{lemHardyineq},
    \begin{align*}
    \| H_{0,\nu,a} v^{(1)}\|_{L^2} + \| \tilde V_{\nu,a} v^{(1)} \|_{L^2} &\lesssim \| v^{(1)} \|_{\dot \HH^2_\nu},\\
    |(v^{(2)}, \bar H_{0,\nu,a} v^{(2)}) | + |(v^{(2)}, H_{0,\nu,a} v^{(2)})| + |(v^{(2)}, \tilde V_{\nu,a} v^{(2)})| &\lesssim \| v^{(2)} \|_{\dot H^1}^2,\\
    |(v^{(1)}, \tilde V_{\nu,a} v^{(2)})| &\lesssim \nu \| v^{(1)} \|_{\dot \HH^2_\nu} \|v^{(2)} \|_{\dot H^1}. 
    \end{align*}
    for $\tilde V_{\nu,a} \in \{ \Lambda_0 V_{\nu, a}^{(0)}, \Lambda \Lambda_0 V_{\nu, a}^{(0)}, \Lambda_0^2 V_{\nu, a}^{(0)},\nu^{-1}\pa_1V_{\nu, a}^{(0)}, \nu^{-1} \Lambda_0 \pa_1 V_{\nu, a}^{(0)}\}$ which satisfies $|\tilde V_{\nu,a}| \lesssim \nu^2 \la \frac{\cdot}{\nu} \ra^{-4}$. These bounds imply \eqref{eqlowfreqenergyest1}, and the boundedness of potential terms in $\calE_{\rm cor}$ and $\calE_{\rm damp}$ plus the second term of $\calE_{\rm damp}$ as shown in \eqref{eqlowfreqenergyest2}-\eqref{eqlowfreqenergyest3}, namely that
      \begin{align*}
   \left| \left( \bm v, \begin{pmatrix}  & \Lambda_0 V_{\nu, a}^{(0)} \\ \Lambda_0 V_{\nu, a}^{(0)} &  \end{pmatrix} \bm v \right) \right|+ \left| \left( \bm v, \begin{pmatrix}  &  \Lambda \Lambda_0 V_{\nu, a}^{(0)} \\ \Lambda \Lambda_0 V_{\nu, a}^{(0)} &  \end{pmatrix} \bm v \right)\right| &\lesssim  \nu \| \bm v\|_{(\dot \HH_\nu^2 \times \dot H^1)(\RR^4)}^2 ,\\
  \left|\dot a\left( \bm v,  \begin{pmatrix}\{ H_{0,\nu,a}, \pa_1 V_{\nu, a}^{(0)}\} & \Lambda_0 \pa_1 V_{\nu, a}^{(0)} \\ \Lambda_0 \pa_1 V_{\nu, a}^{(0)} & \pa_1 V_{\nu, a}^{(0)} \end{pmatrix} \bm v \right)\right| &\lesssim  \frac{|\dot a|}{\nu} \| \bm v\|_{(\dot \HH_\nu^2 \times \dot H^1)(\RR^4)}^2
\\
 \left|\frac{\dot \nu}{\nu} \left( \bm v, \begin{pmatrix}\{ H_{0,\nu,a}, (\Lambda_0-a\pa_1) V_{\nu, a}^{(0)}\} & \Lambda_0 (\Lambda_0-a\pa_1) V_{\nu, a}^{(0)} \\ \Lambda_0 (\Lambda_0-a\pa_1) V_{\nu, a}^{(0)} & (\Lambda_0-a\pa_1) V_{\nu, a}^{(0)} \end{pmatrix} \bm v \right) \right| &\lesssim  \frac{|\dot \nu|}{\nu} \| \bm v\|_{(\dot \HH_\nu^2 \times \dot H^1)(\RR^4)}^2.
  \end{align*}
where for the last inequality, we exploited again $|a| \le \nu$.

    Finally, it suffices to prove the coercivity of $H_{0,\nu,a}, H_{0,\nu,a}^2, \bar H_{0,\nu,a}$ terms to conclude \eqref{eqlowfreqenergyest2}-\eqref{eqlowfreqenergyest3}. 
    Denote $H_0 := H_{0, 1}, \bar H_0 := \bar H_{0, 1}$ which coincides with \eqref{eqdefH0barH0normalized}. Then we have the scaling relation 
    \begin{align*}
    H_{0,\nu,a} f_{\nu,a} &= \nu^{-2} (H_0 f)_{\nu,a},\quad  H_{0,\nu,a}^2 f_{\nu,a} = \nu^{-4} (H_0^2 f)_{\nu,a}, \\
    \bar H_{0,\nu,a} f_{\nu,a} &
    =\nu^{-2} (\bar H_0 f)_{\nu,a} + 9a\nu^{-3} (\pa_1 W \cdot Wf)_{\nu,a}.
    \end{align*}
    Combined with the norm rescaling \eqref{eqrescalingdotHH2norm} and $\| f_\nu \|_{\dot H^1(\RR^4)} = \| f \|_{\dot H^1(\RR^4)}$, the coercivity of $H_0, H_0^2$ from Lemma \ref{lemcoerH0} and of $\bar H_{0,\nu,a}$ from Remark \ref{rmkcoerdamp} yields that of $H_{0,\nu,a}, H_{0,\nu,a}^2$ and $\bar H_{0,\nu,a}$ with an $O(|a|/\nu)  \| \bm v\|_{(\dot \HH_\nu^2 \times \dot H^1)(\RR^4)}^2$ loss as in \eqref{eqlowfreqenergyest3}. Thanks to the exponential decay of $\varphi_H$ \eqref{eqdefHnegaeigendecay}, the additional truncation in $(\varphi_H)_\nu$ causes an acceptable error term (absorbed in the $O(\nu) \| \bm v\|_{(\dot \HH_\nu^2 \times \dot H^1)(\RR^4)}^2$ loss) as
    \begin{align*} \left|\left(v^{(2)}, (\varphi_H(1 - \chi_{\nu^{-1/2}}))_{\nu,a} \right)\right| \le& \| |\cdot-a\vec e_1|^{-1} v^{(2)} \|_{L^2} \| |\cdot| (\varphi_H(1 - \chi_{\nu^{-1/2}}))_\nu\|_{L^2} \\
    \lesssim & e^{-c_H \nu^{-\frac 12}} \| v^{(2)} \|_{\dot H^1}. 
    \end{align*}
\end{proof}

\part{Nonlinear analysis I: Set up}

\section{Ansatz: I. Set up of modulation}
\label{sec7}

We would like to construct the blowup scenario when two travelling waves collide at the origin. Since the travelling waves are generated from Lorentz transform, it will be more natural to analyze them in the corresponding coordinates.

\subsection{Ansatz of two-bubble blowup: I}\label{sec13}

\mbox{}

\underline{6 equivalent evolutionary equation: scalar / vectorial variable $\times$ 3 coordinates.} 

Define the Lorentz transformed variables
\bea
 \bm v_\pm (\tau_\pm, z_\pm) =  \left( \begin{array}{c}
      v_\pm^{(1)}(\tau_\pm, z_\pm) \\
      v_\pm^{(2)}(\tau_\pm, z_\pm)
 \end{array} \right) =  \left( \begin{array}{c}
     \sigma_\pm v^{(1)}(\tau, z) \\
     \frac{\sigma_\pm^2}{\sqrt{1-l^2}}\left( v^{(2)} \mp l \pa_{z^1} v^{(1)}\right)(\tau, z)
 \end{array} \right). \label{eqvpmtov}
\eea
Then we can formulate the nonlinear wave equation in self-similar variables equivalently as second-order scalar equation for $v^{(1)}, v_\pm^{(1)}$ in $(\tau, z), (\tau_\pm, z_\pm)$ coordinates correspondingly, or as first-order vectorial equation for $\bm v, \bm v_\pm$ in $(\tau, z), (\tau_\pm, z_\pm)$ coordinates correspondingly. The scalar equations are \eqref{eqNLWSS2} and 
\be
\left[\left( \pa_{\tau_\pm} + \Lambda_{0, z_\pm}\right)\left( \pa_{\tau_\pm} + \Lambda_{z_\pm}\right )- \Delta_{z_\pm}\right] v^{(1)}_\pm =(v^{(1)}_\pm)^3; \label{eqNLWSS2pm}
\ee
 the vectorial equations are \eqref{eqNLWSS} 
and 
\be
  \pa_{\tau_\pm}  \left( \begin{array}{c}
      v_\pm^{(1)} \\
      v_\pm^{(2)}
 \end{array} \right) =  \left( \begin{array}{cc}
     -\Lambda_{z_\pm} & 1 \\
     \Delta_{z_\pm} & -\Lambda_{0, z_\pm}
 \end{array}\right) \left( \begin{array}{c}
      v_\pm^{(1)} \\
      v_\pm^{(2)}
 \end{array} \right) +  \left( \begin{array}{c}
      0 \\
       (v^{(1)}_\pm)^3
 \end{array} \right). \label{eqNLWSSpm}
\ee

Moreover, we define the linear transformation for $f = f(\tau, z)$ and $f_\pm = f_\pm(\tau_\pm, z_\pm)$ that
\be 
 (\MM_\pm \bm f)(\tau_\pm, z_\pm) := \begin{pmatrix}
    \sigma_\pm f^{(1)} \\ \sqrt{1-l^2} \sigma_\pm^2 f^{(2)} \mp l \pa_{z_\pm^1}(\sigma_\pm f^{(1)})
 \end{pmatrix},\label{eqdefMMpm}\ee
 then 
 \be 
 (\MM_\pm^{-1} \bm f_\pm)(\tau, z) := \begin{pmatrix}
    \sigma_\pm^{-1} f_\pm^{(1)} \\  \frac{\sigma_\pm^{-2}}{\sqrt{1-l^2}} \left( f_\pm^{(2)} \pm l \pa_{z_\pm^1} f_\pm^{(1)}\right).
 \end{pmatrix} \label{eqdefMMpm-1}
\ee 
The formula \eqref{eqvpmtov} has the reversed version as
\bea
 \bm v(\tau, z) =  \left( \begin{array}{c}
      v^{(1)}(\tau, z) \\
      v^{(2)}(\tau, z)
 \end{array} \right) = \MM_\pm^{-1} \bm v_\pm, \label{eqvpmtov2}
\eea
which is derived by combining \eqref{eqvpmtov} with the first component of evolutionary equation \eqref{eqNLWSSpm}. 

\mbox{}

\underline{Introduction of the first modulation parameters $\nu, a$}

we introduce the modulation parameters evolving on the tilted time slice 
\be \nu = \nu(\tilde \tau),\quad a = a(\tilde \tau), 
\ee
and we define their evaluation w.r.t. flat Lorentz transformed self-similar time $\tau_\pm$ as 
\be 
\nu_\pm (\tau_\pm) = \nu(\tilde \tau(\tau_\pm, z_\pm = 0)),\quad a_\pm (\tau_\pm) = a(\tilde \tau(\tau_\pm, z_\pm = 0)).
\ee 
In particular, they coincide when $\tilde \tau = \tau_\pm$, namely 
\be  \nu = \nu_\pm,\quad a = a_\pm,\quad {\rm as}\,\, |z_\pm| \le \delta^*. \label{eqidentnunupm} \ee
We denote their derivatives as $\dot \nu, \dot \nu_\pm \dot \a, \dot \a_\pm$ respectively.

\mbox{}

\underline{Two-bubble scalar ansatz and evolution.} 

Now we present the two-bubble ansatz in scalar variable $v^{(1)}$: 
\be
  v^{(1)}(\tau, z)= \sum_\pm \sigma_\pm^{-1} (W_{\nu(\tilde \tau), \pm a(\tilde \tau)} \chi_{\rm out} )(z_\pm)  + \e^{(1)}(\tau, z). \label{eqansatzscalar1}
\ee
where the smooth cutoff $\chi_{\rm out}$ is from \eqref{eq:def chipm 1}.
We claim that this implies the evolutionary equation of $\e^{(1)}$ as 
\be
\begin{split}
  \left[ ( \pa_\tau + \Lambda_0) (\pa_\tau + \Lambda) - (\Delta + V) \right] \e^{(1)} =E_{scalar} + E_{bdry} + I + N(\e^{(1)}),
  \end{split} \label{eqevoeext}
\ee
where 
\begin{align}
  V(\tau, z) =& 3 \left( \sum_\pm \sigma_\pm^{-1}  (W_{\nu, \pm a} \chi_{\rm out} )(z_\pm)\right)^2, \label{eqdefVnu} \\
  I (\tau, z) =& \left( \sum_\pm \sigma_\pm^{-1}  (W_{\nu, \pm a} \chi_{\rm out} )(z_\pm)\right)^3 -  \sum_\pm \left(  \sigma_\pm^{-1}  (W_{\nu, \pm a} \chi_{\rm out} )(z_\pm)\right)^3,\label{eqdefIinteract} \\
  N(\tau,z) =& 3 \left( \sum_\pm \sigma_\pm^{-1}  (W_{\nu, \pm a} \chi_{\rm out} )(z_\pm)\right) (\e^{(1)})^2 + (\e^{(1)})^3, \label{eqdefNnonlinear}  \\
  E_{scalar} (\tau, z) =& -\sum_\pm \sigma_\pm^{-3} \left( (\Lambda_0 \Lambda W)_{\nu,\pm a}(z_\pm) + R^{ext}_\pm(z_\pm) \right) \chi_{\rm out}(z_\pm) \label{eqRbarextformula}\\
   E_{bdry}(\tau, z) =& -\sum_\pm \sigma_\pm^{-3} \Big \{  \left[ (\pa_{\tau_\pm} + \Lambda_{0, z_\pm})(\pa_{\tau_\pm} + \Lambda_{z_\pm}) - \Delta_{z_\pm}, \chi_{\rm out} (z_\pm) \right]W_{\nu, \pm a}(z_\pm) \nonumber \\
  &\qquad \qquad  + \nu^{-2} (\Delta W)_{\nu,\pm a} (z_\pm) \left(\chi_{\rm out}^3(z_\pm) - \chi_{\rm out}(z_\pm) \right) \Big\} \label{eqdefEbdry0}
  \end{align}
  and 
  \begin{align}
& R^{ext}_\pm(z_\pm)\nonumber  \\
 =&  \left[ \left(\pa_{\tau_\pm} + \Lambda_{0, z_\pm}\right) \left(\pa_{\tau_\pm} + \Lambda_{z_\pm}\right)  - \Delta_{z_\pm} \right] W_{\nu, \pm a}(z_\pm) - (\Lambda_0 \Lambda W)_{\nu, \pm a}(z_\pm) + \nu^{-2} (\Delta W)_{\nu, \pm a} (z_\pm) \nonumber  \\
=& \left[- 2\frac{\dot \nu}{\nu}\frakq_\pm^{(1)} + \left(\frac{\dot \nu}{\nu} \right)^2 \frakq_\pm^{(2)} \right] (\Lambda_0 \Lambda W)_{\nu, \pm a}(z_\pm) \pm 2\left( \frac a\nu - \frac{\nu \dot a + \dot \nu a}{\nu^2}\frakq_\pm^{(1)} + \frac{\dot \nu \dot a}{\nu^2} \frakq_\pm^{(2)} \right) (\Lambda_0 \pa_1 W)_{\nu, \pm a}(z_\pm)  \nonumber \\
 +& \left( \frac{a^2}{\nu^2} - 2\frac{a\dot a}{\nu^2} \frakq_\pm^{(1)} + \frac{(\dot a)^2}{\nu^2} \frakq_\pm^{(2)} \right) (\pa_1^2 W)_{\nu, \pm a}(z_\pm) +\left( \frac{\dot \nu}{\nu} \frakq_\pm^{(3)} - \frac{\ddot \nu}{\nu} \frakq_\pm^{(2)} \right)( \Lambda W)_{\nu, \pm a}(z_\pm)  \nonumber \\
\pm& \left( \frac{\dot a}{\nu} \frakq_\pm^{(3)} - \frac{\ddot a}{\nu} \frakq_\pm^{(2)} \right)( \pa_1 W)_{\nu, \pm a}(z_\pm) -2\nu^{-1} \nabla_{\tilde z_\pm} \frakf_\pm \cdot \left( \frac{\dot \nu}{\nu} (\nabla \Lambda W)_{\nu, \pm a}  \pm \frac{\dot a}{\nu}(\nabla \pa_1 W)_{\nu, \pm a}  \right)(z_\pm)  \label{eqRextformula}
\end{align}
where $\frakf_\pm = \frakf_\pm(\tilde z_\pm)$ is from \eqref{eqdeftildetauzpm}, and the $C^\infty$ coefficient functions are
\be 
    \frakq_\pm^{(1)}(z_\pm) = 1 - \Lambda_{2, \tilde z_\pm} \frakf_\pm,\quad \frakq_\pm^{(2)}(z_\pm) = (\frakq_\pm^{(1)})^2 - |\nabla_{\tilde z_\pm}\frakf_\pm|^2,  \quad \frakq_\pm^{(3)} = \frakq_\pm^{(1)} + \Lambda_{2, \tilde z_\pm}^2 \frakf_\pm - \Delta_{\tilde z_\pm} \frakf_\pm.  \label{eqdeffrakqcoeff}
\ee

We also define the potential in $z_\pm$-coordinates as 
\be 
V_\pm(\tau_\pm, z_\pm) := \sigma_\pm^2 V(\tau, z). \label{eqdefVpmnu}
\ee 

Indeed, it suffices to decompose the nonlinearity as 
\[( v^{(1)})^3 = \sum_\pm \sigma_\pm^{-3} ( (W_{\nu, \pm a} \chi_{\rm out} ) (z_\pm))^3 + I + V \e^{(1)} + N(\e^{(1)}), \]
identify $W_\nu^3 = -\nu^{-2}(\Delta W)_\nu$, 
apply \eqref{eqderivformula4} to compute 
\bee
   && \left[ ( \pa_\tau + \Lambda_0) (\pa_\tau + \Lambda) - \Delta \right] (\sigma_\pm^{-1} W_{\nu, \pm a} (z_\pm))\\
    &=& \sigma_\pm^{-3} \left[ \left(\pa_{\tau_\pm} + \Lambda_{0, z_\pm}\right) \left(\pa_{\tau_\pm} + \Lambda_{z_\pm}\right)  - \Delta_{z_\pm} \right] W_{\nu, \pm a} (z_\pm) \\
   &=& \sigma_\pm^{-3} \left[ R^{ext}_\pm (z_\pm) + (\Lambda_0 \Lambda W)_{\nu, \pm a}(z_\pm) - \nu^{-2} (\Delta W)_{\nu, \pm a} (z_\pm) \right], 
\eee
and finally apply 
\eqref{eqderivformula6}, \eqref{eqderivformula9}, and $\Lambda_k (f_{\nu, a}) = (\Lambda_k f)_{\nu, a} + \frac a\nu (\pa_1 f)_{\nu, a}$ to compute 
\bee
&& R^{ext}_\pm (z_\pm)\\
&=& \left[ \left(\pa_{\tau_\pm} + \Lambda_{0, z_\pm}\right) \left(\pa_{\tau_\pm} + \Lambda_{z_\pm}\right)  - \Delta_{z_\pm} \right] W_{\nu, \pm a}(z_\pm) - (\Lambda_0 \Lambda W)_{\nu, \pm a}(z_\pm) + \nu^{-2} (\Delta W)_{\nu, \pm a} (z_\pm) \\
&=&\left[ \Lambda_{0, \tilde z_\pm} \Lambda_{\tilde z_\pm} (W_{\nu(\tilde \tau_\pm), \pm a(\tilde \tau_\pm)}(\tilde z_\pm)) - (\Lambda_0 \Lambda W)_{\nu(\tilde \tau_\pm), \pm a(\tilde \tau_\pm)}(\tilde z_\pm) \right] \\
&+&\big[ (1 - \Lambda_{2, \tilde z_\pm} \frakf_\pm) \cdot (\Lambda_{0, \tilde z_\pm} + \Lambda_{\tilde z_\pm})  - \Lambda_{2, \tilde z_\pm}^2 \frakf_\pm +  \left( 2 \nabla \frakf_\pm \cdot \nabla_{\tilde z_\pm} + \Delta \frakf_\pm \right) \big] \pa_{\tilde \tau_\pm} W_{\nu(\tilde \tau_\pm), \pm a(\tilde \tau_\pm)}(\tilde z_\pm) \\
&&\quad + ( (1 - \Lambda_{2, \tilde z_\pm} \frakf_\pm)^2 - |\nabla_{\tilde z_\pm}\frakf_\pm|^2) \pa_{\tilde \tau_\pm}^2 W_{\nu(\tilde \tau_\pm), \pm a(\tilde \tau_\pm)}(\tilde z_\pm) \\
&=& \pm 2 \frac a\nu (\pa_1 \Lambda W)_{\nu, \pm a}(z_\pm) + \frac{a^2}{\nu^2} (\pa_1^2 W)_{\nu, \pm a}(z_\pm) \\
&-&\frac{\dot \nu}{\nu} \Big[2\frakq_\pm^{(1)} (\Lambda_0 \Lambda W)_{\nu, \pm a} (z_\pm)   + 2 \nu^{-1} (\nabla \frakf_\pm \pm a\frakq_\pm^{(1)}\vec e_1) \cdot (\nabla\Lambda W)_{\nu, \pm a} (z_\pm) - \frakq_\pm^{(3)} (\Lambda W)_{\nu, \pm a} (z_\pm) \Big] \\
&\mp& \frac{\dot a}{\nu} \Big[2\frakq_\pm^{(1)} (\Lambda_0 \pa_1 W)_{\nu, \pm a} (z_\pm)   + 2 \nu^{-1} (\nabla \frakf_\pm \pm a\frakq_\pm^{(1)}\vec e_1) \cdot (\nabla \pa_1 W)_{\nu, \pm a} (z_\pm) -\frakq_\pm^{(3)} (\pa_1 W)_{\nu, \pm a} (z_\pm) \Big] \\
&+& \frakq_\pm^{(2)} \bigg[ -\frac{\ddot \nu}{\nu} (\Lambda W)_{\nu, \pm a}(z_\pm) + \left(\frac{\dot \nu}{\nu} \right)^2  (\Lambda_0 \Lambda W)_{\nu, \pm a}(z_\pm)\\
&&\qquad \qquad \pm 2 \frac{\dot \nu \dot a}{\nu^2} (\pa_1 \Lambda W)_{\nu, \pm a} \mp \frac{\ddot a}{\nu} (\pa_1 W)_{\nu, \pm a}(z_\pm) + \left(\frac{\dot a}{\nu} \right)^2  (\pa_1^2 W)_{\nu, \pm a}(z_\pm) \bigg]
\eee 
which gives \eqref{eqRextformula}. 
After plugging the truncation $\chi_{\rm out}$, we can obtain the decomposition of $E_{\rm scalar}$ and $E_{\rm bdry}$ as in \eqref{eqRbarextformula} and \eqref{eqdefEbdry0}.

\mbox{}

\underline{Two-bubble vectorial ansatz} 

We consider the following vectorial ansatz corresponding to the scalar ansatz \eqref{eqansatzscalar1},
\be \label{id:vecansatz1}
\begin{pmatrix} v^{(1)} \\ v^{(2)} \end{pmatrix} = \sum_\pm \MM_\pm^{-1}\begin{pmatrix}  (W_{\nu, \pm a} \chi_{\rm out} )(z_\pm) \\0 \end{pmatrix} + \bm \e = \begin{pmatrix}  \sigma_\pm^{-1}(W_{\nu, \pm a} \chi_{\rm out} )(z_\pm) \\ \pm \frac{\sigma_\pm^{-2}}{\sqrt{1-l^2}} l \pa_{z_\pm}^1 \left( (W_{\nu, \pm a} \chi_{\rm out} )(z_\pm)\right) \end{pmatrix}+\begin{pmatrix} \varepsilon^{(1)} \\ \varepsilon^{(2)}\end{pmatrix}
\ee
This ansatz will be used to prove that our solution is such that $\boldsymbol \varepsilon (\tau)=(\varepsilon^{(1)}(\tau),\varepsilon^{(2)}(\tau))$ will converge to $0$ in $\dot H^1 \times L^2(B_1(0))$, so that the solution concentrates two ground state traveling waves in the energy critical topology.

\subsection{Ansatz of two-bubble blowup: II}\label{sec14} 

\mbox{}

\underline{Refined decomposition of the radiation remainder}. We refine the ansatz \eqref{id:vecansatz1} by introducing the approximate eigenfunctions of projected spectral problems $\bm \phi_{\nu, a}, \bm \psi_{\nu, a}, \tbphi_{\pm; \nu, \pm a}$ from Proposition \ref{pr:PSP}, Proposition \ref{pr:PSP2}, and Lemma \ref{lem:correction-interaction} respectively. Then we define 
\begin{align}
\boldsymbol \varepsilon &=\sum_\pm \begin{pmatrix} 0 \\ \frac{\sigma_\pm^{-2}}{\sqrt{1-l^2}}(\pa_{\tau_\pm} + \Lambda_{z_\pm})( (W_{\nu, \pm a} \chi_{\rm out} ) (z_\pm))\end{pmatrix} (1-\chi_{\delta^*}(z_\pm)) \nonumber \\
& \qquad + \sum_\pm \chi_{\delta^*}(z_\pm) \left[ \a \MM_\pm^{-1}( \bm \phi_{\nu, \pm a}(z_\pm)) \pm \beta \MM_\pm^{-1}( \bm \psi_{\nu, \pm a}(z_\pm))\right] +\nu \sum_\pm  \MM_\pm^{-1} \tbphi_{\pm; \nu, \pm a}(z_\pm) +\bm w \label{eqdefbmw}
\end{align}
where we recall $\MM_\pm^{-1}$ from \eqref{eqdefMMpm-1}, and introduced new modulation parameters $\a = \a(\tilde \tau)$, $\beta = \beta(\tilde \tau)$. Equivalently, this means that
\begin{align}
v^{(1)} & =\sum_\pm \sigma_\pm^{-1} \left((W_{\nu, \pm a} \chi_{\rm out} )+ \alpha \phi_{\nu, \pm a}^{(1)} \pm \beta \psi_{\nu, \pm a}^{(1)}+ \nu \tilde \phi_{\pm; \nu, \pm a}^{(1)}  \right)(z_\pm) +w^{(1)}, \label{id:ansatz-v(1)} \\
\nonumber v^{(2)} & =\sum_\pm \frac{\sigma_\pm^{-2}}{\sqrt{1-l^2}}\Bigg[\pm l\pa_{z_\pm}^1 (W_{\nu, \pm a} \chi_{\rm out} )+\alpha\left( \phi_{\nu, \pm a}^{(2)} \pm l \partial_{z^1_\pm} \phi_{\nu, \pm a}^{(1)} \right)\chi_{\delta^*} \\
& \quad \qquad \pm \beta \left( \psi_{\nu, \pm a}^{(2)} \pm l \partial_{z^1_\pm} \psi_{\nu, \pm a}^{(1)} \right)\chi_{\delta^*} + \nu\left( \tilde \phi_{\pm; \nu, \pm a}^{(2)}\pm l \partial_{z^1_\pm} \tilde \phi_{\pm; \nu, \pm a}^{(1)} \right) \nonumber \\
& \quad \qquad +(\pa_{\tau_\pm} + \Lambda_\pm)(W_{\nu, \pm a} \chi_{\rm out} )(1-\chi_{\delta^*}) \Bigg](z_\pm)+w^{(2)}. \label{id:ansatz-v(2)} 
\end{align}

We also record the computation: 
\be 
 \begin{split}
     (\pa_{\tau_\pm} + \Lambda_\pm)W_{\nu, \pm a} (z_\pm) = \frac{\nu - \dot \nu}{\nu} (\Lambda W)_{\nu, \pm a}(z_\pm) \pm \frac{a-\dot a}{\nu}(\pa_1 W)_{\nu, \pm a}(z_\pm)
 \end{split} \label{eq:patauLambda of W}
\ee 

\medskip

\underline{Decomposition in the outer zone}.  We recall that by Proposition \ref{pr:PSP} and Lemma \ref{lem:correction-interaction}, $\phi^{(1)}(z_\pm) =0$ and $\tilde \phi^{(1)}(z_\pm)=0$ for $|z_\pm|\geq \delta^*$. Hence for $z\in \cap_\pm \{ |z_\pm| >\delta^*\}$ that
\be 
 w^{(1)}(z)=\varepsilon^{(1)}(z)  \quad \mbox{and} \quad w^{(2)}= \varepsilon^{(2)}(z) -\sum_{\pm}\frac{\sigma_{\pm}^{-2}}{\sqrt{1-l^2}}(\pa_{\tau_\pm} +\Lambda_{z_\pm})(W_{\nu, \pm a} \chi_{\rm out} ) (z_\pm)). \label{eqidentificationextwep1}
\ee 
Hence for $z\in \cap_\pm \{ |z_\pm| > \delta^*\}$ we have that $w^{(1)}$ solves the same equation \eqref{eqevoeext} as that solved by $\varepsilon^{(1)}$. For $w^{(2)}$, we recall $v^{(2)} = (\pa_\tau + \Lambda)v^{(1)}$, \eqref{id:vecansatz1} and \eqref{eqderivformula31} to obtain
\begin{align*}  & \e^{(2)} + \sum_\pm  \frac{\sigma_\pm^{-2}}{\sqrt{1-l^2}}(\pm l\pa_{z_\pm^1})(W_{\nu, \pm a} \chi_{\rm out} )(z_\pm)) = (\pa_\tau + \Lambda)\left( \e^{(1)} + \sum_\pm \sigma_\pm^{-1} (W_{\nu, \pm a} \chi_{\rm out} )(z_\pm) \right)  \\
\Rightarrow \quad  & \e^{(2)} = (\pa_\tau + \Lambda) \e^{(1)} + \sum_\pm \frac{\sigma_\pm^{-2}}{\sqrt{1-l^2}} (\pa_{\tau_\pm} + \Lambda_{z_\pm}) (W_{\nu, \pm a} \chi_{\rm out} )(z_\pm)),
\end{align*}
and hence for $z\in \cap_\pm \{ |z_\pm| > \delta^*\}$,
\be \label{id:relation-w(2)-w(1)}
w^{(2)}= (\partial_\tau+\Lambda)w^{(1)}. 
\ee

\medskip

\underline{Vectorial decomposition in self-similar Lorentz-transformed variables}. Since $\bm v_+ = \MM_+ \bm v$ from \eqref{eqvpmtov2}, we let $\bold w_+=(w_+^{(1)},w_+^{(2)})$ be given by
\be \label{id:def-vectorial-w+} \bm w_+ = \MM_+ \bm w.
\ee
We compute using $v^{(1)}_\pm=\sigma_\pm v^{(1)}$ that
\begin{align}
\label{id:ansatz:+variable-2}
\begin{split} 
v^{(1)}_+ & =  W_{\nu, a} \chi_{\rm out} +\alpha \phi_{\nu, a}^{(1)} +\beta \psi_{\nu, a}^{(1)}+\nu \tilde \phi_{+; \nu, a}^{(1)} \\
&+\sigma_+ \sigma_-^{-1}\left((W_{\nu, -a} \chi_{\rm out} ) (z_-)+\alpha \phi_{\nu, -a}^{(1)} (z_-) - \beta \psi_{\nu, -a}^{(1)}(z_-) +\nu \tilde \phi_{-; \nu, -a}^{(1)} (z_-)  \right)+w^{(1)}_+,
\end{split}
\end{align}
and we claim that
\begin{align}
\label{id:ansatz:+variable}v^{(2)}_+  & = (\alpha \phi_{\nu, a}^{(2)} + \beta \psi_{\nu, a}^{(2)})\chi_{\delta^*} +(\pa_{\tau_+} + \Lambda_{z_+}) (W_{\nu, a} \chi_{\rm out} ) (1-\chi_{\delta^*})+ \nu \tilde  \phi_{\nu, a}^{(2)}\\
\nonumber & +(\pa_{\tau_+} + \Lambda_{z_+})
\left[\sigma_+ \sigma_-^{-1} ( W_{\nu, -a} \chi_{\rm out} )(z_-) + \a \phi^{(1)}_{\nu, -a}(z_-) -\beta \psi^{(1)}_{\nu, -a}(z_-) + \nu \tilde \phi^{(1)}_{\nu, -a}(z_-)) \right]   \\
\nonumber & +\sigma_+^2\sigma_-^{-2}\left[\frac{\a - \nu + \dot \nu}{\nu} (\Lambda W)_{\nu, -a} (z_-) - \frac{\beta - \nu(a - \dot a)}{\nu^2} (\pa_1 W)_{\nu, -a}(z_-)\right]  \chi_{\delta^*}(z_-)\\
& +\sigma_+^2\sigma_-^{-2}\Big[ (\alpha \lambda - c_I \nu) \phi_{\nu, -a}^{(1)}(z_-) + c_I' \nu^3 \psi_{\nu, -a}^{(1)}(z_-) \nonumber \\
&\qquad \qquad \qquad - \pa_{\tau_-} \left(\a \phi^{(1)}_{\nu, -a}(z_-) - \beta\psi^{(1)}_{\nu, -a}(z_-) + \nu \tilde \phi^{(1)}_{\nu, -a}(z_-) \right)\Big]
+w^{(2)}_+. \nonumber
\end{align}
To prove the claim \eqref{id:ansatz:+variable}, we apply $(\MM_+ \bm f)^{(2)} = \sqrt{1-l^2}\sigma_+^2 f^{(2)}-l\partial_{z^1_+}(\sigma_\pm f^{(1)})$, and group the $\pm$ parts in \eqref{eqdefbmw} and \eqref{id:vecansatz1} to write 
\begin{align*}
    v_+^{(2)} = w_+^{(2)} +\sum_{\pm} I_{+;\pm},
\end{align*}
with 
\begin{align*}
     I_{+;\pm}& = \sigma_+^2 \sigma_\pm^{-2} \bigg[ \pm l \pa_{z_\pm^1} (W_{\nu, \pm a} \chi_{\rm out} )(z_\pm)) + \a (\phi_{\nu, \pm a}^{(2)} \pm l \pa_{z_\pm^1} \phi_{\nu, \pm a}^{(1)}(z_\pm)) \chi_{\delta^*}(z_\pm) \\
    &\quad \quad \quad \pm \beta \left( \psi_{\nu, \pm a}^{(2)} (z_\pm)\pm l \pa_{z_\pm^1} \psi_{\nu, \pm a}^{(1)} (z_\pm) \right)\chi_{\delta^*}(z_\pm) + \nu \left( \tilde \phi_{\pm; \nu, \pm a}^{(2)} (z_\pm)\pm l \pa_{z_\pm^1} \tilde \phi_{\pm; \nu, \pm a}^{(1)} (z_\pm) \right) \\
     &\quad \quad \quad + (\pa_{\tau_\pm} + \Lambda_{z_\pm})(W_{\nu, \pm a} \chi_{\rm out} )(z_\pm)) (1-\chi_{\delta^*}(z_\pm)) \bigg] \\
    &- l \pa_{z_+^1} \left[ \sigma_+ \sigma_\pm^{-1} \left(  W_{\nu, \pm a} \chi_{\rm out} ) +\alpha \phi_{\nu, \pm a}^{(1)} \pm \beta \psi_{\nu, \pm a}^{(1)}+\nu \tilde \phi_{\pm; \nu, \pm a}^{(1)} \right)(z_\pm) \right].
\end{align*}

Firstly, we compute $I_{+;+}$ using 
$\partial_{z^1_+}\nu=\partial_{z^1_+}\alpha=\pa_{z_+^1} \beta=0$ on $\{ |z_+| \le 10\delta^* \}$, plus $\supp \phi_{\nu, a}^{(1)}, \psi_{\nu, a}^{(1)}, \tilde \phi_{+; \nu, a}^{(1)} \subset B_{\delta^*}$, we find 
\begin{align*}
I_{+;+} = (\alpha \phi_{\nu, a}^{(2)} + \beta \psi_{\nu, a}^{(2)})(z_+)\chi_{\delta^*}(z_+)+  \nu \tilde  \phi_{\nu, a}^{(2)}(z_+) +(\pa_{\tau_+} + \Lambda_{z_+}) (W_{\nu, a} \chi_{\rm out} )(z_+)) (1-\chi_{\delta^*}(z_+)).
\end{align*}

Next, for $I_{+;-}$, we first recall the computation \eqref{eq:patauLambda of W} and the expression of $\phi^{(2)}, \psi^{(2)}$ from \eqref{id:psp-phi} and \eqref{id:psp-psi}, so that 
\begin{align*} &\left[ \a \phi_{\nu, -a}^{(2)}(z_-) - \beta \psi_{\nu, -a}^{(2)} - (\pa_{\tau_-} + \Lambda_{z_-}) (W_{\nu, -a}(z_-)) \right] \chi_{\delta^*}(z_-) \\
= &\a \l \phi_{\nu, -a}^{(1)}(z_-) + \Lambda_{z_-}  (\a \phi_{\nu, -a}^{(1)}(z_-) + \beta \psi_{\nu, -a}^{(1)}(z_-))  \\
&+ \left[\frac{\a - \nu + \dot \nu}{\nu} (\Lambda W)_{\nu, -a}(z_-) - \frac{\beta - \nu(a - \dot a)}{\nu^2} (\pa_1 W)_{\nu, -a}(z_-) \right] \chi_{\delta^*}(z_-).  
\end{align*}
Then together with the expression of $\tilde \phi^{(2)}$ from \eqref{id:interaction-correction:formula-cI-tildephi}, we decompose $I_{+;-}$ as 
\[
\begin{split}
 I_{+;-} &=\sigma_+^2\sigma_-^{-2}\bigg[ \left( \frac{\a - \nu + \dot \nu}{\nu} (\Lambda W)_{\nu, -a}(z_-) - \frac{\beta - \nu(a - \dot a)}{\nu^2} (\pa_1 W)_{\nu, -a}(z_-) \right) \chi_{\delta^*}(z_-) \\
 &\qquad \quad + (\alpha \lambda +c_I \nu) \phi_{\nu, -a}^{(1)}(z_-) + c_I' \nu^3 \psi_{\nu, -a}^{(1)}(z_-)\bigg]  +  \sum_{j = 0}^3 I_{+;-}^{(j)}.
 \end{split}
\]
where 
\begin{align*}
I_{+;-}^{(0)} &= \sigma_+^2 \sigma_-^{-2} \left[ (\pa_{\tau_-} + \Lambda_{z_-} - l \pa_{z_-^1}) (W_{\nu, -a} \chi_{\rm out} )(z_-)) \right] - l\pa_{z_+^1}  \left[ \sigma_+ \sigma_-^{-1}  (W_{\nu, -a} \chi_{\rm out} )(z_-) \right]  \\
I_{+;-}^{(j)} &= \sigma_+^2 \sigma_-^{-2} (\Lambda_{z_-} - l \pa_{z_-^1}) f^{(j)} - l\pa_{z_+^1}  \left[ \sigma_+ \sigma_-^{-1}  f^{(j)} \right],\quad {\rm for}\,\,j = 1, 2, 3; \\
f^{(1)} &= \a \phi_{\nu, -a}^{(1)}(z_-),\quad f^{(2)} = -\beta \psi_{\nu, -a}^{(1)}(z_-),\quad f^{(3)} = \nu\tilde \phi_{-; \nu, -a}^{(1)}(z_-).
\end{align*} 
Note that $\sigma_-^{-2}(\partial_{\tau_-}+\Lambda_{z_-}-l\partial_{z^1_-}) \sigma_- = \pa_\tau + \Lambda = \sigma_+^{-2} (\partial_{\tau_+}+\Lambda_{z_+}+l\partial_{z^1_+})\sigma_+$ from \eqref{eqderivformula31}. It easily implies 
\begin{align}
I_{+;-}^{(0)} = (\pa_{\tau_+} + \Lambda_{z_+})  \left[ \sigma_+ \sigma_-^{-1}  (W_{\nu, -a} \chi_{\rm out} )(z_-) \right] \label{eqcomputationI0+-}
\end{align}
and similarly
\[ I_{+;-}^{(j)} =  (\pa_{\tau_+} + \Lambda_{z_+})  \left[ \sigma_+ \sigma_-^{-1} f^{(j)} \right]  - \sigma_+^2 \sigma_-^{-2} \pa_{\tau_-} f^{(j)},\quad  {\rm for}\,\,j = 1, 2, 3.  \] 
Combining these identities of $I_{+;\pm}$ and $I_{+;-}^{(j)}$ together yields \eqref{id:ansatz:+variable}. 

\medskip

\underline{Evolutionary equation in the inner zone}. Recalling $\bm w_+$ from \eqref{id:def-vectorial-w+}, we claim its evolutionary equation in $\{ |z_+| \le \delta^* \}$ is
\be
\begin{split}
    &\left[ \pa_{\tau_+} - \left( \begin{array}{cc}
     -\Lambda_{z_+} & 1 \\
     \Delta_{z_+}+ V_{\nu, a}^{(0)} & -\Lambda_{0, z_+}
 \end{array}\right) \right] \bm w_+ \\
 =& \bmMod + \bmMod' + \bmMod_{sol} + \bm E + \bm R_{+;{\rm other}} + \begin{pmatrix}
     0 \\
    V_+^{(1)} \e_+^{(1)} + N_+(\e_+^{(1)})
 \end{pmatrix}
\end{split} \label{eqevotbw+}
\ee 
where
the scalar functions are
\begin{align}
V_{\nu, a}^{(0)} &= 3 W_{\nu, a}^2, \label{eqVnua0}\\
\label{def:V1+} V_+^{(1)} &= 3 \sigma_+\sigma_-^{-1} W_{\nu, -a}(z_-)\left(2W_{\nu, a} + \sigma_+\sigma_-^{-1} W_{\nu, -a}(z_-)\right), \\
I_+ &= 3 \sigma_+\sigma_-^{-1} W_{\nu, -a}(z_-) W_{\nu, a}(z_+) \left( W_{\nu, a}(z_+) + \sigma_+\sigma_-^{-1} W_{\nu, -a}(z_-) \right) \label{eqdefV1+}
\\
\label{def:N+e+} N_+(\e_+^{(1)}) &= 3 \left( W_{\nu, a}(z_+) + \sigma_+\sigma_-^{-1} W_{\nu, -a}(z_-) \right) (\e_+^{(1)})^2 + (\e_+^{(1)})^3
\end{align}
and the vectorial source terms are the modulation terms
\begin{align} \label{def:Mod}
 \bmMod &= -\pa_{\tau_+}\left( \a  \bm \phi_{\nu, a} \right) + ( \l \a - c_I\nu) \bm \phi_{\nu, a},  \\
 \bmMod' &=  -\pa_{\tau_+}\left( \beta \bm \psi_{\nu, a} \right) - c_I'  \nu^3 \bm \psi_{\nu, a}, \label{def:Mod'} \\
 \bmMod_{sol} &=  \frac{\a - \nu + \dot \nu}{\nu} (\Lambda W)_{\nu, a}(z_+) + \frac{\beta - \nu(a - \dot a)}{\nu^2} (\pa_1 W)_{\nu, a}(z_+), 
 \end{align}
 the error term from the residuals of projected spectral problem and remainder of the interaction term
 \be \label{def:error-E}
  \bm E = -\pa_{\tau_+}\left(\nu  \tbphi_{+; \nu, a} \right) + \a \bm R + \beta \bm R' + \nu \tilde{\bm R} + \begin{pmatrix}
     0 \\
    I_+ -  \nu \left(\frac{6(1-l^4)}{l^2} + 3c_{*2} (z_+^1-a) \right) (W_{\nu, a})^2
 \end{pmatrix},
 \ee 
 and the residuals from contribution of the other bubble \begin{align} \label{id:def-R+,other}
      \bm R_{+; {\rm other}} = & -\begin{pmatrix}0 \\ \sigma_+^3 \sigma_-^{-3}
    \left\{ \left[ (\pa_{\tau_-} + \Lambda_{0, z_-})(\pa_{\tau_-} + \Lambda_{z_-}) - \Delta_{z_-} \right] (W_{\nu, -a}(z_-)) - W_{\nu, -a}(z_-)^3\right\} 
    \end{pmatrix} \\
    =& \begin{pmatrix}
        0 \\ -\sigma_+^3 \sigma_-^{-3}\left( R_-^{ext}(z_-) + (\Lambda_0 \Lambda W)_{\nu, -a}(z_-) \right) 
    \end{pmatrix} \label{id:def-R+,other2}
\end{align}
where the second identity is clear from the definition of $R_-^{ext}(z_-)$ in \eqref{eqRextformula}. 

Indeed, we first introduce the variable $\bm \e_+$ as 
\be 
\bm v_+ = \begin{pmatrix} W_{\nu, a}\chi_{\rm out} \\ 0 \end{pmatrix} + \begin{pmatrix} \sigma_+ \sigma_-^{-1} (W_{\nu, -a}\chi_{\rm out})(z_-)  \\ (\pa_{\tau_+} + \Lambda_{z_+})\left(\sigma_+\sigma_-^{-1} (W_{\nu, -a} \chi_{\rm out})(z_-) \right) \end{pmatrix} + \bm \e_+. \label{eqrelationv+e+w+1}
\ee 
Note that $\bm \e_+ \neq \MM_+ \bm \e$. Indeed, using \eqref{id:vecansatz1}, we have
\be \bm \e_+ = \MM_+ \bm \e - \begin{pmatrix}
    0 \\ \sigma_+^2 \sigma_-^{-2} (\pa_{\tau_-} + \Lambda_{z_-})(W_{\nu, -a} (z_-))
\end{pmatrix}. \label{eq:ep+ relates to ep}   \ee 
This exploits the following computation 
\bee
  \MM_+ \MM_-^{-1} \begin{pmatrix}  W_{\nu(\tilde \tau), -a(\tilde \tau)}(z_-) \\0 \end{pmatrix} = \begin{pmatrix}
      \sigma_+ \sigma_-^{-1} W_{\nu, -a} (z_-) \\ \left[-\sigma_+^2 \sigma_-^{-2} l\pa_{z_-^1} - l \pa_{z_+^1} \circ (\sigma_+ \sigma_-^{-1}) \right] (W_{\nu, -a} (z_-)) 
  \end{pmatrix} \\
  = \begin{pmatrix}
      0 \\ \left[(\pa_{\tau_+} +\Lambda_{z_+}) \circ (\sigma_+ \sigma_-^{-1}) -\sigma_+^2 \sigma_-^{-2} (\pa_{\tau_-} +\Lambda_{z_-}) \right] (W_{\nu, -a} (z_-)) 
  \end{pmatrix}  
\eee
using  $\sigma_-^{-2}(\partial_{\tau_-}+\Lambda_{z_-}-l\partial_{z^1_-}) \sigma_- = \pa_\tau + \Lambda = \sigma_+^{-2} (\partial_{\tau_+}+\Lambda_{z_+}+l\partial_{z^1_+})\sigma_+$ from \eqref{eqderivformula31}, which is the same computation as $I_{+;-}^{(0)}$ above. 

Now we can firstly derive the evolutionary equation of $\bm \e_+$ on $\{|z_+| \le 10\delta^*\}$. Using \eqref{eqrelationv+e+w+1}, we decompose the nonlinearity $(v_+^{(1)})^3$ on $\{|z_+| \le 10\delta^*\}$ as 
\begin{align*}
    (v_+^{(1)})^3 &= (W_{\nu, a} + \sigma_+ \sigma_- W_{\nu, -a}(z_-))^3 + 3(W_{\nu, a} + \sigma_+ \sigma_- W_{\nu, -a}(z_-))^2 \e_+^{(1)} + N_+(\e_+^{(1)}) \\
    &= W_{\nu, a}^3 + (\sigma_+ \sigma_- W_{\nu, -a}(z_-))^3 + I_+ + (V_{\nu, a}^{(0)} + V_+^{(1)})\e_+^{(1)} + N_+(\e_+^{(1)}).
\end{align*}
On $\{ |z_+| \le 10\delta^*\}$, we compute by \eqref{eq:patauLambda of W} that 
\begin{align*}
    \left[ \pa_{\tau_+} -   \left( \begin{array}{cc}
     -\Lambda_{z_+} & 1 \\
     \Delta_{z_+} & -\Lambda_{0, z_+}
 \end{array}\right) \right] \begin{pmatrix}
     W_{\nu, a}\\ 0
 \end{pmatrix} + \begin{pmatrix}
     0 \\ W_{\nu, a}^3
 \end{pmatrix} =  \begin{pmatrix}
     \frac{\nu - \dot \nu}{\nu}(\Lambda W)_{\nu, a} + \frac{a - \dot a}{\nu}(\pa_1 W)_{\nu, a} \\ 0 
 \end{pmatrix},
\end{align*}
and by \eqref{eqderivformula4}-\eqref{eqderivformula41},
\begin{align*}
    &\left[ \pa_{\tau_+} -   \left( \begin{array}{cc}
     -\Lambda_{z_+} & 1 \\
     \Delta_{z_+} & -\Lambda_{0, z_+}
 \end{array}\right) \right] \begin{pmatrix} \sigma_+ \sigma_-^{-1} W_{\nu, -a}(z_-)  \\ (\pa_{\tau_+} + \Lambda_{z_+})\left(\sigma_+\sigma_-^{-1} W_{\nu, -a} (z_-) \right) \end{pmatrix} + \begin{pmatrix}
     0 \\ (\sigma_+ \sigma_-^{-1} W_{\nu, -a}(z_-))^3
 \end{pmatrix} \\
 = & \begin{pmatrix}
     0 \\ \left[ (\pa_{\tau_+} + \Lambda_{0, z_+}) (\pa_{\tau_+} + \Lambda_{z_+}) - \Delta_{z_+}\right](\sigma_+ \sigma_-^{-1} W_{\nu, -a}(z_-)) + (\sigma_+ \sigma_-^{-1} W_{\nu, -a}(z_-))^3 
 \end{pmatrix}  \\
  = & \begin{pmatrix}
     0 \\ \sigma_+^3 \sigma_-^{-3} \left[ (\pa_{\tau_-} + \Lambda_{0, z_-}) (\pa_{\tau_-} + \Lambda_{z_-}) - \Delta_{z_-}\right]W_{\nu, -a}(z_-) + (W_{\nu, -a}(z_-))^3  
 \end{pmatrix} = -  \bm R_{+; {\rm other}}.
\end{align*}
Thus on $\{ |z_+| \le 10\delta^*\}$,
\be  \label{eqevotbep+}
\begin{split}
&\left[ \pa_{\tau_+} -   \left( \begin{array}{cc}
     -\Lambda_{z_+} & 1 \\
     \Delta_{z_+}+ V_{\nu, a}^{(0)} & -\Lambda_{0, z_+}
 \end{array}\right) \right] \bm \e_+ \\
 =&  \begin{pmatrix}
     -\frac{\nu - \dot \nu}{\nu}(\Lambda W)_{\nu, a} - \frac{a - \dot a}{\nu}(\pa_1 W)_{\nu, a} \\ 0 
 \end{pmatrix} +  \bm R_{+;{\rm other}} + \begin{pmatrix}
     0 \\
     I_+ + V^{(1)}_+ \e_+^{(1)} + N_+(\e_+^{(1)})
 \end{pmatrix}
\end{split}
\ee

Next, we check that $\bm w_+$ can be represented in the zone $\{|z_+| \le 10 \delta^*\}$ as 
\begin{align}
  \bm \e_+ =\left[ \a \chi_{\delta^*} + (\nu - \dot \nu) ( 1 - \chi_{\delta^*}) \right] \bm \phi_{\nu, a} + \left[ \beta \chi_{\delta^*} + \nu(a - \dot a)(1-\chi_{\delta^*}) \right] \bm \psi_{\nu, a} +\nu \tbphi_{+; \nu, a} + \bold w_+. \label{eqrelationv+e+w+2}
\end{align}
This follows from comparing \eqref{eqrelationv+e+w+1} with  \eqref{id:ansatz:+variable-2}-\eqref{id:ansatz:+variable}, applying the compact support of $\phi_{\nu, a}^{(1)}$ and $\tilde \phi_{+; \nu, a}^{(1)}$, plus the following relation from \eqref{eq:patauLambda of W} and definition of $\phi_{\nu, a}^{(2)}$ \eqref{id:psp-phi} and $\psi_{\nu, a}^{(2)}$  \eqref{id:psp-psi}: 
\be \begin{split} &(\pa_{\tau_+} + \Lambda_{z_+}) (W_{\nu, a}(z_+)) (1 - \chi_{\delta^*}(z_+))\\
 = &\left( (\nu - \dot \nu)\phi_{\nu, a}^{(2)} + \nu(a - \dot a) \psi_{\nu, a}^{(2)} \right)  (1 - \chi_{\delta^*}(z_+)),\qquad {\rm on}\,\, \{ |z_+| \le 10 \delta^* \}.
\end{split} \label{eqrelationpatauLambda+} \ee

In the region $\{ |z_+| \le \delta^* \}$, the decomposition  \eqref{eqrelationv+e+w+2} 
becomes 
\begin{align}
  \bm \e_+ = \a \bm \phi + \beta \bm \psi +\nu \tbphi + \bold w_+. \label{eqrelationv+e+w+3}
\end{align}
Plugging this into \eqref{eqevotbep+} and applying the equations \eqref{eqvecprojspec} and \eqref{id:interaction-corrector-equation} yield \eqref{eqevotbw+} in the region $\{ |z_+| \le \delta^* \}$.  

\medskip

\subsection{Modulation set-up and choice of initial data}\label{subsec:modulation-and-initial-data}

In this subsection, we will determine modulation parameters $\nu, a, \a, \beta$ by introducing the modulation conditions 
\begin{align} \label{id:def-nu}
& \dot \nu = \nu -\alpha, \quad \dot a = a - \beta \nu^{-1},  \\
& \int w^{(1)}_+(\tau_+) (\Phi_0 \chi_M)_{\nu, a} dz_+ =\int w^{(1)}_+(\tau_+) (\Phi_1 \chi_M)_{\nu, a} dz_+ = 0.
\label{id:def-alpha}
\end{align}
where $\Phi_0 = \Lambda_0 \Lambda W$, $\Phi_1 = \Lambda_{-1} \pa_1 W$. This will lead to an evolutionary equation of $\bm w_+$ \eqref{eqevotbw+10}, which in comparison to \eqref{eqevotbw+}, removes the $\bmMod_{sol}$ term and holds on a bigger region $\{|z_+| \le 10\delta^* \}$. 

To begin with, we prove the local well-posedness result for the evolution on the adapted time-slices. Recall the self-similar adapted time-slice $\Gamma_{\tilde \tau}$ from Definition \ref{defadaptedfoliation}. We define the corresponding Sobolev space for $v = v(\tau, z)$ restricted on $\Gamma_{\tilde \tau}$ as 
\be 
 \| v \|_{\dot H^k(\Gamma_{\tilde \tau})} := \left\| \nabla_{\tilde z}^k v \right\|_{L^2(\Gamma_{\tilde \tau})} = \| \tilde v(\tilde \tau, \cdot) \|_{\dot H^k(\RR^4)},\quad \| v \|_{ H^k(\Gamma_{\tilde \tau})}^2 := \sum_{j = 0}^k\| v \|_{ \dot H^j(\Gamma_{\tilde \tau})}^2 
 \ee 
where we denote $\tilde v(\tilde \tau, \tilde z) = v(\tau, z)$ and recall $\nabla_{\tilde z}$ in $(\tau, z)$-coordinates from \eqref{eqderivformula5}.

Recall $\bm \calX_2(\Gamma_{\tilde \tau})$ norm from \eqref{eqdefbmcalX2space}. We will prove the local well-posedness of \eqref{eqNLWSS} in this space. 

\begin{lemma}[Local well-posedness of NLW on $\Gamma_{\tilde \tau}$]\label{lemLWPNLWSS}
    For any ${\bm v}_0 := (v^{(1)}_0, v^{(2)}_0) \in \bm \calX_2(\Gamma_{\tilde \tau})$ and $\tilde \tau_0 \in \RR$, there exist a $\tilde \tau_1 > \tilde \tau_0$ depending on $\tilde \tau_0$ and continuously on $\| {\bm v}_0 \|_{\bm \calX_2(\Gamma_{\tilde \tau})}$, and a unique distributional solution $\bm v \in C^0([\tilde \tau_0, \tilde \tau_1], \bm \calX_2(\Gamma_{\tilde \tau}))$ to \eqref{eqNLWSS} (or equivalently \eqref{eqNLWSS2}) such that 
       $\bm v \big|_{\Gamma_{\tilde \tau_0}} =  {\bm v}_0$, and 
    \be 
      \sup_{\tilde \tau \in [\tilde \tau_0, \tilde \tau_1] }\| \bm v \|_{\bm \calX_2(\Gamma_{\tilde \tau})} \lesssim_{\tilde \tau_0, \tilde \tau_1} \| {\bm v}_0 \|_{\bm \calX_2(\Gamma_{\tilde \tau_0})}, \label{eqenergyestSSNLWLWP}
    \ee 
    for some constant independent of ${\bm v}_0$. 
\end{lemma}
\begin{proof}
  Let $\tbv(\tilde \tau, \tilde z) = \bm v(\tau, z)$. Using the Duhamel formulation  \eqref{eqDuhamelformfree} from Corollary \ref{coroLWPlinearwaveGamma}, we have 
  \bee
    \tbv(\tilde \tau_1) = \tilde U_{\rm free}(\tilde \tau_1 - \tilde \tau_0) \tbv(\tilde \tau_0) + \int_{\tilde \tau_0}^{\tilde \tau_1}\tilde U_{\rm free}(\tilde \tau_1 - \tilde \tau') \left(\begin{array}{c}
     0  \\
     \frac{\frakc}{\frakc^2 - |\frakd|^2} (\tilde v^{(1)}(\tilde \tau'))^3
\end{array}\right) d\tilde \tau' 
  \eee
  Since $|\nabla^k(\frac{\frakc}{\frakc^2 - |\frakd|^2})| \lesssim_k 1$ for $k = 0, 1$, we can easily obtain the nonlinear estimate by Sobolev embedding that 
  \[ \left\| \frac{\frakc}{\frakc^2 - |\frakd|^2} (\tilde v^{(1)})^3 \right\|_{H^1} \lesssim \| v^{(1)}\|_{W^{1, 4}} \|v^{(1)} \|_{L^8}^2 + \| v^{(1)} \|_{L^6}^3 \lesssim \| \tbv \|_{\bm \calX_2(\RR^4)}^3, \]
  and the nonlinear difference estimate 
  \[ \left\| \frac{\frakc}{\frakc^2 - |\frakd|^2} \left( (\tilde v^{(1)})^3 - (\tilde w^{(1)})^3 \right) \right\|_{H^1} \lesssim \left(\| \tbv \|_{\bm \calX_2(\RR^4)}^2 + \| \tbw \|_{\bm \calX_2(\RR^4)}^2 \right) \| \tbv - \tbw \|_{\bm \calX_2(\RR^4)}.   \]
  Hence we can obtain the local well-posedness via the standard application of Banach fixed point theorem for $\tbv(\tilde \tau) - \tilde U_{\rm free}(\tilde \tau - \tilde \tau_0) \tbv(\tilde \tau_0)$ in a short time interval. 
\end{proof}

To define the ansatz on an initial time-slice without invoking derivatives, we denote the modulation parameter set as 
\[  \vec q := (\nu, \a, a, \beta) \in (0,\infty) \times \RR^3,  \]
and introduce the
 functions $\frakC_{\uvq;\pm}, \frakD_{\uvq;\pm}$ with parameters $\uvq = (\unu, \ualpha, \ua, \ubeta)$ as 
\begin{align}
  \frakC_{\uvq;\pm}(z_\pm) &= \unu^{-1} \left( 1 \pm (\ua - \ubeta \unu^{-1}) \pa_{z_\pm^1} \frakf_\pm (z_\pm)  \right) ((\pa_1 W)_{\unu,\pm \ua}  \chi_{\rm out})(z_\pm) \nonumber  \\
  & + \unu^{-1}(\unu - \ualpha) \pa_{z_\pm^1} \frakf_\pm (z_\pm) ((\Lambda W)_{\unu,\pm \ua} \chi_{\rm out})(z_\pm) 
  + (W_{\unu,\pm \ua} \pa_1 \chi_{\rm out})(z_\pm) \label{eqdeffrakC} \\
  \frakD_{\uvq;\pm}(z_\pm) &= \left( 1 - \unu^{-1}(\unu - \ualpha) ( 1 - \Lambda_{2,z_\pm}\frakf_\pm(z_\pm))\right) ((\Lambda W)_{\unu,\pm \ua} \chi_{\rm out})(z_\pm)\nonumber \\
  &\pm \unu^{-1} \left( \ua - (\ua -\ubeta \nu^{-1})  ( 1 - \Lambda_{2,z_\pm}\frakf_\pm(z_\pm)) \right)  ((\pa_1 W)_{\unu,\pm \ua}  \chi_{\rm out})(z_\pm) \nonumber \\
  &+ W_{\unu,\pm \ua} (z_\pm) \Lambda_{2,\pm}\chi_{\rm out}(z_\pm). \label{eqdeffrakD}
\end{align}
where $\frakf_\pm$ is from \eqref{eqdeffrakfpm}).
Notice that assuming the modulation condition $\dot \nu = \nu - \a$ and $\dot a = a - \beta \nu^{-1}$ \eqref{id:def-nu}, we can compute using \eqref{eqderivformula5} and \eqref{eqderivformula7} that
\be 
     \frakC_{\vec q, \pm}(z_\pm) = \pa_{z_\pm^1} (W_{\nu, \pm a} \chi_{\rm out})(z_\pm), \quad \frakD_{\vec q, \pm}(z_\pm) = (\pa_{\tau_\pm} + \Lambda_{z_\pm}) (W_{\nu, \pm a} \chi_{\rm out})(z_\pm). \label{eqidentityfrakCD}
    \ee 

\begin{lemma}[Modulation Set-up] \label{lem: mod set up} There exist $\tilde \tau_0^* \gg 1$ and $0 < \umu^*, \unu^* \ll 1$ such that the following holds for any $\tilde \tau_0 \ge \tilde \tau_0^*$: 
for any 
\[\unu \in (0, \unu^*], \quad  \ualpha \in [\unu/2, 2\unu], \quad |\ua| \le \unu^2 |\ln \unu|^3, \quad |\ubeta| \le \unu^3|\ln \unu|^3, \]
 and $\bm \eta_0 \in \bm \calX_2(\Gamma_{\tilde \tau_0})$ with 
\be 
\umu:=  \| \bm \eta_0 \|_{(\dot H^1 \times L^2)(\Gamma_{\tilde \tau_0})} + \unu \| \bm \eta_0 \|_{(\dot H^2 \times \dot H^1)(\Gamma_{\tilde \tau_0})} \le \umu^*, \label{eqetainitialsize}
\ee 
there exist $\tilde \tau_1 > \tilde \tau_0$ and a unique solution $\bm v \in C^0([\tilde \tau_0, \tilde \tau_1], \bm \calX_2(\Gamma_{\tilde \tau}))$ solving \eqref{eqNLWSS} with initial data 
\begin{align}
  v^{(1)} \big|_{\Gamma_{\tilde \tau_0}}  &=\sum_\pm \sigma_\pm^{-1} \left( W_{\unu, \pm \ua} \chi_{\rm out}  + \ualpha \phi_{\unu, \pm \ua}^{(1)} \pm  \ubeta \psi_{\unu, \pm \ua}^{(1)} + \unu \tilde \phi_{\unu, \pm \ua}^{(1)}  \right) (z_\pm) + \eta_0^{(1)}, \label{eqbmvdecomposeinitial1}\\
  v^{(2)} \big|_{\Gamma_{\tilde \tau_0}} &= \sum_\pm \frac{\sigma_\pm^{-2}}{\sqrt{1-l^2}}\Bigg[\pm l\frakC_{\uvq;\pm} +\ualpha\left( \phi_{\unu, \pm \ua}^{(2)} \pm l \partial_{z^1_\pm} \phi_{\unu, \pm \ua}^{(1)} \right)\chi_{\delta^*} \pm \ubeta \left( \psi_{\unu, \pm \ua}^{(2)} \pm l \partial_{z^1_\pm} \psi_{\unu, \pm \ua}^{(1)} \right)\chi_{\delta^*}  \nonumber \\
& \quad +\frakD_{\uvq;\pm} (1-\chi_{\delta^*}) + \unu\left( \tilde \phi_{\unu, \pm \ua}^{(2)}\pm l \partial_{z^1_\pm} \tilde \phi_{\unu, \pm \ua}^{(1)}  \right) \Bigg](z_\pm)+\eta_0^{(2)}  \label{eqbmvdecomposeinitial2}
\end{align}
with $\frakC_{\unu,\ualpha;\pm}, \frakD_{\unu,\ualpha;\pm}$ defined as in \eqref{eqdeffrakC}-\eqref{eqdeffrakD}, and the following assertions hold: 
\begin{enumerate}
 \item {\rm Decomposition and modulation conditions:} The solution $\bm v$ enjoys the decomposition \eqref{id:ansatz-v(1)}-\eqref{id:ansatz-v(2)} on $\cup_{\tilde \tau \in [\tilde \tau_0, \tilde \tau_1]} \Gamma_{\tilde \tau}$ with unique $\bm w \in C^0([\tilde \tau_0, \tilde \tau_1], \bm \calX_2(\Gamma_{\tilde \tau}))$ and unique $\a, \nu, a, \beta \in C^1([\tilde \tau_0, \tilde \tau_1])$, which satisfy the modulation conditions \eqref{id:def-nu}-\eqref{id:def-alpha}. 
\item {\rm Estimates:} On $\tilde \tau \in [\tilde \tau_0, \tilde \tau_1]$, we have 
\begin{align}
    |\nu(\tilde \tau) - \unu| + |a(\tilde \tau) - \ua|&\lesssim \unu (\umu + \unu^3) , \label{eqmodsetupest}\\
     |\alpha(\tilde \tau) - \ualpha| + \unu^{-1} |\beta(\tilde \tau) - \ubeta| &\lesssim \umu + \unu^3, \label{eqmodsetupest1}\\ 
    \unu^{-1} \left( \|w^{(1)} \|_{\dot H^1(\Gamma_{\tilde \tau})}  +  |\ln \nu|^{-\frac 12} \| w^{(2)} \|_{L^2(\Gamma_{\tilde \tau})} \right) &+ \| \bm w \|_{(\dot H^2 \times \dot H^1)(\Gamma_{\tilde \tau})} \lesssim \unu^{-1}(\umu + \unu^3). \label{eqmodsetupest2}
\end{align}
 \item {\rm Evolutionary equation of $\bm w_+$ on enlarged flat region:} Let $\bm w_+$ defined as \eqref{id:def-vectorial-w+}, then it satisfies in $\{|z_+| \le 10 \delta^*\}$ the evolutionary equation 
 \be
\begin{split}
    &\left[ \pa_{\tau_+} - \left( \begin{array}{cc}
     -\Lambda_{z_+} & 1 \\
     \Delta_{z_+}+ V_{\nu, a}^{(0)} & -\Lambda_{0, z_+}
 \end{array}\right) \right] \bm w_+ \\
 =& \bmMod + \bmMod' + \bm E + \bm R_{+;{\rm other}} + \begin{pmatrix}
     0 \\
    V_+^{(1)} \e_+^{(1)} + N_+(\e_+^{(1)})
 \end{pmatrix}
\end{split} \label{eqevotbw+10}
\ee 
where the all terms are defined as in \eqref{eqevotbw+}. 
\end{enumerate}

\end{lemma}
\begin{proof} The existence and uniqueness of $\bm v$ solving \eqref{eqNLWSS} follows from the local well-posedness theory Lemma \ref{lemLWPNLWSS}. Since $\tilde \tau \mapsto \bm v \big|_{\Gamma_{\tilde \tau}}$ is continuous in $\bm \calX_2(\Gamma_{\tilde \tau})$, with $\tilde \tau_1 - \tilde \tau_0$ small enough, we can decompose $\bm v \big|_{\Gamma_{\tilde \tau}}$ as in \eqref{eqbmvdecomposeinitial1}-\eqref{eqbmvdecomposeinitial2} with $\bm \eta_0$ replaced by $\bm \eta(\tilde \tau)$, which satisfies $ \| \bm \eta(\tilde \tau) \|_{(\dot H^1 \times L^2)(\Gamma_{\tilde \tau})} + \unu \| \bm \eta (\tilde \tau) \|_{(\dot H^2 \times \dot H^1)(\Gamma_{\tilde \tau})} \le 2 (\umu + \unu^3) \le 4\umu$, namely the same bound of \eqref{eqetainitialsize} with an additional factor $4$. Hence we will only prove the unique existence of modulation parameters and estimates \eqref{eqmodsetupest}-\eqref{eqmodsetupest2} at the initial time $\tilde \tau = \tilde \tau_0$; the case $\tilde \tau \in (\tilde \tau_0, \tilde \tau_1]$ will follow in the same way. We will omit the time-variable $\tilde \tau$ for the modulation parameters $\vec q = (\nu, \a, a, \beta)$ for simplicity.

\mbox{}

    \underline{1. Decomposition in $\bm v_+$ variable.} To begin with, we rewrite the variable $\bm v$ in $\bm v_+ = \MM_+ \bm v$ variable within the region $\{ |z_+| \le \delta^*\}$ where $\tilde \tau = \tau_+$. 
    
    For the target ansatz \eqref{id:ansatz-v(1)}-\eqref{id:ansatz-v(2)}, we have from \eqref{eqrelationv+e+w+1} and \eqref{eqrelationv+e+w+3} that\footnote{We omit the spatial variable $z_+$ for notational simplicity.}
    \begin{align}
      v_+^{(1)}(\tilde \tau_0)\big|_{B_{\delta^*}} &= W_{\nu, a} + \sigma_+ \sigma_-^{-1} W_{\nu, -a}(z_-) + \a \phi_{\nu, a}^{(1)} + \beta \psi_{\nu, a}^{(1)} + \nu \tilde \phi_{+; \nu, a}^{(1)} + w_+^{(1)}(\tilde \tau_0)\big|_{B_{\delta^*}} \label{eqdecompansatzv+1} \\ 
      v_+^{(2)}(\tilde \tau_0)\big|_{B_{\delta^*}} &= (\pa_{\tau_+} + \Lambda_{z_+})\left(\sigma_+\sigma_-^{-1} W_{\nu, -a} (z_-) \right)  + \a \phi_{\nu, a}^{(2)} + \beta \psi_{\nu, a}^{(2)} + \nu \tilde \phi_{+; \nu, a}^{(2)} + w_+^{(2)}(\tilde \tau_0)\big|_{B_{\delta^*}},  \nonumber
    \end{align}
    where $\bm w_+ = \MM_+ \bm w$ as in \eqref{id:def-vectorial-w+}. 

    Moreover, using the modulation condition \eqref{id:def-nu}, the identity \eqref{eqidentityfrakCD} and the computation \eqref{eqcomputationI0+-}, we can rewrite the formula of $v_+^{(2)}$ as 
    \be 
     v_+^{(2)}(\tilde \tau_0)\big|_{B_{\delta^*}} = \frakE_{\vec q, -}  +  \a \phi_{\nu, a}^{(2)} + \beta \psi_{\nu, a}^{(2)} + \nu \tilde \phi_{+; \nu, a}^{(2)} + w_+^{(2)}(\tilde \tau_0)\big|_{B_{\delta^*}}, \label{eqdecompansatzv+2}
     \ee
where
\be 
 \frakE_{\vec q, -} (z_+) =\sigma_+^2 \sigma_-^{-2} \left(\frakD_{\vec q, -} (z_-(z_+))  -l \frakC_{\vec q, -} (z_-(z_+))\right) - l\pa_{z_+^1}(\sigma_+ \sigma_-^{-1} W_{\nu, -a}(z_-(z_+))).
 \label{eqdecompansatzv+21} 
    \ee

    For the initial decomposition \eqref{eqbmvdecomposeinitial1}-\eqref{eqbmvdecomposeinitial2}, we denote $\bm \eta_{+,0} = \MM_+ \bm \eta_0$, and from the definition of $\bm \MM_\pm$ \eqref{eqdefMMpm}, the initial bound \eqref{eqetainitialsize} clearly implies 
    \be 
    \| \bm \eta_{+,0} \|_{\dot H^1 \times L^2(B_{\delta^*})} + \unu \| \bm \eta_{+,0} \|_{\dot H^2 \times \dot H^1(B_{\delta^*})} \lesssim \umu. \label{eqeta+0smallness}
    \ee 
    Since $\supp \phi_{\nu, a}^{(1)}, \supp (\phi_{\nu, a}^{(2)} - \nu^{-1} (\Lambda W)_{\nu, a}), \supp \tbphi_{+; \nu, a} \subset B_{\delta^*}$ from Proposition \ref{pr:PSP} and Lemma \ref{lem:correction-interaction}, $\chi_{\rm out} \big|_{B_1} = 1$, we can compute using \eqref{eqbmvdecomposeinitial1}-\eqref{eqbmvdecomposeinitial2}:
    \be
      v_+^{(1)}(\tilde \tau_0)\big|_{B_{\delta^*}} = W_{\unu, \ua} + \ualpha \phi_{\unu, \ua}^{(1)} + \ubeta \psi_{\unu, \ua}^{(1)} + \unu \tilde \phi_{\unu, \ua}^{(1)} + \sigma_+ \sigma_-^{-1} W_{\unu, -\ua}(z_-) + \eta_{+,0}^{(1)}\big|_{B_{\delta^*}} \label{eqdecompinitialv+1}
    \ee 
    Further with $\frakf_\pm\big|_{B_{\delta^*}} = 0$, we see $\frakC_{\uvq, +}\big|_{B_{\delta^*}} = \unu^{-1} (\pa_1 W)_{\unu, \ua}(z_\pm)$, and hence with $\frakE$ defined from \eqref{eqdecompansatzv+21}, 
    \begin{align}
        v_+^{(2)}(\tilde \tau_0)\big|_{B_{\delta^*}} = \frakE_{\uvq, -} + \ualpha \phi_{\unu, \ua}^{(2)} + \ubeta \psi_{\unu, \ua}^{(2)} + \unu \tilde \phi_{\unu, \ua}^{(2)} + \eta_{+,0}^{(2)}\big|_{B_{\delta^*}}. \label{eqdecompinitialv+2}
    \end{align}

    \mbox{}

    \underline{2. Determination and estimate of $(\nu, a)$ and evolutionary equation \eqref{eqevotbw+10}.} 
    We first determine $\nu$ and $a$ through the orthogonality condition \eqref{id:def-alpha}. 
For notational simplicity, we use $\e_+^{(1)}$ from \eqref{eqrelationv+e+w+3} as (in $\{|z_+| \le \delta^* \}$) 
    \be 
    \begin{split}
\e_+^{(1)} &:= w_+^{(1)}+ \a \phi_{\nu, a}^{(1)}+ \beta \psi_{\nu, a}^{(1)} + \nu \tilde \phi_{+; \nu, a}^{(1)} = v_+^{(1)}  - W_{\nu, a} -\sigma_+\sigma_-^{-1} W_{\nu, -a}(z_-) \\
&= 
    W_{\unu, \ua} - W_{\nu, a} + \sigma_+\sigma_-^{-1}( W_{\unu, -\ua}(z_-) - W_{\nu, -a}(z_-))  + \ualpha \phi_{\unu, \ua}^{(1)} + \ubeta \psi_{\unu, \ua}^{(1)} + \unu \tilde \phi_{\unu, \ua}^{(1)} +\eta_{+,0}^{(1)}.
\end{split} \label{eq:def bar w+1}
    \ee 
    And we can easily bound
    \be 
  \e_+^{(1)} = O_{\dot H^1(B_{\delta^*})}\left(\frac{|\nu - \unu|}{\unu} + \frac{|a - \ua|}{\unu} + \umu\right) + O_{L^\infty(B_{\delta^*})} (|\ualpha| + |\beta|\unu^{-1} + \unu) \label{eq:bound bar w+1}
    \ee
        Noticing the orthogonalities of $\phi_{\nu, a}^{(1)}$ \eqref{eqeigenorthocond}, $\psi_{\nu, a}^{(1)}$ \eqref{eqeigenorthocond-translation} and $\tilde \phi_{+; \nu, a}^{(1)}$ \eqref{id:interaction-corrector-ortho}, we define the functionals $\bm \calG_0 = (\calG_{0, 0}, \calG_{0, 1})$ as  
        \be
    \begin{split}
      \calG_{0, j}(\nu, a, \eta_{+,0}^{(1)}; \uvq) := &(\e_+^{(1)}, (\Phi_j\chi_M)_{\nu, a}) = (w_+^{(1)}, (\Phi_j\chi_M)_{\nu, a})
\quad j = 0, 1. 
\label{eqdefcalG0}
\end{split}
    \ee 
    which in particular is independent of $\a, \beta$. 
    
    Now we look for $\nu = \nu(\eta_{+,0}^{(1)};\uvq)$ such that the orthogonality condition \eqref{id:def-alpha} holds, namely $\bm \calG_0 = 0$. We can compute  for $j = 0, 1$ that
    \be 
     |\calG_{0, j}(\unu, \ua, \eta_{+,0}^{(1)}; \uvq)| \le \| \eta_{+,0}^{(1)}\|_{L^4(B_{\delta^*})} \| (\Phi_j\chi_M)_\unu \|_{L^{\frac 43}} \lesssim \umu \unu^2. \label{eqcalG0boundnonshap}
    \ee 
    
    Then we bound estimate the $\pa_\nu, \pa_a$ derivatives. For $\nu \in [\unu/2, 2\unu], a \in [\ua - \unu, \ua + \unu]$, applying the non-degeneracy of inner products \eqref{eq:def M0} and \eqref{eq:bound bar w+1}, we have 
    \begin{align}
        &\pa_\nu \calG_{0,j}(\nu, a, \eta_{+,0}^{(1)}; \uvq) \nonumber \\
        =&\nu^{-1} \left(( \Lambda W)_{\nu, a} + \sigma_+ \sigma_-^{-1} (\Lambda W)_{\nu, -a} (z_-), (\Phi_j \chi_M)_{\nu, a} \right) + \left( \e_+^{(1)}, -\nu^{-1} (\Lambda(\Phi_j\chi_M))_{\nu, a}\right)   \nonumber \\
        =& \delta_{j,0} \kappa_M \nu + O(\nu^3) + O(|\nu - \unu| + | a - \ua | + \unu \umu) + O(|\ualpha| + |\ubeta| \unu^{-1} + \unu)\unu^2 \nonumber \\
         =&  \delta_{j,0} \kappa_M \unu + O(\unu^3 + \unu \umu + |\nu - \unu| + |a - \ua|) \label{eq:compute calG0 panu}  
    \end{align}
    and similarly, with $\pa_a W_{\nu, \pm a}(z_\pm) = \mp \nu^{-1} (\pa_1 W)_{\nu, \pm a}(z_\pm)$, 
    \begin{align}
      &  \pa_a \calG_{0,j}(\nu, a, \eta_{+,0}^{(1)}; \uvq)
         \nonumber \\
  =&\nu^{-1} \left( (\pa_1 W)_{\nu, a} - \sigma_+ \sigma_-^{-1} (\pa_1 W)_{\nu, -a} (z_-), (\Phi_j \chi_M)_{\nu, a} \right) + \left( \e_+^{(1)}, -\nu^{-1} (\pa_1 (\Phi_j\chi_M))_{\nu, a}\right)  \nonumber \\
 = &\delta_{j,1} \kappa_M' \unu + O(\unu^3 + \unu \umu + |\nu - \unu| + |a - \ua|),\label{eq:compute calG0 paa}  
    \end{align}
    Hence within the range  $|\nu -\unu| \le \unu(\umu + \unu^2), |a-\ua| \le \unu(\umu + \unu^2)$, these estimates imply the uniform non-degenerate Jacobian
    \be 
    \pa_{\nu, a} \bm \calG_0 = {\rm diag} (\kappa_M, \kappa_M') \unu + O(\unu(\umu + \unu^2)) \label{eq: nondeg Jacobian calG}
    \ee
    Combined with \eqref{eqcalG0boundnonshap} and with $\umu^*, \unu^* \ll 1$, an application of quantitative implicit function theorem implies the unique existence of $\nu = \nu(\eta_{+,0}^{(1)}; \uvq), a = a(\eta_{+,0}^{(1)}; \uvq)$ such that $\bm \calG_0(\nu, a, \eta_{+,0}^{(1)}; \uvq) = 0$ with the bound $|\unu - \nu| + |\ua - a| \le \unu \umu$; in particular $\nu, a$ satisfy  \eqref{eqmodsetupest} (we also need the $\unu^3$ as additional margin for $\tilde \tau \in (\tilde \tau_0, \tilde \tau_1]$). 

    \mbox{}

    \underline{3. Determination and estimate of $\a, \beta$.} 
    
    \underline{\textit{3.1. Derivation of linear system.}} With the modulation condition \eqref{id:def-nu} and the evolutionary equation $\bm w_+$ in $\{ |z_+| \le \delta^* \}$ \eqref{eqevotbw+}, we differentiate $\calG_{0, j}(\nu, a, \eta_{+,0}^{(1)}; \uvq) = (\e_+^{(1)}, (\Phi_j\chi_M)_{\nu, a})$ in time plus corrections from the orthogonality \eqref{id:def-alpha} to find that 
    \begin{align}
        0 &= (\pa_{\tau_+} - 2) (\e_+^{(1)}, (\Phi_j\chi_M)_{\nu, a}) \nonumber \\
        &= \left( -\Lambda_{z_+} w_+^{(1)} - 2 \e_+^{(1)} + w_+^{(2)} + (\l \a - c_I \nu) \phi_{\nu, a}^{(1)} - c_I' \nu^3 \psi_{\nu, a}^{(1)}, (\Phi_j\chi_M)_{\nu, a} \right) \nonumber \\
        &+ \left(\e_+^{(1)}, -\frac{\dot \nu}{\nu}(\Lambda(\Phi_j\chi_M))_{\nu, a}-\frac{\dot a}{\nu}(\pa_1(\Phi_j\chi_M))_{\nu, a} \right) \nonumber \\
        &=  \left(\Lambda_{z_+}(\a \phi_{\nu, a}^{(1)}+ \beta \psi_{\nu, a}^{(1)} + \nu \tilde \phi_{+; \nu, a}^{(1)})+ w_+^{(2)}, (\Phi_j\chi_M)_{\nu, a} \right) + \left(\e_+^{(1)},  \frac{\a}{\nu} (\Lambda(\Phi_j\chi_M))_{\nu, a} + \frac{\beta}{\nu^2} (\pa_1(\Phi_j\chi_M))_{\nu, a} \right) 
        \label{eqcalG1provisionaldef}
    \end{align}
    where in the last identity, we used $(\Lambda_{z_+} + 2)^* = -\Lambda_{z_+}$, $\Lambda_{z_+} f_{\nu, a} = (\Lambda f)_{\nu, a} + \frac{a}{\nu} (\pa_1 f)_{\nu, a}$, and plugged in the modulation condition \eqref{id:def-nu} to obtain $\a, \beta$. 

  To extract the $\a, \beta$ exponents in $w_+^{(2)}$, we decompose $\frakE_{\vec q, -}$ \eqref{eqdecompansatzv+21} as 
    \begin{align}
\frakE_{\vec q, -}(z_+) &=: \sigma_+^2 \sigma_-^{-2} \left[ \left( 1 - \Lambda_{2, z_-} \frakf_- + l\pa_{z_-^1} \frakf_- \right) \chi_{\rm out}  \left( \frac{\a}{\nu} (\Lambda W)_{\nu,- a}  - \frac{\beta}{\nu^2} (\pa_1 W)_{\nu,- a}  \right)\right](z_-) +  \frakE_{\nu, a, -}^{(3)}(z_+) \nonumber \\
 &=: \a \frakE_{\nu, a, -}^{(1)}(z_+) + \beta \frakE_{\nu, a, -}^{(2)}(z_+) +   \frakE_{\nu, a, -}^{(3)}(z_+)  \label{eq:decomp frakE q}
    \end{align}
where $\tilde \frakE_{\nu, a, -}^{(j)}(z_+)$ for $j = 1, 2, 3$ are independent of $\a, \beta$. 
Hence from the definition of $w_+^{(2)}$ from \eqref{eqdecompansatzv+2} and \eqref{eqdecompinitialv+2}, and that $\phi_{\nu, a}^{(2)} - \Lambda_{z_+} \phi_{\nu, a}^{(1)} = \nu^{-1} (\Lambda W)_{\nu, a} + \l\phi_{\nu, a}^{(1)}$, $\psi_{\nu, a}^{(2)} - \Lambda_{z_+} \psi_{\nu, a}^{(1)} = \nu^{-2} (\pa_1 W)_{\nu, a}$, $\tilde \phi_{+; \nu, a}^{(2)} - \tilde \Lambda_{z_+} \phi_{\nu, a}^{(1)} = -c_I \phi_{\nu, a}^{(1)} - c_I' \nu^2 \psi_{\nu, a}^{(1)}$ from \eqref{id:psp-phi}, \eqref{id:psp-psi} and \eqref{id:interaction-correction:formula-cI-tildephi}, we see that \eqref{eqcalG1provisionaldef} becomes a linear system of $(\a, \beta)$, and then of $(\a - \ualpha, \beta - \ubeta)$: 
    \be
    \begin{split}
     & \a \left[ \left( \frakE_{\nu, a, -}^{(1)}+ \nu^{-1} (\Lambda W)_{\nu, a},  (\Phi_j \chi_M)_{\nu, a} \right) -  \left(\e_+^{(1)},  \nu^{-1} (\Lambda(\Phi_j\chi_M))_{\nu, a} \right)  \right] \\
+& \beta\left[ \left(  \frakE_{\nu, a, -}^{(2)} + \nu^{-2} (\pa_1 W)_{\nu, a},  (\Phi_j \chi_M)_{\nu, a} \right)  -  \left(\e_+^{(1)}, \nu^{-2}  (\pa_1(\Phi_j\chi_M))_{\nu, a} \right)  \right] \\
=& \left(v_+^{(2)} - \frakE_{\nu, a, -}^{(3)},  (\Phi_j \chi_M)_{\nu, a} \right).
    \end{split} \label{eq:linear system alpha beta0}
    \ee

Moreover, since $\frakE_{\vec q, -}(z_+) = (\pa_{\tau_+} + \Lambda_{z_+})\left(\sigma_+\sigma_-^{-1} W_{\nu, -a} (z_-(z_+)) \right)$, we have the simpler formula for $\frakE^{(j)}_{\nu, a, -}$ in the flat region $\{|z_+| \le 10\delta^* \}$ as 
\be 
  \frakE^{(1)}_{\nu, a, -} = \sigma_+ \sigma_-^{-1} \nu^{-1} (\Lambda W)_{\nu, -a}(z_-),\quad \frakE^{(2)}_{\nu, a, -} = -\sigma_+ \sigma_-^{-1} \nu^{-2} (\pa_1 W)_{\nu, -a}(z_-).
\ee 
Thus the coefficient of $\a$ and $\beta$ in \eqref{eq:linear system alpha beta0} can be identified with $\pa_\nu \calG_{0,j}$ and $\nu^{-1} \pa_a \calG_{0,j}$. Finally, we obtain the linear system of $(\alpha - \ualpha, \beta - \ubeta)$ as 
\be
\begin{pmatrix} \pa_\nu \calG_{0, 0} &  \pa_a \calG_{0, 0}\\
\pa_\nu \calG_{0, 1} &  \pa_a \calG_{0, 1}
\end{pmatrix} \begin{pmatrix} \alpha - \ualpha \\ (\beta - \ubeta)/\nu\end{pmatrix} 
= \begin{pmatrix} \calG_{1,0} \\ \calG_{1, 1} \end{pmatrix} \label{eq:linear system alpha beta1}
\ee 
where for $j = 0, 1$, 
\be \calG_{1, j}(\nu, a, \bm \eta_{+,0}; \uvq) =   \left(v_+^{(2)} - \frakE_{\nu, a, -}^{(3)},  (\Phi_j \chi_M)_{\nu, a} \right) - \ualpha \pa_\nu \calG_{0, j} - \ubeta \nu^{-1} \pa_a \calG_{0, j}.
\ee

\underline{\textit{3.2. Estimates.}} Notice that the matrix coefficient in \eqref{eq:linear system alpha beta1} is the non-degenerate Jacobian \eqref{eq: nondeg Jacobian calG}, the estimate \eqref{eqmodsetupest1} is reduced to the following bound of the source term
\be 
|\calG_{1, j}| \lesssim \unu (\umu + \unu^3),\quad {\rm for}\,\, j = 0, 1.
\ee 

By expanding $v_+^{(2)}$ as \eqref{eqdecompinitialv+2}, and plugging in expansion of $\frakE_{\uvq, -}$ \eqref{eq:decomp frakE q} and $\calG_{0, j}$ as in \eqref{eq:linear system alpha beta0}, we compute 
\begin{align}
    \calG_{1, j} =& \left(\e_+^{(1)}, \ualpha \nu^{-1}  (\Lambda(\Phi_j\chi_M))_{\nu, a} + \ubeta \nu^{-2}  (\pa_1(\Phi_j\chi_M))_{\nu, a} \right)  \label{eq:inner prod source 1}\\
    +& \left( \eta_{+, 0}^{(2)} + \frakE_{\uvq, -} - \frakE_{(\nu, \ualpha, a, \ubeta), -} , (\Phi_j \chi_M)_{\nu, a}  \right)  \label{eq:inner prod source 2} \\
   +& \left( \ualpha(\phi_{\unu, \ua}^{(2)} - \nu^{-1} (\Lambda W)_{\nu, a}) + \ubeta(\psi_{\unu, \ua}^{(2)} - \nu^{-2} (\pa_1 W)_{\nu, a}) + \unu \tilde \phi_{\unu, \ua}^{(2)}, (\Phi_j \chi_M)_{\nu, a}  \right)   \label{eq:inner prod source 3}
    \end{align}
    
The first inner product \eqref{eq:inner prod source 1} can be estimated as in \eqref{eq:compute calG0 panu} and \eqref{eq:compute calG0 paa} with $|\ualpha| \unu^{-1} + |\ubeta| \unu^{-2} \lesssim 1$. The second \eqref{eq:inner prod source 1} is reduced to the following $L^4(B_{\delta^*})$ or $L^\infty(B_{\delta^*})$ bound: $\| \eta_{+,0}^{(2)} \|_{L^4(B_{\delta^*})} \lesssim \umu \unu^{-1}$ from \eqref{eqeta+0smallness}; $\| \frakE_{\uvq, -} - \frakE_{(\nu, \ualpha, a, \ubeta), -} \|_{L^\infty(B_{\delta^*})} \lesssim |\unu - \nu| + |\ua - a| \lesssim \unu \umu$ in view of its definition. Lastly, for \eqref{eq:inner prod source 3}, we only show $|\ualpha \left(\phi_{\unu, \ua}^{(2)} - \nu^{-1} (\Lambda W)_{\nu, a}, (\Phi_j \chi_M)_{\nu, a}  \right)| \lesssim \unu^2(\umu + \unu^2)$ as an example, and the rest terms are bounded in a similar way. Indeed, this follows from $|\ualpha|\lesssim \unu$,  $\| (\Phi_j \chi_M)_{\nu, a} \|_{L^1} \lesssim_M \unu^3$ and from the decomposition \eqref{id:psp-phi} and pointwise estimates in Proposition \ref{pr:PSP} that
\begin{align*}& \| \phi_{\unu, \ua}^{(2)} - \nu^{-1} (\Lambda W)_{\nu, a} \|_{L^\infty(B_{\delta^*})} \\
\le& \| \Lambda_{z_+}\phi_{\unu, \ua}^{(1)} \|_{L^\infty(B_{\delta^*})} 
+ \|  \unu^{-1} (\Lambda W)_{\unu, \ua} -  \nu^{-1} (\Lambda W)_{\nu, a}, (\Phi_j \chi_M)_{\nu, a} \|_{L^\infty(B_{\delta^*})}  \\
\lesssim& 1 + \unu^{-3} (|\unu - \nu| + |\ua - a|) \lesssim \unu^{-2}(\umu + \unu^2).
\end{align*}

\mbox{}

    \underline{4. Estimate of $\bm w$.} The estimate of $\bm w$ \eqref{eqmodsetupest2} is straightforward by subtracting \eqref{eqbmvdecomposeinitial1}-\eqref{eqbmvdecomposeinitial2} from \eqref{id:ansatz-v(1)}-\eqref{id:ansatz-v(2)} respectively, and noticing that their exactly same form (in view of \eqref{eqidentityfrakCD}) to apply the bounds of $|\nu - \unu|, |a - \ua|$, $|\a - \ualpha|, |\beta - \ubeta|$ from \eqref{eqmodsetupest}-\eqref{eqmodsetupest1} (verified in Step 2-3 above). We remark that the leading order term is $((W_{\unu, \ua} - W_{\nu, a})\chi_{\rm out})(z_+)$ for $w_+^{(1)}$ and $(\a \phi_{\nu, a}^{(2)} - \ualpha \phi_{\unu, \ua}^{(2)})(z_+)\chi_{\delta^*}(z_+)$ for $w_+^{(2)}$ (noticing that $\|(\ualpha - \a)\unu^{-1} \Lambda W_{\unu, \ua} \chi_{\delta^*}\|_{L^2} \lesssim |\ualpha - \a| |\ln \unu|^\frac 12$).

\mbox{}

\underline{5. Evolutionary equation in $B_{10\delta^*}$ \eqref{eqevotbw+10}.}
Finally, we can first extend \eqref{eqevotbw+} from $B_{\delta^*}$ to $B_{10\delta^*}$, noticing that the evolution of $\bm \e_+$ \eqref{eqevotbep+} holds in this larger region, and that the decomposition \eqref{eqrelationv+e+w+2} becomes \eqref{eqrelationv+e+w+3} using the modulation condition \eqref{id:def-nu}. Next, we have $\bmMod_{sol} = 0$ again thanks to \eqref{id:def-nu}, leading to \eqref{eqevotbw+10}.
\end{proof}

\mbox{}

The unstable direction $\varphi_H$ \eqref{eqdefHnegaeigen} gives rise to a pair of stable/unstable directions for the linear propagation of $\bm w_+$ \eqref{eqevotbw+10}. We define the vector functions as 
\be 
 \bm \varphi_{{\rm u};\nu, a} = \begin{pmatrix}
    \nu^{-2} (\varphi_H)_{\nu, a} \\
    \l_H^{-1} \nu^{-1} (\varphi_H)_{\nu, a}
 \end{pmatrix},\qquad  
 \bm \varphi_{{\rm s};\nu} = \begin{pmatrix}
    \nu^{-2} (\varphi_H)_{\nu, a}  \\
    -\l_H^{-1} \nu^{-1} (\varphi_H)_{\nu, a} 
 \end{pmatrix},
\ee 
which serves as approximate unstable/stable eigenfunctions of $\calM_\nu^*$ in the sense that 
\be 
\begin{pmatrix}
    0 & - H_{0, \nu, a} \\
    1 & 0 
\end{pmatrix} \bm \varphi_{{\rm u};\nu, a} = \l_H \nu^{-1} \bm \varphi_{{\rm u};\nu, a}, \qquad   \begin{pmatrix}
    0 & - H_{0, \nu, a} \\
    1 & 0 
\end{pmatrix} \bm \varphi_{{\rm s};\nu, a} = -\l_H \nu^{-1} \bm \varphi_{{\rm s};\nu, a}. \label{eq:unstablestable eigen}
\ee 
We also denote their truncated version as 
\be 
  \tbvarphi_{{\rm u};\nu, a} = \begin{pmatrix}
    \nu^{-2} (\varphi_H \chi_{\nu^{-1/2}})_{\nu, a} \\
    \l_H^{-1} \nu^{-1} (\varphi_H \chi_{\nu^{-1/2}})_{\nu, a}
 \end{pmatrix},\qquad  
 \tbvarphi_{{\rm s};\nu, a} = \begin{pmatrix}
    \nu^{-2} (\varphi_H \chi_{\nu^{-1/2}})_{\nu, a}  \\
    -\l_H^{-1} \nu^{-1} (\varphi_H \chi_{\nu^{-1/2}})_{\nu, a} 
 \end{pmatrix}.
\ee 

Thereafter, we define functional for the stable/unstable component for $\bm w_+(\tilde \tau)$ as 
\be 
  d_{\rm r}[\bm w_+, \nu](\tilde \tau) = (\bm w_+(\tilde \tau), \tbvarphi_{{\rm r};\nu, a}),\quad {\rm r} \in \{{\rm u}, {\rm s} \}. \label{eq:def stabunstab component}
\ee

\mbox{}

\begin{lemma}[Choice of initial data]\label{lem: choice initial data}
    Let $\tilde \tau_0 \ge \tilde \tau^* \gg 1$ as in Lemma \ref{lem: mod set up}, and define $\unu$ as 
    \be  \unu = \frac{1}{64} e^{-\frakp \sqrt{\tilde \tau_0}}. \label{eqdefunu} \ee
    Fix any $\tilde{\bm \eta}_0 \in \bm \calX_2(\Gamma_{\tilde \tau_0}) \cap (C^\infty_c(\Gamma_{\tilde \tau_0}))^2$ satisfying 
    \be \unu^{-1} \| \tilde{\bm \eta}_0 \|_{\dot H^1 \times L^2(\Gamma_{\tilde \tau})} + \| \tilde{\bm \eta}_0 \|_{\dot H^2 \times \dot H^1(\Gamma_{\tilde \tau})} \le \frac{\unu}{|\ln \unu|}. \label{eqsmallnesstbeta0} \ee
    Denote $I_{\epsilon}:= [-\epsilon, \epsilon]$ for the interval with $\epsilon > 0$, and define \be  N_\unu := I_{\unu|\ln \unu|^{-\frac 12}} \times I_{\unu^2 |\ln \unu|^{-\frac 34}} \times I_{\|\pa_ 1 W \|_{L^2}^2 \unu^3 |\ln \unu|^{\frac 52}}  \times I_{\unu^2 |\ln \unu|^{\frac 32}} \subset \RR^4. \label{eq:def N unu} \ee 

    (1) For any $(\bar G_*, d_{u*}, G'_*, \bar G'_*) \in N_\unu$, 
    there exist $\ualpha, \ud, \ua, \ubeta$ satisfying (denoting $\tilde{\bm \eta}_{+, 0} = \MM_+ \tilde{\bm \eta}_0$)
    \be 
    \begin{split}
    |\bar G_* - (\unu - \ualpha)| \lesssim {\unu^2}{|\ln \unu|^{-\frac 34}},&\quad |\ud - d_{u*} + (\tilde{\bm \eta}_{+,0}, \tbvarphi_{{\rm u};\nu, a} )| \lesssim {\unu^3}{|\ln \unu|^{-\frac 34}}  \\
    \left| G'_* - \| \pa_1 W \|_{L^2}^2 \ubeta \right|\lesssim {\unu^3}{|\ln \unu|^{-\frac 14}}  ,&\quad |\bar G'_* - (\ua - \ubeta \unu^{-1})| \lesssim {\unu^2}{|\ln \unu|^{-\frac 14}} 
    \end{split}
    \label{eq: diff est ua ud}
    \ee 
    such that the following statement holds: 
    Let $\bm v \in C^\infty_c (\cup_{\tilde \tau \in [\tilde \tau_0, \tilde \tau_1]} \Gamma_{\tilde \tau})$ (for some $\tilde \tau_1 > \tilde \tau_0$) be the unique solution of \eqref{eqNLWSS} with the initial data $\bm v_{(\bar G_*, d_{u*}, G'_*, \bar G'_*)} \big|_{\Gamma_{\tilde \tau_0}}$ as \eqref{eqbmvdecomposeinitial1}-\eqref{eqbmvdecomposeinitial2} with $\tilde \tau_0, \uvq$ above and 
    \be \bm \eta_0 = \tilde{\bm \eta}_0 + \ud \| \varphi_H \|_{L^2}^{-2} \sum_\pm \MM_\pm^{-1} ( (\varphi_H \chi_{\unu^{-1/2}})_{\unu, \pm \ua}(z_\pm), 0)^\top. \label{eq:def eta 0 choice} \ee
    Its modulated decomposition \eqref{id:ansatz-v(1)}-\eqref{id:ansatz-v(2)} will satisfy 
    the modulation conditions \eqref{id:def-nu}-\eqref{id:def-alpha}, the following smallness on $[\tilde \tau_0, \tilde \tau_1]$
    \begin{align}
    |\nu(\tilde \tau) - \unu| + |a(\tilde \tau) - \ua|&\lesssim \unu^2 (\frac{\unu}{|\ln \unu|} + \unu^{-1} |\ud|),\label{eqmodsetupestinitial} \\
    |\alpha(\tilde \tau) - \ualpha| + \unu^{-1} |\beta(\tilde \tau) - \ubeta| &\lesssim \unu (\frac{\unu}{|\ln \unu|} + \unu^{-1} |\ud|),    \label{eqmodsetupestinitial1} \\
    \unu^{-1} \left( \|w^{(1)} \|_{\dot H^1(\Gamma_{\tilde \tau})}  +  |\ln \nu|^{-\frac 12} \| w^{(2)} \|_{L^2(\Gamma_{\tilde \tau})} \right) +& \| \bm w \|_{(\dot H^2 \times \dot H^1)(\Gamma_{\tilde \tau})} \lesssim \frac{\unu}{|\ln \unu|} + \unu^{-1} |\ud|,    \label{eqmodsetupestinitial2} \\
    |d_{\rm u}(\tilde \tau)| \lesssim \frac{\unu^2}{|\ln \unu|} + |\ud|,\quad &|d_{\rm s}(\tilde \tau)| \lesssim \frac{\unu^2}{|\ln \unu|} + |\ud|,
   \label{eqmodsetupestinitial3}
\end{align}
and the initial conditions
    \be \bar G(\tilde \tau_0) = \bar G_*, \quad d_{\rm u} [\bm w_+, \nu](\tilde \tau_0) = d_{u*}, \quad  G'(\tilde \tau_0) =  G_*',\quad \bar G'(\tilde \tau_0) = \bar G_*',
    \ee 
    where the functionals $\bar G, G', \bar G'$ are defined as in  \eqref{eq:def barG}, \eqref{eq:def G' functional}, \eqref{eq:def barG'} respectively\footnote{These identities are already well-defined under the assumptions here, regardless of the assumptions required in those lemmas.}.
    
    Moreover, the map $(\bar G_*, d_{u*}, G'_*, \bar G'_*) \mapsto (\ualpha, \ud, \ua, \ubeta)$ is homeomorphic from $N_\unu$ to its image.  

    (2) With fixed $\bm{\tilde \eta}_0$ satisfying \eqref{eqsmallnesstbeta0}, there exists a continuous map 
    \[ \vec \theta \mapsto (\bar G_*(\vec \theta), d_{u*}(\vec \theta), G'_*(\vec \theta), \bar G'_*(\vec \theta)),\quad [-1, 1]^4 \to N_\unu, \]
    such that: denoting the corresponding solution $\bm v_{\vec \theta}$ defined in (1), and $\nu_{0;\vec \theta} := \nu(\tilde \tau_0; \bm v_{\vec \theta})$, we have 
    \be 
    \begin{split}
    \vec Y(\vec \theta) :=& (\bar G_*(\vec \theta), d_{u*}(\vec \theta), G'_*(\vec \theta), \bar G'_*(\vec \theta))\\
    =& \left( (-\frac{\frakp^2}{2} + \frac{\frakp^2}{8} \theta_1) \frac{\nu_{0;\vec \theta}}{|\ln \nu_{0;\vec \theta}|}, \frac 52 \bar \kappa \frakp^2 \theta_2\frac{\nu_{0;\vec \theta}^2}{|\ln \nu_{0;\vec \theta}|},\theta_3 \| \pa_1 W \|_{L^2}^2 \nu_{0;\vec \theta}^3|\ln \nu_{0;\vec \theta}|^\frac 32, \theta_4 \nu_{0;\vec \theta}^2|\ln \nu_{0;\vec \theta}|^\frac 12 \right) 
    \end{split} \label{eq: theta initial bound}
    \ee 
    where $\frakp =  \sqrt{1 + \frac{1-l^4}{l^2}}$, $\bar \kappa = 2 \l_H^{-2} |(\Lambda_0 \Lambda W, \varphi_H)| + 1$ with $\l_H$ and $\varphi_H$ from \eqref{eqdefHnegaeigen}.\footnote{These choice of constants relates to the bootstrap assumptions Definition \ref{def: trapped regime}, and will be clear when this lemma is applied in proving the bootstrap proposition Proposition \ref{prop: bootstrap}. }
\end{lemma}
\begin{remark}[Constants in the estimates of $\bm w$ and $d_{\rm s}$]\label{rmk:constants bm w ds}
    In (1), we can derive the following initial bound of $\bm w$ and $d_{\rm s}$ as 
    \begin{align}
     \| \bm w \|_{((\dot{\tilde \HH}^2_{\nu(\tilde \tau_0)} \cap \dot H^1) \times H^1)(\Gamma_{\tilde \tau_0})}& \le K_{init} \left(\frac{\nu(\tilde \tau_0)}{|\ln \nu(\tilde \tau_0)|} + \frac{|d_{u*}|}{\nu(\tilde \tau_0)} \right) \label{eqmodsetupestinitial2*} \\
     |d_{\rm s}(\tilde \tau_0)| &\le K_{init, s} \left(\frac{\nu(\tilde \tau_0)^2}{|\ln \nu(\tilde \tau_0)|} + |d_{u*}| \right)  \label{eqmodsetupestinitial3*} 
    \end{align}
    for some $K_{init}, K_{init, s}> 1$ depending only on $l$.
    
    Indeed, for \eqref{eqmodsetupestinitial2*}, it suffices to show 
    \[ {\rm LHS\,\, of\,\, \eqref{eqmodsetupestinitial2}} \gtrsim {\rm LHS\,\, of\,\, \eqref{eqmodsetupestinitial2*}},\quad  {\rm RHS\,\, of\,\, \eqref{eqmodsetupestinitial2}} \lesssim {\rm RHS\,\, of\,\, \eqref{eqmodsetupestinitial2*}}. \]
    For RHS, we use $\nu(\tilde \tau_0) \sim \unu$ from \eqref{eqmodsetupestinitial} and $|\ud - d_{u*}| \lesssim \unu^2 |\ln \unu|^{-1}$ from \eqref{eq: diff est ua ud} and the $\dot H^1 \times L^2$ initial bound of $\tilde{\bm \eta}_0$. For LHS, the inequality follows from \eqref{eqcoerdottildeH23} from Lemma \ref{lem:coer of dot tilde H2} and 
    \begin{align*}
        \| w^{(1)} \|_{\dot{\tilde H}^2(\Gamma(\tilde \tau_0)} &\lesssim \| w^{(1)} \|_{(\dot H^2 \cap \dot H^1)(\Gamma(\tilde \tau_0)}, \\
        \nu^{-2} \| w_+^{(1)} \|_{L^2(B_{\nu\delta^*})}& \lesssim \nu^{-1} \| w_+^{(1)} \|_{L^4(B_{\nu\delta^*})} \lesssim \nu^{-1} \| w^{(1)} \|_{\dot H^1(\Gamma(\tilde \tau_0)}.
    \end{align*}
    For \eqref{eqmodsetupestinitial3*}, we further used $|d_{{\rm s}}| \lesssim \| w_+^{(1)} \|_{\dot H^1(B_{\delta^*})} + \nu \| w_+^{(2)} \|_{\dot H^1(B_{\delta^*})} \lesssim \unu^2|\ln \unu|^{-1} + |\ud|$ by the definition of $d_{\rm s}$.
\end{remark}

\begin{proof}[Proof of Lemma \ref{lem: choice initial data}]
 (1) Since $\| \varphi_H \|_{H^2} \lesssim 1$, we have 
  \be \unu^{-1} \| \bm \eta_0 \|_{\dot H^1 \times L^2(\Gamma_{\tilde \tau})} + \| \bm \eta_0 \|_{\dot H^2 \times \dot H^1(\Gamma_{\tilde \tau})} \lesssim \frac{\unu}{|\ln \unu|} + \unu^{-1} |\ud| \lesssim \frac{\unu}{|\ln \unu|^\frac 34}, \label{eqboundeta0initialchoice} 
  \ee 
  which enables the application of Lemma \ref{lem: mod set up} so that we can define $\vec q= \vec q(\bm \eta_{+, 0}, \uvq)$; and on $\cup_{\tilde \tau \in [\tilde \tau_0, \tilde \tau_1]} \Gamma_{\tilde \tau}$, we have the decomposition \eqref{id:ansatz-v(1)}-\eqref{id:ansatz-v(2)}, the modulation equations \eqref{id:def-nu}-\eqref{id:def-alpha} and the smallness \eqref{eqmodsetupestinitial}-\eqref{eqmodsetupestinitial1}-\eqref{eqmodsetupestinitial2}. The last estimate \eqref{eqmodsetupestinitial3} follows from \eqref{eqmodsetupestinitial2} and $|d_{{\rm r}; \nu, a}| \lesssim \| w_+^{(1)} \|_{\dot H^1(B_{\delta^*})} + \nu \| w_+^{(2)} \|_{\dot H^1(B_{\delta^*})}$ by its definition.
   The smoothness and compact support of $\bm v$ follow from standard preservation of regularity and finite-speed of propagation of wave equation. It remains to verify the choice of $\ualpha, \ud, \ua, \ubeta$
   and the homeomorphism. 
  
With the definition of $d_{\rm u}$ as \eqref{eq:def stabunstab component}, this defines the map 
 \[ (\ualpha, \ud, \ua, \ubeta) \mapsto (\bar G(\tilde \tau_0), d_{\rm u}[\bm w_+, \nu](\tilde \tau_0), G'(\tilde \tau_0), \bar G'(\tilde \tau_0)) =: (\bar G_*, d_{u*}, G'_*, \bar G'_*).\] 
 We will prove the difference estimate \eqref{eq: diff est ua ud} and that (with $\unu$ fixed)
 \be
 \begin{split}
&\frac{\pa\left(\bar G_*, d_{u*}, \unu^{-1} \| \pa_1 W \|_{L^2}^{-2} G'_* , \bar G'_*\right)}{\pa\left(\unu - \ualpha, \ud, \ubeta \unu^{-1}, \ua - \ubeta \unu^{-1}\right)} = I_4 + O(\unu |\ln\unu|^\frac 12),\\
{\rm when} \,\,\,\, &|\ualpha - \unu| \le \frac{2\unu}{|\ln \unu|^\frac 12},\,\,\,|\ud| \le \frac{2\unu^2}{|\ln \unu|^\frac 34}, \,\,\, |\ubeta| \le 2\unu^3|\ln\unu|^\frac 52, \,\,\, \left| \ua - \frac{\ubeta}{\unu} \right| \le {2\unu^2}{|\ln \unu|^\frac 32}. 
\end{split}
\label{eq: deriv est ua ud}
 \ee 
This implies that  $ (\ualpha, \ud, \ua, \ubeta) \mapsto (\bar G_*, d_{u*}, G'_*, \bar G'_*)$ is injective, and thereafter is a $C^1$-diffeomorphism within the rectangle via inverse function theorem. Using \eqref{eq: diff est ua ud} and that $|(\tilde{\bm \eta}_{+,0}, \bm \varphi_{{\rm u};\nu} \chi_{\nu^\frac 12})| \lesssim \| \tilde{\bm \eta}_{+,0}\|_{(\dot H^1 \times L^2)(B_{\delta^*})} \lesssim  \| \tilde{\bm \eta}_0 \|_{\dot H^1 \times L^2(\Gamma_{\tilde \tau})} \lesssim \frac{\unu^2}{|\ln \unu|}$, the image contains $N_\unu$ via a simple contraction principle argument, so that the inverse map $ (\bar G_*, d_{u*}, G'_*, \bar G'_*) \mapsto (\ualpha, \ud, \ua, \ubeta)$ is well-defined and homeomorphic on $N_\unu$. 
 
The rest of the proof is devoted to proving \eqref{eq: diff est ua ud} and \eqref{eq: deriv est ua ud}. As preparation, we recall the definitions of $\bar G$ \eqref{eq:def barG} and $G'$ \eqref{eq:def G' functional}, and extract their residual parts after removing the modulation parameter part: 
\begin{align}
    \bar g(\tilde \tau) &:= (\nu(\tilde \tau) - \a(\tilde \tau)) - \bar G(\tilde \tau) = \frac{(w_+^{(2)}(\tilde \tau), \nu(\tilde \tau)^{-1} (\Lambda W)_{\nu(\tilde \tau), a(\tilde \tau)} \chi_{\delta^*})}{(\Lambda W, \Lambda W \chi_{\delta^* \nu(\tilde \tau)^{-1}})},  \label{eq: def barG0 initial} \\
    g'(\tilde \tau) &:=  G'(\tilde \tau) - \beta \| \pa_1 W \|_{L^2}^2 =  (w_+^{(2)}(\tilde \tau),  (\pa_1 W)_{\nu(\tilde \tau), a(\tilde \tau)} \chi_{\delta^*})  \label{eq: def G' initial} 
\end{align}
In particular, the functional $\bar G'$ \eqref{eq:def barG'}  can be decomposed as 
\be   
 \bar G'(\tilde \tau) = \left(a(\tilde \tau) - \frac{\beta}{\nu}(\tilde \tau)\right) - \frac{g'(\tilde \tau)}{\nu(\tilde \tau) \| \pa_1 W \|_{L^2}^2}. \label{eq: def barG' initial} 
 \ee

 \mbox{}

 \underline{1. Proof of \eqref{eq: diff est ua ud}.} We first prove the estimates regarding $\bar G, G', \bar G'$. From \eqref{eq: def barG0 initial}, \eqref{eq: def G' initial} and \eqref{eq: def barG' initial}, and the bounds \eqref{eqmodsetupestinitial}-\eqref{eqmodsetupestinitial1}, it suffices to show the smallness of $\bar g_* := \bar g(\tilde \tau_0)$ and $g'_* := g'(\tilde \tau_0)$:  using $\| \nu^{-1} (\Lambda W)_{\nu, a} \chi_{\delta^*}\|_{L^2} \sim |\ln \nu|^\frac 12$, $\| (\pa_1 W)_{\nu, a}\chi_{\delta^*} \|_{L^2}\sim \nu$, and \eqref{eqmodsetupestinitial2}
 \be 
 |\bar g_*| \lesssim \frac{\unu^2 |\ln \unu|^{-\frac 14} \cdot | \ln \unu|^\frac 12}{|\ln \unu|} =\unu^2 |\ln \unu|^{-\frac 34},\quad |g'_*| \lesssim \unu^2  |\ln \unu|^{-\frac 14} \cdot \unu = \unu^3 |\ln \unu|^{-\frac 14}.   \label{eq: est bar g0}
 \ee

 For the second part of \eqref{eq: diff est ua ud}, we compute that 
 \be \bm \eta_{+, 0}\big|_{B_{\delta^*}} := \MM_+ \bm \eta_0 = \tilde{\bm \eta}_{+, 0} + \ud \| \varphi_H \|_{L^2}^{-2}   ( (\varphi_H \chi_{\unu^{-1/2}})_{\unu, \ua}, 0)^\top. \label{eq:choice eta +0}\ee 
Recalling \eqref{eqdecompansatzv+1}-\eqref{eqdecompansatzv+2} and \eqref{eqdecompinitialv+1}-\eqref{eqdecompinitialv+2}, we have 
\be 
\begin{split}
d_{u*} &= \nu^{-2} \bigg(W_{\unu, \ua} - W_{\nu, a} + \sigma_+\sigma_-^{-1}( W_{\unu, -\ua}(z_-) - W_{\nu, -a}(z_-)) + \ualpha \phi_{\unu, \ua}^{(1)} - \a \phi_{\nu, a}^{(1)} + \ubeta \psi_{\unu, \ua}^{(1)} - \beta \psi_{\nu, a}^{(1)}  \\
&\qquad + \unu \tilde \phi_{\unu, \ua}^{(1)}  - \nu \tilde \phi_{+; \nu, a}^{(1)} + \tilde \eta_{+,0}^{(1)} + \ud \| \varphi_H \|_{L^2}^{-2} (\varphi_H \chi_{\unu^{-1/2}})_{\unu, \ua},  (\varphi_H \chi_{\nu^{-1/2}})_{\nu, a}\bigg) \\
&+ \l_H^{-1} \nu^{-1} \left( (\frakE_{\uvq, -} - \frakE_{\vec q, -} ) + \ualpha \phi_{\unu, \ua}^{(2)} - \a \phi_{\nu, a}^{(2)} + \ubeta \psi_{\unu, \ua}^{(2)} - \beta \psi_{\nu, a}^{(2)}  + \unu \tilde \phi_{\unu, \ua}^{(2)} - \nu \tilde \phi_{+; \nu, a}^{(2)} + \tilde \eta_{+,0}^{(2)}, (\varphi_H \chi_{\nu^{-1/2}})_{\nu, a} \right)
\end{split} \label{eqdefdu0}
\ee 
To evaluate the inner products, we identify the key cancellations: $W_{\unu, \ua}, - W_{\nu, a} = \frac{\unu - \nu}{\nu} (\Lambda W)_{\nu, a} + \frac{\ua - a}{\nu} (\pa_1 W)_{\nu, a} + O_{L^{\infty}}(\frac{(|\unu - \nu| + |\ua - a|)^2}{\unu^3})$, $\ualpha \phi_{\unu, \ua}^{(2)} - \a \phi_{\nu, a}^{(2)} =  \ualpha(\unu^{-1} (\Lambda W)_{\unu, \ua} - \nu^{-1}(\Lambda W)_{\nu, a}) + (\ualpha - \a)\nu^{-1}(\Lambda W)_{\nu, a} + \ualpha(\underline{\l} + \Lambda)\phi_{\unu, \ua}^{(1)} - \a(\l + \Lambda)\phi_{\nu, a}^{(1)} = (\ualpha - \a)\nu^{-1}(\Lambda W)_{\nu, a} + O_{L^\infty}(\frac{|\unu - \nu|+|\ua - a|}{\unu^2} + |\ualpha - \a|)$, and similarly $\ubeta \psi_{\unu, \ua}^{(2)} - \beta \psi_{\nu, a}^{(2)} = (\ubeta - \beta)\nu^{-2}(\pa_1 W)_{\nu, a} + O_{L^\infty}(\frac{|\beta|(|\unu - \nu|+|\ua - a|)}{\unu^4} + |\unu|^{-1}|\ubeta - \beta|)$. From the orthogonality $\Lambda W,\pa_1 W \perp \varphi_H$ and the exponential decay of $\varphi_H$ \eqref{eqdefHnegaeigendecay}, we also compute 
\begin{align}  \nu^{-2}(|(\Lambda W)_{\nu, a}, (\varphi_H \chi_{\nu^{-1/2}})_{\nu, a})| + |(\pa_1 W)_{\nu, a}, (\varphi_H \chi_{\nu^{-1/2}})_{\nu, a})|) = O(\nu^{-2} e^{-c_H\nu^{-\frac 12}}), \label{eqLambdaWvarphiHcancel}\\
 \nu^{-2} ( (\varphi_H \chi_{\unu^{-1/2}})_{\unu, \ua}, (\varphi_H \chi_{\nu^{-1/2}})_{\nu, a}) = \| \varphi_H \|_{L^2}^2 + O(\frac{|\unu - \nu|+|\ua - a|}{\unu}+\nu^{-4} e^{-2c_H \nu^{-\frac 12}}). \label{eqLambdaWvarphiHcancel2}
\end{align}
Hence with $\nu \sim \unu \ll 1$ from $\tilde \tau^* \gg 1$, we have
\begin{align*}
    &\left|d_{u*} - (\tilde{\bm \eta}_{+,0}, \bm \varphi_{{\rm u};\nu} \chi_{\nu^\frac 12}) - \ud(1 + O(\frac{|\unu - \nu|+|\ua - a|}{\unu}+ \unu^{-4} e^{-2c_H \nu^{-\frac 12}}))\right| \\
    \lesssim & \unu^{-2} \left( (|\unu - \nu|+|\ua - a|)^2\unu^{-3} + |\unu - \nu| + |\ua - a| + |\ualpha - \a| + |\ubeta - \beta|\unu^{-1} \right) \unu^3 \\
    +& \unu^{-1} \left((|\unu - \nu|+|\ua - a|)\unu^{-2} + |\ualpha - \a| + |\ubeta - \beta|\unu^{-1} \right) \unu^3,
\end{align*}
which implies the second part of \eqref{eq: diff est ua ud} by plugging in the difference estimates \eqref{eqmodsetupestinitial}-\eqref{eqmodsetupestinitial1}.

\mbox{}

 \underline{2. Proof of \eqref{eq: deriv est ua ud}.} Recall from the proof of Lemma \ref{lem: mod set up} that $(\nu, a)= (\nu, a)(\eta_{+,0}^{(1)}; \uvq)$ are determined by $ \calG_{0, j}(\nu, a, \eta_{+,0}^{(1)}; \uvq) = 0$ \eqref{eqdefcalG0}; and $(\a, \beta) = (\a, \beta)(\bm \eta_{+, 0}; \uvq)$ are solved from the linear system \eqref{eq:linear system alpha beta1}, namely 
 \be 
\pa_{\nu, a}\bm \calG_0 \begin{pmatrix} \alpha  \\ \beta /\nu\end{pmatrix} 
= \begin{pmatrix} \left(v_+^{(2)} - \frakE_{\nu, a, -}^{(3)},  (\Phi_0 \chi_M)_{\nu, a} \right) \\ \left(v_+^{(2)} - \frakE_{\nu, a, -}^{(3)},  (\Phi_1 \chi_M)_{\nu, a} \right) \end{pmatrix} \label{eq:linear system alpha beta2}
\ee 
 Also here $\bm \eta_{+, 0} = \bm \eta_{+, 0}(\ud)$ as \eqref{eq:choice eta +0}.

\underline{\textit{2.1. Derivatives of $\vec q = (\nu, \a, a, \beta)$.}} We will show that with $\unu$ fixed, 
\be 
  \frac{\pa (\nu, \a, a, \beta/\nu)}{\pa (\ud, \ualpha, \ua, \ubeta/\unu)} = {\rm diag}(0, 1, 1, 1) + O(\unu). \label{eq: pa q pa uvq}
\ee 
Here $\pa_{\ubeta / \unu} = \unu \pa_{\ubeta}$. 

Indeed, by differentiating  $ \calG_{0, j}(\nu, a, \eta_{+,0}^{(1)}; \uvq) = 0$ and \eqref{eq:linear system alpha beta2} with $\uxi \in \{\ud, \ualpha, \ua, \ubeta/\unu\}$, we determine $\pa_\uxi \vec q$ as 
\begin{align}
 \pa_{\nu, a}\bm \calG_0 \begin{pmatrix} \pa_\uxi \nu \\\pa_\uxi a \end{pmatrix} &= - (\pa_\uxi v_+^{(1)}, (\Phi_j \chi_M)_{\nu, a}),  \label{eq:pa uxi nu a} \\
    \pa_{\nu, a}\bm \calG_0 \begin{pmatrix} \pa_\uxi \alpha  \\\pa_\uxi( \beta /\nu)\end{pmatrix} &=  \begin{pmatrix} \pa_\uxi \left(v_+^{(2)} - \frakE_{\nu, a, -}^{(3)},  (\Phi_0 \chi_M)_{\nu, a} \right) \\ \pa_\uxi \left(v_+^{(2)} - \frakE_{\nu, a, -}^{(3)},  (\Phi_1 \chi_M)_{\nu, a} \right) \end{pmatrix} - \pa_\uxi  (\pa_{\nu, a}\bm \calG_0) \begin{pmatrix} \alpha  \\ \beta /\nu\end{pmatrix},  \label{eq:pa uxi alpha beta}
\end{align}
where for \eqref{eq:pa uxi nu a}, we used that $\pa_\uxi \calG_{0, j} = (\pa_\uxi v_+^{(1)}, (\Phi_j \chi_M)_{\nu, a})$ when $\nu, a$ fixed. 
With $\pa_{\nu, a} \bm \calG_0$ evaluated in \eqref{eq: nondeg Jacobian calG}, we now aim to bound the source terms in \eqref{eq:pa uxi nu a} and \eqref{eq:pa uxi alpha beta}. 

For \eqref{eq:pa uxi nu a}, we compute 
\be
  \begin{split}
  \pa_\ud v_+^{(1)} =& \| \varphi_H \|_{L^2}^{-2} (\varphi_H \chi_{\unu^{-1/2}})_{\unu, \ua},\quad \pa_\ualpha v_+^{(1)} = \phi_{\unu, \ua}^{(1)}, \quad \pa_\ubeta v_+^{(1)} = \psi_{\unu, \ua}^{(1)},  \\
  \pa_\ua v_+^{(1)} =& -\unu^{-1} \left( (\pa_1 W)_{\unu, \ua} - \sigma_+ \sigma_-^{-1} (\pa_1 W)_{\unu, -\ua}(z_-)\right) \\
  +& \pa_\ua \left( \ud \| \varphi_H \|_{L^2}^{-2} (\varphi_H \chi_{\unu^{-1/2}})_{\unu, \ua} + \ualpha  \phi_{\unu, \ua}^{(1)} + \ubeta  \psi_{\unu, \ua}^{(1)} + \unu \tilde \phi_{\unu, \ua}^{(1)}\right)
  \end{split} \label{eq: pa uvq v+1}
\ee
Thereafter, using the $L^\infty$ estimate of $\phi_{\unu, \ua}^{(1)}, \psi_{\unu, \ua}^{(1)}, \tilde \phi_{\unu, \ua}^{(1)}$, the integral \eqref{eq:def M0}, and $|\ud| \le \unu^2, |\ubeta| \le \unu^2, \ualpha \sim \unu, |\unu - \nu| + |\ua - a| \le \unu^3$, we have $\pa_\uxi \calG_{0, j} = - \delta_{j, 1} \delta_{\uxi, \ua} \kappa_M' \unu + O(\unu^2)$, which implies the estimates for the derivatives of $\nu, a$ in \eqref{eq: pa q pa uvq}.

For \eqref{eq:pa uxi alpha beta}, we first expand the source terms. Note that 
\[ \begin{split} \pa_\uxi \e_+^{(1)} &= \pa_\uxi v_+^{(1)} + \frac{\pa_\uxi \nu}{\nu}\left[( \Lambda W)_{\nu, a} + \sigma_+ \sigma_-^{-1} (\Lambda W)_{\nu, -a} (z_-) \right] \\
&+ \frac{\pa_\uxi a}{\nu} \left[ (\pa_1 W)_{\nu, a} - \sigma_+ \sigma_-^{-1} (\pa_1 W)_{\nu, -a} (z_-) \right], \quad {\rm on}\,\,\{ |z_+| \le 10\delta^* \}. 
\end{split} \] 
Then with the expansion of $\pa_{\nu, a} \bm \calG_0$ from \eqref{eq:compute calG0 panu}-\eqref{eq:compute calG0 paa}, we can compute 
\begin{align*}
  \pa_\uxi( \pa_\nu \calG_{0, j}) &= -\left( \pa_\uxi v_+^{(1)}, \nu^{-1}(\Lambda(\Phi_j \chi_M))_{\nu, a}  \right) + \pa_\uxi \nu \pa_{\nu \nu} \calG_{0, j} + \pa_\uxi a \pa_{a \nu} \calG_{0, j}  \\
    \pa_\uxi (\pa_a \calG_{0, j}) &= -\left( \pa_\uxi v_+^{(1)}, \nu^{-1}(\pa_1 (\Phi_j \chi_M))_{\nu, a} \right) + \pa_\uxi \nu \pa_{\nu a} \calG_{0, j} + \pa_\uxi a \pa_{a a} \calG_{0, j}.
\end{align*}
Further noticing that the $\uxi$-dependence of the first vector in RHS of \eqref{eq:pa uxi alpha beta} comes from $\nu, a$ and $v_+^{(2)}$, we can rewrite 
\begin{align}
    &({\rm RHS\,\, of\,\,\eqref{eq:pa uxi alpha beta}_{\uxi}})_j \nonumber \\
    =& \left( \pa_\uxi v_+^{(2)}, (\Phi_j \chi_M)_{\nu, a} \right) +  \left( \pa_\uxi v_+^{(1)}, \frac{\a}{\nu}(\Lambda(\Phi_j \chi_M))_{\nu, a} + \frac{\beta}{\nu^{2}}(\pa_1(\Phi_j \chi_M))_{\nu, a}  \right) \nonumber \\
    -& \pa_\uxi \nu \left[ \left(\pa_\nu \frakE_{\nu, a, -}^{(3)},  (\Phi_j \chi_M)_{\nu, a} \right) + \left(v_+^{(2)} - \frakE_{\nu, a, -}^{(3)}, \nu^{-1} (\Lambda (\Phi_j \chi_M))_{\nu, a} \right) + \a \pa_{\nu \nu} \calG_{0, j} + \frac \beta \nu \pa_{\nu a} \calG_{0, j} \right] \nonumber \\
    -& \pa_\uxi a \left[ \left(\pa_a \frakE_{\nu, a, -}^{(3)},  (\Phi_j \chi_M)_{\nu, a} \right) + \left(v_+^{(2)} - \frakE_{\nu, a, -}^{(3)}, \nu^{-1} (\pa_1 (\Phi_j \chi_M))_{\nu, a} \right) + \a \pa_{a \nu} \calG_{0, j} + \frac \beta \nu \pa_{a a} \calG_{0, j} \right] \label{eq: decomp 7114 j}
\end{align}

Now we will show 
\be ({\rm RHS\,\, of\,\,\eqref{eq:pa uxi alpha beta}_{\uxi}})_j = \delta_{j, 0} \delta_{\uxi, \ualpha} \kappa_M \unu +  \delta_{j, 1} \delta_{\uxi, \ubeta/\unu} \kappa_M' \unu + O(\unu^2), \quad \uxi \in \{ \ud, \ua, \ualpha, \ubeta/\unu\}. \label{eq: est 7114 result}
\ee 
which clearly implies the remaining estimates in \eqref{eq: pa q pa uvq}. 
As preparation, from \eqref{eq:compute calG0 panu}-\eqref{eq:compute calG0 paa} and \eqref{eq:def bar w+1}, we can evaluate the leading orders of $(\pa_{\nu, a})^2 \calG_{0, j}$ as 
\be 
 \pa_\nu^2 \calG_{0, j} =O(1),\quad 
 \pa_{\nu a}\calG_{0, j} = -(\pa_1 W, \Lambda (\Phi_j \chi_M) )+ O(\unu^2),\quad 
 \pa_a^2 \calG_{0, j} = -(\pa_1 W, \pa_1 (\Phi_j \chi_M)) + O(\unu^2). \label{eq: prep 7114 1}
\ee 
We also record the crude bounds 
\be 
 \| v_+^{(2)}\|_{L^4(B_{\delta^*})} \lesssim 1; \qquad \| \pa_{\unu, \ua}^k \frakE_{\unu, \ua, -} \|_{L^\infty(B_{\delta^*})} + \| \pa_{\nu, a}^k \frakE_{\nu, a, -}^{(3)} \|_{L^\infty(B_{\delta^*})} \lesssim \unu^{1-k} \quad {\rm for}\,\, k = 0, 1;  \label{eq: prep 7114 2}
\ee 
and recall that the estimates regarding $\nu, a$ in \eqref{eq: pa q pa uvq} have been verified, namely
\be \pa_\uxi \nu = O(\unu),\quad \pa_\uxi a = \delta_{\uxi, \ua} + O(\unu).  \label{eq: prep 7114 3}
\ee 

\textit{Case 1. $\uxi = \ud$.} Noticing that $\pa_\ud v_+^{(2)} = 0$ from \eqref{eq:choice eta +0} and $ \|\pa_\ud v_+^{(1)} \|_{L^2} \sim \unu$ from \eqref{eq: pa uvq v+1}, and applying \eqref{eq: prep 7114 1}-\eqref{eq: prep 7114 2}-\eqref{eq: prep 7114 3}, we can easily see $|({\rm RHS\,\, of\,\,\eqref{eq:pa uxi alpha beta}}_{\ud})_j | \lesssim \unu^2$ for $j = 0, 1$ by checking that each term in its decomposition \eqref{eq: decomp 7114 j} is $O(\unu^2)$. 

\textit{Case 2. $\uxi = \ua$. } We first compute from \eqref{eq:choice eta +0} and \eqref{eqmodsetupestinitial}-\eqref{eqmodsetupestinitial1} that
\begin{align}
 v_+^{(2)} &= \frac{\alpha}{\nu} (\Lambda  W)_{\nu, a} + \frac{\beta}{\nu^2} (\pa_1 W)_{\nu, a} + O_{L^4(B_{\delta^*})} (\unu)  + O_{L^\infty(B_{\delta^*})} (\unu), \nonumber \\ 
 \pa_\ua v_+^{(2)} &= -\frac{\a}{\nu^2} (\pa_1 \Lambda W)_{\nu, a} - \frac{\beta}{\nu^3} (\pa_1^2 W)_{\nu, a} + O_{L^4(B_{\delta^*})} (1)  + O_{L^\infty(B_{\delta^*})} (1), \nonumber 
\end{align}
and evaluate from \eqref{eq: pa uvq v+1} 
\[ \pa_\ua v_+^{(1)} = - \nu^{-1} (\pa_1 W)_{\nu, a} +O_{L^4(B_{\delta^*})} (\unu)  + O_{L^\infty(B_{\delta^*})} (1).   \]
Plugging this with \eqref{eq: pa uvq v+1}, and applying \eqref{eq: prep 7114 1}-\eqref{eq: prep 7114 2}-\eqref{eq: prep 7114 3} into the decomposition \eqref{eq: decomp 7114 j}, we find the cancellation between leading order terms
\begin{align*}
    ({\rm RHS\,\, of\,\,\eqref{eq:pa uxi alpha beta}}_{\ua})_j 
    &= \left(-\frac{\a}{\nu^2} (\pa_1 \Lambda W)_{\nu, a} - \frac{\beta}{\nu^3} (\pa_1^2 W)_{\nu, a}, (\Phi_j \chi_M)_{\nu, a} \right)\\
    &+  \left(- \nu^{-1} (\pa_1 W)_{\nu, a} , \frac{\a}{\nu}(\Lambda(\Phi_j \chi_M))_{\nu, a} + \frac{\beta}{\nu^{2}}(\pa_1(\Phi_j \chi_M))_{\nu, a}  \right) \\
    &- \bigg[\left(  \frac{\alpha}{\nu} (\Lambda  W)_{\nu, a} + \frac{\beta}{\nu^2} (\pa_1 W)_{\nu, a}, \nu^{-1} (\pa_1 (\Phi_j \chi_M))_{\nu, a} \right) \\
    &\qquad \qquad - \a (\pa_1 W, \Lambda (\Phi_j \chi_M)) - \frac{\beta}{\nu} (\pa_1 W, \pa_1 (\Phi_j \chi_M)) \bigg] + O(\unu^2) \\
    &= O(\unu^2).
\end{align*}

\textit{Case 3. $\uxi = \ualpha$, $\ubeta$. } Compute
\[ \pa_\ualpha v_+^{(2)} = {\nu^{-1}} (\Lambda W)_{\nu, a} +  O_{L^\infty(B_{\delta^*})}(1),\quad  \pa_{\ubeta / \unu} v_+^{(2)} = {\nu^{-1}} (\pa_1 W)_{\nu, a} +  O_{L^\infty(B_{\delta^*})}(1),\]
and $\pa_\ualpha v_+^{(1)}, \pa_{\ubeta / \unu} v_+^{(1)}= O_{L^\infty(B_{\delta^*})}(1)$. Plus \eqref{eq: prep 7114 1}-\eqref{eq: prep 7114 2}-\eqref{eq: prep 7114 3}, 
we have 
\[  ({\rm RHS\,\, of\,\,\eqref{eq:pa uxi alpha beta}}_{\ualpha})_j  =  \left(\nu^{-1} (\Lambda W)_{\nu, a}, (\Phi_j \chi_M)_{\nu, a} \right) + O(\unu^2) = \delta_{j, 0} \kappa_M \unu+ O(\unu^2), \]
and similarly 
\[  ({\rm RHS\,\, of\,\,\eqref{eq:pa uxi alpha beta}}_{\ubeta/\unu})_j  =  \left(\nu^{-1} (\pa_1 W)_{\nu, a}, (\Phi_j \chi_M)_{\nu, a} \right) + O(\unu^2) = \delta_{j, 1} \kappa_M' \unu+ O(\unu^2), \]
That concludes the proof of \eqref{eq: est 7114 result} and hence that of \eqref{eq: pa q pa uvq}.

\mbox{}

\underline{\textit{2.2. Derivatives of $(\bar G_*, d_{{\rm u}*}, \unu^{-1} G'_*, \bar G'_*)$.}} We will prove for $\uxi \in \{ \ud, \ua, \ualpha, \ubeta/\unu\}$ that
\be
\pa_\uxi (\bar G_*, d_{{\rm u}*}, \unu^{-1} G'_*, \bar G'_*) = \left( -\delta_{\uxi, \ualpha}, \delta_{\uxi, \ud}, \|\pa_1 W \|_{L^2}^2 \delta_{\uxi, \ubeta/\unu}, \delta_{\uxi, \ua} - \delta_{\uxi, \ubeta/\unu} \right) + O(\unu |\ln \unu|^\frac 12). \label{eq: deriv est ua ud hh}
\ee 
This easily leads to \eqref{eq: deriv est ua ud} and conclude the whole proof.

Indeed, we begin by computing $\pa_\uxi \bm w_+$ with the bounds \eqref{eqmodsetupestinitial}-\eqref{eqmodsetupestinitial1}: we claim
\begin{align}
  \pa_\uxi w_+^{(1)} &= \delta_{\uxi, \ud} \| \varphi_H \|_{L^2}^{-2} (\varphi_H \chi_{\unu^{-1/2}})_{\unu, \ua} + \frac{\pa_\uxi \nu}{\nu} (\Lambda W)_{\nu, a} + \frac{\pa_\uxi a - \delta_{\uxi, \ua}}{\nu} (\pa_1 W)_{\nu, a} + O_{L^4(B_{\delta^*})}(\unu),\\
\pa_\uxi w_+^{(2)} &= O_{L^2(B_{\delta^*})}(\unu |\ln \unu|^\frac 12).
\end{align}
Indeed, the computation mainly reduced to checking the cancellation between the projected eigenfunction terms in the two formulations \eqref{eqdecompansatzv+2} and \eqref{eqdecompinitialv+2}. We compute the first cancellation for instance (using \eqref{eqmodsetupestinitial}-\eqref{eqmodsetupestinitial1} and \eqref{eq: pa q pa uvq}):
\begin{align*}
    \pa_\uxi (\ualpha \bm \phi_{\unu, \ua} - \a \bm \phi_{\nu, a}) &= \delta_{\uxi, \ualpha} (\bm \phi_{\unu, \ua}  - \bm \phi_{\nu, a}) - (\pa_\uxi \alpha - \delta_{\uxi, \ualpha}) \bm \phi_{\nu, a} - \pa_\uxi \nu (\a \pa_\nu  \bm \phi_{\nu, a}) \\
   & + \delta_{\uxi, \ua} (\ualpha \pa_\ua \bm \phi_{\unu, \ua} - \a \pa_a \bm \phi_{\nu, a}) - (\pa_\uxi a - \delta_{\uxi, \ua}) \a \pa_a \bm \phi_{\nu, a} \\
   &= (O_{L^4(B_{\delta^*})}(\unu), O_{L^2(B_{\delta^*})}(\unu |\ln \unu|^\frac 12))^\top. 
\end{align*}

Next, we are in place to check the \eqref{eq: deriv est ua ud} using the above bounds for $\pa_\uxi \bm w_+$, $\bm w_+$ \eqref{eqmodsetupestinitial2}, plus \eqref{eqmodsetupestinitial}-\eqref{eqmodsetupestinitial1} and \eqref{eq: pa q pa uvq} for $\vec q$ and $\vec q - \uvq$. Firstly, for $\pa_\ud$, we invoke \eqref{eqLambdaWvarphiHcancel}-\eqref{eqLambdaWvarphiHcancel2} to see
\begin{align*}
 \pa_\uxi d_{u*} &= \left( \pa_\uxi \bm w_+, \tbvarphi_{{\rm u}; \nu, a}\right) + \pa_\uxi \nu \left( \bm w_+, \pa_\nu \tbvarphi_{{\rm u}; \nu, a} \right) + \pa_\uxi a \left( \bm w_+, \pa_a \tbvarphi_{{\rm u}; \nu, a} \right) \\
 &= \left(\delta_{\uxi, \ud}  + O(\unu |\ln \unu|^\frac 12)\right) + O(\unu) O(\unu^2 \cdot \unu^{-1}) + O(1)O(\unu^2 \cdot \unu^{-1}) \\
 &= \delta_{\uxi, \ud}  + O(\unu |\ln \unu|^\frac 12).
\end{align*}
Next, for $\bar G_*, G'_*, \bar G'_*$, we can estimate the residuals $\bar g, g'$ from \eqref{eq: def barG0 initial}-\eqref{eq: def G' initial} as 
\[
 | \pa_\uxi \bar g| \lesssim \frac{\unu |\ln \unu|^\frac 12 \cdot |\ln \unu|^\frac 12 }{|\ln \unu| }\lesssim \unu,\qquad   |\pa_\uxi g'| \lesssim \unu^2 |\ln \unu|^\frac 12.
\]
Then with the decompositions $\bar G = \nu - \a - \bar g$, $G' = \beta \| \pa_1 W \|_{L^2}^2 + g'$, and \eqref{eq: def barG' initial} for $\bar G'$, we can obtain the desired estimates in \eqref{eq: deriv est ua ud hh} applying the bounds above and \eqref{eq: pa q pa uvq}.

\mbox{}

(2) For $\vec \theta \in [-1, 1]^4$ and $\rho \in [\unu/2, 2\unu]$, we denote 
\be
\begin{split}
  \vec Y(\rho, \vec \theta) &:= \left(
       G_*(\rho, \vec \theta), d_{u*}(\rho, \vec \theta), G'_*(\rho, \vec \theta), \bar G'_*(\rho, \vec \theta) 
  \right)\\
  &:=
    \left( (-\frac{\frakp^2}{2} + \frac{\frakp^2}{8} \theta_1) \frac{\rho}{|\ln \rho|}, \frac 52 \bar \kappa \frakp^2 \theta_2\frac{\rho^2}{|\ln \rho|},\theta_3 \| \pa_1 W \|_{L^2}^2 \rho^3|\ln \rho|^\frac 32, \theta_4 \rho^2|\ln \rho|^\frac 12 \right),
    \end{split}
\ee 
Since $\frakp, \bar \kappa \lesssim 1$, we have $\vec Y \in N_\unu$ as $\tilde \tau_0 \gg 1$, so that (1) generates the solution $\bm v \big|_{\vec Y(\rho, \vec \theta)}$. Then $\vec Y(\vec \theta)$ can be determined by finding $\rho = \rho(\vec \theta)$ such that 
\be 
  \rho = \nu(\tilde \tau_0; \bm v \big|_{\vec Y(\rho, \vec \theta)}), \label{eq: rho contraction}
\ee 
and then let $\vec Y(\vec \theta) := \vec Y(\rho(\vec \theta), \vec \theta)$. 

We now solve \eqref{eq: rho contraction} by contraction mapping. From $|d_{u*}| \lesssim \unu^2 |\ln \unu|^{-1}$ and \eqref{eq: diff est ua ud}, we have $|\ud|\lesssim \unu^2 |\ln \unu|^{-1}$ and hence 
\[ |\nu(\tilde \tau_0; \bm v \big|_{\vec Y(\rho, \vec \theta)}) - \unu| \lesssim \unu^3 |\ln \unu|^{-1} \]
by \eqref{eqmodsetupestinitial}. Moreover, from \eqref{eq: deriv est ua ud} and \eqref{eq: pa q pa uvq}, we see 
\begin{align}
    &|\pa_\rho \nu(\tilde \tau_0; \bm v \big|_{\vec Y(\rho, \vec \theta)})|\nonumber  \\
\le& \left| \frac{\pa \nu}{\pa(\ud, \ualpha, \ua, \ubeta/\unu)} \left(  \frac{\pa\left(\bar G_*, d_{u*}, \unu^{-1} G'_* , \bar G'_*\right)}{\pa(\ud, \ualpha, \ua, \ubeta/\unu)} \right)^{-1} \frac{\pa\left((\bar G_*, d_{u*}, \unu^{-1} G'_* , \bar G'_*)(\rho, \vec \theta)\right)}{\pa \rho}\right| \nonumber \\
\lesssim& \unu \cdot 1 \cdot |\ln \unu|^{-1} = \unu |\ln \unu|^{-1} \ll 1.  \label{eq:diff rho nu theta}
\end{align}
Therefore, $\rho \mapsto  \nu(\tilde \tau_0; \bm v \big|_{\vec Y(\rho, \vec \theta)})$ is a contraction mapping on $[\unu - C_* \unu^3 |\ln \unu|^{-1}, \unu + C_* \unu^3 |\ln \unu|^{-1}]$ with a $C_* \gg 1$ large enough. That determines uniquely the solution of \eqref{eq: rho contraction} and hence $\vec Y(\vec \theta)$.

Finally, the continuity (indeed differentiability) of $\vec \theta \mapsto \rho(\vec \theta)$ follows from that $\nu(\tilde \tau_0; \bm v \big|_{\vec Y(\rho, \vec \theta)})$ is differentiable w.r.t. $\vec \theta$ and \eqref{eq:diff rho nu theta}. From the definition of $\vec Y(\rho, \vec \theta)$, the map $\vec \theta \mapsto \vec Y(\vec \theta)$ is also continuous. 
\end{proof}

\section{Ansatz: II. low/high-frequency variables}\label{sec8}

In this section, we will design the high-frequency variable $\tilde w_{high}$ evolving in tilted time variable $\tilde \tau$, and low-frequency variable $\tbw_{low; \pm}$ evolving on flat Lorentz-transformed time $\tau_\pm$. We will propagate adapted estimates to conclude the bootstrap analysis.  The initial data of $\tbw_{low; \pm}$ will be determined later using results in Section \ref{sec:initialization of lorentz} and Proposition \ref{pr:order-1-self-similar-times-control} in the bootstrap regime.

To begin with, recall the spherical class projection $\PP_l$ from \eqref{eqdefPPl}, and denote $\PP_{l, \pm}$ to be the corresponding spherical class projection with respect to $z_\pm$ variable. 

For a given $L \in \NN_{\ge 0}$, we define 
\be
\PP_{\le L;\pm}:=\sum_{l =0}^L \PP_{l;\pm},\quad \PP_{> L; \pm} = 1 - \PP_{\le L;\pm}.
\ee

\subsection{High frequency variable} \label{sec16}

\subsubsection{High frequency variable and reconstruction of $w^{(1)}$, $w_\pm^{(2)}$}

Let $L \gg 1$ to be determined later. We define the high-frequency scalar variable as 
\be 
\begin{split}
    w_{high} &= \left( 1 - \sum_\pm  \sigma_\pm^{-1} \chi_{2\delta^*}(z_\pm) \PP_{\le L; \pm}\circ \sigma_\pm \right)\e^{(1)},
\end{split} \label{eqdefwhigh}
\ee 
with $\e^{(1)}$ from \eqref{eqansatzscalar1}. 

We claim the following formulas reconstructing $w^{(1)}$ in the whole space-time
and $\bm w_\pm$ in $\{ |z_\pm| \le 10\delta^*\}$, using $w_{high}$ and $\PP_{\le L; \pm} \bm w_+$: 
\begin{align}
    w^{(1)} &= w_{high} + \sum_\pm \sigma_\pm^{-1} \left[ \chi_{2\delta^*}(z_\pm) \PP_{\le L; \pm} w_\pm^{(1)} + w_{res; \pm}^{(1)}(z_\pm) \right], \label{eqdecompw1lowhigh}  \\
    w_\pm^{(1)} &= \sigma_\pm w_{high} + \chi_{2\delta^*}\PP_{\le L; \pm} w_\pm^{(1)}  + w_{res; \pm}^{(1)}, \quad {\rm for}\,\,|z_\pm| \le 10\delta^*; \label{eqdecompw1lowhigh1} \\
   \begin{split}
    w_\pm^{(2)} &= \sqrt{1-l^2} \sigma_\pm^2 (\pa_\tau + \Lambda) w_{high} \mp l \pa_{z_\pm^1} (\sigma_\pm w_{high}) 
 + \chi_{2\delta^*}(z_\pm) \PP_{\le L;\pm} w_\pm^{(2)} \\
 &+ (\Lambda_{2,z_\pm} \chi_{2\delta^*}(z_\pm))\PP_{\le L;\pm} w_\pm^{(1)} + w_{res;\pm}^{(2)},\qquad  {\rm for}\,\,|z_\pm| \le 10\delta^*. 
\end{split}\label{eqdecompw1lowhigh4}
\end{align}
where 
\begin{align}
w_{res; \pm}^{(1)}(z_\pm) &= -\PP_{> L;\pm} \left( \a \phi_{\nu, \pm a}^{(1)}(z_\pm) \pm \beta \psi_{\nu, \pm a}^{(1)}(z_\pm) + \nu \tilde \phi_{\pm; \nu, \pm a}^{(1)}(z_\pm) \right),  \label{eq:def w res 1}\\
w_{res; \pm}^{(2)}(z_\pm) &=(\pa_{\tau_\pm} + \Lambda_{z_\pm}) w_{res; \pm}^{(1)}(z_\pm)- \PP_{>; \pm}(\Mod^{(1)} + \Mod'^{(1)} + E^{(1)})  \nonumber \\
&= \Lambda_{z_\pm}  w_{res; \pm}^{(1)} - \PP_{> L;\pm} \left( (\l \a - c_I \nu) \phi_{\nu, \pm a}^{(1)}(z_\pm) - c_I' \nu^3 \psi_{\nu, \pm a}^{(1)}(z_\pm)\right).\label{eq:def w res 2}
\end{align}
The second identity for $w_{res;\pm}^{(2)}$ follows from expanding $\Mod^{(1)}, \Mod'^{(1)}, E^{(1)}$ from their definitions \eqref{def:Mod}, \eqref{def:Mod'}, \eqref{def:error-E}, and canceling with $\pa_{\tau_+} w_{res;\pm}^{(1)}$.

Indeed, from \eqref{eqdefbmw}, we have 
\be \e^{(1)} = w^{(1)} + \sum_\pm \left[  \sigma_\pm^{-1} \left( \a \phi_{\nu, \pm a}^{(1)}(z_\pm) \pm \beta \psi_{\nu, \pm a}^{(1)}(z_\pm) + \nu \tilde \phi_{\pm; \nu, \pm a}^{(1)}(z_\pm) \right) \right].\label{eq:w1 to e1} \ee
Using their compact support within $B_{\delta^*}$ and the definition of $w_{res;\pm}^{(1)}$ \eqref{eq:def w res 1}, we have 
\be 
w_{high} = \left( 1 - \sum_\pm  \sigma_\pm^{-1} \chi_{2\delta^*}(z_\pm) \PP_{\le L; \pm}\circ \sigma_\pm \right)w^{(1)} - \sum_\pm \sigma_\pm^{-1} w_{res; \pm}^{(1)}(z_\pm) 
\ee 
This implies \eqref{eqdecompw1lowhigh} and \eqref{eqdecompw1lowhigh1} since $w_+^{(1)} = \sigma_+ w^{(1)}$. 
For \eqref{eqdecompw1lowhigh4}, we first compute using 
\eqref{eqdecompw1lowhigh}, definition of $w_{res;\pm}^{(2)}$ \eqref{eq:def w res 2}, and \eqref{eqderivformula31} that
\begin{align*}
\PP_{> L;\pm} w_\pm^{(2)} &= (\pa_{\tau_\pm} +  \Lambda_{z_\pm})\PP_{> L;\pm}w_\pm^{(1)} - \PP_{>; \pm}(\Mod^{(1)} + \Mod'^{(1)} + E^{(1)}) \\
&= (\pa_{\tau_\pm} +  \Lambda_{z_\pm}) [\sigma_\pm w_{high} - (1-\chi_{2\delta^*}(z_\pm)) \PP_{\le L;\pm} w_\pm^{(1)}] + w_{res;\pm}^{(2)}
\\
&= \sqrt{1-l^2} \sigma_\pm^2 (\pa_\tau + \Lambda) w_{high} \mp l \pa_{z_\pm^1} (\sigma_\pm w_{high}) + (\Lambda_{2,z_\pm} \chi_{2\delta^*}(z_\pm))\PP_{\le L;\pm} w_\pm^{(1)} \\
&\quad - (1-\chi_{2\delta^*}(z_\pm)) \PP_{\le L;\pm} w_\pm^{(2)} + w_{res;\pm}^{(2)} ,\qquad {\rm as}\,\,|z_\pm| \le 10\delta^*.
\end{align*}
Summing up this and $\PP_{\le L;\pm} w_\pm^{(2)}$ leads to \eqref{eqdecompw1lowhigh4}. 

\mbox{}

\subsubsection{Evolution of $w_{high}$}

To begin with, we claim that 
\be 
w_{high} = \left( 1 - \sum_\pm  \sigma_\pm^{-1} \chi_{2\delta^*}(z_\pm) \PP_{\le L; \pm}\circ \sigma_\pm \right)\e^{(1)}. \label{eq:whigh to e1}
\ee 
so that we can derive the evolutionary equation of $w_{high}$ from that of $\varepsilon^{(1)}$ \eqref{eqevoeext}. 
Indeed, from \eqref{eqdefbmw}, we have
\be \e^{(1)} = w^{(1)} + \sum_\pm \left[  \sigma_\pm^{-1} \left( \a \phi_{\nu, \pm a}^{(1)}(z_\pm) \pm \beta \psi_{\nu, \pm a}^{(1)}(z_\pm) + \nu \tilde \phi_{\pm; \nu, \pm a}^{(1)}(z_\pm) \right) \right].  \label{eq:w1 to e1} \ee
Recall from Proposition \ref{pr:PSP}, Proposition \ref{pr:PSP2} and Lemma \ref{lem:correction-interaction} that $\PP_{\ge 2} \phi^{(1)} = \PP_{\ge 2}  \psi^{(1)} = \PP_{\ge 2}  \tilde \phi^{(1)} = 0$, and that $\tilde \tau = \tilde \tau_\pm$ on $\{ |z_\pm| \le 2\delta^*\}$ from \eqref{eqtiltedtimeLorentzzone}. Then we have 
\bee
 \left( 1 - \sum_\pm  \sigma_\pm^{-1} \chi_{2\delta^*}(z_\pm) \PP_{\le L; \pm}\circ \sigma_\pm \right) \left( \sigma_+^{-1}  \left( \a \phi_{\nu, a}^{(1)}(z_+) + \beta \psi_{\nu, a}^{(1)}(z_+) + \nu \tilde \phi_{+; \nu, a}^{(1)}(z_+) \right)\right) = 0
 \eee
and similarly for the $-$ term in \eqref{eq:w1 to e1}. These computations imply \eqref{eq:whigh to e1}.

Now we decompose $V_\pm$ \eqref{eqdefVpmnu} into radial part and nonradial residual part
\be 
 V_\pm = 3 W_{\nu}^2 + \left[ 3W_{\nu, \pm a}^2 -  3 W_\nu^2 + 3\calB_{\nu, \mp a}^\pm\left(2W_{\nu, \pm a}+ \calB_{\nu, \mp a}^\pm \right) \right] =:  V_\nu^{(0)} + V^{(1)}_\pm.   \label{eqVpmdecomp}
\ee 
where we introduce the shorthand notation for the other bubble
 \be
   \calB^\pm_{\nu, \mp a} (z_\pm) := \sigma_\pm \sigma_\mp^{-1} W_{\nu, \mp a} (z_\mp(z_\pm)).
\ee

We apply $\chi_{2\delta^*}(z_\pm) \PP_{\le L; \pm} \circ \sigma_\pm^3 $ to the scalar evolutionary equation of $\e^{(1)}$ \eqref{eqevoeext}, and compute using the change of variable formula \eqref{eqderivformula4} that 
\bee
&&\chi_{2\delta^*}(z_\pm) \PP_{\le L; \pm} \left(\sigma_\pm^3 \cdot ({\rm LHS\,\,of\,\,\eqref{eqevoeext}}) \right) \\
&=& \chi_{2\delta^*}(z_\pm) \PP_{\le L; \pm} \circ \left[  (\pa_{\tau_\pm} + \Lambda_{0,z_\pm}) (\pa_{\tau_\pm} + \Lambda_{z_\pm}) - (\Delta_{z_\pm} + V_\pm) \right] (\sigma_\pm \e^{(1)}) \\
&=& \chi_{2\delta^*} (z_\pm) \left[  (\pa_{\tau_\pm} + \Lambda_{0,z_\pm}) (\pa_{\tau_\pm} + \Lambda_{z_\pm}) - (\Delta_{z_\pm} + V_\nu^{(0)}) \right] \PP_{\le L; \pm} (\sigma_\pm \e^{(1)})\\
&-& \chi_{2\delta^*} (z_\pm) \PP_{\le L; \pm} (V_\pm^{(1)} \sigma_\pm \e^{(1)}) \\
&=&  \left[  (\pa_{\tau_\pm} + \Lambda_{0,z_\pm}) (\pa_{\tau_\pm} + \Lambda_{z_\pm}) - (\Delta_{z_\pm} + V_\nu^{(0)}) \right] \left( \chi_{2\delta^*}(z_\pm)\PP_{\le L; \pm} (\sigma_\pm \e^{(1)})\right) \\
&-& \left[ (\Lambda_{0, z_\pm}+\Lambda_{z_\pm}) \pa_{\tau_\pm} + \Lambda_{0, z_\pm} \Lambda_{z_\pm} - \Delta_{z_\pm}, \chi_{2\delta^*} \right] \PP_{\le L; \pm} (\sigma_\pm \e^{(1)}) - \chi_{2\delta^*} (z_\pm) \PP_{\le L; \pm} (V_\pm^{(1)} \sigma_\pm \e^{(1)}) \\
&=& \sigma_\pm^3  \left[ ( \pa_\tau + \Lambda_0) (\pa_\tau + \Lambda) - (\Delta + \sigma_\pm^{-2} V_\nu^{(0)}) \right] \left( \sigma_\pm^{-1}  \chi_{2\delta^*}(z_\pm)\PP_{\le L; \pm} (\sigma_\pm \e^{(1)}) \right) \\
&-& \left[ (\Lambda_{0, z_\pm}+\Lambda_{z_\pm}) \pa_{\tau_\pm} + \Lambda_{0, z_\pm} \Lambda_{z_\pm} - \Delta_{z_\pm}, \chi_{2\delta^*} \right] \PP_{\le L; \pm} (\sigma_\pm w^{(1)}) \\
&-& \chi_{2\delta^*} (z_\pm) \PP_{\le L; \pm} (V_\pm^{(1)} \sigma_\pm \e^{(1)}).
\eee 
Here in the last equivalence, we also used that the commutator term is supported in $\{ |z_\pm| \in [2\delta^*, 4\delta^*]\}$, while $\supp(\e^{(1)} - w^{(1)}) \subset \cup_\pm \{ |z_\pm| \le 2\delta^*\}$. 
Hence, by applying $\sigma_\pm^{-3} \chi_{2\delta^*}(z_\pm) \PP_{\le L; \pm} \circ \sigma_\pm^3 $ to \eqref{eqevoeext}, we obtain 
\be
\begin{split}
  &  \left[ ( \pa_\tau + \Lambda_0) (\pa_\tau + \Lambda) - (\Delta + \sigma_\pm^{-2} V_\nu^{(0)}) \right] \left( \sigma_\pm^{-1}  \chi_{2\delta^*}(z_\pm)\PP_{\le L; \pm} (\sigma_\pm \e^{(1)}) \right) \\
   -&\sigma_\pm^{-3} \left[ (\Lambda_{0, z_\pm}+\Lambda_{z_\pm}) \pa_{\tau_\pm} + \Lambda_{0, z_\pm} \Lambda_{z_\pm} - \Delta_{z_\pm}, \chi_{2\delta^*} \right] \PP_{\le L; \pm} (\sigma_\pm w^{(1)}) \\
   -&  \sigma_\pm^{-3} \chi_{2\delta^*} (z_\pm) \PP_{\le L; \pm} (V_\pm^{(1)} \sigma_\pm \e^{(1)}) \\
   =& \sigma_\pm^{-3} \chi_{2\delta^*}(z_\pm) \PP_{\le L; \pm} \circ \sigma_\pm^3 \left(E_{scalar} + E_{bdry} + I + N(\e^{(1)}) \right).
   \end{split} \label{eqevowhighpm}
\ee

Now subtract \eqref{eqevowhighpm} from \eqref{eqevoeext}, we have 
\be
\begin{split}
  &  \left[ ( \pa_\tau + \Lambda_0) (\pa_\tau + \Lambda) - (\Delta + V) \right] w_{high}
  \\
  = -&\sum_\pm \sigma_\pm^{-3} \left[ (\Lambda_{0, z_\pm}+\Lambda_{z_\pm}) \pa_{\tau_\pm} + \Lambda_{0, z_\pm} \Lambda_{z_\pm} - \Delta_{z_\pm}, \chi_{2\delta^*} \right] \PP_{\le L; \pm} (\sigma_\pm w^{(1)}) \\
   -& \sum_\pm \sigma_\pm^{-3} \chi_{2\delta^*} (z_\pm) [\PP_{\le L; \pm}, V_\pm^{(1)}](\sigma_\pm \e^{(1)}) \\
   +& \left( 1 - \sum_\pm \sigma_\pm^{-3} \chi_{2\delta^*}(z_\pm) \PP_{\le L; \pm} \circ \sigma_\pm^3 \right) \left( E_{scalar} + E_{bdry} + I + N(\e^{(1)}) \right).
   \end{split}  \label{eqevowhigh0} 
\ee
Here we can further expand $\e^{(1)}$ using \eqref{eqdecompw1lowhigh} and \eqref{eq:w1 to e1}. 

We recall the local high-frequency projection $\tilde\PP_{{\rm loc};>L;\pm}$ from \eqref{eqPPlocLpm}, 

and rewrite the $w_{high}$ evolution by decomposing $V$:
\be
\begin{split}
  &  \left[ ( \pa_\tau + \Lambda_0) (\pa_\tau + \Lambda) - (\Delta + \sum_\pm V \tilde\PP_{{\rm loc};>L;\pm} ) \right] w_{high}
  \\
  = & V \left( 1 - \sum_\pm  \tilde\PP_{{\rm loc};>L;\pm}  \right) w_{high} \\
  -&\sum_\pm \sigma_\pm^{-3} \left[ (\Lambda_{0, z_\pm}+\Lambda_{z_\pm}) \pa_{\tau_\pm} + \Lambda_{0, z_\pm} \Lambda_{z_\pm} - \Delta_{z_\pm}, \chi_{2\delta^*} \right] \PP_{\le L; \pm} (\sigma_\pm w^{(1)}) \\
   -& \sum_\pm \sigma_\pm^{-3} \chi_{2\delta^*} (z_\pm) [\PP_{\le L; \pm}, V_\pm^{(1)}](\sigma_\pm \e^{(1)}) \\
   +& \left( 1 - \sum_\pm \sigma_\pm^{-3} \chi_{2\delta^*}(z_\pm) \PP_{\le L; \pm} \circ \sigma_\pm^3 \right) \left( E_{scalar} + E_{bdry} + I + N(\e^{(1)}) \right).
   \end{split}  \label{eqevowhigh} 
\ee

\subsubsection{Modified evolution outside the lightcone} \label{sec813}

We design the new high-frequency variable $\tilde w_{high}$ in the following sense:
\begin{enumerate}
    \item \textit{Initialization:} $\tilde w_{high}$ matches with $w_{high}$ on the initial time slice $\tilde \tau = \tilde \tau_0$, namely
    \be 
 (\tilde w_{high}, (\pa_\tau + \Lambda) \tilde w_{high} )\big|_{\tilde \tau = \tilde \tau_0} =  (w_{high}, (\pa_\tau + \Lambda) w_{high} )\big|_{\tilde \tau = \tilde \tau_0}. \label{eq: def initial tilde whigh}
    \ee 
    \item \textit{Evolution:} We choose the evolutionary equation of $\tilde w_{high}$ as 
    \be
\begin{split}
  &  \left[ ( \pa_\tau + \Lambda_0) (\pa_\tau + \Lambda) - (\Delta + \sum_\pm V \tilde\PP_{{\rm loc};>L;\pm} ) \right] \tilde w_{high}
  \\
  = & V \left( 1 - \sum_\pm  \tilde\PP_{{\rm loc};>L;\pm}  \right) \tilde w_{high} \\
  -&\sum_\pm \sigma_\pm^{-3} \left[ (\Lambda_{0, z_\pm}+\Lambda_{z_\pm}) \pa_{\tau_\pm} + \Lambda_{0, z_\pm} \Lambda_{z_\pm} - \Delta_{z_\pm}, \chi_{2\delta^*} \right] \PP_{\le L; \pm} (\sigma_\pm w^{(1)}) \\
   -& \sum_\pm \sigma_\pm^{-3} \chi_{2\delta^*} (z_\pm) [\PP_{\le L; \pm}, V_\pm^{(1)}](\sigma_\pm \e^{(1)}) \\
   +& \left( 1 - \sum_\pm \sigma_\pm^{-3} \chi_{2\delta^*}(z_\pm) \PP_{\le L; \pm} \circ \sigma_\pm^3 \right) \left( E_{scalar} + I  \right) \\
   +& \left( 1 - \sum_\pm \sigma_\pm^{-3} \chi_{2\delta^*}(z_\pm) \PP_{\le L; \pm} \circ \sigma_\pm^3 \right) N(\e^{(1)}) \\
   =:& g_1 + g_2 + g_3 + g_4 + g_5.
   \end{split}  \label{eqevowhigh1} 
\ee
That is, compared with \eqref{eqevowhigh}, we replace the left hand variables from $w_{high}$ to $\tilde w_{high}$; while for right hand side, we keep the original variables $\e^{(1)}$ and $w^{(1)}$ appearing in the source terms except using $\tilde w_{high}$ in $g_1$ in \eqref{eqevowhigh1}, and only drop the boundary terms $E_{bdry}$.
\end{enumerate}

Since $E_{bdry}$ \eqref{eqdefEbdry0} is supported in $\cup_\pm \supp \chi'_{out}(|z_\pm|) \subset \{ |z| \ge 1+\delta'^*\}$ from \eqref{eq:def chipm 1} and \eqref{eq:def chipm 3} (where $\delta'^*$ is defined), the evolution of $\tilde w_{high}$ \eqref{eqevowhigh1} identifies with that of $w_{high}$ \eqref{eqevowhigh} within the widened lightcone $\{|z| \le 1+\delta'^*\}$. By finite-speed propagation for wave equation, we have 
\be 
  w_{high}\big|_{\{|z| < 1+\delta'^* \}} = \tilde w_{high}\big|_{\{|z| < 1+\delta'^* \}},\quad \forall \,\, \tilde \tau \ge \tilde \tau_0. \label{eqmatchhighlowlightcone}
\ee

\subsection{Low frequency variable} 
\label{sec16}
\mbox{}

\underline{Modulation parameters on flat Lorentz time-slice}
We 
define the modulation parameters depending on flat Lorentz time $\tau_\pm$ as 
\be \nu_\pm (\tau_\pm) := \nu\big|_{(\tau_\pm, z_\pm = 0)} \label{eqdefnupm}
\ee
and similarly for $\a_\pm, a_\pm, \beta_\pm$. 
We introduce the constant 
\be  c_* = (-\frakf_+)\bigg|_{z_- = 0} = \ln \left( \sigma_+ \sigma_-^{-1} \right)\bigg|_{z_- = 0} =  \ln\left( \frac{1+l^2}{1-l^2}\right), \label{eqdefclow*} \ee 

so that 
\[ \nu_\pm\big|_{(\tau_\mp + c_*, z_\mp = 0)} =  \nu_\mp\big|_{(\tau_\mp, z_\mp = 0)} = \nu \big|_{(\tau_\mp, z_\mp = 0)}.\]

We will choose a spatially-dependent averaged version of $\nu_+(\cdot + c_*)$ serving as the modulation parameter for the other bubble. Specifically, define the smoothly truncated distance function $\sfd \in C^\infty( [0, \infty))$ with
\be \sfd(t) = \begin{cases}
    t & t \in [0, \delta^*/2], \\
    \frac 23\delta^* & t \ge \delta^*,
\end{cases}\quad \sfd(t)' \ge 0. \label{eqdefsfd} \ee
With the smooth mollifier $\rho$ in Section \ref{sec04}, we define 
\be 
\bar \nu_\pm (\tau_\pm, z_\pm) = \left( \nu_\pm * \rho_{\sfd(|z_\mp(z_\pm)|)^2} \right) (\tau_\pm +c_*) = \int_\RR \nu_\pm(\tau_\pm + c_* - \sfd(|z_\mp|)^2 \mu) \rho(\mu) d\mu.  \label{eqdefbarnu+}
\ee 
Here we slightly abuse the notation by extending the definition of $\sfd$ as $\sfd(|z_\mp(z_\pm)|) = \frac 23 \delta^*$ when $|z_\pm| \ge R_*$ ($R_*$ from \eqref{eqdefzeta*0}), even though the change of variable $z_\mp(z_\pm)$ in that region may not be well-defined. 
In particular, at the center of the other bubble, this matches exactly with $\nu$:
\be \bar \nu_\pm \big|_{z_\mp = 0} = \nu \big|_{z_\mp = 0}. \label{eq: match bar nu pm}
\ee 
The properties and estimates are provided in Lemma \ref{lem:deriv est bar nu+}. Especially, one can absorb $n$ time-derivative by losing $|z_-|^{-2n}$, or gain $|z_-|^2$ at the cost of taking one time-derivative.

We also define 
\be 
  \tilde a_\pm(\tau_\pm) := a_\pm(\tau_\pm + c_*) \label{eqdeftildeapm}
\ee 
so that 
\be 
\tilde a_\pm(\tau_\pm) = a \big|_{z_\mp = 0}. \label{eq: match bar a pm}
\ee

\mbox{}

\underline{$\tilde{\bm \e}_+$ ansatz on flat Lorentz time-slice}

Define $\tbe_+ = (\tilde \e_+^{(1)}, \tilde \e_+^{(2)})^\top$ in $(\tau_+, z_+)$-coordinates as 
\be \label{eq:def tilde vec ep+}
\begin{split}
\begin{pmatrix}
    v_+^{(1)} \\ v_+^{(2)}
\end{pmatrix} = &
\begin{pmatrix}
   W_{\nu_+, a_+} \chi_{\rm out} \\ 0
\end{pmatrix} + 
\begin{pmatrix}
    \sigma_+\sigma_-^{-1}(W_{\bnu_+, -\tilde a_+} \chi_{\rm out} ) (z_-(z_+)) \\
    (\pa_{\tau_+} + \Lambda_{z_+})\left[\sigma_+\sigma_-^{-1} (W_{\bnu_+, -\tilde a_+} \chi_{\rm out} ) (z_-(z_+)) \right]
\end{pmatrix}\\
&+\zeta^* \begin{pmatrix}
    \sigma_+\sigma_-^{-1}\dot \bnu_+  \left( (y_1 \Lambda W)_{\bnu_+, -\tilde a_+} \chi_{\delta^*} \right) (z_-(z_+)) \\
   \Lambda_{z_+}\left[\sigma_+\sigma_-^{-1}\dot \bnu_+  \left( (y_1 \Lambda W)_{\bnu_+, -\tilde a_+} \chi_{\delta^*} \right) (z_-(z_+)) \right]
\end{pmatrix}
 + \begin{pmatrix}
    \tilde \e_+^{(1)} \\ \tilde \e_+^{(2)}
\end{pmatrix} 
\end{split}
\ee 
where the constant is (same as in \eqref{eqdefzeta*0})
\be \zeta^* := \pa_{z_-^1} \frakf_+\bigg|_{z_- = 0} = \pa_{z_-^1} \left(-\ln ( \sigma_+ \sigma_-^{-1}) \right)\bigg|_{z_- = 0} = \frac{2l}{1+l^2} \label{eqdefzeta*}
\ee 
where above we used $\sigma_+\sigma_-^{-1} = (1+l^2 - 2lz_-^1)/(1-l^2)$. We emphasize that we don't introduce the spatial translation for the other bubble. For notational simplicity, we denote 
\[ W_{+;{\rm other}}(z_-) := \sigma_+ \sigma_-^{-1} \left[ W_{\bnu_+, -\tilde a_+} (z_-) + \zeta^* \dot{\bar \nu}_+  (y_1 \Lambda W)_{\bnu_+, -\tilde a_+} (z_-)\chi_{\delta^*} (z_-) \right]. \]
\begin{remark} 
One motivation of introducing such correction part, in particular with the coefficient, is that for $|z_-| \ll 1$, we have 
\[ W_{\nu_-(\tau_-)}(z_-) \approx W_{\nu_+(\tau_+ + c_*)}(z_-) + \zeta^*  \dot{\nu}_+ (\tau_+ + c_*)  (y_1 \Lambda W)_{\nu_+(\tau_+ + c_*)}(z_-), \]
by noticing that 
\[\begin{split} \nu_-(\tau_-)& = \nu_+(\tau_+ + \ln (\sigma_+ \sigma_-^{-1} ))\\&= \nu_+(\tau_+ + c_*) + z_-^1 \left( \pa_{z_-^1}(\ln (\sigma_+ \sigma_-^{-1} )\right)\bigg|_{z_- = 0} \dot \nu_+(\tau_+ + c_*) + O(|\ddot \nu_+| |z_-|^2).
\end{split}\]
\end{remark}

Then similar to \eqref{eqevotbep+}, we can derive the evolutionary equation of $\tbe_+$ from that of $\bm v_+$ \eqref{eqNLWSSpm} as 
\[
\begin{split}
&\left[ \pa_{\tau_+} -   \left( \begin{array}{cc}
     -\Lambda_{z_+} & 1 \\
     \Delta_{z_+}+ \tilde V_{\nu_+, a_+}^{(0)} & -\Lambda_{0, z_+}
 \end{array}\right) \right] \tilde {\bm \e}_+ \\
 =&\begin{pmatrix}
     -(\pa_{\tau_+} + \Lambda_{z_+}) (W_{\nu_+, a_+} \chi_{\rm out}) \\ 0
 \end{pmatrix} + \begin{pmatrix}
     0 \\
     \tilde I_+ + \tilde V^{(1)}_+ \tilde \e_+^{(1)} + \tilde N_+(\tilde \e_+^{(1)})
 \end{pmatrix} \\
 +&   \begin{pmatrix}
        0 \\ 
        \left( \Delta_{z_+}  -(\pa_{\tau_+} +\Lambda_{0, z_+}) \Lambda_{z_+}  \right) ((W_{+;{\rm other}} \chi_{\rm out})(z_-))+ ((W_{+;{\rm other}}\chi_{\rm out})(z_-))^3 
    \end{pmatrix} \\
    +&  \begin{pmatrix}
        -\pa_{\tau_+}\left( \sigma_+ \sigma_-^{-1} \zeta^* \dot{\bar \nu}_+ (y_1 \Lambda W)_{\bnu_+, -\tilde a_+}(z_-) \chi_{\delta^*}(z_-) \right) \\ 
        - ( \pa_{\tau_+} +\Lambda_{0, z_+}) \pa_{\tau_+} (\sigma_+ \sigma_- (W_{\bnu_+, -\tilde a_+}\chi_{\rm out})(z_-)
    \end{pmatrix} 
\end{split}
\]
where 
\begin{align}
\tilde V_{\nu_+, a_+}^{(0)} &= 3 (W_{\nu_+, a_+}\chi_{\rm out})^2,\\
\tilde V_+^{(1)} &= 3 (W_{+;{\rm other}}\chi_{\rm out})(z_-) \left(2W_{\nu_+, a_+} \chi_{\rm out} + (W_{+;{\rm other}}\chi_{\rm out})(z_-)\right), \label{eqdeftildeV1+} \\
\tilde I_+ &= 3 W_{\nu_+, a_+}\chi_{\rm out} (W_{+;{\rm other}}\chi_{\rm out})(z_-)  \left( W_{\nu_+, a_+}\chi_{\rm out} + (W_{+;{\rm other}}\chi_{\rm out})(z_-) \right)
\\
\tilde N_+(\tilde \e_+^{(1)}) &= 3 \left( W_{\nu_+, a_+}\chi_{\rm out} + (W_{+;{\rm other}}\chi_{\rm out})(z_-) \right) (\tilde \e_+^{(1)})^2 + (\tilde \e_+^{(1)})^3. \label{eqdeftildeN+}
\end{align}
We define the main vectorial residual from the other bubble as 
\be
\begin{split}\small
    \tbR_{+;{\rm other}} = \begin{pmatrix}
        -\pa_{\tau_+}\left( \sigma_+ \sigma_-^{-1} \zeta^* \dot{\bar \nu}_+ (y_1 \Lambda W)_{\bnu_+, -\tilde a_+}(z_-) \chi_{\delta^*}(z_-) \right) \\ 
        \left( \Delta_{z_+}  -(\pa_{\tau_+} +\Lambda_{0, z_+}) \Lambda_{z_+}  \right) W_{+;{\rm other}}(z_-) + (W_{+;{\rm other}}(z_-))^3 - ( \pa_{\tau_+} +\Lambda_{0, z_+}) \pa_{\tau_+} (\sigma_+ \sigma_-^{-1} W_{\bnu_+, -\tilde a_+}(z_-)
    \end{pmatrix}
\end{split} \label{eqdeftbR+other}
\ee 
and the boundary error term supported outside the lightcone as $ \tbE_{bdry} = (\tilde E_{bdry}^{(1)}, \tilde E_{bdry}^{(2)})^\top$
\be 
\begin{split}\small
  E_{bdry}^{(1)} &= -[\Lambda_{z_+}, \chi_{\rm out}(z_+)] W_{\nu_+, a_+}(z_+), \\ 
  E_{bdry}^{(1)} &=
      \left( [\Delta_{z_+}  -\Lambda_{0, z_+} \Lambda_{z_+}, \chi_{\rm out}(z_-)] - 2[\Lambda_{z_+}, \chi_{\rm out}(z_-)] \pa_{\tau_+} \right) W_{+;{\rm other}}(z_-) \\
      &+ (W_{+;{\rm other}}^3(\chi_{\rm out}^3 - \chi_{\rm out}))(z_-) + [\Delta_{z_+}, \chi_{\rm out}(z_+)]W_{\nu_+, a_+}(z_+) + (W_{\nu_+, a_+}^3 (\chi_{\rm out}^3 - \chi_{\rm out}))(z_+),
   \end{split}
\ee 
so that the evolutionary equation of $\tbe_+$ can be rewritten as 
\be \label{eqevotildee+}
\begin{split}
&\left[ \pa_{\tau_+} -   \left( \begin{array}{cc}
     -\Lambda_{z_+} & 1 \\
     \Delta_{z_+}+ \tilde V_{\nu_+, a_+}^{(0)} & -\Lambda_{0, z_+}
 \end{array}\right) \right] \tilde {\bm \e}_+ \\
 =&    \begin{pmatrix}
    -\frac{\nu_+ - \dot \nu_+}{\nu_+} (\Lambda W)_{\nu_+, a_+} -\frac{a_+ - \dot a_+}{\nu_+} (\pa_1 W)_{\nu_+, a_+}  \\ 0 
 \end{pmatrix} \chi_{\rm out}+ \tilde{\bm R}_{+;{\rm other}} \chi_{\rm out}(z_-) \\
 &+ \tbE_{bdry} + \begin{pmatrix}
     0 \\
     \tilde I_+ + \tilde V^{(1)}_+ \tilde \e_+^{(1)} + \tilde N_+(\tilde \e_+^{(1)})
 \end{pmatrix}
\end{split}
\ee 

\mbox{}

\underline{$\tbw_+$ ansatz on flat Lorentz time-slice}

Next, we introduce the projected eigenfunctions (Proposition \ref{pr:PSP}, Proposition \ref{pr:PSP2}) at the origin and the corrections for interaction term (Lemma \ref{lem:correction-interaction}). Define $\tbw_+ = (\tilde w_+^{(1)}, \tilde w_+^{(2)})^\top$ in $(\tau_+, z_+)$-coordinates as 
\be  \label{id:ansatz-tilde-w+}
\tbe_+ = (\a_+ \bm \phi_{\nu_+, a_+} + \beta_+ \bm \psi_{\nu_+, a_+}) \chi_{\rm out} + \bar \nu_+ \tbphi_{\nu_+, a_+} + \tbw_+
\ee 

We remark that $\tbphi_{\nu_+, a_+}(z_+)$ is supported within the light cone. 

From \eqref{eq:def tilde vec ep+} and \eqref{id:ansatz-tilde-w+}, we have
\begin{align}
  v_+^{(1)} &= W_{\nu_+, a_+} \chi_{\rm out} + \sigma_+ \sigma_-^{-1}\left((W_{\bnu_+, -\tilde a_+} \chi_{\rm out} ) (z_-) + \zeta^* \sigma_+\sigma_-^{-1}\dot \bnu_+  \left( (y_1 \Lambda W)_{\bnu_+, -\tilde a_+} \chi_{\delta^*} \right) (z_-) \right)\nonumber  \\
  & + \a_+ \phi_{\nu_+, a_+}^{(1)} + \beta_+ \psi_{\nu_+, a_+}^{(1)} + \bnu_+ \tilde \phi_{\nu_+, a_+}^{(1)} + \tilde w^{(1)}_+ \\
v^{(2)}_+&= (\partial_{\tau_+}+\Lambda_{z_+})(\sigma_+\sigma_-^{-1} (W_{\bnu_+, -\tilde a_+} \chi_{\rm out})(z_-))+\zeta^*\Lambda_{z_+}[\sigma_+\sigma_-^{-1}\dot{\bar \nu}_+((y_1\Lambda W)_{\bnu_+, -\tilde a_+}\chi_{\delta^*})(z_-)] \nonumber \\
& +( \alpha_+ \phi^{(2)}_{\nu_+, a_+} + \beta_+ \psi_{\nu_+, a_+}^{(2)}) \chi_{\rm out}+\bar \nu_+ \tilde\phi^{(2)}_{\nu_+, a_+}+\tilde w^{(2)}_+,
\end{align}
Comparing this with \eqref{id:ansatz:+variable-2}, \eqref{id:ansatz:+variable} and \eqref{id:def-nu}, with $\nu = \nu_+, \a = \a_+, a = a_+, \beta = \beta_+$ on $\{ |z_+| \le 10\delta^*\}$, we see that $\tbw_+$ and $\bm w_+$ are related by 
\be \label{id:formula-tilde-w1+}
\begin{split}
\tilde w^{(1)}_+&=w^{(1)}_++ (W_{\nu, a}-W_{\nu_+, a_+})\chi_{\rm out} + (\nu - \bar \nu_+) \tilde \phi_{\nu_+, a_+}^{(1)} \\
&+\sigma_+\sigma_-^{-1} \chi_{\rm out} (z_-)\left(W_{\nu, -a} -(W_{\bnu_+, -\tilde a_+} + \zeta^* \dot \bnu_+ (y_1 \Lambda W)_{\bnu_+, -\tilde a_+}\chi_{\delta^*}) +\alpha \phi^{(1)}_{\nu, -a} - \beta \psi_{\nu, -a}^{(1)} +\nu \tilde \phi^{(1)}_{\nu, -a} \right)(z_-)
\end{split} 
\ee
and 
\be  \label{id:formula-tilde-w2+}
\begin{split}
  \tilde w^{(2)}_+&=w^{(2)}_+  + \left( (\pa_{\tau_+} + \Lambda_{z_+}) (W_{\nu, a} \chi_{\rm out})(z_+) -( \a_+ \phi_{\nu_+, a_+}^{(2)} + \beta_+ \psi_{\nu_+, a_+}^{(2)}) \chi_{\rm out} \right) (1-\chi_{\delta^*}) + (\nu_+-\bar \nu_+)\tilde \phi^{(2)}_{\nu_+, a_+} \\
  &+ (\partial_{\tau_+}+\Lambda_{z_+})[\sigma_+\sigma_-^{-1} \chi_{\rm out}(z_-) (W_{\nu, -a} -W_{\bnu_+, -\tilde a_+}+\alpha \phi^{(1)}_{\nu, -a} - \beta \psi^{(1)}_{\nu, -a}+\nu \tilde \phi^{(1)}_{\nu, -a})(z_-)]\\
  & -\zeta^*\Lambda_{z_+}[\sigma_+\sigma_-^{-1}\dot{\bar \nu}_+((y_1\Lambda W)_{\bnu_+, -\tilde a_+}\chi_{\delta^*})((z_-)]\\
  &+ \sigma_+^2\sigma_-^{-2}\left[ (\alpha \lambda - c_I \nu) \phi^{(1)}_{\nu, -a}(z_-) + c_I' \nu^3 \psi_{\nu, -a}^{(1)}(z_-)- \pa_{\tau_-} (\a \phi_{\nu, -a}^{(1)}(z_-) - \beta \psi^{(1)}_{\nu, -a}(z_-) + \nu \tilde \phi_{-; \nu, -a}^{(1)}(z_-) )\right] 
\end{split}
\ee 
These two identities holds for all $z_+ \in \RR^4$

Again, similar to \eqref{eqevotbw+10}, plugging in the projected eigen equations  \eqref{eqvecprojspec}, \eqref{id:psp-translation} and \eqref{id:interaction-corrector-equation} with the modulation condition \eqref{id:def-nu} into \eqref{eqevotildee+}, we obtain the evolutionary equation of $\tbw_+$ as 
\be
\begin{split}
    &\left[ \pa_{\tau_+} -   \left( \begin{array}{cc}
     -\Lambda_{z_+} & 1 \\
     \Delta_{z_+}+ \tilde V_{\nu_+, a_+}^{(0)} & -\Lambda_{0, z_+}
 \end{array}\right) \right] \tbw_+ \\
 =&(\widetilde{\bmMod} + \tbMod' +\widetilde{\bm E}) \chi_{\rm out} +  \tilde{\bm R}_{+;{\rm other}} \chi_{\rm out}(z_-) + \tbE_{bdry} +  \tbE_{bdry}'+ \begin{pmatrix}
     0 \\
     \tilde V^{(1)}_+ \tilde \e_+^{(1)} + \tilde N_+(\tilde \e_+^{(1)})
 \end{pmatrix}
\end{split} \label{eqevotbw}
\ee 
Here the new source terms are 
\begin{align}
    \tbMod =& -\pa_{\tau_+}\left( \a_+  \bm \phi_{\nu_+, a_+} \right) + \left( \l(\nu_+) \a_+ - c_I(\nu_+) \bar \nu_+ \right) \bm \phi_{\nu_+, a_+} \label{eqdeftbSPSP} \\
        \tbMod' =&- \pa_{\tau_+} (\beta_+ \bm \psi_{\nu_+, a_+})- c_I'(\nu_+) \bar \nu_+ \nu_+^2 \bm \psi_{\nu_+, a_+}\label{eqdeftbSPSP'} \\
\tbE =& -\pa_{\tau_+}\left(\bar \nu_+ \tbphi_{\nu_+, a_+} \right)  + \a_+ \bm R + \beta_+ \bm R' + \bar \nu_+ \tilde{\bm R} \nonumber \\
 +& \begin{pmatrix}
    0  \\
     \tilde I_+ - \bar \nu_+ \left(\frac{6(1-l^4)}{l^2} + 3c_{*2} (z_+^1-a_+) \right) (W_{\nu_+, a_+})^2
 \end{pmatrix} \label{eqdeftbE}  \\
 \tbE_{bdry}' =&\left[\left( \begin{array}{cc}
     -\Lambda_{z_+} & 1 \\
     \Delta_{z_+}+ \tilde V_{\nu_+, a_+}^{(0)} & -\Lambda_{0, z_+}
 \end{array}\right), \chi_{\rm out} \right] (\a_+ \bm \phi_{\nu_+, a_+} + \beta_+ \bm \psi_{\nu_+, a_+})
 \end{align}
In particular, we have exploited that $\bnu_+$ is independent of $z_+$ on the support of $\tbphi_{\nu_+, a_+}(z_+)$, and that $\supp  (\tilde \e_+^{(1)} - \tilde w_+^{(1)}) \subset B_{\delta^*}$ so that $\tilde V^{(0)}_{\nu_+, a_+} (\tilde \e_+^{(1)} - \tilde w_+^{(1)}) = V^{(0)}_{\nu_+, a_+} (\tilde \e_+^{(1)} - \tilde w_+^{(1)})$. 

\mbox{}

\underline{Evolution of $\PP_{\le L; \pm}  \tbw_\pm$}

We apply $\PP_{\le L; +}$ to the evolutionary equation of $\tbw_+$ \eqref{eqevotbw}. Since $\PP_{\le L; +}$ is commutable with $\pa_{\tau_+}$, $\Lambda_{z_+}$, $\Lambda_{0,z_+}$, $\Delta_{z_+}$, 
we have 
\be
\begin{split}
    &\left[ \pa_{\tau_+} - \left( \begin{array}{cc}
     -\Lambda_{z_+} & 1 \\
     \Delta_{z_+}+ \tilde V_{\nu_+, a_+}^{(0)} & -\Lambda_{0, z_+}
 \end{array}\right) \right] \PP_{\le L; +}  \tbw_+ \\
 =& \PP_{\le L; +} (\tbMod + \tbMod' + \tbE) \chi_{\rm out} + \PP_{\le L; +}\left(\tbR_{+;{\rm other}} \chi_{\rm out}(z_-)  + \tbE_{bdry} +  \tbE_{bdry}' \right) \\
 &\quad + \begin{pmatrix}
     0 \\
     [\PP_{\le L; +}, \tilde V_{\nu_+, a_+}^{(0)}] \tilde w_+^{(1)} + \PP_{\le L; +}( \tilde V^{(1)}_+ \tilde \e_+^{(1)} + \tilde N_+(\tilde \e_+^{(1)}))
 \end{pmatrix}
\end{split} \label{eqevowlow} 
\ee 

We also record the difference between $\tbw_+$ and $\bm w_+$ in $\{ |z_\pm| \le 10\delta^*\}$,
\be
\begin{split}
   &\PP_{\le L; +}(\tbw_+ - \bm w_+) \\
   =& \PP_{\le L;+}\begin{pmatrix}
       (\nu_+ - \bnu_+) \tilde \phi_{\nu_+,  a_+}^{(1)} + \sigma_+ \sigma_-^{-1} (W_{\nu_+, -a_+} - W_{\bnu_+, -\tilde a_+} )(z_-) \\
       (\nu_+ - \bnu_+) \tilde \phi_{\nu_+,  a_+}^{(2)} +(\pa_{\tau_+}+ \Lambda_{z_+})( \sigma_+ \sigma_-^{-1} (W_{\nu_+, -a_+} - W_{\bnu_+, -\tilde a_+} )(z_-))   
   \end{pmatrix} ,\quad {\rm for }\,\, |z_\pm| \le 10\delta^*,  
   \end{split} \label{eqreconloww+}
\ee
which easily follows from \eqref{id:formula-tilde-w1+}-\eqref{id:formula-tilde-w2+} and the cancellation \eqref{eqrelationpatauLambda+}.

\mbox{}

\underline{Modified evolution outside the lightcone}

Finally, similar to Section \ref{sec813}, we design $\tbw_{low; \pm}$ by modifying the evolution of $\PP_{\le L; \pm} \tbw_+$ outside the lightcone. More specifically, under the assumption of Corollary \ref{coro:low-freq-initial-est}, 
\begin{enumerate}
    \item \textit{Initialization:} We can define $\tbw_{low;+}(\tau_{+, 0})$ by Remark \ref{rmk:low-freq-initial-est}.
    \item \textit{Evolution:} We choose the evolutionary equation of $\tbw_{low;+}$ (and similarly for $\tbw_{low;-}$) as 
\be
\begin{split}
    &\left[ \pa_{\tau_+} - \left( \begin{array}{cc}
     -\Lambda_{z_+} & 1 \\
     \Delta_{z_+}+ V_{\nu_+, a_+}^{(0)} & -\Lambda_{0, z_+}
 \end{array}\right) \right]  \tbw_{low; +} \\
  =& \PP_{\le L; +}[(\tbMod + \tbMod')\chi_{\nu^{-1}} + \tbE \chi_{\rm out}]  + \PP_{\le L; +}\left(\tbR_{+;{\rm other}} \chi_{\rm out}(z_-) \right) \\
 &\quad + \begin{pmatrix}
     0 \\
     [\PP_{\le L; +}, V_{\nu_+, a_+}^{(0)}] \tilde w_+^{(1)} + \PP_{\le L; +}( \tilde V^{(1)}_+ \tilde \e_+^{(1)} + \tilde N_+(\tilde \e_+^{(1)}))
 \end{pmatrix} \tilde \chi_+
\end{split} \label{eqevowlow1} 
\ee 
where the smooth, radial truncation $\tilde \chi_+ = \tilde \chi_+(z_+)$ is 
\be\tilde \chi_+ = \begin{cases}
        1 & {\rm in}\,\, B_1 \\
        0 & {\rm outside} \,\, B_{1+\delta''^*}.
    \end{cases} \label{eq:def tilde chi} \ee
    with $\delta''^*$ from Lemma \ref{lemspacelikeSigmas} (5). 
\end{enumerate}
Compared with \eqref{eqevowlow}, we have the following changes:
\begin{itemize}
    \item replace the left hand variables from$\PP_{\le L; +} \tbw_+$ to $\tbw_{low;+}$, while for right hand side, we keep the original variables $\tilde \e_+^{(1)}$ and $\tilde w_+^{(1)}$ appearing in the source terms;
    \item drop the boundary terms $\tbE_{bdry}, \tbE_{bdry}'$;
    \item replace the truncation $\chi_{\rm out}$ for modulation terms $\tbMod, \tbMod'$ to a larger $\chi_{\nu^{-1}}$ truncation;
    \item add the truncation $\tilde \chi_+$ for the potential and nonlinearity terms;
    \item replace $\tilde V^{(0)}_{\nu_+, a_+}$ on both sides by $V^{(0)}_{\nu_+, a_+}$, namely dropping the truncation $\chi_{out}^2$. 
\end{itemize} 
We stress that the evolutionary equation of $\tbw_{low;+}$ identifies with that of $\PP_{\le L; +} \tbw_+$ \eqref{eqevowlow} in the region $\{|z_+| \le 1 \}$. 
Hence, similar to the evolution of $\tilde w_{high}$ in Section \ref{sec16}, by finite-speed of propagation for wave equation, we then have 
\be 
 \PP_{\le L; +} \tbw_+ \big|_{\{ |z_+| < 1 \} } = \tbw_{low;+} \big|_{\{ |z_+| < 1 \} },\quad \forall \tau_+ \ge \tau_{+,0}. \label{eqmatchhighlowlightcone}
\ee

\section{Bootstrap analysis: Set up}\label{sec:bootstrap}

\subsection{Bootstrap assumptions} \label{sec91}

\begin{definition}[Choice of truncation scale $M$ and truncation frequency $L$]\label{def: ML}
Define $C_H, C_{\Phi_j} > 0$ with $j= 0, 1$ as\footnote{Here $C_{\Phi_j} \in (0, \infty)$ thanks to the asymptotics $|\Phi_j(x)| \sim |x|^{-4-j}$ when $|x| \gg 1$ by their definitions \eqref{eqdefPhiPsi0}.}
\be 
\label{eq:def CH CPhi0}
C_H := \sup_{\substack{\nu \le 10^{-2} \\ |a| \le \nu|\ln \nu|^{-1}}} \| H_{0, \nu, a} \|_{\dot \HH_{\nu}^2(\RR^4) \to L^2(\RR^4)},\quad C_{\Phi_j} := \sup_{M \ge 1} M^{2+j} \| \Phi_j(\chi_M - 1) \|_{L^2(\RR^4)}.
\ee 
Then define $C_{cut}, C_{cut}' > 0$ as 
\be 
C_{cut} := \frac{3 C_H^2 C_{\Phi_0} \| \Phi_0 \|_{L^2(\RR^4)}}{16}, \quad C_{cut}' := \frac{6 C_H^2 C_{\Phi_1} \| \Phi_1 \|_{L^2(\RR^4)}}{\| \pa_1 W \|_{L^2(\RR^4)}}. \label{eq:def C cut}
\ee 
Recall $c_{1*} > 0$ from \eqref{eqlowfreqenergyest3} in Proposition \ref{proplinearcorenergyest}. There exists $M_3 \ge 1$ such that for all $M \ge M_3$, 
\be 
  4 (C_{cut} M^{-2}+ 4 C_{cut}' M^{-3}) \le c_{1*} |\ln M|^{-3}. \label{eq: M large energy}
\ee 
With $M_0, M_1, M_2$ from \eqref{eq:def M0}, Lemma \ref{lemcoerH0} and, Remark \ref{rmkcoerdamp} respectively, we choose 
\[ M = \max \{ M_0, M_1, M_2, M_3\}. \]

Recall $L_1, L^0$ from Corollary \ref{coro: local Mora H2 H1} and Proposition \ref{prophighfreqest} respectively. We choose 
\[ L= \max \{ L_0, L_1, 10\}. \] 
\end{definition} 

\begin{definition}[Trapped regime] \label{def: trapped regime} Let $l \in (0, 1)$. Fix $M, L$ as in Definition \ref{def: ML}. Let $\tilde \tau_0 \gg 1$, $\tilde \tau_1 \in (\tilde \tau_0, \infty]$, and $\bm v$ being a smooth, axis-symmetric w.r.t. $\vec e_1$ and even-in-$z_1$ solution of \eqref{eqNLWSS} on $\cup_{\tilde \tau \in [\tilde \tau_0, \tilde \tau_1)}\Gamma_{\tilde \tau}$. Assume the related variables $\bm w, \bm w_+$ and modulation parameters $\nu, a, \a, \beta$ defined as in Section \ref{sec7} with the modulation conditions \eqref{id:def-nu}-\eqref{id:def-alpha} satisfied on $[\tilde \tau_0, \tilde \tau_1)$, and $\tilde w_{high}$ defined in Section \ref{sec16}. We say the solution $\bm v$ is trapped on $[\tilde \tau_0, \tilde \tau_1)$ if the following estimates are satisfied on $[\tilde \tau_0, \tilde \tau_1)$ with constants $K_0 \ge 1, C_4 \ge C_3 \ge C_2 \ge 1$: 
    \begin{enumerate}
    \item {\rm Initial smallness}: At $\tilde \tau = \tilde \tau_0$, with $\dot{\tilde \HH}_\nu^2(\Gamma_{\tilde \tau_0})$ defined as \eqref{eqdefdotHHnu2normGamma} and $d_{\rm s}$ defined as \eqref{eq:def stabunstab component}, 
    \begin{align} \|\bm w (\tilde \tau_0)\|_{((\dot{\tilde \HH}_\nu^2\cap \dot H^1) \times H^1)(\tilde \Gamma_{\tilde \tau_0})} &\le C_{init} \frac{\nu(\tilde \tau_0)}{|\ln \nu(\tilde \tau_0)|} \label{eqinitialsmallness}\\
    |\nu(\tilde \tau_0)-\unu| &\le \unu^2,\quad {\rm where}\,\,\,\, \unu =  \frac{1}{64} e^{-\frakp \sqrt{\tilde \tau_0}}, \label{eqinitialsmallness2} \\
    |d_{\rm s}[\bm w_+, \nu](\tilde \tau_0)| &\le C_{init, s} \frac{\nu(\tilde \tau_0)^2}{|\ln \nu(\tilde \tau_0)|}  \label{eqinitialsmallness3} 
\end{align}
where $C_{init} = (3\bar \kappa \frakp^2 + 1) K_{init}$, $C_{init, s} = (3\bar \kappa \frakp^2 + 1) K_{init, s}$ with $K_{init}, K_{init, s} > 1$ from \eqref{eqmodsetupestinitial2*}-\eqref{eqmodsetupestinitial3*} in Remark \ref{rmk:constants bm w ds}, $\frakp$ from \eqref{eqdeffrakpbarkappa} and $\bar \kappa$ from \eqref{eq:def bar kappa}. 

        \item {\rm Bounds for modulation parameters}: For $\tilde \tau \in [\tilde \tau_0, \tilde \tau_1)$,
        \begin{align}
            K_0^{-1} e^{-\frakp \sqrt{\tilde \tau}} \le \nu(\tilde \tau) &\le K_0 e^{-\frakp \sqrt{\tilde \tau}} \label{eqbootassump1}\\
  \frac{\frakp^2}{4} \frac{\nu}{|\ln \nu|}  \le -\dot \nu &\le \frakp^2 \frac{\nu}{|\ln \nu|} \label{eqbootassump2} \\
  |a| &\le \nu^2 |\ln \nu|^2 \label{eqbootassump101} \\
  |\dot a| &\le \nu^2 |\ln \nu| \label{eqbootassump102} 
        \end{align}
        where 
        \be 
\frakp := \sqrt{1 + \frac{1-l^4}{l^2}}
\label{eqdeffrakpbarkappa}
\ee 
    \item {\rm Bounds for stable/unstable functionals}: For $\tilde \tau \in [\tilde \tau_0, \tilde \tau_1)$, with $d_{\rm s}, d_{\rm u}$ defined as \eqref{eq:def stabunstab component}, 
    \begin{align}
      |d_{\rm s}[\bm w_+, \nu](\tilde \tau)| &\le 2C_{init,s} \frac{\nu^2}{|\ln \nu|}  \label{eqbootassump9}  \\
   |d_{\rm u}[\bm w_+, \nu](\tilde \tau)|& \le 3 \bar \kappa \frakp^2 \frac{\nu^2}{|\ln \nu|}  \label{eqbootassump10} 
   \end{align}
   where
   \be \bar \kappa = 2 \l_H^{-2} |(\Lambda_0 \Lambda W, \varphi_H)| + 1 \label{eq:def bar kappa} \ee 
   with $\l_H$ and $\varphi_H$ from \eqref{eqdefHnegaeigen}, and $C_{init,s} > 3\bar \kappa \frakp^2$ is from \eqref{eqinitialsmallness3}.
    \item {\rm Bounds for remainder variable}: For $\tilde \tau \in [\tilde \tau_0, \tilde \tau_1)$,
    \begin{itemize}
        \item {\rm Low-regularity bound}: 
        \be 
 \| \bm w \|_{(\dot H^1 \times L^2)(\tilde \Gamma_{\tilde \tau})} \le \epsilon_*/(8C_\chi),\quad C_\chi := 1 + \sup_{r > 0} r|\chi'(r)|, \label{eqbootassump3}
        \ee 
        where $\epsilon_* \ll 1$ is a small enough absolute constant such that any initial data $\|\bm u_0 \|_{(\dot H^1 \times L^2)(\RR^4)} \le \epsilon_*$ implies a global-in-time solution $\bm u$ solving \eqref{eqNLW1}.
\item {\rm High-regularity bound for low-frequency variable}: With $\dot \HH_\nu^2(B_{10\delta^*})$ from \eqref{eqdefdotHHnu2norm}, 
\be
 \| \PP_{\le L;\pm} \bm w_{\pm}\big|_{\tau_\pm = \tilde \tau} \|_{(\dot \HH_\nu^2 \times H^1)(B_{10\delta^*})} \le C_2 \frac{\nu}{|\ln \nu|} \label{eqbootassump4}
 \ee 
\item {\rm High-regularity bound for high-frequency variable}: With $\dot{\tilde \HH}^2( \Gamma_{\tilde \nu})$ from  \eqref{eqdefdotHHnu2normGamma},
\be 
 \| (\tilde w_{high}, (\pa_\tau + \Lambda) \tilde w_{high}) \|_{(\dot{\tilde \HH}^2 \times \dot H^1)(\tilde \Gamma_{\tilde \tau})} \le C_3 \frac{\nu}{|\ln \nu|}  \label{eqbootassump5}
 \ee
\item {\rm High-regularity bound in the exterior region}: 
\be 
  \| (1 - \chi_{\rm in}) F \bm w  \|_{\left( \dot H^2 \times \dot H^1 \right)  (\tilde \Gamma_{\tilde \tau})} \le C_4 \nu \label{eqbootassump8}
\ee 
    \end{itemize}
    \end{enumerate}
\end{definition}

\subsection{Immediate corollaries of bootstrap assumptions} 
\label{sec92}

In this subsection, we will state and prove the basic conclusions of the bootstrap assumptions. We begin with elementary bounds for the projected eigenfunctions.

  \begin{lemma}[Boundedness for projected eigenfunctions and more]\label{lem: a shift high freq} Let $M$ fixed as in Definition \ref{def: ML}, and $0<\nu< \min\{10^{-2}, (4M)^{-1}\delta^*\}$, $|a| \le \nu |\ln \nu|^{-1}$ as required by Proposition \ref{pr:PSP}, Proposition \ref{pr:PSP2} and Lemma \ref{lem:correction-interaction}. 
\begin{enumerate}
    \item For $\phi_{\nu, a} \in \{ \phi_{\nu, a}^{(1)}, \tilde \phi_{+; \nu, a}^{(1)},  \tilde \phi_{+; \nu, a}^{(2)}\}$, $j_1, j_2, j_3 \in \{0, 1, 2\}$ that 
    \begin{align} \| \Lambda^{j_1} (\nu \pa_\nu)^{j_2} (\nu\pa_a)^{j_3} \phi_{\nu, a}\|_{H^1} &\lesssim |\ln \nu|^{-1},\quad \|\Lambda^{j_1} (\nu \pa_\nu)^{j_2} (\nu\pa_a)^{j_3} \phi_{\nu, a} \|_{\dot \HH_\nu^2 \cap L^\infty} 
    \lesssim 1,
    \label{eqbddofphiinSobo}\\
    \|\Lambda^{j_1} (\nu \pa_\nu)^{j_2} (\nu\pa_a)^{j_3} \psi_{\nu, a}^{(1)}\|_{H^1} &\lesssim |\ln \nu|^{\frac 12},\quad \| \Lambda^{j_1} (\nu \pa_\nu)^{j_2} (\nu\pa_a)^{j_3} \psi_{\nu, a}^{(1)}\|_{\dot \HH^2_\nu\cap L^\infty} \lesssim \nu^{-1}.\label{eqbddofphiinSobo2} 
    \end{align}
    \item {\rm High frequency estimates:}
     For $L' \ge 3$, 
  \be 
  \begin{split}
    \| \PP_{L'} \bm \phi_{\nu, a} \|_{(\HH^2_\nu \times H^1)(B_{10\delta^*})}  &\lesssim_{L'} \nu^{-1} (|a|/\nu)^{L'}, \\
     \| \PP_{L'} \bm \psi_{\nu, a} \|_{(\HH^2_\nu \times H^1)(B_{10\delta^*})} &\lesssim_{L'} \nu^{-2} (|a|/\nu)^{L'-1}, \\
       \| \PP_{L'} \tbphi_{+; \nu, a} \|_{(\HH^2_\nu \times H^1)(B_{10\delta^*})} &\lesssim_{L'} (|a|/\nu)^{L'} + \nu^2 (|a|/\nu)^{L'-1}.
    \end{split}
  \ee
  and 
  \be 
      \| \PP_{L'} (f^{(n)})_{\nu, a} \|_{H^k(B_{10\delta^*})} \lesssim_{f^{(n)}, L'} \nu^{1-k} (|a|/\nu)^{L'-n-1},\quad {\rm for}\,\,k \ge 0,\,\, n \ge 0, 
  \ee 
  where $f^{(n)}(x) = \bar f^{(n)}(|x|)Y^0_n(x/|x|) \in C^\infty(\RR^4)$ belongs to the $n$-th harmonic class and has decay
   \be 
 |\nabla_x^k (f^{(n)})| \lesssim_k \la x \ra^{-k-2},\quad \forall\,\,k\ge 0; \quad n \ge 0, \label{eq: high freq f cond}
  \ee 
  The same estimates still hold if we replace $\bm \phi$ by $(\nu \pa_\nu)^m \Lambda_n \bm \phi$ for any $m, n \ge 0$ (similarly for $\bm \psi, \tbphi$), and $\PP_{L'}$ by $\PP_{\ge L'}$. 
\end{enumerate}
 \end{lemma}
 \begin{proof}
From the definition of $\phi_{\nu, a}^{(1)},\psi_{\nu, a}^{(1)}, \tilde \phi_{+; \nu, a}^{(1)}$ using $\phi_0, \psi_0, \tilde \phi_0$, and the pointwise estimates of $\phi_0, \psi_0, \tilde \phi_0$ and their derivatives easily leads to \eqref{eqbddofphiinSobo2}. Taylor expansion and pointwise bound lead to (2) (in particular, we exploited that $O(\la x \ra^{-3})$ is integrable in $L^2(\RR^4)$).
 \end{proof}

\begin{lemma}[Basic estimates]\label{lem: basic est boot}
Assume the trapped regime of Definition \ref{def: trapped regime}. The following estimates for $\tilde \tau \in [\tilde \tau_0, \tilde \tau_1)$ hold true when $\tilde \tau_0 \gg 1$:
\begin{enumerate}
    \item {\rm Modulation parameters:} 
    \begin{align}
          \nu / 2 \le \a \le 2\nu,  \label{eqbootassump6} \\
    |\beta| \le 2\nu^3 |\ln \nu|^2  \label{eqbootassump103}
    \end{align}
\item {\rm Boundedness of $\bm w_\pm$.} 
\be
 \|  \bm w_\pm (\tilde \tau) \|_{(\HH^2_\nu \times H^1)(B_{10\delta^*})}  \lesssim C_3 \nu |\ln\nu|^{-1}.  \label{eq: bootstrap bound w+}
 \ee

\item {\rm Boundedness of $\e^{(1)}$ and $\e_+^{(1)}$:}
\begin{align}
\| \e^{(1)} \|_{\dot{\tilde  \HH}_\nu^2(\Gamma_{\tilde \tau})} \lesssim C_4 \nu, \quad \| F\e^{(1)} \|_{\dot H^1(\Gamma_{\tilde \tau})}& \lesssim 1,\label{eqbootboundfore11}\\
\| F \e^{(1)}  \|_{\dot W^{1, 4}(\Gamma_{\tilde \tau})} \lesssim C_4 \nu; \quad  \| F \e^{(1)} \|_{L^p(\Gamma_{\tilde \tau})} &\lesssim_p (C_4 \nu)^{1 - \frac 4p}, \quad {\rm for}\,\,p \in [4, \infty), 
   \label{eqSobolevestep1}
   \end{align}
    where $\dot{\tilde \HH}_\nu^2(\Gamma_{\tilde \tau})$ was defined in \eqref{eqdefdotHHnu2normGamma}. And for $\e_+^{(1)}$, denoting $\Omega_+ := \{ |z_+| \le R_* \}$ with $R_*$ from \eqref{eqdefzeta*0}, we have 
   \begin{align}
  \| \e_+^{(1)} \|_{L^p(\Gamma_{\tilde \tau} \cap \Omega_+)} \lesssim_p (C_4 \nu)^{1 - \frac 4p}, \quad {\rm for}\,\,p \in [4, \infty); \label{eqSobolevesttildee+1} \\
 \sum_{ j = 0, 1} \left[ \left\| \frac{\nu^\frac 12 \e_+^{(1)} }{(\nu + |\cdot + j\zeta^* \vec e_1|)^\frac 52}   \right \|_{L^2(\Gamma_{\tilde \tau} \cap \Omega_+)} + \left\|   \frac{\nabla_{z_+} \e_+^{(1)}}{  |\cdot + j \zeta^* \vec e_1|}   \right \|_{L^2(\Gamma_{\tilde \tau} \cap \Omega_+)} \right] \lesssim C_4 \nu;
  \label{eqSobolevesttildee+2} \\
  \| \nabla_{z_+} \e_+^{(1)}  \|_{L^4(\Gamma_{\tilde \tau} \cap \Omega_+)} \lesssim C_4 \nu.  \label{eqSobolevesttildee+3}
   \end{align}

\item {\rm Almost orthogonality condition.} 
For $j = 0, 1, 2, 3, 4$,
\begin{align}
  |(w_+^{(1)}, (\Phi_j \chi_M)_{\nu, a})| &= 0, \label{eqlowfreqorthoassump1} \\
   |(w_+^{(2)}, (\Phi_j \chi_M)_{\nu, a})| &\lesssim \nu^3 | \ln \nu|^{-1}. \label{eqlowfreqorthoassump2}  \\
  | (w_+^{(2)}, (\varphi_H \chi_{\nu^{-\frac 12}})_{\nu, a})| &\lesssim \nu^3 | \ln \nu|^{-1}.  \label{eqlowfreqorthoassump3}
\end{align}

\item {\rm Estimates of residual potential and nonlinearity:}
\begin{align}
  \|V_+^{(1)} \e_+^{(1)}\|_{H^1(B_{10\delta^*})} &\lesssim C_4 \nu^2.  \label{eqcalRintpmest5} \\
 \| N_+(\e_+^{(1)}) \|_{H^1(B_{10\delta^*})}+ \| N(\e^{(1)}) \|_{\dot H^1(\Gamma_{\tilde \tau})} &\lesssim C_4^2 \nu^\frac 32 \label{eq: nonlinearity est}
\end{align}

\item {\rm Estimate of residual terms: } Recall $\bm E$ from \eqref{def:error-E}, $R^{ext}_- = R^{ext}_-(z_+)$ from \eqref{eqRextformula} and $R_{+;{\rm other}}$ from \eqref{id:def-R+,other2}. We have 
\begin{align}
\| \bm E \|_{(\HH^2_\nu \times H^1)(B_{10\delta^*})} &\lesssim \frac{\nu}{|\ln \nu|},  \label{eqcalRintpmest2}\\
R^{ext}_-\big|_{B_{10\delta^*}}, R_{+;{\rm other}}^{(2)} \big|_{B_{10\delta^*}} &= \dot \a O_{L^\infty(B_{10\delta^*})}(1) + \dot \beta O_{L^\infty(B_{10\delta^*})}(1) + O_{L^\infty(B_{10\delta^*})}(\nu|\ln \nu|^{-1}). \label{bd:pointwise-Rext-}
\end{align}

\end{enumerate}
\end{lemma}
\begin{proof}
(1) This simply follows from the modulation equations \eqref{id:def-nu} and the bounds \eqref{eqbootassump1}-\eqref{eqbootassump2}-\eqref{eqbootassump101}-\eqref{eqbootassump102}.

\mbox{}

(2) Denote 
\be  \calE_{\rm global}(\tilde \tau) = \| (\tilde w_{high}, (\pa_\tau + \Lambda) \tilde w_{high}) \|_{(\dot {\tilde \HH}^2 \times \dot H^1)(\Gamma_{\tilde \tau})}^2 + \sum_\pm \| \PP_{\le L;\pm} \bm w_{\pm}\big|_{\tau_\pm = \tilde \tau} \|_{(\dot \HH^2_\nu \times H^1)(B_{10\delta^*})}^2.  \label{eq:def calE global 1} \ee
Then \eqref{eq: bootstrap bound w+} is reduced to showing 
\be 
  \sum_\pm \|  \bm w_\pm (\tilde \tau) \|_{(\HH^2_\nu \times H^1)(B_{10\delta^*})}^2 \lesssim \calE_{\rm global}(\tilde \tau) + \nu^2 |\ln \nu|^{-2}, \label{eqtildeHHnutildeHHnormequiv2}
 \ee 
 and applying the assumptions \eqref{eqbootassump4}-\eqref{eqbootassump5}. 
 
 Indeed, we 
will first prove the following equivalence of norm 
\begin{align}
  \calE_{\rm global}(\tilde \tau) &\gtrsim \| (w_{ext}, ( \pa_\tau + \Lambda) w_{ext}) \|_{(\dot {\tilde \HH}^2 \times \dot H^1)(\Gamma_{\tilde \tau})}^2
 + \sum_\pm \|\chi_{6\delta^*} \bm w_\pm (\tilde \tau) \|_{(\dot \HH^2_\nu \times H^1)(\RR^4)}^2 - \frac{\nu^2}{|\ln \nu|^2},
\label{eqtildeHHnutildeHHnormequiv}  \\
  \calE_{\rm global}(\tilde \tau) &\lesssim \| (w_{ext}, ( \pa_\tau + \Lambda) w_{ext}) \|_{(\dot {\tilde \HH}^2 \times \dot H^1)(\Gamma_{\tilde \tau})}^2
 + \sum_\pm \|\chi_{6\delta^*} \bm w_\pm (\tilde \tau) \|_{(\dot \HH^2_\nu \times H^1)(\RR^4)}^2 + \frac{\nu^2}{|\ln \nu|^2},
\label{eqtildeHHnutildeHHnormequiv1} 
\end{align}
where we denote 
\be w_{ext} := \left(1 - \sum_\pm \chi_{3\delta^*}(z_\pm) \right) \tilde w_{high}. \label{eqdefwextSSprop} \ee
In particular, \eqref{eqmatchhighlowlightcone}, \eqref{eqdefwhigh}, and $\supp \chi_{2\delta^*} \subset B_{3\delta^*}$ indicate that 
\be 
  w_{ext}\big|_{\{|z| < 1\}} = \left(1 - \sum_\pm \chi_{3\delta^*}(z_\pm) \right) w_{high} \big|_{\{|z| < 1\}} = \left(1 - \sum_\pm \chi_{3\delta^*}(z_\pm) \right) w^{(1)}\big|_{\{|z| < 1\}}. \label{eqidentifywextlightcone}
\ee 

\textit{(a) Proof of \eqref{eqtildeHHnutildeHHnormequiv}.} By definition of $\dot{\tilde \HH}^2$ and Hardy's inequality 
\be \| (\tilde w_{high}, (\pa_\tau + \Lambda)\tilde w_{high})\|_{(\dot{\tilde \HH}^2 \times \dot H^1)(\Gamma_{\tilde \tau})} \gtrsim \| (\tilde w_{high}, (\pa_\tau + \Lambda)\tilde w_{high}) \|_{(H^2 \times H^1)(\Gamma_{\tilde \tau} \cap B_1)}.\label{eq Eglobal somt}\ee
Hence the first term in RHS of \eqref{eqtildeHHnutildeHHnormequiv} is controlled because the lower order terms caused by  $\chi_{3\delta^*}(z_\pm)$ can be bounded.

For the second term, the reconstruction formulas of $\bm w_\pm$ \eqref{eqdecompw1lowhigh1}-\eqref{eqdecompw1lowhigh4} implies 
\be 
\begin{split}
  \|\chi_{6\delta^*} \bm w_\pm (\tilde \tau) \|_{(\dot \HH^2_\nu \times H^1)(\RR^4)} &\lesssim \| (\tilde w_{high}, (\pa_\tau + \Lambda) \tilde w_{high}) \|_{(\dot {\tilde \HH}_\nu^2 \times H^1)(\Gamma_{\tilde \tau} \cap \{ |z_\pm| \le 10\delta^*)} \\
  &+ \|\chi_{2\delta^*} \bm w_\pm (\tilde \tau) \|_{(\dot \HH^2_\nu \times H^1)(\RR^4)} + \| \bm w_{res;\pm} \|_{(\dot \HH^2_\nu \times H^1)(\RR^4)}. 
  \end{split}
\ee 
The first two terms on RHS are bounded by $\calE_{glocal}$ using \eqref{eqcoerdottildeH22} and \eqref{eq Eglobal somt}; and the last one by $O((|a|/\nu)^{L-1}) \lesssim O(\nu^{L-1} |\ln \nu|^{2(L-1)})$ using Lemma \ref{lem: a shift high freq} (2). Hence by with $L\ge 3$ we conclude \eqref{eqtildeHHnutildeHHnormequiv}. 

\textit{(b) Proof of \eqref{eqtildeHHnutildeHHnormequiv1}.} We analyze the lower bound of right hand side of \eqref{eqtildeHHnutildeHHnormequiv1}. For the first term, by dropping the truncation, we have 
\begin{align*}
    \| (w_{ext}, ( \pa_\tau + \Lambda) w_{ext}) \|_{(\dot {\tilde \HH}^2 \times \dot H^1)(\Gamma_{\tilde \tau})}
\ge  \| (\tilde w_{high}, (\pa_\tau + \Lambda)\tilde w_{high})\|_{(\dot{\tilde \HH}^2 \times \dot H^1)(\Gamma_{\tilde \tau} \cap (\cap_\pm\{ |z_\pm| \ge 9\delta^*/2\}))};
    \end{align*}

    noticing that $(w_{ext}, ( \pa_\tau + \Lambda) w_{ext}) = \bm w$ in $\{ | z_\pm| \in [9\delta^*/2, 10\delta^*]\}$ from the definition of $w_{high}$, \eqref{eqidentifywextlightcone} and \eqref{id:relation-w(2)-w(1)}, further using $\bm w_\pm = \MM_\pm \bm w$ and Hardy's inequality for the second component, we have 
    \[ \| (w_{ext}, ( \pa_\tau + \Lambda) w_{ext}) \|_{(\dot {\tilde \HH}^2 \times \dot H^1)(\Gamma_{\tilde \tau})} \gtrsim \sum_\pm \| \bm w_\pm(\tilde \tau) \|_{(H^2 \times H^1)(B_{10\delta^*} - B_{9\delta^*/2})};\]
    and lastly, we can apply \eqref{eqdecompw1lowhigh1}-\eqref{eqdecompw1lowhigh4} to reconstruct $\tilde w_{high}$ 
    \be 
\begin{split}
  \| (\tilde w_{high}, (\pa_\tau + \Lambda) \tilde w_{high}) \|_{(\dot {\tilde \HH}_\nu^2 \times \dot H^1)(\Gamma_{\tilde \tau} \cap \{ |z_\pm| \le \frac 92\delta^*)} &\lesssim \| \bm w_\pm (\tilde \tau) \|_{(\HH^2_\nu \times H^1)(B_{6\delta^*})} + \| \bm w_{res;\pm} \|_{(\dot \HH^2_\nu \times H^1)(\RR^4)}
  \end{split}
\ee 
    By Poincar\'e's inequality and dropping the truncation, we bound the second term from below by 
    \begin{align*}
    \|\chi_{6\delta^*} \bm w_\pm (\tilde \tau) \|_{(\dot \HH^2_\nu \times \dot H^1)(\RR^4)} \gtrsim \|\chi_{6\delta^*} \bm w_\pm (\tilde \tau) \|_{(\HH^2_\nu \times H^1)(\RR^4)} \ge \| \bm w_\pm (\tilde \tau) \|_{(\HH^2_\nu \times H^1)(B_{6\delta^*})}.
\end{align*}  
With $\| \bm w_{res;\pm} \|_{(\dot \HH^2_\nu \times H^1)(\RR^4)} \lesssim \nu^2 |\ln \nu|^{-4}$ as proven in case (a), these four estimates imply \eqref{eqtildeHHnutildeHHnormequiv1}. 

\textit{(c) Proof of \eqref{eqtildeHHnutildeHHnormequiv2}.} This clearly follows from the two estimates above and the equivalence \eqref{eqtildeHHnutildeHHnormequiv}. 

\mbox{}

(3) We first prove the high regularity bound \eqref{eqbootboundfore11}.
    Indeed, recall from the decomposition of $\e^{(1)}$ as in \eqref{eq:w1 to e1}-\eqref{eq:def w res 1}-\eqref{eqdecompw1lowhigh} that 
    \be 
\e^{(1)} = w_{high} + \sum_\pm \sigma_\pm^{-1} \left[ \chi_{2\delta^*}(z_\pm) \PP_{\le L; \pm} w_+^{(1)} + \PP_{\le L; \pm} \left( \a \phi_{\nu, \pm a}^{(1)} \pm \beta \psi_{\nu, \pm a}^{(1)} + \nu \tilde \phi_{\pm; \nu, \pm a}^{(1)}\right)(z_\pm) \right],
    \ee   
    Hence the bounds follows from the bootstrap assumptions \eqref{eqbootassump3}, \eqref{eq: bootstrap bound w+}, \eqref{eqbootassump5}, \eqref{eqbootassump6} (noticing that $\tilde w_{high}\big|_{B_1} = w_{high} \big|_{B_1}$ and $w_{high}\big|_{B_1^c} = w^{(1)} \big|_{B_1^c}$ by \eqref{eqdecompw1lowhigh}), the bounds of modulation parameters \eqref{eqbootassump6}-\eqref{eqbootassump103} and the estimates of projected eigenfunctions \eqref{eqbddofphiinSobo}-\eqref{eqbddofphiinSobo2}. 

    The bounds \eqref{eqbootboundfore11} immediately leads to the lower regularity estimates of $F \e^{(1)}$ \eqref{eqSobolevestep1} by Sobolev embedding and interpolation; and thereafter for \eqref{eqSobolevesttildee+1}, noticing that $F \e^{(1)} = F \sigma_+^{-1} \e_+^{(1)}$, and $F \sim \sigma_+^{-1} \sim 1$ on $\Omega_+$ 
    by \eqref{eqdefalphapmLorentz} and \eqref{eqpointwiseFest}. 
    
    Now we bound \eqref{eqSobolevesttildee+2}.  
    Denote $\tilde \Omega_\pm := \{ |z_\pm| \le 10\delta^*\}$. Notice that $\nabla_{z_+} \e_+^{(1)} = \nabla_{\tilde z} (F\e^{(1)})$ on $\tilde \Omega_+$, $|\nabla_{z_+} \e_+^{(1)}| \lesssim |\nabla_{z_-} \e_-^{(1)}| + |(\pa_{\tau_-} + \Lambda_{z_-})\e_-^{(1)} |+ |\e_-^{(1)}|$ on $\tilde \Omega_-$, and $|\nabla_{z_+} \e_+^{(1)}| \lesssim |\pa_{\tilde \tau} \e^{(1)}| + |\nabla_{\tilde z} \e^{(1)}| + |\e^{(1)}| \lesssim |\nabla_{\tilde z} \e^{(1)}| + |(\pa_{\tau} + \Lambda_{z})\e^{(1)} | + |\e^{(1)}|$ on $\Omega_+ - \cup_\pm \tilde \Omega_\pm$ using Lemma \ref{lemchangevariable2}. Hence we can bound the left hand side of \eqref{eqSobolevesttildee+2} by 
     \begin{align}
{\rm LHS\,\, of\,\,\eqref{eqSobolevesttildee+2}} \lesssim 
         \sum_{ j = 0, 1} \Bigg[& \left\| \frac{\nu^\frac 12 F\e^{(1)} }{(\nu + |\cdot + j\zeta^* \vec e_1|)^\frac 52}   \right \|_{L^2(\Gamma_{\tilde \tau} \cap \Omega_+)} + \left\|   \frac{\nabla_{\tilde z} (F \e^{(1)})}{  |\cdot + j \zeta^* \vec e_1|}   \right \|_{L^2(\Gamma_{\tilde \tau} \cap \tilde \Omega_+)} \nonumber \\
         &+ \left\|   \frac{|\nabla_{z_-} \e_-^{(1)}| + |(\pa_{\tau_-} + \Lambda_{z_-})\e_-^{(1)} | + |\e_-^{(1)}|}{  |\cdot + j \zeta^* \vec e_1|}   \right \|_{L^2(\Gamma_{\tilde \tau} \cap \tilde \Omega_-)} \nonumber\\
         &+  \left\|   \frac{|\nabla_{\tilde z} \e^{(1)}| + |(\pa_{\tau} + \Lambda_{z})\e^{(1)} | + |\e^{(1)}|}{  |\cdot + j \zeta^* \vec e_1|}   \right \|_{L^2(\Gamma_{\tilde \tau} \cap (\Omega_+ - \cup_\pm \tilde \Omega_\pm)}\Bigg]. 
         \label{eqLHS928}
    \end{align}
    Since in $\Omega_+$, $|z - l \vec e_1| \sim |z_+|, |z + l \vec e_1| \sim |z_+ + \zeta_* \vec e_1|$, $\la \ln (\nu^{-1} |z \pm l \vec e_1|) \ra^{-1} \gtrsim (1 +\nu^{-1} |z \pm \vec e_1|)^{-\frac 12}$ in $\Omega_+$, the first two terms and the $|\nabla_{z_-} \e_-^{(1)}|, |\e_-^{(1)}|$ components in the third term are bounded by $ \| \e^{(1)} \|_{\dot{\tilde  \HH}_\nu^2(\Gamma_{\tilde \tau})}$ from \eqref{eqbootboundfore11}. To estimate the component of $(\pa_{\tau_-} + \Lambda_{z_-})\e_-^{(1)}$, we compute using \eqref{eqevotbep+} and \eqref{eqrelationv+e+w+3}, and the decomposition of $\phi^{(2)}, \psi^{(2)}, \tilde \phi^{(2)}$ to see
    \begin{align}
        (\pa_{\tau_\pm} + \Lambda_{z_\pm})\e_\pm^{(1)} =& \e_\pm^{(2)} - \frac{\a}{\nu} (\Lambda W)_{\nu, \pm a} \mp \frac{\beta}{\nu^2}(\pa_1 W)_{\nu, \pm a} \nonumber \\
        =& \a \phi_{\nu, \pm a}^{(2)} \pm \beta \psi_{\nu, \pm a}^{(2)} + \nu \tilde \phi_{\pm; \nu, \pm a}^{(2)} + w_\pm^{(2)} - \frac{\a}{\nu} (\Lambda W)_{\nu, \pm a} \mp \frac{\beta}{\nu^2}(\pa_1 W)_{\nu, \pm a} \nonumber \\
        =& w_\pm^{(2)} + [\a(\Lambda_{z_\pm} + \l) - \nu c_I]\phi_{\nu, \pm a}^{(1)} \pm (\beta\Lambda_{z_\pm} - c_I' \nu^3)\psi_{\nu, \pm a}^{(1)} + \nu \Lambda_{z_\pm} \tilde \phi_{\pm; \nu, \pm a}^{(1)} \label{eq:pa tau Lambda ep}
    \end{align}
Therefore, this component in the third term of \eqref{eqLHS928} is bounded via (1), (2), (3) of this lemma and Hardy's inequality. Lastly, the fourth term can be bounded by \eqref{eqbootassump5} and \eqref{eqbootassump8}, since $\tilde w_{high} \big|_{B_1 - \cup_\pm \tilde \Omega_\pm} = w^{(1)}\big|_{B_1 - \cup_\pm \tilde \Omega_\pm}$. That concludes \eqref{eqSobolevesttildee+2}.

Lastly, \eqref{eqSobolevesttildee+3} can be verified in the same way as \eqref{eqSobolevesttildee+2}, using Sobolev embedding rather than Hardy's inequality.

\mbox{}

(4) To begin with, $w_+^{(1)}, w_+^{(2)}$ are orthogonal to $(\Phi_j \chi_M)_{\nu, a}$ for $j = 2, 3, 4$ thanks to the axis-symmetry w.r.t. $\vec e_1$ of $w_+^{(1)}, w_+^{(2)}$. The orthogonality of $w_+^{(1)}$ to  $(\Phi_j \chi_M)_{\nu, a}$ for $j = 0, 1$ is exactly the modulation condition \eqref{id:def-alpha}. For $w_+^{(2)}$, we recall the identity \eqref{eqcalG1provisionaldef} by differentiating the modulation condition above to see
\be
\begin{split}
 \left(w_+^{(2)}, (\Phi_j\chi_M)_{\nu, a} \right)  = &-\left(\Lambda_{z_+}(\a \phi_{\nu, a}^{(1)}+ \beta \psi_{\nu, a}^{(1)} + \nu \tilde \phi_{+; \nu, a}^{(1)}), (\Phi_j\chi_M)_{\nu, a} \right) \\
 &- \left(\e_+^{(1)},  \frac{\a}{\nu} (\Lambda(\Phi_j\chi_M))_{\nu, a} + \frac{\beta}{\nu^2} (\pa_1(\Phi_j\chi_M))_{\nu, a} \right) \\
 &= O(\nu^4) + O(\nu^{4-\frac 8p}) 
 \end{split} \label{eq:one derivative of mod eq}
\ee
where we pick $p \gg 1$, bound the second inner product in $L^p-L^{p'}$ by H\"older's inequality and applying \eqref{eqSobolevesttildee+1}. This implies the desired estimate \eqref{eqlowfreqorthoassump2} when $\nu \ll 1$.
Finally, \eqref{eqlowfreqorthoassump3} follows from the assumption \eqref{eqbootassump9}-\eqref{eqbootassump10} and computation
\[
    \left| \left( w_+^{(2)}, (\varphi_H \chi_{\nu^{-1/2}})_{\nu, a} \right) \right| = \frac{\l_H \nu}{2} |d_{\rm u} - d_{\rm s}| \lesssim {\nu^3}{|\ln \nu|^{-1}}. 
\]

\mbox{}

(5) From the definition of $V^{(1)}_+$ \eqref{eqdefV1+}, we easily see
\be |\nabla_{z_+}^k V_+^{(1)}| \lesssim_k \frac{\nu^2}{(\nu + |z_+|)^{2+k}} + \frac{\nu^2}{(\nu + |z_+ + \zeta^* \vec e_1|)^{4+k}},\quad {\rm for}\,\,k \ge 0. \label{eqestV_+(1)}
\ee 
And therefore the potential term is estimated as 
\begin{align}
  \|V_+^{(1)} \e_+^{(1)}\|_{H^1(B_{10\delta^*})} \lesssim \| \nu^2(\nu + |\cdot|)^{-2} \nabla_{z_+} \e_+^{(1)} \|_{L^2(B_{10\delta^*})} + \| \nu^2(\nu + |\cdot|)^{-3} \e_+^{(1)} \|_{L^2(B_{10\delta^*})}. \label{eqestV_+(1)2}
\end{align}
The desired bound \eqref{eqcalRintpmest5} follows from \eqref{eqSobolevesttildee+2}. 

For the nonlinearities \eqref{eq: nonlinearity est}, the first term is controlled by the second noticing that $N_+(\e_+^{(1)}) = \sigma_+^3 N(\e^{(1)})$ on $\{ |z_+|\le 10 B_{\delta^*}\}$, and hence the second term bound the first one with Hardy's inequality. Now we compute using \eqref{eqSobolevestep1}
    \begin{align}
    &\| N(\e^{(1)}) \|_{\dot H^1(\Gamma_{\tilde \tau})} \lesssim \| F^3 N(\e^{(1)}) \|_{\dot H^1(\Gamma_{\tilde \tau})} \nonumber  \\
    \lesssim &\sum_\pm \| \nabla_{\tilde z} W_\nu(z_\pm) \|_{L^{\frac{16}{7}}(\Gamma_{\tilde \tau})} \| F\e^{(1)} \|_{L^{32}(\Gamma_{\tilde \tau})}^2 \nonumber \\
+& \left( \| W_{\nu} \|_{L^{\frac{16}{3}}(\Gamma_{\tilde \tau}) }  \| F\e^{(1)} \|_{L^{16}(\Gamma_{\tilde \tau})}
+\| F\e^{(1)} \|_{L^{8}(\Gamma_{\tilde \tau})}^2 \right) \| F\e^{(1)} \|_{\dot W^{1, 4}(\Gamma_{\tilde \tau})} \nonumber \\
\lesssim& \nu^{-\frac 14} (C_4\nu)^\frac{7}{4} + \left(  \nu^{-\frac 14} (C_4\nu)^\frac{3}{4} + C_4 \nu \right) C_4 \nu \lesssim C_4^2 \nu^\frac 32. \label{eq: nonlinearity est1}
\end{align}

\mbox{}

(6) For $ \bm E$ from \eqref{def:error-E}, from the boundedness of $\tbphi_{\nu_+}$, $\bm R$, $\bm R'$ and $\tbR$ from \eqref{eqbddofphiinSobo}, \eqref{bd:psp-4}, \eqref{bd:psp-4-translation} and \eqref{bd:interaction-corrector-4}, we can bound firstly
\be
 \left\| -\pa_{\tilde \tau}\left(\nu \tbphi_{+; \nu, a} \right)  +\a \bm R + \beta \bm R' + \nu \tilde{\bm R}_+ \right\|_{(\HH^2_\nu \times H^1)(B_{10\delta^*})} \lesssim  \frac{\nu}{|\ln\nu|}.
\ee 
For the last term in \eqref{def:error-E}, denote $I_{+, res}(z_+) :=  I_+ - \nu \left(\frac{6(1-l^4)}{l^2} + 3c_{*2} (z_+^1 - a) \right) (W_{\nu, a})^2$. Then via Taylor expansion, $I_{+, res}$ satisfies the same  pointwise bound as $\tilde I_+$ in \eqref{id:def-tildeI}.

Therefore, we can estimate 
\begin{align*}
   \| I_{+, res} \|_{H^1(B_{10\delta^*})}\lesssim \sum_{k = 0, 1}(\nu^2 +|a|)\|\nu^{-1-k}\la z_+/\nu\ra^{-2-k} \|_{L^2(B_{10\delta*})} \lesssim \nu^2+|a| \lesssim \nu^2 |\ln \nu|^2.
\end{align*}
These bounds conclude \eqref{eqcalRintpmest2}. The pointwise bound of $R^{ext}_-(z_+)$ and $R_{+;{\rm other}}^{(2)}$ \eqref{bd:pointwise-Rext-} easily follows from their definition, and boundedness of modulation parameters $\dot\nu$ \eqref{eqbootassump2}, $a$ \eqref{eqbootassump101}, and $\dot a$ \eqref{eqbootassump102}.
\end{proof}

\begin{lemma}\label{lem:rough dot alpha est}

In the trapped regime of Definition \ref{def: trapped regime}, with $\tilde \tau_0 \gg 1$, there holds 
\begin{align} \label{bd:estimate-dotalpha-}
\begin{split}
&\left| \kappa_M \dot \alpha +(H_{0,\nu,a}\PP_{\le L;+} w^{(1)}_+,\nu^{-1}(\Phi_0\chi_M)_{\nu,a}) \right|\\
+& \left| \kappa_M' \dot \beta \nu^{-1} +(H_{0,\nu,a} \PP_{\le L;+} w^{(1)}_+,\nu^{-1}(\Phi_1\chi_M)_{\nu,a}) \right| \lesssim \frac{\nu}{|\ln\nu|}.
\end{split}
\end{align}
In particular, 
\be \label{eqbootassump7}
 |\dot \a| + \frac{|\dot \beta|}{\nu} \lesssim \| \PP_{\le L;+}w_+^{(1)}  \|_{\dot \HH^2_\nu(B_{\delta^*})} + \frac{\nu}{|\ln \nu|} \lesssim C_2 \frac{\nu}{|\ln \nu|}
\ee 
\end{lemma}
\begin{proof}
\underline{1. Derivation of linear system of $\dot \a, \dot \beta$.}
    Recall \eqref{eq:one derivative of mod eq} as the time differentiation of the modulation condition, and the computation of $\pa_{\tau_+} \e_+^{(1)}$ from \eqref{eq:pa tau Lambda ep} as (recalling definition of $\e_+^{(1)}$ from \eqref{eqrelationv+e+w+3})
    \be 
     \pa_{\tau_+} \e_+^{(1)} = w_+^{(2)} -\Lambda_{z_+} w_+^{(1)} + (\a \l - \nu c_I)\phi_{\nu, a}^{(1)} - c_I' \nu^3 \psi_{\nu, a}^{(1)}.
    \ee 
    By differentiating \eqref{eq:one derivative of mod eq} in time again and applying the evolutionary equation of $w_+^{(2)}$ \eqref{eqevotbw+10} and $\e_+^{(1)}$ above, we have 
    \begin{align*}
      &\left(w_+^{(2)} + \Lambda_{z_+}(\a \phi_{\nu, a}^{(1)}+ \beta \psi_{\nu, a}^{(1)} + \nu \tilde \phi_{+; \nu, a}^{(1)}), \pa_{\tau_+}((\Phi_j\chi_M)_{\nu, a}) \right) \\
      + &\Big( -\Lambda_{0, z_+} w_+^{(2)} - H_{0, \nu, a} w_+^{(1)} + \Mod^{(2)} + \Mod'^{(2)} + E^{(2)} + R_{+;{\rm other}}^{(2)} \\
      &\qquad + V_+ \e_+^{(1)} + N_+ (\e_+^{(1)}) + \Lambda_{z_+} \pa_{\tau_+} (\a \phi_{\nu, a}^{(1)}+ \beta \psi_{\nu, a}^{(1)} + \nu \tilde \phi_{+; \nu, a}^{(1)}), (\Phi_j\chi_M)_{\nu, a}  \Big)\\
      +& \left(  w_+^{(2)} -\Lambda_{z_+} w_+^{(1)} + (\a \l - \nu c_I)\phi_{\nu, a}^{(1)} - c_I' \nu^3 \psi_{\nu, a}^{(1)}, \frac{\a}{\nu} (\Lambda(\Phi_j\chi_M))_{\nu, a} + \frac{\beta}{\nu^2} (\pa_1(\Phi_j\chi_M))_{\nu, a}\right) \\
      +& \left( \e_+^{(1)}, \pa_{\tau_+} \left[ \frac{\a}{\nu} (\Lambda(\Phi_j\chi_M))_{\nu, a} + \frac{\beta}{\nu^2} (\pa_1(\Phi_j\chi_M))_{\nu, a}\right] \right) = 0
    \end{align*}

From \eqref{id:def-R+,other2} and \eqref{eqRextformula}, we have 
\be 
R_{+;{\rm other}}^{(2)} \big|_{B_{\delta^*}} = \dot \a O_{L^\infty(B_{\delta^*})}(1) + \dot \beta O_{L^\infty(B_{\delta^*})}(1) + O_{L^\infty(B_{\delta^*})}(\nu|\ln \nu|^{-1}). 
\ee  
Combined this with the definition of $\Mod^{(2)}, \Mod'^{(2)}$ in \eqref{def:Mod}-\eqref{def:Mod'}, we can extract the $\dot \a, \dot \beta$ part as 
\begin{align}
   & \dot \a  \left[ \left(\phi_{\nu, a}^{(2)} - \Lambda_{z_+} \phi_{\nu, a}^{(1)} + O_{L^\infty(B_{\delta^*})}(1),(\Phi_j\chi_M)_{\nu, a} \right) -\left( \e_+^{(1)},  \nu^{-1} (\Lambda(\Phi_j\chi_M))_{\nu, a} \right) \right] \nonumber \\
    + & \dot \beta  \left[ \left(\psi_{\nu, a}^{(2)} - \Lambda_{z_+} \psi_{\nu, a}^{(1)} + O_{L^\infty(B_{\delta^*})}(1),(\Phi_j\chi_M)_{\nu, a} \right) - \left( \e_+^{(1)},  \nu^{-2} (\pa_1(\Phi_j\chi_M))_{\nu, a} \right) \right]  \nonumber \\
    =& \left(-H_{0, \nu, a} w_+^{(1)}, (\Phi_j\chi_M)_{\nu, a} \right) + \calR_j \label{eq: dot a dot beta ident}
\end{align}
where the residual term $\calR_j$ is 
\[ \begin{split}
\calR_j =& \left(w_+^{(2)} + \Lambda_{z_+}(\a \phi_{\nu, a}^{(1)}+ \beta \psi_{\nu, a}^{(1)} + \nu \tilde \phi_{+; \nu, a}^{(1)}), \pa_{\tau_+}((\Phi_j\chi_M)_{\nu, a}) \right)\\
    +& \Big( -\Lambda_{0, z_+} w_+^{(2)} + (\l \a - c_I \nu)\phi_{\nu, a}^{(2)} - c_I' \nu^3 \psi_{\nu, a}^{(2)} + E^{(2)} + O_{L^\infty(B_{\delta^*})}(\nu |\ln \nu|^{-1}) \\
      &\qquad + V_+ \e_+^{(1)} + N_+ (\e_+^{(1)}) + \Lambda_{z_+} \left(\a \pa_{\tau_+}  \phi_{\nu, a}^{(1)}+ \beta \pa_{\tau_+}  \psi_{\nu, a}^{(1)} +\pa_{\tau_+} ( \nu \tilde \phi_{+; \nu, a}^{(1)})\right), (\Phi_j\chi_M)_{\nu, a}  \Big)\\
      +& \left(  w_+^{(2)} -\Lambda_{z_+} w_+^{(1)} + (\a \l - \nu c_I)\phi_{\nu, a}^{(1)} - c_I' \nu^3 \psi_{\nu, a}^{(1)}, \frac{\a}{\nu} (\Lambda(\Phi_j\chi_M))_{\nu, a} + \frac{\beta}{\nu^2} (\pa_1(\Phi_j\chi_M))_{\nu, a}\right) 
      \\
      +& \left( \e_+^{(1)},  \a \pa_{\tau_+} \left(  \nu^{-1} (\Lambda(\Phi_j\chi_M))_{\nu, a} \right) + \beta \pa_{\tau_+} \left(  \nu^{-2} (\pa_1(\Phi_j\chi_M))_{\nu, a} \right) \right) =: \sum_{k = 1}^4 R_{j,k}.
\end{split}\]

\mbox{}

\underline{2. Proof of \eqref{bd:estimate-dotalpha-}-\eqref{eqbootassump7}.}

The second inequality \eqref{eqbootassump7} clearly follows from \eqref{bd:estimate-dotalpha-} and the bootstrap assumption \eqref{eqbootassump4}. We will focus on proving \eqref{bd:estimate-dotalpha-} below. 

From the decomposition of $\phi_{\nu, a}^{(2)}, \psi_{\nu, a}^{(2)}$ in \eqref{id:psp-phi} and \eqref{id:psp-psi}, Lemma \ref{lem: a shift high freq} (1), and \eqref{eqSobolevesttildee+2} in Lemma \ref{lem: basic est boot}, we can easily evaluate 
\be 
 {\rm LHS \,\, of\,\,\eqref{eq: dot a dot beta ident}} = \dot \a \left( \delta_{j, 0} \kappa_M \nu + O(\nu^{3})\right) + \dot \beta \left(  \delta_{j, 1} \kappa_M' + O(\nu^{2})\right).
\ee 
Hence the desired bound \eqref{bd:estimate-dotalpha-} follows from inverting this matrix and bound the residuals $\calR_j$ and high frequency part as 
\begin{align}
|\calR_j| &\lesssim \nu^2 |\ln \nu|^{-1}, \quad &&{\rm for}\,\, j = 0, 1; \label{eq: calRj bound} \\
  \left|\left(H_{0, \nu, a} \PP_{>L;+} w_+^{(1)}, (\Phi_j\chi_M)_{\nu, a} \right)\right| &\lesssim C_3 \nu^3 |\ln \nu|,\quad &&{\rm for}\,\, j = 0, 1.  \label{eq: high res bound}
\end{align}

We first verify \eqref{eq: calRj bound} by estimating each inner product $R_{j, k}$. For $k = 1, 2, 4$, we notice that \[ \|F \|_{L^p} \lesssim \nu^{\frac 4p - 1}, \quad{\rm  for }\,\,p \in [1, \infty],\,\, F \in \{ (\Phi_j \chi_M)_{\nu, a}, \pa_{\tau_+}( (\Phi_j \chi_M)_{\nu, a}), (\Lambda  (\Phi_j \chi_M))_{\nu, a}, (\pa_1  (\Phi_j \chi_M))_{\nu, a}\}. \]
Hence we can bound $w_+^{(2)}$ in $L^4$, $w_+^{(1)}$ (conjugating $\Lambda_{z_+}$ to the right hand side) and $\e_+^{(1)}$ in $L^{8}$, and projected eigenfunctions in $L^\infty$ via Lemma \ref{lem: a shift high freq} (1) and Lemma \ref{lem: basic est boot} (2)-(3), so as to find
\begin{align*}
   | R_{j, 1} | + | R_{j, 3} | + | R_{j, 4} | \lesssim \nu^3.
\end{align*}
For $R_{j, 2}$, the terms involving $-\Lambda_{0, z_+} w_+^{(2)}$, $O_{L^\infty(B_{\delta^*})}(\nu |\ln \nu|^{-1})$, $(\l \a - c_I \nu)(\phi_{\nu, a}^{(2)} - \nu^{-1} (\Lambda W)_{\nu, a})- c_I' \nu^3 (\psi_{\nu, a}^{(2)} - \nu^{-2} (\pa_1 W)_{\nu, a})$ and $\Lambda_{z_+} \left(\a \pa_{\tau_+}  \phi_{\nu, a}^{(1)}+ \beta \pa_{\tau_+}  \psi_{\nu, a}^{(1)} +\pa_{\tau_+} ( \nu \tilde \phi_{+; \nu, a}^{(1)})\right)$ can be treated similarly, leading to an $O(\nu^3)$ contribution; for the remaining terms, we bound the leading term $\| (\a \l - \nu c_I)\nu^{-1} (\Lambda W)_{\nu, a} -  c_I' \nu (\pa_1 W)_{\nu, a} \|_{L^4(B_{\delta^*})} \lesssim  | \ln \nu|^{-1}$ by definition of $\l$ \eqref{id:psp-phi} and $c_I, c_I'$ \eqref{id:interaction-correction:formula-cI-cI'}, and the residuals $E^{(2)}$, $V_+ \e_+^{(1)}$ and $N_+(\e_+^{(1)})$ from \eqref{eqcalRintpmest2}, \eqref{eqcalRintpmest5} and \eqref{eq: nonlinearity est} respectively. Combining these leads to the bound of $R_{j, 2}$ as \eqref{eq: calRj bound}, and concludes the proof of \eqref{eq: calRj bound}. 

For \eqref{eq: high res bound}, we notice that $[H_{0, \nu, a}, \PP_{>L;+}] = [-(V^{(0)}_{\nu, a} - V_\nu^{(0)}),\PP_{>L;+}]$ and that $|V_{\nu, a}^{(0)} - V_\nu^{(0)}| \lesssim \frac{|a| \nu^2}{(\nu + |z_+|)^5}$ in $\{ |z_+| \le B_{\delta^*}\}$. Then we can compute 
\begin{align*}
&\left|\left(H_{0, \nu, a} \PP_{>L;+} w_+^{(1)}, (\Phi_j\chi_M)_{\nu, a} \right)\right|\\
\le &\left| ([\PP_{> 1;+}, V_{\nu, a}^{(0)}]w^{(1)}_+,(\Phi_0\chi_M)_{\nu,a}) \right| + \left| (H_{0,\nu,a}w^{(1)}_+,\PP_{> L;+}(\Phi_0\chi_M)_{\nu,a}) \right| \\
\lesssim& \left( |a| + \nu (|a|/\nu)^L \right) \|  w^{(1)}_+ \|_{\dot \HH_\nu^2(B_{\delta^*})} \lesssim C_2 \nu^3|\ln \nu|
\end{align*}
where we exploited Lemma \ref{lem: a shift high freq} (2) and \eqref{eq: bootstrap bound w+} for the last two inequalities.

\end{proof}

The following lemma describes the locally constant property of $\nu$ on an interval of size $O(|\ln \nu|)$.

\begin{lemma}[Local constant property of $\nu$] \label{lem:local const prop nu+}
   In the trapped regime of Definition \ref{def: trapped regime}, with $\tilde \tau_0 \gg 1$, for any $\tilde \tau, \tilde \tau'\ \in [\tilde \tau_0, \tilde \tau_1]$, we have
   \be 
     \nu(\tilde \tau) \sim \nu(\tilde \tau'), \quad {\rm for} \,\, |\tilde \tau' - \tilde \tau| \le (2\frakp^2)^{-1} |\ln \nu(\tilde \tau)|. \label{eqlocalconst1}
   \ee 
   For $\tilde \tau \in [\tilde \tau_0, \tilde \tau_1 - c_* -\delta^* ]$ with $c_* > \delta^* > 0$ as \eqref{eqdefclow*}, we have 
     \begin{align}
    \sup_{\tilde \tau' \in [\tilde \tau + c_* - \delta^*, \tilde \tau + c_* + \delta^*]} \left|\dot \nu(\tilde \tau')\right| &\lesssim \frac{\nu(\tilde \tau)}{|\ln \nu(\tilde \tau)|}, \label{eqlocalconst2} 
     \\
        \sup_{\tilde \tau' \in [\tilde \tau + c_* - \delta^*, \tilde \tau + c_* + \delta^*]} \left|\ddot \nu(\tilde \tau')\right| &\lesssim  C_2 \frac{\nu(\tilde \tau)}{|\ln \nu(\tilde \tau)|}, \label{eqlocalconst22} 
   \end{align}
   Moreover, for any $\delta' > 0$ fixed $m \in\{ 1, 2\}$ and $m' \in \{0, 1, 2 \}$, with $\tilde \tau_0$ large enough, we have for $[\tilde \tau_0', \tilde \tau_1'] \subset [\tilde \tau_0, \tilde \tau_1]$, 
   \be 
   e^{-\delta'(\tilde \tau_1'- \tilde \tau_0')} \frac{\nu(\tilde \tau_0')^m}{|\ln \nu(\tilde \tau_0')|^{m'}} +   e^{-\delta' \tilde \tau_1'} \int_{\tilde \tau_0'}^{\tilde \tau_1'} e^{\delta' \tilde \tau} \frac{\nu(\tilde \tau)^m}{|\ln \nu(\tilde \tau)|^{m'}} d\tilde \tau \lesssim (\delta')^{-1} \frac{\nu(\tilde \tau_1')^m}{|\ln \nu(\tilde \tau_1')|^{m'}},\label{eqlocalconst3} 
   \ee 
   where the constant is independent of $ C_2, C_3, K_0$. 
\end{lemma}
\begin{proof}
    By requiring $\tilde \tau_0 \gg 1$, we can assume $0 < \nu \le e^{-4}$ and thus $\ln \nu \le -4$ for $\tilde \tau \ge \tilde \tau_0$. Then with \eqref{eqbootassump2}, we compute
    \[ \left|\frac{d}{d\tilde \tau} (\ln \nu)^2 \right| = \left| \frac{2\ln \nu \cdot \dot\nu}{\nu} \right| \le 2\frakp^2.  \]
    Thereafter, for $|\tilde \tau' - \tilde \tau| \le (2\frakp^2)^{-1} |\ln \nu(\tilde \tau)|$, we have 
\[ \left| \ln \frac{\nu(\tilde \tau)}{\nu(\tilde \tau')} \right| \le \frac{2\frakp^2|\tilde \tau - \tilde \tau'|}{|\ln \nu(\tilde \tau)| + |\ln \nu(\tilde \tau')|} \le 1,  \]
    which implies \eqref{eqlocalconst1}. The uniform boundedness of $\dot \nu$ \eqref{eqlocalconst2} and $\ddot \nu$ \eqref{eqlocalconst22} follow directly from  \eqref{eqbootassump2}, \eqref{eqbootassump3}, \eqref{bd:estimate-dotalpha-}, and applying the local constant property \eqref{eqlocalconst1}. 

    For \eqref{eqlocalconst3}, we only prove for the second term, and the first term follows similar computation. We recall the upper bound of $\nu$ in \eqref{eqbootassump1} and pick $\tilde \tau_0 \gg 1$ such that $(2\frakp^2)^{-1} |\ln \nu(\tilde \tau_0)| \ge  10 (\delta')^{-1} \ln K_0 =: A$. Then for $\tilde \tau \in [\tilde \tau_0, \tilde \tau_0+A]$, \eqref{eqlocalconst3} easily follows from the local constant property \eqref{eqlocalconst1}; for $\tilde \tau \in [\tilde \tau_0+A, \tilde \tau_1]$, we estimate the integral on $[\tilde \tau - A, \tilde \tau]$ similarly using \eqref{eqlocalconst1}, and on $[\tilde \tau_0, \tilde \tau + A]$ via \eqref{eqbootassump1} as 
    \begin{align*}
     & e^{-\delta' \tilde \tau} \int_{\tilde \tau_0}^{\tilde \tau - A} e^{\delta' \tilde \tau'} \frac{\nu(\tilde \tau')^m}{|\ln \nu(\tilde \tau')|^{m'}} d\tilde \tau' \le e^{-\delta' \tilde \tau} \int_{\tilde \tau_0}^{\tilde \tau - A} e^{\delta' \tilde \tau'} K_0^m |\ln K_0|^{m'} \frac{e^{-m\sqrt{\tilde \tau'}}}{(\tilde \tau')^\frac{m'}2} d\tilde \tau' \\
      \lesssim &(\delta')^{-1} e^{-\delta'A} K_0^m |\ln K_0|^{m'} \frac{e^{-m\sqrt{\tilde \tau - A}}}{(\tilde \tau - A)^\frac{m'}2} \lesssim (\delta')^{-1}  K_0^{2m-10} |\ln K_0|^{2m'}  \frac{\nu(\tilde \tau)^m}{|\ln \nu(\tilde \tau)|^{m'}} \\
      \lesssim &(\delta')^{-1} \frac{\nu(\tilde \tau)^m}{|\ln \nu(\tilde \tau)|^m}.
    \end{align*}
\end{proof}

\begin{lemma}[$L^2$ boundary trace estimate]\label{lem: L2 bdry trace}
    Under the bootstrap assumptions \eqref{eqbootassump1}-\eqref{eqbootassump8} on $[\tilde \tau_0, \tilde \tau_1]$, we define the boundary functional 
    \be 
G_{\rm bdry, \pm} = (w_\pm^{(1)}, 16 \chi_{\delta^*}' |z_\pm|^{-3}) = (\PP_{\le L;\pm} w_\pm^{(1)}, 16 \chi_{\delta^*}' |z_\pm|^{-3}), \label{eqdefG2bdrytrace}
    \ee 
    then we have for $\tilde \tau \in [\tilde \tau_0, \tilde \tau_1]$,
    \be 
      |G_{\rm bdry, \pm}(\tilde \tau)| \lesssim (C_{low} + 1) \frac{\nu(\tilde \tau)}{|\ln \nu(\tilde \tau)|}. \label{eqbddGbdry}
    \ee 
    where 
\be 
  C_{low}(\tilde \tau) := \sup_{\tilde \tau' \in [\tilde \tau_0, \tilde \tau]} \left[ \| \PP_{\le L;\pm} \bm w_\pm \big|_{\tau_+ = \tilde \tau'} \|_{(\dot \HH_\nu^2 \times H^1)(B_{10\delta^*})} \nu(\tilde \tau')^{-1} |\ln \nu(\tilde \tau')|\right].
\ee 
    As a corollary, we also have the uniform bound of $\HH^2_\nu$ norm 
    \be 
    \| \PP_{\le L;\pm} w_{\pm}^{(1)} \big|_{\tau_\pm = \tilde \tau} \|_{\HH^2_\nu(B_{10\delta^*})} \lesssim (C_{low} + 1) \frac{\nu}{|\ln \nu|},\quad \forall \,\,\tilde \tau \in [\tilde \tau_0, \tilde \tau_1]. \label{eqbootassump4L2} 
    \ee 
\end{lemma}
\begin{proof}For simplicity, we only consider the "+" branch and the "-" one is identical. 

    From the initial $L^2$ bound \eqref{eqinitialsmallness} from the trapped regime assumption, we have 
    \be 
|G_{\rm bdry, +}(\tilde \tau_0)| \le \| w_+^{(1)} (\tilde \tau_0) \|_{L^2(B_{2\delta^*} - B_{\delta^*})} \| 16 \chi_{\delta^*}' |\cdot|^{-3} \|_{L^2} \lesssim \frac{\nu(\tilde \tau_0)}{|\ln \nu(\tilde \tau_0)|}.
    \ee 
    
    Next, we derive an dynamical estimate of $G_{\rm bdry, +}$. From the evolutionary equation of $\bm w_+$ \eqref{eqevotbw+10}, 
\be
\begin{split}
    \dot G_{\rm bdry, +}& = \left( \pa_{\tau_+} w_+^{(1)},  16 \chi_{\delta^*}' |z_+|^{-3} \right)  =  \left(-\Lambda_{z_+} w_+^{(1)} + w_+^{(2)},  16 \chi_{\delta^*}' |z_+|^{-3} \right) \\
    &= \left( w_+^{(1)}, \Lambda_{-1, z_+}(16 \chi_{\delta^*}' |z_+|^{-3}) \right) + \left( w_+^{(2)},  16 \chi_{\delta^*}' |z_+|^{-3} \right)
    \end{split} \label{eq:expand dot G2}
\ee
where we exploited that $\Mod^{(1)}, \Mod'^{(1)}$ are supported within $B_{\delta^*}$ and $E^{(1)} = R^{(1)}_{+;{\rm other}} = 0$, while $\supp \chi{\delta^*}' \subset B_{2\delta^*} - B_{\delta^*}$. Notice that 
\[  \Lambda_{-1, z_+} h = -h + \nabla_{z_+}\cdot (z_+ h),\quad {\rm for\,\,any\,\,} h = h(z_+) \in C^\infty_{rad, c}(\RR^4 - \{ 0 \}).\]
Hence by taking $h = 16 \chi_{\delta^*}' |z_+|^{-3}$, we can extract a $-G_{\rm bdry, +}$ on the right hand side of \eqref{eq:expand dot G2} and compute 
\[
\begin{split}
  |\dot G_{\rm bdry, +} + G_{\rm bdry, +}| &= \left|\left( w_+^{(2)}, h \right) -\left(\nabla w_+^{(1)}, z_+ h\right) \right| \lesssim \|\PP_{\le L;+}\bm w_+\|_{(\dot H^1 \times L^2)(B_{2\delta^*} - B_{\delta^*})} \\
  &\lesssim C_{low} \frac{\nu}{|\ln \nu|},\quad {\rm for\,\,} \tilde \tau \in [\tilde \tau_0, \tilde \tau_1].
  \end{split}
\]

Integrating $\pa_{\tilde \tau}(e^{\tilde \tau}G_{\rm bdry, +})$ on $[\tilde \tau_0, \tilde \tau]$ and applying the above bounds plus \eqref{eqlocalconst3} from Lemma \ref{lem:local const prop nu+} with $\delta' = 1$, $m = m' = 1$, we can conclude the uniform estimate \eqref{eqlocalconst3}.

Lastly, since $(1,  16 \chi_{\delta^*}' |z_\pm|^{-3})) = 16 \int_{\delta^*}^{2\delta^*} \chi_{\delta^*}'(t) dt = -16 \neq 0$, the functional $G_{\rm bdry, +}$ serves as an admissible average functional for the Poincar\'e's inequality (see for example \cite[Lemma 3.30]{zbMATH07258486}) to control the $L^2$ components
\be 
  \| \PP_{\le L;+} w_+^{(1)}(\tilde \tau)\|_{L^2(B_{10\delta^*})} \lesssim \|  \PP_{\le L;+} w_+^{(1)}(\tilde \tau) \|_{\dot H^1(B_{10\delta^*})} + |G_{\rm bdry, +}(\tilde \tau)| \lesssim (C_{low} + 1) \frac{\nu}{|\ln \nu|}
\ee
applying \eqref{eqbddGbdry} and the bootstrap assumption \eqref{eqbootassump4}. Then combined with the $\dot \HH_\nu^2(B_{10\delta^*})$ norm from \eqref{eqbootassump4}, we obtain the $\HH_\nu^2$ boundedness \eqref{eqbootassump4L2}. 
\end{proof}

\part{Nonlinear analysis II: Estimates}

\section{Self-similar propagation}\label{secSSprop}

\begin{proposition} \label{pr:order-1-self-similar-times-control}
Assume the trapped regime of Definition \ref{def: trapped regime}.
For any $\tilde \tau_*>0$ (of order $1$), a constant $K = K( \tilde \tau_*)>1$ exists such that for all $\tilde \tau_0$ large enough (depending on $\tilde \tau_*, \{ C_i \}, K_0$) and for any $[\tilde \tau_0', \tilde \tau_1'] \subset [\tilde \tau_0, \tilde \tau_1]$ with $0 \le \tilde \tau_1' - \tilde \tau_0' \le \tilde \tau^*$, there holds
\be 
\begin{split}
\calE_{\rm global}(\tilde \tau_1')  \le K( \tilde \tau_*)\left( \frac{\nu(\tilde \tau_1')^2}{|\ln \nu(\tilde \tau_1')|^2} +\calE_{\rm global}(\tilde \tau_0') \right)
 \end{split} \label{eqselfsimilarpropest}
\ee
where\footnote{The definition here is the same as \eqref{eq:def calE global 1}.}
\be  \calE_{\rm global}(\tilde \tau) = \| (\tilde w_{high}, (\pa_\tau + \Lambda) \tilde w_{high}) \|_{(\dot {\tilde \HH}^2 \times \dot H^1)(\Gamma_{\tilde \tau})}^2 + \sum_\pm \| \PP_{\le L;\pm} \bm w_{\pm}\big|_{\tau_\pm = \tilde \tau} \|_{(\HH^2_\nu \times H^1)(B_{10\delta^*})}^2.  \label{eq:def calE global 2} \ee 

\end{proposition}

\begin{proof} We divide the proof into 5 steps.

\mbox{}

\underline{Step 1. Evolutionary equations.}

\underline{\textit{1.1. Interior evolution.}} From the evolutionary equation of $\bm w_+$ \eqref{eqevotbw+10} in the flat region $\{ |z_+| \le 10\delta^* \}$, we can obtain the evolution of truncated variable 
$\chi_{6\delta^*}(z_+) \bm w_+(\tau_+, z_+)$
as 
\be
\begin{split}
    &\left[ \pa_{\tau_+} - \left( \begin{array}{cc}
     -\Lambda_{z_+} & 1 \\
     \Delta_{z_+}+ V_{\nu, a}^{(0)} & -\Lambda_{0, z_+}
 \end{array}\right) \right](\chi_{6\delta^*} \bm w_+) \\
 =& \left( \bmMod + \bmMod' +  \bm E + \bm R_{+;{\rm other}} \right)\chi_{6\delta^*}+ \begin{pmatrix}
     0 \\
   ( V_+^{(1)} \e_+^{(1)} + N_+(\e_+^{(1)}))\chi_{6\delta^*}
 \end{pmatrix} + \bm E_{int}
\end{split} \label{eqevotbw+tr}
\ee 
where the new commutator error term $\bm E_{int}$ is 
\be 
\bm E_{int} 
 = \begin{pmatrix}
     (\Lambda_{2, z_+} \chi_{6\delta^*}) w_+^{(1)} \\
   -(\Delta_{z_+}\chi_{6\delta^*} + 2\nabla_{z_+}\chi_{6\delta^*} \cdot \nabla_{z_+})w_+^{(1)} + (\Lambda_{2, z_+} \chi_{6\delta^*}) w_+^{(2)} 
 \end{pmatrix}  \label{eqEintdef} 
\ee 
which is supported in $B_{9\delta^*} -  B_{6\delta^*}$. Symmetrically, we can obtain evolutionary equation for $\chi_{6\delta^*}(z_-) \bm w_-(\tau_-, z_-)$. We remark that in the region $\{ |z_\pm| \le 10\delta^*\}$, we have $\tau_\pm = \tilde \tau$ in view of \eqref{eqtiltedtimeLorentzzone} and \eqref{eqdeftildetauzpm}. 

For notational simplicity, we decompose the source terms as 
\be 
  {\rm RHS \,\, of\,\,\eqref{eqevotbw+tr}} =: \bm \calR_{int, \pm} + \begin{pmatrix}
      0 \\ (\Mod^{(2)} + \Mod'^{(2)})\chi_{6\delta^*}
  \end{pmatrix} \label{eqdecompsourcetbw+}
\ee 
\underline{\textit{1.2. Exterior evolution.}} Recall the variable $\tilde w_{high}$ from Section \ref{sec16}. Denote 
\[ w_{ext} := \left(1 - \sum_\pm \chi_{3\delta^*}(z_\pm) \right) \tilde w_{high} \] as in \eqref{eqdefwextSSprop}. It also identifies with truncated $w_{high}$ and $w^{(1)}$ as in 
Then \eqref{eqmatchhighlowlightcone}, \eqref{eqdefwhigh}, and $\supp \chi_{2\delta^*} \subset B_{3\delta^*}$ indicate that \eqref{eqidentifywextlightcone}. 

Applying the truncation in \eqref{eqdefwextSSprop} to the evolutionary equation of $\tilde w_{high}$ \eqref{eqevowhigh1}, we obtain 
\be
\begin{split}
  &  \left[ ( \pa_\tau + \Lambda_0) (\pa_\tau + \Lambda) - (\Delta + V) \right] w_{ext}
  \\
  = -&\sum_\pm \sigma_\pm^{-3} \left[ (\Lambda_{0, z_\pm}+\Lambda_{z_\pm}) \pa_{\tau_\pm} + \Lambda_{0, z_\pm} \Lambda_{z_\pm} - \Delta_{z_\pm}, \chi_{3\delta^*} \right] (\sigma_\pm w^{(1)}) \\
   +& \left( 1 - \sum_\pm \chi_{3\delta^*}(z_\pm) \right) \left(E_{scalar} + I + N(\e^{(1)}) \right).
   \end{split}  \label{eqevowhigh1ext} 
\ee
where we replace the first term in RHS from $\tilde w_{high}$ to $w^{(1)}$ by \eqref{eqmatchhighlowlightcone} and \eqref{eqdefwhigh}.

\mbox{}

\underline{Step 2. Definition and estimates of the energy functional.}

Now for $\tilde \tau \in [\tilde \tau_0', \tilde \tau_1']$, we define the interior energy functional using Proposition \ref{proplinearcorenergyest} 
\be 
  \calE_{int, \pm}(\tilde \tau) :=  \calE_{cor} [\chi_{6\delta^*} \bm w_\pm(\tilde \tau)], 
\ee 
and an extra correction term 
\begin{align}
 \calF_{int, \pm}(\tilde \tau) &= \left(\chi_{6\delta^*} w_\pm^{(1)}, H_{0, \nu, \pm a} \Phi_{\pm, cor} \right) \label{eq:def calF int pm} \\
 \Phi_{\pm, cor} &= -\a (\dot \nu \pa_\nu + \dot a \pa_\nu)[\nu^{-1} (\Lambda W)_{\nu, \pm a}] \mp \beta (\dot \nu \pa_\nu + \dot a \pa_\nu)[\nu^{-2} (\pa_1 W)_{\nu, \pm a}] \nonumber \\
 &=\frac{\a \dot \nu}{\nu^2} (\Phi_0)_{\nu, \pm a} \pm \frac{\a \dot a }{\nu^2} (\pa_1 \Lambda W)_{\nu, \pm a} \pm \frac{\beta \dot \nu}{\nu^3} (\Phi_1)_{\nu, \pm a} + \frac{\beta \dot a}{\nu^3} (\pa_1^2 W)_{\nu, \pm a}, \label{eq:def Phi pm cor}
\end{align}
which will be evident later. 
We also define the exterior energy functional using Lemma \ref{lempureenergygeo} as 
\be 
\calE_{ext} (\tilde \tau) := \calE^{(2)}[ w_{ext} \big|_{\Gamma_{\tilde \tau}}].
\ee 
Finally, we define the global energy functional as
\be \calE_{SS}(\tilde \tau) := \sum_\pm \left(  \calE_{int, \pm}(\tilde \tau) - \calF_{int, \pm}(\tilde \tau)\right) + \calE_{ext}(\tilde \tau). 
\ee 

Next, we prove the following coercivity of this functional: when $
\tilde \tau_0 \gg 1$ depending on $M$, for some $c_{SS} = c_{SS}(M) \in (0, 1)$, we have 
\begin{align}
 \calE_{SS}(\tilde \tau)  &\lesssim_M \calE_{\rm global} + \frac{\nu(\tilde \tau)^2}{|\ln \nu(\tilde \tau)|^2}, \label{eq:bddglobalenergySS1}  \\
  \calE_{SS}(\tilde \tau) &\ge c_{SS}  \calE_{\rm global} - c_{SS}^{-1}  \frac{\nu(\tilde \tau)^2}{|\ln \nu(\tilde \tau)|^2} \label{eq:bddglobalenergySS2} 
 \end{align}
 
where the norm $\dot {\tilde \HH}^2(\Gamma_{\tilde \tau})$ is defined in \eqref{eqdefdotHHnu2normGamma}. 

Indeed, assuming $\tilde \tau_0 \gg 1$ such that \eqref{eqbootassump1} implies $\nu \ll  |\ln \nu|^{-1} \ll |\ln M|^{-3}$, from the energy estimate \eqref{eqlowfreqenergyest2} in Proposition \ref{proplinearcorenergyest} and the almost orthogonality conditions \eqref{eqlowfreqorthoassump1}-\eqref{eqlowfreqorthoassump3},
for $\tilde \tau \ge \tilde \tau_0$, there exists a $c_1(M) \in (0, 1)$ such that 
\be 
c_1(M)^{-1} \|\chi_{6\delta^*} \bm w_\pm \|_{(\dot \HH^2_\nu \times H^1)(\RR^4)}^2  \ge  \calE_{int, \pm}(\tilde \tau) \ge c_1(M) \|\chi_{6\delta^*} \bm w_\pm \|_{(\dot \HH^2_\nu \times H^1)(\RR^4)}^2 - c_1(M)^{-1} \frac{\nu^2}{|\ln \nu|^2}. \label{eq:calESSintest1}
\ee 
From the bootstrap assumptions on $\dot \nu$ \eqref{eqbootassump2}, $a$ \eqref{eqbootassump101}, $\dot a$ \eqref{eqbootassump102}, we can bound $\calF_{int, \pm}$ by 
\be 
 |\calF_{int, \pm}(\tilde \nu)| \lesssim \| H_{0, \nu, a} (\chi_{6\delta^*}w_\pm^{(1)}) \|_{L^2} \| \Phi_{\pm, cor} \|_{L^2} \lesssim \frac{\nu}{|\ln \nu|} \|\chi_{6\delta^*} w_\pm^{(1)} \|_{\dot \HH^2_\nu (\RR^4)}, \label{eqbddcalFintpm}
\ee 
which can be absorbed by the right hand side of \eqref{eq:calESSintest1} through a Cauchy-Schwarz inequality. 
For the exterior energy, in view of \eqref{eqidentifywextlightcone}, $w_{ext}$ satisfies the vanishing condition \eqref{eqvvanish}. Thus \eqref{eqEestSS12imp} reads
\be 
  \calE_{ext}(\tilde \tau) \sim \| (w_{ext}, ( \pa_\tau + \Lambda) w_{ext}) \|_{(\dot {\tilde \HH}^2 \times \dot H^1)(\Gamma_{\tilde \tau})}^2. \label{eqextenergyequiv}
\ee 
These three estimates plus the norm-equivalence \eqref{eqtildeHHnutildeHHnormequiv}-\eqref{eqtildeHHnutildeHHnormequiv1} (noting that $\calE_{\rm global}$ is the same) lead to \eqref{eq:bddglobalenergySS1}-\eqref{eq:bddglobalenergySS2}.

\mbox{}

\underline{Step 3. Estimate for the time derivative of interior energy and its correction.}

In this step, our goal is to prove 
\be 
 \pa_{\tilde \tau} \left(  \calE_{int, \pm}(\tilde \tau) -  \calF_{int, \pm}(\tilde \tau)\right) \lesssim_M \calE_{\rm global} + \frac{\nu^2}{|\ln \nu|^2}. \label{eqcalEFinttimederiest}
\ee 
Without loss of generality, we only prove the $+$ case.

To begin with, we compute the time derivative using \eqref{eqlinenergyidentitylowfreq} and the evolutionary equation \eqref{eqevotbw+tr}, with the decomposition of source terms \eqref{eqdecompsourcetbw+}:
\begin{align}
    \pa_{\tilde \tau} \calE_{int, +} &=  -\calE_{\rm damp}[\chi_{6\delta^*}\bm w_+] + \left( \chi_{6\delta^*}\bm w_+, \begin{pmatrix} H_{0, \nu, a}^2 & -\Lambda_0 V^{(0)}_{\nu, a} \\ -\Lambda_0 V^{(0)}_{\nu, a} & H_{0,\nu, a} \end{pmatrix} \bm \calR_{int, +} \right) \nonumber \\
   & + \left( \chi_{6\delta^*}\bm w_+, \begin{pmatrix}  -\Lambda_0 V^{(0)}_{\nu, a} \\  H_{0, \nu, a} \end{pmatrix} \left((\Mod^{(2)} + \Mod'^{(2)})\chi_{6\delta^*}\right) \right)  \label{eqtimederivcalEint}  \\
    \pa_{\tilde \tau} \calF_{int, +} &= \left(\chi_{6\delta^*} w_+^{(1)}, \pa_{\tilde \tau} (H_{0, \nu, a} \Phi_{+, cor})   \right)
    + \left(\chi_{6\delta^*} w_+^{(2)} - \Lambda_{z_+} (\chi_{6\delta^*} w_+^{(1)}) + \calR_{int, +}^{(1)},  H_{0, \nu, a} \Phi_{+, cor} \right). \label{eqtimederivcalFint}
\end{align}

\mbox{}

\underline{\textit{3.1. Estimate of residuals $\bm \calR_{int, +}$. }} We first prove 
\be 
  \| \bm \calR_{int, +} \|_{(\HH^2_\nu \times H^1)(B_{10\delta^*})} \lesssim \calE_{\rm global}^\frac 12 + \frac{\nu}{|\ln \nu|}. \label{eqboundbmcalRintpm}
\ee 
Recall $\bm \calR_{int, +}$ from \eqref{eqdecompsourcetbw+} and \eqref{eqevotbw+tr}. And we apply the modulation estimates \eqref{eqbootassump2}, \eqref{eqbootassump102} and \eqref{eqbootassump7} to obtain
\be  |\dot \a| + |\ddot \nu| + \nu^{-1} |\dot \beta| + |\ddot a| \lesssim \calE_{\rm global}^\frac 12 + \frac{\nu}{|\ln \nu|}.  \label{eqcalRintpmest0} \ee 
We now estimate each terms.

(1) For $\bmMod, \bmMod'$ from \eqref{def:Mod} and \eqref{def:Mod'}, we exploit the bounds \eqref{eqbddofphiinSobo}-\eqref{eqbddofphiinSobo2}, and the boundedness of $|\l| + |c_I| \lesssim |\ln \nu|$ from Proposition \ref{pr:PSP} and Lemma \ref{lem:correction-interaction} to see
\be 
  \| \Mod^{(1)} \|_{\HH^2_\nu(B_{10\delta^*})} + \| \Mod'^{(1)} \|_{\HH^2_\nu(B_{10\delta^*})} \lesssim \frac{\nu}{|\ln \nu|} + \calE_{\rm global}^\frac 12.
\label{eqcalRintpmest1}
\ee 

(2) For $ \bm E$ and $\bm R_{+; {\rm other}}$ from \eqref{def:error-E} and \eqref{id:def-R+,other2}, we apply their bound in Lemma \ref{lem: basic est boot} (6) and \eqref{eqcalRintpmest0} to obtain 
\be 
 \| \bm E \|_{(\HH^2_\nu \times H^1)(B_{10\delta^*})} + \| \bm R_{+;{\rm other}} \|_{(\HH^2_\nu \times H^1)(B_{10\delta^*})} \lesssim \frac{\nu}{|\ln \nu|} + \calE_{global}^\frac 12. \label{eqcalRintpmest3}
\ee

(3) We now bound $(V_+^{(1)} \e_+^{(1)} + N_+(\e_+^{(1)}))\chi_{6\delta^*}$. Using Lemma \ref{lem: basic est boot} with Hardy's inequality for \eqref{eq: nonlinearity est}, we find 
\be \| (V_+^{(1)} \e_+^{(1)} + N_+(\e_+^{(1)}))\chi_{6\delta^*} \|_{H^1(B_{10\delta^*})} \lesssim \| V_+^{(1)} \e_+^{(1)} + N_+(\e_+^{(1)})\|_{H^1(B_{10\delta^*})} \lesssim \nu^\frac 32. \label{eqcalRintpmest4}
 \ee
(4) Lastly, $\bm E_{int}$ from \eqref{eqEintdef} can be easily bounded by 
\be \| \bm E_{int} \|_{(\HH^2_\nu \times H^1)(B_{10\delta^*})} \lesssim \| \bm w_+ \|_{(\HH^2_\nu \times H^1)(B_{10\delta^*})} \lesssim \calE_{\rm global}^\frac 12.  \label{eqcalRintpmest6}
\ee 

Now \eqref{eqcalRintpmest0}, \eqref{eqcalRintpmest1}, \eqref{eqcalRintpmest3}, \eqref{eqcalRintpmest4}, and \eqref{eqcalRintpmest6} imply \eqref{eqboundbmcalRintpm}. 

\mbox{}

\underline{\textit{3.2. Proof of \eqref{eqcalEFinttimederiest}. }} Now we bound each term in \eqref{eqtimederivcalEint}-\eqref{eqtimederivcalFint}, and in particular will see a cancellation between these two identities.

From \eqref{eqlowfreqenergyest3} and the almost orthogonal conditions \eqref{eqlowfreqorthoassump1}-\eqref{eqlowfreqorthoassump3} (noticing that $\chi_{6\delta^*} = 1$ on $B_{2M\nu + |a|}$), we can have upper bound of $-\calE_{damp}$ as 
\be 
   -\calE_{\rm damp}[\chi_{6\delta^*}\bm w_+] \lesssim  \frac{\nu^2}{|\ln \nu|^2}.  \label{eqcalEFinttimederiest1}
\ee 
With $|V_{nu, a}| + |\Lambda_0 V_{\nu, a}^{(0}| \lesssim \frac{\nu^2}{(\nu + |z_+|)^4}$ in $\{ |z_+| \le 10\delta^*\}$, we can bound the second term in \eqref{eqtimederivcalEint} by the bound \eqref{eqboundbmcalRintpm} and \eqref{eqtildeHHnutildeHHnormequiv2}
\be 
\begin{split}
   & \left| \left( \chi_{6\delta^*}\bm w_+, \begin{pmatrix} H_{0, \nu, a}^2 & -\Lambda_0 V^{(0)}_{\nu, a} \\ -\Lambda_0 V^{(0)}_{\nu, a} & H_{0, \nu, a} \end{pmatrix} \bm \calR_{int, +} \right) \right|\\
\lesssim &\| \chi_{6\delta^*}\bm w_+ \|_{(\dot \HH_\nu^2 \times \dot H^1)(B_{10\delta^*})} \| \bm \calR_{int, +} \|_{(\dot \HH_\nu^2 \times \dot H^1)(B_{10\delta^*})} \lesssim \calE_{\rm global} + \frac{\nu^2}{|\ln \nu|^2}
\end{split} \label{eqcalEFinttimederiest2}
\ee 

Next, we consider the last term in \eqref{eqtimederivcalEint}. We will show 
\be 
\left| \left( \chi_{6\delta^*}\bm w_+, \begin{pmatrix}  -\Lambda_0 V^{(0)}_{\nu, a} \\  H_{0, \nu, a} \end{pmatrix} \left((\Mod^{(2)} + \Mod'^{(2)})\chi_{6\delta^*}\right) \right) 
   - \left(\chi_{6\delta^*} w_+^{(2)},  H_{0, \nu, a} \Phi_{+, cor} \right)\right| \lesssim \calE_{\rm global} + \frac{\nu^2}{|\ln \nu|^2}.   \label{eqcalEFinttimederiest4}
\ee 
Notice that by extending the time derivatives and $\phi_{\nu, a}^{(2)}, \psi_{\nu, a}^{(2)}$ in $\Mod^{(2)}$ and $\Mod'^{(2)}$, and comparing with the definition of $\Phi_{+, cor}$ \eqref{eq:def Phi pm cor}, we have 
\begin{align*}
    \Mod^{(2)} + \Mod'^{(2)}
     = &\left[- \a(\dot \nu \pa_\nu + \dot a \pa_a ) -(\dot \a - \l \a + c_I\nu) \right] \left[ \nu^{-1} (\Lambda W)_{\nu, a} + (\Lambda + \l)\phi_{\nu, a}^{(1)}\right]   \\
     + &\left[ - \beta  (\dot \nu \pa_\nu + \dot a \pa_a ) -(\dot \beta + c_I' \nu^3) \right] \left[\nu^{-2} (\pa_1 W)_{\nu, a} + \Lambda \psi_{\nu, a}^{(1)}\right]\\
     =&\Phi_{+, cor} - (\dot \a - \l \a + c_I\nu) \nu^{-1} (\Lambda W)_{\nu, a} - (\dot \beta + c_I' \nu^3)\nu^{-2} (\pa_1 W)_{\nu, a}\\
     +&\left[- \a(\dot \nu \pa_\nu + \dot a \pa_a ) -(\dot \a - \l \a + c_I\nu) \right]  \left((\Lambda + \l)\phi_{\nu, a}^{(1)}\right) \\
     +& \left[ - \beta  (\dot \nu \pa_\nu + \dot a \pa_a ) -(\dot \beta + c_I' \nu^3) \right] \left(\Lambda \psi_{\nu, a}^{(1)}\right)
\end{align*}
Further using the cancellation $H_{0, \nu, a} (\Lambda W)_{\nu, a} =H_{0, \nu, a} (\pa_1 W)_{\nu, a} = 0$, we can evaluate the left hand side of \eqref{eqcalEFinttimederiest4} as 
\begin{align*}
    & {\rm LHS \,\,of\,\,\eqref{eqcalEFinttimederiest4}} \\
    =& \bigg| \left( \chi_{6\delta^*}w_+^{(1)},  -\Lambda_0 V^{(0)}_{\nu, a}  \left((\Mod^{(2)} + \Mod'^{(2)})\chi_{6\delta^*}\right) \right) + \left( \chi_{6\delta^*}w_+^{(2)},  [H_{0, \nu, a}, \chi_{6\delta^*}] (\Mod^{(2)} + \Mod'^{(2)}) \right) \\
    +& \bigg( \chi_{6\delta^*}w_+^{(2)},  H_{0, \nu, a} \bigg(\left[- \a(\dot \nu \pa_\nu + \dot a \pa_a ) -(\dot \a - \l \a + c_I\nu) \right]  \left((\Lambda + \l)\phi_{\nu, a}^{(1)}\right) \\
     &\qquad +\left[ - \beta  (\dot \nu \pa_\nu + \dot a \pa_a ) -(\dot \beta + c_I' \nu^3) \right] \left(\Lambda \psi_{\nu, a}^{(1)}\right)\bigg)  \bigg) \bigg| 
\end{align*}
To bound the inner product, we estimate the right hand side of them using definition of $\Mod^{(2)}, \Mod'^{(2)}$ and Lemma \ref{lem: a shift high freq} (1). We begin from
\begin{align*}
    &\left\| \nu^{-\frac 12} (\nu + |\cdot|)^\frac 52 \Lambda_0 V^{(0)}_{\nu, a}  \left((\Mod^{(2)} + \Mod'^{(2)})\chi_{6\delta^*}\right)\right\|_{L^2(B_{10\delta^*})}\\
    \lesssim& \left\| \nu^{\frac 32}{(\nu + |\cdot|)^{-\frac 32}} (\Mod^{(2)} + \Mod'^{(2)})\right\|_{L^2(B_{10\delta^*})}\\
    \lesssim& |\dot \a - \l \a + c_I \nu| + |\dot \beta + c_I' \nu^3| + (\a \nu^{-1} + \beta \nu^{-2})(|\dot \nu| + |\dot a|)  \lesssim \calE_{\rm global}^\frac 12 + \nu|\ln\nu|^{-1}.
\end{align*}
We mention that the additional decay $\nu^{\frac 32}{(\nu + |\cdot|)^{-\frac 32}}$ ensures the $L^2$-integrability of $\nu^{-1} (\Lambda W)_{\nu, a}$ in $\Mod^{(2)}$, and the last inequality exploits \eqref{eqcalRintpmest0}. 
Similarly, with $O(1)$ pointwise bound away from the origin of $\phi_{\nu, a}^{(2)}, \psi^{(2)}_{\nu, a}$, we have
\begin{align*}
   \|  [H_{0, \nu, a}, \chi_{6\delta^*}] (\Mod^{(2)} + \Mod'^{(2)}) \|_{L^\frac 43(B_{10\delta^*})} \lesssim \| \Mod^{(2)} + \Mod'^{(2)} \|_{W^{1, \infty}(B_{9\delta^*} - B_{6\delta^*})} \lesssim \calE_{\rm global}^\frac 12 + \nu|\ln\nu|^{-1}.
\end{align*}
For the third inner product, we use the $\HH^2_\nu$ bound in  Lemma \ref{lem: a shift high freq} (1) to evaluate 
\begin{align*}
  \sum_{0 \le j+k \le 1}  \left(\| (\nu \pa_\nu)^j(\nu \pa_a)^k ((\Lambda + \l)\phi_{\nu, a}^{(1)}) \|_{H^1} + \nu \| (\nu \pa_\nu)^j(\nu \pa_a)^k (\Lambda \psi_{\nu, a}^{(1)}) \|_{H^1}\right) \lesssim 1.
\end{align*}
Combined with the left hand side bound 
\[  \|  \nu^{\frac 12} (\nu + |\cdot|)^{-\frac 52} \chi_{6\delta^*}w_+^{(1)} \|_{L^2(B_{10\delta^*})} + \| \chi_{6\delta^*}w_+^{(2)} \|_{H^1(B_{10\delta^*})} \lesssim \| \bm w_+ \|_{(\HH^2_\nu \times H^1)(B_{10\delta^*})} \lesssim \calE_{\rm global}^\frac 12 + \nu |\ln \nu|^{-1}, \]
we obtain \eqref{eqcalEFinttimederiest4}.

Finally, we bound the residuals in $\pa_{\tilde \tau}\calF_{int, +}$. Notice that from the definition of $\Phi_{+, cor}$ \eqref{eq:def Phi pm cor} and \eqref{eqcalRintpmest0}, we have 
\[\| \Phi_{+, cor} \|_{L^2(B_{10\delta^*})} +\| \Lambda_{z_+}\Phi_{+, cor} \|_{L^2(B_{10\delta^*})} + \| \pa_{\tilde \tau}\Phi_{+, cor} \|_{L^2(B_{10\delta^*})} \lesssim  \calE_{\rm global}^\frac 12 + \frac{\nu}{|\ln \nu|}. \] 
Hence we have
\begin{align}
&\left| \left(\chi_{6\delta^*} w_+^{(1)}, \pa_{\tilde \tau} (H_{0, \nu, a} \Phi_{+, cor})   \right) \right|\nonumber  \\
\le & \left| \left(\pa_{\tilde \tau}(V_{\nu, a}^{(0)})\chi_{6\delta^*} w_+^{(1)},  \Phi_{+, cor}  \right) \right| + \left| \left( H_{0, \nu, a}(\chi_{6\delta^*} w_+^{(1)}), \pa_{\tilde \tau} \Phi_{+, cor}  \right) \right| \lesssim \calE_{\rm global} + \frac{\nu^2}{|\ln \nu|^2}  \label{eqcalEFinttimederiest5}
\end{align}
and 
\begin{align}
&\left| \left(- \Lambda_{z_+} (\chi_{6\delta^*} w_+^{(1)}) + \calR_{int, +}^{(1)},  H_{0, \nu, a} \Phi_{+, cor} \right) \right| \nonumber \\
\le& \left| \left([H_{0, \nu, a}, -\Lambda_{z_+}] (\chi_{6\delta^*} w_+^{(1)})+ H_{0, \nu, a}  \calR_{int, +}^{(1)}, \Phi_{+, cor} \right) \right| \nonumber \\
+ &\left| \left( H_{0, \nu, a} (\chi_{6\delta^*} w_+^{(1)}), (\Lambda_{z_+} + 2) \Phi_{+, cor} \right) \right|  \nonumber \\
\lesssim& \calE_{\rm global} + \frac{\nu^2}{|\ln \nu|^2} \label{eqcalEFinttimederiest6}
\end{align}

The time derivative estimate for interior energy \eqref{eqcalEFinttimederiest} is implied by \eqref{eqcalEFinttimederiest1}, \eqref{eqcalEFinttimederiest2}, \eqref{eqcalEFinttimederiest4}, \eqref{eqcalEFinttimederiest5}, and \eqref{eqcalEFinttimederiest6}.

\mbox{}

\underline{Step 4. Estimate for the time derivative of exterior energy.} 

In this step, we will show 
\be 
 \pa_{\tilde \tau} \calE_{ext}(\tilde \tau) \lesssim \calE_{\rm global} + \frac{\nu^2}{|\ln \nu|^2}. \label{eqcalEexttimederiest}
\ee 
As discussed in Step 2, $w_{ext}$ satisfies the vanishing condition \eqref{eqvvanish} of Lemma \ref{lempureenergygeo}. Hence \eqref{eqEestSS22imp} and $\calE_{\rm global} + \nu^2|\ln \nu|^{-2} \gtrsim \calE_{\rm ext}$ (by \eqref{eqextenergyequiv} and \eqref{eqtildeHHnutildeHHnormequiv}) indicate that it suffices to bound the source terms in \eqref{eqevowhigh1ext}. More precisely, \eqref{eqcalEexttimederiest} is implied by the following estimates
\begin{align}
&\| V w_{ext} \|_{\dot H^1(\Gamma_{\tilde \tau})}  \lesssim \calE_{\rm global}^\frac 12 + \nu|\ln \nu|^{-1};  \label{eqcalEexttimederiest1} \\
& \left\| \sigma_\pm^{-3} \left[ (\Lambda_{0, z_\pm}+\Lambda_{z_\pm}) \pa_{\tau_\pm} + \Lambda_{0, z_\pm} \Lambda_{z_\pm} - \Delta_{z_\pm}, \chi_{3\delta^*} \right] (\sigma_\pm w^{(1)})  \right\|_{\dot H^1(\Gamma_{\tilde \tau})} \lesssim \calE_{\rm global}^\frac 12 +\nu|\ln \nu|^{-1};  \label{eqcalEexttimederiest2} \\
 & \left\| \left( 1 - \sum_\pm \chi_{3\delta^*}(z_\pm) \right) \left(E_{scalar} + I + N(\e^{(1)}) \right) \right\| _{\dot H^1(\Gamma_{\tilde \tau})} \lesssim \calE_{\rm global}^\frac 12 + \nu|\ln \nu|^{-1}.  \label{eqcalEexttimederiest3}
\end{align}

For \eqref{eqcalEexttimederiest1}, notice that $\supp w_{ext} \subset \cap_\pm \{ |z_\pm| \ge 3\delta^* \}$ from its definition \eqref{eqdefwextSSprop}, and by definition of $V$ \eqref{eqdefVnu}, 
\be 
  |\nabla_{\tilde z}^k V| \lesssim_k \nu^2 \la \tilde z \ra^{-4-k},\quad { \rm for}\,\, k \ge 0,\,\,\tilde z \in \RR^4.
\ee 
We can prove \eqref{eqcalEexttimederiest1} by 
\[ \| V w_{ext} \|_{\dot H^1(\Gamma_{\tilde \tau})}  \lesssim \nu^2 \| w_{ext} \|_{\dot {\tilde \HH}^2(\Gamma_{\tilde \tau})} \lesssim \calE_{ext}^\frac 12 \lesssim \calE_{\rm global}^\frac 12 + \nu|\ln \nu|^{-1}
\]

For \eqref{eqcalEexttimederiest2}, we notice that the first component of \eqref{eqevotbw+10} indicates that 
\[ w_\pm^{(2)} = (\pa_{\tau_\pm} + \Lambda_{z_\pm}) w_\pm^{(1)},\quad {\rm for}\,\,z_\pm \in B_{10\delta^*} - B_{2\delta^*},\]
thanks to the compact support of $\phi_\nu^{(1)}, \psi_\nu^{(1)}, \tilde \phi_\nu^{(1)}$, and that $E^{(1)} = R_{+;{\rm other}}^{(1)} = 0$. Therefore, with $\supp \nabla \chi_{3\delta^*} \subset B_{6\delta^*} - B_{3\delta^*}$, we have 
\begin{align*}
    {\rm LHS\,\,of\,\,\eqref{eqcalEexttimederiest2}} \lesssim \| \bm w_\pm\|_{(H^2 \times H^1)(B_{6\delta^*} - B_{3\delta^*})} \lesssim \calE_{\rm global}^\frac 12. 
\end{align*}

Lastly, for \eqref{eqcalEexttimederiest3}, 
recall the explicit formulas of $E_{scalar}$ and $I$ from \eqref{eqRbarextformula}, \eqref{eqRextformula}, and \eqref{eqdefIinteract}. We exploit their boundedness away from the soliton region as: for $k \ge 0$, with $|a| + |\dot a| + |\ddot a| \ll |\dot \nu|$, we bound
\begin{align}
|\nabla_{\tilde z}^k E_{scalar}| &\lesssim_k  \sum_\pm \nu^{-1-k}\bigg[\la \frac{z_\pm}{\nu}\ra^{-4-k} + \left( \frac{|\ddot \nu|}{\nu} + \frac{|\dot \nu|}{\nu} + \left( \frac{\dot \nu}{\nu} \right)^2\right)  \la \frac{z_\pm}{\nu}\ra^{-2-k}  \bigg] \mathbbm{1}_{B_{1 + 2\delta^*}}(z) \nonumber \\
&\lesssim_k C_2 \frac{\nu}{|\ln \nu|} \mathbbm{1}_{B_{1 + 2\delta^*}}(z) ,\qquad {\rm on}\,\,\cap_{\pm} \{ |z_\pm| \ge \delta^* \}\label{eqpointbddextRext} \\
|\nabla_{\tilde z}^k I| &\lesssim_k \nu^{-3-k} \mathbbm{1}_{B_{1 + 2\delta^*}}(z)\left(\sum_{j = 0}^k \la \frac{z_+}{\nu}\ra^{-2-j} \la \frac{z_-}{\nu}\ra^{-2-k+j} \right)\left(\sum_\pm \la \frac{z_\pm}{\nu}\ra^{-2}\right) \nonumber \\
&\lesssim_k \nu^3 \mathbbm{1}_{B_{1 + 2\delta^*}}(z),\qquad {\rm on}\,\,\cap_{\pm} \{ |z_\pm| \ge \delta^* \}.\label{eqpointbddextI}
\end{align}
where we used \eqref{eqbootassump2}, \eqref{eqbootassump6}-\eqref{eqbootassump7} to estimate \eqref{eqpointbddextRext}, and the support comes from $\chi_{\rm out}$ as \eqref{eq:def chipm 1}. 
The nonlinearity is bounded in \eqref{eq: nonlinearity est}. That concludes the proof of \eqref{eqcalEexttimederiest}. 

\mbox{}

\underline{Step 5. End of proof.}

From \eqref{eq:bddglobalenergySS2} and \eqref{eqtildeHHnutildeHHnormequiv}, we have 
\be \calE_{SS} \lesssim \calE_{\rm global} \lesssim \calE_{SS} + \nu^2 |\ln \nu|^{-2}. \label{eqeqeqcalEssglobal} \ee 
Hence \eqref{eqcalEFinttimederiest} and \eqref{eqcalEexttimederiest} implies 
\begin{align}
    \pa_{\tilde \tau} \calE_{SS} \lesssim \calE_{SS} + \nu^2 |\ln \nu|^{-2}. \label{eqODEcalESS} 
\end{align}
From the local constant property Lemma \ref{lem:local const prop nu+}, with $\tilde \tau_0 \gg 1$ depending on $\tilde \tau^*$, we can have $\nu_+(\tilde \tau) \sim \nu_+(\tilde \tau_1')$ for all $\tilde \tau \in [\tilde \tau_0', \tilde \tau_1']$. Thus integrating \eqref{eqODEcalESS} in $[\tilde \tau_0', \tilde \tau_1']$ yields 
\[
\calE_{SS}(\tilde \tau_1')  \lesssim_{\tilde \tau^*} \frac{\nu(\tilde \tau_1')^2}{|\ln \nu(\tilde \tau_1')|^2} +\calE_{SS}(\tilde \tau_0') 
\]
which further implies \eqref{eqselfsimilarpropest} by applying \eqref{eqeqeqcalEssglobal} again. 
    
\end{proof}

\section{Initialization of low-frequency variable} \label{sec:initialization of lorentz}

We first define the $\tilde \tau^* > 0$ large enough to cover the geometric time shift of $\tilde \tau$ and the averaging in defining $\bar \nu_+$. Recall $\frakf_+$ from \eqref{eqdeffrakfpm} and $\delta'^*, \delta''^*$ from \eqref{eq:def chipm 3}. Denote 
\be A_\pm = \sup_{z_+ \in B_{1+\delta''^*}} (\pm \frakf_+(z_+)) > 0. \label{eq:def Apm} \ee 
In particular, $c_* \in (0, A_-)$ from \eqref{eqdefclow*}, and 
\[  \{(\tau,z): \ (\tilde \tau, \tilde z)\in [0, A_+ + A_-]\times B_{1+\delta'^*} \} \supset \{(\tau,z): \ (\tau_+,z_+)\in \{A_+\}\times B_{1+\delta''^*} \}. \]

Also recall the definition of $\bar \nu_+(\tau_+, z_+)$ in \eqref{eqdefbarnu+} and $|\sfd| \le \delta^*$. We now pick 
\be 
\tilde \tau^* := A_+ + A_- + 1 + \delta^*, \label{eq:def tilde tau* Lorentz}
\ee 
such that
\be \{(\tau,z): \ (\tilde \tau, \tilde z)\in [\tilde \tau_0,\tilde \tau_0 + \tilde \tau^*]\times B_{1+\delta'^*} \} \supset \{(\tau,z): \ (\tau_+,z_+)\in [\tilde \tau_0 + A_+,\tilde \tau_0 + A_+ + 1]\times B_{1+\delta''^*} \}. \label{eq:def tilde tau* Lorentz1} \ee

\subsection{Initial bound of \texorpdfstring{$\PP_{\le L;+}\bm{w}_+$}{the low-frequency component}} 
\label{subsec:initialization-w+}

Our first lemma is devoted to bound residual terms in \eqref{id:formula-tilde-w1+}-\eqref{id:formula-tilde-w2+}. 

\begin{lemma} \label{lem:initialization-main-radiation}
Assume the trapped regime of Definition \ref{def: trapped regime}, and further assume that $\tilde \tau_1 \ge \tilde \tau_0 + \tilde \tau^*$ with $\tilde \tau^*$ from \eqref{eq:def tilde tau* Lorentz}. Then for $\tilde \tau \in [\tilde \tau_0, \tilde \tau_0+\tilde \tau^*]$, there hold 
\be
   \| \bm w \|_{(H^2 \times H^1)(\Gamma_{\tilde \tau} \cap B_{1+\delta'^*} \cap (\cap_\pm \{|z_\pm| \ge 3\delta^*\}))}
 + \sum_\pm \|\chi_{6\delta^*} \bm w_\pm (\tilde \tau) \|_{(\dot \HH^2_\nu \times H^1)(\RR^4)} \lesssim \nu |\ln\nu|^{-1}, \label{bd:estimate-initialization-hp2}
\ee   
and for any $n \ge 0$, $\tau_+ \in [\tilde \tau_0 +A_+, \tilde \tau_0 + A_+ + 1]$, 

\be 
  \sum_{j = 1, 2, 3} \left\| \PP_{n; +} \bm Q_j(\tau_+) \right\|_{(\HH^2_{\nu_+(\tau_+)} \times H^1_{z_+})(\RR^4)} \lesssim_n \nu |\ln \nu|^{-1}, \label{bd:estimate-initialization-w+-leading-radiation} 
\ee 
where $\bm Q_j = \bm Q_j(\tau_+, z_+)$ are  defined as 
\begin{align*}
    &\bm Q_j = \bm L f_j + (0, g_j)^\top,\quad \bm L  =  \begin{pmatrix}
        \sigma_+ \sigma_-^{-1} \\
        (\pa_{\tau_+} + \Lambda_{z_+}) \circ \sigma_+ \sigma_-^{-1} - \sigma_+^2 \sigma_-^{-2} \pa_{\tau_-}
    \end{pmatrix} \\
    {\rm with}\quad &f_1 = \a \phi_{\nu, -a}^{(1)}(z_-), \quad f_2 = -\beta \psi_{\nu, -a}^{(1)}(z_-),\quad f_3 = \nu \tilde \phi_{-; \nu, -a}^{(1)}(z_-),\\
    &g_1 = (\a \l - c_I \nu) \phi_{\nu, -a}^{(1)}(z_-),\quad g_2 = c_I' \nu^3 \psi_{\nu, -a}^{(1)}(z_-),\quad g_3 = 0.
\end{align*}
\end{lemma}

\begin{proof}

From the local constant property of $\nu$ Lemma \ref{lem:local const prop nu+}, $\nu(\tilde \tau) \sim \nu(\tilde \tau_0)$ for all $\tilde \tau \in [\tilde \tau_0, \tilde \tau_0+\tilde \tau^*]$. Hence we shall write $\nu$ without specifying the variables in all estimates for simplicity.

The initial smallness \eqref{eqinitialsmallness} implies $\calE_{\rm global}(\tilde \tau_0) \lesssim \nu|\ln \nu|^{-1}$ with $\calE_{\rm global}$ defined as in Proposition \ref{pr:order-1-self-similar-times-control}. Then the proposition implies that $\calE_{\rm global}(\tilde \tau) \lesssim \nu|\ln \nu|^{-1}$ for all $\tilde \tau \in [\tilde \tau_0, \tilde \tau_0 + \tilde \tau^*]$; its lower bound \eqref{eqtildeHHnutildeHHnormequiv} and the identification with $w^{(1)}$ \eqref{eqmatchhighlowlightcone} and $w^{(2)}$ \eqref{id:relation-w(2)-w(1)} yield the desired uniform bound \eqref{bd:estimate-initialization-w+-leading-radiation} on $[\tilde \tau_0, \tilde \tau_0 + \tilde \tau^*]$. 

Now we prove \eqref{bd:estimate-initialization-w+-leading-radiation}. Without loss of generality, we only estimate $\PP_{n; +} \bm L f_1$ because $\bm L f_2, \bm L f_3$ and $(0, g_j)^\top$ can be bounded similarly or more easily. 

\mbox{}

As a direct application of \eqref{eqbootassump7} together with \eqref{eqbootassump2} and \eqref{bd:estimate-initialization-hp2}, we have
\be \label{bd:estimate-initialization-w+-dotalpha}
 |\dot \alpha| + |\ddot \nu| + |\dot \beta| \nu^{-1} + |\ddot a|  \lesssim \nu |\ln \nu|^{-1}, \quad \forall\,\,\tilde \tau \in [\tilde \tau_0, \tilde \tau_0 + \tilde \tau^*]. 
\ee
Let $\zeta_+=|z_+|$ as the radial coordinate. Denote $\sigma_+\sigma_-^{-1} Y^n_0(|z_+|) =: \rho_n(z_-) \in C^\infty(B_{\delta^*})$. Expanding $\phi_{\nu, -a}^{(1)}$ in \eqref{id:psp-phi}, we have
\be \label{bd:projection-low-main-techX}
\begin{split}[\PP_{n; +} (\alpha \phi_{\nu, -a}^{(1)}(z_-))](\zeta_+)&= \zeta_+^{-3} \int_{|z_+|=\zeta_+} \alpha \left[\phi_0 (\frac{z_-+a}{\nu}) - \frac a\nu \psi_0(\frac{z_-+a}{\nu})\right]\chi_{\delta^*/2}(z_- + a)\rho_n dz_+\\
&=:f(\zeta_+) + \tilde f(\zeta_+),\end{split}
\ee
where we recall $\alpha=\alpha(\tilde \tau)$ and $\nu=\nu(\tilde \tau), a = a(\tilde \tau)$. The point $z_+(z_-=0)=-2l(1+l^2)^{-1}\bold e_1$ is at a fixed positive distance from the origin and $|a| \ll \nu$, so the functions $f, \tilde f$ has support in the set $\{ \zeta_+: |z_-+a| \le \delta^*\} \subset \{|\zeta_+-\zeta_+(z_-=0)|\lesssim \delta^*\}$. The support implies $\| f \|_{H^2_{z_+}} \sim \| f \|_{\HH_{\nu_+}^2}$, and we will focus on estimating the second order derivative for simplicity. In this region, $\tilde \tau = \tau_-$. We decompose
\begin{align*}
\partial_{\zeta_+}^2 f & = \zeta_+^{-3} \int_{|z_+|=\zeta_+} \Bigg[\alpha  \phi_0 (\frac{z_-+a}{\nu})\partial_{\zeta_+}^2\left(\chi_{\delta^*/2}(z_- + a)\rho_n\right)\\
& \qquad \qquad \qquad \quad +2\partial_{\zeta_+}\left(\alpha  \phi_0 (\frac{z_-+a}{\nu})\right)\partial_{\zeta_+}\left(\chi_{\delta^*/2}(z_- + a)\rho_n\right)\\
& \qquad \qquad \qquad \quad +\partial_{\zeta_+}^2\left(\alpha  \phi_0 (\frac{z_-+a}{\nu})\right)\chi_{\delta^*/2}(z_- + a)\rho_n\Bigg] dz_+ \ = I+II+III.
\end{align*}
By \eqref{bd:psp-0}-\eqref{bd:psp-1} and \eqref{bd:estimate-initialization-w+-dotalpha}, we have that $|\alpha  \phi_0 (\frac{z_-+a}{\nu})|+|\partial_{\zeta_+} (\alpha  \phi_0 (\frac{z_-+a}{\nu}))|\lesssim \nu |\ln \nu|^{-1}$ on $\{|z_-+a| \le \delta^*\}$ if $\nu$ is small enough, so that
\be \label{bd:projection-low-main-techI}
|I+II|\lesssim \nu |\ln \nu|^{-1}.
\ee
To estimate $III$, we note that for each $\zeta_+>0$ such that $|\zeta_+-\zeta_+(z_-=0)|\lesssim \delta^*$, the point of the sphere $\{|z_+|=\zeta_+\}$ that minimizes the distance to the point $z_+(z_-=0)$ is $z_+=-\zeta_+ \bold e_1$, and we have that the integrands above for $III$ are zero at points $z_+$ of the sphere such that $|z_++ \zeta_+\bold e_1|\gg \delta^*$. The cap of the sphere $\{|z_+|=\zeta_+, \ |z_++\zeta_+ \bold e_1|\lesssim \delta^*\}$ can be smoothly parametrized by $z'_+$ thanks to the formula $z_+(z_+')=(-\sqrt{\zeta_+^2-|z'_+|^2},z'_+)$. We then change variables $z_+\mapsto z'_+$, letting $\varphi$ denote the associated determinant of the inverse change of variables which is a smooth function, introduce $\zeta_+'=|z'_+|$ and use cylindrical symmetry, and recalling that $\alpha=\alpha(\tau_-), \nu = \nu(\tau_-), a = a(\tau_-)$ we further decompose:

\begin{align*}
&III = \zeta_+^{-3} \int_{|z'_+|\lesssim \delta^*}  \partial_{\zeta_+}^2\left(\alpha  \phi_0 (\frac{z_-+a}{\nu})\right)\chi_{\delta^*/2}(z_- + a)\rho_n \varphi dz'_+\\
& =4\pi \zeta_+^{-3} \int_{0<\zeta_+'\lesssim \delta^*} \Bigg[\alpha \partial_{\zeta_+^2}\left(  \phi_0 (\frac{z_-+a}{\nu})\right)+2\partial_{\zeta_+}\tau_- \pa_{\tau_-}\alpha \partial_{\zeta_+}\left(  \phi_0 (\frac{z_-+a}{\nu})\right)  \\
& \qquad \qquad \qquad \qquad  +\partial_{\zeta_+}^2 \tau_- \partial_{\tau_-}\alpha  \phi_0 (\frac{z_-+a}{\nu})+ \partial_{\tau_-}^2\alpha (\partial_{\zeta_+} \tau_-)^2  \phi_0 (\frac{z_-+a}{\nu})\Bigg]\chi_{\delta^*/2}(z_- + a)\rho_n \varphi \zeta^{'2}_+ d\zeta _+' \\
& = III_1+III_{2}+III_3+III_4.
\end{align*}
By \eqref{bd:psp-1},\eqref{bd:estimate-initialization-w+-dotalpha}, and $|a| \ll \nu$, we have
\begin{align*}
& \left| \alpha \partial_{\zeta_+^2}(  \phi_0 (\frac{z_-+a}{\nu}))\right|+\left| \partial_{\zeta_+}\tau_- \pa_{\tau_-}\alpha \partial_{\zeta_+}(  \phi_0 (\frac{z_-+a}{\nu}))\right|+\left|\partial_{\zeta_+}^2 \tau_- \partial_{\tau_-}\alpha  \phi_0 (\frac{z_-+a}{\nu})\right| \\
& \lesssim \nu^{-1} \langle \frac{z_-}{\nu}\rangle^{-2}(\langle \frac{z_-}{\nu}\rangle^{-1}+|\ln \nu|^{-1})+ |\ln \nu|^{-1}  \langle \frac{z_-}{\nu}\rangle^{-1}(\langle \frac{z_-}{\nu}\rangle^{-1}+|\ln \nu|^{-1}) \\
& \qquad + \nu |\ln \nu|^{-1} (\langle \frac{z_-}{\nu}\rangle^{-1}+|\ln \nu|^{-1}) \\
& \lesssim  \nu^{-1} \langle \frac{z_-}{\nu}\rangle^{-2}(\langle \frac{z_-}{\nu}\rangle^{-1}+|\ln \nu|^{-1}) \ \lesssim  \nu^{-1} \langle \frac{\zeta_+'}{\nu}\rangle^{-2}(\langle \frac{\zeta_+'}{\nu}\rangle^{-1}+|\ln \nu|^{-1})
\end{align*}
for $\nu$ small enough, where for the last inequality we used $|z_-|>|z'_-|=|z'_+|=\zeta'_+$. Therefore,
\be \label{bd:projection-low-main-techII}
|III_1+III_2+III_3|\lesssim \nu |\ln \nu|^{-1}.
\ee
To compute $III_4$, we express the $\partial_{\tau_-}$ derivative of $\partial_{\tau_-}\alpha$ as a $\frac{d}{d\zeta'_+}$ derivative on the sphere. Indeed, using $z^1_+(\zeta'_+)=-\sqrt{\zeta_+^2-\zeta^{'2}_+}$ and Lemma \ref{lem: change var Lorentz} we have
\begin{align*}
\frac{d}{d\zeta_+'}(\partial_{\tau_-}\alpha(\tau_-(\tau_+,z_+(\zeta'_+)))) & =\frac{d\tau_-(\tau_+,z_+(\zeta'_+))}{d\zeta'_+}\partial_{\tau_-}^2\alpha \\
& = \frac{-\zeta_+'}{\sqrt{\zeta_+^2-\zeta^{'2}_+}}\kappa \sigma_+(1+\sigma_+\sigma_-^{-1})\partial_{\tau_-}^2\alpha .
\end{align*}
Introducing the smooth function $\varphi_2=\sqrt{\zeta_+^2-\zeta^{'2}_+}\kappa^{-1}\sigma_+^{-1}(1+\sigma_+\sigma_-^{-1})^{-1}$ we can rewrite $III_4$ as follows and then perform an integration by parts:
\begin{align}
\nonumber &III_4 =4\pi \zeta_+^{-3} \int_{0<\zeta_+'\lesssim \delta^*} \frac{d}{d\zeta'_+}( \partial_{\tau_-} \alpha) (\partial_{\zeta_+} \tau_-)^2  \phi_0 (\frac{z_-+a}{\nu}) \chi_{\delta^*/2}(z_-+a)\rho_n \varphi \varphi_2 \zeta^{'}_+ d\zeta _+' \\
\nonumber & =-4\pi \zeta_+^{-3} \int_{0<\zeta_+'\lesssim \delta^*}  \partial_{\tau_-} \alpha \frac{d}{d\zeta'_+}\left( (\partial_{\zeta_+} \tau_-)^2  \phi_0 (\frac{z_-+a}{\nu}) \chi_{\delta^*/2}(z_-+a)\rho_n \varphi \varphi_2 \zeta^{'}_+\right) d\zeta _+' \\
\label{bd:projection-low-main-techIII} & = O (\nu |\ln \nu|^{-1})
\end{align}
where the last inequality follows from \eqref{bd:psp-2} and \eqref{bd:estimate-initialization-w+-dotalpha} from a similar computation as that above to bound $III_i$ for $i=1,2,3$.

The desired bound for the first component of the first term in \eqref{bd:estimate-initialization-w+-leading-radiation} then follows from \eqref{bd:projection-low-main-techI}-\eqref{bd:projection-low-main-techII}-\eqref{bd:projection-low-main-techIII} and their similar counterparts for $\tilde f$ in \eqref{bd:projection-low-main-techX}, since this function has compact support within the region $\{|\zeta_+-\zeta_+(z_-=0)|\lesssim \delta^* \}$.
By a direct inspection, the estimates for the second components can be proved by the exact same computations, so we safely omit the details.

\end{proof}

\begin{lemma} \label{lem:initialization-1}

Assume the trapped regime of Definition \ref{def: trapped regime}, and further assume that $\tilde \tau_1 \ge \tilde \tau_0 + \tilde \tau^*$ with $\tilde \tau^*$ from \eqref{eq:def tilde tau* Lorentz}. There exists $\tau_{+, 0} \in (\tilde \tau_0 + A_+, \tilde \tau_0 + A_+ + 1) \subset [\tilde \tau_0, \tilde \tau_0+\tilde \tau^*]$ such that 
\be  \label{bd:estimate-initialization-result}
\| \PP_{\le L;+} [\bold w_+(\tau_{+,0})] \|_{(\HH_{\nu_+}^2\times H^1) (B_{1+\delta''^*})}\lesssim \nu_+(\tau_{+,0}) |\ln \nu_+(\tau_{+,0})|^{-1}.
\ee

\end{lemma}

\begin{proof}

We only estimate $ \PP_{0;+} [\bm w_+(\tau_{+,0})]$ for simplicity without loss of generality (for $\PP_{n; +}$ we add $Y_n^0(z_+)$ as a bounded smooth weight on the support of integrand). We let $\zeta_+=|z_+|$. We start by repeating the same observations as those made at the start of the proof of Lemma \ref{lem:initialization-main-radiation}: we have $\nu(\tilde \tau)\sim \nu(0)$ in the domain under consideration and
\be \label{bd:estimate-initialization-w+-dotalpha-II}
  |\dot \alpha| + |\ddot \nu| + |\dot \beta| \nu^{-1} + |\ddot a| \lesssim \nu |\ln \nu|^{-1}.
\ee
We will only estimate $\PP_{0; +} w^{(1)}_+$, because this estimate is more involved since it requires second order derivatives, and since by the identity $w^{(2)}_+=\sqrt{1-l^2}\sigma_+^2 w^{(2)}(z)-l\partial_{z^1_+} (\sigma_+ w^{(1)}(z))$ the estimate for derivatives up to order $1$ of $\PP_{n; +} w^{(2)}_+$ follows from the exact same arguments as below.

We introduce three cut-offs $\chi_1= \chi_{3\delta^*}(z_+)$, $\chi_2= \chi_{3\delta^*}(z_-)$ and $\chi_3(z)=1-\chi_1(z_+(z))-\chi_2(z_-(z))$ and decompose
\begin{align*}
w_+^{(1)} & =\sigma_+ w^{(1)} \chi_1+\sigma_+ w^{(1)}  \chi_2+\sigma_+ w^{(1)}(1-\chi_1- \chi_2) \\
& =: w_{+,1}^{(1)}+ w_{+,2}^{(1)}+w_{+,3}^{(1)}.
\end{align*}
By combining the estimates \eqref{bd:estimate-initialization-w+1}, \eqref{bd:estimate-initialization-w+2} and \eqref{bd:estimate-initialization-w+3} we prove below for $w_{+,1}^{(1)}$, $w_{+,2}^{(1)}$ and $w_{+,3}^{(1)}$ respectively, we have
$$
\int_{\tau_+=0}^1 \| \PP_{n; +} [w^{(1)}_{+}](\tau_+)\|_{\HH^2_\nu(B_{1+\delta''^*})}^2 d\tau_+ \lesssim \nu^2|\ln \nu|^{-2}.
$$
This then implies the desired estimate \eqref{bd:estimate-initialization-result} thanks to the mean value Theorem.

\smallskip

\noindent \textbf{Step 1}. \emph{Control of $w^{(1)}_{+,1}$}. By \eqref{bd:estimate-initialization-hp2}, for all $\tau_+\in [0,1]$,
\be \label{bd:estimate-initialization-w+1}
\| w_{+,1}^{(1)}(\tau_+)\|_{H^2_{z_+}} \lesssim\nu |\ln \nu|^{-1}.
\ee

\medskip

\noindent \textbf{Step 2}. \emph{Control of $w^{(1)}_{+,2}$}. In this step we prove
\be \label{bd:estimate-initialization-w+2}
\int_{\tau_+=0}^1 \| \PP_{0; +} [w^{(1)}_{+,2}](\tau_+)\|_{H^2_{z_+}}^2 d\tau_+\lesssim \nu^2|\ln \nu|^{-2}.
\ee
To prove this estimate, our aim is to use the vectorial formulation in $(\tau_-,z_-)$ variables, so we recall $w^{(1)}=\sigma_-^{-1}w^{(1)}_-$ and write (forgetting the $|\mathbb S^3|^{-1}|$ factor)
$$
\PP_{0; +} [w^{(1)}_{+,2}](\tau_+,\zeta_+)= \zeta_+^{-3} \int_{|z_+|=\zeta_+} \sigma_+ \sigma_-^{-1}\chi_2 w^{(1)}_- dz_+ =: f_2(\tau_+,\zeta_+),
$$
where above $\chi_2=\chi_2(z_-(z_+))$ and $w^{(1)}_-=w^{(1)}_-((\tau_-(\tau_+,z_+),z_-(\tau_+,z_+)))$. Since $\chi_2$ is supported in the zone $\{|z_-|<6\delta^{*}\}$, we have that the support of the integrand above is located in the zone $\{|z_-|<6\delta^{*}\}$ and that $f_2$ is supported in the zone $\{|\zeta_+-|z_+(z_-=0)||\lesssim \delta^{*}\}$. Introducing the notation $\partial_{\zeta_+}= \zeta_+^{-1}z_+\cdot \nabla_{z_+}$, we notice that in the support of the integrand $\partial_{\zeta_+}$ and $\partial_{\zeta_+}^2$ can be expressed as combinations of derivatives up to order $1$ and $2$ respectively in $(\tau_-,z_-)$ variables thanks to Lemma \ref{lem: change var Lorentz}, i.e.
\begin{align*}
&\partial_{\zeta_+} = \varphi_1\cdot \nabla_{z_-}+\varphi_2 \partial_{\tau_-} \\
& \partial_{\zeta_+}^2 = \varphi_3\cdot \nabla_{z_-}^2+\varphi_4 \cdot \nabla_{z_-}+\varphi_5\cdot \nabla_{z_-}\partial_{\tau_-}+\varphi_6 \partial_{\tau_-}+\varphi_7 \partial_{\tau_-}^2 
\end{align*}
where $\varphi_i$ for $i=1,...,7$ is smooth in the zone $\{|z_-|<3 \delta^{*}\}$. We decompose accordingly
\begin{align*}
\partial_{\zeta_+}^2 f_2 & =\zeta_+^{-3} \int_{|z_+|=\zeta_+} \bigg[ \partial_{\zeta_+}^2\left(\sigma_+ \sigma_-^{-1}\chi_2\right) w^{(1)}_-+2\partial_{\zeta_+}\left(\sigma_+ \sigma_-^{-1}\chi_2\right) \varphi_1\cdot \nabla_{z_-} w^{(1)}_-\\
& \qquad \qquad  +2\partial_{\zeta_+}\left(\sigma_+ \sigma_-^{-1}\chi_2\right) \varphi_2 \partial_{\tau_-} w^{(1)}_- +\sigma_+ \sigma_-^{-1}\chi_2( \varphi_3\cdot \nabla_{z_-}^2+\varphi_4 \cdot \nabla_{z_-}) w_-^{(1)}\\
& \qquad \qquad \qquad +\sigma_+ \sigma_-^{-1}\chi_2(\varphi_5\cdot \nabla_{z_-}+\varphi_6)\partial_{\tau_-} w_-^{(1)}+\sigma_+ \sigma_-^{-1}\chi_2\varphi_7 \partial_{\tau_-}^2 w^{(1)}_- \Bigg] dz_+ \\
& \quad =: I+II+III+IV+V+VI.
\end{align*}
First we estimate $I$, $II$ and $IV$ by Cauchy-Schwarz on the sphere $\{|z_+|=\zeta_+\}$, then change variables to $(\tau_-,z_-)$ and finally apply \eqref{bd:estimate-initialization-hp2}, giving
\begin{align} 
\nonumber & \int_{\tau_+=0}^1 \int_{0}^\infty |I+II+IV|^2 \zeta_+^3 d\zeta_+ d\tau_+ \\
\nonumber & \lesssim  \int_{\tau_+=0}^1\int_{|\zeta_+-|z_+(z_-=0)|\lesssim \delta^{*}} \int_{|z_+|=\zeta_+, |z_-| \le 6\delta^*} \sum_{k=0}^2 |\nabla_{z_-}^k w^{(1)}_-|^2dz_+ d\zeta_+d\tau_+\\
 \label{bd:w+2-I} &\lesssim  \int_{\tilde \tau=0}^{\tilde \tau^*} \| w_-^{(1)}\|_{H^2_{z_-}(B_{4\delta^*})}^2 d\tilde \tau \ \lesssim \nu^2 |\ln \nu|^{-2}.
\end{align}
To estimate $III$, $V$ and $VI$, we claim the following inequality that estimates averages of $\partial_{\tau_-}w^{(1)}_-$ and $\partial_{\tau_-}^2w^{(1)}_-$ on the cap of the sphere $\{|z_+|=\zeta_+, \ |z_-| \le 6\delta^*\}$ by $z_-$ derivatives of $w^{(1)}_-$ and $w^{(2)}_-$ plus an admissible remainder. For any $k=0,1$ and any smooth functions $\varphi_8(z)$ and $\varphi_9(z)$ that are supported in $\{|z_-| \le 6\delta^*\}$, we claim that there holds
\begin{align} \label{bd:estimate-initialization-w+2-claim}
& \sum_{k = 0, 1}\left|\int_{|z_+|=\zeta_+} \varphi_8  \nabla^k_{z_-}\partial_{\tau_-}w^{(1)}_- dz_+ \right|^2+\left|\int_{|z_+|=\zeta_+} \varphi_9 \partial_{\tau_-}^2 w^{(1)}_- dz_+ \right|^2\\
\nonumber &  \lesssim  \int_{|z_+|=\zeta_+, \ |z_-| \le 6\delta^*}\Bigg(\sum_{k'=0}^2 |\nabla^{k'}_{z_-}w_-^{(1)}|^2+\sum_{k'=0}^1 |\nabla^{k'}_{z_-}w_-^{(2)}|^2 \\
\nonumber & \qquad \qquad +\frac{1}{\nu^4}\langle \frac{z_-}{\nu}\rangle^{-8}|w_-^{(1)}|^2+\frac{1}{\nu^2}\langle \frac{z_-}{\nu}\rangle^{-4}|\e^{(1)}_-|^4+|\e^{(1)}_-|^6\Bigg)dz_++\nu^2 |\ln \nu|^{-2}
\end{align}

We postpone the proof of \eqref{bd:estimate-initialization-w+2-claim} to the last step. By the symmetric formula to \eqref{id:def-vectorial-w+} which is
$$
w^{(1)}_-=\sigma_- w^{(1)} \quad \mbox{and} \quad w^{(2)}_-=\sqrt{1-l^2}\sigma_-^2 w^{(2)}(z)+l\partial_{z^1_-} (\sigma_- w^{(1)}(z)),
$$
we see that \eqref{eqtiltedtimeLorentzzone}, \eqref{bd:estimate-initialization-w+2-claim} and \eqref{bd:estimate-initialization-hp2} imply, by changing variables to $(\tau_-,z_-)$ and using the Hardy-type inequalities of Lemma \ref{lemcoerH0}, boundedness of $\| \e_-^{(1)}\|_{L^{16}(B_{10\delta^*})} \lesssim \nu^{\frac 34}$ from \eqref{eqSobolevesttildee+2} and symmetry, plus $\| \nu^{-2} \la \frac{z_-}\nu\ra^{-4} \|_{L^\frac 43} \lesssim \nu$, 
\begin{align} 
\nonumber & \int_{\tau_+=0}^1 \int_{0}^\infty |III+V+VI|^2 \zeta_+^3 d\zeta_+ d\tau_+ \\
\nonumber & \lesssim  \int_{\tau_+=0}^1\int_{|\zeta_+-|z_+(z_-=0)|\lesssim \delta^*} \int_{|z_+|=\zeta_+, \ |z_-|<6\delta^*} \Bigg(\sum_{k'=0}^2 |\nabla^{k'}_{z_-}w_-^{(1)}|^2+\sum_{k'=0}^1 |\nabla^{k'}_{z_-}w_-^{(2)}|^2\\
\nonumber & \qquad \qquad \qquad +\frac{1}{\nu^4}\langle \frac{z_-}{\nu}\rangle^{-8}|w_-^{(1)}|^2+|\e^{(1)}_-|^4\frac{1}{\nu^2}\langle \frac{z_-}{\nu}\rangle^{-4}+|\e^{(1)}_-|^6\Bigg)dz_+d\zeta_+d\tau_+ +\nu^2 |\ln \nu|^{-2} \\
\nonumber &\lesssim  \int_{\tilde \tau=0}^{\tilde \tau^*}\left(\| \bm w_- \|_{(\HH^2_\nu \times H^1)(B_{6\delta^*})}^2 + \nu \| \e_-^{(1)} \|_{L^{16}(B_{6\delta^*})}^4 + \| \e_-^{(1)} \|_{L^{16}(B_{6\delta^*})}^6 
\right)
d\tilde \tau+\nu^2 |\ln \nu|^{-2} \\
 \label{bd:w+2-II}  & \lesssim \nu^2 |\ln \nu|^{-2}.
\end{align}
Combining \eqref{bd:w+2-I} and \eqref{bd:w+2-II} we get $ \int_{\tau_+=0}^1 \int_{0}^\infty |\partial_{\zeta_+}^2f_2|^2  \zeta_+^3 d\zeta_+ d\tau_+\lesssim \nu^2 |\ln \nu|^{-2}$. Using that $f_2$ is supported in the zone $\{|\zeta_+-|z_+(z_-=0)||\lesssim \delta^{*}\}$, this implies $ \int_{\tau_+=0}^1 \int_{0}^\infty \| f_2\|_{H^2_{z_+}}^2 d\tau_+ \lesssim \nu^2 |\ln \nu|^{-2}$ by Sobolev embedding. This is the desired estimate \eqref{bd:estimate-initialization-w+2}.

\medskip

\noindent \textbf{Step 3}. \emph{Control of $w^{(1)}_{+,3}$}. In this step we prove
\be \label{bd:estimate-initialization-w+3}
\sum_{k=0}^2 \int_{\tau_+=0}^1 \int_{|z_+|<1+\delta''^*} |\nabla_{z_+}^k w^{(1)}_{+,3}|^2 dz_+ d\tau_+ \lesssim \nu^2 |\ln \nu|^{-2}.
\ee
We start by estimating $w^{(1)}_{+,3}$ on $\Gamma_{\tilde \tau}$, which follows from \eqref{bd:estimate-initialization-hp2} as
\be \label{bd:w+3-I}
\| (w^{(1)}_{+,3})_{|_{\Gamma_{\tilde \tau}}}\|_{H^2_{\tilde z}(B_{1+\delta'^*})}=\| ( \sigma_+ \chi_3 w^{(1)}))_{|_{\Gamma_{\tilde \tau}}}\|_{H^2_{\tilde z}(B_{1+\delta'^*})}\lesssim \nu |\ln \nu|^{-1}.
\ee
Next, we estimate $\partial_{\tilde \tau}w^{(1)}_{+,3}$ on $\Gamma_{\tilde \tau}$. On the support of $\chi_3$, we have using Lemma \ref{lemchangevariable2} and then \eqref{id:relation-w(2)-w(1)} and $\dot \nu=\nu-\alpha$,
\begin{align*}
\partial_{\tilde \tau} w^{(1)}_{+,3} = \sigma_+ \chi_3 \partial_\tau w^{(1)} & =  \sigma_+\chi_3 (1+z\cdot \nabla \mathfrak f)^{-1}[(\partial_\tau+\Lambda_z)w^{(1)}-\tilde z\cdot \nabla_{\tilde z}w^{(1)}] \\
& =  \sigma_+ \chi_3 (1+z\cdot \nabla \mathfrak f)^{-1}\left[ w^{(2)}-\tilde z\cdot \nabla_{\tilde z}w^{(1)}\right] .
\end{align*}
Hence by \eqref{bd:estimate-initialization-hp2} we deduce
\be \label{bd:w+3-II}
\| (\partial_{\tilde \tau} w^{(1)}_{+,3})_{|_{\Gamma_{\tilde \tau}}} \|_{H^1_{\tilde z}(B_{1+\delta'^*})}\lesssim \nu |\ln \nu|^{-1}.
\ee
We then estimate $\partial_{\tilde \tau}^2 w^{(1)}_{+,3}$ on $\Gamma_{\tilde \tau}$. By \eqref{eqderivformula9} it is explicitly given by
\begin{align*}
& \partial_{\tilde \tau}^2 w^{(1)}_{+,3}= \sigma_+ \chi_3 \partial_{\tilde \tau}^2 w^{(1)} \\
&= \sigma_+ \chi_3 \left((1 - \Lambda_{2, \tilde z} \frakf)^2 - |\nabla \frakf|^2  \right)^{-1}\\
& \quad \Bigg[-\left(\Delta_z - (\Lambda_{0, z} +\pa_\tau) ( \Lambda_z + \pa_\tau)\right)w^{(1)}+\left(\Delta_{\tilde z} -  \Lambda_{0, \tilde z} \Lambda_{\tilde z} \right)w^{(1)}\\
& \qquad - \left[(1 - \Lambda_{2, \tilde z} \frakf)(\Lambda_{0, \tilde z} + \Lambda_{\tilde z}) +   2 \nabla \frakf \cdot \nabla_{\tilde z}  - \Lambda_{2, \tilde z}^2 \frakf  + \Delta \frakf \right] \pa_{\tilde \tau} w^{(1)} \Bigg] \ = I+II+III.
\end{align*}
The last two terms are directly estimated by \eqref{bd:estimate-initialization-hp2} and \eqref{bd:w+3-II}:
$$
\| (II +III)_{|_{\Gamma_{\tilde \tau}}}\|_{L^2_{\tilde z}(B_{1+\delta'^*})} \lesssim \nu |\ln \nu|^{-1}.
$$
For the first term, we express it on the support of $\chi_3$, where we use the evolution equation \eqref{eqevoeext}, and that there we have $(\Lambda_0\Lambda W)_\nu(z_\pm)=O(\nu^3)$, $V = O(\nu^2)$, $I=O(\nu^3)$ and $R_{\pm}^{ext}=O(\nu |\ln \nu|^{-1})$ by \eqref{eqpointbddextRext}, \eqref{eqpointbddextI} and the estimates of modulation parameters \eqref{eqbootassump2} and \eqref{bd:estimate-initialization-w+-dotalpha},  

giving
\begin{align*}
& \left((\Lambda_{0, z} +\pa_\tau) ( \Lambda_z + \pa_\tau)-\Delta_z \right)w^{(1)} \\
& = V\varepsilon^{(1)} -\sum_\pm \sigma_\pm^{-3} \left( (\Lambda_0 \Lambda W)_{\nu, \pm a}(z_\pm) + R^{ext}_\pm(z_\pm) \right) + I + N(\e^{(1)})\\
& = O(\nu^2)w^{(1)}+O(\nu |\ln \nu|^{-1})+N(\e^{(1)}).
\end{align*}
Hence, by Sobolev embedding,\eqref{bd:estimate-initialization-hp2}, and the bound of nonlinearity \eqref{eq: nonlinearity est}, we get
$$
\| I_{|_{\Gamma_{\tilde \tau}}}\|_{L^2_{\tilde z}(B_{1+\delta'^*})} \lesssim \nu |\ln \nu|^{-1}.
$$
Combining, we have
\be \label{bd:w+3-III}
\| (\partial_{\tilde \tau}^2 w^{(1)}_{+,3})_{|_{\Gamma_{\tilde \tau}}}\|_{L^2_{\tilde z}(B_{1+\delta'^*})}\lesssim \nu |\ln \nu|^{-1}.
\ee
Since derivatives up to order $2$ of $w^{(1)}_+$ in $(\tau_+,z_+)$ variables can be expressed as linear combinations of derivatives up to order $2$ in $(\tilde \tau,\tilde z)$ variables, the estimates \eqref{bd:w+3-I}-\eqref{bd:w+3-II}-\eqref{bd:w+3-III} imply
\be \label{bd:estimate-initialization-w+3-bis}
\sum_{k=0}^2 \|  (\nabla_{z_+}^k w^{(1)}_{+,3})_{|_{\Gamma_{\tilde \tau}}}\|_{L^2_{\tilde z}(B_{1+\delta'^*})}\lesssim \nu |\ln \nu|^{-1}.
\ee
The estimate \eqref{bd:estimate-initialization-w+3} we claimed in this step the follows from \eqref{bd:estimate-initialization-w+3-bis} upon integration in time $\tilde \tau$, and then changing variables to $(\tau_+,z_+)$.

\medskip

\noindent \textbf{Step 4}. \emph{Proof of the claim \eqref{bd:estimate-initialization-w+2-claim}}. To complete the proof, there remains to prove the technical estimate \eqref{bd:estimate-initialization-w+2-claim}. To do so, we only prove the estimate for $\partial_{\tau_-}^2 w^{(1)}_-$, as it is harder and more involved than the estimate for $\partial_{\tau_-} w^{(1)}_-$ which can be proved by a similar and simpler reasoning.

Recalling that we consider the zone $|z_-| \le 6\delta^*$, the symmetric evolution equation to \eqref{eqevotbw+10} is

\begin{align}
\label{bd:estimate-initialization-w+3-expression} \partial_{\tau_-} w^{(1)}_-  & = -\Lambda_{z_-}  w^{(1)}_-+w^{(2)}_-+\Mod_-^{(1)} + \Mod_-'^{(1)} +E^{(1)}_-\\
\nonumber \partial_{\tau_-}w^{(2)}_- & =  -\Lambda_{0,z_-}  w^{(2)}_-+(\Delta+V_{\nu, -a}^{(0)})w^{(1)}_-+\Mod_-^{(2)} + \Mod_-'^{(2)} +E^{(2)}_-\\
&\nonumber +R_{-,\mathrm{other}} + V_-^{(1)} \e_-^{(1)} + N_-(\e_-^{(1)}).
\end{align}
where above $\bmMod_-, \bmMod_-'$, $\bm E_-$, $R_{-;{\rm other}}$ are all defined by applying axis-symmetry to their counterparts $\bmMod, \bmMod, \bm E,R_{+;{\rm other}}$ from \eqref{def:Mod}, \eqref{def:Mod'}, \eqref{def:error-E} and \eqref{id:def-R+,other}.
Combining these two identities gives
\begin{align*}
\partial_{\tau_-}^2 w^{(1)}_-  & = [\Lambda_{z_-}^2+(\Delta_{z_-}+V_\nu)] w^{(1)}_- -(\Lambda_{0,z_-}+\Lambda_{z_-})w^{(2)}_-\\
&+ (\pa_{\tau_-} - \Lambda_{z_-})\Mod_-^{(1)} + \Mod_-^{(2)} \\
&+ (\pa_{\tau_-} - \Lambda_{z_-}) \Mod_-'^{(1)} + \Mod_-'^{(2)}\\
& +(\partial_{\tau_-}-\Lambda_{z_-}) E^{(1)}_-+E_-^{(2)} +R^{(2)}_{-,\mathrm{other}}+V^{(1)}_-\varepsilon^{(1)}_-+N_-(\varepsilon^{(1)}_-)\\
& = I+II+II'+III
\end{align*}
where the numbering $I,II,II',III$ above refers to the lines in the right-hand side. We estimate $I$ by Cauchy-Schwarz,
\begin{align*}
& \left|\int_{|z_+|=\zeta_+} \varphi_9I dz_+ \right|^2\\
\nonumber &  \lesssim  \int_{|z_+|=\zeta_+, \ |z+l\bold e_1|<4\delta^*}\left(\sum_{k'=0}^2 |\nabla^{k'}_{z_-}w_-^{(1)}|^2+\frac{1}{\nu^4}\langle\frac{z_-}{\nu}\rangle^{-8}|w^{(1)}_-|^2+\sum_{k'=0}^1 |\nabla^{k'}_{z_-}w_-^{(2)}|^2\right) dz_+.
\end{align*}
For $II$, we notice that
\begin{align*}
    II + \ddot \a \phi_{\nu, -a}^{(1)}&= (\pa_{\tau_-} - \Lambda_{z_-}) \left[-\a \pa_{\tau_-} \phi_{\nu, -a}^{(1)} + (\l \a - c_I \nu) \phi_{\nu, -a}^{(1)} \right] - \Lambda_{z_-} (-\dot \a \phi_{\nu, -a}^{(1)})\\
    &- \pa_{\tau_-}(\a \phi_{\nu, -a}^{(2)}) + (\l \a - c_I \nu) \phi_{\nu, -a}^{(2)}.
\end{align*}
From \eqref{eqbddofphiinSobo}, the definition of $\phi_{\nu, -a}^{(2)}$ \eqref{id:psp-phi}, and the boundedness of $\dot \nu, \dot a$ from and $\ddot \nu, \ddot a$ from , we have pointwise bounds: for $k = 0, 1$, on $\{ |z_-| \le 10\delta^*\}$, 
\[ |\Lambda_{z_-}^k \phi_{\nu, -a}^{(1)}| \lesssim 1, \quad |\pa_{\tau_-} \Lambda_{z_-}^k \phi_{\nu, -a}^{(1)}| + |\pa_{\tau_-}^2 \phi_{\nu, -a}^{(1)}| \lesssim |\ln \nu|^{-1}, \quad |\pa_{\tau_-}^k \phi_{\nu, -a}^{(2)}| \lesssim |z_-|^{-2} |\ln \nu|^{-k}.  \]
With the boundedness of $\a, \l, c_I, \dot \a$, we can conclude the pointwise bound 
\begin{align*}
 \left|II+ \ddot \a \phi_{\nu, -a}^{(1)}\right| \lesssim \nu |\ln \nu|^{-1}|z_-|^{-2}.
\end{align*}
Recalling that the integration takes place on the cap of the sphere $\{|z_+|=\zeta_+, \ |z_-| \le 6\delta^*\}$ where the function $z_+\mapsto |z_-|^{-2}$ is integrable, we have
\begin{align*}
& \left|\int_{|z_+|=\zeta_+} \varphi_9(II + \ddot \a \phi_{\nu, -a}^{(1)}(z_-)) dz_+ \right|\lesssim \nu |\ln \nu|^{-1}.
\end{align*}
The term $\ddot \phi_{\nu, -a}^{(1)}$ can be integrated by parts exactly as we did for the term $III_4$ \eqref{bd:projection-low-main-techIII} in the proof of Lemma \ref{lem:initialization-main-radiation}, producing 
\begin{align*}
& \left|\int_{|z_+|=\zeta_+} \varphi_9 (\ddot \a\phi_{\nu, -a}^{(1)}(z_-)) dz_+ \right|\lesssim \nu |\ln \nu|^{-1}.
\end{align*}
The bound of $II'$ follows similarly. 

Finally, we turn to $III$ and estimate each term pointwisely. We will use the boundedness of $\dot \nu, \a, a, \dot a, \beta$ from the bootstrap assumptions Definition \ref{def: trapped regime} and Lemma \ref{lem: basic est boot} (1), of $\ddot \nu, \dot \a, \ddot a, \dot \beta$ from \eqref{bd:estimate-initialization-w+-dotalpha-II} without extra citing. Using \eqref{def:error-E} and \eqref{id:def-R+,other}, the pointwise bound \eqref{id:def-tildeI}, and recalling that $R^{(1)}=R'^{(1)} = \tilde R_-^{(1)}= 0$ by Proposition \ref{pr:PSP}, Proposition \ref{pr:PSP2} and Lemma \ref{lem:correction-interaction}, we compute:
\begin{align*}
  & \left( (\partial_{\tau_-}-\Lambda_{z_-})E^{(1)}_-+E^{(2)}_- \right)(z_-)= \left( (\partial_{\tau_+}-\Lambda_{z_+})E^{(1)}+E^{(2)} \right)(z_+) \\
   =& (\pa_{\tau_+} - \Lambda_{z_+}) (-\partial_{\tau_+}(\nu \tilde \phi_{+; \nu, a}^{(1)})) - \pa_{\tau_+} (\nu\tilde \phi_{+; \nu, a}^{(2)}) + \a R^{(2)} + \beta R'^{(2)} + \nu \tilde R_+^{(2)} \\
   +& \left( I_+ - \nu \left(\frac{6(1-l^4)}{l^2} + 3c_{*2} (z_+^1-a) \right) (W_{\nu, a})^2 \right) \\ 
   =& O\left( \frac{\nu}{|\ln \nu|}(1 + |\ln(|z_-| + \nu)|) + \nu|\ln \nu|^2 \left\langle \frac{z_-}{\nu} \right\rangle^{-2} \right). 
\end{align*}
From \eqref{bd:pointwise-Rext-} and by the reflection symmetry in $z_1$,
\[ R_{-;{\rm other}}^{(2)} = O(\nu|\ln \nu|^{-1}).  \]
Lastly,  $V^{(1)}_-\varepsilon_-^{(1)}+N_-(\varepsilon_-^{(1)})$ can be bounded pointwisely using \eqref{eqestV_+(1)} and definition of $N_+(\e_+^{(1)})$ \eqref{def:N+e+} that 
\[ |V^{(1)}_-\varepsilon_-^{(1)}+N_-(\varepsilon_-^{(1)})| \lesssim  \left\la \frac{z_-}{\nu} \right\ra^{-2} |\e_-^{(1)}|+ \nu^{-1} \left\la \frac{z_-}{\nu} \right\ra^{-2} |\e_-^{(1)}|^2 + |\e_-^{(1)}|^3. \]
Further noticing that $\left\la \frac{z_-}{\nu} \right\ra^{-2} |\e_-^{(1)}| \lesssim \nu^{-1} \left\la \frac{z_-}{\nu} \right\ra^{-2} |\e_-^{(1)}|^2 + \nu \left\la \frac{z_-}{\nu} \right\ra^{-2}$, we combine these bounds to get 

$$
III = O\left(\frac{\nu}{|\ln \nu|}(1 + |\ln(|z_-| + \nu)|)+ \nu |\ln \nu|^2\langle \frac{z_-}{\nu}\rangle^{-2}+|w^{(1)}_-| \frac{1}{\nu^2} \langle\frac{z_-}{\nu}\rangle^{-4}+|\e^{(1)}_-|^2\frac{1}{\nu}\langle \frac{z_-}{\nu}\rangle^{-2}+|\e^{(1)}_-|^3\right).
$$
With the integrability $\int_{|z_+| = \zeta_+} \varphi_9( 1 + |z_-|^{-1}) dz_+ = O(1)$, we have
\begin{align*}
 \left|\int_{|z_+|=\zeta_+} \varphi_9 V dz_+ \right|^2\lesssim \frac{\nu^2}{|\ln \nu|^2}+\int_{|z_+|=\zeta_+, \ |z_-|<6\delta^*}\left(|w^{(1)}_-|^2\frac{1}{\nu^4}\langle \frac{z_-}{\nu}\rangle^{-8}+ |\e^{(1)}_-|^4\frac{1}{\nu^2}\langle \frac{z_-}{\nu}\rangle^{-4}+|\e^{(1)}_-|^6\right)dz_+.
\end{align*}
Combining the above inequalities shows the desired estimate \eqref{bd:estimate-initialization-w+2-claim} for $ \partial_{\tau_-}^2 w^{(1)}_-$. As for the estimate for $ \partial_{\tau_-} w^{(1)}_-$ in \eqref{bd:estimate-initialization-w+2-claim}, it is actually simpler as it can be proved directly from \eqref{bd:estimate-initialization-w+3-expression}. This ends the proof of the claim.

\end{proof}

\subsection{Comparison estimates for modified variables}\label{subsec:estimates-modified-variables}

In this subsection, we consider the variable $\tbw_+, \tbe_+$ used for low-frequency evolution. 
We will bound the distance between $\tbw_+$ and $\bm w_+$ in low frequency, so as to initialize $\tbw_{low;+}$ and to improve the  bound of $\PP_{\le L;+}\bm w_+$ through bootstrapping $\tbw_{low;+}$. We also obtain rougher bounds for $\e_+^{(1)}, \tbw_+$ to control the source terms in Section \ref{sec13.1}.

As preparation, we prove the pointwise estimates for the averaged modulation parameter $\bar \nu_+$ from \eqref{eqdefbarnu+}. 
\begin{lemma}\label{lem:deriv est bar nu+} Assume $\nu_+ \in C^\infty([\tilde \tau_0, \tilde \tau_1])$, then $\bar \nu_+ \in C^\infty( [\tilde \tau_0, \tilde \tau_1 - c_* - \delta^*] \times \RR^4)$ with $c_* > 0$ from \eqref{eqdefclow*} satisfying that
    for $N\ge 0$ and $M \ge 1$,
    \begin{align}
      |\pa_{\tau_+}^N \bar \nu_+| &\lesssim ( \sfd(|z_-|))^{-2(N-n)}\sup_{\tau_+' \in [\tau_+ + c_* - \delta^*, \tau_+ + c_* + \delta^*]} \left| \frac{d^n}{d\tau_+^n}\nu_+(\tau_+')\right|,\quad \forall\,\, 0 \le n \le N;  \label{id:deriv est bar nu+1} \\
      |\nabla_{z_+}^M \pa_{\tau_+}^N \bar \nu_+| &\lesssim \mathbbm{1}_{B_{2\delta^*}}(z_-)|z_-|^{-2(N-n)-M} \sup_{\tau_+' \in [\tau_+ + c_* - \delta^*, \tau_+ + c_* + \delta^*]} \left| \frac{d^n}{d\tau_+^n}\nu_+(\tau_+')\right|,\quad \forall\,\, 0 \le n \le N+1. \label{id:deriv est bar nu+2}
    \end{align}
\end{lemma}
\begin{proof} The smoothness of $\bar \nu_+$ follows from the smoothness of $z_+ \mapsto z_-$ and $z_- \mapsto \sfd(|z_-|)^2$, and that $c_* - \delta^* \ge 0$. 
An elementary computation implies 
\be \left|\nabla_{z_+}^m \pa_{\tau_+}^n (\rho_{\sfd(|z_-|)^2}(\tau_+))\right| \lesssim_{m, n} \mathbbm{1}_{B_{\sfd(z_-)^2}}(\tau_+) \sfd(|z_-|)^{-2n-m-2},\quad \forall\,\, n, m\ge 0. \label{eqnu+derivcompute} \ee

  Therefore, for $0 \le n \le N$ and $M \ge 0$, we can verify  \eqref{id:deriv est bar nu+1} and \eqref{id:deriv est bar nu+2} by distributing the $\pa_{\tau_+}$ derivatives between the convolution 
  \bee
   \nabla_{z_+}^M \pa_{\tau_+}^N \bar \nu_+ = \left( \nu_+^{(n)} * \nabla_{z_+}^M \pa_{\tau_+}^{N-n} \left(\rho_{\sfd(|z_-|)^2} \right) \right) (\tau_+ +c_*)
  \eee
  and applying \eqref{eqnu+derivcompute}. Note that for \eqref{id:deriv est bar nu+2} we also exploited that $\nabla \sfd(z_-) = 0$ for $|z_-| \ge \delta^*$, and that $\sfd(z_-) \sim |z_-|$ as $|z_-| \le \delta^*$. 
  
For $n = N+1$ in \eqref{id:deriv est bar nu+2}, we exploit the second formulation in \eqref{eqdefbarnu+} to compute 
\begin{align*}
    \nabla_{z_+}^M \pa_{\tau_+}^N \bar \nu_+ &= \nabla_{z_+}^{M-1} \int_{\RR} \nabla_{z_+}  \left[\nu_+^{(N)}(\tau_+ + c_* - \sfd(|z_-|)^2 \mu) \right]\rho(\mu) d\mu \\
    &= \nabla_{z_+}^{M-1} \left[ -\nabla_{z_+}(\sfd(|z_-|)^2) \int_{\RR} \nu_+^{(N+1)}(\tau_+ + c_* - \sfd(|z_-|)^2 \mu)\mu \rho(\mu) d\mu \right] \\
    &=  \nabla_{z_+}^{M-1} \left[ -\nabla_{z_+} (\sfd(|z_-|)^2)  \left(\nu_+^{(N+1)} * (\cdot)\rho_{\sfd(|z_-|)^2}(\cdot) \right)(\tau_+ + c_*) \right],
\end{align*}
which similarly implies \eqref{id:deriv est bar nu+2} using \eqref{eqnu+derivcompute}.
\end{proof}

Denote the radial coordinate for $z_\pm$as 
\be \zeta_\pm = |z_\pm|. \ee
Recall $\zeta^* = \frac{2l}{1+l^2}$ from \eqref{eqdefzeta*}.  We also have
    \be z_\pm \big|_{z_\mp = 0} = \mp \zeta^* \vec e_1, \quad \zeta_\pm\big|_{z_\mp = 0} = \zeta^*. \ee 
\begin{lemma} \label{lemadditionalcompute} Define the $z_-$-derivative on fixed $\tau_+$-slice as 
\be \mathring \nabla_{z_-} := \frac{\pa z_+}{\pa z_-} \nabla_{z_+},
\ee  
and correspondingly 
\[ \mathring \Lambda_{k, z_-} := (2-k) + z_- \cdot \mathring \nabla_{z_-},\quad \mathring \Delta_{z_-} := \mathring \nabla_{z_-} \cdot \mathring \nabla_{z_-},\quad \mathring \pa_{z_-^1} =   \frac{\pa z_+}{\pa z_-^1} \cdot \nabla_{z_+}. \]
Then 
    \begin{align}
    (\Delta_{z_+} - \Lambda_{0, z_+} \Lambda_{z_+}) \circ (\sigma_+ \sigma_-^{-1}) = \sigma_+^3 \sigma_-^{-3}  (\mathring \Delta_{z_-} - \mathring \Lambda_{0, z_-} \mathring \Lambda_{z_-}) \label{eqmathringderivativechange} \\
     \Lambda_{2, z_+} = -\zeta^* \sigma_+^2 \sigma_-^{-2} \mathring \pa_{z_-^1} + \mathfrak{r}(z_-) \cdot \mathring \nabla_{z_-},\quad {\rm on}\,\,\{ |z_-| \le \zeta^* / 2  \},\label{eqmathringderivativechange2}
    \end{align} 
    where $|\nabla_{z_-}^k \mathfrak{r}| \lesssim |z_-|^{1-k}$ for all $k \ge 0$ on $\{ |z_-| \le \zeta^* / 2 \}$.
\end{lemma}
\begin{proof}
    The identity \eqref{eqmathringderivativechange} follows directly from \eqref{eqderivformula4}-\eqref{eqderivformula41} on $\tau_+$-independent spatial function $f = f(z_+)$. For \eqref{eqmathringderivativechange2}, we compute $\frac{\pa z}{\pa z_\pm} = \begin{pmatrix}
        \sigma_\pm^2 &  \mp \kappa \sigma_\pm (z')^\top \\ 0 & \sigma_\pm I_3
    \end{pmatrix} $ and hence 
    \be \frac{\pa z_-}{\pa z_+} = \left( \frac{\pa z}{\pa z_-} \right)^{-1}\frac{\pa z}{\pa z_+} = \begin{pmatrix}
         \sigma_+^2\sigma_-^{-2} & -2\kappa \sigma_+ \sigma_-^{-2} (z')^\top \\ 0  & \sigma_+ \sigma_-^{-1} I_3
    \end{pmatrix}
    \ee 
    The non-degeneracy of this matrix implies that
    $|\zeta_+ - \zeta^*| \le |z_+ + \zeta^* \vec e_1| \sim |z_-|$. Further using  $z' = \sigma_\pm z_\pm'$, we compute
    \be 
      \pa_{\zeta_+} = \frac{z_+}{\zeta_+} \cdot \left( \frac{\pa z_-}{\pa z_+} \nabla_{z_-} \right) = \frac{-\zeta^* \vec e_1 + (z_+ + \zeta^* \vec e_1)}{\zeta^* + (\zeta_+ - \zeta^*)} \cdot \begin{pmatrix}
          \sigma_+^2 \sigma_-^{-2} \mathring \pa_{z_-^1} - 2 \kappa \sigma_+ \sigma_-^{-2} z_-' \cdot \mathring\pa_{z_-'} \\ \sigma_+ \sigma_-^{-1}\mathring \pa_{z_-'}
      \end{pmatrix}
    \ee 
    This easily implies \eqref{eqmathringderivativechange2} thanks to that $\zeta_+ \sim 1$ on $\{ |z_-| \le \zeta^* / 2 \}$ avoiding the singularity at $\zeta_+ = 0$. 
\end{proof}

Lastly, the following lemma estimates functions localized near $|z_-| = 0$ after $\PP_{\le L;+}$ low frequency projection.

\begin{lemma} \label{lemlowfreqabstractest}Let $L \ge 1$. 
\mbox{}
\begin{enumerate}
    \item Pointwise estimate: For $f = f(z_+)$ satisfying $|f| \le |z_+ + \zeta^* \vec e_1|^{-k}$ with $k \ge 0$, we have
    \be
    | (\PP_{\le L; +} f)(\zeta_+)| \lesssim_{k, L} \begin{cases}
        1 & k = 0, 1, 2; \\
    \left|\ln |\zeta_+ - \zeta_+^*|\right| & k = 3; \\
    |\zeta_+ - \zeta_+^*|^{-(k-3)} & k \ge 4.
    \end{cases} \label{eqpointestPPL+1}
    \ee
    Besides, assuming $f$ satisfies for some $\nu \in (0, 1)$, $K \ge 4$, 
    \be  |f| \le (\nu + |z_+ + \zeta^* \vec e_1|)^{-(K-2)} |z_+ + \zeta^* \vec e_1|^{-2}, \label{eqbddcondKnu}
    \ee
    then 
    \be 
    | (\PP_{\le L; +} f)(\zeta_+)| \lesssim_{K, L} (\nu + |\zeta_+ - \zeta_+^*|)^{-(K - 3)} \label{eqpointestPPL+2}
    \ee 
    where the constant is independent of $\nu$. 
    \item $L^2$ estimate: 
    \begin{align}
    \| \PP_{\le L; +} f \|_{L^2(B_2)} &\lesssim_{L} 1, \quad {\rm if}\,\, |f| \le |z_+ + \zeta^* \vec e_1|^{-k} \,\, {\rm for}\,\,0 \le k \le 2. \label{eqL2estPPL+1}\\
        \| \PP_{\le L; +} f \|_{L^2(\RR^4)} &\lesssim_{L} 1, \quad {\rm if}\,\, |f| \le |z_+ + \zeta^* \vec e_1|^{-3}. \label{eqL2estPPL+11}\\
    \| \PP_{\le L; +} f \|_{L^2(\RR^4)} &\lesssim_{K, L} \nu^{-(K - \frac 7 2)},\quad {\rm if}\,\,f \,\,{\rm satisfies}\,\,\eqref{eqbddcondKnu}\,\,{\rm with}\,\,\nu \in (0, 1),\,\,K \ge 4 .  \label{eqL2estPPL+2}
    \end{align}
    \item $L^2$ bilinear estimate: for $g, h \in L^2(B_2)$ and $f := |h|^2$ satisfies  \eqref{eqbddcondKnu} with $\nu \in (0, 1)$, $K \ge 4$, we then have 
    \be
       \| \PP_{\le L; +} (gh) \|_{L^2(B_1 - B_{10\delta^*})} \lesssim_{K, L} \nu^{-\frac{K-3}{2}} \| g \|_{L^2(B_1 - B_{10\delta^*})} \label{eqL2estPPL+3}
    \ee
\end{enumerate}
\end{lemma}
\begin{proof} (1) 
    To begin with, we notice that
    \[ \zeta_+ - \zeta^* = \sqrt{((z_+^1 + \zeta^*) - \zeta^*)^2 + |z_+'|^2} - \zeta^* = -\zeta^* (z_+^1 + \zeta^*) + O(|z_+ + \zeta^* \vec e_1|^2) \]
    and $|z_+ + \zeta^* \vec e_1| \sim |z_-|$
    we can estimate that
    \be 
      |z_-| \sim |\zeta_+ - \zeta^*| + |z_-'|,\quad {\rm for}\,\,|z_-| \le \epsilon_0 \label{eqequivz-zeta+zeta*}
    \ee 
    for some $\epsilon_0 \ll 1$ depending only on $l$. 
    Since $f$ is uniformly bounded away from $z_0 = 0$ and the pointwise bounds follow easily, it suffices to prove \eqref{eqpointestPPL+1} and \eqref{eqpointestPPL+2} assuming $\supp f \subset \{ |z_-| \le \epsilon_0\}$. With $\epsilon_0$ small enough, we can parameterize $\{ |z_+| = \zeta_+ \} \cap \{ |z_-| \le \epsilon_0\}$ by $z_-'$, which implies that 
    \be  |(\PP_{\le L;+} f)(\zeta_+)| \lesssim_L \| f \|_{L^1(\zeta_+ \SS^3)} \lesssim \int_{|z_-'| \le \epsilon_0} |f(z_-^1(\zeta_+, z_-'), z_-')| dz_-'. \label{eqz-'parafint} \ee 
    And the pointwise estimates now follow from elementary computations using \eqref{eqz-'parafint} and \eqref{eqequivz-zeta+zeta*}. For instance, we prove \eqref{eqpointestPPL+2}
    \begin{align*}
      &|(\PP_{\le L;+} f)(\zeta_+)| \lesssim_L \int_{|z_-'| \le \epsilon_0} (\nu + |\zeta_+ - \zeta^*| + |z_-'|)^{-(K-2)} ( |\zeta_+ - \zeta^*| + |z_-'|)^{-2} dz_-' \\
     \lesssim& \begin{cases}
         \int_0^\nu \frac{t^2 dt}{\nu^{K-2} t^{2}} + \int_{\nu}^\infty \frac{t^2  dt}{t^K}  \lesssim \nu^{-(K-3)} & |\zeta_+ - \zeta^*| \le \nu \\
         \int_0^{|\zeta_+ - \zeta^*|} \frac{t^2 dt}{|\zeta_+ - \zeta^*|^K} + \int_{|\zeta_+ - \zeta^*|}^\infty \frac{t^2  dt}{t^K}  \lesssim |\zeta_+ - \zeta^*|^{-(K-3)} & |\zeta_+ - \zeta^*| \ge \nu
     \end{cases} 
    \end{align*}

    (2) The $L^2$ estimates \eqref{eqL2estPPL+1}-\eqref{eqL2estPPL+2} follow immediately from the pointwise bounds \eqref{eqpointestPPL+1} and \eqref{eqpointestPPL+2}.
    
    (3) We compute that
    \[ \begin{split}   & \| \PP_{\le L; +} (gh) \|_{L^2(B_1 - B_{10\delta^*})} \lesssim_L \left\| \| gh \|_{L^1(\zeta_+ \SS^3)} \right\|_{L^2([10\delta^*, 1])}  \\
    \le& \left\| \| h  \|_{L^2(\zeta_+ \SS^3)} \| g \|_{L^2(\zeta_+ \SS^3)} \right\|_{L^2([10\delta^*, 1])} \le \| f \|_{L^\infty( [10\delta^*, 1], L^1(\zeta_+ \SS^3))}^\frac 12  \| g \|_{L^2(B_1 - B_{10\delta^*})}.
    \end{split}  \] 
    Therefore \eqref{eqL2estPPL+3} follows from \eqref{eqpointestPPL+2}. 
\end{proof}

Finally, we are in place to prove the first main result of this subsection. 

\begin{corollary}\label{coro:low-freq-initial-est}

Assume the trapped regime of Definition \ref{def: trapped regime}, and further assume that $\tilde \tau_1 \ge \tilde \tau_0 + \tilde \tau^*$ with $\tilde \tau^*$ from \eqref{eq:def tilde tau* Lorentz}. With $\tau_{+, 0}$ from Lemma \ref{lem:initialization-1}, there holds
\be  \label{bd:estimate-initialization-result-2}
\| \PP_{\le L; +} [\tilde{\bm w}_+(\tau_{+,0})] \|_{(\HH_{\nu_+(\tau_{+,0})}^2\times H^1) (B_{1+\delta''^*})}\lesssim \nu_+(\tau_{+,0}) |\ln \nu_+(\tau_{+,0})|^{-1}.
\ee

\end{corollary}

\begin{remark}\label{rmk:low-freq-initial-est}
    Under the assumptions above, we can initialize $\tbw_{low;+}$ on $\tau_{+, 0}$ as 
    \[\tbw_{low;+}(\tau_{+,0}) := \tilde \chi \PP_{\le L;+}\tbw_+(\tau_{+,0}), \]
    with  $\tilde \chi$ defined as \eqref{eq:def tilde chi}
    In particular,
    \[ \tbw_{low;+}(\tau_{+,0}) \big|_{B_1} = \PP_{\le L;+}\tbw_+(\tau_{+,0}) \big|_{B_1}. \] 
    Moreover, \eqref{bd:estimate-initialization-result-2} implies the initial smallness of $\tbw_{low;+}$ 
    \be 
\| \PP_{\le L;+} \tbw_{low;+}(\tau_{+,0}) \|_{(\HH_{\nu_+(\tau_{+,0})}^2\times H^1) (\RR^4)}\lesssim \nu_+(\tau_{+,0}) |\ln \nu_+(\tau_{+,0})|^{-1}.\label{eqinitialsmallnessonflat}
\ee 
\end{remark}

\begin{proof}

\textbf{Step 1}. \emph{Estimate for $\tilde w^{(1)}_+$}. To begin with, we recall \eqref{eqequivalenceHH2norm} to relate the $\HH_\nu^2$ norm with $H^2$ norm and the local $L^2$ bound. In particular, for $f$ supported in $\{|z_+| \ge \nu\}$, we have $\| f \|_{\HH_\nu^2(\RR^4)} \sim \| f \|_{H^2(\RR^4)}$. 

We recall that $\tilde w^{(1)}_+$ is given by \eqref{id:formula-tilde-w1+}, and $\bm Q_j$ from Lemma \ref{lem:initialization-main-radiation}, so that at time $\tau_+$ we have by  \eqref{bd:estimate-initialization-result} and \eqref{bd:estimate-initialization-w+-leading-radiation}:
\begin{align*}
& \PP_{n; +} (\tilde w^{(1)}_+ - w^{(1)}_+)  \\
=& \PP_{n; +}\Bigg[ (W_{\nu, a}-W_{\nu_+, a_+})\chi_{\rm out} + (\nu - \bar \nu_+) \tilde \phi_{+; \nu_+, a_+}^{(1)} \\
&\quad \quad + \sigma_+\sigma_-^{-1} \chi_{\rm out} (z_-)\left(W_{\nu, -a} -(W_{\bnu_+, -\tilde a_+} + \zeta^* \dot \bnu_+ (y_1 \Lambda W)_{\bnu_+, -\tilde a_+}\chi_{\delta^*}) \right)(z_-) + \sum_{j = 1}^3 Q_j^{(1)} \Bigg] \\
= &I+II+III+III' + III'' + O_{\HH_{\nu_+(\tau_{+,0})}^2}(\nu |\ln \nu|^{-1})
\end{align*}
where we bound the terms $\PP_{n; +}Q_j$ through Lemma \ref{lem:initialization-main-radiation}, and the residual terms are
\begin{align*}
&I=\PP_{n; +} \left[W_{\nu, a}-W_{\nu_+, a_+}\right]\chi_{\rm out}, \quad II=\PP_{n; +} [(\nu-\bar \nu_+)\tilde \phi_{+; \nu_+, a_+}^{(1)}],\\
&III=\PP_{n; +}\left[\sigma_+\sigma_-^{-1}\chi_{\rm out} (z_-)\left(W_{\nu, -\tilde a_+}(z_-)-W_{\bnu_+, -\tilde a_+}(z_-)\right)\right],\\
&III'=\PP_{n; +}\left[\sigma_+\sigma_-^{-1}\chi_{\rm out} (z_-)\left(W_{\nu, -a}(z_-)-W_{\nu, -\tilde a_+}(z_-)\right)\right],\\
&III''=\PP_{n; +}\left[\sigma_+\sigma_-^{-1} \zeta^* (\chi_{\rm out} \dot \bnu_+ (y_1 \Lambda W)_{\bnu_+, -\tilde a_+}\chi_{\delta^*})(z_-)\right],
\end{align*}
remain to be estimated. For the first term, we use that $\nu_+=\nu, a_+ = a$ on the set $\{|z_+|<10\delta^*\}$, and that $\partial_{\nu}W_{\nu, a}=-\nu^{-1}(\Lambda W)_{\nu, a}, \pa_a W_{\nu, a} = -\nu^{-1}(\pa_1 W)_{\nu, a} $, so we can write it as
\begin{align}
I &=\PP_{n; +} \left[ (1-\chi_{5\delta^*}(z_+))(W_{\nu, a}-W_{\nu_+, a_+})\right] \nonumber \\
&=\PP_{n; +} \left[ (1-\chi_{5\delta^*}(z_+))\left( \int_{\nu(\tilde \tau(\tau_+, z_+))}^{\nu_+(\tau_+)} \tilde \nu^{-1}(\Lambda W)_{\tilde \nu, a}(z_+)d\tilde \nu + \int_{a(\tilde \tau(\tau_+, z_+))}^{a_+(\tau_+)} \nu_+^{-1}(\pa_1 W)_{\nu_+, \tilde a}(z_+)d\tilde a \right)\right].\label{eqexpandIcoro12}
\end{align}
Using that $(\Lambda W)_{\tilde \nu, a}=O(\nu_+), (\pa_1 W)_{\nu_+, \tilde a} = O(\nu_+^2)$ on the support of $1-\chi_{5\delta^*}(z_+)$, and that $\nu-\nu_+=O(\nu |\ln \nu|^{-1})$ because $|\dot \nu |\lesssim \nu |\ln \nu|^{-1}$ and $|\tilde \tau - \tau_+| \lesssim 1$ for $|z_+| \le 1+2\delta^*$, we have $|\left[W_{\nu, a}-W_{\nu_+, a_+}\right]\chi_{\rm out}|\lesssim \nu |\ln \nu|^{-1})\mathbbm{1}_{B_{1+2\delta^*}}(z_+)$. Derivatives can be estimated similarly by further using that  $\ddot \nu=O(\nu |\ln \nu|^{-1})$ from \eqref{bd:estimate-initialization-w+-dotalpha-II}. Therefore,
$$
\| I \|_{\HH_{\nu_+}^2(B_{1+\delta''^*})} \sim \| I \|_{H^2_{z_+}}\lesssim\nu |\ln \nu|^{-1}.
$$
For the second term, we notice that $\tilde \phi_{+;\nu_+,a_+}^{(1)}$ has support inside $\{|z_+|\leq  \delta^{*}\}$ and satisfies $\| \tilde \phi_{+;\nu_+,a_+}^{(1)}\|_{H^2}\lesssim 1$ from \eqref{eqbddofphiinSobo}. On its support, both $\nu$ and $\bar \nu_+$ depend only on $\tau_+$ but not on $z_+$ and satisfy 
\be |\nu-\bar \nu_+|= \left|  \int_\RR \left(\nu_+(\tau_+ + c_* - \sfd(|z_+|)^2 \mu) - \nu_+(\tau_+) \right) \rho(\mu) d\mu\right| \lesssim \nu |\ln \nu|^{-1}, \quad {\rm as}\,\,|z_+|\le 2\delta^*. \label{eq: nu bar nu+ bound} \ee 
Hence
$$
\| II \|_{\HH_{\nu_+}^2(B_{1+\delta''^*})} \sim  \| II \|_{H^2_{z_+}}=|\nu-\bar \nu_+|\| \PP_{n; +} \tilde \phi^{(1)}\|_{H^2_{z_+}}\lesssim  \nu |\ln \nu|^{-1}.
$$

For the third term, using \eqref{eq: nu bar nu+ bound}, we can control the local $L^2$ norm (as required by \eqref{eqequivalenceHH2norm}) by
\[ \nu^{-2} \| III \|_{L^2(B_\nu)} \lesssim  \| W_{\nu, -\tilde a_+}(z_-)-W_{\bnu_+, -\tilde a_+}(z_-)\|_{L^\infty(B_\nu)} \lesssim  |\nu - \bar \nu_+| \lesssim \nu |\ln \nu|^{-1}. \]
Now we bound the $H^2$ norm through pointwise estimate and Lemma \ref{lemlowfreqabstractest}. Denote $\tilde \chi_{\rm out}(z_-) := \sigma_+\sigma_-^{-1}\chi_{\rm out} (z_-)$, we have 
\[
III = \PP_{n;+} \int_{\tilde \nu=\nu}^{\bar \nu_+}\tilde \chi_{\rm out}(z_-)\tilde \nu^{-1}(\Lambda W)_{\tilde \nu, -\tilde a_+}(z_-) d\tilde \nu. 
\]
Hence we compute the second order derivative of $III$ with $i,j\in \{1,...,4\}$,
\begin{align*}
& \partial_{z^i_+}\partial_{z^j_+}\left( \int_{\tilde \nu=\nu}^{\bar \nu_+}\tilde \chi_{\rm out}(z_-)\tilde \nu^{-1}(\Lambda W)_{\tilde \nu, -\tilde a_+}(z_-) d\tilde \nu \right) \\
&= -( \partial_{z^i_+}\partial_{z^j_+} \nu )\tilde \chi_{\rm out}(z_-) \nu^{-1}(\Lambda W)_{\nu, -\tilde a_+}(z_-)-\sum_{(m,n)\in \{(i,j),(j,i)\}}( \partial_{z^m_+} \nu )\partial_{z^n_+}\left(\tilde \chi_{\rm out}(z_-) \nu^{-1}(\Lambda W)_{\nu, -\tilde a_+}(z_-)\right)\\
& + \int_{\tilde \nu=\nu}^{\bar \nu_+} \partial_{z^i_+} \partial_{z^j_+}\left(\tilde \chi_{\rm out}(z_-)\tilde \nu^{-1}(\Lambda W)_{\tilde \nu, -\tilde a_+}(z_-) \right)d\tilde \nu +\mbox{similar terms}
\end{align*}

where $\mbox{similar terms}$ gathers terms obtained when derivatives fall on $\bar \nu_+$ which can be estimated exactly as the first two terms above through Lemma \ref{lem:deriv est bar nu+}.
Using that $|\nabla_{z_+}^k \nu|\lesssim \nu |\ln \nu|^{-1}$ for $k=1,2$ by \eqref{bd:estimate-initialization-w+-dotalpha-II} and $|\nabla^k_{z_+}( \sigma_+\sigma_-^{-1} \nu^{-1}\Lambda W_{ \nu}(z_-))|\lesssim \nu^{-2-k} \langle z_-/\nu\rangle^{-2-k}$ for $k=0,1,2$, we infer the pointwise bound
\begin{align*}
& \left|  \partial_{z^i_+}\partial_{z^j_+}\left( \int_{\tilde \nu=\nu}^{\bar \nu_+}\tilde \chi_{\rm out}(z_-)\tilde \nu^{-1}(\Lambda W)_{\tilde \nu, -\tilde a_+}(z_-) d\tilde \nu \right)\right| \\
 \lesssim & \mathbbm{1}_{B_{1+2\delta^*}}(z_-) \left( |\ln \nu|^{-1} \nu^{-1} \langle \frac{z_-}{\nu}\rangle^{-2}+ |\ln \nu|^{-1} \nu^{-2} \langle \frac{z_-}{\nu}\rangle^{-3}+|\nu-\bar \nu_+ |\nu^{-4} \langle \frac{z_-}{\nu}\rangle^{-4} \tilde \nu  \right)\\
 \lesssim & \mathbbm{1}_{B_{2}}(z_+) \nu |\ln \nu|^{-1} (\nu + |z_-|)^{-3}.
 \end{align*}
where we used $|\bar \nu_+-\nu|\lesssim |z_-| \nu|\ln \nu|^{-1}$ for the last term from \eqref{eq: match bar nu pm} and Lemma \ref{lem:deriv est bar nu+}, and \eqref{eq:def chipm 2} for the support. Hence with this pointwise bound, applying \eqref{eqL2estPPL+2} from Lemma \ref{lemlowfreqabstractest}, we find 
\[ 
  \| III \|_{H^2_{z_+}(B_{1+\delta''^*})} \lesssim \| III  \|_{\dot H^2_{z_+}(B_{1+\delta''^*})} \lesssim \nu |\ln \nu|^{-1}, 
\]
so that we can conclude by \eqref{eqequivalenceHH2norm} that
\[  \| III \|_{\HH_{\nu_+}^2(B_{1+\delta''^*})} \lesssim  \nu |\ln \nu|^{-1}.  \] 

The term $III', III''$ can be estimated very similarly through pointwise estimates. For $III'$, the pointwise bound of second-order derivative is
\begin{align*}
 & \left| \nabla_{z_+}^2\left( \tilde \chi_{\rm out}(z_-) \left(W_{\nu, -a}(z_-)-W_{\nu, -\tilde a_+}(z_-)\right) \right) \right| \\
  \lesssim &|\nabla_{z_+}^2 a| \left|  \tilde \chi_{\rm out}(z_-) \nu^{-1} (\pa_1 W)_{\nu, -a}(z_-)  \right| + |\nabla_{z_+} a|  \left| \nabla_{z_+} ( \tilde \chi_{\rm out}(z_-) \nu^{-1} (\pa_1 W)_{\nu, -a}(z_-) ) \right| \\
  + &\left| \int_{-a}^{-\tilde a_+} \nabla_{z_+}^2 \left( \tilde \chi_{\rm out}(z_-) \nu^{-1} (\pa_1 W)_{\nu, -\tilde a}(z_-) \right) d\tilde a \right| \\
  \lesssim &\mathbbm{1}_{B_2}(z_+) \left[ |\ddot a| \nu (\nu + |z_-|)^{-3} + |\dot a| \nu (\nu + |z_-|)^{-4} + |a| \nu (\nu + |z_-|)^{-5} \right]  \\
  \lesssim& \mathbbm{1}_{B_2}(z_+) \left[ \nu^2|\ln \nu|^{-1} (\nu + |z_-|)^{-3} +  \nu^3 |\ln \nu| (\nu + |z_-|)^{-4} + \nu^3 |\ln \nu|^2 (\nu + |z_-|)^{-5} \right], \\ 
\end{align*}
so that using \eqref{eqL2estPPL+2}-\eqref{eqL2estPPL+3}, we can finally obtain
\[  \| III' \|_{\HH_{\nu_+}^2(B_{1+\delta''^*})} \lesssim \nu^2 |\ln \nu|^{-1} + \nu^{3-\frac 12} |\ln \nu| + \nu^{3-\frac 32} |\ln \nu|^2 \ll \nu | \ln \nu|^{-1}. \] 
For $III''$, using $|\nabla_{z_+}^k (y_1\Lambda W)_\nu| \lesssim (\nu + |z_-|)^{-1-k}$ and $|\nabla^k_{z_+} \dot{\bar \nu}_+|\lesssim \nu |\ln \nu|^{-1}|z_-|^{-\max \{0, k-1\} }$ for $k=0,1,2$ by Lemma \ref{lem:deriv est bar nu+}, we can easily obtain the second-order derivative pointwise bound by $\nu |\ln \nu|^{-1} (\nu + |z_-|)^{-2} |z_-|^{-1}$ to apply \eqref{eqL2estPPL+2}. Finally this implies
\[  \| III''\|_{\HH_{\nu_+}^2(B_{1+\delta''^*})} \lesssim \nu | \ln \nu|^{-1}. \] 

Combining the above estimates, we obtain the desired estimate \eqref{bd:estimate-initialization-result-2} for the first component.

\medskip

\noindent \textbf{Step 2}. \emph{Estimate for $\tilde w^{(2)}_+$}. Recalling that $\tilde w^{(2)}_+$ is given by \eqref{id:formula-tilde-w2+} and $\bm Q_j$ from Lemma \ref{lem:initialization-main-radiation}, then using \eqref{bd:estimate-initialization-result} and \eqref{bd:estimate-initialization-w+-leading-radiation}, we have
\begin{align*}
& \PP_{n; +} (\tilde w^{(2)}_+- w^{(2)}_+ ) \\
 =& \PP_{n; +}  \Bigg[ \left( (\pa_{\tau_+} + \Lambda_{z_+}) (W_{\nu, a} \chi_{\rm out})(z_+) -( \a_+ \phi_{\nu_+, a_+}^{(2)} + \beta_+ \psi_{\nu_+, a_+}^{(2)}) \chi_{\rm out} \right) (1-\chi_{\delta^*})\\
 &\qquad  + (\nu_+-\bar \nu_+)\tilde \phi^{(2)}_{\nu_+, a_+} \\
  &\qquad + (\partial_{\tau_+}+\Lambda_{z_+})[\sigma_+\sigma_-^{-1} \chi_{\rm out}(z_-) (W_{\nu, -a} -W_{\bnu_+, -\tilde a_+})(z_-)]\\
  &\qquad -\zeta^*\Lambda_{z_+}[\sigma_+\sigma_-^{-1}\dot{\bar \nu}_+((y_1\Lambda W)_{\bnu_+, -\tilde a_+}\chi_{\delta^*})((z_-)] + \sum_{j=1}^3 Q_j^{(2)} \Bigg] \\
  =& IV + V + VI + VI' + O_{H^1_{z_+}(B_{1+\delta''^*})}(\nu | \ln\nu|^{-1}),
\end{align*}
where $IV, V, VI, VI'$ are terms in each line except the $Q_j^{(2)}$ in last line. For $IV$, we notice that $\chi_{\rm out} = 1$ on $B_{1+\delta''^*})$; using the derivative formula \eqref{eqderivformula7} for the first term, definition of $\phi_{\nu, a}^{(2)}$ \eqref{id:psp-phi}, $\psi_{\nu, a}^{(2)}$ \eqref{id:psp-psi}, and $\supp\phi_{\nu, a}^{(1)}, \supp\psi_{\nu, a}^{(1)} \subset B_{\delta^*}$ for the second term, we compute that on $B_{1+\delta''^*}$, 
\begin{align*} & \left( (\pa_{\tau_+} + \Lambda_{z_+}) (W_{\nu, a} \chi_{\rm out})(z_+) -( \a_+ \phi_{\nu_+, a_+}^{(2)} + \beta_+ \psi_{\nu_+, a_+}^{(2)}) \chi_{\rm out} \right) (1-\chi_{\delta^*}) \\
=& \left( \frac{\a + \dot \nu \Lambda_{2,\tilde z_+} \frakf_+ }{\nu} (\Lambda W)_{\nu, a} + \frac{\beta + \nu\dot a \Lambda_{2,\tilde z_+} \frakf_+ }{\nu^2} (\pa_1 W)_{\nu, a} - \frac{\a_+}{\nu_+} (\Lambda W)_{\nu_+, a_+} - \frac{\beta_+}{\nu_+^2}(\pa_1 W)_{\nu_+, a_+}\right)(1 - \chi_{\delta^*}) \\
=& O_{H^1_{z_+}}(\nu|\ln \nu|^{-1})
\end{align*}
where for the last inequality, we exploited the bound of $\dot \a, \dot \beta$ \eqref{bd:estimate-initialization-w+-dotalpha-II} to control $\a - \a_+, \beta - \beta_+$, and the remaining differences are bounded similarly as $I$ in Step 1.
The $V, VI, VI'$ terms can be bounded in $O_{H^1_{z_+}(B_{1+\delta''^*})}(\nu|\ln\nu|^{-1})$ similarly as $II, III+III', III''$ in $H^2_{z_+}(B_{1+\delta''^*})$ Step 1. These bounds conclude the desired estimate \eqref{bd:estimate-initialization-result-2} for the second component.

\end{proof}

Lastly, we prove some rougher bounds of $\tilde \e_+^{(1)}$ and $\tilde w_+^{(1)}$ in bigger regions without frequency truncation.
\begin{lemma}[Basic estimates of $\tbe_+, \tbw_+$]\label{lem: basic tbew} Under the assumption of Proposition \ref{proplowfreqest}, for $\tau_+ \in [\tilde \tau_0, \tilde \tau_1 - c_* - \delta^*]$, we have 
\begin{enumerate}
    \item {\rm Boundedness of $\tilde \e_+^{(1)}$:} 
 Denoting $\Omega_+ := \{ |z_+| \le R_*\}$ with $R_*$ from \eqref{eqdefzeta*0}, we have 
   \begin{align}
 & \| \tilde \e_+^{(1)} \|_{L^p(\Gamma_{\tilde \tau} \cap \Omega_+)} \lesssim_p (C_2 \nu |\ln \nu|)^{1 - \frac 4p}, \quad {\rm for}\,\,p \in [4, \infty); \label{eqSobolevest13e+1} \\
& \sum_{ j = 0, 1} \left[ \left\| \frac{\nu^\frac 12 \tilde \e_+^{(1)} }{(\nu + |\cdot + j\zeta^* \vec e_1|)^\frac 52}   \right \|_{L^2(\Gamma_{\tilde \tau} \cap \Omega_+)} + \left\|   \frac{\nabla_{z_+} \tilde \e_+^{(1)}}{  |\cdot + j \zeta^* \vec e_1|}   \right \|_{L^2(\Gamma_{\tilde \tau} \cap \Omega_+)} \right] \lesssim C_2 \nu |\ln \nu|;
  \label{eqSobolevest13e+2} \\
 & \| \nabla_{z_+} \tilde \e_+^{(1)}  \|_{L^4(\Gamma_{\tilde \tau} \cap \Omega_+)} \lesssim C_2 \nu |\ln \nu|;  \label{eqSobolevest13e+3}
   \end{align}
   \item {\rm Boundedness of $\tbw_+$:} 
   \begin{align}
      \sum_{k = 0, 1} \| \nabla_{z_+}^k \tilde w_+^{(1)} \|_{L^2(\Gamma_{\tilde \tau} - \{\delta^* \le |z_+| \le R_*\})} &\lesssim \nu^\frac 78 \label{eq: tilde w_+1 est 1} \\
       \| \tbw_+ - \bm w_+\|_{(\HH^2_{\nu_+} \times H^1)(B_{10\delta^*})} &\lesssim \nu|\ln \nu|^{-1}.
    \label{eq: tilde w_+1 est 2} 
   \end{align}

\item {\rm Almost orthogonality condition:} 
For $j = 0, 1, 2, 3, 4$,
\begin{align}
  |(\tilde w_+^{(1)}, (\Phi_j \chi_M)_{\nu, a})| &\lesssim \nu^4 | \ln \nu|^{-1}, \label{eqlowfreqorthoassump01} \\
   |(\tilde w_+^{(2)}, (\Phi_j \chi_M)_{\nu, a})| &\lesssim \nu^3 | \ln \nu|^{-1}. \label{eqlowfreqorthoassump02}  \\
  | (\tilde w_+^{(2)}, (\varphi_H \chi_{\nu^{-\frac 12}})_{\nu, a})| &\lesssim \nu^3 | \ln \nu|^{-1}.  \label{eqlowfreqorthoassump03}
\end{align}
\end{enumerate}
\end{lemma}
\begin{proof}
    (1) Recall the bounds of $\e_+^{(1)}$ from  Lemma \ref{lem: basic est boot} (3), it suffices to control corresponding norm for $\tilde \e_+^{(1)} - \e_+^{(1)}$. From the definition of $\bm \e_+$ \eqref{eqrelationv+e+w+1} and $\tbe_+$ \eqref{eq:def tilde vec ep+}, we have 
    \be 
    \begin{split}
     \tilde \e_+^{(1)} - \e_+^{(1)} &= (W_{\nu, a} - W_{\nu_+, a_+})\chi_{\rm out} + \sigma_+ \sigma_-^{-1} [(W_{\nu, -a} - W_{\nu, -\tilde a_+} )\chi_{\rm out}](z_-)  \\
     &+ \sigma_+ \sigma_-^{-1} [(W_{\nu, -\tilde a_+} - W_{\bnp, -\tilde a_+} - \zeta^* \dbnp (y_1 \Lambda W)_{\bnp, -\tilde a_+} \chi_{\delta^*})\chi_{\rm out}](z_-)  =: \sum_{j=1}^3 I_j 
     \end{split} \nonumber
    \ee 
    We will do pointwise estimate for each term. 
    
    The first term can be expanded as in \eqref{eqexpandIcoro12}, and hence similarly to Step 1 of the proof of Corollary \ref{coro:low-freq-initial-est}, we have 
    \be 
   \sum_{k = 0, 1} \left| \nabla_{z_+}^k I_1 \right| \lesssim (|\ddot \nu| + |\dot \nu|) \mathbbm{1}_{B_{1+2\delta^*}}(z_+) \lesssim C_2 \nu|\ln \nu|^{-1} \mathbbm{1}_{B_{1+2\delta^*}}(z_+).
    \ee 
    For the second term, we compute the expansion 
    \begin{align}
      W_{\nu, -a} - W_{\nu, -\tilde a_+} = \int_{\tilde a_+(\tau_+)}^{a(\tilde \tau)} \nu^{-1} (\pa_1 W)_{\nu, -\tilde a} d\tilde a.
          \end{align}  
    From the matching of modulation parameters at $z_- = 0$  \eqref{eq: match bar a pm} , we have $|\tilde a_+(\tau_+(\tilde \tau, \tilde z)) - a(\tilde \tau)| \lesssim \nu^2 |\ln \nu| |z_-(\tilde z)|$, and with the bound of $\ddot a$ \eqref{eqbootassump7}, we have the pointwise estimate 
    \begin{align}
    \left| I_2 \right| &\lesssim  \nu^2 |\ln \nu|  |z_-|\cdot  \nu (\nu + |z_-|)^{-3}  \mathbbm{1}_{B_{1+2\delta^*}}(z_-)\nonumber \\
    &\le \nu^3 |\ln \nu| (\nu+|z_-|)^{-2} \mathbbm{1}_{B_{1+2\delta^*}}(z_-) \\
     \left|  \nabla_{z_+} I_2 \right|& \lesssim (C_2 \nu |\ln \nu|^{-1} |z_-| + \nu^2 |\ln \nu|) \nu (\nu + |z_-|)^{-3} \mathbbm{1}_{B_{1+2\delta^*}}(z_-) \nonumber \\
      &\lesssim C_2 \nu^2 |\ln \nu| (\nu + |z_-|)^{-2} \mathbbm{1}_{B_{1+2\delta^*}}(z_-)
    \end{align}
    Lastly, for the third term, via Taylor's expansion in $\nu$, we have 
    \begin{align*}
      & W_{\nu, -\tilde a_+} - W_{\bnp, -\tilde a_+} - \zeta^* \dbnp (y_1 \Lambda W)_{\bnp, -\tilde a_+} \chi_{\delta^*}  \\
  =& (\nu - \bnp) (\pa_{\tilde \nu} W_{\tilde \nu, -\tilde a_+})\big|_{\tilde \nu= \bnp}-\zeta^* \dbnp (y_1 \Lambda W)_{\bnp, -\tilde a_+} \chi_{\delta^*}+  \int_{\bnp}^\nu (\nu - \bnp)\pa_{\tilde \nu}^2 W_{\tilde \nu, -\tilde a_+} d\tilde \nu \\
  =& -\frac{\nu - \bnp + \zeta^* \dbnp \cdot (z_-^1 + \tilde a_+)\chi_{\delta^*}}{\bnp} (\Lambda W)_{\bnp, -\tilde a_+} +  \int_{\bnp}^\nu (\nu - \bnp)\tilde \nu^{-2} (\Lambda_0 \Lambda W)_{\tilde \nu, -\tilde a_+} d\tilde \nu
\end{align*}
Recall that $\tilde \tau = \tau_+ - \frakf_+$, we use the definition of $c_*$ \eqref{eqdefclow*} and $\zeta^*$ \eqref{eqdefzeta*} to see that
\be
\begin{split}
\nu(\tilde \tau) =& \nu_+(\tau_+ + \frakf_+)= \nu_+(\tau_+ + \frakf_+)\big|_{z_- = 0} + z_-^1 \left( \pa_{z_-^1}\frakf_+  \dot \nu_+(\tau_+ + \frakf_+) \right)\bigg|_{z_- = 0} + O(|\ddot \nu_+| |z_-|^2) \\
=& \nu_+(\tau_+ + c^*) - z_-^1 \zeta^* \dot \nu_+(\tau_+ + c^*) + O(|\ddot \nu_+| |z_-|^2) \\
=& \bnp - z_-^1 \zeta^* \dbnp + O((|\dot \nu_+| + |\ddot \nu_+|) |z_-|^2),\quad {\rm on}\,\, \{ |z_-| \le 10\delta^* \},
\end{split}
\ee 
where for the last identity, we exploited  $\bnp\big|_{z_- = 0} = \nu_+(\tau_+ + c^*)$ by definition \eqref{eqdefbarnu+} and its bounds of derivatives in Lemma \eqref{lem:deriv est bar nu+}. In particular, $|\nu - \bnp| \lesssim |z_-||\dot \nu_+|$ for all $z_- \in B_{1+2\delta^*}$. 
Hence with the bound of $|\tilde a_+| \lesssim \nu^2 |\ln \nu|^2$, we can derive the pointwise estimate 
\begin{align}
    |I_3| \lesssim &\begin{cases}
      (|\dot \nu| + |\ddot \nu|)(|z_-|^2 + |\tilde a_+|)( \nu + |z_-|)^{-2} + (|z_-| |\dot \nu|)^2 \nu^2 (\nu + |z_-|)^{-4} & \\
      \qquad \lesssim C_2 \nu|\ln \nu|^{-1} + C_2 \nu^3 |\ln \nu| (\nu + |z_-|)^{-2} & |z_-| \le \delta^* \\
      |\dot \nu| \lesssim \nu|\ln \nu|^{-1} & |z_-| \in [\delta^*, 1+2\delta^*] \\
      0 & |z_-| \ge 1+2\delta^*
    \end{cases} \nonumber \\
    \lesssim &C_2 \left(\nu|\ln \nu|^{-1} +  \nu^3 |\ln \nu| (\nu + |z_-|)^{-2}\right) \mathbbm{1}_{B_{1+2\delta^*}}(z_-).
\end{align}
For $\nabla_{z_+} I_3$, we bound $|\nabla_{z_+} \bnp| \lesssim |z_-||\dot \nu_+|$ from Lemma \eqref{lem:deriv est bar nu+}, and use one order Taylor expansion for $\nabla_{z_+}\nu$ to see 
$|\nabla_{z_+} (\nu + \zeta^* \dbnp z_-^1)| \lesssim (|\dot \nu_+| + |\ddot \nu_+|) |z_-|$. Hence a similar computation leads to 
\be 
|\nabla_{z_+} I_3| \lesssim C_2 (\nu + |z_-|)^{-1}  \left(\nu|\ln \nu|^{-1} +  \nu^3 |\ln \nu| (\nu + |z_-|)^{-2}\right) \mathbbm{1}_{B_{1+2\delta^*}}(z_-). 
\ee 
After integrating, these pointwise estimates easily lead to \eqref{eqSobolevest13e+1}-\eqref{eqSobolevest13e+3}, with the worst contribution coming from the $C_2 \nu^3 |\ln \nu| (\nu + |z_-|)^{-3}$ part of $|\nabla_{z_+} I_2|$ and $|\nabla_{z_+} I_3|$.

(2) For \eqref{eq: tilde w_+1 est 1}, we notice that $\tilde \e_+^{(1)} = \tilde w_+^{(1)}$ on $\{ |z_+| \ge \delta^* \}$ from \eqref{id:ansatz-tilde-w+} and the compact support of $\phi^{(1)}_{\nu_+, a_+}, \psi^{(1)}_{\nu_+, a_+}, \tilde \phi^{(1)}_{\nu_+, a_+}$. Hence \eqref{eq: tilde w_+1 est 1} can be derived from \eqref{eqSobolevest13e+3} and \eqref{eqSobolevest13e+1} with $p \gg 1$, using the finiteness of the region $\Omega_+$ and taking $\nu \ll 1$. 

For \eqref{eq: tilde w_+1 est 2}, we recall \eqref{id:formula-tilde-w1+}-\eqref{id:formula-tilde-w2+} to see 
\be \label{id:formula-tilde-w1+ diff}
\tilde w^{(1)}_+ - w^{(1)}_+ = (\nu - \bar \nu_+) \tilde \phi_{\nu_+, a_+}^{(1)} +\sigma_+\sigma_-^{-1}\left(W_{\nu, -a} -W_{\bnu_+, -\tilde a_+}  \right)(z_-),\quad {\rm on }\,\,\{|z_+| \le 10 \delta^*\},
\ee
and by expanding $(\pa_{\tau_+} + \Lambda_{z_+})W_{\nu, a}(z_+)$, $\phi^{(2)}_{\nu_+, a_+}, \psi^{(2)}_{\nu_+, a_+}$, 
\begin{align}
\tilde w^{(2)}_+ - w^{(2)}_+ 
&= \a_+ (\Lambda_{z_+} + \l)\phi^{(1)}_{\nu_+, a_+} + \beta_+ \nu^{-1} \Lambda_{z_+}\psi^{(1)}_{\nu_+, a_+} + (\nu - \bar \nu_+) \tilde \phi_{\nu_+, a_+}^{(2)} \\
&+ (\pa_{\tau_+} + \Lambda_{z_+})[\sigma_+\sigma_-^{-1}\left(W_{\nu, -a} -W_{\bnu_+, -\tilde a_+}  \right)(z_-)] \quad {\rm on }\,\,\{|z_+| \le 10 \delta^*\}. \label{id:formula-tilde-w2+ diff}
\end{align}
On $\{|z_+|\le 10 \delta^*\}$, we have $\nu, a, \bnp, \tilde a_+, \a_+, \beta_+$ all independent of $z_+$ and $|\nu - \bnp| \lesssim \nu|\ln \nu|^{-1}$, $|a - \tilde a_+|  \lesssim \nu^2 |\ln \nu|$. Hence Taylor expansion, we have 
\[ |\nabla_{z_+}^k \pa_{\tau_+}^{j} (\left(W_{\nu, -a} -W_{\bnu_+, -\tilde a_+}  \right)(z_-))| \lesssim_k \nu|\ln \nu|^{-1}, \quad {\rm for}\,\, j = 0, 1;\,\,k \ge 0;\,\,|z_+| \le 10 \delta^*.  \]
Thereafter, the estimate \eqref{eq: tilde w_+1 est 2} follows from the estimate of $\phi^{(1)}_{\nu_+, a_+}$, $\psi^{(1)}_{\nu_+, a_+}$ and $\tilde \phi^{(1)}_{+, \nu_+, a_+}, \tilde \phi^{(2)}_{+, \nu_+, a_+}$ in Lemma \ref{lem: a shift high freq} (1) with $|\a_+| \lesssim \nu, |\l| \lesssim |\ln \nu|^{-1}, |\beta_+| \lesssim \nu^3 |\ln \nu|^2$. 

(3) They are direct consequences from \eqref{eq: tilde w_+1 est 2} and Lemma \ref{lem: basic est boot} (4). 

\end{proof}

\section{Middle-frequency local Morawetz estimate}\label{sec:morawetz-mid-freq}

In this section, we prove a time-averaged bound for the middle-frequency variable in the soliton region. This will be exploited in both low-frequency Section \ref{sec low nonlinear} and high-frequency estimate Section \ref{sec high nonlinear} to handle the commutator from the spherical projection centered at $z_\pm = 0$ with radial potentials $V_{\nu, \pm a}^{(0)}$ centered at $z_\pm = \pm a\vec e_1$. 

\begin{proposition}[Middle-frequency local Morawetz estimate] \label{propmidfreqest}
Assume the trapped regime of Definition \ref{def: trapped regime}. 
Then with $\tilde \tau_0$ large enough, we have that for any time interval $[\tilde \tau_0', \tilde \tau_1'] \subset [\tilde \tau_0, \tilde \tau_1]$ with $\tilde \tau_1' - \tilde \tau_0' \le 1$,
\be 
  \int_{\tilde \tau_0'}^{\tilde \tau_1'} \frakQ_\nu[\PP_{\sim L; +} \bm w_+(\tau_+)] d\tau_+ \lesssim C_3^2 \frac{\nu(\tilde \tau_1')^2}{|\ln \nu(\tilde \tau_1')|^2}, 
  \label{eq: mid freq morawetz}
\ee 
where the functional $\frakM_\nu$ is defined as 
\be 
  \frakQ_\nu[\bm f] := \int_{B_{\delta^*}} \frac{\nu}{(|z_+| + \nu)^2} \left( |\nabla^2 f^{(1)}|^2 +  |\nabla f^{(2)}|^2 + \frac{|\nabla f^{(1)}|^2}{|z_+|^2} + \frac{|f^{(2)}|^2}{|z_+|^2} + \frac{|f^{(1)}|^2}{|z_+|^4}\right) dz_+,
\ee 
and the frequency cutoff $\PP_{\sim L; +}$ is
\be 
 \PP_{\sim L; +} = \PP_{L-1; +} + \PP_{L; +} + \PP_{L+1; +}. 
\ee 
\end{proposition}
\begin{proof}

  For notational simplicity, we denote $\bm w_{mid, +} := \PP_{\sim L; +} \bm w_+$. 

   \underline{1. Evolution of $\PP_{\sim L; +} \bm w_+$ and application of local Morawetz estimate.} 
  Applying the frequency projection $\PP_{\sim L; +}$ to \eqref{eqevotbw+10}, we obtain
  \be 
  \begin{split}
    &\left[ \pa_{\tau_+} - \left( \begin{array}{cc}
     -\Lambda_{z_+} & 1 \\
     \Delta_{z_+}+V_\nu^{(0)} & -\Lambda_{0, z_+}
 \end{array}\right) \right] \bm w_{mid, +} - \begin{pmatrix}
     0 \\
    \PP_{\sim L; +} ((V_{\nu, a}^{(0)} - V_\nu^{(0)}) w_+^{(1)}) 
 \end{pmatrix} \\
 =& \PP_{\sim L; +} \left( \bmMod + \bmMod'+ \bm E + \bm R_{+;{\rm other}} \right) + \begin{pmatrix}
     0 \\
     \PP_{\sim L; +} (V_+^{(1)} \e_+^{(1)} + N_+(\e_+^{(1)})) 
 \end{pmatrix}
\end{split} \label{eqevotbw+mid} 
\ee 

Now we claim the following estimates of the source term in \eqref{eqevotbw+mid} as
\begin{align}
    \| {\rm RHS \,\,of\,\,\eqref{eqevotbw+mid}} \|_{(\dot \HH^2_\nu \times \dot H^1)(B_{2\delta^*})} \lesssim C_3 \frac{\nu}{|\ln \nu|}, \label{eq: est source mid Mora 1} 
    \end{align}
    and the potential term as 
    \be 
    \begin{split}
   & \left\| |\nabla_{z_+}\PP_{\sim L; +} ((V_{\nu, a}^{(0)} - V_\nu^{(0)}) w_+^{(1)})| \left( |\nabla_{z_+}^2 \bm w_{mid, +}| + \frac{ |\nabla_{z_+}\bm w_{mid, +}|}{|z_+|}\right) \right\|_{L^1(B_{2\delta^*})}\\
   \lesssim & \nu^\frac 14 \left(\frakQ_\nu[\bm w_{mid, +}] +  \frac{C_3^2 \nu^2}{|\ln \nu|^2}\right)
   \end{split} \label{eq: est source mid Mora 2} 
\ee
Then, with $\bm w_{mid, +}$ satisfying the high frequency property \eqref{eq: freq local bm v}, we can invoke Corollary \ref{coro: local Mora H2 H1} to consider $\tilde \frakM_\nu[\bm w_{mid, +}]$. 
Note that $\nu(\tilde \tau) \sim \nu(\tilde \tau_1')$ for any $\tilde \tau \in [\tilde \tau_0', \tilde \tau_1']$ using \eqref{eqlocalconst1}, and that 
\[ \frakQ_\nu[\bm w_{mid, +}] \sim \int_{B_{\delta^*}} \frac{\nu}{(|z_+| + \nu)^2} \left( |\nabla^2 w_{mid,+}^{(1)}|^2 +  |\nabla w_{mid,+}^{(2)}|^2 + \frac{|\nabla w_{mid,+}^{(1)}|^2}{|z_+|^2} \right) dz_+
 \]
 thanks to its high frequency property. 
The desired estimate \eqref{eq: mid freq morawetz} now follows from integrating $\pa_\tau \tilde \frakM_\nu[\bm w_{mid, +}(\tau_+)]$ on $[\tilde \tau_0', \tilde \tau_1']$ and apply \eqref{eq: Morawetz self similar 3}-\eqref{eq: Morawetz self similar 4}, \eqref{eq: est source mid Mora 1}-\eqref{eq: est source mid Mora 2}, and that $\| \bm w_+ \|_{(\HH^2_\nu \times H^1)(B_{10\delta^*})} \lesssim C_3 \frac{\nu}{|\ln \nu|}$ from \eqref{eq: bootstrap bound w+}. 

\mbox{}

   \underline{2. Proof of \eqref{eq: est source mid Mora 1}-\eqref{eq: est source mid Mora 2}.} 
   
  \underline{\textit{Proof of \eqref{eq: est source mid Mora 1}.}}

 From Lemma \ref{lem: a shift high freq}, with $L \ge 3$ and $\nu \ll 1$, we have
 \be 
 \begin{split}
  & \| \PP_{\sim L; +} (\bmMod + \bmMod') \|_{(\dot \HH^2_\nu \times \dot H^1)(B_{2\delta^*})} \\
   \lesssim& (|\dot \a| + \frac{\nu}{|\ln \nu|}) a^{L-1} \nu^{-L-2} + (|\dot \beta| + \nu^3 |\ln \nu|^3) a^{L-2} \nu^{-L-4} \lesssim \nu^2.
   \end{split}
 \ee 
The rest terms are bounded by $O_{(\dot \HH^2_\nu \times \dot H^1)(B_{2\delta^*})}(C_2 \nu | \ln \nu|^{-1})$ through Lemma \ref{lem: basic est boot} (5)-(6). 

  \mbox{}
      
  \underline{\textit{Proof of \eqref{eq: est source mid Mora 2}. }} We begin with the estimate on spheres: write the polar coordinates of $z_+ = \xi_+ \omega$ with $\xi_+ \in (0, 2\delta^*], \omega \in \SS^3$, 
   \be
   \begin{split}
   &  \|\nabla_{z_+}\PP_{\sim L; +} ((V_{\nu, a}^{(0)} - V_\nu^{(0)}) w_+^{(1)})(\xi_+\cdot)\|_{L^2_\omega(\SS^3)} \\
      \lesssim_L& \|\nabla_{z_+} ((V_{\nu, a}^{(0)} - V_\nu^{(0)}) w_+^{(1)})(\xi_+ \cdot)\|_{L^2_\omega(\SS^3)}\\
      \lesssim & \frac{|a|\nu^2}{(\xi_+ + \nu)^5} \|\nabla_{z_+} w_+^{(1)}(\xi_+ \cdot)\|_{L^2_\omega(\SS^3)}+  \frac{|a|\nu^2}{(\xi_+ + \nu)^6} \| w_+^{(1)}(\xi_+ \cdot)\|_{L^2_\omega(\SS^3)} \\
     \lesssim & \frac{|a|}{\nu^\frac 32} \frac{\nu^\frac 12}{\xi_+ + \nu} \left( \xi_+^{-1} \|\nabla_{z_+} w_+^{(1)}(\xi_+ \cdot)\|_{L^2_\omega(\SS^3)} + \frac{\nu^2}{(\xi_+ + \nu)^4} \|w_+^{(1)}(\xi_+ \cdot)\|_{L^2_\omega(\SS^3)}\right). 
     \end{split}
   \ee
Therefore, we can invoke the bootstrap assumptions \eqref{eqbootassump101} and immediate corollary \eqref{eq: bootstrap bound w+} to bound 
\bee\left \| \frac{|z_+|+\nu}{\nu^\frac 12} |\nabla_{z_+}\PP_{\sim L; +} ((V_{\nu, a}^{(0)} - V_\nu^{(0)}) w_+^{(1)})| \right\|_{L^2(B_{2\delta^*})} \lesssim \frac{|a|}{\nu^{\frac 32}} \| w_+^{(1)}\|_{\dot \HH^2_\nu(B_{2\delta^*})} \lesssim C_3 \nu^\frac 32 |\ln \nu|^2 
\eee
and control the rest part in LHS of \eqref{eq: est source mid Mora 2} in $L^2(B_{\delta^*})$ by $\frakQ_\nu[\bm w_{mid, +}]$ and in $L^2(B_{2\delta^*} - B_{\delta^*})$ by \eqref{eq: bootstrap bound w+}. Picking $\nu \ll 1$ depending on $L$ leads to \eqref{eq: est source mid Mora 2}.
   
\end{proof}

\section{Low-frequency estimate: II. nonlinear estimate}\label{sec low nonlinear}

\begin{proposition}[Improving the low-frequency bound] \label{proplowfreqest}
Assume the trapped regime of Definition \ref{def: trapped regime}, and further assume that $\tilde \tau_1 \ge \tilde \tau_0 + \tilde \tau^*$ with $\tilde \tau^*$ from \eqref{eq:def tilde tau* Lorentz}.

Then with $\tilde \tau_0$ large enough, we have 
\be 
  \| \tbw_{low;+} \|_{(\dot \HH^2_{\nu_+}\times \dot H^1)(\RR^4)} \lesssim C_2^\frac 78 \frac{\nu_+(\tau_+)}{|\ln \nu_+(\tau_+)|}, \quad \forall \,\, \tilde \tau \in [\tau_{+, 0}, \tilde \tau_1 - \tilde \tau^*].
  \label{eqlowfreqboundimprov}
\ee 
\end{proposition}

\subsection{Estimates of source terms}\label{sec13.1}

We recall the evolutionary equation of $\tbw_{low;+}$ as \eqref{eqevowlow1} and will estimate the contribution of the source terms therein.

\begin{lemma}\label{lemlowresbound1} Under the assumption of Proposition \ref{proplowfreqest}, we have that for $\tau_+ \in [\tilde \tau_0, \tilde \tau_1 - \tilde \tau^*]$, 
    \begin{align}
  \|\chi_{\rm out}\PP_{\le L;+} \tbE(\tau_+) \|_{\HH_{\nu_+}^2 \times H^1(\RR^4)}  &\lesssim \frac{\nu_+(\tau_+)}{|\ln \nu_+(\tau_+)|} \label{eqestresidualenergylow1}\\
    \| \PP_{\le L;+}(\tbR_{+;{\rm other}}(\tau_+) \chi_{\rm out}(z_-)) \|_{\dot \HH^2_{\nu_+} \times \dot H^1(\RR^4)} &\lesssim  C_2^\frac 78 \frac{\nu_+(\tau_+)}{|\ln \nu_+(\tau_+)|}.\label{eqestresidualenergylow2}
    \end{align} 
\end{lemma}
\begin{proof}

\underline{1. Proof of \eqref{eqestresidualenergylow1}.} 

Recall $\tbE$ from \eqref{eqdeftbE}. Similar to the proof of \eqref{eqcalRintpmest2} in Lemma \ref{lem: basic est boot} (6), 
we can bound firstly
\be
 \left\| \left( -\pa_{\tau_+}\left(\bar \nu_+ \tbphi_{\nu_+} \right)  + \a_+ \bm R + \beta_+ \bm R' + \bar \nu_+ \tilde{\bm R}\right) \chi_{\rm out} \right\|_{\HH_{\nu_+}^2 \times H^1(\RR^4)} \lesssim \frac{\nu_+}{|\ln\nu_+|}.
\ee 
For the last term in \eqref{eqdeftbE}, denote $\tilde I_{+, res}(z_+) := \tilde I_+ - \bar \nu_+ \left(\frac{6(1-l^4)}{l^2} + 3c_{*2} (z_+^1 - a_+) \right) (W_{\nu_+, a_+})^2$. Then
the Taylor expansion of the other bubble \eqref{id:taylor-expansion-interaction2} implies its pointwise bound: for $k \ge 0$, 
\be
  \left| \nabla_{z_+}^k \tilde I_{+, res} \right| \lesssim \frac{\nu_+^3}{(\nu_+ + |z_-|)^{4+k}} + \frac{\nu_+(\nu_+^2 + |a_+|)}{(\nu_+ + |z_+|)^{2+k}}. 
\ee 
Therefore, we can estimate in different regions:
\begin{align*}
   \sum_{k = 0, 1}\|\chi_{\delta^*} \nabla_{z_+}^k  \tilde I_{+, res} \|_{L^2}\lesssim (\nu_+^2 + |a_+|) \sum_{k = 0, 1}\|\nu_+^{k-3}\la z_+/\nu_+\ra^{-2-k} \|_{L^2(B_{2\delta*})} \lesssim \nu_+^2 |\ln \nu_+|^3, \\
   \sum_{k = 0, 1} \| \PP_{\le L;+} \left( ( 1 -\chi_{\delta^*})  \nabla_{z_+}^k  \tilde I_{+, res} \right) \|_{L^2(B_{1 + 2\delta^*})} 
    \lesssim \nu_+^3 (\nu_+^{-(4 - \frac 72)} + \nu_+^{-(5 - \frac 72)}) \lesssim \nu_+^\frac 32,
\end{align*}
where for the second estimate we invoke \eqref{eqL2estPPL+2} with $K = 4, 5$. These bounds conclude \eqref{eqestresidualenergylow1}. 

\mbox{}

\underline{2. Proof of \eqref{eqestresidualenergylow2}.} 

During the proof, we will frequently exploit the following two facts for pointwise estimates:
\begin{enumerate}
\item Each $\nabla_{z_+}$ hitting on $\bnp$, $(\bnp)^{-1}$, $\dbnp$ (using Lemma \ref{lem:deriv est bar nu+}),  $\sigma_+ \sigma_-^{-1}$,  $\chi_{\delta^*}(z_-)$ or $f_{\bnp, -\tilde a_+}(z_-)$ (with some regular $f$ like $W, \Lambda W, y_1 \Lambda W, \nabla W$ and so forth) creates at most $|z_-|^{-1}$ singularity;
\item $\sfd(|z_-|) \sim |z_-|$ for $|z_-| \le 2 \delta^*$; $\sfd(|z_-|) \sim 1$ for $|z_-| \ge 2\delta^*$. 
\end{enumerate}
 We will not articulate these facts below. 

\mbox{}

\underline{\textit{2.1. Extracting leading order error terms}}

Recall $\tbR_{+;{\rm other}}$ from \eqref{eqdeftbR+other}. We will show
\be 
  \| \PP_{\le L;+}(\tbR_{+;{\rm other}}\chi_{\rm out}(z_-))  \|_{\dot \HH^2_{\nu_+} \times \dot H^1(\RR^4)}  \lesssim \| \PP_{\le L;+} g_0 \|_{\dot H^2} + \sum_{j=1}^4 \| \PP_{\le L;+} g_j \|_{\dot H^1} + \frac{\nu_+(\tau_+)}{|\ln \nu_+(\tau_+)|}.  \label{eqcontrolresidualtbR+other}
\ee 
where the scalar functions $\{g_j\}_{j=0}^4$ are 
\begin{align}
    \begin{cases}
        g_0 = \sigma_+ \sigma_-^{-1} \ddbnp (y_1 \Lambda W)_{\bnp, -\tilde a_+}(z_-) \chi_{\delta^*}(z_-) \\
        g_1 = \sigma_+ \sigma_-^{-1} \frac{\ddbnp}{\bnp} ( \Lambda W)_{\bnp, -\tilde a_+}(z_-) \chi_{\delta^*}(z_-) \\
        g_2 = \sigma_+ \sigma_-^{-1} \frac{\mathring \pa_{z_-^1} \dbnp}{\bnp} (\Lambda W)_{\bnp, -\tilde a_+}(z_-) \chi_{\delta^*}(z_-) \\
        g_3 = \sigma_+ \sigma_-^{-1} (\mathring \Delta_{z_-} \dbnp) \cdot (y_1 \Lambda W)_{\bnp, -\tilde a_+}(z_-) \chi_{\delta^*}(z_-)  \\
        g_4 = \sigma_+ \sigma_-^{-1} \frac{\mathring \nabla_{z_-} \dbnp}{\bnu_+} \cdot (\nabla(y_1 \Lambda W))_{\bnp, -\tilde a_+}(z_-) \chi_{\delta^*}(z_-) 
    \end{cases}
\end{align}

To begin with, we decompose $\tilde R^{(1)}_{+;{\rm other}}$ as 
\bee
  \tilde R^{(1)}_{+;{\rm other}} = - g_0  + \zeta^* \sigma_+ \sigma_-^{-1} \frac{\dbnp}{\bnp} \left[ \dbnp (\Lambda (y_1 \Lambda W))_{\bnp, -\tilde a_+} - \dot{\tilde a}_+(\pa_1  (y_1 \Lambda W))_{\bnp, -\tilde a_+}\right] (z_-) \chi_{\delta^*}(z_-).
\eee
Using that each $\nabla_{z_+}$ creates at most $|z_-|^{-1}$ singularity, $|\dot{a}_+| \le \nu^2|\ln\nu|^2$ $|\Lambda (y_1 \Lambda W)| \lesssim \la y \ra^{-1}$, $|\pa_1 (y_1 \Lambda W)| \lesssim \la y \ra^{-2}$ 
and the local constant property \eqref{eqlocalconst2}, we have the pointwise bound for $k \ge 0$ 
\begin{align}& \left| \nabla_{z_+}^k \left( 
\zeta^* \sigma_+ \sigma_-^{-1} \frac{\dbnp}{\bnp} \left[ \dbnp (\Lambda (y_1 \Lambda W))_{\bnp, -\tilde a_+} - \dot{\tilde a}_+(\pa_1  (y_1 \Lambda W))_{\bnp, -\tilde a_+}\right] (z_-) \chi_{\delta^*}(z_-)
\right) \right| \nonumber  \\
\lesssim_k& \mathbbm{1}_{B_{2\delta^*}}(z_-) |z_-|^{-k} \left( \frac{\nu_+(\tau_+)}{|\ln \nu_+(\tau_+)|^2} (\nu_+ + |z_-|)^{-1} + \nu_+(\tau_+)^2 |\ln \nu_+(\tau_+)|(\nu_+ + |z_-|)^{-2}\right).  \label{eqboundtildea+pointwise}
\end{align}
From \eqref{eqequivalenceHH2norm} and that $ \tilde R^{(1)}_{+;{\rm other}}$ is supported within the lightcone and away from the origin $z_+ = 0$, we can apply \eqref{eqL2estPPL+11}-\eqref{eqL2estPPL+2} to obtain
\be \begin{split}
&\| \PP_{\le L;+} (\tilde R^{(1)}_{+;{\rm other}} \chi_{\rm out}(z_-)) \|_{\dot \HH^2_{\nu_+}} \sim  \| \PP_{\le L;+} \tilde R^{(1)}_{+;{\rm other}} \|_{\dot H^2}\\
\lesssim& \|  \PP_{\le L;+}  g_0  \|_{\dot H^2} +  \frac{\nu_+(\tau_+)}{|\ln \nu_+(\tau_+)|^2} + \nu_+(\tau_+)^\frac 32 |\ln \nu_+(\tau_+)| 
\end{split}\label{eqesttbR+other1}\ee 

Next, we apply \eqref{eqmathringderivativechange} to compute $\tilde R^{(2)}_{+;{\rm other}}$ as follows 
\begin{align*}
    \tilde R^{(2)}_{+;{\rm other}} &= \sigma_+^3 \sigma_-^{-3} \Big[ (\mathring \Delta_{z_-} - \mathring \Lambda_{0, z_-} \mathring \Lambda_{z_-}) (W_{\bnp, -\tilde a_+} (z_-) + \zeta^* \dbnp (y_1 \Lambda W)_{\bnp, -\tilde a_+} (z_-) \chi_{\delta^*}(z_-)) \\
   & \qquad \qquad \qquad  + (W_{\bnp, -\tilde a_+} (z_-) + \zeta^* \dbnp (y_1 \Lambda W)_{\bnp, -\tilde a_+} (z_-) \chi_{\delta^*}(z_-))^3 \Big] \\
   &-( \pa_{\tau_+} + \Lambda_{0, z_+} + \Lambda_{z_+}) \pa_{\tau_+} \left(\sigma_+ \sigma_-^{-1}(\Lambda W)_{\bnp, -\tilde a_+} (z_-)\right)\\ 
   & - \pa_{\tau_+} \Lambda_{z_+} \left( \sigma_+ \sigma_-^{-1} \zeta^* \dbnp (y_1 \Lambda W)_{\bnp, -\tilde a_+} (z_-) \chi_{\delta^*}(z_-) \right) \\
   &=: \sum_{j = 1}^{8} f_j
\end{align*}
where the more detailed decomposition is 
\begin{align}
    f_1 &= \sigma_+^3 \sigma_-^{-3} \left( -\mathring \Lambda_{0, z_-} \mathring \Lambda_{z_-} \left( W_{\bnp, -\tilde a_+}(z_-) + \zeta^* \dbnp  (y_1 \Lambda W)_{\bnp, -\tilde a_+} (z_-) \chi_{\delta^*}(z_-) \right) \right) \\
    f_2 &= \sigma_+^3 \sigma_-^{-3} \left( \mathring \Delta_{z_-} W_{\bnp, -\tilde a_+}(z_-) -  (\bnp)^{-2} (\Delta W)_{\bnp, -\tilde a_+} (z_-) \right)  \\
     f_3 &= \sigma_+^3 \sigma_-^{-3} \zeta^*\left( \mathring \Delta_{z_-}(\dbnp (y_1 \Lambda W)_{\bnp, -\tilde a_+}(z_-) \chi_{\delta^*}(z_-))- \dbnp(\bnp)^{-2} (\Delta (y_1\Lambda W))_{\bnp, -\tilde a_+} (z_-)\chi_{\delta^*}(z_-) \right)  \\
    f_4 &= \sigma_+^3 \sigma_-^{-3} (\bnp)^{-2} \left[\left( (\Delta W + W^3)_{\bnp, -\tilde a_+} (z_-) + \zeta^* \dbnp \left((\Delta + 3W^2) (y_1 \Lambda W)\right)_{\bnp, -\tilde a_+}(z_-) \chi_{\delta^*}(z_-) \right)  \right]  \\
    f_5 &= \sigma_+^3 \sigma_-^{-3} \left[   ( \zeta^* \dbnp (y_1 \Lambda W)_{\bnp, -\tilde a_+} (z_-) \chi_{\delta^*}(z_-))^2(3 W_{\bnp, -\tilde a_+} (z_-) + \zeta^* \dbnp (y_1 \Lambda W)_{\bnp, -\tilde a_+} (z_-) \chi_{\delta^*}(z_-)) \right]  \\
    f_6 &=  2\zeta^* \chi_{\delta^*}(z_-)  \sigma_+^2 \sigma_-^{-2} \mathring \pa_{z_-^1}  \pa_{\tau_+} \left(\sigma_+ \sigma_-^{-1} W_{\bnp, -\tilde a_+} (z_-)\right) \\
    f_7 &=  -( \pa_{\tau_+} + \Lambda_{0, z_+} + \Lambda_{z_+} + 2\zeta^* \chi_{\delta^*}(z_-) \sigma_+^2 \sigma_-^{-2}  \mathring \pa_{z_-^1}) \pa_{\tau_+} \left(\sigma_+ \sigma_-^{-1} W_{\bnp, -\tilde a_+} (z_-)\right)  \\
    f_8 &= - \pa_{\tau_+} \Lambda_{z_+} \left( \sigma_+ \sigma_-^{-1} \zeta^* \dbnp (y_1 \Lambda W)_{\bnp, -\tilde a_+} (z_-) \chi_{\delta^*}(z_-) \right).
\end{align}

Now we will estimate the gradient of these terms inside the lightcone, in particular exploiting the cancellation for $f_4 + f_6$. 

\mbox{}

\textit{Estimate $f_1$.} Compute 
\begin{align*}
& \mathring \Lambda_{0, z_-} \mathring \Lambda_{z_-}  W_{\bnp, -\tilde a_+}(z_-) \\
  =&  \mathring \Lambda_{0, z_-} \left[ \left( 1 - \frac{z_- \cdot \mathring \nabla_{z_-} \bnp}{\bnp} \right) (\Lambda W)_{\bnp, -\tilde a_+} (z_-) \right]  \\
  = & \left( 1 - \frac{z_- \cdot \mathring \nabla_{z_-} \bnp}{\bnp} + \left( - \frac{z_- \cdot \mathring \nabla_{z_-} \bnp}{\bnp}\right)^2 \right) (\Lambda_0 \Lambda W)_{\bnp, -\tilde a_+} (z_-) \\
&\qquad \qquad   -  \frac{z_- \cdot \mathring \nabla_{z_-} \bnp}{\bnp} (\Lambda^2 W)_{\bnp, -\tilde a_+} (z_-) -  \frac{(z_- \cdot \mathring \nabla_{z_-})^2 \bnp}{\bnp} (\Lambda W)_{\bnp, -\tilde a_+} (z_-) 
\end{align*}
Notice that
\be | \mathring \nabla_{z_-}^k \bnp| \lesssim_k |z_-|^{2-k} \frac{\nu_+(\tau_+)}{|\ln \nu_+(\tau_+)|} \mathbbm{1}_{B_{\delta^*}}(z_-), \quad {\rm for }\,\, k \ge 1, \label{eqboundnablaz-bnp} \ee 
from \eqref{id:deriv est bar nu+2} with $N = 0, n = 1$ and the local constant property \eqref{eqlocalconst2}. Along with the additional cancellation $|\Lambda_0 \Lambda W| \lesssim \la y \ra^{-4}$, and that each derivative creates at most $|z_-|^{-1}$ singularity, we have the pointwise bound 
\begin{align*}& \left| \nabla_{z_+} \left(\sigma_+^3 \sigma_-^{-3} \mathring \Lambda_{0, z_-} \mathring \Lambda_{z_-}  W_{\bnp, -\tilde a_+}(z_-) \right) \right| \\
\lesssim& \sfd(|z_-|)^{-1} \left[ \frac{\nu_+^3}{(\nu_+ + |z_-|)^4} +  \mathbbm{1}_{B_{\delta^*}}(z_-) |z_-|^2  \frac{\nu_+}{|\ln \nu_+|} \frac{\nu_+}{(\nu_+ + |z_-|)^2} \right]    \\
\lesssim& \nu_+^3 \left( \frac{1}{(\nu_+ + |z_-|)^4 |z_-|} + \frac{1}{\la |z_-| \ra^4} \right) +  \mathbbm{1}_{B_{\delta^*}}(z_-)  \frac{\nu_+}{|\ln \nu_+|}.
\end{align*}
The second term in $f_1$ can be bounded in a straightforward fashion
\begin{align*}
   \left| \nabla_{z_+} \left( \sigma_+^3 \sigma_-^{-3} \mathring \Lambda_{0, z_-} \mathring \Lambda_{z_-} \left( \zeta^* \dbnp  (y_1 \Lambda W)_{\bnp, -\tilde a_+} (z_-) \chi_{\delta^*}(z_-) \right) \right) \right| \lesssim \mathbbm{1}_{B_{2\delta^*}}(z_-)   \frac{\nu_+}{|\ln \nu_+|} |z_-|^{-2}.
\end{align*}
Therefore, using \eqref{eqL2estPPL+1} and \eqref{eqL2estPPL+2} with $K = 5$, we found 
\be 
  \| \PP_{\le L;+} f_1 \|_{\dot H^1(B_1)} \lesssim \nu_+^\frac 32 + \nu_+^3 +  \frac{\nu_+}{|\ln \nu_+|}. \ee 

\mbox{}

\textit{Estimate $f_2$.} Compute 
\begin{align*}
 & \mathring \Delta_{z_-} W_{\bnp, -\tilde a_+}(z_-) -  (\bnp)^{-2} (\Delta W)_{\bnp, -\tilde a_+} (z_-) \\
  = &\mathring \nabla_{z_-} \cdot \left[ (\bnp)^{-1} (\nabla W)_{\bnp, -\tilde a_+} (z_-) + \left( -\frac{\mathring \nabla_{z_-} \bnp }{\bnp} \right) (\Lambda W)_{\bnp, -\tilde a_+} (z_-) \right] - (\bnp)^{-2} (\Delta W)_{\bnp, -\tilde a_+}(z_-)  \\
  =& 2\left( -\frac{\mathring \nabla_{z_-} \bnp }{(\bnp)^2} \right)\cdot  (\nabla \Lambda W)_{\bnp, -\tilde a_+} (z_-) + \left( -\frac{\mathring \Delta_{z_-} \bnp }{\bnp} \right) (\Lambda W)_{\bnp, -\tilde a_+} (z_-) + \frac{|\mathring \nabla_{z_-} \bnp|^2}{(\bnp)^2} (\Lambda_0 \Lambda W)_{\bnp, -\tilde a_+} (z_-)
\end{align*}
With \eqref{eqboundnablaz-bnp}, this implies the pointwise bound
\[ |\nabla_{z_+} f_2| \lesssim \mathbbm{1}_{B_{\delta^*}}(z_-)  \frac{\nu_+}{|\ln \nu_+|} \frac{1}{(\nu_+ + |z_-|)^2 |z_-|}, 
\] 
and thus by \eqref{eqL2estPPL+11}, 
\be 
    \| \PP_{\le L;+} f_2 \|_{\dot H^1(B_1)} \lesssim  \frac{\nu_+}{|\ln \nu_+|}. 
\ee

\mbox{}

\textit{Estimate $f_3$.} By distributing the derivative onto $\dbnp \chi_{\delta^*}(z_-)$ or $(y_1 \Lambda W)_{\bnp, -\tilde a_+}(z_-)$, we have 
\begin{align*}
 f_3 =& \sigma_+^3 \sigma_-^{-3} \Bigg[ \mathring \Delta_{z_-} (\dbnp \chi_{\delta^*}(z_-)) (y_1 \Lambda W)_{\bnp, -\tilde a_+}(z_-) + 2 \mathring \nabla_{z_-} (\dbnp \chi_{\delta^*}(z_-)) \cdot (\bnp)^{-1} (\nabla(y_1 \Lambda W))_{\bnp, -\tilde a_+}(z_-) \\
  &\qquad \quad +  2 \mathring \nabla_{z_-} (\dbnp \chi_{\delta^*}(z_-)) \cdot  \left( -\frac{\mathring \nabla_{z_-} \bnp }{\bnp} \right) (\Lambda (y_1 \Lambda W))_{\bnp, -\tilde a_+}(z_-) \\
  &\qquad \quad + \dbnp \chi_{\delta^*}(z_-) \left( \mathring \Delta_{z_-} (y_1 \Lambda W)_{\bnp, -\tilde a_+}(z_-) - (\bnp)^{-2} (\Delta(y_1 \Lambda W))_{\bnp, -\tilde a_+}(z_-)\right)  \Bigg] =: \sum_{m = 1}^4 f_{3m} 
\end{align*}

For $f_{31}$ and $f_{32}$, we notice that $\supp (\nabla_{z_+} \dbnp) \subset \{ |z_-| < \delta^*\}$ while $\supp (\nabla_{z_+} \chi_{\delta^*}(z_-)) \subset \{ |z_-| \in (\delta^*, 2 \delta^*)\}$ are disjoint, hence 
\begin{align*}
  \nabla_{z_+} f_{31} & = \nabla_{z_+} g_3 +  \nabla_{z_+} \left( \sigma_+^3 \sigma_-^{-3}\dbnp  \mathring \Delta_{z_-} ( \chi_{\delta^*}(z_-)) (y_1 \Lambda W)_{\bnp, -\tilde a_+}(z_-)  \right), \\
    \nabla_{z_+} f_{32} & = \nabla_{z_+} g_4 +  \nabla_{z_+} \left( \sigma_+^3 \sigma_-^{-3}\dbnp  \mathring \nabla_{z_-} ( \chi_{\delta^*}(z_-)) \cdot (\nabla(y_1 \Lambda W))_{\bnp, -\tilde a_+}(z_-)  \right).
\end{align*}
Since $|z_-| \sim 1$ on the support of $\nabla_{z_+} \chi_{\delta^*}(z_-)$, the second terms in those two above identities can be trivially bounded by $\mathbbm{1}_{B_{2\delta^*} - B_{\delta^*}}(z_-)   \frac{\nu_+}{|\ln \nu_+|}$ leading to the desired $\dot H^1$ bound. Also notice that $f_{33}$ has direct pointwise estimate thanks to the gain from \eqref{eqboundnablaz-bnp}
\[ |\nabla_{z_+} f_{33}| \lesssim \mathbbm{1}_{B_{2\delta^*}}(z_-) \frac{\nu_+}{|\ln \nu_+|^2} |z_-|^{-2}, \] 
and $f_{34}$ can be estimated similar to $f_2$. To sum up, we have 
 \be \| \PP_{\le L;+} f_3 \|_{\dot H^1(B_1)} \lesssim \|  \PP_{\le L;+} g_3 \|_{\dot H^1} +  \|  \PP_{\le L;+} g_4 \|_{\dot H^1}+   \frac{\nu_+}{|\ln \nu_+|}.  \ee

\mbox{}

\textit{Estimate $f_4 + f_6$.} Recall the kernel relation \eqref{eqkerH00}, and by multiplying $y_1$ and commuting with $H_0$, we also obtain the algebraic relation 
\be H_0(y_1 \Lambda W) = - 2\pa_1 \Lambda W.
\ee
Hence 
\[ f_4 = \sigma_+^3 \sigma_-^{-3} (\bnp)^{-2}  \zeta^* \dbnp \left(2\pa_1 \Lambda W)\right)_{\bnp, -\tilde a_+}(z_-) \chi_{\delta^*}(z_-),\]
After expanding the derivatives in $f_6$, we find the leading order terms cancel and thus 
\[ \begin{split} f_4 + f_6 =& 2\zeta^* \chi_{\delta^*}(z_-) \sigma_+^2 \sigma_-^{-2} \Bigg[  \sigma_+ \sigma_-^{-1} \frac{\dbnp \cdot \mathring \pa_{z_-^1}\bnp}{(\bnp)^2} (\Lambda_0 \Lambda W)_{\bnp, -\tilde a_+} (z_-) \\
 &\qquad \quad  + \mathring \pa_{z_-^1} (\sigma_+ \sigma_-^{-1} )\left(-\frac{\dbnp}{\bnp}\right) (\Lambda W)_{\bnp, -\tilde a_+} (z_-) + \sigma_+ \sigma_-^{-1}   \left(-\frac{\mathring \pa_{z_-^1} \dbnp}{\bnp}\right) (\Lambda W)_{\bnp, -\tilde a_+} (z_-) \\
 &\qquad \quad  +\mathring \pa_{z_-^1}  \left(\sigma_+ \sigma_-^{-1} \frac{\dot{\tilde a}_+}{\bnp} (\pa_1 W)_{\bnp, -\tilde a_+}(z_-)\chi_{\delta^*}(z_-) \right)  \Bigg] 
\end{split}
\]
Identifying the third term with $2\zeta^* g_2$ and noticing that $|\mathring \pa_{z_-^1} (\sigma_+ \sigma_-^{-1} )| \lesssim 1$ on the support of $\chi_{\delta^*}(z_-)$, we can bound the rest easily as
\begin{align*}
 |\nabla_{z_+} (f_4 + f_6 + 2\zeta^* g_2)| \lesssim \mathbbm{1}_{B_{2\delta^*}}(z_-) \left( \frac{\nu_+}{|\ln \nu_+|} \frac{1}{(\nu_+ + |z_-|)^2 |z_-|} +  \frac{\nu_+^3|\ln \nu_+|}{(\nu_+ + |z_-|)^3|z_-|^2} \right) 
\end{align*}
so that 
 \be \| \PP_{\le L;+} (f_4 + f_6) \|_{\dot H^1(B_1)} \lesssim \|  \PP_{\le L;+} g_2 \|_{\dot H^1} +   \frac{\nu_+}{|\ln \nu_+|} + \nu_+^\frac 32 | \ln \nu_+| \label{eq:estf4+f6}  \ee

\mbox{}

\textit{Estimate $f_5$.} Note that $\nabla_{z_+} f_5 = O\left( (\dbnp)^2 \frac{\nu_+}{(\nu_+ + |z_-|)^4|z_-|}\right) + O\left( (\dbnp)^3 \frac{1}{(\nu_+ + |z_-|)^3|z_-|}\right)$ and is supported within $\{ |z_-| \le 2\delta^*\}$, we can estimate with \eqref{eqL2estPPL+2} with $K = 4, 5$ and obtain
\be 
 \| \PP_{\le L;+} f_5 \|_{\dot H^1(B_1)} \lesssim \frac{\nu_+^\frac 32}{|\ln \nu_+|^2} +   \frac{\nu_+^\frac 52}{|\ln \nu_+|^3}.
\ee 

\mbox{}

\textit{Estimate $f_7$.} We expand the $\pa_{\tau_+}$ derivatives, and add truncation for $\Lambda_{0, z_+} + \Lambda_{z_+}$ to apply \eqref{eqmathringderivativechange2}: 
\begin{align} 
  f_7 =& ( \pa_{\tau_+} + \Lambda_{0, z_+} + \Lambda_{z_+} + 2\zeta^* \chi_{\delta^*}(z_-) \sigma_+^2 \sigma_-^{-2}  \mathring \pa_{z_-^1}) \nonumber \\ 
  & \quad  \left[\sigma_+ \sigma_-^{-1} \bnp^{-1} \left( \dbnp (\Lambda W)_{\bnp, -\tilde a_+} (z_-)- \dot{\tilde a}_+ (\pa_1 W)_{\bnp, -\tilde a_+} (z_-) \right)\right] \nonumber \\
  =& \sigma_+ \sigma_-^{-1} \frac{\ddbnp}{\bnp} (\Lambda W)_{\bnp, -\tilde a_+} (z_-) - \sigma_+ \sigma_-^{-1} \frac{(\dbnp)^2}{(\bnp)^2}  (\Lambda_0 \Lambda W)_{\bnp, -\tilde a_+} (z_-) \label{eqR+otherf7decomp1} \\
  +&(1-\chi_{\delta^*}(z_-)) (\Lambda_{0, z_+} + \Lambda_{z_+})\left(\sigma_+ \sigma_-^{-1} \frac{\dbnp}{\bnp} (\Lambda W)_{\bnp, -\tilde a_+} (z_-)\right) \label{eqR+otherf7decomp2} \\
  +& \chi_{\delta^*}(z_-) \left( \Lambda_{0, z_+} + \Lambda_{z_+} + 2\zeta^* \sigma_+^2 \sigma_-^{-2}  \mathring \pa_{z_-^1} \right) \left(\sigma_+ \sigma_-^{-1} \frac{\dbnp}{\bnp} (\Lambda W)_{\bnp, -\tilde a_+} (z_-)\right) \label{eqR+otherf7decomp3} \\
  -& \sigma_+ \sigma_-^{-1} \bnp^{-1} \ddot{\tilde a}_+ (\pa_1 W)_{\bnp, -\tilde a_+} (z_-) \label{eqR+otherf7decomp4} \\
  +& \dot{\tilde a}_+ ( \pa_{\tau_+} + \Lambda_{0, z_+} + \Lambda_{z_+} + 2\zeta^* \chi_{\delta^*}(z_-) \sigma_+^2 \sigma_-^{-2}  \mathring \pa_{z_-^1}) \left( \sigma_+ \sigma_-^{-1} \bnp^{-1} (\pa_1 W)_{\bnp, -\tilde a_+} (z_-)\right) \label{eqR+otherf7decomp5} 
  \end{align}
  The first term in \eqref{eqR+otherf7decomp1} subtract $g_1$ is supported in $\{ |z_-| \ge \delta^* \}$, where we have 
  \[ |\ddbnp| \lesssim  \frac{\nu_+}{|\ln \nu_+|},\quad \nabla_{z_+} \ddbnp = 0,\qquad {\rm on}\,\, \{ |z_-| \ge \delta^* \}\]
  from Lemma \ref{lem:deriv est bar nu+} and \eqref{eqlocalconst2}. Then we can bound the other terms pointwisely as (in particular applying \eqref{eqmathringderivativechange2} for \eqref{eqR+otherf7decomp3}, and $|\ddot a_+| \lesssim C_2 \nu_+|\ln \nu_+|^{-1}$ from \eqref{eqbootassump7})
  \begin{align*}
  \left| \nabla_{z_+} (\eqref{eqR+otherf7decomp1}  - g_1)\right| &\lesssim  \frac{\nu_+^2}{|\ln \nu_+|^2} \frac{\nu_+}{(\nu_+ + |z_-|)^4 |z_-|} + \frac{\nu_+}{|\ln \nu_+|}  |z_-|^{-3} \mathbbm{1}_{B_{\delta^*}^c}(z_-)  \\
  \left| \nabla_{z_+} \eqref{eqR+otherf7decomp2} \right| &\lesssim  \frac{\nu_+}{|\ln \nu_+|}  |z_-|^{-3} \mathbbm{1}_{B_{\delta^*}^c}(z_-) \\
    \left| \nabla_{z_+} \eqref{eqR+otherf7decomp3} \right| &\lesssim  \frac{\nu_+}{|\ln \nu_+|} |z_-|^{-3} \mathbbm{1}_{B_{2\delta^*}}(z_-) \\
       \left| \nabla_{z_+} \eqref{eqR+otherf7decomp4} \right| &\lesssim  C_2 \frac{\nu_+^2}{|\ln \nu_+|} (\nu_+ + |z_-|)^{-3} |z_-|^{-1} \\
        \left| \nabla_{z_+} \eqref{eqR+otherf7decomp5} \right| &\lesssim \nu_+^2 |\ln \nu_+| (\nu_+ + |z_-|)^{-2} |z_-|^{-2}, \quad{\rm on}\,\,\{ |z_-| \le 1\}.
  \end{align*}
  Therefore, by estimate similar to $f_1$ and \eqref{eqL2estPPL+11} with $K = 4, 5$, we find 
  \be \| \PP_{\le L;+} f_7 \|_{\dot H^1(B_1)} \lesssim \|  \PP_{\le L;+} g_1 \|_{\dot H^1} +   \frac{\nu_+}{|\ln \nu_+|} + \nu_+^\frac 32 \left( C_2 |\ln \nu_+|^{-1} + |\ln \nu_+|\right).  \ee

\mbox{}

\textit{Estimate $f_8$.} Notice that $f_8 = \Lambda_{z_+} \tilde R^{(1)}_{+;{\rm other}}$ and that it is supported within $\{ |z_-| \le 2\delta^* \}$. We clearly can apply \eqref{eqesttbR+other1} to find 
\be
  \| \PP_{\le L;+} f_8 \|_{\dot H^1(B_1)} \lesssim \| \PP_{\le L;+} \tilde R^{(1)}_{+;{\rm other}} \|_{\dot H^2} \lesssim \| \PP_{\le L;+} g_0 \|_{\dot H^2} +   \frac{\nu_+}{|\ln \nu_+|}.
\ee 

Combining these bounds for $\{ f_j \}_{1 \le j \le 8}$ yields (noticing that $\chi_{\rm out}(z_-(z_+)) = 1$ on $B_1$)
\be 
  \|  \PP_{\le L;+} (\tilde R^{(2)}_{+;{\rm other}} \chi_{\rm out}(z_-)) \|_{\dot H^1(B_1)} \lesssim {\rm RHS\,\,of\,\,\eqref{eqcontrolresidualtbR+other}}. \label{eqesttbR+other21}
\ee

\mbox{}

Lastly, for the bound of $\tilde R^{(2)}_{+;{\rm other}}\chi_{\rm out}(z_-)$ outside the lightcone, we exploit $\bar \nu_+$ being independent of $z_+$ to compute
\begin{align*}
 \tilde R^{(2)}_{+;{\rm other}} &=- \left( \sigma_+^3 \sigma_-^{-3} + \sigma_+ \sigma_-^{-1} \frac{(\dbnp)^2}{(\bnp)^2}  \right) (\Lambda_0 \Lambda W)_{\bnu_+, -\tilde a_+}(z_-) + \sigma_+ \sigma_-^{-1} \frac{\ddbnp}{\bnp} (\Lambda W)_{\bnp, -\tilde a_+} (z_-) \\
  &+ \left( 2 \sigma_+^3 \sigma_-^{-3} \frac{\tilde a_+}{\bnp} + 2 \sigma_+ \sigma_-^{-1} \frac{\dbnp \dot{\tilde a}_+}{\bnp^2}\right) (\pa_1 \Lambda W)_{\bnp, -\tilde a_+} (z_-)\\
  &- \sigma_+ \sigma_-^{-1} \frac{\ddot{\tilde a}_+}{\bnp} (\pa_1 W)_{\bnp, -\tilde a_+} (z_-) -  \left( \sigma_+^3 \sigma_-^{-3} \frac{\tilde a_+^2}{\bnp^2} +  \sigma_+ \sigma_-^{-1} \frac{\dot{\tilde a}_+^2}{\bnp^2}\right) (\pa_1^2 W)_{\bnp, -\tilde a_+} (z_-) \\
  &+(\Lambda_{0, z_+} + \Lambda_{z_+})\left[\sigma_+ \sigma_-^{-1} \bnp^{-1} \left( \dbnp (\Lambda W)_{\bnp, -\tilde a_+} (z_-)- \dot{\tilde a}_+ (\pa_1 W)_{\bnp, -\tilde a_+} (z_-) \right)\right], \quad {\rm for}\,\,|z_+| \ge 1.
\end{align*}
The additional decay $|\Lambda_0 \Lambda W| \lesssim \la y \ra^{-4}$ and similar estimates for \eqref{eqR+otherf7decomp1}-\eqref{eqR+otherf7decomp2}, \eqref{eqR+otherf7decomp4}-\eqref{eqR+otherf7decomp5} imply 
\be  \|  \PP_{\le L;+} (\tilde R^{(2)}_{+;{\rm other}} \chi_{\rm out}(z_-)) \|_{\dot H^1(B_1^c)} \lesssim  \frac{\nu_+}{|\ln \nu_+|} + |\nu_+|^3 |\ln \nu_+|^2 + C_2 \frac{\nu_+^2 }{|\ln \nu_+|}. \label{eqesttbR+other22} \ee 
These three estimates \eqref{eqesttbR+other1}, \eqref{eqesttbR+other21}, and \eqref{eqesttbR+other22} imply \eqref{eqcontrolresidualtbR+other}. 

\mbox{}

\underline{\textit{2.2. Boundedness of leading order terms.}} Now we aim to show 
\be 
  \| \PP_{\le L;+} g_0 \|_{\dot \HH^2_{\nu_+}} + \sum_{j = 1}^4   \| \PP_{\le L;+} g_j \|_{\dot H^1}  \lesssim  C_2^\frac 34 \ln(C_2) \frac{\nu_+(\tau_+)}{|\ln \nu_+(\tau_+)|}. \label{eqtbR+otherYoungineqform}
\ee 
This will imply \eqref{eqestresidualenergylow2} by bounding $\ln(C_2) \lesssim C_2^\frac 18$. \
From \eqref{eqbootassump4} and \eqref{eqlocalconst22}, plus applying \eqref{id:deriv est bar nu+2} for $n = 2$ and $n = 1$, we have the pointwise estimates: 
\begin{align}
 |\nabla_{z_+}^2 g_0| + \sum_{j=1}^4 |\nabla_{z_+} g_j| \lesssim \frac{\min \left\{C_2,  \sfd(|z_-|)^{-2}  \right\} }{(\nu_+ + |z_-|)|z_-|^2} \frac{\nu_+}{|\ln \nu_+|}\mathbbm{1}_{B_{2\delta^*}}(z_-) \label{eqpointwiseg012} 
\end{align}
We will show these pointwise bounds are sufficient to imply \eqref{eqtbR+otherYoungineqform}. We will estimate $g_0$ for instance using \eqref{eqpointwiseg012} and those for $g_1, g_2, g_3, g_4$ follow verbatim.

From \eqref{eqpointestPPL+1} with $K = 3, 5$, we have 
\begin{align*}
  \left|\PP_{\le L;+} \nabla_{z_+}^2 g_0 \right|(\zeta_+) \lesssim \min \left\{C_2 |\ln (\zeta_+ - \zeta^*)|,  |\zeta_+ - \zeta^*|^{-2} \right\} \frac{\nu_+}{|\ln \nu_+|} \mathbbm{1}_{[\zeta^* - \delta^*, \zeta^* + \delta^*]}(\zeta_+).
\end{align*}
When $C_2 \lesssim 1$, this easily implies the simpler estimate in \eqref{eqtbR+otherYoungineqform}. Now we assume $C_2 \ge (\delta^*)^{-2}$ and denote $\bar \delta := C_2^{-\frac 12} \le \delta^*$. We compute 
\begin{align*}
  \| \PP_{\le L;+} g_0 \|_{\dot H^2}^2 \lesssim& \frac{\nu_+^2}{|\ln \nu_+|^2} \left[  \int_0^{\bar \delta} C_2^2 |\ln \tilde \zeta_+|^2 d\tilde \zeta_+ + \int_{\bar\delta}^{\delta^*}  |\tilde \zeta|^{-4} d \tilde \zeta_+ \right] \\
  \lesssim& \left( \bar \delta |\ln \bar \delta|^2 C_2^2 + \bar \delta^{-3} \right) \frac{\nu_+^2}{|\ln \nu_+|^2} \lesssim C_2^\frac 32   (\ln (C_2))^2  \frac{\nu_+^2}{|\ln \nu_+|^2}. 
\end{align*}
This verifies that $g_0$ for \eqref{eqtbR+otherYoungineqform}. With bounds of $\{ g_j \}_{1 \le j \le 4}$ following the same computation, the proof of \eqref{eqtbR+otherYoungineqform} and hence this lemma are concluded. 
\end{proof}

Next, we estimate the residual terms depending on $\tilde w_+^{(1)}, \tilde \e^{(1)}_+$, namely the source terms in the second line of \eqref{eqevowlow1}. Since the smallness of $\tilde \e_+^{(1)}, \tilde w_+^{(1)}$ hold only on $\Gamma_{\tilde \tau}$ (see Lemma \ref{lem: basic tbew}), while we need to estimate spatial integral in $z_+$-coordinate, we will derive space-time estimates for these terms.

The following lemma treats the potential term and the nonlinearity. 
We stress that the smallness of the potential from the other bubble $V_+^{(1)}$ comes from the low-frequency projection $\PP_{\le L;+}$.

\begin{lemma} \label{lemestte1depresi} Under the assumption of Proposition \ref{proplowfreqest}, for $\tau_+ \in [\tau_{+, 0}, \tilde \tau_1 - \tilde \tau^*]$ with $\tilde \tau^*$ from \eqref{eq:def tilde tau* Lorentz}, we have 
\begin{align}
  \|   \PP_{\le L ;+} (\tilde V^{(1)}_+ \tilde \e^{(1)}_+)(\tau_+) \tilde \chi_+\|_{\dot H^1(\RR^4)}^2 &\lesssim  \nu_+ \frakb_2^2 \label{eqtimewiselowfreqest1} \\
    \| \tilde N_+ (\tilde \e^{(1)}_+(\tau_+)) \tilde \chi_+ \|_{\dot H^1(\RR^4)} &\lesssim (\fraka_8^2 + \nu_+^{-\frac 14} \fraka_{16}) \frakb_4 + \nu_+^{-\frac 14}\fraka_{32}^2 +\nu_+ \fraka_8^2 + \fraka_8^3
    \label{eqtimewiselowfreqest2}
\end{align}
where with $R := 1 + \delta''^*$, 
\begin{align}
\frakb_2(\tau_+)^2 &:=  \sum_{j = 0, 1} \left( \left\|  \frac{\nabla_{z_+} \tilde \e_+^{(1)}(\tau_+)}{  |\cdot +j \zeta^* \vec e_1|} \right \|_{L^2(B_R)}^2   +  \left\| \frac{\nu_+^\frac 12 \tilde \e_+^{(1)}(\tau_+) }{(\nu_+ + |\cdot +j \zeta^* \vec e_1|)^\frac 52}  \right \|_{L^2(B_R)}^2 \right)
\\
   \fraka_p (\tau_+)&:= \| \tilde \e_+^{(1)}(\tau_+) \|_{L^p(B_R)}\quad {\rm for}\,\,p \in \{ 8, 16, 32\}; \qquad \frakb_4(\tau_+) :=\| \tilde \e_+^{(1)}(\tau_+) \|_{\dot W^{1, 4}(B_R)}.
   \end{align}

   Consequently, for $\tau_{+, 1} \in [\tau_{+, 0}, \tilde \tau_1 - \tilde \tau^* - 1]$, we have 
   \be 
   \int_{\tau_{+, 1}}^{\tau_{+, 1} + 1} \|  \PP_{\le L ;+} (\tilde V^{(1)}_+ \tilde \e^{(1)}_+ + \tilde N_+(\e_+^{(1)})(\tau_+) \tilde \chi_+ \|_{\dot H^1(\RR^4)}^2 d\tau_+ \lesssim \nu_+(\tau_{+, 1})^\frac 52 \label{eq:space time low pot non est}
   \ee 
\end{lemma}

\begin{proof}
\underline{1. Time-wise estimate.} We first verify \eqref{eqtimewiselowfreqest1}-\eqref{eqtimewiselowfreqest2}. 

\textit{1.1. Proof of \eqref{eqtimewiselowfreqest2}.} Note that the computation \eqref{eq: nonlinearity est1} using Sobolev embedding and H\"older's inequality  (namely the proof of \eqref{eq: nonlinearity est} in Lemma \ref{lem: basic est boot}) implies 
\[   \| \tilde N_+ (\tilde \e^{(1)}_+(\tau_+)) \|_{\dot H^1(B_R)} \lesssim (\fraka_8^2 + \nu_+^{-\frac 14} \fraka_{16}) \frakb_4 + \nu_+^{-\frac 14}\fraka_{32}^2.
\]
From the definition of $\tilde \chi_+$ \eqref{eq:def tilde chi}, it suffices to control when $\nabla_{z_+}$ hits $\tilde \chi_+$, namely 
\be 
   \| \tilde N_+ (\tilde \e^{(1)}_+(\tau_+)) \|_{L^2(B_R - B_1)} \lesssim \nu_+ \fraka_8^2 + \fraka_8^3,
\ee 
which is straightforward by definition of $\tilde N_+(\tilde \e_+^{(1)})$ \eqref{eqdeftildeN+}, thanks to the $O(\nu_+)$ pointwise bound of $W_{\nu_+, a_+}$ and $W_{+;other}(z_-)$ in this region, and the finiteness of the volume $|B_R - B_1|$. 

\textit{1.2. Proof of \eqref{eqtimewiselowfreqest1}.}
From the definition of $\tilde V^{(1)}_+$ \eqref{eqdeftildeV1+}, it satisfies the same pointwise estimate \eqref{eqestV_+(1)} with $V_+^{(1)}$ (defined in \eqref{eqdefV1+}). Therefore, similar to \eqref{eqestV_+(1)2}, we have 
\[   \|  \tilde V^{(1)}_+ \tilde \e^{(1)}_+ \|_{\dot H^1(B_{10\delta^*})}^2 \lesssim  \nu_+ \left( \left\|  |\cdot|^{-1} \nabla_{z_+} \tilde \e_+^{(1)}\right \|_{L^2(B_{10\delta^*})}^2 + 
   \left\| \nu_+^\frac 12  (\nu_+ + |\cdot|)^{-\frac 52} \tilde \e_+^{(1)} \right \|_{L^2(B_{10\delta^*})}^2 \right) \le \nu_+ \frakb_2^2. \]
  In the region outside $B_{10\delta^*}$, we compute
  \begin{align*}
  &  \|  \PP_{\le L ;+} (\tilde V^{(1)}_+ \tilde \e^{(1)}_+)(\tau_+) \|_{\dot H^1(B_R - B_{10\delta^*})}^2 \\
  \lesssim& \left\|  \PP_{\le L ;+} \left(\tilde \e^{(1)}_+(\tau_+)   \nabla_{z_+} \tilde V^{(1)}_+  \right)   \right\|_{L^2(B_R - B_{10\delta^*})}^2 + \left\|  \PP_{\le L ;+} \left( \tilde V^{(1)}_+     \nabla_{z_+} \tilde \e^{(1)}_+(\tau_+) \right)   \right\|_{L^2(B_R - B_{10\delta^*})}^2\\ 
  \lesssim & \nu_+ \left(  \left\| \frac{\nu_+^\frac 12 \tilde \e_+^{(1)}(\tau_+) }{(\nu_+ + |\cdot + \zeta^* \vec e_1|)^\frac 52}  \right \|_{L^2(B_R)}^2 +  \left\|  \frac{\nabla_{z_+} \tilde \e_+^{(1)}(\tau_+)}{  |\cdot + \zeta^* \vec e_1|} \right \|_{L^2(B_R)}^2 \right) \le \nu_+ \frakb_2^2
  \end{align*} 
  where in the last inequality we exploit Lemma \ref{lemlowfreqabstractest} (3) with $h$ in \eqref{eqL2estPPL+3} as
  \begin{align*}
  \nu_+^{-\frac 12} (\nu_+ + |z_+ + \zeta^* \vec e_1|)^\frac 52 |\nabla_{z_+} \tilde V^{(1)}_+| \lesssim& \nu_+^\frac 32 (\nu + |z_+ + \zeta^* \vec e_1|)^{-\frac 52}, \\
  |z_+ + \zeta^* \vec e_1| |\tilde V^{(1)}_+| \lesssim& \nu_+^2 (\nu + |z_+ + \zeta^* \vec e_1|)^{-3}. 
  \end{align*}
  Finally, on the support of $\nabla_{z_+}\tilde \chi_+$, $|\tilde V_+^{(1)}| \lesssim \nu_+^2$, so that
  \[\|  \PP_{\le L ;+} (\tilde V^{(1)}_+ \tilde \e^{(1)}_+)(\tau_+) \|_{L^2(B_R - B_1)}^2 \lesssim \nu_+ \frakb_2^2. \]
Combining these three estimates leads to \eqref{eqtimewiselowfreqest1}.

\mbox{}

\underline{2. Space-time estimate.} From \eqref{eqtimewiselowfreqest1}-\eqref{eqtimewiselowfreqest2}, the boundedness of \eqref{eq:space time low pot non est} is reduced to 
is reduced to bound the time integrals of $\frakb_p, \fraka_p$ and $\nu_+$ to some power. 

We claim the following time-integral estimates for $\frakb_p, \fraka_q$: 
\begin{align}
 \| \frakb_p \|_{L^p([\tau_+, \tau_+ + 1])} &\lesssim C_2 \nu_+(\tau_+) | \ln \nu_+(\tau_+)|, \quad {\rm for}\,\, p \in \{2, 4 \}; \label{eq integral frakb}\\
 \| \fraka_q \|_{L^q([\tau_+, \tau_+ + 1])} &\lesssim (C_2 \nu_+(\tau_+) | \ln \nu_+(\tau_+)|)^{1 - \frac 4q},\quad {\rm for}\,\, q \in \{8, 16, 32 \}. \label{eq integral fraka}
\end{align}
Indeed, 
recall from the property of $\tilde \tau^*$ \eqref{eq:def tilde tau* Lorentz1} that for fixed $\tau_+$
\be \{ (\tau_+, z_+) \in [\tau_{+, 1}, \tau_{+, 1} + 1] \times B_R\} \subset \cup_{\tilde \tau \in [\tau_{+, 1} - A_+, \tau_{+, 1} + \tilde \tau^*]} (\Gamma_{\tilde \tau} \cap \Omega_+). 
\label{eqinclusionRltildetau*} \ee
where $\Omega_+ = \{ |z_+| \le R_* \}$ as in Lemma \ref{lem: basic tbew}, $A_+ \sim 1$ is defined in \eqref{eq:def Apm}, and $\tau_{+, 1} \ge \tau_{+, 0} \ge \tilde \tau_0 + A_+$ from Lemma \ref{lem:initialization-1}. 
Hence we can estimate for $\frakb_4$ (for instance) as:
\begin{align*}
    \| \frakb_4 \|_{L^4([\tau_{+, 1}, \tau_{+ ,1} + 1])}^4& = \int_{\tau_{+, 1}}^{\tau_{+, 1}+1}\int_{B_R} |\nabla_{z_+} \tilde \e^{(1)}_+|^4 dz_+ d\tau_+ \\
    &\le \int_{\tau_{+, 1} - A_+}^{\tau_{+, 1} + \tilde \tau^*} \int_{\Omega_+} |\nabla_{z_+} \tilde \e^{(1)}_+|^4 \det\frac{\pa (\tau_+, z_+)}{\pa(\tilde \tau, \tilde z)} d\tilde z d\tilde \tau\\ &\lesssim  \| \nabla_{z_+} \tilde \e^{(1)}_+ \|_{L^4(\cup_{I_k + [-\tilde \tau^*, \tilde \tau^*]}(\Gamma_{\tilde \tau} \cap \Omega_+))}^4 \lesssim (C_2 \nu_+ |\ln \nu_+|)^4.
\end{align*}
Here we computed from the change of variables \eqref{eqdeftildetauzpm} and \eqref{eqLorentzss} that
\[ \frac{\pa(\tilde \tau, \tilde z)}{\pa (\tau_+, z_+)} = \begin{pmatrix}
    1 & -(\nabla_{z_+} \frakf_+)^\top \\ 0 & \frac{\pa z}{\pa z_+}
\end{pmatrix}, \quad \frac{\pa z}{\pa z_\pm} = \begin{pmatrix}
        \sigma_+^2 &  - \kappa \sigma_+ (z')^\top \\ 0 & \sigma_+ I_3
    \end{pmatrix},\]
    so that $\det\frac{\pa(\tilde \tau, \tilde z)}{\pa (\tau_+, z_+)} = \sigma_+^5 \sim 1$ on $\Omega_+$.
The other inequalities in \eqref{eq integral frakb}-\eqref{eq integral fraka} can be proven similarly using the corresponding bounds of $\tilde \e_+^{(1)}$ from Lemma \ref{lem: basic tbew} (1).

Finally, we plug \eqref{eqtimewiselowfreqest1}-\eqref{eqtimewiselowfreqest2} into \eqref{eq:space time low pot non est} and apply \eqref{eq integral frakb}-\eqref{eq integral fraka} and local constant property of $\nu_+$ to find that (denoting $I := [\tau_{+,1}, \tau_{+, 1}+1]$)
\begin{align*}
    {\rm LHS \,\, of\,\,\eqref{eq:space time low pot non est}} \lesssim& \nu_+ \| \frakb_2\|_{L^2(I)}^2 + (\| \fraka_8\|_{L^8(I)}^2 + \nu_+^{-\frac 14} \| \fraka_{16}\|_{L^{16}(I)})^2 \| \frakb_4\|_{L^4(I)}^2 + \\
    +& \nu_+^{-\frac 12} \| \fraka_{32}\|_{L^{32}(I)}^4  + \nu_+^2 \| \fraka_8\|_{L^8(I)}^4 + \| \fraka_8\|_{L^8(I)}^6 \\
    \lesssim& \nu_+ (C_2 \nu_+|\ln \nu_+|)^2 + (C_2 \nu_+|\ln \nu_+| + \nu_+^{-\frac 14} (C_2 \nu_+|\ln \nu_+|)^\frac 34)^2 (C_2 \nu_+|\ln \nu_+|)^2 \\
    +&\nu_+^{-\frac 12} (C_2 \nu_+|\ln \nu_+|)^\frac 72 + \nu_+^2 (C_2 \nu_+|\ln \nu_+|)^2 + (C_2 \nu_+|\ln \nu_+|)^3 \\
    \lesssim& (C_2 \nu_+ |\ln \nu_+|)^\frac 72 \nu_+^{-\frac 12} \lesssim \nu_+^\frac 52. 
\end{align*}

\end{proof}

Lastly, we estimate the commutator of low frequency projection with shifted radial potential $V^{(0)}_{\nu_+, a_+}$ in \eqref{eqevowlow1}. We will employ the middle frequency Morawetz estimate Proposition \ref{propmidfreqest}. 

\begin{lemma} \label{lemestte1depresi2} Under the assumption of Proposition \ref{proplowfreqest}, for $\tau_+ \in [\tau_{+, 0}, \tilde \tau_1 - \tilde \tau^* - 1]$ with $\tilde \tau^*$ from \eqref{eq:def tilde tau* Lorentz}, we have  
   \be 
   \int_{\tau_+}^{\tau_+ + 1} \| [\PP_{\le L; +}, V_{\nu_+, a_+}^{(0)}] \tilde w_+^{(1)}(\tilde \tau_+) \tilde \chi_+ \|_{\dot H^1(\RR^4)}^2 d\tilde \tau_+ \lesssim \nu_+(\tau_+)^\frac 52 \label{eq: w+1 time ave est}
   \ee 
\end{lemma}
\begin{proof} We will partition the spatial integral domain into $B_{\delta^*}$ and $B_R - B_{\delta^*}$ with $R = 1+\delta''^*$ (thanks to the support of $\tilde \chi_+$ \eqref{eq:def tilde chi}). 

\underline{1. On $B_R - B_{\delta^*}$. } Since $| V^{(0)}_{\nu_+, a_+}| + |\nabla_{z_+} V^{(0)}_{\nu_+, a_+}| \lesssim \nu_+^2$ in this range, we have 
\[  \| [\PP_{\le L; +}, V_{\nu_+, a_+}^{(0)}] \tilde w_+^{(1)}(\tilde \tau_+) \tilde \chi_+ \|_{\dot H^1(B_R - B_{\delta^*})} \lesssim \nu_+^2 \| \tilde w_+^{(1)} \|_{H^1(B_R - B_{\delta^*})}. \]
So similar to the time-integral computations as in Step 2 of the proof of Lemma \ref{lemestte1depresi}, we can apply \eqref{eqinclusionRltildetau*} removing $\{ |z_+| \le \delta^*\}$ on both sides, and  \eqref{eq: tilde w_+1 est 2} to see 
 \be 
   \int_{\tau_+}^{\tau_+ + 1} \| [\PP_{\le L; +}, V_{\nu_+, a_+}^{(0)}] \tilde w_+^{(1)}(\tilde \tau_+) \tilde \chi_+ \|_{\dot H^1(B_{\delta^*}^c)}^2 d\tilde \tau_+ \lesssim \nu_+(\tau_+)^{\frac{23}4} \le \nu_+(\tau_+)^\frac 52.  \label{eqcommutatorexterior}
\ee 

\underline{2. On $B_{\delta^*}$. } By Taylor's expansion, we decompose the potential as 
\[ V^{(0)}_{\nu_+, a_+} = V^{(0)}_{\nu_+} - a_+ \pa_1 V^{(0)}_{\nu_+} + \int_0^{a_+} (a_+ - \tilde a) \pa_1^2 V^{(0)}_{\nu_+, \tilde a} d\tilde a.\]
Since the radial potential $V^{(0)}_{\nu_+}$ is commutable with $\PP_{\le L;+}$, we decompose 
\begin{align}
    & \| [\PP_{\le L; +}, V_{\nu_+, a_+}^{(0)}] \tilde w_+^{(1)}(\tilde \tau_+) \tilde \chi_+ \|_{\dot H^1(B_{\delta^*})}\nonumber  \\
     \le & \| [\PP_{\le L; +}, a_+ \pa_1 V_{\nu_+}^{(0)}] w_+^{(1)}(\tilde \tau_+)\|_{\dot H^1(B_{\delta^*})} + \| [\PP_{\le L; +}, a_+ \pa_1 V_{\nu_+}^{(0)}](\tilde w_+^{(1)} -  w_+^{(1)})(\tilde \tau_+)\|_{\dot H^1(B_{\delta^*})}\nonumber \\
     +& \| [\PP_{\le L; +},\int_0^{a_+} (a_+ - \tilde a) \pa_1^2 V^{(0)}_{\nu_+, \tilde a} d\tilde a] \tilde w_+^{(1)}(\tilde \tau_+) \|_{\dot H^1(B_{\delta^*})} =: J_1 + J_2 + J_3. \label{eq:decomp J1J2J3}
\end{align}
Now we evaluate $J_1, J_2, J_3$ and their $L^2([\tau_{+, 1}, \tau_{+, 1}+ 1])$ estimate. We record the direct pointwise bound for $V^{(0)}_{\nu_+, \tilde a}$ with any $|\tilde a| \lesssim \nu^2|\ln \nu|^2 \ll \nu$:
\be 
  |\nabla_{z_+}^k V^{(0)}_{\nu_+, \tilde a}| \lesssim \frac{\nu_+^2}{(\nu_+ + |z_+|)^{4+k}},\quad \forall\,\, k \ge 0.  \label{eq:pointwise V0nu+}
\ee 

\textit{2.1. Estimate of $J_1$.} Notice that $\pa_1 V^{(0)}_{\nu_+} = \frac{z_1}{|z|}\pa_r V^{(0)}_{\nu_+}$ belongs to the first spherical class. The recurrence formula \eqref{eq: recurrenct Y0n} indicates that $[\PP_{\le L; +}, a_+ \pa_1 V_{\nu_+}^{(0)}]$ vanishes on all spherical classes except $L, L+1$. Hence recalling the notations $\PP_{\sim L; +}, \frakQ_{\nu_+}$ in Proposition \ref{propmidfreqest}, and with the pointwise bound \eqref{eq:pointwise V0nu+}, we have 
\begin{align}
    J_1 &= \| [\PP_{\le L; +}, a_+ \pa_1 V_{\nu_+}^{(0)}] \PP_{\sim L;+}w_+^{(1)}(\tilde \tau_+)\|_{\dot H^1(B_{\delta^*})} \nonumber \\
        &\lesssim |a_+| \sum_{k = 0, 1} \left\| \frac{\nu^2 \nabla_{z_+}^k (\PP_{\sim L;+}w_+^{(1)})}{(\nu_+ + |z_+|)^{6-k}}\right\|_{L^2(B_{\delta^*})} 
    \lesssim |a_+| \nu_+^{-\frac 32} \frakQ_{\nu_+}[\PP_{\sim L;+}w_+^{(1)}(\tilde \tau_+)]^\frac 12. \label{eq:timewise bound J1}
\end{align}
Hence by Proposition \ref{propmidfreqest} and $|a_+| \lesssim \nu_+^2 |\ln \nu_+|^2$, we have 
\be 
  \int_{\tau_+}^{\tau_+ + 1} J_1(\tilde \tau_+)^2 d\tilde \tau_+ \lesssim \nu_+ |\ln \nu_+|^4 \cdot C_3^2 \frac{\nu_+^2}{|\ln \nu_+|^2} \lesssim \nu_+^\frac 52. \label{eq: time est J1}
\ee 

\textit{2.2. Estimate of $J_2$ and $J_3$.} For $J_2$, as discussed above, we can apply $\PP_{\sim L;+}$ to the variable$\tilde w_+^{(1)} - w_+^{(1)}$ in $J_2$. Recall its formula in \eqref{id:formula-tilde-w1+ diff}. The first term has smallness $\| (\nu - \bnp) \PP_{\sim L;+}\tilde \phi_{\nu_+, a_+}^{(1)} \|_{\HH^2_{\nu_+}(B_{\delta^*})} \lesssim (\nu_+ |\ln \nu_+|^2)^{L-1}$ in middle frequency projection by Lemma \ref{lem: a shift high freq} (2), and the second term has vanishing near $z_+ = 0$ by Taylor's expansion: with $f(z_+) = W_{\nu, -a}(z_-(z_+))\,\,{\rm or}\,\,W_{\bnp, -\tilde a_+}(z_-(z_+))$, 
\be
 |\nabla_{z_+}^k \PP_{\sim L;+}(\sigma_+ \sigma_-^{-1} f)| \lesssim_k \nu_+ |z_+|^{L-1-k},\quad \forall k \ge 0,\quad {\rm on}\,\,\{ |z_+| \le \delta^*\}.
\ee 
Hence similar to the computation of $J_1$ \eqref{eq:timewise bound J1}, with $L \ge 10$, with $L \ge 10$, 
\begin{align*}
    J_2 \lesssim |a_+| \left[ \nu_+^{-2} (\nu_+ |\ln \nu_+|^2)^{L-1} + \sum_{k = 0, 1} \left\|\nu^2 (\nu_+ + |z_+|)^{-(6-k)} \nu |z_+|^{L-1-k}  \right\|_{L^2(B_{\delta^*})} \right] \lesssim \nu_+^3.\lesssim \nu_+^3.
\end{align*}

For $J_3$, we use the estimate \eqref{eq:pointwise V0nu+} for the residual potential, and $\| \tilde w_+^{(1)}\|_{\HH^2_\nu(B_{\delta^*})} \lesssim C_3 \nu|\ln \nu|^{-1}$ from \eqref{eq: bootstrap bound w+} and \eqref{eq: tilde w_+1 est 2}, to obtain 
\be 
 J_3 \lesssim |a_+|^2 \sum_{k = 0, 1} \left\| \frac{\nu^2 \nabla_{z_+}^k w_+^{(1)})}{(\nu_+ + |z_+|)^{7-k}}\right\|_{L^2(B_{\delta^*})} \lesssim |a_+|^2 \nu_+^{-3} \cdot C_3 \nu_+|\ln \nu_+|^{-1} \lesssim C_3 \nu_+^2 |\ln \nu|^3. 
\ee 

These timewise bounds clearly imply
\be 
\int_{\tau_+}^{\tau_+ + 1} (J_2(\tilde \tau_+)^2 + J_3(\tilde \tau_+)^2) d\tilde \tau_+  \lesssim \nu_+^3. \label{eq: time est J23} 
\ee 

Finally, \eqref{eq: time est J1} and \eqref{eq: time est J23} leads to $ \int_{\tau_+}^{\tau_+ + 1} \| [\PP_{\le L; +}, V_{\nu_+, a_+}^{(0)}] \tilde w_+^{(1)}(\tilde \tau_+) \tilde \chi_+ \|_{\dot H^1(B_{\delta^*})}^2 d\tilde \tau_+ \lesssim \nu_+(\tau_+)^\frac 52$, which combined with \eqref{eqcommutatorexterior} concludes \eqref{eq: w+1 time ave est}.
\end{proof}

\subsection{Modulation coercivity and further correction for energy}\label{subsec:mod-coercivity-and-energy-corrections}

 For notational simplicity, we denote 
\be \calE_+(\tau_+) :=  \| \tbw_{low;+} \|_{\dot \HH^2_{\nu_+} \times \dot H^1}^2. \ee 
 
\begin{lemma}\label{lemsecondcorenergy}
    Under the assumption of Proposition \ref{proplowfreqest}, for $\tau_+ \in [\tilde \tau_0, \tilde \tau_1 - \tilde \tau^*]$, we define the correction functional\footnote{This is similar to $\calF_{int, \pm}$ from \eqref{eq:def calF int pm}.}
    \be
\calF(\tau_+) := \left(\tilde w_{low;+}^{(1)}, H_{0, \nu_+, a_+} \tilde \Phi_{+, cor} \right).
 \label{eqdefcorrecfunc}
    \ee 
    where $\tilde \Phi_{+, cor} = \tilde \Phi_{+, cor}(\tau_+, z_+)$ is defined as 
    \begin{align}
 \tilde \Phi_{+, cor} &= -\a_+ (\dot \nu_+ \pa_{\nu_+} + \dot a_+ \pa_{a_+})[\nu_+^{-1} (\Lambda W)_{\nu_+, a_+}] - \beta_+ (\dot \nu_+ \pa_{\nu_+} + \dot a_+ \pa_{a_+})[\nu_+^{-2} (\pa_1 W)_{\nu_+, a_+}] \nonumber \\
 &=\frac{\a_+ \dot \nu_+}{\nu_+^2} (\Phi_0)_{\nu_+, a_+} + \frac{\a_+ \dot a_+ }{\nu_+^2} (\pa_1 \Lambda W)_{\nu_+, a_+} + \frac{\beta_+ \dot \nu_+}{\nu_+^3} (\Phi_1)_{\nu_+, a_+} + \frac{\beta_+ \dot a_+}{\nu_+^3} (\pa_1^2 W)_{\nu_+, a_+}. \label{eq:def tilde Phi pm cor}
\end{align}
    Then with $\tilde \tau_0$ large enough, we have 
    \be |\calF(\tau_+)| \lesssim \frac{\nu}{|\ln \nu|} \calE_+(\tau_+)^\frac 12
 \label{eqestofcalF}
    \ee 
    and
    \be \label{eqidentitySPSPcontri}
    \begin{split}
&\Bigg| \left( \tbw_{low;+}, \begin{pmatrix} H_{0, \nu_+, a_+}^2 & -\Lambda_0 V^{(0)}_{\nu_+, a_+} \\ -\Lambda_0 V^{(0)}_{\nu_+, a_+} & H_{0, \nu_+, a_+} \end{pmatrix} \PP_{\le L;+} [(\tbMod + \tbMod')\chi_{\nu^{-1}}] \right) \\
&\qquad \qquad - \pa_{\tau_+} \calF + 3\kappa_M (\dot \a_+)^2 + 3\kappa_M'\frac{(\dot \beta_+)^2}{\nu_+^{2}} \Bigg|\\
\le & (C_{cut} M^{-2} + C_{cut'}M^{-3} )\calE_+ + O\left(\frac{\nu_+}{|\ln \nu_+|} \right)\calE_+^\frac 12 + O\left(\frac{\nu_+^2}{|\ln \nu_+|^2} \right)
\end{split}
    \ee 
\end{lemma}

\begin{proof} Throughout the proof, we will often omit the subscripts $\bm \phi = \bm \phi_{\nu_+, a_+}$, $\bm \psi = \bm \psi_{\nu_+, a_+}$ (and so are their components), $V^{(0)} = V_{\nu_+, a_+}^{(0)}$ to simplify the notation. 

To begin with, we claim the following bound of the residual of modulation terms 
\begin{align} \label{eq:high freq bound tbMod}
  \bm R_{Mod} :=(\tbMod + \tbMod') - \PP_{\le L;+} [(\tbMod + \tbMod')\chi_{\nu^{-1}}]  = O_{(\dot \HH^2_{\nu_+} \times \dot H^1)(\RR^4)} (\nu|\ln \nu|^{-2}),
\end{align}
which clearly implies that 
\be \label{eq:high freq bound tbMod2}
\left| \left( \tbw_{low;+}, \begin{pmatrix} H_{0, \nu_+, a_+}^2 & -\Lambda_0 V^{(0)}_{\nu_+, a_+} \\ -\Lambda_0 V^{(0)}_{\nu_+, a_+} & H_{0, \nu_+, a_+} \end{pmatrix} \bm R_{Mod} \right) \right|
\lesssim \frac{\nu_+}{|\ln \nu_+|^2} \calE_+^\frac 12,
\ee 
so that we can remove the $\PP_{\le L;+}$ and $\chi_{\nu^{-1}}$ in \eqref{eqidentitySPSPcontri} in the rest of the proof.
Indeed, we only bound $\tbMod$ as an example, and $\tbMod'$ follows similarly. Recall the definitions \eqref{eqdeftbSPSP} and \eqref{id:psp-phi}. We first estimate bound the oscillation of $\bnp$: using $|\nabla_{z_+}^k(\bnp - \bnp\big|_{z_+ = 0})| \lesssim |z_+|^{-k}\frac{\nu_+}{|\ln \nu_+|}\mathbbm{1}_{B_{\delta^*}}(z_-)$ from the definition \eqref{eqdefbarnu+} and Lemma \ref{lem:deriv est bar nu+}, we have 
\[
\begin{split}
  & \| \PP_{> L;+} \left(c_I(\nu_+)(\bnp - \bnp\big|_{z_+ = 0}) \bm \phi_{\nu_+, a_+}\right)  \|_{(\dot \HH^2_{\nu_+} \times \dot H^1)(\RR^4)}\\
   \le & \| c_I(\nu_+) (\bnp - \bnp\big|_{z_+ = 0}) \nu_+^{-1} \Lambda W_{\nu_+, a_+}  \|_{\dot H^1_{z_+}(\{ |z_-| \le \delta^*\})} \lesssim \nu|\ln \nu|^{-2}.
   \end{split}
\]
The remaining part can be bounded using the high frequency projection and Lemma \ref{lem: a shift high freq} as (with $L \ge 3$)
\[
\begin{split}
&\left\| \PP_{> L;+} \left(-\pa_{\tau_+}\left( \a_+  \bm \phi_{\nu_+, a_+} \right) + \left( \l(\nu_+) \a_+ - c_I(\nu_+) \bar \nu_+\big|_{z_+ = 0} \right) \bm \phi_{\nu_+, a_+}\right)  \right\|_{(\dot \HH^2_{\nu_+} \times \dot H^1)(\RR^4)} \\
\lesssim &(|\a_+| + |\dot \a_+|) \nu_+^{-1} (a_+ /\nu_+)^{L-1} \lesssim \nu|\ln \nu|^{-2}.
\end{split}
\] 
That concludes the estimate for $\PP_{>L; +}\tbMod$ in \eqref{eq:high freq bound tbMod}. For the truncation part, we clearly see
\[
\begin{split} 
(1-\chi_{\nu^{-1}})\tbMod =& \begin{pmatrix}
    0 \\
    (1-\chi_{\nu^{-1}}) \left[ -\a_+ \pa_{\tau_+} - \dot \a_+ + \l(\nu_+) \a_+ - c_I(\nu_+) \bar \nu_+\big|_{z_+ = 0}\right] (\nu_+^{-1}(\Lambda W)_{\nu_+}) 
\end{pmatrix} \\
=& O_{(\dot \HH^2_{\nu_+} \times \dot H^1)(\RR^4)} (C_2 \nu^2 |\ln \nu|^{-1}) \end{split}\]
These two bounds conclude the estimate for $\tbMod$ part in $\bm R_{Mod}$ in \eqref{eq:high freq bound tbMod}, and the counterpart for $\tbMod'$ can be shown similarly. 

\mbox{}

    \underline{1. Modulation coercivity for $\dot \a_+$.} Recall from \eqref{eqdeftbSPSP} and \eqref{id:psp-phi} that
    \begin{align*}
    \tbMod &= -(\dot \a_+ - \l \a_+ + c_I\bar \nu_+) \bm \phi - \a \pa_{\tau_+}\bm \phi \\
    &= -(\dot \a_+ - \l\a_+ + c_I\bar \nu_+) \begin{pmatrix}
        \phi^{(1)} \\ (\Lambda_{z_+} + \l)\phi^{(1)} + \nu^{-1}_+ (\Lambda W)_{\nu_+, a_+} 
    \end{pmatrix} \\
   &\qquad  - \a_+ \frac{\dot \nu_+}{\nu_+} \begin{pmatrix}
        \nu_+ \pa_{\nu_+} \phi^{(1)} \\
        (\Lambda_{z_+} + \l)\nu_+ \pa_{\nu_+} \phi^{(1)} -2\l^2 \phi^{(1)} - \nu^{-1}_+ (\Lambda_0\Lambda W)_{\nu_+, a_+}
    \end{pmatrix} \\
    &\qquad - \a_+ \frac{\dot a_+}{\nu_+}  \begin{pmatrix}
        \nu_+ \pa_{a_+} \phi^{(1)} \\
        (\Lambda_{z_+} + \l)\nu_+ \pa_{a_+} \phi^{(1)} - \nu^{-1}_+ (\pa_1 \Lambda W)_{\nu_+, a_+}
    \end{pmatrix}
    \end{align*}
    where we exploited $\pa_{\tau_+} \l(\nu_+) = \frac{-\dot \nu_+}{2\nu_+(\ln \nu_+)^2} = -\frac{2\l^2 \dot \nu_+}{\nu_+}$. Now
    we expand the first term in \eqref{eqidentitySPSPcontri} as
    \begin{align}
     &  \left( \tbw_{low;+}, \begin{pmatrix} H_{0, \nu_+, a_+}^2 & -\Lambda_0 V^{(0)}_{\nu_+, a_+} \\ -\Lambda_0 V^{(0)}_{\nu_+, a_+} & H_{0, \nu_+, a_+} \end{pmatrix} \tbMod \right) \nonumber \\
      =& -(\dot \a_+ - \l \a_+ + c_I\bar \nu_+ \big|_{z_+ = 0}) \sum_{j = 1}^6 A_j - \a_+ \frac{\dot \nu_+}{\nu_+} \sum_{j = 1}^6 B_j - \a_+ \frac{\dot a_+}{\nu_+} \sum_{j = 1}^6 O_j - c_I (R_3 + R_6) \label{eqexpand623}
    \end{align}
    with
    {\small
    \begin{align*}
        \sum_{j = 1}^3 A_j &= \left(\tilde w_{low;+}^{(1)}, H_{0, \nu_+, a_+}^2 \phi^{(1)} -(\Lambda_0 V^{(0)})(\Lambda_{z_+} + \l) \phi^{(1)} -(\Lambda_0 V^{(0)})\nu_+^{-1} (\Lambda W)_{\nu_+, a_+}\right), \\
        \sum_{j = 4}^6 A_j &= \left(\tilde w_{low;+}^{(2)}, -(\Lambda_0 V^{(0)}) \phi^{(1)} + H_{0, \nu_+, a_+}(\Lambda_{z_+} + \l) \phi^{(1)} + H_{0, \nu_+, a_+}(\nu_+^{-1} (\Lambda W)_{\nu_+, a_+})) \right), \\
        \sum_{j = 1}^3 B_j &= \left(\tilde w_{low;+}^{(1)}, H_{0, \nu_+, a_+}^2 (\nu_+ \pa_{\nu_+} \phi^{(1)}) - (\Lambda_0 V^{(0)}) \left((\Lambda_{z_+} + \l) \nu_+ \pa_{\nu_+}  - 2\l^2  \right)\phi^{(1)} + (\Lambda_0 V^{(0)})\nu_+^{-1} (\Phi_0)_{\nu_+, a_+}\right), \\
        \sum_{j = 4}^6 B_j &= \left(\tilde w_{low;+}^{(2)}, -(\Lambda_0 V^{(0)}) \nu_+ \pa_{\nu_+} \phi^{(1)} + H_{0, \nu_+, a_+}\left((\Lambda_{z_+} + \l) \nu_+ \pa_{\nu_+}  - 2\l^2  \right)\phi^{(1)} - H_{0, \nu_+, a_+}(\nu_+^{-1} (\Phi_0)_{\nu_+, a_+}) \right), \\
        \sum_{j = 1}^3 O_j &= \left(\tilde w_{low;+}^{(1)}, H_{0, \nu_+, a_+}^2 (\nu_+ \pa_{a_+} \phi^{(1)}) - (\Lambda_0 V^{(0)}) (\Lambda_{z_+} + \l) \nu_+ \pa_{a_+}\phi^{(1)} + (\Lambda_0 V^{(0)})\nu_+^{-1} (\pa_1 \Lambda W)_{\nu_+, a_+}\right), \\
        \sum_{j = 4}^6 O_j &= \left(\tilde w_{low;+}^{(2)}, -(\Lambda_0 V^{(0)}) \nu_+ \pa_{a_+} \phi^{(1)} + H_{0, \nu_+, a_+}(\Lambda_{z_+} + \l) \nu_+ \pa_{a_+}\phi^{(1)} - H_{0, \nu_+, a_+}(\nu_+^{-1} (\pa_1 \Lambda W)_{\nu_+, a_+}) \right).
    \end{align*} 
    }
    and correction terms for $A_3, A_6$ 
    {\small
    \begin{align*}
        R_3 = \left(\tilde w_{low;+}^{(1)}, -(\Lambda_0 V^{(0)}) (\bnp - \bnp\big|_{z_+ = 0})\nu_+^{-1}  (\Lambda W)_{\nu_+, a_+}\right) \\
        R_6 = \left(\tilde w_{low;+}^{(2)}, H_{0, \nu_+, a_+} ((\bnp - \bnp\big|_{z_+ = 0})\nu_+^{-1}  (\Lambda W)_{\nu_+, a_+})\right)
    \end{align*}
    }
    We will show bound every term except $B_6$ and $O_6$ as below:
    \begin{align}
      \sum_{j \in \{1, 3 \}} \left| A_j + (H_{0, \nu_+, a_+} \tilde w_{low;+}^{(1)}, \nu_+^{-1} (\Phi_0 \chi_M)_{\nu_+, a_+}) \right| &\le (2C_H C_{\Phi_0} M^{-2} + O(|\ln \nu_+|^{-1/2})) \calE_+^\frac 12  \label{eqmodcoerest1} \\
      \sum_{j \in \{2, 4, 5, 6\}} |A_j| + \nu_+^{-1}(|R_3| + |R_6|) &\lesssim |\ln \nu|^{-1} \calE_+^\frac 12 \label{eqmodcoerest2} \\ 
       \sum_{1\le j \le 6} |A_j|  + \sum_{1\le j \le 5} (|B_j| + |O_j|) &\lesssim \calE_+^\frac 12.  \label{eqmodcoerest3}
    \end{align}
    where $C_H, C_{\Phi_0}$ are defined as in \eqref{eq:def CH CPhi0}.
   Recall that \eqref{bd:estimate-dotalpha-} implies 
   \be 
   \begin{split}
      |\dot \a_+| &\le \kappa_M^{-1} \| H_{0, \nu_+, a_+} \tilde w_{low;+}^{(1)} \|_{L^2} \| \nu_+^{-1} (\Phi_0 \chi_M)_{\nu_+, a_+}) \|_{L^2(\RR^4)} + O(\nu|\ln \nu|^{-1})\\
      &\le 16^{-1} C_H \| \Phi_0 \|_{L^2} \calE_+^{\frac 12} + O(\nu|\ln \nu|^{-1}). 
      \end{split}
   \ee 
   where we used $\kappa_M \ge 16$ from \eqref{eq:def M0}.
    Plugging these bounds and \eqref{bd:estimate-dotalpha-} into \eqref{eqexpand623} leads to (with $C_{cut}$ from \eqref{eq:def C cut})
    \be
    \begin{split}
    &\left| {\rm LHS\,\,of\,\,\eqref{eqexpand623}} + 2 \kappa_M (\dot \a_+)^2 + \a_+ \frac{\dot \nu_+}{\nu_+} B_6 + \a_+ \frac{\dot a_+}{\nu_+} O_6 \right|\\
    \le & \frac 23 C_{cut} M^{-2} \calE_+ + O\left( \frac{\nu}{|\ln \nu|} \calE_+^\frac12 \right) + O\left( \frac{\nu^2}{|\ln \nu|^2} \right).
    \end{split} \label{eqidentitySPSPcontri1}
    \ee

    \underline{\textit{Estimate of $A_1, A_3$}}. Recall from \eqref{eqscalarprojspec} that 
    \[ H_{0, \nu_+, a_+} \phi^{(1)} = (H_{0, \nu_+, a_+} \phi^{(1)})\chi_1 = \left( -\nu_+^{-1} (\Phi_0)_{\nu_+, a_+} - \l \nu_+^{-1} (\Lambda W)_{\nu_+, a_+} - R^{(2)} \right) \chi_1- (\Lambda_0 + \l)(\Lambda + \l)\phi^{(1)}.\]
  We compute for $A_1$ that
    \begin{align*}  &\left| A_1+ (H_{0, \nu_+, a_+} \tilde w_{low;+}^{(1)}, \nu_+^{-1} (\Phi_0 \chi_M)_{\nu_+, a_+}) \right| \\
    \le & \left| (H_{0, \nu_+, a_+} \tilde w_{low;+}^{(1)}, \nu_+^{-1} [(\Phi_0 (\chi_M))_{\nu_+, a_+} - (\Phi_0)_{\nu_+, a_+}\chi_1 ] ) \right| + \left| (H_{0, \nu_+, a_+} \tilde w_{low;+}^{(1)}, \l \nu_+^{-1} (\Lambda W)_{\nu_+, a_+} \chi_1) \right| \\
    + &\left| (H_{0, \nu_+, a_+} \tilde w_{low;+}^{(1)}, R^{(2)}\chi_1 + (\Lambda_{0, z_+} + \l)(\Lambda_{z_+} + \l)\phi^{(1)} ) \right|  \\
    \le &  \|H_{0, \nu_+, a_+} \tilde w_{low;+}^{(1)} \|_{L^2} \bigg( \|  \nu_+^{-1} (\Phi_0 (\chi_M - \chi_{\nu^{-1}}(\cdot + \frac{a_+}{\nu_+})))_{\nu_+, a_+} \|_{L^2} + \| \l \nu_+^{-1} (\Lambda W)_{\nu_+, a_+} \chi_1\|_{L^2}\\
    &\qquad \qquad \qquad \qquad + \| R^{(2)} \|_{L^2(B_2)} + \sum_{k = 0}^2 O( \| \Lambda^k \phi^{(1)}_\nu \|_{L^2})\bigg)\\
     \le & \left( C_H C_{\Phi_0} M^{-2} + O(|\ln\nu|^{-1/2}) \right)\calE_+^\frac 12 
    \end{align*} 
    where we used $H_{0, \nu_+, a_+} (\Lambda W)_{\nu_+, a_+} = 0$, $\|\nu_+^{-1} \Lambda W_{\nu_+, a_+}\chi_1 \|_{L^2} \lesssim |\ln \nu|^\frac 12$, the definition of $C_H, C_{\Phi_0}$ \eqref{eq:def CH CPhi0}, and the bound of $\phi^{(1)}$ \eqref{eqbddofphiinSobo}, $R^{(2)}$ \eqref{bd:psp-4}. For $A_3$, notice the algebraic relation
    \bea
  &&\frac{d}{d\l} \bigg|_{\l = 1} \left( -\Delta \l^{-1} (\Lambda W_\l) - 3W_\l^2\cdot  \l^{-1} \Lambda W_\l\right) = 0 \nonumber  \\
  &\Rightarrow& -\Delta (\Lambda_0 \Lambda W) - 6 W (\Lambda W)^2 - 3W^2 \Lambda_0 \Lambda W = 0 \nonumber \\
  &\Rightarrow& H_0 \Phi_0 = (6W \Lambda W)\cdot \Lambda W = \Lambda_0 (3W^2) \cdot \Lambda W  \label{eqalgebraPhi} \\
  &\Rightarrow& H_{0, \nu_+, a_+} (\Phi_0)_{\nu_+, a_+} = ((\Lambda_0 - a_+\pa_1) V_{\nu_+, a_+}^{(0)}) (\Lambda W)_{\nu_+, a_+} \nonumber
\eea
Therefore, 
\begin{align*}
 A_3 =& (\tilde w_{low;+}^{(1)}, -\nu_+^{-1} H_{0, \nu_+, a_+} (\Phi_0)_{\nu_+, a_+}) + (\tilde w_{low;+}^{(1)},\nu_+^{-1} a_+ \pa_1 (V_{\nu_+, a_+}^{(0)} )  (\Lambda W)_{\nu_+, a_+}   \\
 =& (H_{0, \nu_+, a_+} \tilde w_{low;+}^{(1)}, -\nu_+^{-1} (\Phi_0)_{\nu_+, a_+}) + O(a_+ \nu_+^{-1} \calE_+^\frac 12)
 \end{align*}
and the estimate follows similarly as above (with the error term absorbed into $O(|\ln \nu|^{-1/2})\calE_+^\frac 12$). 

\mbox{}

\underline{\textit{Estimate of $A_2, A_4, A_5, A_6, R_3, R_6$.}} Firstly notice that $A_6 = 0$ thanks to the $H_{0, \nu_+, a_+}(\Lambda W)_{\nu_+, a_+} = 0$. Then we compute using \eqref{eqbddofphiinSobo} that
\bee
 |A_2|& \lesssim & \|  \tilde w_{low;+}^{(1)} \|_{\dot \HH^2_{\nu_+}} \left( \| \phi^{(1)}\|_{L^2}  +  \| \Lambda \phi^{(1)}\|_{L^2} \right) \lesssim |\ln \nu|^{-1} \calE_+^\frac 12, \\
 |A_4| + |A_5| &\lesssim & \|  \tilde w_{low;+}^{(2)} \|_{\dot H^1}  \left( \| \phi^{(1)}\|_{H^1}  +  \| \Lambda \phi^{(1)}\|_{H^1} \right) \lesssim |\ln \nu|^{-1} \calE_+^\frac 12.
\eee 
For $R_3, R_6$, noticing that $\supp(\bnp - \bnp\big|_{z_+ = 0}) \subset \{|z_-| \le \delta^*\}$ with the estimates in Lemma \ref{lem:deriv est bar nu+}, we easily have 
\begin{align*}
    |R_3| + |R_6| \lesssim \calE_+^\frac 12 \| (\bnp - \bnp\big|_{z_+ = 0})\nu_+^{-1}  (\Lambda W)_{\nu_+, a_+}\|
    _{H^1(\RR^4)} \lesssim 
\nu |\ln \nu|^{-1} \calE_+^\frac 12.
\end{align*}

\mbox{}

\underline{\textit{Estimate of $B_j, O_j$ for $1 \le j \le 5$.}} The estimates of $B_j$ are similar but more rough than those for $A_j$ with $1 \le j \le 5$, so that it can be done in the same way.

For $O_j$, the $\phi^{(1)}$ loses one more derivative, but it is acceptable from the $\dot \HH^2_\nu$ bound \eqref{eqbddofphiinSobo}, so that the right hand side of the inner product can still be bounded by $O(1)$.

\mbox{}

\underline{2. Modulation coercivity for $\dot \beta_+$.} Similarly, we expand the term $\tbMod'$ \eqref{eqdeftbSPSP'} as 
 \begin{align*}
    \tbMod' &= -(\dot \beta_+ + c_I' \bnu_+ \nu_+^2) \bm \psi - \beta_+ \pa_{\tau_+}\bm \psi \\
    &= -(\dot \beta_+ + c_I' \bnu_+ \nu_+^2) \begin{pmatrix}
        \psi^{(1)} \\ \Lambda_{z_+} \psi^{(1)} + \nu_+^{-2} (\pa_1 W)_{\nu_+, a_+} 
    \end{pmatrix} \\
   &\qquad  - \beta_+ \frac{\dot \nu_+}{\nu_+} \begin{pmatrix}
        \nu_+ \pa_{\nu_+} \psi^{(1)} \\
        \Lambda_{z_+} (\nu_+ \pa_{\nu_+} \psi^{(1)}) - \nu^{-2}_+ (\Lambda_{-1}\pa_1 W)_{\nu_+, a_+}
    \end{pmatrix} \\
    &\qquad - \beta_+ \frac{\dot a_+}{\nu_+}  \begin{pmatrix}
        \nu_+ \pa_{a_+} \psi^{(1)} \\
        \Lambda_{z_+} (\nu_+ \pa_{a_+} \psi^{(1)}) - \nu^{-2}_+ (\pa_1^2 W)_{\nu_+, a_+}
    \end{pmatrix}
    \end{align*}
Then we can compute the counterpart as \eqref{eqexpand623}:
    \begin{align}
     &  \left( \tbw_{low;+}, \begin{pmatrix} H_{0, \nu_+, a_+}^2 & -\Lambda_0 V^{(0)}_{\nu_+, a_+} \\ -\Lambda_0 V^{(0)}_{\nu_+, a_+} & H_{0, \nu_+, a_+} \end{pmatrix} \tbMod' \right) \nonumber \\
      =& -(\dot \beta_+ + c_I' \bnu_+\big|_{z_+ = 0} \nu_+^2) \sum_{j = 1}^6 A_j' - \beta_+ \frac{\dot \nu_+}{\nu_+} \sum_{j = 1}^6 B_j' - \beta_+ \frac{\dot a_+}{\nu_+} \sum_{j = 1}^6 O_j'-c_I' \nu_+^2 (R_3' + R_6') \label{eqexpand6231}
    \end{align}
    with $A_j', B_j', O_j', R_j'$ being the counterparts as $A_j, B_j, O_j, R_j$ above - replacing $\phi^{(1)}$ by $\psi^{(1)}$, $\nu_+^{-1}(\Lambda W)_{\nu_+, a_+}$ by $\nu_+^{-2} (\pa_1 W)_{\nu_+, a_+}$, $\nu_+^{-1} (\Phi_0)_{\nu_+, a_+}$ by $\nu_+^{-2} (\Phi_1)_{\nu_+, a_+}$, $\nu_+^{-1}(\pa_1 \Lambda W)_{\nu_+, a_+}$ by $\nu_+^{-2} (\pa_1^2 W)_{\nu_+, a_+}$, and dropping the $\l$ terms. In particular, 
    \be 
     B_6' = - \left(\tilde w_{low;+}^{(2)}, H_{0, \nu_+, a_+}(\nu_+^{-2} (\Phi_1)_{\nu_+, a_+}) \right), \quad O_6' = - \left(\tilde w_{low;+}^{(2)}, H_{0, \nu_+, a_+}(\nu_+^{-2} (\pa_1^2 W)_{\nu_+, a_+}) \right).  \label{eqdefB6'O6'}
    \ee 
    
    Like \eqref{eqidentitySPSPcontri1}, we will show that 
    \be 
    \begin{split}
    &\left| {\rm LHS\,\,of\,\,\eqref{eqexpand6231}} + 2 \kappa_M' \nu_+^{-2} (\dot \beta_+)^2 + \beta_+ \frac{\dot \nu_+}{\nu_+} B_6' + \beta_+ \frac{\dot a_+}{\nu_+} O_6' \right|\\
    \le & \frac 23 C_{cut}' M^{-3} \calE_+ + O\left( \frac{\nu}{|\ln \nu|} \calE_+^\frac12 \right) + O\left( \frac{\nu^2}{|\ln \nu|^2} \right).
    \end{split} \label{eqidentitySPSPcontri2}
    \ee 
    where $C_{cut}' > 0$ is from \eqref{eq:def C cut}. Indeed, it will come from (with $C_H, C_{\Phi_1} > 0$ from \eqref{eq:def CH CPhi0})
    \begin{align}
      \sum_{j \in \{1, 3 \}} \left| A_j' + (H_{0, \nu_+, a_+} \tilde w_{low;+}^{(1)}, \nu_+^{-2} (\Phi_1 \chi_M)_{\nu_+, a_+}) \right| &\le (2C_H C_{\Phi_1} M^{-3} + O(|\ln \nu_+|^{-1/2}))\nu_+^{-1} \calE_+^\frac 12  \label{eqmodcoerest11} \\
      \sum_{j \in \{2, 4, 5, 6\}} |A_j'| + \nu_+^{-1}(|R_3'| + |R_6'|)&\lesssim |\ln \nu|^{-1} \nu_+^{-1} \calE_+^\frac 12 \label{eqmodcoerest21} \\ 
       \sum_{1\le j \le 6} |A_j'|  + \sum_{1\le j \le 5} (|B_j'| + |O_j'|) &\lesssim \nu_+^{-1} \calE_+^\frac 12,  \label{eqmodcoerest31}
    \end{align}
    and $|\beta_+| \lesssim \nu^3 |\ln \nu|^2$ from \eqref{eqbootassump103}, and 
    \be 
      \nu_+^{-1} |\dot \beta_+| \le 2 \| \pa_1 W \|_{L^2}^2 C_H \|\Phi_1\|_{L^2} \calE_+^\frac 12 + O(\nu |\ln \nu|^{-1}).  \label{eqmodcoerest41} 
    \ee 
    The modulation estimate \eqref{eqmodcoerest41} follows from \eqref{bd:estimate-dotalpha-} and \eqref{eq:def M0}, and \eqref{eqmodcoerest21}-\eqref{eqmodcoerest31} are similarly proven through the bound \eqref{eqbddofphiinSobo2} and \eqref{bd:psp-4-translation}. We only mention the algebraic computations for $A_1', A_3'$ leading to \eqref{eqmodcoerest11}. 
    
    \underline{\textit{Computation of $A_1'$.}} using \eqref{eqscalarprojspec-translation}, we have 
    \[
    H_{0, \nu_+, a_+} \psi^{(1)} = -\nu_+^{-2} (\Lambda_0 \pa_1 W)_{\nu_+, a_+} - R'^{(2)} - (\Lambda_0 + \l)(\Lambda + \l)\psi^{(1)}.
    \]
    With $\Lambda_0 \pa_1 W = \Phi_1 - \pa_1 W$ and $H_{0, \nu_+, a_+}(\pa_1 W)_{\nu_+, a_+} = 0$, we have 
    \begin{align*}
       A_1' = & \left(\tilde w_{low;+}^{(1)}, H_{0, \nu_+, a_+}\left(  -\nu_+^{-2} (\Lambda_0 \pa_1 W)_{\nu_+, a_+} - R'^{(2)} - (\Lambda_0 + \l)(\Lambda + \l)\psi^{(1)} \right) \chi_1 \right) \\
       = &\left(H_{0, \nu_+, a_+}\tilde w_{low;+}^{(1)},-\nu_+^{-2} (\Phi_1)_{\nu_+, a_+} \chi_1 + \nu_+^{-2} (\pa_1 W)_{\nu_+, a_+}(1 - \chi_1) - R'^{(2)} \chi_1- (\Lambda_0 + \l)(\Lambda + \l)\psi^{(1)}  \right),
    \end{align*}
    
    \underline{\textit{Computation of $A_3'$.}} We need the algebraic relation similar to \eqref{eqalgebraPhi}: by rescaling $H_0(\pa_1 W) = 0$ and differentiate, 
  \bea
  &&\frac{d}{d\l} \bigg|_{\l = 1} \left( -\Delta \l^{-2} (\pa_1 W)_\l) - 3W_\l^2\cdot  \l^{-2} (\pa_1 W)_\l\right) = 0 \nonumber  \\
  &\Rightarrow& -\Delta (\Lambda_{-1} \pa_1 W) - 6 W (\Lambda W) (\pa_1 W) - 3W^2 \Lambda_{-1} \Lambda W = 0 \nonumber \\
  &\Rightarrow& H_0 \Phi_1 = (6W \Lambda W)\cdot \pa_1 W = \Lambda_0 (3W^2) \cdot \pa_1 W  \label{eqalgebraPhi1} \\
  &\Rightarrow& H_{0, \nu_+, a_+} (\Phi_1)_{\nu_+, a_+} = (（\Lambda_0 - a_+ \pa_1) V_{\nu_+, a_+}^{(0)}) (\pa_1 W)_{\nu_+, a_+} \nonumber
\eea
Hence 
\[ A_3' = (H_{0, \nu_+, a_+} \tilde w_{low;+}^{(1)}, -\nu_+^{-2} (\Phi_1)_{\nu_+, a_+}) + O(|a_+|\nu_+^{-2} \calE_+^\frac 12) \]

\mbox{} 

\underline{3. Correction functional.} 
   Similar to \eqref{eqbddcalFintpm} for $\calF_{int,\pm}$, the corrected functional $\calF$ \eqref{eqdefcorrecfunc} is clearly bounded by
    \[ 
    |\calF| \lesssim  \|  \tilde w_{low;+}^{(1)} \|_{\dot \HH^2_{\nu_+}} \| \tilde \Phi_{+, cor} \|_{L^2} \lesssim  \frac{\nu}{|\ln \nu|} \calE_+^\frac 12
    \]
    which is \eqref{eqestofcalF}.
    
    Now similar to \eqref{eqtimederivcalFint}, we compute its time derivative using the evolutionary equation \eqref{eqevowlow1}
    \be 
    \begin{split}
     \pa_{\tau_+} \calF  =& \left(\tilde w_{low;+}^{(1)}, \pa_{\tau_+} (H_{0, \nu_+, a_+} \tilde \Phi_{+, cor}) \right) + \left(\tilde w_{low;+}^{(2)} ,  H_{0, \nu_+, a_+} \tilde \Phi_{+, cor} \right)\\
    + &\left( - \Lambda_{z_+} \tilde w_{low;+}^{(1)} + \PP_{\le L; +} [(\tMod^{(1)} + \tMod'^{(1)})\chi_{\nu^{-1}}+ \tilde E^{(1)} \chi_{\rm out}],  H_{0, \nu_+, a_+} \tilde \Phi_{+, cor} \right) \\
    + &\left( \PP_{\le L; +}\left(\tilde R_{+;{\rm other}}^{(1)} \chi_{\rm out}(z_-) \right),  H_{0, \nu_+, a_+} \tilde \Phi_{+, cor} \right)
    \end{split}\label{eqtimederivcalFtilde} 
    \ee 
We will prove that\footnote{This can be viewed as a refinement of boundedness of $\pa_{\tilde \tau}\calF_{int, +}$ in \eqref{eqcalEFinttimederiest}.}
\be 
\begin{split}
  &\left| \pa_{\tau_+} \calF - \kappa_M (\dot \a_+)^2 - \kappa_M' \nu_+^{-2} (\dot \beta_+)^2 - \left(\tilde w_{low;+}^{(2)}, H_{0, \nu_+, a_+} \tilde \Phi_{+, cor} \right) \right| \\
  \le &  \frac 13 ( C_{cut} M^{-2} + C_{cut'} M^{-3} ) \calE_+ + O\left(\frac{\nu}{|\ln\nu|}\right) \calE_+^\frac 12 + O\left(\frac{\nu^2}{|\ln\nu|^2}\right).
  \end{split}\label{eqidentitySPSPcontri2} 
\ee 

Indeed, noticing from the additional smallness of time translation parameters $|\dot a_+| + |\beta_+|\nu_+^{-1} \lesssim \nu^2 |\ln \nu|^3 \ll \nu |\ln \nu|^{-1}$ from \eqref{eqbootassump102} and \eqref{eqbootassump103}, and $\pa_{\tau_+} (\frac{\a_+ \dot\nu_+}{\nu_+}) = -\dot \a_+ + O(\nu |\ln \nu|^{-1})$, $\pa_{\tau_+} (\frac{\a_+ \dot a_+}{\nu_+}) = -\dot \beta_+ \nu_+^{-1} + O(\nu |\ln \nu|^{-1})$, we have 
\be \label{eqtildePhi+corest}
\sum_{k = 0}^1\| \Lambda_{z_+}^k \tilde \Phi_{+, cor} \|_{L^2} + \left\| \pa_{\tau_+} \tilde \Phi_{+, cor} + \frac{\dot \a_+} {\nu_+} (\Phi_0)_{\nu_+, a_+} + \frac{\dot \beta_+}{\nu_+^{2}}(\pa_1 \Lambda W)_{\nu_+, a_+} \right\|_{L^2} \lesssim \frac{\nu_+}{|\ln \nu_+|}. 
\ee 
Thus for the first inner product in \eqref{eqtimederivcalFtilde}, we compute
\begin{align*}
    &\left(\tilde w_{low;+}^{(1)}, \pa_{\tau_+} (H_{0, \nu_+, a_+} \tilde \Phi_{+, cor}) \right) \\
    = & \left(-\pa_{\tau_+} (V^{(0)}_{\nu_+, a_+}) \tilde w_{low;+}^{(1)},  \tilde \Phi_{+, cor}) \right) + \left(H_{0, \nu_+, a_+}  \tilde w_{low;+}^{(1)}, \pa_{\tau_+}  \tilde \Phi_{+, cor} \right) \\
    = & -\left(H_{0, \nu_+, a_+}  \tilde w_{low;+}^{(1)}, \dot \a_+ \nu_+^{-1} (\Phi_0)_{\nu_+, a_+} + \dot \beta_+ \nu_+^{-2} (\Phi_1)_{\nu_+, a_+}  \right) + O\left(\frac{\nu}{|\ln\nu|}\right) \calE_+^\frac 12 
    \end{align*}
    where we used $\pa_1 \Lambda W = \Phi_1 - \pa_1 W$ and $H_{0, \nu_+, a_+} (\pa_1 W)_{\nu_+, a_+} = 0$. 
Hence estimating similarly as $A_1, A_1'$ in Step 1-2,  
\be 
\begin{split}
&\left| \left(\tilde w_{low;+}^{(1)}, \pa_{\tau_+} (H_{0, \nu_+, a_+} \tilde \Phi_{+, cor}) \right) - \kappa_M (\dot \a_+)^2 -\kappa_M' \nu_+^{-2} (\dot \beta_+)^2 \right| \\
\le& \frac 13 ( C_{cut} M^{-2} + C_{cut'} M^{-3} ) \calE_+ + O\left(\frac{\nu}{|\ln\nu|}\right) \calE_+^\frac 12.
\end{split} \label{eqidentitySPSPcontri6}
\ee 
For the third term in \eqref{eqidentitySPSPcontri2}, we first bound by definition of $\tMod^{(1)}, \tMod'^{(1)}, \tilde E^{(1)}$ from \eqref{eqdeftbSPSP}, \eqref{eqdeftbSPSP'} and \eqref{eqdeftbE} (in particular, $\tMod^{(1)}, \tMod'^{(1)}$ are supported within $B_{\delta^*}$), and Lemma \ref{lem: a shift high freq} that 
\[ \left \| H_{0, \nu_+, a_+} \left( \PP_{\le L; +} [(\tMod^{(1)} + \tMod'^{(1)})\chi_{\nu^{-1}} + \tilde E^{(1)} \chi_{\rm out}] \right)\right\|_{L^2} \lesssim \calE_+^\frac 12 + \nu|\ln \nu|^{-1}.  \]
Then we can estimate similarly as \eqref{eqcalEFinttimederiest6} and applying \eqref{eqtildePhi+corest} to find 
\be 
\begin{split}
 & \left| \left( - \Lambda_{z_+} \tilde w_{low;+}^{(1)} + \PP_{\le L; +} [(\tMod^{(1)} + \tMod'^{(1)})\chi_{\nu^{-1}} + \tilde E^{(1)} \chi_{\rm out}],  H_{0, \nu_+, a_+} \tilde \Phi_{+, cor} \right) \right| \\
  \lesssim & \frac{\nu}{|\ln \nu|} \calE_+^\frac 12 + \frac{\nu^2}{|\ln \nu|^2}.
  \end{split} \label{eqidentitySPSPcontri3} 
\ee 
Finally, for the fourth inner product in \eqref{eqidentitySPSPcontri2}, we exploit the compact support of $\tilde R^{(1)}_{+;other}$ from \eqref{eqdeftbR+other} and its bound \eqref{eqestresidualenergylow2} to compute: denoting $c_l, C_l \sim 1$ such that $\{|z_-| \le 2\delta^* \} \subset \{ |z_+| \in [c_l, C_l]
\}$, then
     \begin{align}
    &\left| \left( \PP_{\le L; +}\left(\tilde R_{+;{\rm other}}^{(1)} \chi_{\rm out}(z_-) \right),  H_{0, \nu_+, a_+} \tilde \Phi_{+, cor} \right) \right|  \nonumber \\
 \lesssim &  \| H_{0, \nu_+, a_+} \PP_{\le L; +}
     \tilde R_{+;{other}}^{(1)} \|_{L^2}  \|\tilde \Phi_{+, cor}\|_{L^2( \{ |z_+| \in [c_l, C_l]
\})} \nonumber \\
    \lesssim & C_2^\frac 78 \frac{\nu}{|\ln \nu|} \cdot \left( |\dot \nu_+| \nu_+^2 + |\dot a_+| \nu_+ + |\beta_+ \dot \nu_+| \nu_+ + |\beta_+ \dot a_+|\right) \lesssim C_2^\frac 78 \nu^4 |\ln \nu| \ll \frac{\nu}{|\ln \nu|}.   \label{eqidentitySPSPcontri4}
     \end{align}
Combining the decomposition \eqref{eqtimederivcalFtilde} with estimates \eqref{eqidentitySPSPcontri6}-\eqref{eqidentitySPSPcontri3}-\eqref{eqidentitySPSPcontri4} leads to the desired bound \eqref{eqidentitySPSPcontri2}. 

\mbox{}

\underline{4. Conclusion of proof.} Noticing from the definition of $\tilde \Phi_{+, cor}$ \eqref{eq:def tilde Phi pm cor} and that of $B_6, O_6, B_6', O_6'$ from Step 1-2, we have 
\[ \left(\tilde w_{low;+}^{(2)}, H_{0, \nu_+, a_+} \tilde \Phi_{+, cor} \right) = - \left( \frac{\a_+ \dot \nu_+}{\nu_+} B_6 + \frac{\a_+ \dot a_+ }{\nu_+} O_6 + \frac{\beta_+ \dot \nu_+}{\nu_+} B_6' + \frac{\beta_+ \dot a_+}{\nu_+} O_6' \right).\]
Hence the estimate \eqref{eqidentitySPSPcontri} follows from subtracting \eqref{eqidentitySPSPcontri2} and \eqref{eq:high freq bound tbMod2} from \eqref{eqidentitySPSPcontri1}. 
\end{proof}

\subsection{Conclusion by energy estimate}

\begin{proof}[Proof of Proposition \ref{proplowfreqest}] 

\mbox{}
\underline{1. Corrected energy estimate.}

We denote $\calE_+(\tau_+) :=  \| \tbw_{low;+} \|_{(\dot \HH^2_{\nu_+} \times \dot H^1)(\RR^4)}^2$. Recall the corrected energy functional $\calE_{\rm cor} = \calE_{\rm cor}[\tbw_{+;low}]$ and the second correction term $\calF$ from Proposition \ref{proplinearcorenergyest} and Lemma \ref{lemsecondcorenergy} respectively. We claim that for some $\delta_{3*} > 0$, we have 
\be  \label{eqlowfreqenergyestnonlinear}
\begin{split}
  &\left( \pa_{\tau_+} + \delta_{3*} \right)(\calE_{\rm cor} - \calF)   \\
  \lesssim&  C_2^\frac 74  \frac{\nu^2}{|\ln \nu|^2} + \| \PP_{\le L; +}( \tilde V^{(1)}_+ \tilde \e_+^{(1)} + \tilde N_+(\tilde \e_+^{(1)})) \tilde \chi_+  \|_{\dot H^1}^2 + \| [\PP_{\le L; +}, V_{\nu_+, a_+}^{(0)}] \tilde w_+^{(1)}\tilde \chi_+ \|_{\dot H^1}^2.
  \end{split}
\ee 

Indeed, from Proposition \ref{proplinearcorenergyest} and Lemma \ref{lemsecondcorenergy} and the evolutionary equation \eqref{eqevowlow1}, we have 
\begin{align}
 &\pa_{\tau_+} (\calE_{\rm cor} - \calF) \nonumber \\
 =& -\calE_{\rm damp} - \pa_{\tau_+} \calF + \left( \tbw_{low;+}, \begin{pmatrix} H_{0, \nu_+, a_+}^2 & -\Lambda_0 V^{(0)}_{\nu_+, a_+} \\ -\Lambda_0 V^{(0)}_{\nu_+, a_+} & H_{0, \nu_+, a_+} \end{pmatrix} \PP_{\le L;+}[(\tbMod + \tbMod')\chi_{\nu^{-1}}]\right) \label{eq624res1} \\
 + & \Bigg( \tbw_{low;+},  \begin{pmatrix} H_{0, \nu_+, a_+}^2 & -\Lambda_0 V^{(0)}_{\nu_+, a_+} \\ -\Lambda_0 V^{(0)}_{\nu_+, a_+} & H_{0, \nu_+, a_+} \end{pmatrix} \Bigg(\PP_{\le L; +} \left(\tbE \chi_{\rm out} + \tbR_{+;{\rm other}} \chi_{\rm out}(z_-)\right)   \nonumber \\
  &  \qquad \qquad +  \begin{pmatrix}
     0 \\
    [\PP_{\le L; +}, V_{\nu_+, a_+}^{(0)}] \tilde w_+^{(1)} +  \PP_{\le L; +}( \tilde V^{(1)}_+ \tilde \e_+^{(1)} + \tilde N_+(\tilde \e_+^{(1)})) 
 \end{pmatrix} \tilde \chi_+ \Bigg) \Bigg)  \label{eq624res2}
\end{align}
By Cauchy-Schwarz inequality and Lemma \ref{lemlowresbound1}, we bound \eqref{eq624res2} (the last two lines) as 
\begin{align}
    |\eqref{eq624res2}|  
   \lesssim  \calE_+^\frac 12 \left( C_2^\frac 78 \frac{\nu_+}{|\ln \nu_+|} + \|\PP_{\le L; +}( \tilde V^{(1)}_+ \tilde \e_+^{(1)} + \tilde N_+(\tilde \e_+^{(1)})) \tilde \chi_+\|_{\dot H^1} + \| [\PP_{\le L; +}, V_{\nu_+, a_+}^{(0)}] \tilde w_+^{(1)}\tilde \chi_+ \|_{\dot H^1}\right).
\end{align} 
For \eqref{eq624res1}, we first notice that $\tbw_{low;+}$ satisfies the same almost orthogonal conditions as $\tbw_+$  \eqref{eqlowfreqorthoassump01}-\eqref{eqlowfreqorthoassump02}-\eqref{eqlowfreqorthoassump03} with the twice constant, thanks to that $( \tbw_+ - \tbw_{low;+}, F) = (\tbw_+, \PP_{>L;+}F)$ and the smallness of $\PP_{> L;+} (\Phi_j\chi_M)_{\nu, a}$,  $\PP_{> L;+} (\varphi_H \chi_{\nu^{-\frac 12}})_{\nu, a}$ for $L \ge 10$ from Lemma \ref{lem: a shift high freq} (2).
Then we can apply the coercivity of $\calE_{\rm damp}$ \eqref{eqlowfreqenergyest3}, the bounds of $\calF$ and $\tbMod$ terms from Lemma \ref{lemsecondcorenergy} to obtain that with $\tilde \tau_0 \gg 1$, 
\begin{align}
  \eqref{eq624res1} &\le\left( - c_{1*} (\ln M)^{-3} + C_{cut} M^{-2} + C_{cut'} M^{-3} \right)\calE_+ -3\kappa_M (\dot \alpha_+)^2  \nonumber \\
  &\quad - 3\kappa_M'^2 \frac{(\dot \beta_+)^2}{\nu_+^2} + O\left( \frac{\nu}{|\ln \nu|} \calE_+^\frac12 \right) + O\left( \frac{\nu^2}{|\ln \nu|^2} \right) \nonumber \\
  &\le - \frac 12 c_{1*} (\ln M)^{-3} \calE_+  + O\left( \frac{\nu^2}{|\ln \nu|^2} \right), \label{eqsmallnesscalEE}
\end{align}
where in the second inequality, we exploited the largeness of $M$ \eqref{eq: M large energy}, and absorbed the $\calE_+^{\frac 12}$ in $ O\left( \frac{\nu}{|\ln \nu|} \calE_+^\frac12 \right)$ to the first negative part by Cauchy-Schwarz. 
Now these estimates (with a further Cauchy-Schwarz inequality) yield that 
\be   \begin{split}
  & \pa_{\tau_+} (\calE_{\rm cor} - \calF) +  \frac 14 c_{1*} (\ln M)^{-3} \| \tbw_{low;+} \|_{(\dot \HH^2_{\nu_+} \times \dot H^1)(\RR^4)}^2  \\
  \lesssim&  C_2^\frac 74  \frac{\nu^2}{|\ln \nu|^2} + \|\PP_{\le L; +}( \tilde V^{(1)}_+ \tilde \e_+^{(1)} + \tilde N_+(\tilde \e_+^{(1)})) \tilde \chi_+\|_{\dot H^1}^2 + \| [\PP_{\le L; +}, V_{\nu_+, a_+}^{(0)}] \tilde w_+^{(1)}\tilde \chi_+ \|_{\dot H^1}^2
  \end{split} \label{eqitaliansynthesizer}
  \ee
  
Finally, the upper bound of $\calE_{cor}$ \eqref{eqlowfreqenergyest1} and $\calF$ \eqref{eqestofcalF} imply 
\be \calE_+ =  \| \tbw_{low;+} \|_{(\dot \HH^2_{\nu_+} \times \dot H^1)(\RR^4)}^2 \gtrsim \calE_{\rm cor} - \calF - O\left(\frac{\nu^2}{|\ln \nu|^2}\right),\label{equpperboundcalEcorcalF} \ee
we use $\| \tbw_{low;+} \|_{(\dot \HH^2_{\nu_+} \times \dot H^1)(\RR^4)}^2$ on the left hand side of \eqref{eqitaliansynthesizer} to control $\calE_{\rm cor} - \calF$, leading to the energy inequality \eqref{eqlowfreqenergyestnonlinear} with a $\delta_{3*} > 0$. 

\mbox{}

\underline{2. Time integration and estimate of $\tilde \e^{(1)}_+, \tilde w_+^{(1)}$-residuals}

Next, we will show 
\be 
   (\calE_{\rm cor} - \calF)(\tilde \tau) \lesssim C_2^\frac 74 \frac{\nu_+(\tilde \tau)^2}{|\ln \nu_+(\tilde \tau)|^2}. \label{eqadamondra-1}
\ee 

Indeed, we integrate \eqref{eqlowfreqenergyestnonlinear} from $\tau_{+,0}$ (determined in Corollary \ref{coro:low-freq-initial-est}) to $\tilde \tau \in (\tau_{+,0}, \tilde \tau_1 - \tilde \tau^*]$ with integration factor $e^{\delta_{3*} (\cdot )}$, 
\be \label{eqadamondra0}
\begin{split}
    & e^{\delta_{3*}\tilde \tau} (\calE_{\rm cor} - \calF)(\tilde \tau) - e^{\delta_{3*} \tau_{+,0}} (\calE_{\rm cor} - \calF)(\tau_{+,0})\\
    \lesssim& \int_{\tau_{+,0}}^{\tilde \tau} e^{\delta_{3*}\tau_+ } \left[ C_2^\frac 74 \frac{\nu_+(\tau_+)^2}{|\ln \nu_+(\tau_+)|^2} +  \|\PP_{\le L; +}( \tilde V^{(1)}_+ \tilde \e_+^{(1)} + \tilde N_+(\tilde \e_+^{(1)})) \tilde \chi_+\|_{\dot H^1}^2 + \| [\PP_{\le L; +}, V_{\nu_+, a_+}^{(0)}] \tilde w_+^{(1)}\tilde \chi_+ \|_{\dot H^1}^2 \right]  d\tau_+
\end{split} 
\ee
Now we estimate each term.

From the initial bound \eqref{eqinitialsmallnessonflat}, the estimate of \eqref{equpperboundcalEcorcalF}, and the monotonicity of $\nu_+$ \eqref{eqbootassump2},
we easily see 
\[ e^{\delta_{3*} \tau_{+,0}}(\calE_{\rm cor} - \calF)(\tau_{+,0}) \lesssim e^{\delta_{3*} \tau_{+,0}}\frac{\nu_+(\tau_{+,0})^2}{|\ln \nu_+(\tau_{+,0})|^2} \le e^{\delta_{3*} \tilde \tau}\frac{\nu_+(\tilde \tau)^2}{|\ln \nu_+(\tilde \tau)|^2}.\]
Next, by the local constant property \eqref{eqlocalconst3} with $\delta' = \delta_{3*}$ and $m = m' = 2$ indicates that when $\tilde \tau_0 \gg 1$,
\be \int_{\tau_{+,0}}^{\tilde \tau} e^{\delta_{3*}\tau_+ } C_2^\frac 74 \frac{\nu_+(\tau_+)^2}{|\ln \nu_+(\tau_+)|^2}    e^{-\delta_{3*} \tilde \tau} d\tau_+ \lesssim e^{\delta_{3*} \tilde \tau}\cdot  C_2^\frac 74 \frac{\nu_+(\tilde \tau)^2}{|\ln \nu_+(\tilde \tau)|^2}. \label{eqadamondra1} \ee 

For the $\dot H^1$ norms, we partition the time interval as
\[ [\tau_{+, 0}, \tilde \tau] = \bigcup_{1 \le k \le \lceil \tilde \tau - \tau_{+, 0} \rceil} I_k,\quad {\rm where}\,\,\,I_k := [\tilde \tau - k, \tilde \tau - k + 1] \cap [\tau_{+, 0}, \tilde \tau]. \]
Applying Lemma \ref{lemestte1depresi}, Lemma \ref{lemestte1depresi2} and the local constant property of $\nu_+$ yields 
\begin{align*}
     &\int_{\tau_{+,0}}^{\tilde \tau} e^{\delta_{3*}\tau_+ } \left[ \|\PP_{\le L; +}( \tilde V^{(1)}_+ \tilde \e_+^{(1)} + \tilde N_+(\tilde \e_+^{(1)})) \tilde \chi_+\|_{\dot H^1}^2 + \| [\PP_{\le L; +}, V_{\nu_+, a_+}^{(0)}] \tilde w_+^{(1)}\tilde \chi_+ \|_{\dot H^1}^2 \right]  d\tau_+ \\
     \lesssim & e^{\delta_{3*} \tilde \tau} \sum_{k = 0}^{\lceil \tilde \tau - \tau_{0, +} \rceil}  e^{-\delta_{3*}k} \nu_+(\tilde \tau - k)^\frac 52 \lesssim_{\delta_{3*}, K_0} e^{\delta_{3*} \tilde \tau} \nu_+(\tilde \tau)^\frac 52. 
\end{align*}
For the last inequality, we invoke the upper and lower bound of $\nu_+$ \eqref{eqbootassump1} to control the integral with loss of a constant depending on $K_0$. By picking $\tilde \tau_0 \gg 1$ such that $\nu_+(\tilde \tau) \ll 1$ depending on $K_0$, these estimates conclude \eqref{eqadamondra-1}.

\mbox{}

\underline{3. Conclusion of proof by coercivity of energy.} Lastly, from \eqref{eqlowfreqenergyest2} and \eqref{eqestofcalF} with the orthogonality conditions \eqref{eqlowfreqorthoassump01}-\eqref{eqlowfreqorthoassump02}-\eqref{eqlowfreqorthoassump03}, we have 
\be 
  (\calE_{\rm cor} - \calF) - \frac 12 c_{0*} |\ln M|^{-3} \| \tbw_{low;+} \|_{\dot \HH^2_\nu \times \dot H^1}^2  \gtrsim -\frac{\nu_+(\tau_+)^2}{|\ln \nu_+(\tau_+)|^2}. 
\ee 
This and \eqref{eqadamondra-1} imply the desired improved estimate \eqref{eqlowfreqboundimprov} and hence conclude the proof of Proposition \ref{proplowfreqest}. 
\end{proof} 

\section{Dynamics of modulation parameter and stable/unstable mode}\label{sec:dyn-modulation-parameters}
\subsection{Sharp modulation estimate for $\dot \a$} \label{secsharpmod}

In this subsection, we want to improve the bootstrap assumption \eqref{eqbootassump1} on the upper and lower bound of $\nu$.

\begin{proposition}[Improving the upper-lower bound of $\nu$] \label{propupperlowerboundnu}
Assume the trapped regime of Definition \ref{def: trapped regime}. 
Then for $\tilde \tau_0$ large enough,
we can denote 
\be  \nu(\tilde \tau) = \frac{1}{64} e^{-\frakp\sqrt{\tilde \tau} + h(\tilde \tau)},
\ee 
with $\frakp$ as in \eqref{eqdeffrakpbarkappa}, 
and have the following bound on the oscillation:
\be 
  |h(\tilde \tau)| \lesssim C_2. 
  \label{equpperlowerboundnuimprov}
\ee 
\end{proposition}

The key of the proof is the following sharp modulation estimate of $\dot \a$ (in comparison to Lemma \ref{lem:rough dot alpha est}). 

\begin{lemma}[Sharp modulation estimate for $\dot \a$]\label{lemupperlowerboundnu}
    Under the assumption of Proposition \ref{propupperlowerboundnu}, we define the auxiliary quantity\footnote{Throughout the statement and proof of this proposition, we assume 
    \[\tilde \tau = \tau_+,\quad \nu(\tilde \tau) = \nu_+(\tau_+), \quad \a(\tilde \tau) = \a_+(\tau_+), \] 
    are independent of $z_+$, since all the functions and inner product considered are restricted to the region $\{ |z_+| \le 2\delta^* \}$.}
    \be G(\tau_+) = \a (\Lambda W, \Lambda W \chi_{\delta^* \nu^{-1}}) + (w_+^{(2)}, \nu^{-1} (\Lambda W)_{\nu, a} \chi_{\delta^*}) =: G_0(\tau_+) + G_1(\tau_+)  \label{eq:def G functional} \ee
    Then it satisfies 
    \begin{align}
     \left| G - 64 \nu |\ln \nu|\right|& \lesssim \nu, \label{eq:sharp mod est 1} \\
     \left| \dot G - \frac{\frakp^2}{2} \frac{G}{\ln G - \ln |\ln G|}\right| &\lesssim C_2 \frac{G}{|\ln G|^2}.  \label{eq:sharp mod est 2} 
    \end{align}
\end{lemma}

\begin{proof}[Proof of Lemma \ref{lemupperlowerboundnu}] \mbox{}

\underline{1. Proof of \eqref{eq:sharp mod est 1}.} 

For $G_0$, we invoke the explicit formula of $\Lambda W$ and \eqref{eqbootassump2} to compute 
\be 
 G_0(\tau_+)  =\a( 64 |\ln \nu| + O(1)) = 64 \nu |\ln \nu| + O(\nu).  \label{eq:G0est}
 \ee 
For $G_1$, we can perform frequency decomposition and use \eqref{eqbootassump4} and \eqref{eq: bootstrap bound w+} for $w_+^{(2)}$, and Lemma \ref{lem: a shift high freq} for high frequency projections of $(\Lambda W)_{\nu, a}$. Thus with $L \ge 3$, 
\begin{align}
      |G_1| & \le \| \PP_{\le L; +} w_+^{(2)} \|_{L^4(B_{2\delta^*})} \| \nu^{-1} (\Lambda W)_{\nu, a} \chi_{\delta^*} \|_{L^\frac 43} + \| w_+^{(2)} \|_{L^2(B_{2\delta^*})} \|\nu^{-1}\chi_{\delta^*} \PP_{> L;+} (\Lambda W)_{\nu, a} \|_{L^2} \nonumber   \\
      &\lesssim C_2 \frac{\nu}{|\ln \nu|} + C_3 \frac{\nu}{|\ln \nu|} (|a|/\nu)^{L-1} \lesssim C_2 \frac{\nu}{|\ln \nu|} \label{eq:G1est}
\end{align}
These estimates clearly imply \eqref{eq:sharp mod est 1}.

\mbox{}

\underline{2. Proof of \eqref{eq:sharp mod est 2}.} 

To begin with, we evaluate
\be 
\ln G = \ln \nu + \ln |\ln \nu| + O(1),\quad \Rightarrow \quad \ln \nu = \ln G - \ln |\ln G| + O(1) \label{eqestlnlnG}
\ee 
where the bounds of $O(1)$ terms are independent of $K_0, C_2 ,C_3$. With $G = G_0 + O(\nu) = \nu_+ (\Lambda W, \Lambda W \chi_{\delta^* \nu^{-1}}) + O( \nu)$ from above, we can rewrite \eqref{eq:sharp mod est 2} as 
\be \left| \dot G + \frac{\frakp^2}{2} \frac{\nu }{|\ln \nu|} (\Lambda W, \Lambda W \chi_{\delta^* \nu^{-1}})\right| \lesssim C_2 \frac{\nu}{|\ln \nu|}. 
\label{eq:sharp mod est 2'}
\ee 

Now we compute the leading order terms of $\dot G_0,\dot G_1$: 
\be 
 \left| \dot G_0 - \dot \a (\Lambda W, \Lambda W \chi_{\delta^* \nu^{-1}}) \right| = \left| \a \frac{\dot \nu}{\nu} \left(\Lambda W, \Lambda W \left( \nu \pa_\nu \chi_{\delta^* \nu^{-1}} \right)\right)\right| \lesssim  \frac{\nu}{|\ln \nu|},\label{eqsharpmodGasymp1}
\ee 
\begin{align}
    &\left| \dot G_1 - (\pa_{\tau_+} w_+^{(2)}, \nu^{-1} (\Lambda W)_{\nu, a} \chi_{\delta^*})\right| \le \left| \left( w_+^{(2)}, \left[\frac{\dot \nu}{\nu^2}  (\Lambda_0 \Lambda W)_{\nu, a} + \frac{\dot a}{\nu}(\pa_1 \Lambda W)_{\nu, a} \right] \chi_{\delta^*} \right)  \right| \nonumber \\
    \lesssim &\nu^{-1} \| w_+^{(2)}\|_{L^4(B_{2\delta^*})} \left(\| \dot \nu\nu^{-2} (\Lambda_0 \Lambda W)_{\nu, a} \chi_{\delta^*} \|_{L^{\frac 43}} + \| \dot a\nu^{-1} (\pa_1 \Lambda W)_{\nu, a} \chi_{\delta^*} \|_{L^{\frac 43}} \right) \nonumber \\
    \lesssim & C_3 \frac{\nu^2}{|\ln \nu|^2} \ll \frac{\nu}{|\ln\nu|}. \label{eqsharpmodGasymp2}
\end{align}
And we claim the following relations between these leading order parts 
\begin{align}
 \left| (\pa_{\tau_+} w_+^{(2)}, \nu^{-1} (\Lambda W)_{\nu, a} \chi_{\delta^*}) + \left( \dot \a   + \frac{\frakp^2}{2} \frac{\nu}{|\ln \nu|} \right) (\Lambda W, \Lambda W \chi_{\delta^* \nu^{-1}}) \right| \lesssim C_2\frac{\nu}{|\ln \nu|}. \label{eqsharpmodGasymp3} 
\end{align}

These estimates \eqref{eqsharpmodGasymp1}, \eqref{eqsharpmodGasymp2}, \eqref{eqsharpmodGasymp3} imply \eqref{eq:sharp mod est 2'}.

The rest of the proof will be devoted to proving \eqref{eqsharpmodGasymp3}.

\mbox{}

\underline{\textit{2.1. Proof of \eqref{eqsharpmodGasymp3}.}} Plugging in the evolutionary equation of $\bm w_+$ \eqref{eqevotbw+10} yields
 \begin{align}
    &(\pa_{\tau_+} w_+^{(2)}, \nu^{-1} (\Lambda W)_{\nu, a} \chi_{\delta^*}) \nonumber  \\
    =& \left( -H_{0, \nu, a} w_+^{(1)} + \Mod^{(2)}, \nu^{-1} (\Lambda W)_{\nu, a} \chi_{\delta^*} \right) \label{eq:168expand1} \\
    +&  \left(- \Lambda_{0, z_+}w_+^{(2)} + \Mod'^{(2)} + E^{(2)} + R_{+;{\rm other}}^{(2)} + V_+^{(1)} \e_+^{(1)} + N_+(\e_+^{(1)}), \nu^{-1} (\Lambda W)_{\nu, a} \chi_{\delta^*} \right). \label{eq:168expand2}
\end{align}
We will evaluate each term on the right hand side.

\textit{(a) Leading order terms \eqref{eq:168expand1}.} 
Firstly, using $H_{0, \nu, a} (\Lambda W)_{\nu, a} = 0$ on $\{ |z_+| \le 2\delta^* \}$ and
\[ \nabla_{z_+}\left( \nu^{-1} (\Lambda W)_\nu(z_+) + 8 |z_+|^{-2} \right) = O(\nu^2),\quad {\rm on} \,\,\,B_{2\delta^*} - B_{\delta^*}
\]
from the explicit formula of $\Lambda W$ \eqref{eqformulaLambdaW}, plus the $L^2$ bound of $w_+^{(1)}$ \eqref{eqbootassump4L2} \eqref{eq:G1est}, 
we have 
\begin{align*}
    &\left| \left( -H_{0, \nu, a} w_+^{(1)}, \nu^{-1} (\Lambda W)_{\nu, a} \chi_{\delta^*} \right) \right| = \left| \left( - w_+^{(1)},  [H_{0, \nu, a}, \chi_{\delta^*}] (\nu^{-1} (\Lambda W)_{\nu, a}) \right)\right| \\
    \le & \| \PP_{\le L; +} w_+^{(1)}\|_{L^2(B_{2\delta^*})} \left\| [H_{0, \nu, a}, \chi_{\delta^*}] (\nu^{-1} (\Lambda W)_{\nu, a}) \right\|_{L^2(B_{2\delta^*} - B_{\delta^*})}\\
    +& \| w_+^{(1)}\|_{L^2(B_{2\delta^*})} \left\|\PP_{> L; +}( [H_{0, \nu, a}, \chi_{\delta^*}] (\nu^{-1} (\Lambda W)_{\nu, a}) )\right\|_{L^2(B_{2\delta^*} - B_{\delta^*})} \\
    \lesssim& C_2 \frac{\nu}{|\ln \nu|}.
\end{align*}

For the second term in \eqref{eq:168expand1}, we recall the expansion of  $\phi_{\nu, a}^{(2)}$ from \eqref{id:psp-phi} to see 
\begin{align}
 &  \left(\Mod^{(2)}, \nu^{-1} (\Lambda W)_{\nu, a} \chi_{\delta^*} \right) \nonumber \\
 =& \left((-\dot \a + \l\a - c_I \nu)\nu^{-1} (\Lambda W)_{\nu, a} +  \a\frac{\dot \nu}{\nu} \nu^{-1}(\Lambda_0 \Lambda W)_{\nu, a},\nu^{-1} (\Lambda W)_{\nu, a} \chi_{\delta^*} \right) \label{eqMod2expand1} \\
 + &\left((-\dot \a + \l\a - c_I \nu)(\Lambda + \l)\phi_\nu^{(1)} - \a (\dot \nu \pa_\nu + \dot a \pa_a)((\Lambda + \l)\phi_{\nu, a}^{(1)}),\nu^{-1} (\Lambda W)_{\nu, a} \chi_{\delta^*} \right)  \label{eqMod2expand2}
\end{align}
where we exploited the orthogonality $((\pa_1 \Lambda W)_{\nu, a}, (\Lambda W)_{\nu, a} \chi_{\delta^*}) = 0$. 
By change of variable and recall $\l$ and $c_I$ from \eqref{id:psp-phi} and \eqref{id:interaction-correction:formula-cI-cI'}, we compute 
\be 
\begin{split}
 \eqref{eqMod2expand1} &= \left(-\dot \a - \frac{\a}{2|\ln \nu|} - \frac{(1-l^4)\nu}{2l^2|\ln \nu|}\right) (\Lambda W, \Lambda W \chi_{\frac{\delta^*}{\nu}, \frac{a}{\nu}}) +  \a\frac{\dot \nu}{\nu}  (\Lambda_0 \Lambda W, \Lambda W \chi_{\frac{\delta^*}{\nu}, \frac{a}{\nu}}) \\
 &= - \left( \dot \a   + \frac{1+l^2 -l^4}{2l^2} \frac{\nu}{|\ln \nu|} \right) (\Lambda W, \Lambda W \chi_{\delta^* \nu^{-1}}) + O\left( \frac{\nu}{|\ln \nu|} \right)
 \end{split} \label{eqMod2expand3}
\ee 
where $\chi_{\frac{\delta^*}{\nu}, \frac{a}{\nu}}(y) = \chi_{\frac{\delta^*}{\nu}}(y-\frac a\nu)$, and we exploited that $(\Lambda W, \Lambda W (\chi_{\frac{\delta^*}{\nu}, \frac{a}{\nu}} - \chi_{\frac{\delta^*}{\nu}})) = O(a\nu^{-1})$. 
Using the $\dot H^1$ bound related to $\phi_\nu^{(1)}$ from \eqref{eqbddofphiinSobo}, we easily see 
\be |\eqref{eqMod2expand2}| \lesssim C_2 \frac{\nu}{|\ln \nu|^2}.
\ee

Combining these estimates and recalling $\frakp^2 = 1 + \frac{1-l^4}{l^2}$, we obtain 
\be 
\left| \eqref{eq:168expand1} + \left( \dot \a   + \frac{\frakp^2}{2} \frac{\nu}{|\ln \nu|} \right) (\Lambda W, \Lambda W \chi_{\delta^* \nu^{-1}}) - G_2 \right| \lesssim C_2 \frac{\nu}{|\ln \nu|}.
\ee 

\textit{(b) Error terms \eqref{eq:168expand2}.} We will show 
\be 
  \left| \eqref{eq:168expand2} \right| \lesssim C_2\frac{\nu}{|\ln \nu|}. \label{eqsharpmodresidualest0}
\ee 

For the first term, similar to \eqref{eq:G1'est}, we apply \eqref{eqbootassump4}, \eqref{eq: bootstrap bound w+}, and Lemma \ref{lem: a shift high freq} to estimate
\begin{align*}
   &\left| \left(- \Lambda_{0, z_+}w_+^{(2)}, \nu^{-1} (\Lambda W)_{\nu, a} \chi_{\delta^*} \right)\right| \\
   \le& \|\PP_{\le L;+} w_+^{(2)}\|_{L^4(B_{2\delta^*})} \left\| \Lambda_{0, z_+}\left( \nu^{-1} (\Lambda W)_{\nu, a} \chi_{\delta^*} \right) \right\|_{L^\frac 43} + \| w_+^{(2)}\|_{L^2(B_{2\delta^*})} \| \PP_{>;+} \nu^{-1} (\Lambda W)_{\nu, a} \chi_{\delta^*}\|_{L^2} \\
   \lesssim& C_2 \frac{\nu}{|\ln \nu|} + C_3 \frac{\nu}{|\ln \nu|}(|a|/\nu)^{L-2} \lesssim C_2 \frac{\nu}{|\ln \nu|}. 
\end{align*}
For the second term, we recall the definition of $\Mod'$ from \eqref{def:Mod'} and the definition of $\bm \psi_{\nu, a}$ in \eqref{id:psp-psi}. Using the orthogonality between the first spherical class and radial function (centered at $a\vec e_1$), we compute 
\begin{align}
    &(\Mod'^{(2)}, \nu^{-1} (\Lambda W)_{\nu, a} \chi_{\delta^*}) \nonumber \\
    =& ((-\dot \beta - c_I' \nu^3)\Lambda_{0, z_+} \psi^{(1)}_{\nu, a} - \beta (\Lambda_{0, z_+} \pa_{\tau_+} \psi^{(1)}_{\nu, a} + \nu^{-3} \dot a (\pa_1^2 W)_{\nu, a} ), \nu^{-1} (\Lambda W)_{\nu, a} \chi_{\delta^*}) \nonumber \\
    =&\left( (\dot \beta + c_I' \nu^3) \psi_{\nu, a}^{(1)} + \beta \pa_{\tau_+} \psi_{\nu, a}^{(1)}, \nu^{-1} ((\Lambda_0 + a\nu^{-1}\pa_1)\Lambda W)_{\nu, a} \right) - \beta \dot a \nu^{-2} (\pa_1^2 W, \Lambda W \chi_{\nu^{-1} \delta^*}) \nonumber \\ 
    =& O((|\dot \beta| + |\beta| + \nu^3)|\ln \nu|^{-\frac 12}) + O(|\beta \dot a|\nu^{-2}) = O(C_2 \nu^2|\ln \nu|^{-\frac 12}). \label{eq:est Mod' almost ortho}
\end{align}
Here we estimated $\psi_{\nu, a}^{(1)}, \pa_{\tau_+}\psi_{\nu, a}^{(1)}$ in $L^2$ by \eqref{eqbddofphiinSobo2}. 

For the residuals, we notice that $\| \nu^{-1} (\Lambda W)_{\nu, a} \chi_{\delta^*} \|_{L^{\frac 43}} \lesssim 1$ and by Lemma \ref{lem: basic est boot} (5)-(6) that
\be 
  \left\|E^{(2)} + R_{+;{\rm other}}^{(2)} + V_+^{(1)} \e_+^{(1)} + N_+(\e_+^{(1)}) \right\|_{\dot H^1(B_{2\delta^*})} \lesssim C_2 \frac{\nu}{|\ln \nu|}. \label{eqsharpmodresidualest}
\ee 
This concludes \eqref{eqsharpmodresidualest} and hence \eqref{eqsharpmodresidualest0}. 

Combining the estimates of \eqref{eq:168expand1} and \eqref{eq:168expand2} implies \eqref{eqsharpmodGasymp3}.

\end{proof}

\begin{proof}[Proof of Proposition \ref{propupperlowerboundnu}]

Rewrite $G = G(\tilde \tau)$ from Lemma \ref{lemupperlowerboundnu} in the following form
\be 
 G(\tilde \tau) = \frakp  \tilde \tau^{\frac 12} e^{-\frakp\sqrt{\tilde \tau} + \eta(\tilde \tau)}.\label{eqdecompG}
\ee
We claim the following bound on $[\tilde \tau_0, \tilde \tau_1]$:
\be |\eta| \lesssim C_2,\quad |\dot \eta| \lesssim C_2 \tau^{-1}. \label{eqapriorih}
\ee
Then it will imply \eqref{equpperlowerboundnuimprov} with suitable enlarged constant, because $G$ is related to $\nu$ from \eqref{eq:sharp mod est 1} and \eqref{eqestlnlnG}, so that
\be  \nu = \frac{1}{64} \frac{G}{|\ln G|}\left( 1 + O\left( \frac{\ln |\ln G|}{|\ln G|}\right) \right) = \frac{e^{-\frakp \sqrt{\tilde \tau} + \eta}}{64}\left( 1 + O\left( \frac{|\ln \tilde \tau|+|h|}{\sqrt{\tilde \tau}}\right)\right).
\ee

Now we will prove \eqref{eqdecompG} by firstly verifying \eqref{eqapriorih} at $\tilde \tau = \tilde \tau_0$, and then using a continuity argument and \eqref{eq:sharp mod est 2} to propagate it.

\underline{1. Boundedness of $\eta(\tilde \tau_0)$.} For $\tilde \tau = \tilde \tau_0$, from the choice of initial data $\nu_0 = \frac{1}{64} e^{-\frakp\sqrt{\tilde \tau_0}}$, $|\nu_0 - \nu(\tilde \tau_0)| \lesssim \nu_0^2$ \eqref{eqinitialsmallness2}, and \eqref{eq:sharp mod est 1}, we have 
$$\nu(\tilde \tau_0) = \frac{1}{64}e^{-\frakp \sqrt{\tilde \tau_0}} \left(1 + O(\tilde \tau_0^{-\frac 12}) \right),\quad \Rightarrow \quad G(\tilde \tau_0) =  \frakp  \tilde \tau_0^{\frac 12} e^{-\frakp\sqrt{\tilde \tau_0}} \left(1 + O(\tilde \tau_0^{-\frac 12}) \right). $$

\underline{2. Boundedness of $\dot \eta(\tilde \tau_0)$ and propagation.} From the continuity argument for \eqref{eqapriorih}, we can assume $|\eta| \ll \ln \tilde \tau$ with $\tilde \tau_0 \gg 1$. We begin by rewriting \eqref{eq:sharp mod est 2} as ODE inequality of $\eta$: since
\bee
\dot G &=& \left(-\frac{\frakp}{2\sqrt{\tilde \tau}} + \frac{1}{2\tilde \tau} + \dot \eta \right)G \\
\ln G &=& -\frakp \sqrt{\tilde \tau} + \eta + \frac 12 \ln \tilde \tau + \ln \frakp = -\frakp \sqrt{\tilde \tau}\left(1 + O\left((|\eta| + |\ln \tilde \tau|) \tilde \tau^{-\frac 12}\right) \right) \\
\ln |\ln G| &=& \frac 12 \ln \tilde \tau + O\left((|\eta| + |\ln \tilde \tau|) \tilde \tau^{-\frac 12}\right) ,
\eee
we plug them into \eqref{eq:sharp mod est 2} to obtain
\[
\begin{split}&\left|\left( -\frac{\frakp}{2\sqrt{\tilde \tau}} + \frac{1}{2\tilde \tau} + \dot \eta\right) - \frac{\frakp^2}{2} \left( -\frakp\sqrt{\tilde \tau} + \eta + O\left((|\eta| + |\ln \tilde \tau|) \tilde \tau^{-\frac 12}\right)  \right)^{-1} \right|\\
\lesssim&\frac{C_2}{\tilde \tau}\left(1 +  O\left((|\eta| + |\ln \tilde \tau|) \tilde \tau^{-\frac 12}\right) \right)
\end{split}
\]
namely, with $|\eta| \ll \ln \tilde \tau$, 
\be
  \left| \dot \eta + \frac{\eta + 1}{2\tilde \tau}  + O(\tilde \tau^{-3/2} \ln \tilde \tau) \right| \lesssim \frac{C_2}{\tilde \tau}\left(1 + O(\tilde \tau^{-\frac 12}\ln \tilde \tau) \right).\label{eqODEineqh}
\ee
Clearly, at $\tilde \tau = \tilde \tau_0$, 
this implies $|\dot \eta(\tilde \tau_0)| \lesssim  C_2 \tilde \tau_0^{-1}$. The uniform bound of $\eta$ in \eqref{eqapriorih} follows by a continuity argument noticing the sign of $\dot \eta$, which then leads to the bound of $\dot \eta$ through \eqref{eqODEineqh}.
\end{proof}

\subsection{Outgoing dynamics of $\dot \nu$}\label{sec142}

As a corollary of Lemma \ref{lemupperlowerboundnu}, we can also obtain the dynamical control relates to $\dot \nu/\nu$ as an outgoing condition. 

\begin{lemma}[Outgoing dynamics of $\dot \nu$] \label{lem: bar G} Assume the trapped regime of Definition \ref{def: trapped regime} and $\tilde \tau_0$ large enough. We define 
\be 
  {\bar G}(\tau_+) = \nu - \frac{G(\tau_+)}{(\Lambda W, \Lambda W \chi_{\delta^* \nu^{-1}})} = \dot \nu - \frac{\a G_1(\tau_+)}{G_0(\tau_+)}, \label{eq:def barG}
\ee 
with $G, G_0, G_1$ from \eqref{eq:def G functional} in Lemma \ref{lemupperlowerboundnu}. Then it satisfies 
\begin{align}
    \left| {\bar G} - \dot \nu \right| &\lesssim C_2 \nu|\ln \nu|^{-2},  \label{eq:dotnu mod est 1} \\
    \left| \dot{{\bar G}} - {\bar G} - \frac{\frakp^2}{2}\frac{\nu}{|\ln \nu|}\right| &\lesssim C_2 \nu|\ln \nu|^{-2}.  \label{eq:dotnu mod est 2}
\end{align}
\end{lemma}
\begin{proof}
    The first estimate easily follows from the asymptotics of $G_0$ \eqref{eq:G0est} and upper bound of $G_1$ \eqref{eq:G1est}.
    Now we check \eqref{eq:dotnu mod est 2} by applying \eqref{eq:sharp mod est 2}, \eqref{eqestlnlnG}: 
    \begin{align*}
\dot {\bar G} =& \dot \nu -\frac{\dot G}{(\Lambda W, \Lambda W \chi_{\delta^* \nu^{-1}})} + G \frac{\dot \nu}{\nu}\frac{\left(\Lambda W, \Lambda W \left( \nu \pa_\nu \chi_{\delta^* \nu^{-1}} \right)\right)}{(\Lambda W, \Lambda W \chi_{\delta^* \nu^{-1}})^2}\\
= & {\bar G} + O(C_2 \nu |\ln \nu|^{-2}) - \frac{\frac{64 \frakp^2 \nu |\ln \nu| ( 1+ O(C_1|\ln \nu|^{-1}))}{2\ln \nu(1 + O(|\ln \nu|^{-1})}}{64  |\ln \nu|(1 + O(|\ln \nu|^{-1})} + O(C_1 \nu |\ln \nu|^{-2})  \\
=& {\bar G} + \frac{\frakp^2}{2}\frac{\nu}{|\ln \nu|}+ O(C_2 \nu |\ln \nu|^{-2}).
\end{align*}
\end{proof}

\subsection{Outgoing dynamics of $a, \dot a$}\label{sec outgoing dym a dot a}
\begin{lemma}[Sharp modulation estimate for $\dot \beta$]\label{lem: sharp mod est dot beta}
    Assume the trapped regime of Definition \ref{def: trapped regime} and $\tilde \tau_0$ large enough. We define the auxiliary quantity
    \be G'(\tau_+) = \beta \| \pa_1 W \|_{L^2}^2 + (w_+^{(2)}, (\pa_1 W)_{\nu, a} \chi_{\delta^*}) =: G_0'(\tau_+) + G_1'(\tau_+)  \label{eq:def G' functional} \ee
    Then it satisfies 
    \begin{align}
     \left| G' - \| \pa_1 W \|_{L^2}^2 \beta \right|& \lesssim C_3 \nu^3 |\ln \nu|^{-\frac 14}, \label{eq:sharp mod est 3} \\
     \left| \dot G' - \frac{\dot \nu}{\nu} G'\right| &\lesssim \nu^3.  \label{eq:sharp mod est 4} 
    \end{align}
\end{lemma}
\begin{proof} The proof is similar to (and simpler than) that of Lemma \ref{lemupperlowerboundnu}. We only sketch the key estimates. 

\underline{1. Proof of \eqref{eq:sharp mod est 3}.}
    This follows from the following estimates
    \begin{align}
    |G_1'| & \le \|w_+^{(2)} \|_{L^4(B_{2\delta^*})} \| (\pa_1 W)_{\nu, a} \chi_{\delta^*} \|_{L^\frac 43} \lesssim C_3 \nu^3|\ln \nu|^{-\frac 14},
\label{eq:G1'est}
    \end{align}
    where we exploited the decay $|\pa_1 W| \lesssim \la  z \ra^{-3}$ and \eqref{eq: bootstrap bound w+}. 

\mbox{}

\underline{2. Proof of \eqref{eq:sharp mod est 4}.} Using the evolutionary equation of $\bm w_+$ \eqref{eqevotbw+10}, we compute 
 \begin{align}
    &(\pa_{\tau_+} w_+^{(2)},  (\pa_1 W)_{\nu, a} \chi_{\delta^*})- \left( -H_{0, \nu, a} w_+^{(1)} + \Mod'^{(2)}, (\pa_1 W)_{\nu, a} \chi_{\delta^*} \right) \label{eq:168expand1'} \\
    =&  \left(- \Lambda_{0, z_+}w_+^{(2)} + \Mod^{(2)} + E^{(2)} + R_{+;{\rm other}}^{(2)} + V_+^{(1)} \e_+^{(1)} + N_+(\e_+^{(1)}), (\pa_1 W)_{\nu, a} \chi_{\delta^*} \right). \label{eq:168expand2'}
\end{align}
We will prove \eqref{eq:sharp mod est 4} by showing that
\be 
\eqref{eq:168expand1'} = \dot G' - \frac{\dot \nu}{\nu} G' + O(\nu^3), \quad |\eqref{eq:168expand2'}| \lesssim C_3 \nu^3 |\ln \nu|^{-\frac 14}. \label{eq:168expand3'}
\ee 

Indeed, for \eqref{eq:168expand1'}, we compute
\begin{align}
  (\pa_{\tau_+} w_+^{(2)},  (\pa_1 W)_{\nu, a} \chi_{\delta^*}) &= \dot G_1' - (w_+^{(2)}, \pa_{\tau_+} ((\pa_1 W)_{\nu, a}))\chi_{\delta^*}) = \dot G_1' + O( C_3 \nu^3 |\ln \nu|^{-\frac 54}), \label{eq:1533 01} \\
  \left| \left( H_{0, \nu, a} w_+^{(1)} , (\pa_1 W)_{\nu, a} \chi_{\delta^*} \right) \right| 
  &\lesssim  \|w_+^{(2)} \|_{L^4(B_{2\delta^*})} \| [H_{0, \nu, a}, \chi_{\delta^*}] (\pa_1 W)_{\nu, a} \|_{L^\frac 43(B_{2\delta^*} - B_{\delta^*})} \nonumber \\
  &\lesssim C_3 \nu^3 |\ln \nu|^{-1}, \label{eq:1533 02}
\end{align} 
and with the definition of $\psi^{(2)}$ from \eqref{id:psp-psi},
\begin{align*}
    &\left(\Mod'^{(2)}, (\pa_1 W)_{\nu, a} \chi_{\delta^*} \right) \nonumber \\
    =&\left((-\dot \beta + c_I' \nu^3) \nu^{-2} (\pa_1 W)_{\nu, a} + \beta \frac{\dot \nu}{\nu} \nu^{-2}  (\Lambda_{-1} \pa_1 W)_{\nu, a}, (\pa_1 W)_{\nu, a} \chi_{\delta^*} \right) \nonumber \\
    + &\left((-\dot \beta + c_I' \nu^3) \nu^{-1} \Lambda \psi^{(1)} + \beta \frac{\dot \nu}{\nu}\nu \pa_\nu (\nu^{-1} \Lambda \psi^{(1)})+ \beta \frac{\dot a}{\nu} (\pa_1 \psi^{(2)} ), (\pa_1 W)_{\nu, a} \chi_{\delta^*} \right)\nonumber \\
    =& (-\dot \beta + c_I' \nu^3) (\| \pa_1 W \|_{L^2}^2 + O(\nu^2)) + \beta \frac{\dot \nu}{\nu} (\| \pa_1 W \|_{L^2}^2 + O(\nu^2)) \\
    +& \left( |\dot \beta| + \nu^3 + |\beta| \frac{|\dot \nu|}{\nu}\right)\left(\sum_{k = 0, 1} \|(\nu \pa_\nu)^k \nu^{-1} \Lambda \psi^{(1)} \|_{L^4(B_{2\delta^*})} \right)\| (\pa_1 W)_{\nu, a} \chi_{\delta^*} \|_{L^\frac 43}
\end{align*}
where in the second identity, we exploited $(\Lambda_{-1} \pa_1 W, \pa_1 W) = \| \pa_1 W \|_{L^2}^2$ and that $(\pa_1 \psi^{(2)},(\pa_1 W)_{\nu, a}\chi_{\delta^*}) = 0$ because they are located in different spherical classes centered around $a\vec e_1$. Finally, combined with  
the boundedness of $\beta, \dot \beta$ \eqref{eqbootassump103}-\eqref{eqbootassump7}, and the estimate for $\psi^{(1)}$ \eqref{eqbddofphiinSobo2}, we obtain 
\be 
 \left(\Mod'^{(2)}, (\pa_1 W)_{\nu, a} \chi_{\delta^*} \right) = - \dot G_0' + \frac{\dot \nu}{\nu} G_0' + O(\nu^3).\label{eq:1533 03}
\ee 
Combining \eqref{eq:1533 01}, \eqref{eq:1533 02}, \eqref{eq:1533 03}, and the smallness of $G_1'$ \eqref{eq:G1'est} leads to the estimate of \eqref{eq:168expand1'} in \eqref{eq:168expand3'}. For \eqref{eq:168expand2'}, we evaluate 
\begin{align*}
     \left|\left(\Lambda_{0, z_+}w_+^{(2)}, (\pa_1 W)_{\nu, a} \chi_{\delta^*} \right)\right| \lesssim  \|w_+^{(2)} \|_{L^4(B_{2\delta^*})} \| \Lambda_{0, z_+} (\pa_1 W)_{\nu, a} \|_{L^\frac 43(B_{2\delta^*})} \lesssim C_3 \nu^3 |\ln \nu|^{-\frac 14}, 
\end{align*}
and use the orthogonality between spherical classes and $(\pa_1 \Lambda W, \Lambda W) = (\Lambda_0 \pa_1 W, \pa_1 W) = 0$ to see
\begin{align*}
   & \left(\Mod^{(2)}, (\pa_1 W)_{\nu, a} \chi_{\delta^*} \right)\\
    =& \left( (-\dot \a + \l \a - c_I \nu) (\Lambda_{z_+} + \l)\phi_{\nu, a}^{(1)} - \a \pa_{\tau_+} ((\Lambda_{z_+} + \l)\phi_{\nu, a}^{(1)}), (\pa_1 W)_{\nu, a} \chi_{\delta^*} \right)\\
    =& O(C_2 \nu|\ln \nu|^{-1}  \cdot |\ln \nu|^{-1} \cdot \nu^2 |\ln \nu|^{-\frac 34}) = O(C_2 \nu^3 |\ln \nu|^{-\frac 54}),
\end{align*}
where we used the $L^4$ bound of LHS from \eqref{eqbddofphiinSobo}. 
 The remaining terms are bounded using \eqref{eqsharpmodresidualest}.
      \end{proof}

\begin{lemma}[Outgoing dynamics of $\dot a$]  \label{lem: bar G'} Assume the trapped regime of Definition \ref{def: trapped regime} and $\tilde \tau_0$ large enough. We define 
\be 
  {\bar G'}(\tau_+) = a - \frac{G'(\tau_+)}{\nu\|\pa_1 W\|_{L^2}^2} = \dot a - \frac{ G_1'(\tau_+)}{\nu \|\pa_1 W\|_{L^2}^2}, \label{eq:def barG'}
\ee 
with $G', G_1'$ from \eqref{eq:def G' functional} in Lemma \ref{lem: sharp mod est dot beta}. Then it satisfies 
\begin{align}
    \left| {\bar G'} - \dot a \right| &\lesssim C_3 \nu^2 |\ln \nu|^{-\frac 14},  \label{eq:dot a mod est 1} \\
    \left| \dot{\bar G'} - {\bar G'} \right| &\lesssim \nu^2.  \label{eq:dot a mod est 2}
\end{align}
\end{lemma}
\begin{proof}
    The first estimate \eqref{eq:dot a mod est 1} easily follows from the second definition of ${\bar G'}$ and \eqref{eq:G1'est}. Next, we use the first definition of $\bar G'$ to compute 
    \begin{align*}
        \dot{\bar G'} - \bar G'= (\dot a - \bar G') - \frac{\dot G' - \frac{\dot \nu}{\nu} G'}{\nu \| \pa_1 W \|_{L^2}^2}.
    \end{align*}
    The second estimate \eqref{eq:dot a mod est 2} is then implied by the boundedness \eqref{eq:dot a mod est 1}, \eqref{eq:sharp mod est 4}, and $|G'| \lesssim \nu^3 |\ln\nu|^2$ from \eqref{eqbootassump103}.
\end{proof}

\subsection{Dynamics of $d_{\rm u}, d_{\rm s}$.}\label{subsec:dyn-unstable-modes}

For notational simplicity, we denote $d_{\rm r}(\tilde \tau) = d_{\rm r}[\bm w_+, \nu](\tilde \tau)$ and their time derivative as $\dot d_{\rm r} := \pa_{\tilde \tau} d_{\rm r}$ with ${\rm r} \in \{{\rm u, s} \}$.

\begin{lemma}[Dynamics of stable/unstable components]\label{lemdynstableunstable}
     Assume the trapped regime of Definition \ref{def: trapped regime} and $\tilde \tau_0$ large enough. For $\tilde \tau \in [\tilde \tau_0, \tilde \tau_1]$, we have
     \begin{align}
         |d_{\rm s}| &\le C_{init,s} \frac{\nu^2}{|\ln \nu|}, \label{eqdynestdus1} \\
         \left| \dot d_{\rm u} - \l_H \nu^{-1} d_{\rm u} \right| &\le 2  \l_H \bar \kappa \frakp^2 \frac{\nu}{|\ln \nu|}.\label{eqdynestdus2} 
     \end{align}
\end{lemma}
\begin{proof}
     We firstly consider \eqref{eqdynestdus2}. Note that $\supp( \bm \varphi_{{\rm r};\nu,a}) \subset B_{2\nu^\frac 12} \subset B_{\delta^*}$ for ${\rm r} \in \{{\rm s, u} \}$ where $\tilde \tau = \tau_+$. Similar to the computation in Lemma \ref{lemupperlowerboundnu}, by the evolutionary equation of $\bm w_+$ \eqref{eqevotbw+10}, we have
    \begin{align}
        \dot d_{\rm u}
        = \left( \begin{pmatrix}
            0 & 1 \\ -H_{0, \nu, a} & 0
        \end{pmatrix}\bm w_+ + \bmMod + \bmMod', \bm \varphi_{{\rm u};\nu,a} \right) + R_{\rm u}
    \end{align}
    where the residual $R_{\rm u}$ is 
    \be 
\begin{split}
    R_{\rm u} &= (\bm w_+, (\dot \nu \pa_\nu + \dot a \pa_a) (\bm \varphi_{{\rm u};\nu,a})) + \left( (-\Lambda_{z_+} w_+^{(1)}, -\Lambda_{0,z_+} w_+^{(2)})^\top + \bm E, \bm \varphi_{{\rm u};\nu,a} \right)  \\
    &+ \l_H^{-1}  \left( R_{+;{\rm other}}^{(2)} + V_+^{(1)} \e_+^{(1)} + N_+(\e_+^{(1)}),\nu^{-1} (\varphi_H \chi_{\nu^{-\frac 12}})_{\nu, a} \right)
\end{split} \label{eqdefRrmu}
    \ee 

    For the leading order term, using the eigen computation \eqref{eq:unstablestable eigen} and exponential decay of $\varphi_H$ \eqref{eqdefHnegaeigendecay}, we can compute 
    \be 
    \begin{split}
      \left( \begin{pmatrix}
            0 & 1 \\ -H_{0, \nu, a} & 0
        \end{pmatrix}\bm w_+, \bm \varphi_{{\rm u};\nu,a} \right) &= \l_H \nu^{-1} d_{\rm u} + \left( w_+^{(1)},  [-H_{0, \nu, a}, (\chi_{\nu^{-\frac 12}})_{\nu, a}] \l_H^{-1} (\varphi_H)_{\nu, a} \right) \\
        &= \l_H \nu^{-1} d_{\rm u} + O\left( C_3 \nu^{-1} |\ln \nu|^{-1} e^{-2c_H \nu^{-\frac 12}}\right).
        \end{split} \label{eq: eigen compute varphiu}
    \ee 
    From the $L^\infty$ bound of $\phi_{\nu, a}^{(1)}$ and its variants \eqref{eqbddofphiinSobo}, we have 
    \begin{align*} \bmMod &= \begin{pmatrix}
        0 \\
        -(\dot \a - \l \a + c_I \nu)\nu^{-1} (\Lambda W)_{\nu, a} + \a \dot \nu \nu^{-2} (\Lambda_0 \Lambda W)_{\nu, a} + \a \dot a \nu^{-1}(\pa_1 \Lambda W)_{\nu, a} 
    \end{pmatrix}\\
    &+ O_{L^\infty \times L^\infty}(C_2 \frac{\nu}{|\ln \nu|}); 
    \end{align*}
    combined with the almost orthogonality of $\Lambda W_{\nu, a}$ and $(\pa_1 \Lambda W)_{\nu, a}$ to $(\varphi_H \chi_{\nu^{-\frac 12}})_{\nu, a}$  \eqref{eqLambdaWvarphiHcancel}, 
    we compute 
    \be 
    \begin{split}
       |\left( \bmMod, \bm \varphi_{{\rm u};\nu,a} \right)| = \left|\frac{\a \dot \nu}{\l_H \nu^3} \left( (\Lambda_0 \Lambda W)_{\nu, a}, (\varphi_H \chi_{\nu^{-\frac 12}})_{\nu, a}  \right)\right| + O(\frac{C_2 \nu^2}{|\ln \nu|}) \le \frac 32  \frac{ \l_H \bar \kappa \frakp^2 \nu}{|\ln \nu|}
       \end{split}
    \ee 
    where we used $|\dot \nu| \le \frakp^2 \nu |\ln \nu|^{-1}$, $\a \le 2\nu$ and the definition of $\bar \kappa$ \eqref{eqdeffrakpbarkappa} and that $\bar \kappa \ge 1$ to absorb the residuals. Next, we estimate $\bmMod'$ using its almost orthogonality as in \eqref{eq:est Mod' almost ortho} 
    \be 
     |\left( \bmMod', \bm \varphi_{{\rm u};\nu,a} \right)| \lesssim C_2 \nu^2|\ln \nu|^{-1}. 
    \ee 
    For the residual term \eqref{eqdefRrmu}, we use the bootstrap bound of $\PP_{0;+} \bm w_+$ \eqref{eqbootassump4}, $\| E^{(1)} \|_{L^\infty} \lesssim \frakp^2 \nu|\ln \nu|^{-1}$ and \eqref{eqsharpmodresidualest} to see 
    \be |R_{\rm u}| \lesssim C_2 \frac{\nu^2}{|\ln \nu|}.
    \ee 
    These estimates combined imply \eqref{eqdynestdus2}.

    Next, we claim the $d_{\rm s}$-counterpart dynamical estimate
    \be 
      \left| \dot d_{\rm s} + \l_H \nu^{-1} d_{\rm s} \right| \le 2  \l_H \bar \kappa \frakp^2 \frac{\nu}{|\ln \nu|}. \label{eqdynestdus3}
    \ee 
    This follows from almost the same computation, except that \eqref{eq: eigen compute varphiu} turns into 
\[
      \left( \begin{pmatrix}
            0 & 1 \\ -H_{0, \nu, a} & 0
        \end{pmatrix}\bm w_+, \bm \varphi_{{\rm s};\nu,a} \right) 
        = -\l_H \nu^{-1} d_{\rm s} + O\left( C_3 \nu^{-1} |\ln \nu|^{-1} e^{-2c_H \nu^{-\frac 12}}\right)
    \]
    by applying the second identity of \eqref{eq:unstablestable eigen}. To prove \eqref{eqdynestdus1}, with the initial smallness \eqref{eqinitialsmallness3} ensuring \eqref{eqdynestdus1} at $\tilde \tau = \tilde \tau_0$, it suffices to prove the following stronger conclusion (noticing that $C_{init,s} > 3\bar \kappa \frakp^2$)
    \be 
    \pm \pa_{\tilde \tau} \left( d_{\rm s} \nu^{-2}|\ln \nu| \right) \le 0,\quad {\rm when}\quad \pm d_{\rm s} \ge 3 \bar \kappa \frakp^2 \frac{\nu^2}{|\ln \nu|},  \label{eqdynestdus4}
    \ee
    and apply a standard continuity argument. Indeed, assuming $d_s \ge 3\bar \kappa \frakp^2 \frac{\nu^2}{|\ln \nu|}$ (and similarly for the case $d_s \le -3\bar \kappa \frakp^2 \frac{\nu^2}{|\ln \nu|}$), we compute using \eqref{eqdynestdus3}  that
    \begin{align*}
        \pa_{\tilde \tau} \left( d_{\rm s} \nu^{-2}|\ln \nu| \right) & = \dot d_{\rm s} \frac{|\ln \nu|}{\nu^2} - d_{\rm s} \frac{2|\ln \nu|+1}{\nu^3}\dot \nu \\
        &\le 2\l_H \bar \kappa \frakp^2 \nu^{-1} - d_{\rm s}\frac{|\ln \nu|}{\nu^3}  \left(\l_H -(2 + |\ln \nu|^{-1})|\dot \nu| \right).
    \end{align*}
    Assuming $\nu \ll 1$ and plugging in the assumption $d_{\rm s} \ge 3\bar \kappa \frakp^2 \frac{\nu^2}{|\ln \nu|}$ yields \eqref{eqdynestdus4} and hence conclude \eqref{eqdynestdus1}.
\end{proof}

\section{High-frequency estimate: II. nonlinear estimate}  \label{sec high nonlinear}

\subsection{Inside lightcone: Estimate for $\tilde w_{high}$} \label{subsec:highfreq-insides-cone}

\begin{proposition}[Improving the high-frequency bound] \label{prophighfreqimprove} Assume the trapped regime of Definition \ref{def: trapped regime} and $\tilde \tau_0$ large enough.

Then for $\tilde \tau \in [\tilde \tau_0, \tilde \tau_1]$, we have 
\be 
   \| (\tilde w_{high}, (\pa_\tau + \Lambda) \tilde w_{high}) \|_{(\dot{\tilde \HH}^2 \times \dot H^1)(\tilde \Gamma_{\tilde \tau})} \lesssim \left( C_{low}(\tilde \tau) + 1 \right) \frac{\nu}{|\ln \nu|}, \label{eqhighfreqbootimprov}
\ee
where 
\be 
  C_{low}(\tilde \tau) := \sup_{\tilde \tau' \in [\tilde \tau_0, \tilde \tau]} \left[ \| \PP_{\le L;\pm} \bm w_\pm \big|_{\tau_+ = \tilde \tau'} \|_{(\dot \HH_\nu^2 \times H^1)(B_{10\delta^*})} \nu(\tilde \tau')^{-1} |\ln \nu(\tilde \tau')|\right].
\ee 
\end{proposition}

\begin{proof}
    \underline{1. Preliminary estimates.}

    We claim that 
    \be \| \PP_{\le L;\pm} (\pa_{\tau_\pm} + \Lambda_{z_\pm})w_{\pm}^{(1)}\big|_{\tau_\pm = \tilde \tau} \|_{H^1(B_{10\delta^*})} \lesssim (1 + C_{low}(\tilde \tau)) \frac{\nu}{|\ln \nu|} \label{eqbootassump41}
    \ee
    Indeed, we only consider the $\bm w_+$ case. From the first equation of \eqref{eqevotbw+10}, on $B_{10\delta^*}$, 
    \begin{align*}
    &w_+^{(2)} - (\pa_{\tau_+} + \Lambda_{z_+})w_{+}^{(1)}\\
    =& -\Mod^{(1)} - \Mod'^{(1)} - E^{(1)}\\ 
    =& -(\l \a - c_I \nu)\phi_{\nu, a}^{(1)} + c_I' \nu^3 \psi_{\nu, a}^{(1)} +\pa_{\tau_+} (\a \phi_{\nu, a}^{(1)} + \beta \psi_{\nu, a}^{(1)} + \nu \tilde \phi_{+;\nu, a}^{(1)})
    \end{align*}
    With the bound \eqref{eqbddofphiinSobo}-\eqref{eqbddofphiinSobo2} and the bootstrap assumptions \eqref{eqbootassump2}, \eqref{eqbootassump6}, and \eqref{eqbootassump7}, we have 
\[ \left\| \left[ w_\pm^{(2)} -  (\pa_{\tau_\pm} + \Lambda_{z_\pm})w_{\pm}^{(1)}\right] \Big|_{\tau_\pm = \tilde \tau} \right\|_{H^1(B_{10\delta^*})} \lesssim (C_{low}(\tilde \tau) + 1) \frac{\nu}{|\ln \nu|}. \]
From the definition of $C_{low}$, $\| \PP_{\le L;\pm} w_\pm^{(2)}\big|_{\tau_\pm = \tilde \tau} \|_{H^1(B_{10\delta^*})} \le C_{low}(\tilde \tau) \frac{\nu}{|\ln \nu|}$. These two estimates imply 
\eqref{eqbootassump41}.

    Lastly, we notice that from the definition of $w_{high}$ \eqref{eqdefwhigh} and its matching with $\tilde w_{high}$ inside the light cone \eqref{eqmatchhighlowlightcone}, they satisfy
    \be \PP_{\le L;\pm} (\sigma_\pm \tilde w_{high}) = \PP_{\le L;\pm} (\sigma_\pm w_{high}),\quad {\rm on}\,\,\{|z_\pm| \le 10\delta^* \},  \label{eqhighfreqpropwhigh} \ee 
    and thus Lemma \ref{lem:coer of dot tilde H2} indicates that 
    \be 
    \| \tilde w_{high} \|_{\dot{\tilde H}^2(\Gamma_{\tilde \tau})} \sim \| \tilde w_{high} \|_{\dot{\tilde \HH}^2(\Gamma_{\tilde \tau})}.  \label{eqbddofwhighequivnorm}
    \ee 
    
    \mbox{}

    \underline{2. Timewise Estimates of source terms.}

    The evolutionary equation of $\tilde w_{high}$ \eqref{eqevowhigh1} has the form \eqref{eqHighfreqlinearmodel} with $v = \tilde w_{high}$ and the source term as $g = \sum_{k = 1}^5 g_k$. 
The rest of this step is devoted to prove that 
\be 
 \| g_k \|_{\dot H^1(\Gamma_{\tilde \tau})} \lesssim (C_{low}(\tilde \tau) + 1) \frac{\nu}{|\ln \nu|},\quad  k = 1, 2, 4, 5. \label{eqsmallnessg12345}
\ee 
We will handle the residual potential term $g_3$ in the next step.

\textit{Estimate of $g_1$.} Using \eqref{eqhighfreqpropwhigh} and $F = \sigma_\pm$ on $\{ |z_\pm| \le 10\delta^*\}$,
we can rewrite $g_1$ as 
\[ g_1 = V_\nu F^{-1} \left( 1 - \sum_\pm \chi_{\delta^*}(z_\pm) \right) \left( 1 - \sum_\pm  \chi_{2\delta^*}(z_\pm) \PP_{> L; \pm} \right) (F \tilde w_{high}). \]
The explicit formula of $V_\nu$ \eqref{eqdefVnu} yields 
\[
  \left| V_\nu F^{-1} \left( 1 - \sum_\pm \chi_{\delta^*}(z_\pm) \right) \right| \lesssim  \nu^2 \left(\sum_\pm |z_\pm|^{-4}\right) \mathbbm{1}_{\cup_\pm \{ |z_\pm| \ge \delta^* \} }(\tilde z)
\]
and using $\nabla_{\tilde z} = \frac{dz_\pm}{dz} \nabla_{z_\pm}$, 
\[\begin{split}
  &\left|\nabla_{\tilde z} \left( V_\nu F^{-1} \left( 1 - \sum_\pm \chi_{\delta^*}(z_\pm) \right) \right) \right| \lesssim \nu^2 \left(\sum_\pm |z_\pm|^{-5}\right) \mathbbm{1}_{\cup_\pm \{ |z_\pm| \ge \delta^* \} }(\tilde z) \\ 
  \lesssim& \nu^2 |\ln \nu| \left(\sum_\pm |z_\pm|^{-2} \la \ln |z_\pm/\nu| \ra^{-1}\right) \mathbbm{1}_{\cup_\pm \{ |z_\pm| \ge \delta^* \} }(\tilde z) 
  \end{split}
\]
With the self-evident boundedness of $\chi_{2\delta^*}(z_\pm) \PP_{> L; \pm}$ on weighted $L^2$ or $\dot H^1$ norm, we have 
\be \| g_1 \|_{\dot H^1(\Gamma_{\tilde \tau})} \lesssim \nu^2 |\ln \nu| \cdot \left\|\tilde w_{high} \right\|_{\dot{\tilde \HH}^2(\tilde \Gamma_{\tilde \tau})} \lesssim C_3 \nu^3  \label{eqestsourceg1} \ee

\textit{Estimate of $g_2$.} Compute 
\bee && \left[ (\Lambda_{0, z_\pm}+\Lambda_{z_\pm}) \pa_{\tau_\pm} + \Lambda_{0, z_\pm} \Lambda_{z_\pm} - \Delta_{z_\pm}, \chi_{2\delta^*}(z_\pm) \right]\\
 &=& 2(\Lambda_{2,z_\pm} \chi_{2\delta^*})(\pa_{\tau_\pm} + \Lambda_{z_\pm}) - 2\nabla_{z_\pm} \chi_{2\delta^*}\cdot \nabla_{z_\pm} +  (\Lambda_{z_\pm} \Lambda_{2, z_\pm} - \Delta_{z_\pm}) \chi_{2\delta^*}
\eee 
Then we can compute and apply \eqref{eqbootassump4L2} and \eqref{eqbootassump41} 
\be 
  \| g_2 \|_{\dot H^1(\Gamma_{\tilde \tau})} \lesssim  \sum_\pm \left\| \PP_{\le L;\pm} (w_\pm^{(1)}, (\pa_{\tau_\pm} + \Lambda_{z_\pm}) w_{\pm}^{(1)}) \Big|_{\tau_\pm = \tilde \tau}  \right\|_{(H^2 \times H^1)(B_{10\delta^*})} \lesssim (C_{low}(\tilde \tau) + 1) \frac{\nu}{|\ln \nu|}.  \label{eqestsourceg2}
\ee

\textit{Estimate of $g_4$.} The estimates of $E_{scalar}$ and $I$ outside soliton region, namely in $ \cap_\pm \{ |z_\pm \ge \delta^*\}$ are from \eqref{eqpointbddextRext} (where the $C_2$ can be refined as $C_{low}(\tilde \tau) + 1$) and \eqref{eqpointbddextI}. 

Now we bound $E_{scalar}$ and $I$ within the soliton region $\{ |z_+| \le 10\delta^*\}$, where the modulation parameters are independent of $z_+$. We bound $E_{scalar}$ \eqref{eqRbarextformula} separately: for the $-$ part, we can obtain the pointwise bound as in \eqref{eqpointbddextRext} for $k \ge 0$
\be 
\left|\nabla_{\tilde z}^k \left( (\Lambda_0 \Lambda W)_{\nu,- a}(z_-) + R^{ext}_-(z_-))  \chi_{\rm out}(z_-)\right)\right| \lesssim_k (C_{low}(\tilde \tau) + 1) \nu |\ln \nu|^{-1},\quad {\rm on}\,\,\{ |z_+| \le 10\delta^* \}; 
\ee 
and for the $+$ part, noticing that there $\frakq^{(1)}_+ = \frakq^{(2)}_+ = \frakq^{(3)}_+ = 1$ from \eqref{eqdeffrakqcoeff} and modulation parameters are independent of $z_+$, we can apply Lemma \ref{lem: a shift high freq} to see 
\be 
  \left\| \PP_{> L;+} \left( (\Lambda_0 \Lambda W)_{\nu, a}(z_+) + R^{ext}_+(z_+))  \chi_{\rm out}(z_+)\right) \right\|_{H_{z_+}^1(B_{10\delta^*})} \lesssim (|a|/\nu)^{L-3} \le \nu|\ln \nu|^{-1}
\ee 
with $L \ge 5$. For $I$, we do Taylor expansion on $\{ |z_+| \le \delta^* \}$ 
\begin{align*}
 \sigma_+^3 I =& 3\sigma_+ \sigma_-^{-1} W_{\nu, a}(z_+)^2 W_{\nu, -a}(z_-) + 3\sigma_+^2 \sigma_-^{-2} W_{\nu, a}(z_+) W_{\nu, -a}(z_-)^2 \\
 =&\nu^{-1} \left( W^2 (c_1 + \nu \sum_i c_{2,i} y_i + \nu^2 \sum_{i, j} c_{3, i, j} y_i y_j + O(\nu^3 |y|^3) + O(\nu|y| |a|)\right)_{\nu, a} + O(\nu \la \frac{z_+}{\nu} \ra^{-2}),\\
 =& \nu^{-1} \left( W^2 (c_1 + \nu \sum_i c_{2,i} y_i + \nu^2 \sum_{i, j} c_{3, i, j} y_i y_j \right)_{\nu, a} + O\left((\nu + |a|\nu^{-1}) \la \frac{z_+}{\nu} \ra^{-2}\right),
\end{align*}
Hence using Lemma \ref{lem: a shift high freq}, we can compute for $L \ge 5$, 
\be 
 \| \PP_{>L; +} (\sigma_+^3 I) \|_{H_{z_+}^1(B_{10\delta^*})} \lesssim \nu^{-1}(|a|/\nu)^{L - 1} + (\nu^2 + |a|) \lesssim \nu^2 |\ln \nu|^3.
\ee 
The bounds on $\{ |z_-| \le 10\delta^*\}$ follows by symmetry. 

Therefore, from the bounds above, when $\tilde \tau_0 \gg 1$, we have 
\begin{align} \| g_4 \|_{\dot H^1(\Gamma_{\tilde \tau})}& \lesssim \| E_{scalar} + I \|_{H^1(\Gamma_{\tilde \tau} \cap (\cap_\pm \{|z_\pm| \ge \delta^*\}) } + \sum_\pm \| \PP_{> L;\pm}(\sigma_\pm^3 (E_{scalar} + I))\|_{H^1_{z_\pm}(B_{\delta^*})}  \nonumber 
\\
\lesssim &(C_{low}(\tilde \tau) + 1) \frac{\nu}{|\ln \nu|}. \label{eqestsourceg4} 
\end{align}

\textit{Estimate of $g_5$.} From \eqref{eq: nonlinearity est},
\begin{align}
    \| g_5 \|_{\dot H^1(\Gamma_{\tilde \tau})} \lesssim \| N(\e^{(1)}) \|_{\dot H^1(\Gamma_{\tilde \tau})} \lesssim \nu^\frac 32.
\label{eqestsourceg5}
\end{align}

Now \eqref{eqestsourceg1}, \eqref{eqestsourceg2}, \eqref{eqestsourceg3}, \eqref{eqestsourceg4}, and \eqref{eqestsourceg5} verify \eqref{eqsmallnessg12345} when $\tilde \tau_0$ large enough depending solely on $C_2, C_3$.

\mbox{}

\underline{3. Time-averaged estimates of $g_3$.}

In this step, we estimate the last source term $g_3$ in \eqref{eqevowhigh1} as 
\be 
  \int_{\tilde \tau}^{\min\{\tilde \tau + 1, \tilde\tau_1\} } \| g_{3} \|_{\dot H^1(\Gamma_{\tilde \tau'})}^2 d\tilde \tau' \lesssim \nu(\tilde \tau)^\frac 52,\quad \forall\,\,\tilde \tau \in [\tilde \tau_0, \tilde \tau_1].   \label{eq:g3 integral est}
\ee 
Note that from the local constant behavior of $\nu$ and Cauchy-Schwarz inequality, this further leads to 
\be 
\begin{split}
 \int_{\tilde \tau_0}^{\tilde \tau} e^{-(\tilde \tau - \tilde \tau')/2} \| g_3 \|_{\dot H^1(\Gamma_{\tilde \tau'})} d\tilde \tau' \lesssim& \sum_{k=0}^{\lfloor \tilde \tau - \tilde \tau_0 \rfloor} e^{-(\tilde \tau - \tilde \tau_0 - k)/2} \nu(\tilde \tau_0+k)^{\frac 54} \\
 \lesssim& \int_{\tilde \tau_0}^{\tilde \tau} e^{-(\tilde \tau - \tilde \tau')/2} \nu(\tilde \tau')^\frac 54 d\tilde \tau' + \nu(\tilde \tau)^\frac 54
 \end{split}  \label{eq:g3 integral est 2}
\ee 

Recall the explicit formula of $V_\pm^{(1)}$ \eqref{eqVpmdecomp}, we further decompose it as
\be 
V_\pm^{(1)} = V_\pm^{(1, 0)} + V_\pm^{(1, 1)},\quad  V_\pm^{(1, 0)} := \mp 6a \nu^{-2} (W \pa_1 W)_\nu = \mp a \pa_1 V_\nu^{(0)} \quad {\rm on}\,\,\{|z_\pm| \le 10\delta^*\};
\ee  
and correspondingly decompose 
\be 
 g_3 = \sum_{j = 0, 1} g_{3, j} := \sum_{j = 0, 1} \sum_\pm \sigma_\pm^{-3} \chi_{2\delta^*} (z_\pm) [\PP_{\le L; \pm}, V_\pm^{(1, j)}](\sigma_\pm \e^{(1)}). 
\ee 

Notice that with Taylor's expansion of $3W_{\nu,\pm a}^2$ and the boundedness of $|a|$ \eqref{eqbootassump101}, we have 
\begin{align}
    |\nabla_{\tilde z}^k V_\pm^{(1,1)}| &\lesssim |a|^2 \nu^{-4-k} \la z_\pm/\nu\ra^{-6-k} + \nu^{-k} \la z_\pm / \nu \ra^{-2-k} \nonumber \\
    &\lesssim \nu^{-k} |\ln \nu|^4 \la z_\pm / \nu \ra^{-2-k} ,\quad {\rm for}\,\, k = 0, 1, \,\,{\rm on}\,\,\{ |z_\pm| \le 10\delta^* \}. 
\end{align}
Hence using the boundedness of $\PP_{\le L; \pm}$ in $L^2$ and $\dot H^1$, plus \eqref{eqSobolevesttildee+2}, we compute
\be
  \| g_{3, 1} \|_{\dot H^1(\Gamma_{\tilde \tau})} \lesssim C_4 \nu^2 |\ln \nu|^4.   \label{eqestsourceg3} 
\ee 
This time-wise bound implies \eqref{eq:g3 integral est} for $g_{3, 1}$. 

For $g_{3, 0}$, similar to the estimates of $J_1$ from \eqref{eq:decomp J1J2J3}, we exploit that $\chi_{2\delta^*}[\PP_{\le L;+}, V_+^{(1,0)}] = \chi_{2\delta^*}[\PP_{\le L;+}, V_+^{(1,0)}] \PP_{\sim L;+}$ from \eqref{eq: recurrenct Y0n}, and the smallness 
\[   \PP_{\sim L;+} (\e_+^{(1)} - w_+^{(1)}) =  \PP_{\sim L;+} (\a \phi_{\nu, a}^{(1)} + \beta \psi_{\nu, a}^{(1)} + \nu \tilde \phi_{\nu, a}^{(1)}) = O_{\HH^2_\nu}(\nu |\ln \nu|^2)^{L-1})\]
using the bound of $\a, \beta$ and Lemma \ref{lem: a shift high freq} (2). Thereafter, with $L \ge 5$, we can obtain the bound similar to \eqref{eq:timewise bound J1} as 
\begin{align}
    \| g_{3, 0} \|_{\dot H^1(\Gamma_{\tilde \tau})} \lesssim \sum_\pm |a| \nu^{-\frac 32} \frakQ_{\nu_+}[\PP_{\sim L;+}w_+^{(1)}(\tilde \tau_+)]^\frac 12 + \nu^3.
\end{align}
As in \eqref{eq: time est J1}, the time-averaged estimate \eqref{eq:g3 integral est} for $g_{3, 0}$ follows from Proposition \ref{propmidfreqest}.

\mbox{} 

\underline{4. End of proof by linear propagation estimate.}

Notice that the initial smallness \eqref{eqinitialsmallness} and $\bm w_\pm = \MM_\pm \bm w$ \eqref{id:def-vectorial-w+}, \eqref{eqdefMMpm} imply that $\| \bm w_\pm \big|_{\tau_\pm = \tilde \tau_0}\|_{(\HH_\nu^2 \times H^1)(B_{10\delta^*})} \lesssim \| \bm w(\tilde \tau_0)\|_{(\tilde \HH_\nu^2 \times H^1)(\Gamma_{\tilde \tau_0})} \lesssim \nu(\tilde \tau_0)|\ln \nu(\tilde \tau_0)|^{-1}$. Then the inequality \eqref{eqtildeHHnutildeHHnormequiv1} and the identification of $w_{high}$ and $\tilde w_{high}$ at initial time \eqref{eq: def initial tilde whigh} yield
\be  \| (\tilde w_{high}, (\pa_\tau + \Lambda) \tilde w_{high}) \|_{(\dot{\tilde \HH}^2 \times \dot H^1)(\tilde \Gamma_{\tilde \tau_0})} \lesssim \frac{\nu(\tilde \tau_0)}{|\ln \nu(\tilde \tau_0)|}. 
\ee 

Now we can plug this smallness and the estimate of source term \eqref{eqsmallnessg12345} and \eqref{eq:g3 integral est 2} into \eqref{eqhighfreqdecay} in  Proposition \ref{prophighfreqest}, and finally apply the local constant property of $\nu$ \eqref{eqlocalconst3} with $m = m' = 1$: 
\begin{align*}
     &\| (\tilde w_{high}, (\pa_\tau + \Lambda) \tilde w_{high}) \|_{(\dot{\tilde H}^2 \times \dot H^1)(\tilde \Gamma_{\tilde \tau})}\\
     \lesssim& e^{-(\tilde \tau - \tilde \tau_0)}  \frac{\nu(\tilde \tau_0)}{|\ln \nu (\tilde \tau_0)|} + \int_{\tilde \tau_0}^{\tilde \tau}  e^{-(\tilde \tau - \tilde \tau')/2} (C_{low}(\tilde \tau') + 1) \frac{\nu(\tilde \tau')}{|\ln \nu (\tilde \tau')|} d\tilde \tau' + \nu(\tilde \tau')^\frac 54\\
     \lesssim& (C_{low}(\tilde \tau) + 1) \frac{\nu(\tilde \tau)}{|\ln \nu(\tilde \tau)|}. 
\end{align*}
Here we exploited $C_{low}(\tilde \tau') \le C_{low}(\tilde \tau)$ when $\tilde \tau' \in [\tilde \tau_0, \tilde \tau]$ by definition. 
Finally, \eqref{eqhighfreqbootimprov} follows from replacing the $\dot{\tilde H}^2(\tilde \Gamma_{\tilde \tau})$ norm by $\dot{\tilde \HH}^2(\tilde \Gamma_{\tilde \tau})$ exploiting the norm equivalence \eqref{eqbddofwhighequivnorm}.
\end{proof}

\subsection{Outside lightcone: Estimate for $w^{(1)}$}\label{sec12.2}

\begin{proposition}[Improving the exterior bound]\label{prop:ext energy}
    Under the same condition as Proposition \ref{prophighfreqimprove}, for $\tilde \tau_0$ large enough, we have 
    \begin{align}
   \| (1 - \chi_{\rm in}) \bm w \|_{(\dot{\tilde H}^2 \times \dot H^1)(\tilde \Gamma_{\tilde \tau})} \lesssim & C_3 \nu,\quad \forall\,\,\tilde \tau \in [\tilde \tau_0, \tilde \tau_1], \label{eqexteriorimprove1} \\
   \| (1 - \chi_{\rm in}) \bm w \|_{(\dot H^1 \times L^2)(\tilde \Gamma_{\tilde \tau})} \lesssim& C_3 K_0 e^{-\frac{\frakp}{2}\sqrt{\tilde \tau_0}}\tilde \tau_0^{\frac 14},\quad \forall\,\,\tilde \tau \in [\tilde \tau_0, \tilde \tau_1]. \label{eqexteriorimprove2} 
\end{align}
\end{proposition}
\begin{proof} 
\underline{1. Exterior scalar evolutionary equation.} Since 
\be \supp(1 - \chi_{\rm in}(z)) \subset \bigcap_\pm \{|z_+| \ge 10\delta^*\}
\label{eqsuppprop1chi-} \ee 
from \eqref{eq:def chipm 2}, we have $(1-\chi_{\rm in}(z)) w^{(1)} (z)= (1-\chi_{\rm in}(z)) \e^{(1)}(z)$ from the identification \eqref{eqidentificationextwep1}. Hence using \eqref{eqevoeext}, we can derive its evolutionary equation 
\bee
\begin{split}
  &\left[ ( \pa_\tau + \Lambda_0) (\pa_\tau + \Lambda) - (\Delta + V) \right] \left((1-\chi_{\rm in}) w^{(1)} \right) \\
  =&\left( E_{scalar} + E_{bdry} + I + N(\e^{(1)}) \right) (1 - \chi_{\rm in}) 
  -\left[( \pa_\tau + \Lambda_0) (\pa_\tau + \Lambda) - \Delta, \chi_{\rm in} \right]w^{(1)}
  \end{split} 
\eee
Further by the support property \eqref{eqsuppprop1chi-}, we can rewrite the equation as 
 \be 
\left[ ( \pa_\tau + \Lambda_0) (\pa_\tau + \Lambda) - \Delta \right] ((1-\chi_{\rm in}) w^{(1)}) = (g_1 + g_4 + g_5)(1-\chi_{\rm in}) + g_6 + g_7, \label{eqextevoeqw12}
    \ee 
    where $g_1, g_4, g_5$ are from \eqref{eqevowhigh1}, and the new source terms are 
    \begin{align}
        g_6 & = E_{bdry} (1 - \chi_{\rm in}),\quad g_7 =   -\left[( \pa_\tau + \Lambda_0) (\pa_\tau + \Lambda) - \Delta, \chi_{\rm in} \right]w^{(1)}.
    \end{align}

\mbox{}

    \underline{2. $\dot H^2 \times \dot H^1$ estimate.} We will apply the semigroup estimate from Proposition \ref{prophighfreqest}. To begin with, we bound the source terms as 
\be 
  \sum_{k = 1, 4} \| g_k (1-\chi_{\rm in}) \|_{H^1(\tilde \Gamma_{\tilde \tau})} +   \| g_5 (1-\chi_{\rm in}) \|_{\dot H^1(\tilde \Gamma_{\tilde \tau})}\lesssim C_2 \frac{\nu}{|\ln \nu|},\quad \sum_{j = 6, 7} \| g_j \|_{H^1(\tilde \Gamma_{\tilde \tau})} \lesssim C_3 \nu. \label{eqextsourceest}
\ee 
Indeed, noticing that $\supp g_1, \supp g_4 \subset B_{1 + 2\delta^*}$ thanks to the compact support of $V, E_{scalar}, I$ from \eqref{eqdefVnu}, \eqref{eqdefIinteract} and \eqref{eqRbarextformula}, we have from Hardy's inequality that 
\[  \| g_k (1-\chi_{\rm in}) \|_{H^1(\tilde \Gamma_{\tilde \tau})} \lesssim \| g_k\|_{H^1(\tilde \Gamma_{\tilde \tau})} \lesssim  \| g_k\|_{\dot H^1(\tilde \Gamma_{\tilde \tau})} \lesssim C_2 \frac{\nu}{|\ln \nu|},\quad k = 1, 4, \]
where the last estimate comes from \eqref{eqestsourceg1} and \eqref{eqestsourceg4}. For $g_5$, we define the region 
\[ \Omega_{sol} := \cup_\pm \{ |z_\pm| \le 10\delta^*\}. \]
Recall the bootstrap assumption \eqref{eqbootassump5}, the definition of $\dot{\tilde \HH}^2_\nu(\Gamma_{\tilde \tau})$ norm \eqref{eqdefdotHHnu2normGamma}, and the identification of $w_{high}$ with $\tilde w_{high}$ in the light cone \eqref{eqmatchhighlowlightcone} to obtain
\begin{align}
 \| w^{(1)} \|_{H^2(\tilde \Gamma_{\tilde \tau} \cap (B_1 - \Omega_{sol}))} \lesssim |\ln \nu| \| w_{high} \|_{\dot{\tilde \HH}^2_\nu(\Gamma_{\tilde \tau})} \le C_3 \nu \label{eqFw1nearcone}
\end{align}
With $w^{(1)} =\e^{(1)}$ in $B_1 - \Omega_{sol}$ by \eqref{eqidentificationextwep1}, this bound easily implies $\| N(\e^{(1)}) \|_{L^2(\tilde \Gamma_{\tilde \tau} \cap ( B_1 - \Omega_{sol}))} \lesssim C_3^2 \nu^2$ via similar nonlinear estimate as Lemma \ref{lem: basic est boot} (6). 
Therefore, with the $\dot H^1$ estimate of $g_5$ \eqref{eqestsourceg5} and $ \supp \nabla \chi_{\rm in} \subset B_1 - \Omega_{sol} $, we estimate 
\begin{align*}  \| g_5 (1-\chi_{\rm in}) \|_{\dot H^1(\tilde \Gamma_{\tilde \tau})} \lesssim \|g_5  \|_{\dot H^1(\tilde \Gamma_{\tilde \tau})} + \| g_5 \|_{L^2(\tilde \Gamma_{\tilde \tau} \cap ( B_1 - \Omega_{sol}))} \lesssim \nu^\frac 32. 
\end{align*}
For $g_6$, its definition \eqref{eqdefEbdry0} implies straightforward pointwise bound 
\[ |\nabla_{\tilde z}^k E_{bdry}| \lesssim_k (|\dot \nu| + |\nu|) \sum_\pm \mathbbm{1}_{B_{1+2\delta^*} - B_1}(z_\pm),\quad {\rm for} \,\, k \ge 0,\]
leading to the desired $H^1$ estimate above. Finally, for $g_7$, we first derive the boundedness of $\pa_{\tilde \tau} w^{(1)}$ from \eqref{eqbootassump5}, \eqref{id:relation-w(2)-w(1)}, \eqref{eqderivformula7}, and \eqref{eqFw1nearcone} 
\be
\|\pa_{\tilde \tau} w^{(1)} \|_{H^1(\tilde \Gamma_{\tilde \tau} \cap (B_1 - \Omega_{sol}))} \lesssim \|\bm w \|_{(H^2 \times H^1)(\tilde \Gamma_{\tilde \tau} \cap (B_1 - \Omega_{sol}))} \lesssim C_3 \nu. \label{eqFw2nearcone}
\ee 
Then we evaluate $g_7$ using the change of variable Lemma \ref{lemchangevariable2}
\bee
g_7 = [\Delta_{\tilde z} - \Lambda_{0, \tilde z} \Lambda_{\tilde z}, \chi_{\rm in}] w^{(1)} - \left[(1 - \Lambda_{2, \tilde z} \frakf)(\Lambda_{0, \tilde z} + \Lambda_{\tilde z}) \chi_{\rm in} + 2 \nabla \frakf \cdot \nabla_{\tilde z} \chi_{\rm in} \right] \pa_{\tilde \tau} w^{(1)}, 
\eee
and hence
\be 
\begin{split}
  \| g_7 \|_{H^1(\tilde \Gamma_{\tilde \tau})} \lesssim& \| w^{(1)} \|_{H^2(\tilde \Gamma_{\tilde \tau} \cap (B_1 - \Omega_{sol}))} + \|\pa_{\tilde \tau} w^{(1)} \|_{H^1(\tilde \Gamma_{\tilde \tau} \cap (B_1 - \Omega_{sol}))} \lesssim C_3 \nu.
  \end{split}
\ee 

Finally, since $\tilde\PP_{{\rm loc};>L;\pm}((1-\chi_{\rm in}) w^{(1)}) = 0$, we can apply Proposition \ref{prophighfreqest} to \eqref{eqextevoeqw12}. 
Like the Step 3 of proof of Proposition \ref{prophighfreqimprove}, we combine with boundedness of source term \eqref{eqextsourceest}, initial smallness \eqref{eqinitialsmallness}, and the local constant property of $\nu$ \eqref{eqlocalconst3} with $m = 1, m' = 0$ to conclude 
\[ \left\| \left((1-\chi_{\rm in}) w^{(1)}, (\pa_\tau + \Lambda) ((1-\chi_{\rm in}) w^{(1)})\right) \right\|_{(\dot{\tilde H}^2 \times \dot H^1)(\tilde \Gamma_{\tilde \tau})} \lesssim C_3 \nu. \]
This immediately concludes \eqref{eqexteriorimprove1} from 
\be  (\pa_\tau + \Lambda)( (1-\chi_{\rm in}) w^{(1)}) - (1-\chi_{\rm in}) w^{(2)} = -(\Lambda_2 \chi_{\rm in}) w^{(1)} \label{eqcomchi-tauLambda} \ee 
and \eqref{eqFw1nearcone}. 

\mbox{}

\underline{3.  $\dot H^1 \times L^2$ estimate.} We will apply the $\dot H^1 \times L^2$ energy estimate from Lemma \ref{lempureenergygeo}. 

We again begin by controlling the source terms in \eqref{eqextevoeqw12} in the form of \eqref{eqEestSS2}. From the bootstrap assumption \eqref{eqbootassump3} and \eqref{eqbootassump5}, plus the boundedness near lightcone \eqref{eqFw1nearcone}-\eqref{eqFw2nearcone} and Hardy's inequality \eqref{eqnormequivHardy}, we have 
\be \| {\bm D}^{(1)}_{\tau, z} ((1-\chi_{\rm in}) w^{(1)}) \|_{L^2(\Gamma_{\tilde \tau})} + \| \e^{(1)} \|_{L^4(\Gamma_{\tilde \tau})} \lesssim 1 ,\quad \| {\bm D}^{(1)}_{\tau, z} ((1-\chi_{\rm in}) w^{(1)}) \|_{L^4(\Gamma_{\tilde \tau})} \lesssim C_3\nu. 
\ee 
Hence we can estimate the nonliearity in $L^2$ as
\begin{align}
    &\|  (1-\chi_{\rm in}) g_5 {\bm D}^{(1)}_{\tau, z} ((1-\chi_{\rm in}) w^{(1)}) \|_{L^1(\Gamma_{\tilde \tau})} \nonumber \\
    \lesssim &\| {\bm D}^{(1)}_{\tau, z} ((1-\chi_{\rm in}) w^{(1)}) \|_{L^4(\Gamma_{\tilde \tau})} \| \e^{(1)} \|_{L^4(\Gamma_{\tilde \tau})}^2 \left(\| \e^{(1)} \|_{L^4(\Gamma_{\tilde \tau})} + \sum_\pm \left\| \sigma_\pm^{-1} (W_\nu \chi_{\rm out})(z_\pm) \right\|_{L^4(\Gamma_{\tilde \tau} \cap \Omega_{sol}^c)} \right)\nonumber  \\
    \lesssim& C_3 \nu. 
\end{align}
From the $L^2$ bounds in \eqref{eqextsourceest}, we control the other terms by Cauchy-Schwarz inequality 
\begin{align}
    &\| \left((g_1 + g_4)  (1-\chi_{\rm in}) + g_6 + g_7  \right){\bm D}^{(1)}_{\tau, z} ((1-\chi_{\rm in}) w^{(1)}) \|_{L^1(\Gamma_{\tilde \tau})} \nonumber \\
    \lesssim &\| (g_1 + g_4)  (1-\chi_{\rm in}) + g_6 + g_7 \|_{L^2(\Gamma_{\tilde \tau})} \| {\bm D}^{(1)}_{\tau, z} ((1-\chi_{\rm in}) w^{(1)}) \|_{L^2(\Gamma_{\tilde \tau})}  \lesssim C_3 \nu
\end{align}

Finally, we apply Lemma \ref{lempureenergygeo} with $v = (1-\chi_{\rm in}) w^{(1)}$, and integrate \eqref{eqEestSS2} in time with the upper bound of $\nu$ \eqref{eqbootassump1} to see
\begin{align*}
   \left| \calE^{(1)} [(1-\chi_{\rm in}) w^{(1)}\big|_{\Gamma_{\tilde \tau}}] -   \calE^{(1)} [(1-\chi_{\rm in}) w^{(1)}\big|_{\Gamma_{\tilde \tau_0}}] \right| \lesssim \int_{\tilde \tau_0}^{\tilde \tau} C_3  K_0 e^{-\frakp\sqrt{\tilde \tau'}}d\tilde \tau' \lesssim C_3  K_0 \la \frakp \ra^{-2} e^{-\frakp\sqrt{\tilde \tau_0}}\tilde \tau_0^{\frac 12}. 
\end{align*}
From \eqref{eqEestSS1}, plus the commutator computation \eqref{eqcomchi-tauLambda} and bound \eqref{eqFw1nearcone}, we have 
\begin{align*}
 \| (1 - \chi_{\rm in}) \bm w \|_{(\dot H^1 \times L^2)(\tilde \Gamma_{\tilde \tau})}^2 &\lesssim \| {\bm D}^{(1)}_{\tau, z} ((1 - \chi_{\rm in}) w^{(1)}) \|_{L^2(\tilde \Gamma_{\tilde \tau})}^2 + \| (1 - \chi_{\rm in}) w^{(1)} \|_{H^1(\tilde \Gamma_{\tilde \tau})}^2 \\
 &\lesssim \calE^{(1)} [(1-\chi_{\rm in}) w^{(1)}\big|_{\Gamma_{\tilde \tau}}] + C_3^2 K_0^2 \la \frakp \ra^{-2}  e^{-2\frakp\sqrt{\tilde \tau}},
\end{align*}
and the initial energy is bounded by the initial smallness \eqref{eqinitialsmallness} 
\bee \calE^{(1)} [(1-\chi_{\rm in}) w^{(1)}\big|_{\Gamma_{\tilde \tau_0}}] \lesssim  \frac{\nu(\tilde \tau_0)^2}{|\ln \nu_0|^2} \le  K_0^2 e^{-2\frakp\sqrt{\tilde \tau_0}} \tilde \tau_0^{-1}.
\eee
These three estimates with $\tilde \tau_0 \gg 1$ imply \eqref{eqexteriorimprove2}. 
\end{proof}

\section{Proof of the main Theorem: Even bubbles}
\label{sec016}

\begin{proposition}[Bootstrap] \label{prop: bootstrap}
For $l \in (0, 1)$, there exist constants $1 \le C_2 \le C_3 \le C_4$, $K_0 \ge 1$, $\tilde \tau_0^{**} \gg 1$ such that for any 
$\tilde \tau_0 \ge \tilde \tau_0^{**}$ and $\tilde{\bm \eta}_0 \in ((\dot H^2 \cap \dot H^1) \times H^1)(\Gamma_{\tilde \tau_0}) \cap (C^\infty_c(\Gamma_{\tilde \tau_0}))^2$ axis-symmetric w.r.t. $\vec e_1$, even-in-$z_1$, and satisfying
    $$\unu^{-1} \| \tilde{\bm \eta}_0 \|_{\dot H^1 \times L^2(\Gamma_{\tilde \tau})} + \| \tilde{\bm \eta}_0 \|_{\dot H^2 \times \dot H^1(\Gamma_{\tilde \tau})} \le \frac{\unu}{|\ln \unu|}, \quad {\rm where}\quad \unu = \frac{1}{64} e^{-\frakp \sqrt{\tilde \tau_0}},  $$
there exists $\vec \theta^* \in [-1, 1]^4$ 
such that the initial data $\bm v_{\vec \theta^*} \big|_{\Gamma_{\tilde \tau_0}}$ defined in Definition \ref{lem: choice initial data} (2) will generate a unique solution of \eqref{eqNLWSS} $\bm v_{\vec \theta^*} \in C^\infty_c (\cup_{\tilde \tau \in [\tilde \tau_0, \infty) } \Gamma_{\tilde \tau})$, trapped on $[\tilde \tau_0, \infty)$ in the sense of Definition \ref{def: trapped regime}. 
\end{proposition}

\begin{proof}
    We divide the proof into two main steps: in Step 1, we propagate every $\vec \theta$-solution from Lemma \ref{lem: choice initial data} (2) in the bootstrap regime until one of the assumptions on $\dot \nu, a, \dot a, d_{\rm u}$ is violated; then in Step 2, we apply a Brouwer argument to find the $\vec \theta$ leading to a globally trapped solution. 

    \mbox{}

    \underline{\textbf{Step 1.} Propagation of $\vec \theta$ solutions.} 

    \underline{\textit{1.1. Initialization of trapped regime.}} For each $\vec \theta \in [-1, 1]^4$, consider the local solution $\bm v_{\vec \theta}$ generated from Lemma \ref{lem: choice initial data} (2). We will prove in this step that it belongs to the trapped regime Definition \ref{def: trapped regime} on $[\tilde \tau_0, \tilde \tau_1]$ with some $\tilde \tau_1 > \tilde \tau_0$. We will omit the $\vec \theta$ subscript for notational simplicity. 

    For the initial smallness (1), since $|d_{u*}| \le \frac 52 \bar \kappa \frakp^2 \nu(\tilde \tau_0)^2 |\ln \nu(\tilde \tau_0)|^{-1}$ from \eqref{eq: theta initial bound}, the smallness of $\bm w$ \eqref{eqinitialsmallness} and $d_{\rm s}$ \eqref{eqinitialsmallness3} are satisfied in view of \eqref{eqmodsetupestinitial2*}-\eqref{eqmodsetupestinitial3*}. The bound of $\nu$ follows from \eqref{eqmodsetupestinitial} with $\tilde \tau_0 \gg 1$. 

    For the estimate of modulation parameters (2) and stable/unstable functionals (3), the bound of $\nu$ \eqref{eqbootassump1} and $d_{\rm s}$ \eqref{eqbootassump9} is implied from the initial conditions (1) with $K_0 \ge 128$. For $\dot \nu, a, \dot a, d_{\rm u}$, we use the bound of functionals $\bar G, d_{\rm u}, G', \bar G'$ of \eqref{eq: theta initial bound} and their relations to the modulation parameters \eqref{eq:dotnu mod est 1}, \eqref{eq:sharp mod est 3} (and $a = \beta/\nu + \dot a$), \eqref{eq:dot a mod est 1} to see 
    \begin{align}
      &\left|\dot \nu(\tilde \tau_0) + \frac{\frakp^2}{2}\frac{\nu(\tilde \tau_0)}{|\ln \nu(\tilde \tau_0)|} \right| \le\left(\frac{\frakp^2}{8} + O(C_2|\ln \nu(\tilde \tau_0)|^{-1})\right)\frac{\nu(\tilde \tau_0)}{|\ln \nu(\tilde \tau_0)|}, \label{eq:initial unstable mod bound 1} \\
      &|d_{\rm u}(\tilde \tau_0)| \le \frac 52 \bar \kappa \frakp^2\frac{\nu(\tilde \tau_0)^2}{|\ln \nu(\tilde \tau_0)|} \label{eq:initial unstable mod bound 2}\\
      &\left| a(\tilde \tau_0) \right| \le \nu(\tilde \tau_0)^2 \left( |\ln \nu(\tilde \tau_0)|^\frac 32 +  |\ln \nu(\tilde \tau_0)| + O(C_3   |\ln \nu(\tilde \tau_0)|^{-\frac 14}) \right), \label{eq:initial unstable mod bound 3}\\
      &|\dot a(\tilde \tau_0)| \le \nu(\tilde \tau_0)^2 \left( |\ln \nu(\tilde \tau_0)|^\frac 12 + O(C_3 |\ln \nu(\tilde \tau_0)|^{-\frac 14}) \right),\label{eq:initial unstable mod bound 4}
    \end{align}
    which implies \eqref{eqbootassump2}, \eqref{eqbootassump101}, \eqref{eqbootassump102}, \eqref{eqbootassump10} with $\tilde \tau_0 \gg 1$. 

    Lastly, for the bounds of remainder variable (4), we will show they're all implied by the initial bound \eqref{eqinitialsmallness}. Clearly the $\dot H^1\times L^2$ bound \eqref{eqbootassump3} and the $\dot H^2 \times \dot H^1$ exterior bound \eqref{eqbootassump8} hold when $\tilde \tau_0 \gg 1$. For the low-frequency and high-frequency bound \eqref{eqbootassump4}-\eqref{eqbootassump5}, we denote 
    \[ \calE_{\rm global}(\tilde \tau) = \| (\tilde w_{high}, (\pa_\tau + \Lambda) \tilde w_{high}) \|_{(\dot {\tilde \HH}^2 \times \dot H^1)(\Gamma_{\tilde \tau})}^2 + \sum_\pm \| \PP_{\le L;\pm} \bm w_{\pm}\big|_{\tau_\pm = \tilde \tau} \|_{(\HH^2_\nu \times H^1)(B_{10\delta^*})}^2 \]  
    as in \eqref{eq:def calE global 2} for Proposition \ref{pr:order-1-self-similar-times-control} (equivalently \eqref{eq:def calE global 1}). From the upper bound of $\calE_{global}$ \eqref{eqtildeHHnutildeHHnormequiv1}, and the identification of related variables: 
    \begin{align} w_{ext} \big|_{\tilde \tau = \tilde \tau_0} &=  \left(1 - \sum_\pm \chi_{3\delta^*}(z_\pm) \right) w^{(1)} \bigg|_{\tilde \tau = \tilde \tau_0},\label{eqextrelation1}\\
    (\pa_\tau + \Lambda) w_{ext} \big|_{\tilde \tau = \tilde \tau_0}  &= \left[ \left(1 - \sum_\pm \chi_{3\delta^*}(z_\pm) \right) w^{(2)} - \sum_\pm [\Lambda_{z}, \chi_{3\delta^*}(z_\pm)] w^{(1)} \right]\bigg|_{\tilde \tau = \tilde \tau_0}  \label{eqextrelation2}
    \end{align}
    by \eqref{eqdefwextSSprop}-\eqref{eq: def initial tilde whigh}-\eqref{eqdecompw1lowhigh}-\eqref{id:relation-w(2)-w(1)}, and $\bm w_\pm = \MM_\pm \bm w$ \eqref{id:def-vectorial-w+} with $\MM_\pm$ defined as \eqref{eqdefMMpm}, we can obtain 
    \be
     \calE_{global}(\tilde \tau_0) \lesssim  \|\bm w (\tilde \tau_0)\|_{((\dot{\tilde \HH}_\nu^2\cap \dot H^1) \times H^1)(\tilde \Gamma_{\tilde \tau_0})}^2 + \frac{\nu(\tilde \tau_0)^2}{|\ln \nu(\tilde \tau_0)|^2} \le (C_{init}^2 + 1)\frac{\nu(\tilde \tau_0)^2}{|\ln \nu(\tilde \tau_0)|^2}, \label{eq: calE global initial}
    \ee 
    which implies \eqref{eqbootassump4}-\eqref{eqbootassump5} by choosing $C_2, C_3 \gg 1$ large enough. 

    Therefore, we define the exit time from the trapped regime as 
\be \tilde \tau_1(\vec \theta) := \sup \{ \tilde \tau \geq \tilde \tau_0 \mbox{ such that the solution $v_{\vec \theta}$ is trapped on } [\tilde \tau_0,\tilde \tau] \}. 
\ee 
Supposing the solution is trapped on $[\tilde \tau_0, \tilde \tau]$ with all the bounds in Definition \ref{def: trapped regime} (2)-(4) hold strictly at $\tilde \tau$, then we have $ \tilde \tau_1(\vec \theta) > \tilde \tau$. Moreover, the solution can be extended to $\tilde \tau_1^*(\vec \theta)$ if it is finite.
In particular, we know that $\tilde \tau_0 < \tilde \tau_1(\vec \theta) \le \infty$.
Indeed, with the $\tilde \tau_0^* \gg 1$ such that the trapped regime assumptions can imply the smallness conditions in Lemma \ref{lem: mod set up}, applying Lemma \ref{lem: mod set up} with $(\unu, \ua, \ualpha, \ubeta, \bm \eta_0) = (\nu, a, \a, \beta, \bm w)(\tilde \tau)$ implies the existence and uniqueness of solution extended slightly beyond $\tilde \tau$, and the solution is still trapped in the sense of Definition \ref{def: trapped regime} by continuity of solutions and the modulation parameters. Besides, if the interval $[\tilde \tau_0, \tilde \tau_1^*(\vec \theta)]$ is finite, the extension time interval can be chosen uniformly from Lemma \ref{lemLWPNLWSS} and Lemma \ref{lem: mod set up} due to the uniform boundedness of $\bm v_{\vec \theta}$ and $\nu$, which guarantees that the solution can be extended to $\tilde \tau_1^*(\vec \theta)$.

In the following Step 1.2 - Step 1.4, we will prove that all the bounds in Definition \ref{def: trapped regime} (2)-(4) except \eqref{eqbootassump2}, \eqref{eqbootassump101}, \eqref{eqbootassump102}, \eqref{eqbootassump10} for $\dot \nu, a, \dot a, d_{\rm u}$ respectively can be strictly improved on $[\tilde \tau_0, \tilde \tau_1]$, as we choosing $C_2, C_3, C_4, K_0$ properly. In particular, $C_2, C_3$ will be determined in Step 1.3, while $C_4, K_0$ will be determined in Step 1.4. 

\mbox{}

    \underline{\textit{1.2. Control of low-high frequency energy in $O(1)$ self-similar time.}} Suppose $\tilde \tau_1 - \tilde \tau_0 \le 2\tilde \tau^*$ with $\tilde \tau^*$ from \eqref{eq:def tilde tau* Lorentz}. Applying Proposition \ref{pr:order-1-self-similar-times-control} with $\tilde \tau_* := 2\tilde \tau^*$ and using the initial bound \eqref{eq: calE global initial}, we find that 
    \be 
      \calE_{global}(\tilde \tau) \lesssim K(2\tilde \tau^*) \frac{\nu^2}{|\ln \nu|^2}, \quad \forall \tilde \tau \in [\tilde \tau_0, \tilde \tau_1]. 
    \ee 
    Hence we can improve \eqref{eqbootassump4}-\eqref{eqbootassump5} by taking $C_2, C_3 \gg K(2\tilde \tau^*)$. 

    \mbox{}

     \underline{\textit{1.3. Control of low-high frequency energy for longer time.}} Suppose $\tilde \tau_1 - \tilde \tau_0 \ge 2\tilde \tau^*$ with $\tilde \tau^*$ from \eqref{eq:def tilde tau* Lorentz}. As in Step 1.2, Proposition \ref{pr:order-1-self-similar-times-control} yields 
     \be 
      \calE_{global}(\tilde \tau) \lesssim K(\tilde \tau^*) \frac{\nu^2}{|\ln \nu|^2}, \quad \forall \tilde \tau \in [\tilde \tau_0, \tilde \tau_0 + \tilde \tau^*]. \label{eq:calE global middle range 1}
    \ee 

     Now we improve these bounds on $[\tilde \tau_0 + \tilde \tau^*, \tilde \tau_1 - \tilde \tau^*]$. From Remark \eqref{rmk:low-freq-initial-est}, we can initialize $\tbw_{low;+}(\tau_{+,0})$ variable with initial bound \eqref{eqinitialsmallnessonflat} at some $\tau_{+, 0} \in [\tilde \tau_0,  \tilde \tau_0 + \tilde \tau^*]$. From the low-frequency energy estimate Proposition \ref{proplowfreqest} on $[\tilde \tau_{+,0}, \tilde \tau_1 - \tilde \tau^*]$ (plus Hardy's inequality to control $\| \tilde w_{low;+}^{(2)} \|_{L^2(B_{10\delta^*})}$), the matching of $\tbw_{low;+}$ with $\tbw_+$ \eqref{eqmatchhighlowlightcone}, and the difference estimate of $\tbw_+ - \bm w_+$ \eqref{eq: tilde w_+1 est 2}, we have 
     \be 
        \| \PP_{\le L;+} \bm w_+\big|_{\tau_+ = \tilde \tau} \|_{(\dot \HH^2_\nu \times H^1)(B_{10\delta^*})} \lesssim C_2^\frac 78 K(\tilde \tau^*)^\frac 12 \frac{\nu}{|\ln \nu|}, \quad \forall \tilde \tau \in [\tilde \tau_{+,0}, \tilde \tau_1 - \tilde \tau^*]. \label{eq:low middle range} 
     \ee 
     Thereafter, in Lemma \ref{lem: L2 bdry trace} and Proposition \ref{prophighfreqimprove}, we find $C_{low}(\tilde \tau) \lesssim C_2^\frac 78$ for $\tilde \tau \in [\tilde \tau_{+,0}, \tilde \tau_1 - \tilde \tau^*]$. The resulting bounds \eqref{eqbootassump4L2}, \eqref{eqhighfreqbootimprov} and \eqref{eq:low middle range} leads to 
     \be 
     \calE_{global}(\tilde \tau) \lesssim C_2^\frac 74 \frac{\nu^2}{|\ln \nu|^2}, \quad \forall \tilde \tau \in [\tilde \tau_{+, 0}, \tilde \tau_1 - \tilde \tau^*]. \label{eq:calE global middle range 2} 
     \ee 

     Finally, we apply Proposition \ref{pr:order-1-self-similar-times-control} again on $[\tilde \tau_1 - \tilde \tau^*, \tilde \tau_1]$ to find 
     \be 
     \calE_{global}(\tilde \tau) \lesssim C_2^\frac 74 K(\tilde \tau^*) \frac{\nu^2}{|\ln \nu|^2}, \quad \forall \tilde \tau \in [\tilde \tau_1 - \tilde \tau^*, \tilde \tau_1]. \label{eq:calE global middle range 3} 
     \ee 
     Hence we can choose $C_3 = C_2 \gg 1$ to make \eqref{eq:calE global middle range 1}-\eqref{eq:calE global middle range 2}-\eqref{eq:calE global middle range 3} improve the assumptions \eqref{eqbootassump4}-\eqref{eqbootassump5} on $[\tilde \tau_0, \tilde \tau_1]$. 

     \mbox{}

    \underline{\textit{1.4. Improving other stable assumptions.}} For (2)-(3) in Definition \ref{def: trapped regime}, Proposition \ref{propupperlowerboundnu} allows us to improve $\nu$ \eqref{eqbootassump1} by taking $K_0 \gg e^{O(C_2)}$, and \eqref{eqdynestdus1} in Lemma \ref{lemdynstableunstable} improves $d_{\rm s}$. For (4) in Definition \ref{def: trapped regime}, we first notice that by \eqref{eqextrelation1}-\eqref{eqextrelation2} hold on $\tilde \tau \in [\tilde \tau_0, \tilde \tau_1]$ within $\tilde z \in B_1$, so that by \eqref{eqtildeHHnutildeHHnormequiv}, we have
      \[ \| \bm w \|_{(\dot H^1 \times L^2)(\Gamma_{\tilde \tau} \cap B_1)} \lesssim \calE_{global}(\tilde \tau)^\frac 12 + \nu|\ln \nu|^{-1} \lesssim C_2^\frac 78 K(\tilde \tau^*)^\frac 12 \nu |\ln \nu|^{-1}.
    \] 
    Hence
    \eqref{eqbootassump3}, \eqref{eqbootassump8} are improved through this and Proposition \ref{prop:ext energy} 
    with $C_4 \gg C_3$ and $\tilde \tau_0 \gg 1$. 

    \mbox{}

    \underline{\textbf{Step 2.} Selection of global solution by Brouwer argument.} 

    \underline{\textit{2.1. Exit time for functional bounds.}} We renormalize the functionals $(\bar G, d_{\rm u}, G', \bar G')$ as (where $\nu = \nu(\tilde \tau)$)
    \be 
      \vec X(\tilde \tau) := \begin{pmatrix}
          \frac{8}{\frakp^2} \left( \frac{|\ln \nu|}{\nu} \bar G(\tilde \tau) + \frac{\frakp^2}{2} \right), \frac{2|\ln \nu|}{5\bar \kappa \frakp^2 \nu^2}d_{\rm u}(\tilde \tau), \frac{G'(\tilde \tau)}{\| \pa_1 W \|_{L^2}^2 \nu^3 |\ln \nu|^\frac 32}, \frac{\bar G'(\tilde \tau)}{\nu^2 |\ln \nu|^\frac 12}
      \end{pmatrix}.
    \ee 
    In particular, $X(\tilde \tau_0; \vec \theta) = \vec \theta$. For each solution $\bm v_{\vec \theta}$, we define another exit time for $\vec X$ exiting the box $[-1, 1]^4$: 
    \be
    \tilde \tau_2(\vec \theta) := \sup \{ \tilde \tau \ge \tilde \tau_0: X(\tilde \tau'; \vec \theta) \in [-1, 1]^4 \,\,\forall \tilde \tau' \in [\tilde \tau_0, \tilde \tau)\}.
    \ee 
    
    We claim that 
    \be \tilde \tau_2 (\vec \theta) \le \tilde \tau_1(\vec \theta) \label{eq:tilde tau 2 ge 1}  \ee
    namely the solution $\bm v_{\vec \theta}$ is also trapped in $[\tilde \tau_0, \tilde \tau_2)$. In fact, similarly to Step 1.1, using \eqref{eq:dotnu mod est 1}, \eqref{eq:sharp mod est 3}, and \eqref{eq:dot a mod est 1}, the modulation parameters $\dot \nu, d_{\rm u}, a, \dot a$ satisfy the same bound \eqref{eq:initial unstable mod bound 4} at $\tilde \tau$ when $X(\tilde \tau; \vec \theta) \in [-1, 1]^4$. 
    
    \mbox{}

    \underline{\textit{2.2. Outgoing property of $\vec X$ and Brouwer argument.}} We will show that there exists $\vec \theta^*$ such that $\tilde \tau_2(\vec \theta^*) = \infty$. This implies $\tilde \tau_1(\vec \theta^*) = \infty$ by \eqref{eq:tilde tau 2 ge 1} and hence conclude the proof. 

    Suppose $\tilde \tau_2(\vec \theta) < \infty$ for all $\vec \theta \in [-1, 1]^4$, we define the map 
    $$\mathfrak{B}: \vec \theta \mapsto \vec X(\tilde \tau_2(\vec \theta), \vec \theta),\quad  [-1, 1]^4 \to [-1, 1]^4. $$
    We will prove the outgoing property 
    \be 
      \pa_{\tilde \tau}|X_j(\tilde \tau)|^2 > 0,\quad {\rm if}\,\,|X_j(\tilde \tau)| = 1,\quad {\rm for}\,\,j = 1, 2, 3, 4. \label{eq:Xj outgoing}
    \ee 
    This implies that $\mathfrak{B}$ is continuous and that $\mathfrak{B}\big|_{\pa[-1, 1]^4} = {\rm Id}\big|_{\pa[-1, 1]^4}$, leading to the contradiction with Brouwer's fixed point theorem and concluding the proof.

    Now we verify \eqref{eq:Xj outgoing} by computation. 
    Using \eqref{eq:dotnu mod est 2} for $\bar G$, \eqref{eq:sharp mod est 4} for $G'$, \eqref{eq:dot a mod est 2} for $\bar G'$ and \eqref{eqdynestdus2} for $d_{\rm u}$, and the smallness when $\pa_{\tilde \tau}$ hitting on $\nu$
    \[ \frac{\dot \nu}{\nu} = O(|\ln \nu|^{-1}),\quad \frac{\pa_{\tilde \tau}(|\ln \nu|)}{|\ln \nu|} = O(|\ln \nu|^{-2}), \]
    we can compute that
    \begin{align}
      |\dot X_1 - X_1| &\lesssim C_2 |\ln \nu|^{-1} \\
      |\dot X_2 - \l_H \nu^{-1} X_2| &\le \frac 45 \l_H \nu^{-1} + O(\nu^{-1} |\ln \nu|^{-1}) \\
      |\dot X_3 + 2 \frac{\dot \nu}{\nu} X_3| &\lesssim |\ln \nu|^{-\frac 32} \\
      |\dot X_4 - X_4| &\lesssim |\ln \nu|^{-\frac 12}.
    \end{align}
    With $\dot \nu / \nu \sim -|\ln \nu|^{-1} < 0$ from \eqref{eqbootassump2}, these differential inequalities leads to the outgoing property \eqref{eq:Xj outgoing} and end the proof. 
\end{proof}

\begin{proof}[Proof of Theorem \ref{th:main} for $\iota = 1$] We will show that the solution given by Proposition \ref{prop: bootstrap} (in particular, trapped in Definition \ref{def: trapped regime} on $[\tilde \tau_0,\infty)$) satisfies Theorem \ref{th:main}.

To shorten notation, we shall write $B$ for $B(0,1)$ (without specifying the variable $z$, $z_\pm$ or $\tilde z$ as these sets are all equal) and $W_l(x)$ for $W(x_1/\sqrt{1-l^2},x')$. All the analysis below will be made for $\tilde \tau$ and $\tau$ large without mentioning it explicitly anymore. We introduce $\nu_\flat (\tau,z)=\nu_\flat (\tau)$
defined as
\begin{equation} \label{id:proof-main-def-nuflat}
\begin{split}
\nu_\flat (\tau):= & \sqrt{1-l^2}\nu(\tilde \tau(\tau,l\vec e_1))=\sigma_\pm(\pm l\vec e_1) \nu(\tilde \tau(\tau,\pm l\vec e_1)),
\end{split} 
\end{equation}
Thanks to the local constant property of $\nu$ Lemma \ref{lem:local const prop nu+}, we will simply write $\nu$ in the upper bound for $\nu_\flat$ 
below to ease notation.

\medskip

\noindent \textbf{Step 1.} \emph{Proof of the formula \eqref{mainth:scale} for the scale}. Recalling the self-similar change of variables \eqref{id:SS}, we define $\lambda(t)=(T-t)\nu_\flat (\tau)$. Then the desired identity \eqref{mainth:scale} is a direct consequence of estimate of modulation parameter \eqref{eqbootassump1} in the trapped regime.

\medskip

\noindent \textbf{Step 2.} \emph{Proof of the convergence inside the light cone \eqref{mainth:vanishing-light-cone}}. Starting from the decomposition \eqref{id:vecansatz1}, within $\{ |z_\pm| \le 1\} = \{ |z| \le 1\}$, it writes as 
\begin{equation} \label{id:proof-main-vecansatz1}
\begin{pmatrix} v^{(1)} \\ v^{(2)} \end{pmatrix} = \sum_{\pm}  \begin{pmatrix} \sigma_\pm^{-1} W_{\nu(\tilde \tau), \pm a(\tilde \tau)}  (z_\pm) \\  \pm \frac{\sigma_\pm^{-2}}{\sqrt{1-l^2}}l\partial_{z^1_{\pm}} (W_{\nu(\tilde \tau), \pm a(\tilde \tau)} (z_\pm)) \end{pmatrix}+\begin{pmatrix} \varepsilon^{(1)}\\ \varepsilon^{(2)}\end{pmatrix},
\end{equation}

We claim that within $B$, 
\begin{align}
& \nonumber   \begin{pmatrix}  \sigma_\pm^{-1} W_{\nu, \pm a} (z_\pm) \\  \pm \frac{\sigma_\pm^{-2}}{\sqrt{1-l^2}}l\partial_{z^1_\pm}(W_{\nu, \pm a} (z_\pm)) \end{pmatrix}=  \begin{pmatrix}  (W_l)_{\nu_\flat } (z\mp l\bold e_1) \\  \pm \nu_\flat^{-1} (l\partial_1 W_l)_{\nu_\flat} (z\mp l\bold e_1) \end{pmatrix}+\begin{pmatrix}r^{(1)} \\ r^{(2)}\end{pmatrix},\\
& \label{id:proof-main-th-claim} \| ( r^{(1)},\nabla_z r^{(1)}, r^{(2)})\|_{ L^2_{\tilde z}\times L^2_{\tilde z}\times L^2_{\tilde z}(\Gamma_{\tilde \tau}\cap B)}+\| \boldsymbol \varepsilon \|_{H^1_{\tilde z}\times L^2_{\tilde z}(\Gamma_{\tilde \tau}\cap B)}\lesssim \nu |\ln \nu|^2.
\end{align}
Postponing the proof of these claims, we pursue the analysis. Since $v^{(2)}=(\partial_\tau+\Lambda_z)v^{(1)}$, the identities \eqref{id:proof-main-vecansatz1} and \eqref{eqderivformula31} imply that
\begin{align}
\nonumber (\partial_\tau +\Lambda_z )\varepsilon^{(1)}& = \e^{(2)} - \sum_\pm \frac{\sigma_\pm^{-2}}{\sqrt{1-l^2}} (\partial_{\tau_{\pm}}+\Lambda_{z_\pm}) (W_{\nu, \pm a}(z_\pm)) \\
\nonumber &=\varepsilon^{(2)}-\sum_{\pm} \left[O(\frac{\nu + |\dot \nu|}{\nu}) (\Lambda W)_{\nu, \pm a}(z_\pm) + O(\frac{|a| + |\dot a|}{\nu})  (\pa_1 W)_{\nu, \pm a}(z_\pm)\right]
 \\
\label{id:proof-main-th-bd-tech1} &
=\varepsilon^{(2)}+O_{L^2_{\tilde z}(\Gamma_{\tilde \tau}\cap B)}(\nu \sqrt{\ln \nu}).
\end{align}
As $|\partial_{\tilde \tau}\varepsilon|\lesssim |(\partial_\tau+\Lambda)\varepsilon^{(1)}|+|\nabla_{\tilde z}\varepsilon^{(1)}|$ by \eqref{eqderivformula7}, the bounds \eqref{id:proof-main-th-claim}-\eqref{id:proof-main-th-bd-tech1} imply
\begin{equation} \label{id:proof-main-th-bd-tech2}
\| ( \varepsilon^{(1)}, \nabla_z \varepsilon^{(1)},  \varepsilon^{(2)})\|_{L^2_{\tilde z}\times L^2_{\tilde z}\times L^2_{\tilde z}(\Gamma_{\tilde \tau}\cap B)}\lesssim \nu |\ln \nu|^2.
\end{equation}
Injecting \eqref{id:proof-main-th-claim} and \eqref{id:proof-main-th-bd-tech2} in \eqref{id:proof-main-vecansatz1} we can decompose $\boldsymbol v$ as
\begin{equation} \label{id:proof-main-vecansatz2}
\begin{pmatrix} v^{(1)} \\ v^{(2)} \end{pmatrix} = \sum_\pm \begin{pmatrix}  (W_l)_{\nu_\flat(\tau)} (z\mp l\vec e_1) \\  \pm \nu_\flat^{-1} (\tau)(l\partial_1 W_l)_{\nu_\flat( \tau)} (z\mp l\vec e_1) \end{pmatrix} +\begin{pmatrix}\varepsilon_\flat^{(1)} \\ \varepsilon_\flat^{(2)} \end{pmatrix} , 
\end{equation}
where above $\| (\varepsilon_\flat^{(1)},\nabla_z\varepsilon_\flat^{(1)},\varepsilon_\flat^{(2)} ) \|_{ L^2_{\tilde z}\times L^2_{\tilde z}\times L^2_{\tilde z}(\Gamma_{\tilde \tau}\cap B)}\lesssim \nu|\ln \nu|^2$. For any $\tau $ large, this implies the averaged bound $(3\nu_\flat(\tau))^{-1}\int_{\tau}^{\tau+3 \nu_\flat(\tau)}\int_{B} (|\varepsilon_\flat^{(1)}|^2+|\nabla_z \varepsilon_\flat^{(1)}|^2+|\varepsilon_\flat^{(2)}|^2)d\tau dz \lesssim \nu |\ln \nu|^4$. By the mean value Theorem, there exist $\tau_n\to \infty$ with $\tau_{n+1}\in [\tau_n+\nu_\flat(\tau_n),\tau_n+2\nu_\flat(\tau_n)]$ such that
\begin{equation}\label{id:proof-main-cv1}
\| \boldsymbol \varepsilon_\flat (\tau_n)\|_{H^1_z\times L^2_z(B)}\to 0 \qquad \mbox{as }n\to \infty.
\end{equation}
We will now prove that
\begin{equation}\label{id:proof-main-cv2}
\sup_{\tau_n\leq \tau\leq \tau_{n+1}}\| \boldsymbol \varepsilon_\flat (\tau)\|_{H^1_z\times L^2_z(B)}\to 0 \qquad \mbox{as }n\to \infty,
\end{equation}
The desired convergence \eqref{mainth:vanishing-light-cone} we had to prove in Step 2 will then follow from \eqref{id:proof-main-vecansatz2} and \eqref{id:proof-main-cv2}. To show \eqref{id:proof-main-cv2}, we write $\nu_{\flat,n}=\nu_\flat(\tau_n)$ for short and let $\bchi_{in,\pm}(z)=\chi_{\delta^*}(z\mp l\bold e_1)$ and $\bchi_{out}=1-\bchi_{in,+}-\bchi_{in,-}$. We decompose for $\tau\in [\tau_n,\tau_{n+1}]$ and $z\in B$,
\begin{equation}\label{id:proof-main-decomposition-boldv}
\boldsymbol v= \boldsymbol v_{in,+}\bchi_{in,+}+ \boldsymbol v_{in,-}\bchi_{in,-}+\boldsymbol v_{out,-}\bchi_{out}
\end{equation}
where above $\boldsymbol v_{in,\pm}$ solves the nonlinear wave equation in self-similar variables \eqref{eqNLWSS} with data $\boldsymbol v_{in,\pm}(\tau_n)= \boldsymbol v(\tau_n)\chi_{3\delta^*}(z\mp l\bold e_1)$ at time $\tau_n$ and $\bm v_{out,-}$ solves \eqref{eqNLWSS} with data that equals $\boldsymbol v(\tau_n)(1-\chi_{\delta^*/3}(\cdot-l\bold e_1)-\chi_{\delta^*/3}(\cdot+l\bold e_1))$ inside $B$ and which is smoothly extended to $H^1\times L^2(\mathbb R^4)$ by a standard linear extension operator. 
The above decomposition \eqref{id:proof-main-decomposition-boldv} then holds true as a consequence of finite speed of propagation for $\tau \in [\tau_n,\tau_{n+1}]$ and $z\in B$ since $|\tau_{n+1}-\tau_n|\leq 2 \nu_{\flat,n} \ll 1$. We have
$$
\boldsymbol v_{in,\pm}(\tau_n+\tau)=(e^{-\tau}u^{(1)}_{in,\pm}(1-e^{-\tau},e^{-\tau}z),e^{-2\tau}u^{(2)}_{in,\pm}(1-e^{-\tau},e^{-\tau}z))
$$
where $\boldsymbol u_{in,\pm}=(u_{in,\pm},\partial_t u_{in,\pm})$ with $u_{in,\pm}(t,x)$ that solves the nonlinear wave equation in original coordinates \eqref{NLW} with data $\boldsymbol u_{in,+}(0,x)=\boldsymbol v_{in,\pm}(\tau_n,z)$ at time $t=0$. Also, from \eqref{id:proof-main-cv1}
$$
\boldsymbol u_{in,\pm}(0,x)= ( (W_l)_{\nu_{\flat,n}}(x\mp l\bold e_1)),\pm \nu_{\flat,n}^{-1}(l\partial_{x_1} W_l)_{\nu_{\flat,n}}(x\mp l\bold e_1))^\top +o_{\dot H^1_x\times L^2_x(\mathbb R^4)}(1).
$$
Since the function $(W_l (x\pm tl\bold e_1),\pm l\partial_{x_1} W_l (x+tl\bold e_1))$ is an exact solution to \eqref{NLW}, we have from the local well-posedness in $\dot H^1\times L^2(\mathbb R^4)$ and a rescaling argument that $u_{in,\pm}$ exists at least on $[0,3\nu_{\flat,n}]$ and satisfies
$$
\boldsymbol u_{in,\pm}(t)=( (W_l)_{\nu_{\flat,n}}(\cdot \pm l(1-t)\bold e_1)),\pm \nu_{\flat,n}^{-1}(W_l)_{\nu_{\flat,n}}(\cdot \pm l(1-t)\bold e_1))^\top +o_{\dot H^1_x\times L^2_x(\mathbb R^4)}(1)
$$
for all $t\in [0,3\nu_{\flat,n}]$. This implies that for all $0<\tau \leq 2\nu_{\flat,n}\leq -\ln(1-3 \nu_{\flat,n}) $,
\begin{align*}
v_{in,\pm}^{(1)}(\tau_n+\tau)= (W_l)_{e^{\tau}\nu_{\flat,n}}(\cdot \mp l\bold e_1)+o_{\dot H^1_z(\mathbb R^4)}(1)=(W_l)_{\nu_\flat(\tau_n+\tau)}(\cdot \mp l\bold e_1)+o_{\dot H^1_z(\mathbb R^4)}(1)
\end{align*}
and similarly $v_{in,+}^{(2)}(\tau_n+\tau)=\pm \nu_\flat^{-1}(\tau_n+\tau)(l\partial_{x_1}W_l)_{\nu_\flat(\tau_n+\tau)}(\cdot \mp l\bold e_1)+o_{L^2_z(\mathbb R^4)}(1)$. Hence
\begin{equation}\label{id:proof-main-decomposition-boldv-bd1}
\boldsymbol v_{in,\pm}(\tau) \chi_{in,\pm}= \begin{pmatrix} (W_l)_{\nu_\flat(\tau)}(z\mp l\bold e_1) \\ \pm \nu_\flat^{-1}(\tau)(l\partial_{y_1}W_l)_{\nu_\flat(\tau)}(z\mp l\bold e_1) \end{pmatrix} +o_{\dot H^1_z\times L^2_z(\mathbb R^4)}(1)
\end{equation}
for all $\tau \in [\tau_n,\tau_{n+1}]$. As $\| \boldsymbol v_{out}(\tau_n)\|_{\dot H^1\times L^2(\mathbb R^4)}\to 0$ as $n\to \infty$, the global in time stability of the zero solution to \eqref{NLW} in $\dot H^1\times L^2$ implies 
\begin{equation}\label{id:proof-main-decomposition-boldv-bd2}
\boldsymbol v_{out,-}(\tau)\chi_{out}=o_{\dot H^1_z\times L^2_z(\mathbb R^4)}(1)
\end{equation}
for all $\tau \in [\tau_n,\tau_{n+1}]$. Injecting \eqref{id:proof-main-decomposition-boldv-bd1} and \eqref{id:proof-main-decomposition-boldv-bd2} in \eqref{id:proof-main-decomposition-boldv} shows the desired identity \eqref{id:proof-main-cv2} and concludes the proof of \eqref{mainth:vanishing-light-cone}.

\smallskip

There only remains to prove the two inequality in Claim \eqref{id:proof-main-th-claim}. 

\smallskip

\noindent \underline{Proof of the first inequality in \eqref{id:proof-main-th-claim}.} We first bound the effect of $a$ by noticing that with $|a| \le \nu^2 |\ln \nu|^2, |\dot a| \le \nu^2 |\ln \nu|$, 
\[ \| \sigma_\pm^{-1} (W_{\nu, \pm a} - W_{\nu}) (z_\pm) \|_{H^1(\Gamma_{\tilde \tau} \cap B)} 
\lesssim \nu|\ln \nu|^2. \]
Then since $\sigma_{\pm}^{-1} W_{\nu}(z_\pm)=(W_l)_{\sigma_\pm \nu}(z\mp l\bold e_1)$ by \eqref{eqLorentz}, we compute
\begin{align*}
\nabla_z \left(\sigma_{\pm}^{-1} W_{\nu}(z_\pm)-(W_l)_{\nu_\flat}(z\mp l\bold e_1) \right) & = \left( \frac{1}{\sigma_\pm \nu}(\nabla W_l)_{\sigma_+\nu}-\frac{1}{\nu_\flat}(\nabla W_l)_{\nu_\flat}\right)(z\mp l\bold e_1) \\
& -\frac{\nabla_z (\sigma_\pm \nu)}{\sigma_\pm \nu}(\Lambda W_l)_{\sigma_\pm \nu}(z\mp l\bold e_1).
\end{align*}
We notice that for any $0<\mu\approx 1 $ and all $\lambda>0$ there holds $|\nabla^k(W_{\lambda \mu}(y)-W_\lambda (y))|\lesssim |\mu-1|\lambda^{-k-1}\langle y/\lambda \rangle^{-2-k}$ uniformly for $y\in \mathbb R^4$. Hence the first term above is pointwise bounded by $|\frac{\sigma_+\nu}{\nu_\flat}-1|\nu_{\flat}^{-2}\langle z_\pm /\nu_{\flat}\rangle^{-3}\lesssim \nu_\flat^{-1}\langle z_\pm /\nu_{\flat}\rangle^{-2}$ using \eqref{id:proof-main-def-nuflat} and \eqref{eqbootassump2}. The second term is pointwise bounded by $\nu_\flat^{-1}\langle z_\pm /\nu_{\flat}\rangle^{-2}$ using \eqref{eqbootassump2}. This implies
$$
\| \nabla_z r^{(1)}\|_{L^2_{\tilde z}(\Gamma_{\tilde \tau}\cap B)} \leq \sum_\pm \left\| \nu_\flat^{-1}\langle z_\pm /\nu_{\flat}\rangle^{-2} \right\|_{L^2_{\tilde z}(\Gamma_{\tilde \tau}\cap B)} + \nu  |\ln \nu|^2 \lesssim  \nu  |\ln \nu|^2. 
$$
The inequality $\| r^{(1)}\| _{L^2_{\tilde z}(\Gamma_{\tilde \tau}\cap B)} + \|  r^{(2)}\| _{L^2_{\tilde z}(\Gamma_{\tilde \tau}\cap B)}\lesssim  \nu |\ln \nu|^2 $ can be proved by very similar computations. Combining, we obtain the first inequality in \eqref{id:proof-main-th-claim}.

\smallskip

\noindent \underline{Proof of the second inequality in \eqref{id:proof-main-th-claim}.} 
The boundedness of $\e^{(1)}$ follows from \eqref{eqbootboundfore11}, in particular from the definition that $\| \e^{(1)} \|_{H^1(\Gamma_{\tilde \tau} \cap B)} \lesssim |\ln \nu|\| \e^{(1)} \|_{\dot{\tilde \HH}^2_\nu (\Gamma_{\tilde \tau})} \lesssim C_4 \nu|\ln \nu|$. We will now focus on the estimate of $\e^{(2)}$.

First, in the zone $\cap_{\pm} \{|z_\pm|>10\delta^*\}$, we have $(\partial_\tau+\Lambda)\varepsilon^{(1)}=(\partial_\tau+\Lambda)w_{high}$. Moreover, we recall $\varepsilon^{(2)}= (\partial_\tau +\Lambda )\varepsilon^{(1)}+O_{L^2_{\tilde z}(\Gamma_{\tilde \tau}\cap B)}(\nu \sqrt{|\ln \nu|})$ by \eqref{id:proof-main-th-bd-tech1}. Using the bound \eqref{eqbootassump5}, this implies
\begin{equation}\label{id:proof-main-decomposition-bd-tech-1002}
\|  \varepsilon^{(2)} \|_{L^2(\Gamma_{\tilde \tau} \cap B \cap ( \cap_{\pm} \{|z_\pm|>10\delta^*\}))} \lesssim \nu \sqrt{|\ln \nu|}.
\end{equation}

Next, in the zone $\cup_{\pm} \{|z_\pm|\le 10\delta^*\}$, we consider $\{|z_+| \le 10\delta^*\}$ without loss of generality. In view of \eqref{eq:ep+ relates to ep} and the flatness of adapted hypersurface \eqref{eqtiltedtimeLorentzzone} in this region, it is sufficient for us to prove
\begin{equation}\label{id:proof-main-decomposition-bd-tech-1003}
\| \bm \e_+ \|_{(H^1_{z_+}\times L^2_{z_+})(B_{10\delta^*})} \lesssim \nu |\ln \nu|^2.
\end{equation}
Noticing the decomposition within $\{|z_+| \le 10\delta^*\}$ 
\be 
\bm \e_+ = \a \bm \phi_{\nu, a} + \beta \psi_{\nu, a} + \nu \tbphi_{+;\nu, a} + \bm w_+,
\ee 
by \eqref{eqrelationv+e+w+2} and modulation equations \eqref{id:def-nu}, we can estimate $\bm w_+$ by \eqref{eq: bootstrap bound w+}, and the projected eigenfunctions as
\[
 \|\bm \phi_{\nu, a} \|_{(H^1 \times L^2)(B_{10\delta^*})} \lesssim \sqrt{|\ln \nu|}, \quad \|\bm \psi_{\nu, a} \|_{(H^1 \times L^2)(B_{10\delta^*})} \lesssim \nu^{-1}, \quad \|\tbphi_{+;\nu, a} \|_{(H^1 \times L^2)(B_{10\delta^*})}\lesssim 1.
\]
by Lemma \ref{lem: a shift high freq} and the decomposition of $\phi^{(2)}_{\nu, a}, \psi^{(2)}_{\nu, a}, \tilde \phi^{(2)}_{+;\nu, a}$. These bounds conclude \eqref{id:proof-main-decomposition-bd-tech-1003}, and hence the proof of \eqref{id:proof-main-th-claim}.

\medskip

\noindent \textbf{Step 3}. \emph{Proof of the soliton resolution \eqref{mainth:soliton-resolution}}. We first define $\tilde{\boldsymbol u}_*$ as the trace of $\boldsymbol u$ at the blow-up time. To do so, pick a sequence $t_n\to T$ and let $\boldsymbol u_{n,0}(x)=(1-\chi_{T-t_n}(x))\boldsymbol u(t_n,x)$. We claim that by picking $T-t_1 \ll 1$, we have $\sup_{n} \| \boldsymbol u_{n,0}\|_{\dot H^1\times L^2(\mathbb R^4)}:= \epsilon \le \epsilon_*/2$ with $\ep_*$ be the threshold for global well-posedness of \eqref{NLW} as introduced in \eqref{eqbootassump3}. Indeed, we recall \eqref{id:vecansatz1}-\eqref{eqdefbmw} and \eqref{eqderivformula31} to find 
\be 
  \bm v = \sum_\pm \begin{pmatrix}
      \sigma_\pm^{-1}(W_{\nu, \pm a} \chi_{\rm out} )(z_\pm)  \\ 
      (\pa_\tau + \Lambda_z) \left( \sigma_\pm^{-1}(W_{\nu, \pm a} \chi_{\rm out} )(z_\pm) \right)
  \end{pmatrix} + \bm w.
\ee 
We can bound $\bm w$ by $\|  \| (1 - \chi_1)\bm w(\tau)\|_{(\dot H^1 \times L^2)(\RR^4)} \le 2C_\chi \|\bm w \|_{(\dot H^1 \times L^2)(\Gamma_{\tau - \ln F_{\delta^*}(1)})} \le \epsilon_*/4$ from \eqref{eqbootassump3}, Lemma \ref{lemspacelikeSigmas} (1)-(2). Combining with
\[
\left\| \left( 
      \sigma_\pm^{-1}(W_{\nu, \pm a} \chi_{\rm out} )(z_\pm(z)), 
      (\pa_\tau + \Lambda_z) \left( \sigma_\pm^{-1}(W_{\nu, \pm a} \chi_{\rm out} )(z_\pm(z)) \right) \right) \right\|_{(\dot H^1_z \times L^2_z)(\RR^4 - B)} \lesssim\nu,
\]
and that the self-similar rescaling \eqref{id:SS} preserves $\dot H^1 \times L^2$, 
we have $\| \boldsymbol u_{n,0}\|_{\dot H^1\times L^2(\mathbb R^4)} = \| (1 - \chi_1)\bm v(-\log (T - t_n)) \|_{\dot H^1\times L^2(\mathbb R^4)} := \epsilon \le \epsilon_* / 2$.

Let $u_n$ be the solution of \eqref{NLW} with data $\boldsymbol u_n(t_n)= \boldsymbol u_{n,0}$ at time $t_n$. Then the small data global well-posedness of \eqref{NLW} in $\dot H^1\times L^2(\mathbb R^4)$ ensures that $u_n$ is globally defined and satisfies
\begin{equation}\label{id:proof-main-bd-def-trace}
\sup_{t\in \mathbb R} \| \boldsymbol u_n(t)\|_{\dot H^1\times L^2(\mathbb R^4)}\lesssim \epsilon.
\end{equation}
As $\boldsymbol u_{n,0}(x)=\boldsymbol u(t_n,x)$ for $|x|\geq 2(T-t_n)$, we have $\boldsymbol u_n(t,x)=\boldsymbol u(t,x)$ for all $t\in [0,T)$ and $|x|>2(T-t_n)+|t-t_n|$ by finite speed of propagation. For any $0<R<T$, for all $|x|>R$ and $t\in [T-R/2,T)$ there holds $|x|-2(T-t_n)-|t-t_n|>0$ for all large enough $n$, so that $\boldsymbol u_n(t,x)=\boldsymbol u_m(t,x)$ for $m\geq n$. Hence for any $x\neq 0$, $u_n(T,x)=\lim_{t\uparrow T}u_n(t,x)$ is independent of $n$ for $n$ large and we set $\tilde{\boldsymbol{u}}_*(x)=\lim_{n\to \infty}\boldsymbol u_n(T,x)$. For any $R>0$ using that $\tilde{\boldsymbol{u}}_*(x)=\boldsymbol{u}_{n_0}(T,x)$ for all $|x|>R$ for some $n_0$, we deduce from  \eqref{id:proof-main-bd-def-trace} that $\| (\nabla \tilde u^{(1)}_*(x),\tilde u^{(2)}_*)\|_{L^2\times L^2(|x|>R)}\lesssim \epsilon$. This implies $\tilde{\boldsymbol u}_*\in \dot H^1\times L^2$ with $\|\tilde{\boldsymbol u}_*\|_{ \dot H^1\times L^2}\lesssim \epsilon$. Let now $u_*$ denote the solution of \eqref{NLW} with data $\boldsymbol{u}_*(T)=\tilde{\boldsymbol u}_*$ at time $T$. Then, by the aforementioned finite speed of propagation, there holds 
\begin{equation}\label{id:proof-main-id-equality-outside-cone}
\boldsymbol u_*(t,x)=\boldsymbol u(t,x) \qquad \mbox{for all } t\in [0,T) \mbox{ and } |x|>T-t.
\end{equation}
By using successively the vanishing \eqref{mainth:vanishing-light-cone} of $\tilde{\boldsymbol u}$ in the light cone, then \eqref{id:proof-main-id-equality-outside-cone}, and finally $\boldsymbol u_*\in C(\mathbb R,\dot H^1\times L^2(\mathbb R^4))$ and $\lambda/(T-t)\to 0$, we find
\begin{align*}
& \nabla \tilde u^{(1)}(t)-\nabla \tilde u^{(1)}_* = (\nabla \tilde u^{(1)}(t)-\nabla \tilde u^{(1)}_*)\mathbbm 1(|x|>T-t)+o_{L^2}(1) \\
& = \Big(\nabla u_*^{(1)}(t)-\nabla \tilde u^{(1)}_*-\sum_\pm \nabla (W_l)_{\lambda}(x\pm l (T-t)\bold e_1)\Big)\mathbbm 1(|x|>T-t)+o_{L^2}(1) \to 0
\end{align*}
in $L^2$ as $t\uparrow T$. One can show similarly that $ \tilde u^{(2)}(t)- \tilde u^{(2)}_* \to 0$ in $L^2$ as $t\uparrow T$. This implies the desired convergence \eqref{mainth:soliton-resolution}.

\medskip

\noindent \textbf{Step 4}. \emph{Proof of the type II blow-up \eqref{mainth:typeII}}. By energy-criticality of the scaling invariance, $\| ((W_l)_{\lambda} (\frac{\cdot-y}{\lambda}), \lambda^{-1}(l\partial^1 W_l)_{\lambda} (\frac{\cdot-y}{\lambda}))\|_{\dot H^1\times L^2(\mathbb R^4))}=\| (W_l ,  l\partial^1 W_l)\|_{\dot H^1\times L^2(\mathbb R^4))}$. The property \eqref{mainth:typeII} that the blow-up is type II is then a direct consequence of the decomposition \eqref{mainth:decomposition-1}-\eqref{mainth:decomposition-2} and the convergence \eqref{mainth:soliton-resolution}.

\end{proof}

\section{Proof of main Theorem: Odd bubbles} \label{sec:opposite-signs}

Recall that in Section \ref{sec016}, we have concluded the proof of Theorem \ref{th:main} for $\iota = 1$, based on the linear theory in Part 1 (Section \ref{sec:PSP}-Section \ref{sec:low energy linear}), the set up of variables, evolutionary equations, and bootstrap regime in Part 2(Section \ref{sec7}-Section \ref{sec:bootstrap}), and the nonlinear estimates in Part 3 (Section \ref{secSSprop}-Section \ref{sec high nonlinear}). 

In this section, we sketch the proof of Theorem \ref{th:main} for $\iota = -1$, which uses exactly the same statements from Part 1, and modified Part 2 and Part 3. We stress that the adjustment is mainly for some terms with different signs and the different law of modulation equation for $\nu$, while the estimates and cancellation structures persist.

Throughout this section, we fix 
\be
 l \in \left( \sqrt{\frac{\sqrt 5 - 1}{2}}, 1 \right), \qquad \frakp^{o} = \sqrt{1 - \frac{1-l^4}{l^2}} > 0.
\ee 
Here the superscript $o$ indicates odd. 
We will work with solution that is axis-symmetric w.r.t. $\vec e_1$ and odd in $x_1$: $u(t, x_1, x') = -u(t, -x_1, x')$.

\mbox{}

\textbf{1. Ansatz and evolutionary equations for odd bubbles} (modification for Section \ref{sec7}-\ref{sec8}).

\underline{1.1. $\e^{(1)}$, $\bm \e$, $\bm w$ variables}

As a counterpart to \eqref{eqansatzscalar1}, we introduce $\e^{(1)}$ as the residual for opposite-sign two-bubble ansatz 
\be
  v^{(1)}(\tau, z)= \sum_\pm \pm \sigma_\pm^{-1} (W_{\nu(\tilde \tau), \pm a(\tilde \tau)} \chi_{\rm out} )(z_\pm)  + \e^{(1)}(\tau, z). \label{eqansatzscalar1oppo}
\ee
The evolutionary equation then becomes 
\be
\begin{split}
  \left[ ( \pa_\tau + \Lambda_0) (\pa_\tau + \Lambda) - (\Delta + V^o) \right] \e^{(1)} =E_{scalar}^o + E_{bdry}^o + I^o + N^o(\e^{(1)}),
  \end{split} \label{eqevoeextoppo}
\ee
where 
\begin{align}
V^o=& 3 \left( \sum_\pm \pm \sigma_\pm^{-1}  (W_{\nu, \pm a} \chi_{\rm out} )(z_\pm)\right)^2 \label{eqdefVnuoppo} \\
I^o(\tau, z) =& \left( \sum_\pm \pm \sigma_\pm^{-1}  (W_{\nu, \pm a} \chi_{\rm out} )(z_\pm)\right)^3 -  \sum_\pm \left( \pm \sigma_\pm^{-1}  (W_{\nu, \pm a} \chi_{\rm out} )(z_\pm)\right)^3,\label{eqdefIinteractoppo} 
\end{align}
and $N^o, E_{scalar}^o, E_{bdry}^o$ are similarly defined by adding a $\pm$ sign after the $\sum_\pm$ in the definition of their counterparts \eqref{eqdefNnonlinear}-\eqref{eqRbarextformula}-\eqref{eqdefEbdry0}. In particular, the single-bubble residual $R^{ext}_\pm(z_\pm)$ is still defined as \eqref{eqRextformula}.

We emphasize that the leading order of interaction term $I^o$ has a different sign from $I$. More precisely, from the Taylor expansion of the other bubble \eqref{id:taylor-expansion-interaction2}, we have the counterpart estimate of \eqref{id:decomp-interaction}-\eqref{id:def-I0}-\eqref{id:def-tildeI}: for $k \ge 0$ and $|z_+|\le 10\delta^*$, 
\be 
\left| \nabla^k_{z_+}\left( \sigma_+^3 I^o +  (\frac{6(1-l^4)}{l^2} +3c_{2*}(z_+^1 - a)) (W^2)_{\nu, a}(z_+) \right) \right| \lesssim_k (\nu^2 + |a|)\nu^{-1-k} \left\langle \frac{z_+}{\nu} \right\rangle^{-2-k}. \label{eq:leading order Io}
\ee 
This will lead to the different dynamics of opposite-sign two-bubble blowup.

Similar to \eqref{id:vecansatz1}, we can define its vector form $\bm \e$ as 
\be 
\bm v = \sum_\pm \pm \MM_\pm^{-1}\begin{pmatrix}  (W_{\nu, \pm a} \chi_{\rm out} )(z_\pm) \\0 \end{pmatrix} + \bm \e,\label{id:vecansatz1oppo}
\ee

\underline{1.2. $\bm w$, $\bm w_+$ variables and modulation set-up}

As in \eqref{eqdefbmw}, we introduce $\bm w$ through further correcting $\bm \e$ by projected eigenfunctions and modulation parameters $\a, \beta$: 
\begin{align}
\boldsymbol \varepsilon &=\sum_\pm \pm \begin{pmatrix} 0 \\ \frac{\sigma_\pm^{-2}}{\sqrt{1-l^2}}(\pa_{\tau_\pm} + \Lambda_{z_\pm})( (W_{\nu, \pm a} \chi_{\rm out} ) (z_\pm))\end{pmatrix} (1-\chi_{\delta^*}(z_\pm)) \nonumber \\
& \qquad + \sum_\pm \pm \chi_{\delta^*}(z_\pm) \left[ \a \MM_\pm^{-1}( \bm \phi_{\nu, \pm a}(z_\pm)) \pm \beta \MM_\pm^{-1}( \bm \psi_{\nu, \pm a}(z_\pm))\right] - \nu \sum_\pm \pm  \MM_\pm^{-1} \tbphi_{\pm; \nu, \pm a}(z_\pm) +\bm w \label{eqdefbmwoppo}
\end{align}
We emphasize that even for the $+$ bubble, the sign in front of $\nu \MM_\pm^{-1} \tbphi_{+;\nu, a}(z_+)$ has changed, due to \eqref{eq:leading order Io}. 

The Lorentz transformed variables are defined in the similar way (considering the odd symmetry):
\be 
\bm v_\pm = \pm \MM_\pm \bm v,\quad \bm w_\pm = \pm \MM_\pm \bm w. 
\ee 
We will only analyze $\bm w_+$ below. 

By choosing the same modulation conditions \eqref{id:def-nu}-\eqref{id:def-alpha} for $\nu, a, \a, \beta$, the modulation set-up Lemma \ref{lem: mod set up} holds with $\unu = \frac{1}{64} e^{-\frakp^o \sqrt{\tilde \tau_0}}$, initial data \eqref{eqbmvdecomposeinitial1}-\eqref{eqbmvdecomposeinitial2} modified accordingly, and the evolutionary equation of $\bm w_+$ in $\{|z_+| \le 10\delta^*\}$ becomes 
 \be
\begin{split}
    &\left[ \pa_{\tau_+} - \left( \begin{array}{cc}
     -\Lambda_{z_+} & 1 \\
     \Delta_{z_+}+ V_{\nu, a}^{(0)} & -\Lambda_{0, z_+}
 \end{array}\right) \right] \bm w_+ \\
 =& \bmMod^o + \bmMod'^o + \bm E^o - \bm R_{+;{\rm other}} + \begin{pmatrix}
     0 \\
    V_+^{o,(1)} \e_+^{(1)} + N_+^o(\e_+^{(1)})
 \end{pmatrix}
\end{split} \label{eqevotbw+10oppo}
\ee 
where $\bm R_{+;{\rm other}}$ is the same as  \eqref{id:def-R+,other}; $V_+^{o,(1)},  N_+^o(\e_+^{(1)})$ are similar to \eqref{def:V1+}, \eqref{def:N+e+} with a $-$ sign to the other bubble $\sigma_+\sigma_-^{-1} W_{\nu, -a}(z_-)$; and finally $\bmMod^o, \bmMod'^o, \bm E^o$ are defined by 
\begin{align}
    \bmMod^o &= -\pa_{\tau_+}\left( \a  \bm \phi_{\nu, a} \right) + ( \l \a + c_I\nu) \bm \phi_{\nu, a}, \label{eq:def bmModo} \\
     \bmMod'^o &= -\pa_{\tau_+}\left( \beta \bm \psi_{\nu, a} \right) + c_I'\nu^3 \bm \psi_{\nu, a},  \\
      \bm E^o &= \pa_{\tau_+}\left(\nu  \tbphi_{+; \nu, a} \right) + \a \bm R + \beta \bm R' - \nu \tilde{\bm R} + \begin{pmatrix}
     0 \\
    I_+^o + \nu \left(\frac{6(1-l^4)}{l^2} + 3c_{*2} (z_+^1-a) \right) (W_{\nu, a})^2 \end{pmatrix} \\
    I_+^o &= -3 \sigma_+\sigma_-^{-1} W_{\nu, -a}(z_-) W_{\nu, a}(z_+) \left( W_{\nu, a}(z_+) - \sigma_+\sigma_-^{-1} W_{\nu, -a}(z_-) \right).
\end{align}
The different signs in front of $c_I \bm \phi_{\nu, a}$, $c_I' \bm \psi_{\nu, a}$ compared to \eqref{def:Mod}-\eqref{def:Mod'} echo with \eqref{eq:leading order Io}.

Besides, the choice of initial data Lemma \ref{lem: choice initial data} works in the same way, with modified sign for the other bubble in the initial data \eqref{eq:def eta 0 choice}, the same definitions of functionals $\bar G, G', \bar G'$ from \eqref{eq:def barG}-\eqref{eq:def G' functional}-\eqref{eq:def barG'}, and replacing $\frakp$ by $\frakp^o$ in \eqref{eq: theta initial bound}. 

\underline{1.3. $\tilde w_{high}$, $\bm w_{low;+}$ variables} 

The spherical class projection operator $\PP_l$ remains the same, and so is the definition of $w_{high}$ as \eqref{eqdefwhigh}. Then $\tilde w_{high}$ is defined similarly through the initial condition \eqref{eq: def initial tilde whigh} and evolution \eqref{eqevowhigh1} (with $V, V_\pm^{(1)}, E_{scalar}, I, N(\e^{(1)})$ replaced by  $V^o, V_\pm^{o,(1)}, E_{scalar}^o, I^o, N^o(\e^{(1)})$ respectively). 

For the low-frequency variable, we define $\nu_+, a_+, \bnp, \tilde a_+$ as in \eqref{eqdefnupm}, \eqref{eqdefbarnu+}, and \eqref{eqdeftildeapm}, and then $\tbe_+, \tbw_+$ as \eqref{eq:def tilde vec ep+} and \eqref{id:ansatz-tilde-w+} with all contributions from the other-bubble and $\bnp \tbphi_{\nu_+, a_+}$ with a $-$ sign. Finally, $\tbw_{low;+}$ is defined in the same way by frequency truncation with evolutionary equation \eqref{eqevowlow1} modified consistently. 

\mbox{}

\textbf{2. Bootstrap assumptions and law of $\nu, \dot \nu$} (modification for Section \ref{sec91} and Section \ref{secsharpmod}-\ref{sec142}).

For the bootstrap regime, we define $M, L$ as in Definition \ref{def: ML}, and the only modification to the trapped regime Definition \ref{def: trapped regime} is replacing even-in-$z_1$ assumption to odd-in-$z_1$, and replacing $\frakp$ by $\frakp^o$. 

The different dynamics of $\nu$ and $\dot \nu$ can be improved by replacing all $\frakp$ by $\frakp^o$ in Proposition \ref{propupperlowerboundnu}, Lemma \ref{lemupperlowerboundnu} and Lemma \ref{lem: bar G}. The key computation is the sharp modulation estimate, namely taking the inner product of the second equation of \eqref{eqevotbw+10oppo} with $\nu^{-1}(\Lambda W)_{\nu, a} \chi_{\delta^*}$, resulting \eqref{eq:168expand1}-\eqref{eq:168expand2} with $(\Mod^{o,(2)}, \nu^{-1}(\Lambda W)_{\nu, a} \chi_{\delta^*})$ as the leading order term. With $\bmMod^o$ as \eqref{eq:def bmModo}, we have $(-\dot \a + \l \a + c_I \nu)$ in \eqref{eqMod2expand1}-\eqref{eqMod2expand2}, and thereafter the coefficient $ - \left( \dot \a   + \frac{l^2- (1 -l^4)}{2l^2} \frac{\nu}{|\ln \nu|} \right) = -(\dot \a + \frac{(\frakp^o)^2}{2}\frac{\nu}{|\ln \nu|})$ in \eqref{eqMod2expand3}.

\mbox{}

\textbf{3. Persistence of remainder estimates}. 

Finally, we explain why the estimates of Section \ref{sec:bootstrap}-Section \ref{sec016} retain their form. 
The pointwise estimates of the profiles, potential residuals and nonlinearities are not affected by the sign changing, and therefore so are the boundedness of source terms in the evolutionary equations in norms. Moreover, the rough modulation estimate Lemma \ref{lem:rough dot alpha est} stays the same, because the sign-changed parts $c_I \bm \phi_{\nu, a}$, $c_I'\nu^3 \bm \psi_{\nu, a}$ are treated perturbatively. 

In particular, we mention the persistence of two sign-related estimates in Section \ref{sec low nonlinear}.

(1) The smallness of $\tbR_{+;\rm other}$ in Lemma \ref{lemlowresbound1} depends on the cancellation between $f_4+f_6$ \eqref{eq:estf4+f6} (which boils down to the good approximation of the other bubble in the ansatz for $\tbe_+$ \eqref{eq:def tilde vec ep+}). It persists because in the opposite-sign case, $\tbR_{+;\rm other}$ is simply replaced by $-\tbR_{+;\rm other}$ with the same form.

(2) The modulation coercivity Lemma \ref{lemsecondcorenergy} depends on the rough modulation estimate Lemma \ref{lem:rough dot alpha est} and the $-\pa_{\tau_+}(\a \bm \phi_{\nu, a})$, $- \pa_{\tau_+}(\beta \bm \psi_{\nu, a})$ components in $\bmMod, \bmMod'$, which remains the same for the opposite-sign case and same-sign case. Therefore, we define $\tilde \Phi_{+,cor}$, $\calF$ exactly the same, and obtain the estimates \eqref{eqestofcalF}-\eqref{eqidentitySPSPcontri} merely by replacing $\tbMod, \tbMod'$ into $\tbMod^o, \tbMod'^o$. 

All the constants and initial time are chosen with $l$ fixed. The bootstrap proposition and Brouwer argument can be done in the same way as Section \ref{sec016}, concluding Theorem \ref{th:main} for the case $\iota = -1$. 

\appendix

\section{Coercivity of $H_0, H_0^2, \bar H_0$} \label{sec:coercivity-operators}

Denote the Schr\"odinger operators $H_0, \bar H_0$ as 
\be  H_0 = -\Delta - 3W^2, \quad \bar H_0 = -\Delta + 6W^2 + 9 r W W', \label{eqdefH0barH0normalized}\ee
and the functions
\be  \Phi_0 = \Lambda_0 \Lambda W,\quad \Psi_0 = \Lambda_{-1} \pa_r W;\quad \Phi_j = \Lambda_{-1} \pa_j W = \frac{x_j}{|x|}\Psi_0 \,\,\,{\rm for}\,\,1 \le j \le 4
\label{eqdefPhiPsi0} \ee
which has explicit decay 
\be 
  \Phi_0, \Psi_0 \in H^1_{rad}(\RR^4),\quad |\Phi_0| \lesssim \la x \ra^{-4},\quad |\Psi_0| \lesssim \la x \ra^{-5}.  \label{eqdecayPhiPsi0}
\ee 
We will prove the coercivity properties of $H_0, H_0^2$ in Section \ref{secA1} by analytical arguments, and that of $\bar H_0$ in Section \ref{secA2} with a numerical proof. The radial results have been proven in \cite[Appendix C]{MR3006642} and \cite[Appendix B]{MR3006642} respectively, and we deal with the nonradial case here.

\subsection{Coercivity of $H_0, H_0^2$} \label{secA1}

This part is a generalization of \cite[Appendix C]{MR3006642} from radial case to nonradial case. We begin by deriving some basic Hardy inequalities. 

\begin{lemma}[Hardy inequalities]\label{lemHardyineq}
For all $R > 2$ and $v \in H^2(\RR^4)$, we have 
\begin{align}
    \int \frac{|\nabla v|^2}{|x|^2}  dx &\lesssim \int |\Delta v|^2 dx, \label{eqhardy1}  \\
    \int_{|x| \le R} \frac{|v|^2}{|x|^4(1 + |\ln |x||)^2} dx &\lesssim \int_{|x| \le R} \frac{|\nabla v|^2}{|x|^2} dx + \int_{|x| \le 2} |v|^2 dx, \label{eqhardy2} \\
    \int_{R \le |x| \le 2R} \frac{|v|^2}{|x|^4} dx &\lesssim \ln R \int_{|x| \le 2R} \frac{|\nabla v|^2}{|x|^2} dx + \int_{|x| \le 2} |v|^2 dx. \label{eqhardy3} 
\end{align}
Here the constants in the inequalities are independent of $R$. 
\end{lemma}
\begin{proof}
    If $v \in H^2_{rad}(\RR^4)$, these estimates are exactly \cite[Lemma C.2, (C-2)-(C-4)]{MR3006642}. Now to consider nonradial $v \in H^2(\RR^4)$, we claim that with  the spherical harmonic decomposition in $\RR^4$
    $$v = \sum_{l \ge 0} \sum_{1 \le m \le N_{l}} v_{l, m}(|x|) Y^m_l(x|x|^{-1}),$$ 
    the following expansions hold: for $\Omega \in \{ \RR^4, \{ |x| \le R' \}, \{ R' \le |x| \le 2R'\} \}$ with $R' > 0$, we have 
    \begin{align}
     \int_{\Omega} |v|^2 f(|x|)dx &= \sum_{l, m} \int_{\Omega} |v_{l,m}|^2 f(|x|) dx,\quad {\rm for\,\,}f = f(r) \in C^\infty((0, \infty)); \label{eqharmdecomphardy1}\\
     \int_{\Omega} \frac{|\nabla v|^2}{|x|^2} dx &= \sum_{l, m} \int_\Omega \left( |\pa_r v_{l, m}|^2 + l(l+2) |v_{l,m}|^2 |x|^{-2} \right) \frac{dx}{|x|^2};\label{eqharmdecomphardy2} \\
     \int_{\RR^4} |\Delta v|^2 dx &= \sum_{l, m} \int_{\RR^4} \left( |\pa_r^2 v_{l, m}|^2 + (2l(l+2) + 3) \frac{|\pa_r v_{l,m}|^2}{|x|^{2}} + (l(l+2))^2\frac{|v_{l,m}|^2}{|x|^4} \right)  dx.\label{eqharmdecomphardy3}
    \end{align}
    Then we have $v_{l,m} \in H^2_{rad}(\RR^4)$ from $v \in H^2(\RR^4)$, and \eqref{eqhardy1}-\eqref{eqhardy3} easily follow from plugging in these expansions and applying the radial results for every $v_{l,m}$. 

    Indeed, since $\{ Y^m_l\}_{l,m}$ forms an orthonormal basis of $L^2(\SS^3)$, the orthogonality  immediately implies \eqref{eqharmdecomphardy1} and $\int_{\RR^4} |\Delta v|^2 = \sum_{l, m} \int_{\RR^4} |\Delta_l v_{l,m}|^2$ with $\Delta_l = \pa_r^2 + \frac{3}{r}\pa_r - \frac{l(l+2)}{r^2}$, which further yields \eqref{eqharmdecomphardy3} by computing
    \bee
    &&\int_0^\infty |\Delta_l v_{l,m}|^2 r^3 dr\\
    &=& \int_0^\infty \left( (\pa_r^2 v_{l,m})^2 + \frac{9}{r^2}{(\pa_r v_{l,m})}^2 + \frac{v_{l,m}^2}{r^4}(l(l+2))^2 \right)r^3 dr\\
    &+& 2\int_0^\infty \left[ 3 \pa_r^2 v_{l,m} \cdot \pa_r v_{l, m} r^2 - l(l+2) \pa_r^2 v_{l,m}\cdot v_{l,m} r - 3l(l+2)\pa_r v_{l,m}\cdot v_{l,m} \right]dr
    \eee
    and 
    \bee
    \int_0^\infty \pa_r^2 v_{l,m}\cdot  \pa_r v_{l, m}r^2 dr &=& - \int_0^\infty (\pa_r v_{l,m})^2 rdr;\\
     \int_0^\infty \pa_r^2 v_{l,m} \cdot v_{l, m}r dr &=& - \int_0^\infty (\pa_r v_{l,m})^2 rdr; \\
    \int_0^\infty \pa_r v_{l,m} \cdot  v_{l, m} dr &=& 0\qquad {\rm for }\,\,l \ge 1.
    \eee
    For \eqref{eqharmdecomphardy2}, we first notice that $|\nabla (v_{l,m} Y^m_l)|^2 = (\pa_r v_{l, m})^2 Y_{l,m}^2 + v_{l,m}^2 |\nabla Y_l^m|^2$ since $\nabla v_{l,m} \cdot \nabla Y^m_l = 0$, then using $\int_{\SS^{3}}|\nabla Y^m_l|^2 =  \int_{\SS^3} (-\Delta Y_l^m) Y^m_l = l(l+2)$, \eqref{eqharmdecomphardy2} can be concluded similarly from the orthonormality of $\{Y^m_l\}_{l,m}$.
\end{proof}

\begin{lemma}[Coercivity of $H_0$ and $H_0^2$]\label{lemcoerH0}
(1) Given any radial functions $\bar \Phi_0, \bar \Psi_0 \in H^1_{rad}(\RR^4) \cap L^2_{\la \cdot \ra^4 \la \ln |\cdot| \ra^2}(\RR^4)$ satisfying
\be  \bar \Phi_0 \notin {\rm span} \{ \varphi_H\},\quad (\bar \Phi_0, \Lambda W) \neq 0,\quad  (\bar \Psi_0, \pa_r W) \neq 0,  \label{eqPhi01nonortho} \ee
    then there exists $c_0, c_1 > 0$ such that for $u \in \dot H^1(\RR^4)$ and $v \in \dot \HH^2(\RR^4)$, we have 
    \begin{align}
(H_0 u, u) & \ge c_0 \| u \|_{\dot H^1}^2 - \frac 1{c_0} \left[ (u, \varphi_H)^2 + (u, \bar \Phi_0)^2 + \sum_{j=1}^d \left(u, \bar \Psi_0 Y^j_1\right)^2\right] \label{eqcoerH0}\\
\| H_0 v \|_{L^2}^2 & \ge c_1  \| v \|_{\dot \HH^2(\RR^4)}^2 - \frac 1{c_1} \left[  (v, \bar \Phi_0)^2 + \sum_{j=1}^d \left(v, \bar \Psi_0 Y^j_1\right)^2\right]\label{eqcoerH02}
    \end{align}
    where $\varphi_H$ is the unstable eigenvector of $H_0$ \eqref{eqdefHnegaeigen}, $Y^j_1 = 2\gamma_1 \frac{x_j}{|x|}$ as from \eqref{eq:Y0Y1 def}, and the Hilbert norm $\dot \HH^2(\RR^4) = \dot \HH_1^2(\RR^4)$ is from \eqref{eqdefdotHHnu2norm}. 

   (2) In particular, there exists $M_1 > 0$ such that for any $M \ge M_1$, we can take $\bar \Phi_0 = \Phi_0 \chi_M$, $\bar \Psi_0 = \Psi_0 \chi_M$ from \eqref{eqdefPhiPsi0} and \eqref{eqcoerH0}-\eqref{eqcoerH02} hold with $c_0(M), c_1(M) > 0$. Moreover, we can quantify the coercivity as 
   \be 
     c_0(M) \gtrsim 1,\quad c_1(M) \gtrsim |\ln M|^{-3},\quad \forall M \ge M_1.
   \ee 
\end{lemma}
\begin{proof}
(1) To begin with, we recall the nondegeneracy property of $H_0$ from \cite[Proposition 5.5, Remark 5.6]{duyckaerts2008dynamics} that
\be
  \ker \left(H_0 \big|_{\dot H^1(\RR^4)} \right) = {\rm span} \{\Lambda W, \nabla W\},  \label{eqnondegH}
  \ee
and notice that the non-degeneracy \eqref{eqPhi01nonortho} implies 
    \be
      \left| \begin{array}{l}
          u \in {\rm span}\{\Lambda W, \nabla W\}, \\
          (u, \bar \Phi_0) = (u, \bar \Psi_0 \frac{x_i}{|x|}) = 0,\quad \forall\,1 \le i \le 4;
      \end{array}\right. \quad \Rightarrow \quad u \equiv 0.\label{eqnondegchoice}
    \ee

We now aim at proving \eqref{eqcoerH0}-\eqref{eqcoerH02} for general $\bar \Phi_0, \bar \Psi_0 \in H^1_{rad}(\RR^4) \cap L^2_{\la \cdot \ra^4 \la \ln |\cdot| \ra^2}(\RR^4)$ satisfying \eqref{eqPhi01nonortho}. 

\mbox{}

\textit{(a) Proof of \eqref{eqcoerH0}.} Recall the coercivity property of $H_0$ \cite[Proposition 5.5]{duyckaerts2008dynamics} that 
    \be (H_0 u, u) \ge c_Q \| u \|_{\dot H^1}^2,\quad \forall\, u \in G_\perp, \label{eqH0coerori}\ee
    where $c_Q > 0$ and the $6$-codimensional space
    \[ G_\perp := \{ f \in \dot H^1: (f, \varphi_H) = (\nabla f, \nabla \Lambda W) = (\nabla f, \nabla \pa_j W) = 0,\,\forall\, 1 \le j \le 4 \}. \] 
    Since the conclusion resembles that of \cite[Proposition 5.5]{duyckaerts2008dynamics} apart from the different orthogonal condition, 
    with the non-degeneracy \eqref{eqnondegchoice}, one can derive \eqref{eqcoerH0} similarly as in Step 2 of the proof of \cite[Proposition 5.5]{duyckaerts2008dynamics}. We leave the details to the reader.

\mbox{}

\textit{(b) Proof of \eqref{eqcoerH02}.} By a standard density argument, it suffices to prove the estimate for $v \in H^2(\RR^4)$. The proof is similar to \cite[Lemma C.3]{MR3006642} by contradiction. 
Supposing \eqref{eqcoerH02} does not hold, there exists a sequence $(v_n) \subset H^2(\RR^4)$ such that 
\be
\left\{ \begin{array}{l}
    (v_n, \bar \Phi_0) \to 0, (v_n, \bar \Psi_0 Y^j_1) \to 0,\,\,{\rm for}\,\,1 \le j \le 4; \\
    \| v_n \|_{\dot \HH^2}^2 = 1,\\ 
    \| H_0 v_n\|_{L^2}^2 \to 0.
\end{array}\right. \label{eqassumpvn}
\ee
By extracting subsequences, we can assume 
\be v_n \rightharpoonup v_\infty \quad {\rm in}  \quad \dot H^2(\RR^4) \cap L^2_{\la \cdot \ra^{-4}\la \ln |\cdot| \ra^{-2}}(\RR^4); \label{eqvnweakconv} \ee
so that $ (v_\infty, \bar \Phi_0) = (v_\infty, \bar \Psi_0 Y^j_1) = 0 $ for $1 \le j \le 4$. 
By local compactness of Sobolev embedding and Hardy inequalities in Lemma \ref{lemHardyineq}, after further extracting a subsequence, we also have 
\be v_n \to v_\infty \quad {\rm in}  \quad L^2_{\la \cdot \ra^{-8}}(\RR^4),\quad \nabla v_n \to \nabla v_\infty \quad {\rm in}  \quad L^2_{\la \cdot \ra^{-4}}(\RR^4). \label{eqvnstrongconv}\ee
In particular, the weak convergence \eqref{eqvnweakconv} yields $H_0 v_n \rightharpoonup H_0 v_\infty$ in $L^2(\RR^4)$, and thereafter (using the lower semicontinuity of $L^2$-norm) 
\be H_0 v_\infty = 0. \label{eqkerH0vinfty} \ee

We claim that $\ker_{\dot H^2 \cap L^2_{\la \cdot \ra^{-4}}} (H_0) = {\rm span}\{\Lambda W, \nabla W\}$. Indeed, the $\supset$ direction follows easily from the regularity and decay of $\Lambda W$ and $\nabla W$. For the $\subset$ direction, we will apply an ODE argument to show $\dot H^1$-regularity and apply \eqref{eqnondegH}. From standard elliptic regularity $\ker_{\dot H^2 \cap L^2_{\la \cdot \ra^{-4}}} (H_0)  \subset C^\infty_{loc}(\RR^4)$. Hence by spherical harmonics decomposition, we have 
\bee
\ker_{\dot H^2 \cap L^2_{\la \cdot \ra^{-4} \la \ln |\cdot| \ra^{-2}}} (H_0) \subset 
\bigoplus_{\substack{n \ge 0 \\ 1 \le m \le N_{4, n}}}
{\rm span} \left\{ u_n Y^m_n \in \dot H^2 \cap C^\infty_{loc} \cap L^2_{\la \cdot \ra^{-4} \la \ln |\cdot| \ra^{-2}}: H_{0, n} u_n = 0  \right\} 
\eee
with $\{ Y^m_n\}_{\substack{n \ge 0 \\ 1 \le m \le N_{4, n}}}$ the spherical harmonics in $\SS^3$, and $H_{0, n} = - \pa_r^2 - \frac 3r \pa_r + \frac{n(n+2)}{r^2} - 3W^2$ the restriction of $H_0$ in the $n$-th spherical class. 
For $n = 0$, the smoothness of $u_0$ near the origin forces $u_0 \in {\rm span}\{ \Lambda W\}$. For $n \ge 1$, 
inspecting the asymptotics of fundamental solutions of $H_{0, n}$, we see $H_{0, n} u_n = 0$ with $u_n \in (L^\infty \cap L^2_{\la \cdot \ra^{-4} \la \ln |\cdot| \ra^{-2}}) (\RR^4)$ forces $u_n \sim r^n$ near $0$ and $u_n \sim r^{-n-2}$ near $\infty$, and in particular $u_n Y^m_n \in L^2$. Combined with its $\dot H^2$ regularity, we have $u_n Y^m_n \in \dot H^1(\RR^4)$, so that \eqref{eqnondegH} concludes the claim.

Therefore, \eqref{eqkerH0vinfty} implies $v_\infty \in {\rm span}\{\Lambda W, \nabla W\}$. Noticing that the weak convergence \eqref{eqvnweakconv} and the localization $\bar \Phi_0, \bar \Psi_0 \in L^2_{\la \cdot \ra^4 \la \ln |\cdot| \ra^2}(\RR^4)$ propagate the orthogonality condition of $v_n$ \eqref{eqassumpvn} to $v_\infty$, namely $v_\infty \perp \{ \bar \Phi_0, \bar \Psi_0 Y^j_1: 1\le j \le 4\}$. The non-degeneracy \eqref{eqnondegchoice} now indicates that $v_\infty = 0$. 

Finally, the same computation as \cite[(C.10)]{MR3006642} leads to the subcoercivity for some $c > 0$
    \be
     \| H_0v\|_{L^2}^2 \ge c \left( \| \Delta v\|_{L^2}^2 + \| v\la x \ra^{-3} \|_{L^2}^2 \right) - c^{-1} \left[ \| |\nabla v|\la x \ra^{-2} \|_{L^2}^2 +  \| v \la x \ra^{-4} \|_{L^2}^2 \right]
    \ee
With the strong convergence \eqref{eqvnstrongconv} to $v_\infty = 0$ and $\| H_0 v_n \|_{L^2} \to 0$, we see $\| \Delta v_n\|_{L^2}^2 + \| v_n\la x \ra^{-3} \|_{L^2}^2 \to 0$ and thus $\| v_n \|_{\dot \HH^2} \to 0$ applying \eqref{eqhardy1}-\eqref{eqhardy2}. That leads to contradiction with \eqref{eqassumpvn} and hence concludes the proof of \eqref{eqcoerH02}. 

\mbox{}

(2) The admissibility of the special choice $\bar \Phi_0 = \Phi_0 \chi_M$, $\bar \Psi_0 = \Psi_0 \chi_M$ with $M$ large enough easily follow from the non-degeneracy \eqref{eqfluxcomputation} and $(\Lambda_{-1} \pa_r W, \pa_r W) = \| \pa_r W\|_{L^2}^2 > 0$, plus the fast decay \eqref{eqdecayPhiPsi0}. Since $\Phi_0, \Psi_0 Y^j_1 \in (\dot H^1)^*$ thanks to \eqref{eqdecayPhiPsi0}, the coercivity \eqref{eqcoerH0} holds for $\bar \Phi_0 = \Phi_0, \bar \Psi_0 = \Psi_0$ with the constant $c_0(\infty) > 0$; then it propagates to $c_0(M) \sim c_0(\infty)$ for $M \gg 1$. 

Finally, we prove the lower bound of $c_1(M)$. It suffices to consider the radial case since for higher spherical classes, we can exploit $\Psi_0 Y^j_1 \in L^2_{\la \cdot \ra^4 \la \ln |\cdot| \ra^2}(\RR^4)$ and the approximation argument as above. Now we fix an $\eta \in C^\infty_{rad, c}(\RR^4)$, $(\eta, \Lambda W) \neq 0$ and denote the constant in \eqref{eqcoerH02} as $c_1 (\eta) > 0$. For $M \gg 1$ with $(\Phi_0\chi_M, \Lambda W) \sim 1$, we firstly consider $f \in \dot \HH^2_{rad}(\RR^4)$ satisfying $f \perp \Phi_0 \chi_M$ and decompose $f = a \Lambda W + h$ such that $h \perp \eta$ and hence
\[ a = \frac{(f, \eta)}{(\eta, \Lambda W)} = -\frac{(h, \Phi_0 \chi_M)}{(\Phi_0 \chi_M,\Lambda W)}. \]
Notice that 
\[ |a| \lesssim \| h \|_{\dot \HH^2} \| \Phi_0 \chi_M \la \ln |\cdot| \ra \la \cdot \ra^2 \|_{L^2} \lesssim |\ln M|^\frac 32 \| h \|_{\dot \HH^2} \quad \Rightarrow \quad \| f \|_{\dot \HH^2} \lesssim |\ln M|^\frac 32 \| h \|_{\dot \HH^2}. \]
Therefore using \eqref{eqcoerH02} with $\bar \Phi_0 = \eta$ and $H_0 \Lambda W = 0$, we obtain
\[
 \| H_0 f \|_{L^2}^2 =  \| H_0 h \|_{L^2}^2 \ge c_1(\eta) \| h \|_{\dot \HH^2}^2 \gtrsim c_1(\eta) |\ln M|^{-3} \| f\|_{\dot \HH^2}^2.
\]
For general $f \in \dot \HH^2_{rad}(\RR^4)$, we can pick $a' = \frac{(f, \Phi_0 \chi_M)}{(\Phi_0 \chi_M,\Lambda W)}$ and $f = a' \Lambda W + g$ such that $g \perp \Phi_0 \chi_M$. A similar computation leads to \eqref{eqcoerH02} with $c_1(M) \gtrsim c_1(\eta) |\ln M|^{-3}$. That concludes the proof since $c_1(\eta) \sim 1$ is fixed independent of $M$. 
\end{proof}

\mbox{}

\subsection{Coercivity of $\bar H_0$} \label{secA2}

Define for $\delta > 0$ that
\be
\quad \bar H_{0;\delta} = -\Delta + (6-\delta)W^2 + \frac 92 r\pa_r (W^2),
\label{eqdefmodifiedbarH0} \ee
and its restriction to the $l$-th spherical class 
\be 
\bar H_{0,l;\delta} = -\pa_r^2 - \frac 3r \pa_r + \frac{l(l+2)}{r^2} + (6-\delta) W^2 + \frac 92 r\pa_r (W^2).
\label{eqdefmodifiedbarH0l}
\ee
We fix in this subsection
\be \delta = 0.1. \ee
We also define the radial component for $\dot H^1$ restricted to $l$-th spherical class as 
\be 
  \dot H^1_l(\RR^4) := \{ f_l \in L^1_{loc}((0,\infty)): f(x) := f_l(|x|) Y^1_l(x/|x|) \in \dot H^1(\RR^4)\}.
\ee 
and its dual by $\dot H^{-1}_l$. 

\begin{lemma}[Spectral property of $\bar H_{0;\delta}$]
\label{lem:spec bar H}
Let $\delta = 0.1$.
\begin{enumerate}
    \item \be
{\rm ind}_{\dot H^1_l(\RR^4)} \bar H_{0,l;\delta} = \left| \begin{array}{ll}
    2 & l = 0 \\
    1 & l = 1 \\
    0 & l \ge 2.
\end{array}\right.
    \ee
    Moreover, $\ker_{\dot H^1_l(\RR^4)}(\bar H_{0,l;\delta}) = \{ 0 \}$, and hence $\bar H_{0,l;\delta}^{-1}: \dot H_l^{-1} \to \dot H_l^1$ is well-defined by Fredholm alternative. 
    \item Recall $\varphi_H$ from \eqref{eqdefHnegaeigen} and $\Phi_0$ from \eqref{eqdefPhiPsi0}. The matrix $\BB_\delta = \left(\begin{array}{cc}
       (\bar H_{0,0;\delta}^{-1} \varphi_H, \varphi_H)  & (\bar H_{0,0;\delta}^{-1} \Phi_0, \varphi_H) \\
       (\bar H_{0,0;\delta}^{-1} \varphi_H, \Phi_0)  & (\bar H_{0,0;\delta}^{-1} \Phi_0, \Phi_0) 
    \end{array}\right)$ satisfies
    \be 
     (\bar H_{0, 0;\delta}^{-1} \varphi_H, \varphi_H) < 0,\quad \det \BB_\delta > 0,
    \ee
    and is thus negative definite. 
    \item Recall $\Psi_0$ from \eqref{eqdefPhiPsi0}. 
    Then 
    \be 
(\bar H_{0, 1;\delta}^{-1} \Psi_0, \Psi_0) < 0.
    \ee
\end{enumerate}
    
\end{lemma}

\begin{proof}[Numerical proof]
(1) From standard Sturm-Liouville argument, it suffices to check the number of positive zeros of the solution for the following ODE:
\[
       \bar H_{0,l;\delta} v_{l;\delta} = 0,\quad v_{l;\delta} \in C^\infty([0,\infty)) - \{ 0 \}.
\]
Equivalently, we consider 
\be
\left| \begin{array}{l}
    (r^{-l} \bar H_{0,l;\delta} r^{l}) u_{l;\delta} = 0,\\
    u_{l;\delta}(0) = 1,\quad u_{l;\delta}'(0) = 0. 
\end{array}\right. \label{eqSLbarH}
\ee
where 
\[ r^{-l} \bar H_{0,l;\delta} r^{l} = -\pa_r^2 - \frac{3+2l}{r}\pa_r + (6-\delta) W^2 + \frac 92 r\pa_r (W^2).\]

The numerical solutions (Figure \ref{fig:enter-label}) clearly indicate the index for $l \in \{ 0, 1, 2 \}$, while the zero-index for $l \ge 2$ follows by monotonicity of $\bar H_{0,l;\delta}$ with respect to $l$. 

\begin{figure}
    \centering
    \includegraphics[width=1.1\linewidth]{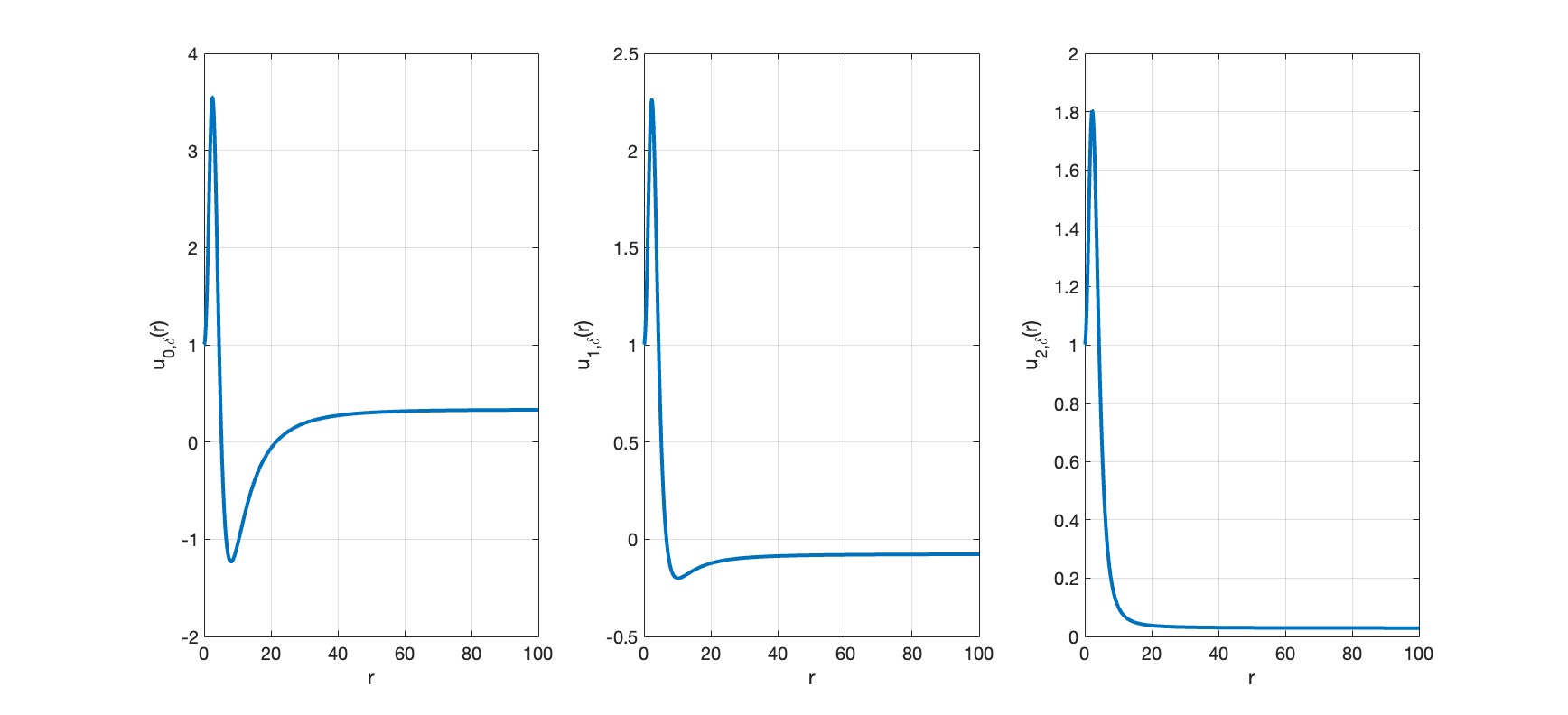}
    \caption{Solution of \eqref{eqSLbarH} with $l \in\{ 0, 1, 2\}$.}
    \label{fig:enter-label}
\end{figure}

\mbox{}

(2) This was computed similarly as in \cite[Appendix B]{MR3006642}. We sketch the key steps and numerics. To test the numerical stability, we take $R$ ranging from $200$ to $1000$.

With eigenvalue $-\l_H^2 \approx -0.5860808922$, we numerically solve $\varphi_H$ in $[10^{-15}, 20]$ (Figure \ref{fig3}(A))and extend by zero thanks to its exponential decaying asymptotics. Next, we can solve $\bar H_{0,0;\delta}^{-1} \varphi_H$ and $\bar H_{0,0;\delta}^{-1} \Phi_0$ using a shooting method on $[10^{-12}, R]$ (Figure \ref{fig3}(B)-(C) for the case $R = 1000$). For the latter, we also identified its asymptotic behavior as 
\be  \bar H_{0,0;\delta}^{-1} \Phi_0 \approx (c_1 \ln r + c_2) r^{-2},\quad c_1 = -192,\quad c_2 \approx 816.516. \label{eqasympH-1Phi0}\ee
Here $c_1$ is determined from the asymptotics of $\Phi_0 = -384 r^{-4} (1 + O(r^{-2}))$, and $c_2$ is computed numerically. 

\begin{figure}[t!]
    \centering
    \begin{subfigure}[t]{0.5\textwidth}
        \centering
        \includegraphics[width=1\linewidth]{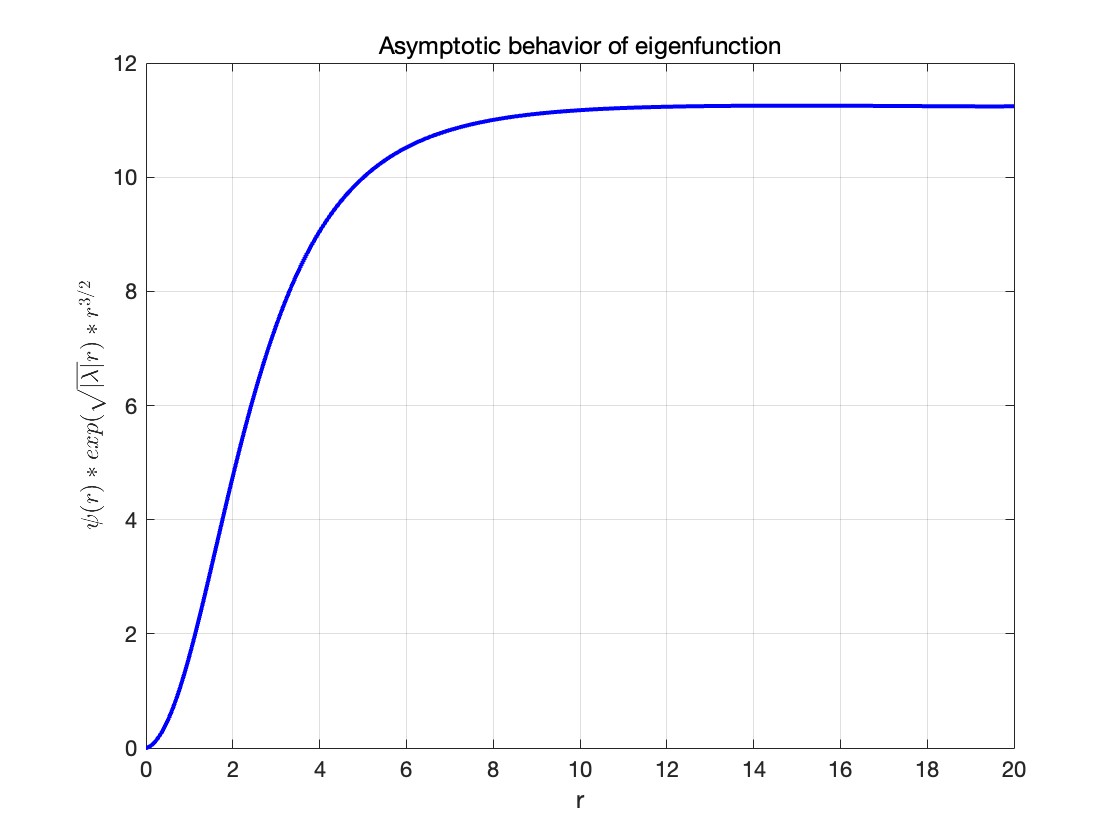}
        \caption{Asymptotics of $\varphi_H$}
    \end{subfigure}%
    \begin{subfigure}[t]{0.5\textwidth}
        \centering
        \includegraphics[width=1\linewidth]{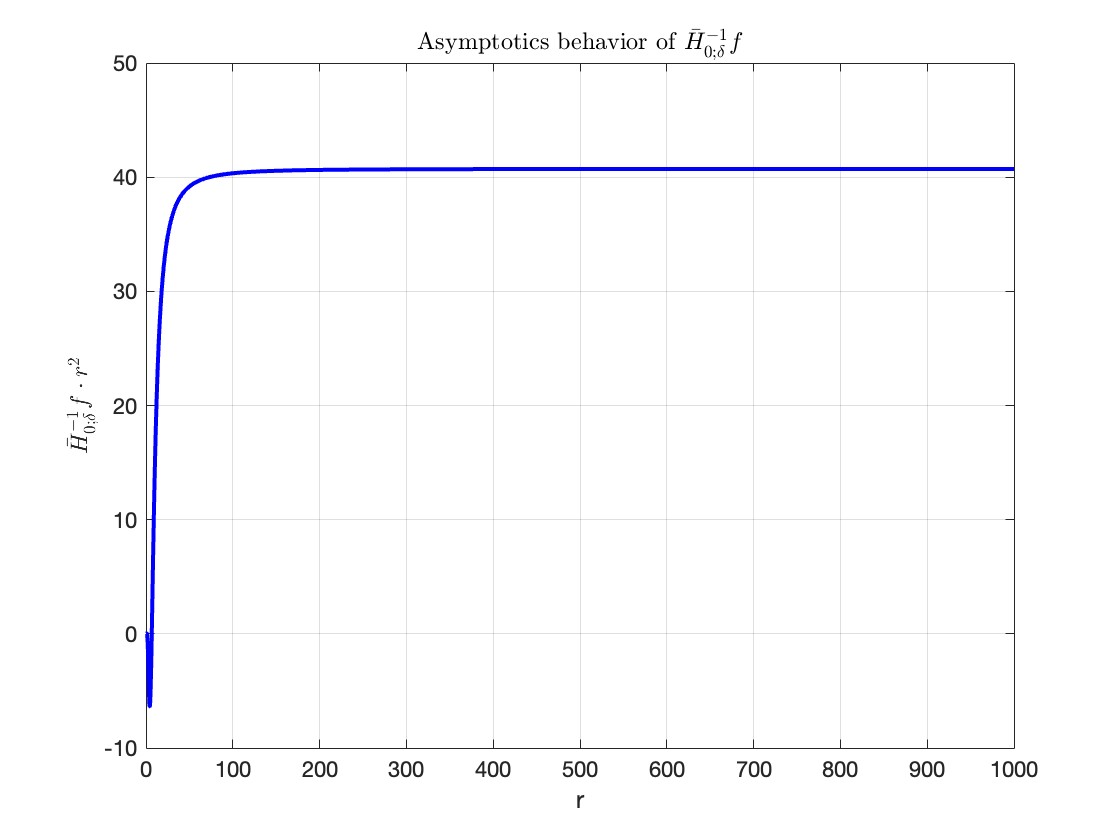}
        \caption{Asymptotics of $\bar H^{-1}_{0,0;\delta}\varphi_H$}
    \end{subfigure}
    \begin{subfigure}[t]{0.5\textwidth}
        \centering
        \includegraphics[width=1\linewidth]{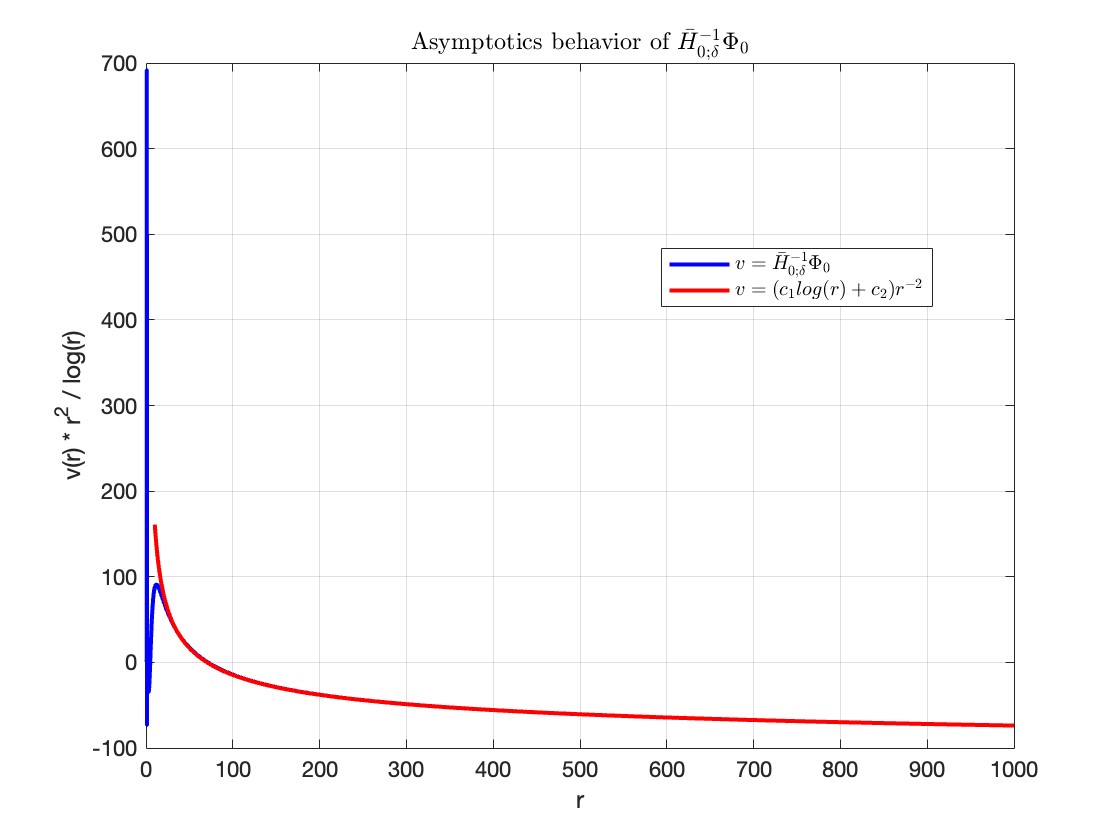}
        \caption{Asymptotics of $\bar H^{-1}_{0,0;\delta}\Phi_0$}
    \end{subfigure}
    \caption{Approximation of related functions.}
    \label{fig3}
\end{figure}

Then we evaluate the inner products as 
\[
  (\bar H^{-1}_{0,0;\delta}\varphi_H, \varphi_H) \approx -4.198,\quad (\bar H^{-1}_{0,0;\delta}\Phi_0, \varphi_H) \approx -29.36, \quad (\bar H^{-1}_{0,0;\delta}\Phi_0, \Phi_0) \approx -531.5,
\]
and therefore 
\[  \det(\BB_\delta) \approx 1368 > 0. \]
In particular, we introduced a correction term for the last integral 
\[ (\bar H_{0,0;\delta}^{-1} \Phi_0, \Phi_0) \approx (\bar H_{0,0;\delta}^{-1} \Phi_0, \Phi_0)_{L^2([0,R], r^3dr)} + err(R)\]
with the correction evaluated using the asymptotics \eqref{eqasympH-1Phi0}
\[ err(R) = \int_R^\infty (c_1 \ln r + c_2 ) r^{-2} (-384 r^{-4}) r^3 dr = -384 \cdot \frac{1}2 R^{-2}\left [c_1 ( \ln R + \frac 12) + c_2\right]. \]
This leads to good convergence as indicated in Figure \ref{fig4}(C). 

\begin{figure}[t!]
    \centering
    \begin{subfigure}[t]{0.48\textwidth}
        \centering
        \includegraphics[width=1\linewidth]{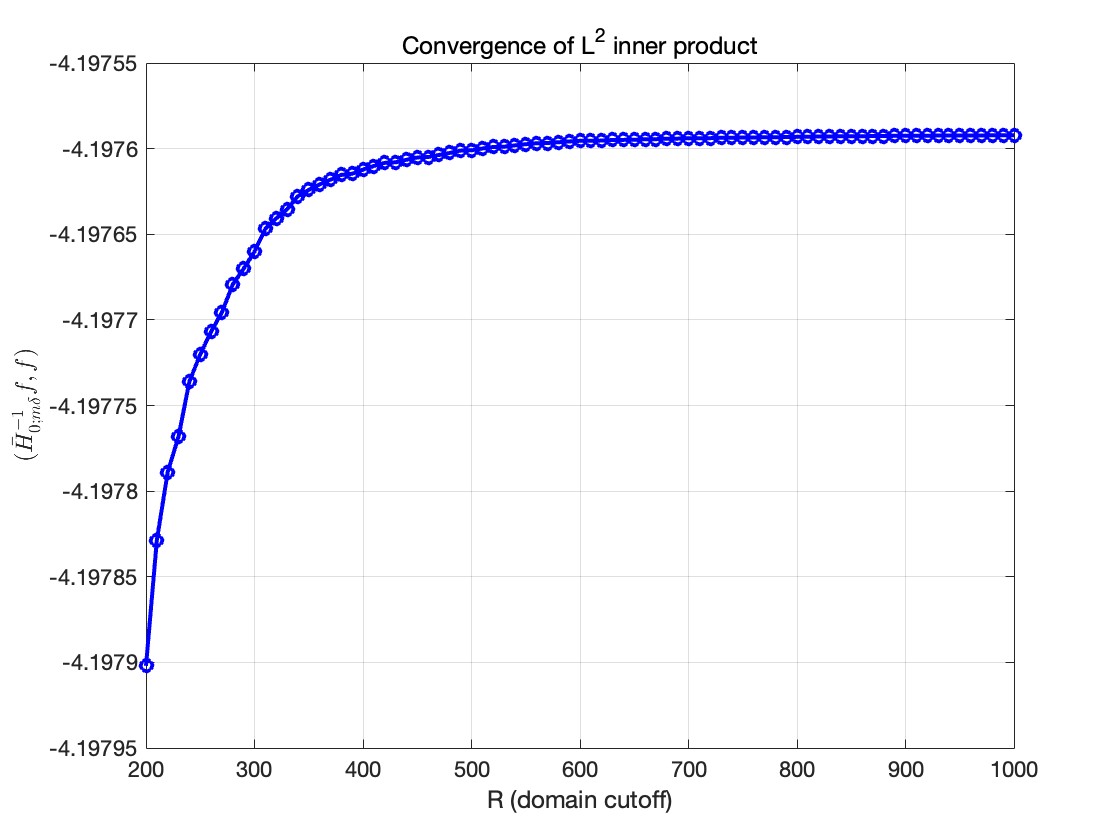}
        \caption{$(\bar H^{-1}_{0,0;\delta}\varphi_H, \varphi_H)$}
    \end{subfigure}
    \begin{subfigure}[t]{0.48\textwidth}
        \centering
        \includegraphics[width=1\linewidth]{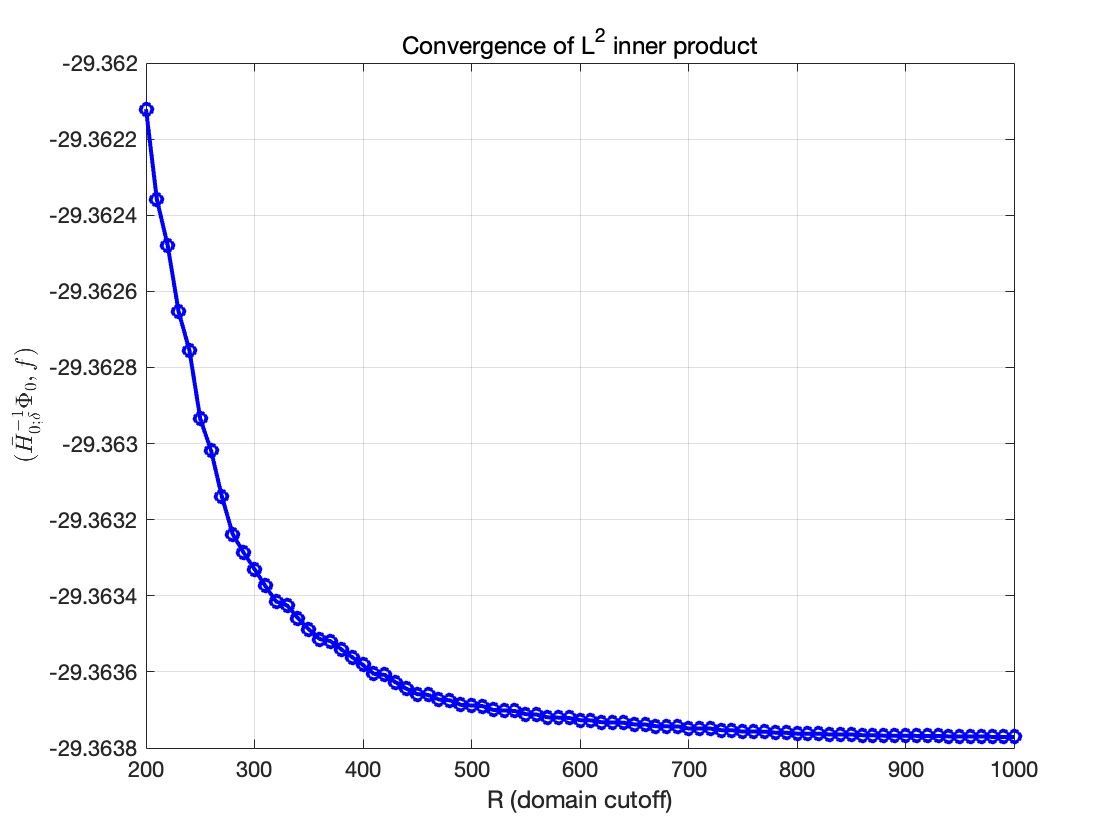}
        \caption{$(\bar H^{-1}_{0,0;\delta}\Phi_0, \varphi_H)$}
    \end{subfigure}
    \begin{subfigure}[t]{0.48\textwidth}
        \centering
        \includegraphics[width=1\linewidth]{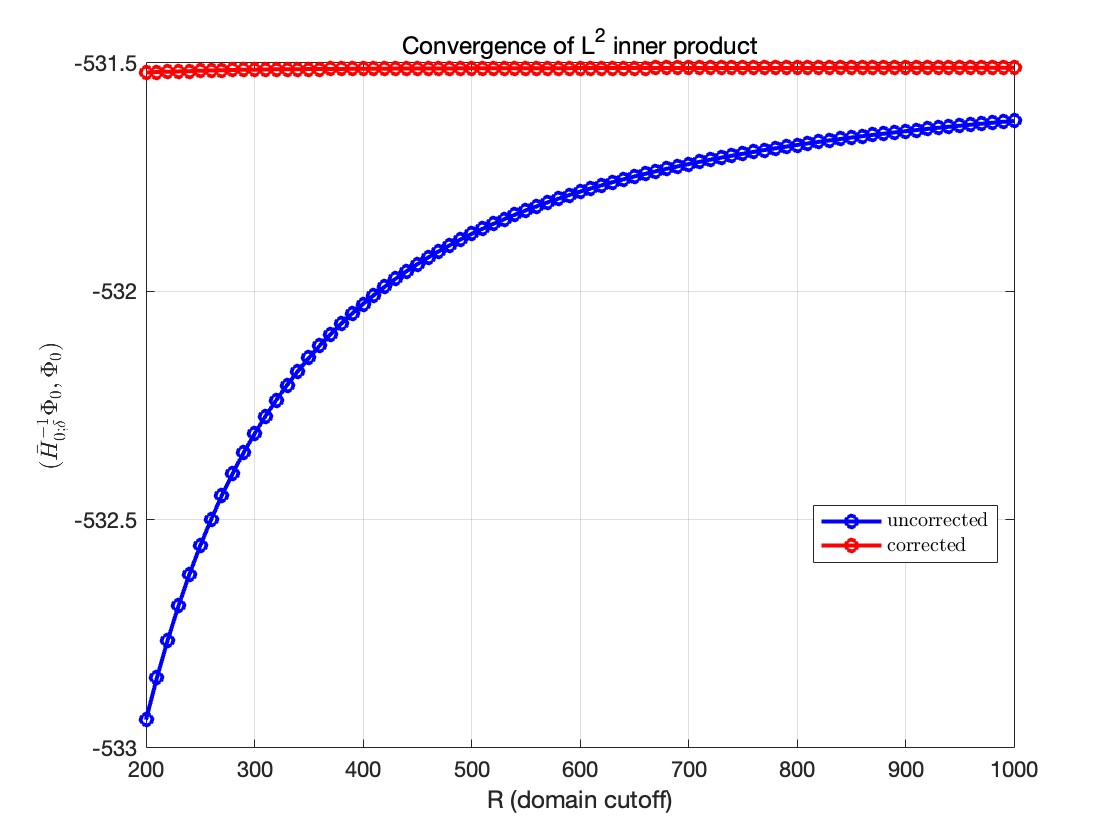}
        \caption{$(\bar H^{-1}_{0,0;\delta}\Phi_0, \Phi_0)$}
    \end{subfigure}
    \caption{Convergence of inner products}
    \label{fig4}
\end{figure}

\mbox{}

(3) The numerical computation is similar to that in \cite[Appendix B]{MR3006642}.
From (1), we can solve $\bar H_{0,1;\delta}^{-1} \Psi_0 = r \cdot (r^{-1}\bar H_{0,1;\delta} r)^{-1} (r^{-1} \Psi_0)$ using a shooting method on $[10^{-12}, R]$. Similarly, since the fundamental solutions of $r^{-1}\bar H_{0,1;\delta} r$ behaves like $1$ or $r^{-4}$ near infinity and $r^{-1} \Psi_0 = -8^3 r^{-6}(1 + O(r^{-2}))$, we compute the asymptotics as 
\be 
 (r^{-1}\bar H_{0,1;\delta} r)^{-1} (r^{-1} \Psi_0) \approx (c_3 \ln r + c_4) r^{-4},
\ee
where $c_3 = (-8^3) \cdot 1/4 = -128$ and $c_4 \approx 597.228$ are computed respectively analytically and numerically.

Next, we approximate the integral as 
\[ (\bar H_{0,1;\delta}^{-1} \Psi_0, \Psi_0) \approx (\bar H_{0,1;\delta}^{-1} \Psi_0, \Psi_0)_{L^2([0,R], r^3dr)} + err(R)\]
with the correction evaluated as 
\[ err(R) = \int_R^\infty (c_3 \ln r + c_4) r^{-3}\cdot (-8^3 r^{-5}) r^3 dr = -8^3 \cdot \frac 14 R^{-4} \left[ c_3 (\ln R + \frac 14) + c_4 \right].  \]
The corrected integral shows a very good rate of convergence when $R \to \infty$ (Figure \ref{fig2}), from which we can conclude $(\bar H_{0,1;\delta}^{-1} \Psi_0, \Psi_0) \approx -24.06 < 0$.

\begin{figure}[t!]
    \centering
    \begin{subfigure}[t]{0.5\textwidth}
        \centering
        \includegraphics[width=1\linewidth]{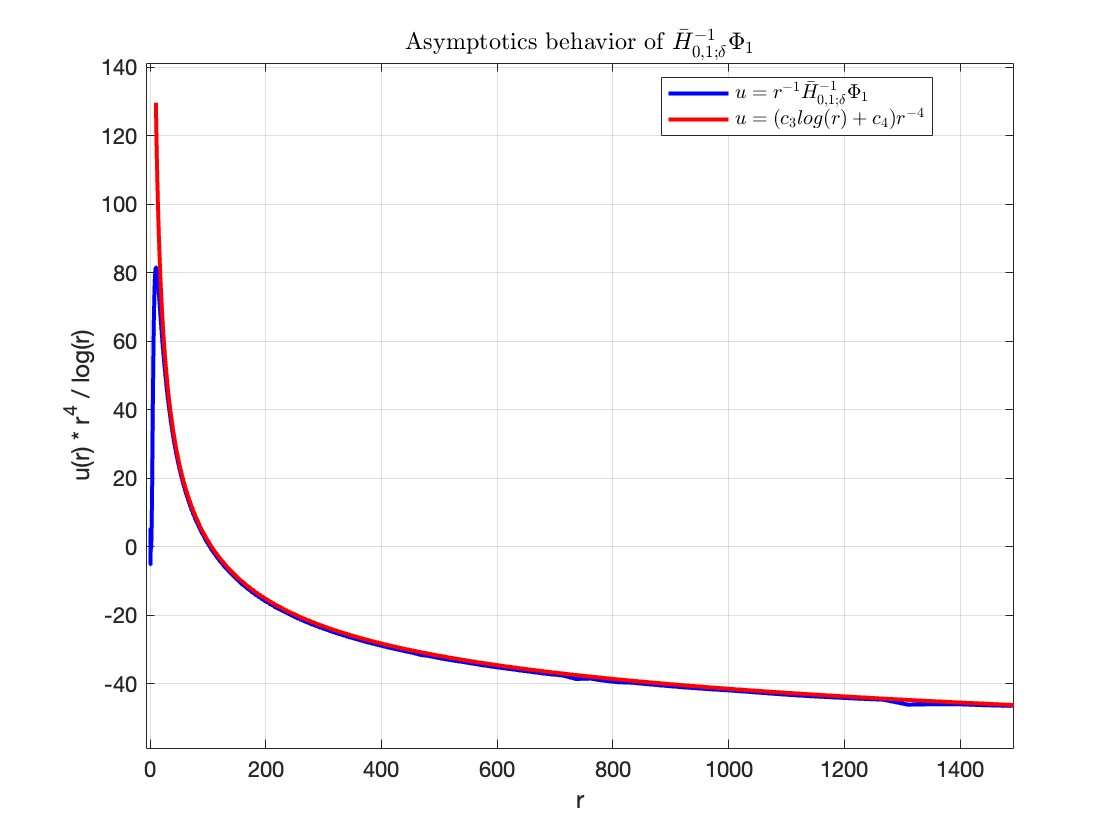}
        \caption{Asymptotic behavior of $\bar H_{0, 1;\delta}^{-1} \Psi_0$}
    \end{subfigure}%
    \begin{subfigure}[t]{0.5\textwidth}
        \centering
        \includegraphics[width=1\linewidth]{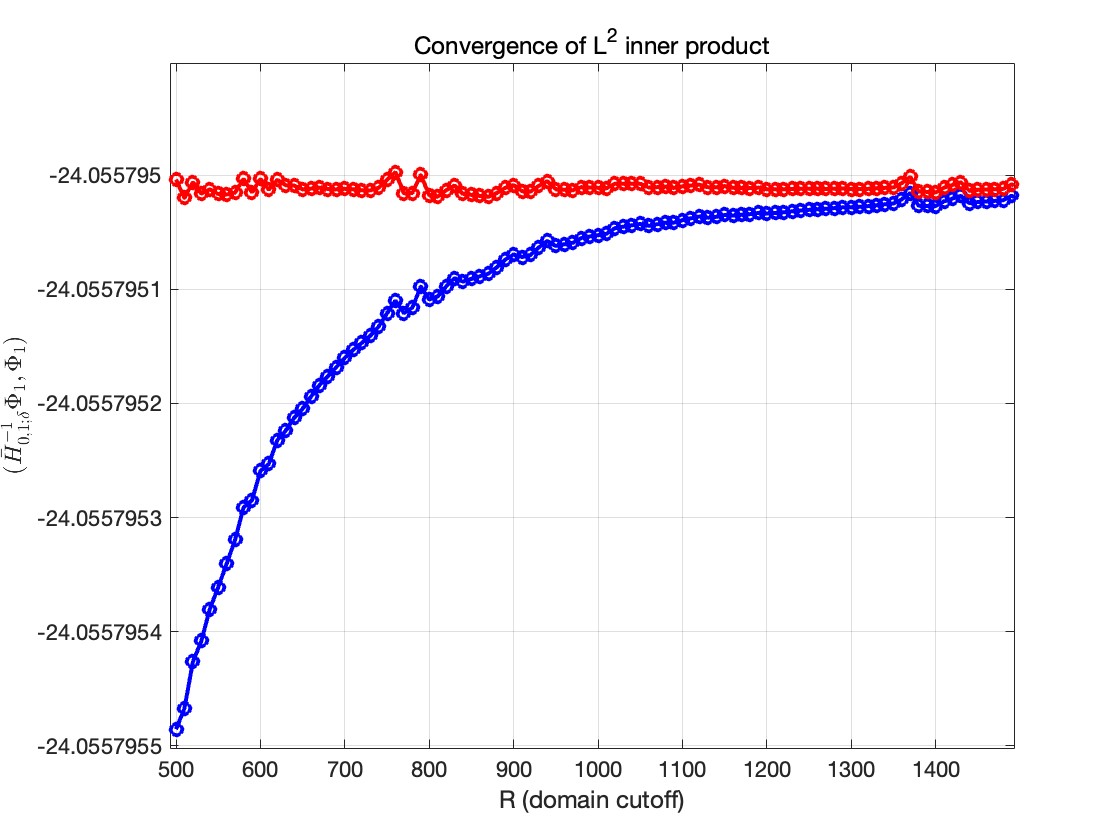}
        \caption{Convergence of $(\bar H_{0,1;\delta}^{-1} \Psi_0, \Psi_0)$}
    \end{subfigure}
    \caption{Computations for $(\bar H_{0, 1;\delta}^{-1} \Psi_0, \Psi_0)$.}
    \label{fig2}
\end{figure}
\end{proof}

Recall $\Phi_j = \Psi_0 \frac{x_j}{|x|}$ from \eqref{eqdefPhiPsi0}. From the numerical results above, the standard argument in \cite{MR2252148} (also see \cite{marzuola2010spectral,MR3006642}) implies 
$$(\bar H_{0;\delta} f, f) = (\bar H_0 f, f) - \delta \| f W\|_{L^2}^2 \ge 0,\quad {\rm for} \,\,f \perp \{\varphi_H, \Phi_j : 0\le j \le 4\}. $$
Interpolating with the subcoercivity 
\[(\bar H_{0;\delta} f, f) \ge \| f \|_{\dot H^1}^2 - O(\| f \la r\ra^{-2} \|_{L^2}^2 )\] yields the following coercivity: 
\begin{corollary}[Coercivity of energy damping] \label{corocoerdamp}
    There exists $c_2 > 0$ such that for all $\eta \in \dot H^1(\RR^4)$, 
    \be 
    (\eta, \bar H_0 \eta) \ge c_2 \| \eta \|_{\dot H^1}^2 - \frac{1}{c_2} \left[ |(\eta, \varphi_H)|^2 + \sum_{j = 0}^4 |(\eta, \Phi_j)|^2 \right]
    \ee
\end{corollary}

    \begin{remark}\label{rmkcoerdamp}
        In view of the decay of $\Phi_0$ and $\Psi_0$ \eqref{eqdecayPhiPsi0}, and the exponential decay of $\varphi_H$, there exists $M_2 \gg 1$ such that for any $M \ge M_2$, 
        \be 
(\eta, \bar H_0 \eta) \ge c_2 \| \eta \|_{\dot H^1}^2 - \frac{1}{c_2} \left[ |(\eta, \varphi_H)|^2 + \sum_{j = 0}^4 |(\eta, \Phi_j \chi_M)|^2 \right]\label{eqcoerbarH0}
        \ee
        Here we can pick $c_2 > 0$ independent of $M$, using similar argument as in Lemma \ref{lemcoerH0}(2). 
    \end{remark}

\section{Proof of Theorem \ref{thm:HR}} \label{ap:HR}

\begin{proof}[Proof of Theorem \ref{thm:HR}]

We introduce for simplicity the notation $\delta(t)=e^{-\sqrt{|\ln(T-t)|}(1+o(1))}$, where the $o(1)$ is as $t\uparrow T$ and is allowed to change from one identity to another. Let $u_r$ denote the solution constructed in the proof of Theorem 1.1. in \cite{MR3006642}, whose existence and properties already prove Theorem \ref{thm:HR} in the case $l=0$. We denote by $(t_r,x_r)$ its time and space variables, and by $(\lambda_r,\tilde u^{(1)}_r,\tilde u^{(2)}_r)$ the scale and remainder in \eqref{decomposition-HR}. Rewriting the decomposition (3-6) in \cite{MR3006642} into the form \eqref{decomposition-HR}, the estimates there in Proposition 2.1. and Lemma 4.2. and the asymptotics for $\lambda_r$ and $\lambda_{t_r}$ in step 2 of the proof of Theorem 1.1. imply for any $C>0$ that
\begin{align}
\label{property:HR-1} &\lambda_r=(T-t)\delta(t), \quad  \partial_{t_r}\lambda_r=-\delta(t)  ,\\
\label{property:HR-2}& \int_{|x_r|<C(T-t_r)} ((T-t_r)^2|\tilde u^{(1)}_r|^6+(T-t_r)^{-2}|\tilde u^{(1)}_r|^2+|\nabla_{t_r,x_r} \tilde u^{(1)}_r|^2+|\tilde u^{(2)}_r|^2) dx_r\lesssim \delta^2(t)
\end{align}
(recalling that the $o(1)$ in each of the three $\delta(t)$ above may be different). Pick now $l\in (-1,1)$ and define, combining Lorentz transform \eqref{id:lorentz-intro} and time translation,
$$
u(t,x)=u_r(t_r,x_r) \quad \mbox{where } ( t_r,x_r)=\left(\frac{t-T-lx_1}{\sqrt{1-l^2}}+T, \frac{x_1-l(t-T)}{\sqrt{1-l^2}}, x' \right).
$$
Let $T_0<T$, which will be chosen close to $T$ so that all computations below are valid and define for $T_0<T_1\leq T$ the set $\mathcal C_{T_0,T_1}:=\{T_0<t<T_1, \  |x|<T-t\}$. Then $u$ solves \eqref{NLW} on $\mathcal C_{T_0,T}$. Let $x^*(t)=-l(T-t)$ and $\lambda(t)=\lambda_r(t_r(t,x^*(t)))=\lambda_r (T-(T-t)\sqrt{1-l^2})$, which by \eqref{property:HR-1} satisfies
\begin{equation} \label{property:HR-3}
\lambda=(T-t)\delta(t), \quad  \partial_{t}\lambda=-\delta(t) .
\end{equation}
The decomposition \eqref{decomposition-HR} for $u_r$ then implies the analogue decomposition \eqref{decomposition-HR} for $u$ with remainder $(\tilde u^{(1)},\tilde u^{(2)})$ given by
\begin{align*}
& \tilde u^{(1)}=((W_{l})_{\lambda_r(t_r,x_r)}-(W_{l})_{\lambda})\big(x-x^* \big)+\tilde u^{(1)}_r(t_r,x_r)=:\tilde u^{(1,1)}+\tilde u^{(1,2)},  \\
& \tilde u^{(2)}=-\frac{\lambda_t}{\lambda}(\Lambda W_l)_\lambda \big(x-x^* \big) + \partial_t \tilde u^{(1)}.
\end{align*}

\noindent \textbf{Step 1}. \emph{Convergence in the light cone}. We claim that for $t\in [T_0,T)$,
\begin{equation} \label{bd:cv-theorem-HR}
\int_{|x|<T-t} ((T-t)^{-2}|\tilde u^{(1)}|^2+|\nabla \tilde u^{(1)}(t,x)|^2+|\tilde u^{(2)}(t,x)|^2)dx \lesssim \delta(t).
\end{equation}
To prove \eqref{bd:cv-theorem-HR}, pick $t_1 \in [T_0,T)$ and define $t_0=t_1-\lambda(t_0)=t_1+O(\delta(t_1)(T-t_1))$. For $(t,x)\in C_{t_0,t_1}$, by \eqref{property:HR-1} we have $ |x-x^*|\approx |x_r|$ and $|t_r-t_r(t,x^*)|\approx |x_1-x^*_1|$ and $\lambda(t)= \lambda_r(t_r)+O(|x-x^*|\delta(t))$. We compute using \eqref{property:HR-1} and $W(y)\approx \langle y\rangle^{-2}$,
\begin{align*}
\nabla \tilde u^{(1,1)} &=\left(-\frac{\nabla \lambda_{r}}{\lambda_r}(\Lambda W_l)_{\lambda_r}+\lambda_r^{-1}(t_r,x_r)(\nabla W_{l})_{\lambda_r(t_r,x_r)}-\lambda^{-1}(\nabla W_{l})_{\lambda}\right)\big(x-x^* \big)\\
& = O(\delta(t)\lambda^{-1}W_{\lambda}(x-x^*)).
\end{align*}
We deduce from the above bound, and from $|\nabla \tilde u^{(1,2)}|\lesssim |\nabla_{t_r,x_r}  \tilde u^{(1)}_{r}(t_r,x_r)|$ with \eqref{property:HR-1}-\eqref{property:HR-2}, that for some $C>1>c>0$ depending on $l$ there holds
\begin{align*}
& \int_{\mathcal C_{t_0,t_1}} |\nabla \tilde u^{(1,1)}|^2 dxdt \lesssim  \int_{t_0}^{t_1} \int_{|x|<T-t}\delta^2(t)\lambda^{-4}W^2_\lambda (x-x^*) dxdt \lesssim (T-t_1)\delta^3(t_1),\\
&  \iint_{\mathcal C_{t_0,t_1}} |\nabla \tilde u^{(1,2)}|^2 dxdt  \lesssim \iint_{\underset{-C(T-t_1)< t_r-t_1<c(T-t_1)}{|x_r|<T-t_r}} |\nabla_{t_r,x_r} \tilde u_r^{(1)}|^2 dx_rdt_r\lesssim (T-t_1)\delta^2(t_1),
\end{align*}
Analogous computations show $ \int_{\mathcal C_{t_0,t_1}}(T-t)^{-2}|\tilde u^{(1)}|^2+ | \tilde u^{(2)}|^2 \lesssim (T-t_1)\delta^2(t)$. Thus, by the mean value Theorem and \eqref{property:HR-3}, there exists $t^*\in (t_0,t_1)$ such that
\begin{equation} \label{property:HR-4}
\int_{|x|<T-t^*} ((T-t)^{-2}| \tilde u^{(1)}|^2+ |\nabla \tilde u^{(1)}|^2+|\tilde u^{(2)}|^2) dxdt \lesssim \delta(t)=o(1).
\end{equation}
Pick, by \eqref{decomposition-HR}, \eqref{property:HR-3} and \eqref{property:HR-4}, an extension satisfying $(u^*_0,u^*_1)(x)=(u,\partial_t u)(t^*,x)$ for $|x|<T-t^*$ of the form $(u^*_0,u^*_1)=((W_l)_{\lambda(t^*)},-l\lambda^{-1}(t^*)(\partial_1 W_l)_{\lambda(t^*)})(x-x^*(t^*))+(\tilde u^*_0,\tilde u^*_1)$ with $\|(\tilde u^*_0,\tilde u^*_1) \|_{\dot H^1\times L^2}\lesssim \delta(t_1)$. Since $W_l(x-lt)$ is an exact solution to \eqref{NLW} and $|t_1-t^*|\lesssim \lambda(t^*)$, the local well-posedness in $\dot H^1\times L^2$ (up to rescaling) implies that the solution $u^*$ to \eqref{NLW} with data $(u^*(t^*),\partial_t u^*(t^*))=(u^*_0,u^*_1)$ exists on $[t^*,t_1]$ and satisfies $(u^*(t_1),\partial_t u^*(t_1))=((W_l)_{\lambda(t^*)},-l\lambda^{-1}(t^*)(\partial_1 W_l)_{\lambda(t^*)})(x-x^*(t_1))+O_{\dot H^1\times L^2}(\delta(t_1))$. By finite speed of propagation, we have $(u(t_1),\partial_t u(t_1))=(u^*(t_1),\partial_t u^*(t_1))$, and \eqref{bd:cv-theorem-HR} follows up to renaming $t_1$ as $t$.

\medskip

\noindent \textbf{Step 2}. \emph{Convergence outside the light cone}. Let $(\bar u_0,\bar u_1)$ extend smoothly $(u(T_0),\partial_t u(T_0))$ in the zone $\{|x|\geq T-T_0\}$ of the form \eqref{decomposition-HR} with $\|(\tilde u_0^{(1)},\tilde u^{(2)}_1)\|_{\dot H^1\times L^2(\mathbb R^4)}\lesssim \delta(T_0)$. Such extension exists thanks to \eqref{bd:cv-theorem-HR} and \eqref{property:HR-3}. Denote by $\bar u$ the solution to \eqref{NLW} with $(\bar u(T_0),\partial_t \bar u(T_0))=(\bar u_0,\bar u_1)$. We claim that $\bar u$ exists on $[T_0,T)$ satisfies the conclusion of Theorem \ref{thm:HR} (up to translating in time $T_0$ to $0$).

To show the claim, firstly by finite speed of propagation as long as $\bar u$ exists it satisfies $\bar u=u$ for $|x|<T-t$. Let $\chi_{ex}(t,x)=\chi_l(x/(T-t))$ where $\chi$ is a smooth cut-off function with $\chi_l(y)=1$ for $|y|\geq 1$ and $\chi_l(y)=0$ for $|y|\leq (1+|l|)/2$. Let $\bar u_{ex}$ denote the solution to
\begin{equation} \label{id:eq:baruex}
\partial_t^2 \bar u_{ex}= \Delta \bar u_{ex}+\bar u_{ex}^3+F, \quad F=[\partial_t^2-\Delta,\chi_{ex}] u+\chi_{ex}(1-\chi_{ex}^2)u^3,
\end{equation}
with data $\bar u_{ex} (T_0,x)=(\chi_{ex} u(T_0),\partial_t(\chi_{ex} u)(T_0) )$. Then by finite speed of propagation, as long as $\bar u_{ex}$ exists, it satisfies $\bar u_{ex}=\chi_{ex}\bar u$. By \eqref{property:HR-3} and \eqref{bd:cv-theorem-HR}, we have $\| F\|_{L^1L^2([T_0,T)\times \mathbb R^4)}\lesssim \int_{T_0}^T (T-t)^{-1}\delta(t) dt =o(1)$ as $T_0$ gets closer to $T$. By small data well-posedness the solution $\bar u_{ex}$ to \eqref{id:eq:baruex} exists up to time $T$ and converges in $\dot H^1\times L^2$ as $t\uparrow T$. Combining with Step 2, this implies the desired conclusion of Theorem \ref{thm:HR}.

\end{proof}

\bibliographystyle{siam}
\bibliography{Bib-1}

\end{document}